\documentclass[11pt,letterpaper]{article}
\usepackage[T1]{fontenc}
\usepackage{lmodern}
\ifdefined\pdfglyphtounicode
  \InputIfFileExists{glyphtounicode-cmr.tex}{}{}
\fi
\usepackage{amsmath,amsthm,amssymb}
\usepackage{longtable,booktabs,array}
\usepackage[margin=1.05in]{geometry}
\usepackage{microtype}
\usepackage{xcolor}
\definecolor{paperlink}{RGB}{0,0,114}
\definecolor{figblue}{RGB}{25,85,155}
\definecolor{figred}{RGB}{175,45,45}
\definecolor{figteal}{RGB}{20,125,115}
\definecolor{figgray}{RGB}{95,105,115}
\usepackage{tikz}
\usetikzlibrary{arrows.meta,positioning,calc,shapes.geometric,fit,backgrounds}
\usepackage{hyperref}
\hypersetup{bookmarksdepth=2,pdftitle={The Newtonian mean-field limit with independent initial data},pdfauthor={Zhen He, Zhiwu Lin},colorlinks=true,linktoc=all,
  linkcolor=paperlink,citecolor=paperlink,urlcolor=paperlink,pdfstartview=Fit}
\usepackage{enumitem}
\setlist[itemize]{leftmargin=2em,itemsep=0.25em,topsep=0.35em}
\setlist[enumerate]{leftmargin=2.25em,itemsep=0.25em,topsep=0.35em}
\usepackage{fancyhdr}
\numberwithin{equation}{section}
\newtheorem{theorem}{Theorem}

\newtheorem{proposition}{Proposition}[section]
\newtheorem{lemma}[proposition]{Lemma}
\newtheorem{remark}{Remark}
\newcommand{\R}{\mathbb R}
\newcommand{\dd}{\,d}
\newcommand{\kin}{\mathcal K}
\newcommand{\pot}{\mathcal U}
\newcommand{\pr}{\mathbb P}
\newcommand{\E}{\mathbb E}
\newcommand{\ind}{\mathbf{1}}
\newcommand{\diam}{\operatorname{diam}}
\newcommand{\cG}{\mathcal G}
\newcommand{\cB}{\mathcal B}
\newcommand{\TV}{\operatorname{Var}}
\DeclareMathOperator{\osc}{osc}

\newcommand{\cA}{\mathcal A}
\newcommand{\cW}{\mathcal W}
\DeclareMathOperator{\dist}{dist}
\newcommand{\bk}{\mathfrak b}
\newcommand{\pk}{\preceq_{\kappa}}
\newcommand{\ak}{\asymp_{\kappa}}
\newcommand{\tinyset}{\mathcal P}

\newcommand{\raw}{w^\circ}
\newcommand{\omraw}{\omega^\circ}

\begin{document}
\title{The Newtonian mean-field limit\\with independent initial data}
\author{\small ZHEN HE AND ZHIWU LIN}
\date{}
\maketitle
\vspace{-2.5em}
\begin{abstract}
We consider point masses interacting by the attractive inverse square law with no cutoff. Their physical initial phases are independent with common probability density $f_0\in C_c^\infty(\R^6)$. Write $A=4\pi(V_0+1)^3/3$, where $V_0$ is the largest initial support speed, $M=1+4\pi A\|f_0\|_\infty$ and $H=1+M+8\pi A\|\nabla f_0\|_\infty$. We prove the mean-field limit on every fixed interval $[0,T]$ with
\begin{equation*}
 0<T\le \min\left\{\frac1{2M},\,
                   \frac{\log 2}{2(1+H)},\,\frac1{8\sqrt H}\right\}.
\end{equation*}
For each $0<\varepsilon<1/12$, with probability at least $1-CN^{-d}$ for some $d>0$, the solution exists past $T$, the empirical $W_2$ error has order $N^{-1/6}$ throughout the interval, and the average squared uniform error relative to the characteristics with the same initial labels is at most $N^{-1+\varepsilon}$. On the same event the sum of the absolute kinetic and potential energy errors per unit mass is at most $N^{-1/2+\varepsilon}$ uniformly in time.
For fixed numbers of labels we obtain weak convergence of the path laws and convergence in total variation at each time. We control repeated binary orbits through the signed response to external forces. For faster passages we use relative work and measure gravitational focusing in a joint change of variables at different times. The complete proof of our main results has been formally verified in Lean~4.
\end{abstract}
\clearpage
\begingroup
\makeatletter
\renewcommand*\l@section{\vspace{0.55em}\@dottedtocline{1}{0em}{2.25em}}
\makeatother
\tableofcontents
\endgroup
\clearpage
\section*{Introduction}
\addcontentsline{toc}{section}{Introduction}

We consider the attractive force with $K(x)=x/|x|^3$ for $x\ne0$. Denote by $[0,\ell_N)$ the maximal interval of regular motion from distinct initial positions and put $\ell_N=0$ at an initial coincidence. The equations and empirical measure are
\begin{equation*}\tag{A}\label{eq:physical}
 X_i'=V_i,\qquad V_i'=-\frac1N\sum_{j\ne i}K(X_i-X_j),\qquad
 \mu_N(t)=\frac1N\sum_i\delta_{(X_i(t),V_i(t))}\,.
\end{equation*}
The initial phases have law $f_0^{\otimes N}$ for a fixed probability density $f_0\in C_c^\infty(\R^6)$. The limiting Vlasov--Poisson equation and the characteristics from the same initial phases are
\begin{align*}
 \partial_t f+v\cdot\nabla_x f+E\cdot\nabla_v f&=0,\qquad
 E=-K*\rho,\qquad \rho_t(x)=\int f_t(x,w)\dd w\,,\tag{B}\label{eq:introVP}\\
 (Y_i',U_i')&=(U_i,E(t,Y_i)),\qquad
 (Y_i,U_i)(0)=(X_i,V_i)(0)\,.
\end{align*}
Throughout, $F=\|f_0\|_\infty$, $D=\|\nabla_{x,v}f_0\|_\infty$ and $V_0$ is the largest speed on the initial support. We use the following explicit interval, with deliberately small constants. Write
\begin{equation*}
 A=\tfrac{4\pi}{3}(V_0+1)^3,\qquad M=1+4\pi AF,\qquad H=2+4\pi AF+8\pi AD\,.
\end{equation*}
Set
\begin{equation*}\tag{C}\label{eq:window}
  T_0=\min\left\{\frac1{2M},\ \frac{\log2}{2(1+H)},\ \frac1{8\sqrt H}\right\},
   \qquad 0<T\le T_0\,.
\end{equation*}
We have $HT^2\le 1/64$, $HT<0.347$ and $T<0.089$. We fix the solution $f$ of~\eqref{eq:introVP} with initial value $f_0$ on $[0,T_0]$ as in Lemma~\ref{l:window} and use its restriction to $[0,T]$.

A density also denotes its probability measure. Write $r_{ij}=|X_i-X_j|$, $\kin_N=(2N)^{-1}\sum_i|V_i|^2$ and $\pot_N=N^{-2}\sum_{i<j}r_{ij}^{-1}$. Their continuum counterparts are $\kin_f=\int |v|^2 f_t/2$ and $\pot_f=\frac12\iint |x-y|^{-1}\rho_t(x)\rho_t(y)\dd x\dd y$. Both potentials here denote positive magnitudes, so the conserved energies have the sign $\kin-\pot$. Define
\begin{align*}
 L_N&=\frac1N\sum_i\sup_{0\le t\le T}
             \big(|X_i(t)-Y_i(t)|+|V_i(t)-U_i(t)|\big)^2,\\
 p_{\min}&=\min_{i<j,\ t\le T} r_{ij}(t),\qquad
 v_{\max}=\max_{i,\ t\le T}|V_i(t)|
\end{align*}
on $\{\ell_N>T\}$, with all times nonnegative. We use the Euclidean quadratic Wasserstein distance $W_2$ in phase space and $d_{\rm TV}(P,Q)=\sup_B |P(B)-Q(B)|$. Write $P_N^{(k)}(t)$ for the joint law of the first $k$ phases, sending all labels to an isolated cemetery point on $\{\ell_N\le t\}$. Use the same convention at $T$ for the whole paths in $C([0,T],\R^6)$.

\begin{theorem}[Independent physical phases]\label{thm:main}
Let $f_0$ be any probability density in $C_c^\infty(\R^6)$. Fix
\begin{equation*}
 0<T\le T_0=\min\{(2M)^{-1},\,(\log 2)/(2(1+H)),\,(8\sqrt H)^{-1}\}
\end{equation*}
as in \eqref{eq:window} and $0<\varepsilon<1/12$. Sample the initial phases of \eqref{eq:physical} with law $f_0^{\otimes N}$. There are $c,d,C>0$ and an integer $N_0\ge2$, depending only on $f_0,T,\varepsilon$, such that the following hold for every $N\ge N_0$. The constants and $N_0$ are uniform in $k$ and $z$ in the indicated ranges.
\begin{enumerate}[label=\textup{(\roman*)}]
\item There is a symmetric Borel event of probability at least $1-CN^{-d}$ on which $\ell_N>T$, and simultaneously for every $t\in[0,T]$,
\begin{align*}
 L_N&\le N^{-1+\varepsilon},\\
 cN^{-1/6}\ \le\ W_2(\mu_N(t),f_t)&\le C N^{-1/6},\\
 |\kin_N(t)-\kin_f(t)|+|\pot_N(t)-\pot_f(t)|
            &\le N^{-1/2+\varepsilon},\\
 (Np_{\min})^{-1}+v_{\max}^2&\le N^\varepsilon .
\end{align*}
The two-sided $W_2$ bounds hold also for the empirical law of paths against the characteristic law, using the supremum norm on paths.
\item For every $1\le k\le N$,
\begin{equation*}
 \sup_{t\le T}d_{\rm TV}\big(P_N^{(k)}(t),f_t^{\otimes k}\big)
 \le C N^{-d}+C\sqrt{k N^{-1/2+\varepsilon/2}} .
\end{equation*}
For each fixed integer $k\ge1$, as $N\to\infty$ through $N\ge k$, the first $k$ trajectories converge in probability in the uniform norm to their corresponding independent characteristics, counting failure as an error. Their path laws converge weakly to the product characteristic law. For every $N\ge\max(2,k)$ the total variation distance between these two laws is one.
\item For every $z\ge1$,
\begin{equation*}
 \pr\{\ell_N\le T\}
 +\pr\{\ell_N>T,\ \max\{(Np_{\min})^{-1},v_{\max}^2\}>z\}
                         \le C N^{-d}+C/z .
\end{equation*}
\end{enumerate}
\end{theorem}

The proof of all three assertions ends in Section~\ref{sec:part4}, by Propositions~\ref{p:rates}, \ref{p:limits}, \ref{p:tv} and \ref{p:extreme}. In taking their intersection choose $d_g<\varepsilon/2$ in Proposition~\ref{p:extreme}. All inequalities defining the event in (i) are invariant under permutations. There is no assumption of almost sure global existence for \eqref{eq:physical}. A solution with no binary collision but with an earlier loss of regularity would still belong to the failure event.

The supremum in $L_N$ is taken for each label before averaging. In particular its estimate neither chooses an optimal matching nor discards the labels involved in a strong deflection. Conversely, the two-sided $W_2$ estimate already has its characteristic size at time zero because $N$ atoms must represent a six-dimensional density.

\paragraph{A warm triaxial datum.}
Let $\varphi$ be the probability density proportional to $\exp(-1/(1-|u|^2))$ on the open unit ball in $\R^3$, extended by zero. Take $D_x=\operatorname{diag}(1,2,3)$ and $b(x)=(x_2^2,x_3,x_1+x_2)$. One example is
\begin{equation*}
 f_0(x,v)=\tfrac16\,\varphi(D_x^{-1}x)\,\varphi(v-b(x)).
\end{equation*}
The spatial covariance is a positive multiple of $\operatorname{diag}(1,4,9)$, which excludes axial symmetry about any line. The conditional velocity covariance is a positive multiple of the identity wherever $\rho_0>0$, and the conditional mean varies with position. The same fixed density is used for every $N$.

\subsection*{Physical contrast with repulsion}

Even on short macroscopic times, the unregularized attractive inverse-square law creates three obstructions absent in the repulsive Coulomb gas:
\begin{enumerate}[label=\textup{(\arabic*)}]
 \item \emph{No energy barrier against close approaches or large speeds.} Because $\kin_N-\pot_N$ is indefinite, kinetic and potential energies can diverge together along a close encounter, yielding deep focusing ($p\ll 1/N$), large transient speeds ($|V_i|\gg 1$), or finite-time breakdown ($\ell_N\le T$).
 \item \emph{Tightly bound binaries completing many revolutions.} Pairs at the binary scale $S=N^{-1/3}$ can execute $O(N)$ Keplerian revolutions on $[0,T]$; bounding the mutual force $N^{-1}r^{-2}$ in absolute value destroys stability, so one must track the \emph{signed} linearized response via Kustaanheimo--Stiefel spinor regularization.
 \item \emph{Gravitational focusing on unbound passages.} Mutual attraction accelerates an incoming pair to speed $\sim (Np)^{-1/2}$ at pericentre $p$, enlarging the cross section from $O(p^2)$ to $O(p^2+p/(Nw^2))$ and requiring simultaneous multi-pair descent measurements plus an aggregate logarithmic penetration test.
\end{enumerate}

\subsection*{Comparison with earlier results}

\paragraph{The repulsive companion paper.}
Theorem~\ref{thm:main} addresses the attractive counterpart of~\cite[Theorem~A]{coulomb} on the same explicit time interval~\eqref{eq:window}. The proof below develops the weighted-graph and multi-time measurement framework of~\cite{coulomb}, adapting the abstract selection proofs, the independent sampling estimates, and the organization of the volume and probability bounds; for self-containment we include the complete proofs under the hypotheses used here (in particular Theorems~\ref{thm:rank} and~\ref{thm:extract}). No result on repulsive trajectories is used as an estimate on attractive ones; in particular, the finite-group occupation-time bound, the uniform speed bound, and the minimum-distance bound of~\cite{coulomb} fail for gravity. The new estimates required to apply the graph method under attraction are outlined below.

\paragraph{Singularity and the evolution law.}
For smooth interactions, the passage from individual characteristics to a stability estimate for measures goes back to Braun and Hepp~\cite{bh} and Dobrushin~\cite{dob} (see also Golse~\cite{golse}). For independent sampling, Hauray and Jabin~\cite[Theorem~2]{hj} treat uncut forces with a singularity exponent below one and corresponding derivative bounds, while Boers and Pickl~\cite{bp} consider near-Coulomb forces with a cutoff. In the convention $|K|\sim |x|^{-\alpha}$ the exponent in this paper is two. For the three-dimensional inverse square force, cutoff radii include $N^{-\delta}$ with $0<\delta<1/3$ in Lazarovici and Pickl~\cite[Theorem~4.2]{lp}, $N^{-7/18+\sigma}$ in Gra\ss{}~\cite[Theorem~2.0.1(i)]{grass}, and $N^{-5/12+\sigma}$ in Feistl-Held and Pickl~\cite[Theorem~2.1]{fp}, with small $\sigma>0$ (see also Lazarovici~\cite{laz} for extended charges). The comparison in~\cite[Theorem~3.1.1]{grass} uses the range $1<\alpha\le4/3$. The regions altered by the three cutoffs for $\alpha=2$ include the entire range of radii responsible for the nondegenerate limit of $Np_{\min}$.

The monokinetic comparison in~\cite[Appendix~A, Theorem~2]{sd} uses a single velocity field. At a given position the minimum mean squared error against such a field is the trace of the conditional velocity covariance. Its integral against $\rho_0$ is positive here. In the stochastic setting, see Jabin and Wang~\cite{jw18} for relative entropy estimates with $W^{-1,\infty}$ kernels; the estimates of~\cite[Theorem~1.1]{nn} include vanishing velocity viscosity and potential exponents strictly below $(d-1)/2$, while the three-dimensional results in~\cite[Theorem~1.3]{fw}, \cite[Theorem~1.2 and Corollary~1.3]{jw} and~\cite[Theorem~1.3]{jwlong} concern repulsion with velocity diffusion. Changing either the force law during a close passage or the dynamics of the relative velocity would require a separate estimate at the physical scales in this problem.

There are also direct integrability tests. The zero diffusion hypotheses of Duerinckx and Jabin \cite[Theorems~1.1 and~1.4]{dj} include in dimension three a local $L^{6/(3+2\gamma)}$ condition on the force with $\gamma<(19-\sqrt{265})/16$. This exponent is greater than $3/2$, whereas $\int_0^1 r^{2-2p}\dd r$ is finite only for $p<3/2$. Their equilibrium fluctuation result \cite[Theorem~1.1]{dje} on the torus assumes a bounded negative part of the interaction potential, excluding $-1/|x|$ near zero. The Newtonian criterion in Nguyen \cite[Theorem~1.4, (1.10)]{ng} for the tensorization defect would require at $t=0$
\begin{equation*}
 \iint |K(x-x')\cdot\nabla_v\log f_0(x,v)|^2
                         f_0(x,v)f_0(x',v')\dd x\dd v\dd x'\dd v'<\infty .
\end{equation*}
Choose a phase in the positive set at which $\nabla_v f_0\ne0$, which exists by compact support and smoothness. On a small product box and a cone of displacement directions the integrand is bounded below by $c|x-x'|^{-4}$. Thus the integral diverges even within the positive set.

\paragraph{Lifetimes.}
For one class of gravitational singularities, Quaschner \cite[Theorem~1]{quaschner} uses a final decomposition whose unbounded subsystems each have four particles, with asymptotic directions distinct up to sign. Our lifetime estimate makes no decomposition at a singular time. It prevents approach to a singularity on a set of specified probability.

\subsection*{Why close encounters need a time estimate}

Consider an isolated unbound relative trajectory with limiting incoming speed $w>0$ and impact parameter $d>0$. At its closest approach $p$ the squared speed is $w^2+4/(Np)$, so conservation of angular momentum gives
\begin{equation*}\tag{D}\label{eq:impact}
 d^2=p^2+\frac{4p}{Nw^2}.
\end{equation*}
Use the limit as $d\downarrow0$ for zero impact parameter in this calculation. The cross section for reaching radius $p$ on that orbit is $\pi d^2$. The extra term after multiplication by the flux speed is proportional to $p/(Nw)$, integrable near $w=0$ against bounded three-dimensional velocity density. At $p=b/N$ the two terms in \eqref{eq:impact} are comparable for speeds of order one. Multiplication by the number of pairs then suggests order one encounters.

This calculation leaves three problems. First, a third particle can change both the energy and angular momentum. Second, a pair can make many revolutions in the observation interval, in which case an incoming speed at infinity is unavailable. Third, even for a single passage the many-body flow changes the density of the incoming data. A test involving several passages can constrain the same phase more than once.

\paragraph{Control before estimating probability.}
Let $S=N^{-1/3}$ and $\mathfrak b=N^\kappa$ with $\kappa>0$ small. For pairs whose initial relative position, relative velocity and half the escape speed are all of size at most $S\mathfrak b$ in the sense of \eqref{eq:binary}, scale both coordinates of the relative phase by $S$. The pair then feels an order one mutual force at scaled distance one. The smooth surrounding field contributes a difference bounded by $H$ times the distance. A single comparison of the entire orbit controls the probability of a very small scaled radius. For sensitivity to the other particles we first sum the signed response within this pair. A four-dimensional change of variables, followed by a correction to the same physical time, gives an integrable bound for transmitting an impulse through the pair. Taking absolute values at each return would lose this estimate.

For a faster isolated passage, write $Q$ for the initial scale in \eqref{eq:q}, $p$ for the minimum over the interval so far and $\tau$ for a minimizing time. The work and virial estimates give
\begin{equation*}
 r(t)\asymp p+Q|t-\tau|+S|t-\tau|^{2/3}.
\end{equation*}
The last term allows the speed to grow during infall. For pairs with other large interactions we remove a bounded number of short time intervals before projecting on the velocity, then estimate the contribution of those intervals separately. This gives Proposition~\ref{p:occupation} and Lemma~\ref{l:weight}. For example, on an edge outside \eqref{eq:binary},
\begin{equation*}
 \left(\int_J\frac{\dd t}{N r^2}\right)^2
       \le \frac C N\int_J\frac{(1+|\log q|)^2}{N r^3 q}\dd t .
\end{equation*}
The quantity on the right, together with initial and endpoint terms, enters the graph weights. The comparison with the smooth field in Proposition~\ref{p:bulk} uses a finite family of approximations of whole paths. Its probability estimate holds simultaneously for the family, so a path depending on all the initial labels is allowed.

\paragraph{Probability of the first failure.}
The preceding estimates require bounds on the surrounding forces. To prove them simultaneously we work up to the first failure of tests on the accumulated interactions. Give each edge a time block and a weight. Theorems~\ref{thm:rank} and \ref{thm:extract} reduce the probability estimate to graphs of bounded cycle rank with control of the weighted ways of adding edges. Such control is important even when estimating an event about one pair. It bounds the response transmitted through all the labels outside the selected graph. Our weighted graph approach is inspired in part by the pioneering work of Deng, Hani, and Ma~\cite{DHM1,DHM2} on Hilbert's sixth problem, particularly their use of graphical structures to organize many-particle interactions and estimate the associated phase-space volumes.

The variables of integration include one phase per root and one relative phase per tree edge, usually at different times. A variation of a measured initial phase changes the exterior, which acts back on the measured phases. We sum this response by expanding in paths of labels with ordered interaction times. Motion within a slow binary is included before taking norms of the transfers between labels. At a fast close approach the response can be large, but a displacement generated by a velocity impulse vanishes at the impulse time. This fact is used on the trace diagonal of the determinant calculation. The same estimates apply to differences of two histories. Consequently the measurement map is one-to-one on the restricted set as well as locally nonsingular. Propositions~\ref{p:coordinates} and \ref{p:vol} give the joint volume estimate \eqref{eq:vol}.

At a deep pericentre $p\asymp P$, the magnitude of the speed is of order $Q_P=(NP)^{-1/2}$ while the energy varies in an interval of length $O(Q^2)$. Thus the relative velocity volume has order at most $Q^2 Q_P$. An inward traversal takes time at least $cP/Q_P$. Integration of the spatial shell with the reciprocal of this time gives the factor
\begin{equation*}
 P^3 Q^2 Q_P\cdot Q_P/P=P Q^2/N .
\end{equation*}
This is what remains of \eqref{eq:impact} in an upper volume bound. Measuring several pairs simultaneously lets us bound the sum of their logarithmic penetrations. Separate estimates for the omitted edges of cycles and the local tests then make the first-failure probability small. At regular points of the motion the bounds improve strictly, and the same estimates prevent breakdown at a finite endpoint. Only at this stage do we remove the stops.

\subsection*{Formal verification in Lean 4}
The complete proof of Theorem~\ref{thm:main}, together with the explicit time window~\eqref{eq:window}, the warm triaxial initial datum, Theorems~\ref{thm:rank}--\ref{thm:extract}, and all supporting estimates in Sections~\ref{sec:part1}--\ref{sec:part4}, has been formally verified in Lean~4 using \texttt{mathlib4} (building on the sign-independent weighted-graph modules of our repulsive companion formalization~\cite{hl-coulomb-lean}), with no \texttt{sorry} placeholders and no additional axioms beyond Lean's standard logical foundations. The Lean~4 source repository is publicly available at \href{https://github.com/d3c9dent/newton-i-lean}{\texttt{https://github.com/d3c9dent/newton-i-lean}}~\cite{hl-lean}. A full formalization summary and an index of the principal machine-checked theorems appear in the section \hyperref[sec:formalization]{\emph{Formal Verification in Lean~4}} following Section~\ref{sec:part4}.

\subsection*{Organization of the paper and parameter selection order}

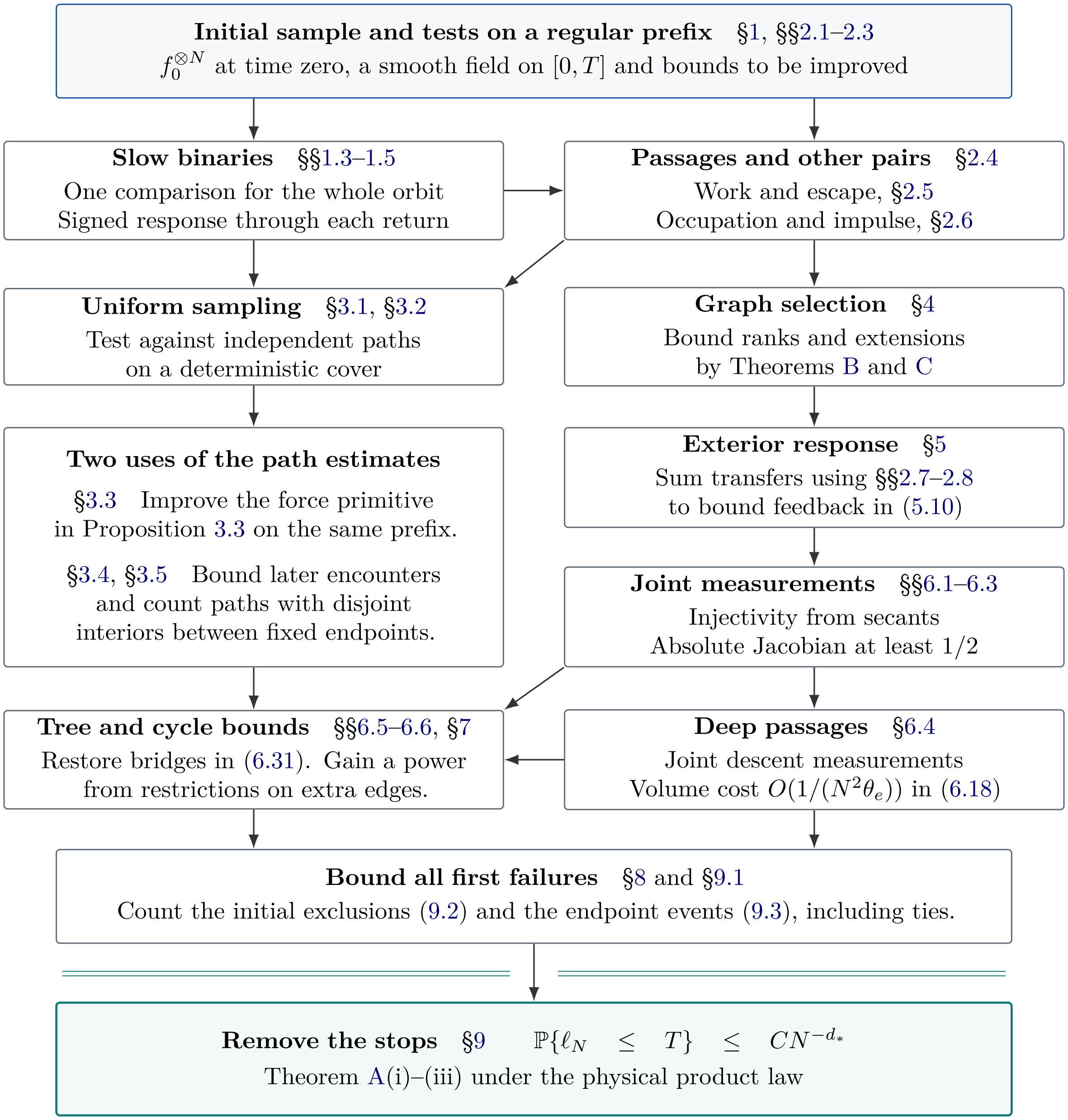
\begin{figure}[p]
\centering
% Principal implications on regular prefixes. All numbers use the manuscript labels.
\begin{tikzpicture}[
  x=1cm,y=1cm,
  every node/.style={font=\small,align=center},
  stage/.style={text width=7.08cm,minimum height=1.41cm,
    inner xsep=3.2pt,inner ysep=3pt,draw=figgray,
    rounded corners=1.5pt,line width=.55pt},
  joint/.style={stage,text width=13.75cm,minimum height=1.37cm},
  field/.style={draw=figblue,fill=figblue!4},
  close/.style={draw=figteal,fill=figteal!5,line width=.9pt},
  dep/.style={-{Latex[length=2.1mm,width=1.55mm]},draw=black!80,line width=.62pt}]
\node[joint,field] (start) at (0,0)
 {\textbf{Initial sample and tests on a regular prefix}\quad
       \S\ref{sec:part1}, \S\S\ref{s:pulse}--\ref{s:stops}\\[2pt]
  $f_0^{\otimes N}$ at time zero, a smooth field on $[0,T]$ and bounds to be improved};
\node[stage] (slow) at (-4.1,-2.04)
 {\textbf{Slow binaries}\quad\S\S\ref{s:ks}--\ref{s:binarycover}\\[2pt]
  One comparison for the whole orbit\\
  Signed response through each return};
\node[stage] (pass) at (4.1,-2.04)
 {\textbf{Passages and other pairs}\quad\S\ref{s:externalprimitive}\\[2pt]
  Work and escape, \S\ref{s:fast}\\
  Occupation and impulse, \S\ref{s:occupationproof}};
\node[stage] (test) at (-4.1,-4.18)
 {\textbf{Uniform sampling}\quad\S\ref{s:net}, \S\ref{s:probe}\\[2pt]
  Test against independent paths\\
  on a deterministic cover};
\node[stage] (graph) at (4.1,-4.18)
 {\textbf{Graph selection}\quad\S\ref{sec:part2}\\[2pt]
  Bound ranks and extensions\\
  by Theorems~\ref{thm:rank} and \ref{thm:extract}};
\node[stage,minimum height=3.50cm] (bulk) at (-4.1,-7.26)
 {\textbf{Two uses of the path estimates}\\[5pt]
  \S\ref{s:bulk}\quad Improve the force primitive\\
  in Proposition~\ref{p:bulk} on the same prefix.\\[7pt]
  \S\ref{s:kernels}, \S\ref{s:paths}\quad Bound later encounters\\
  and count paths with disjoint\\
  interiors between fixed endpoints.};
\node[stage] (response) at (4.1,-6.24)
 {\textbf{Exterior response}\quad\S\ref{sec:part3}\\[2pt]
  Sum transfers using \S\S\ref{s:secants}--\ref{s:repeat}\\
  to bound feedback in \eqref{eq:return}};

\node[stage] (volume) at (4.1,-8.28)
 {\textbf{Joint measurements}\quad\S\S\ref{s:pins}--\ref{s:jacobian}\\[2pt]
  Injectivity from secants\\
  Absolute Jacobian at least $1/2$};
\node[stage] (deep) at (4.1,-10.37)
 {\textbf{Deep passages}\quad\S\ref{s:manydeep}\\[2pt]
  Joint descent measurements\\
  Volume cost $O(1/(N^2\theta_e))$ in \eqref{eq:deepcost}};
\node[stage] (tree) at (-4.1,-10.37)
 {\textbf{Tree and cycle bounds}\quad\S\S\ref{s:restore}--\ref{s:vol}, \S\ref{sec:chords}\\[2pt]
  Restore bridges in \eqref{eq:vol}. Gain a power\\
  from restrictions on extra edges.};
\node[joint] (cost) at (0,-12.37)
 {\textbf{Bound all first failures}\quad\S\ref{sec:prob} and \S\ref{s:combine}\\[2pt]
  Count the initial exclusions \eqref{eq:initialloss} and the endpoint events \eqref{eq:finalfailure}, including ties.};
\node[joint,close,minimum height=1.65cm] (finish) at (0,-14.75)
 {\textbf{Remove the stops}\quad\S\ref{sec:part4}\qquad
   $\pr\{\ell_N\le T\}\le C N^{-d_*}$\\[3pt]
  Theorem~\ref{thm:main}(i)--(iii) under the physical product law};
\foreach \x/\target in {-4.1/slow,4.1/pass}
  \draw[dep] ([xshift=\x cm]start.south) -- (\target.north);
\draw[dep] (slow.east)--(pass.west);
\draw[dep] (slow.south)--(test.north);
\draw[dep] (pass.south)--(graph.north);
\draw[dep] (pass.south west) -- (test.north east);
\draw[dep] (graph.south)--(response.north);
\draw[dep] (test.south)--(bulk.north);
\draw[dep] (response.south)--(volume.north);
\draw[dep] (volume.south)--(deep.north);
\draw[dep] (bulk.south)--(tree.north);
\draw[dep] (deep.west)--(tree.east);
\draw[dep] (volume.south west)--(tree.north east);
\foreach \x/\origin in {-4.1/tree,4.1/deep}
  \draw[dep] (\origin.south) -- ([xshift=\x cm]cost.north);
\draw[dep] (cost.south) -- (finish.north);
\draw[double,double distance=1.5pt,figteal,line width=.38pt]
      (-6.9,-13.5)--(-.35,-13.5) (.35,-13.5)--(6.9,-13.5);
\end{tikzpicture}
\caption{The principal dependencies up to Section~\ref{sec:part4}. Each arrow points to an argument using an earlier estimate. Above the double rule, bounds on the dynamics are implications on regular prefixes with the specified tests. The probability of a first failure is measured under the original law. Here $\theta_e=1/(NpQ_e^2)$, where $p$ is the minimum separation on the prefix and $Q_e$ is the initial scale in \eqref{eq:q}.}\label{fig:route1}
\end{figure}

Figure~\ref{fig:route1} maps the dependencies up to Section~\ref{sec:part4}:
\begin{itemize}[leftmargin=1.8em,itemsep=0.15em]
 \item \emph{Section~\ref{sec:part1} (The field and the binary scale):} Vlasov--Poisson field bounds on $[0,T_0]$, the binary set $\tinyset$, Kustaanheimo--Stiefel signed transfer (Proposition~\ref{p:binarytransfer}), and finite binary-orbit covers (Lemma~\ref{l:binarytube}).
 \item \emph{Section~\ref{s:weights} (Geometry up to a first failure):} enhanced measures~\eqref{eq:enhance}, five local tests, continuous stopping bounds, passage escape law (Lemma~\ref{l:pulse}), occupation/impulse bounds (Proposition~\ref{p:occupation}, Lemma~\ref{l:weight}), and secant/first-moment estimates (Lemmas~\ref{l:secant}--\ref{l:repeat}).
 \item \emph{Section~\ref{sec:probe} (Comparison with independent characteristics):} adaptive trajectory nets (Lemma~\ref{l:poly}), uniform concentration (Proposition~\ref{p:test}), improved exterior primitive (Proposition~\ref{p:bulk}), path kernels (Lemmas~\ref{l:separation}--\ref{l:path}), and short-path fans (Proposition~\ref{p:fan}).
 \item \emph{Section~\ref{sec:part2} (Selecting the interactions to measure):} complete proofs of the weighted-graph theorems (Theorems~\ref{thm:rank}--\ref{thm:extract}), double pruning and tail bounds (Lemmas~\ref{l:join}--\ref{l:tails}), binary-star stop~\eqref{eq:starstop}, cycle-span tests, and forest reduction (Proposition~\ref{p:reduce}).
 \item \emph{Section~\ref{sec:part3} (Response through the other particles):} dressed binary response (Lemma~\ref{l:dressed}), chronological walk expansions, exterior feedback (Proposition~\ref{p:outside}), and selected-path propagation (Proposition~\ref{p:diag}).
 \item \emph{Section~\ref{sec:pins} (Measurements at different times):} multi-time forest coordinates with $|\det D|\ge 1/2$ (Proposition~\ref{p:coordinates}), simultaneous deep-passage descents (Propositions~\ref{p:deep}--\ref{p:aggregate}), bridge restoration (Proposition~\ref{p:restore}), and tree-variable integration (Proposition~\ref{p:vol}).
 \item \emph{Section~\ref{sec:chords} (Volume gained from cycles):} collision-guarded Kepler predictor (Lemma~\ref{l:hardpredict}), tree-chord packing (Lemma~\ref{l:pack}), and power-law volume gains from cycles (Propositions~\ref{p:rough}--\ref{p:singlechord}).
 \item \emph{Section~\ref{sec:prob} (Probability of the first failures):} tree counting (Lemma~\ref{l:treesum}), initial control (Proposition~\ref{p:start}), and first-failure probability bounds for rank sums, single pairs, local tests, and rank-one/rank-two cycles (Propositions~\ref{p:plain}--\ref{p:cycles}).
 \item \emph{Section~\ref{sec:part4} (Removing the stops and estimating the laws):} strict parameter selection order, stop removal, and proof of Theorem~\ref{thm:main}(i)--(iii) (Propositions~\ref{p:rates}--\ref{p:extreme}).
\end{itemize}

\paragraph{Parameter selection order.}
To avoid any circularity, the global small exponents and large constants (all independent of $N$) are fixed in the following strict hierarchy (assembled explicitly in Section~\ref{s:combine}):
\begin{enumerate}[label=\textup{(\arabic*)}]
 \item Fixed field, support, and time bounds on $[0,T]$; coarse path-counting exponents $(\gamma_0,\beta_0,\alpha_0)$ and $M_0$; $d_0=10^{-5}$ and the global rank parameters $r_*,K_h,K_*,G,R$.
 \item Local-test and cycle exponents $\lambda,\lambda_*,\zeta$ (fixing $\rho_*,\sigma,\rho,a$) and rank-tilt exponent $\alpha$.
 \item Decreasing slow-edge scales $\nu_1>\cdots>\nu_{G+2}$, intervening cycle lists $(b_j,a_j,k_j)$, and thresholds $\tau_*,\eta_0,k_{\rm lim}$.
 \item Selection and probe exponents $\epsilon,\gamma,d_2$, fine strong-edge exponent $\beta=\gamma/2$ (fixing $K_0$), small-tree size $k_1$, excess exponents $\delta,\delta_*$, speed cutoff $c_f$, and binary-star exponent $b_*$.
 \item Graph penalty constants $B$ and $c$ (fixing $C_*=5+4/c^2$) and path-length bounds $C_{10},C_9$.
 \item Step multiplier, repeat exponent $C_{\rm rep}$, and enhancement exponent $C_f>2C_{\rm rep}+4$; then the binary-scale exponent $\kappa$ (fixing $\bk=N^\kappa$), followed by penetration exponents $d_f,d_g$ with $0<d_g<d_f/100$ and $C_f d_f<\kappa$.
 \item Penetration cutoff $C_\dagger$, factorial constant $C_8$, weight normalization $A_0$, external primitive constant $C_1$, and finally $N$ sufficiently large depending on all preceding choices.
\end{enumerate}
A glossary of notation, parameter-hierarchy tables, symbol disambiguation, and an index of principal estimates are collected in Appendix~\ref{app:notation}.

\clearpage

\section{The field and the binary scale}\label{sec:part1}

The smooth macroscopic field fixes a time window on which independent characteristics separate quantitatively, while applying the same field across a Newtonian binary perturbs its relative motion by a tidal force of order the separation. This section establishes five foundational ingredients used throughout the proof:
\begin{itemize}[leftmargin=1.8em,itemsep=0.15em]
 \item \emph{Smooth field bounds (Section~\ref{s:classical}):} self-contained local existence, uniqueness, continuation, symmetry of $\nabla_x E$, and the explicit $C^1$ window bound~\eqref{eq:fieldnorm} on $[0,T_0(f_0)]$.
 \item \emph{Initial pairs and the binary scale (Section~\ref{s:occupation}):} relative coordinates, the $O(1)$-period scale $S=N^{-1/3}$, slow initial pairs $\tinyset$, high-probability initial separations~\eqref{eq:startsep}, and asymptotic notation.
 \item \emph{Two-body comparison and work bootstrap (Section~\ref{s:ks}):} an $S$-scaled background-field comparison for $e\in\tinyset$ avoiding $r\le 2\bk^{-20}$ (Lemma~\ref{l:binaryvolume}), plus a unit-free relative work and virial bootstrap~\eqref{eq:work}--\eqref{eq:workgain}.
 \item \emph{Signed propagation through repeated orbits (Section~\ref{s:signed}):} integrable linearized propagator bounds across arbitrary pericentre returns via Kustaanheimo--Stiefel regularization (Proposition~\ref{p:binarytransfer}).
 \item \emph{Tube stability and finite cover (Section~\ref{s:binarycover}):} nonlinear stability under small integrated force primitives and a Borel cover of size $O(\bk^{60P_1+6})$ (Lemma~\ref{l:binarytube}).
\end{itemize}

\subsection{Field bounds}\label{s:classical}

For classical Vlasov--Poisson theory see~\cite{pfaff,knopf}, and for stability with bounded spatial density see~\cite{loeper,iacobelli}; we include the short-time argument below to make all constants explicit on~\eqref{eq:window}.

\begin{proposition}\label{p:classical}
For each probability density $f_0\in C_c^\infty(\R^6)$
there exists a smooth solution of the Vlasov--Poisson equation
on an initial interval of positive length, which is unique among
classical solutions with compact phase support on that interval.
Moreover, it can be continued past any finite endpoint up to which
its phase support remains bounded and
$\int\|\nabla_x E(t)\|_\infty\dd t$ remains finite.
The derivative $\nabla_x E$ is symmetric.
\end{proposition}

\begin{proof}
\emph{Step 1 (Field estimates and symmetry of $\nabla_x E$).}
Fix a compact phase box $\mathcal K\subset\overline B_{R_1}(0)\times\overline B_{V_1}(0)\subset\R^6$. For any $g\in C_c^\infty(\R^6)$ supported in $\mathcal K$, write $\rho[g](x)=\int_{\R^3} g(x,w)\dd w$ and
\begin{equation*}
 E[g](x) = -(K*\rho[g])(x) = -\int_{\R^3} K(y)\,\rho[g](x-y)\dd y.
\end{equation*}
Since $K\in L^1_{\rm loc}(\R^3)$, $|K(y)|=|y|^{-2}\le 1$ on $|y|\ge 1$, and $\rho[g]\in C_c^\infty(\R^3)$ is supported in $\overline B_{R_1}(0)$, differentiating under the integral sign moves every spatial multi-index $\partial_x^\alpha$ ($|\alpha|\le m$) onto $\rho[g]$. Splitting at $|y|=1$ and using $\int_{|y|<1}|K(y)|\dd y=\int_0^1 4\pi r^2\cdot r^{-2}\dd r=4\pi$ yields
\begin{align*}
 |\partial_x^\alpha E[g](x)|
 &\le \left(\int_{|y|<1}|K(y)|\dd y\right)\|\partial_x^\alpha\rho[g]\|_\infty
      + \int_{|y|\ge 1}|\partial_x^\alpha\rho[g](x-y)|\dd y \\
 &\le \big(4\pi + \tfrac{4\pi}{3}R_1^3\big)\|\partial_x^\alpha\rho[g]\|_\infty
  \le \tfrac{4\pi}{3}V_1^3\big(4\pi + \tfrac{4\pi}{3}R_1^3\big)\|\partial_x^\alpha g\|_\infty.
\end{align*}
Summing over $|\alpha|\le m$ gives, for every integer $m\ge 0$ and all $g,g_1,g_2$ supported in $\mathcal K$,
\begin{equation*}
 \|E[g]\|_{C^m_x}\le C_m(\mathcal K)\|g\|_{C^m_{x,v}},\qquad
 \|E[g_1]-E[g_2]\|_{C^m_x}\le C_m(\mathcal K)\|g_1-g_2\|_{C^m_{x,v}}.
\end{equation*}
To verify symmetry of $\nabla_x E[g]$, note that $K(y)=-\nabla_y(|y|^{-1})$ on $\R^3\setminus\{0\}$ and set $\phi_\epsilon(x):=\int_{\R^3}(|y|^2+\epsilon^2)^{-1/2}\rho[g](x-y)\dd y$ for $\epsilon>0$. Differentiating under the integral sign and integrating by parts in $y$ (using $\nabla_x\rho[g](x-y)=-\nabla_y\rho[g](x-y)$) gives
\begin{align*}
 \partial_{x_j}\phi_\epsilon(x)
 &= -\int_{\R^3}(|y|^2+\epsilon^2)^{-1/2}\partial_{y_j}\rho[g](x-y)\dd y
  = -\int_{\R^3}\frac{y_j}{(|y|^2+\epsilon^2)^{3/2}}\,\rho[g](x-y)\dd y,\\
 \partial_{x_k}\partial_{x_j}\phi_\epsilon(x)
 &= -\int_{\R^3}\frac{y_j}{(|y|^2+\epsilon^2)^{3/2}}\,\partial_{x_k}\rho[g](x-y)\dd y.
\end{align*}
Since $\phi_\epsilon\in C^\infty(\R^3)$, $\partial_{x_k}\partial_{x_j}\phi_\epsilon=\partial_{x_j}\partial_{x_k}\phi_\epsilon$. Because $|y_j|(|y|^2+\epsilon^2)^{-3/2}\le |K(y)|$ and $\partial_{x_k}\rho[g]\in C_c^\infty(\R^3)$, dominated convergence as $\epsilon\downarrow 0$ yields
\begin{equation*}
 \partial_{x_k}E_j[g](x)
 = -\int_{\R^3} K_j(y)\,\partial_{x_k}\rho[g](x-y)\dd y
 = \lim_{\epsilon\downarrow 0}\partial_{x_k}\partial_{x_j}\phi_\epsilon(x)
 = \partial_{x_j}E_k[g](x),
\end{equation*}
so $\nabla_x E[g]$ is symmetric.

\smallskip\noindent\emph{Step 2 (Picard iteration, $C^1$ bootstrap, convergence, and uniqueness).}
Let $\operatorname{supp}(f_0)\subset \overline B_{R_0}(0)\times\overline B_{V_0}(0)$ and define the one-unit enlarged compact phase box
\begin{equation*}
 \mathcal K_1 := \overline B_{R_0+1}(0)\times\overline B_{V_0+1}(0).
\end{equation*}
Let $C_0,C_1$ be the constants of Step~1 for $\mathcal K_1$, put $M_1:=2\|f_0\|_{C^1_{x,v}}$ and $E_1:=C_1 M_1$, and choose $t_1>0$ so small that
\begin{equation*}
 t_1 E_1 \le 1,\qquad t_1(V_0+1)\le 1,\qquad e^{(1+E_1)t_1}\le 2.
\end{equation*}
Start at $f^0(t,x,v):=f_0(x,v)$. Given $f^n\in C^\infty([0,t_1]\times\R^6)$ supported in $\mathcal K_1$, define $f^{n+1}$ by transporting $f_0$ along the smooth flow $(X^n,V^n)$ of $(v,E[f^n])$, i.e.\ as the unique smooth solution of
\begin{equation*}
 \partial_t f^{n+1}+v\cdot\nabla_x f^{n+1}+E[f^n]\cdot\nabla_v f^{n+1}=0,\qquad f^{n+1}(0)=f_0.
\end{equation*}
Along any forward characteristic $(X^n,V^n)$ starting in $\operatorname{supp}(f_0)$,
\begin{equation*}
 |V^n(t)-V^n(0)|\le \int_0^t\|E[f^n](s)\|_\infty\dd s,\qquad
 |X^n(t)-X^n(0)|\le \int_0^t |V^n(s)|\dd s,
\end{equation*}
while $\|f^{n+1}(t)\|_\infty=\|f_0\|_\infty$. Differentiating the transport equation in $(x,v)$ gives
\begin{align*}
 (\partial_t+v\cdot\nabla_x+E[f^n]\cdot\nabla_v)\nabla_x f^{n+1}
 &= -(\nabla_x E[f^n])^t\nabla_v f^{n+1},\\
 (\partial_t+v\cdot\nabla_x+E[f^n]\cdot\nabla_v)\nabla_v f^{n+1}
 &= -\nabla_x f^{n+1}.
\end{align*}
Hence, along each characteristic of $(v,E[f^n])$,
\begin{align*}
 \frac{\dd}{\dd t}\big(|\nabla_x f^{n+1}|^2+|\nabla_v f^{n+1}|^2\big)
 &= -2\,\nabla_x f^{n+1}\cdot\Big((\nabla_x E[f^n])^t\nabla_v f^{n+1}+\nabla_v f^{n+1}\Big)\\
 &\le 2\big(1+\|\nabla_x E[f^n]\|_\infty\big)|\nabla_x f^{n+1}|\,|\nabla_v f^{n+1}|\\
 &\le \big(1+\|\nabla_x E[f^n]\|_\infty\big)\big(|\nabla_x f^{n+1}|^2+|\nabla_v f^{n+1}|^2\big).
\end{align*}
Gr\"onwall's inequality on $|\nabla_{x,v}f^{n+1}|^2$ (followed by taking square roots and noting $\frac12\le 1$) gives
\begin{equation*}
 \|\nabla_{x,v}f^{n+1}(t)\|_\infty
 \le \|\nabla_{x,v}f_0\|_\infty
     \exp\!\left(\int_0^t\big(1+\|\nabla_x E[f^n](s)\|_\infty\big)\dd s\right).
\end{equation*}
Inductively, if $\operatorname{supp}(f^n(t))\subset\mathcal K_1$ and $\|f^n(t)\|_{C^1}\le M_1$ on $[0,t_1]$, then $\|E[f^n](t)\|_{C^1_x}\le E_1$, so $|V^n(t)|\le V_0+t_1 E_1\le V_0+1$, $|X^n(t)|\le R_0+t_1(V_0+1)\le R_0+1$ (giving $\operatorname{supp}(f^{n+1}(t))\subset\mathcal K_1$), and $\|f^{n+1}(t)\|_{C^1}\le 2\|f_0\|_{C^1}=M_1$.

Subtracting consecutive transport equations for $n\ge 1$ yields
\begin{equation*}
 \big(\partial_t+v\cdot\nabla_x+E[f^n]\cdot\nabla_v\big)(f^{n+1}-f^n)
 = -\big(E[f^n]-E[f^{n-1}]\big)\cdot\nabla_v f^n,
\end{equation*}
with $(f^{n+1}-f^n)(0)=0$. Integrating along the characteristics of $(v,E[f^n])$ and applying Step~1 with $m=0$ gives, with $C:=C_0 M_1$,
\begin{align*}
 \|f^{n+1}(t)-f^n(t)\|_\infty
 &\le C\int_0^t\|f^n(s)-f^{n-1}(s)\|_\infty\dd s \\
 &\le \frac{(Ct)^n}{n!}\sup_{s\in[0,t_1]}\|f^1(s)-f^0(s)\|_\infty.
\end{align*}
Summing over $n\ge 0$ shows that $(f^n)$ converges uniformly on $[0,t_1]\times\R^6$ to a continuous limit $f$ supported in $\mathcal K_1$. If $f,\tilde f$ are any two compactly supported classical solutions on an interval $[0,\tau]$ with the same initial datum $f_0$, both lie in a common compact box $\mathcal K$ on $[0,\tau]$ with $\tilde M_1:=\sup_{[0,\tau]}\|\nabla_v\tilde f\|_\infty<\infty$; subtracting their equations and integrating along the characteristics of $(v,E[f])$ gives
\begin{equation*}
 \|f(t)-\tilde f(t)\|_\infty \le C_0(\mathcal K)\tilde M_1\int_0^t\|f(s)-\tilde f(s)\|_\infty\dd s,
\end{equation*}
whence $f\equiv\tilde f$ on $[0,\tau]$ by Gr\"onwall's inequality.

\smallskip\noindent\emph{Step 3 (Higher-order derivative bounds, smoothness, and continuation).}
Fix an integer $m\ge 2$ and assume inductively that $\sup_{n\ge 0}\sup_{t\in[0,t_1]}\|f^n(t)\|_{C^{m-1}}\le M_{m-1}<\infty$. For any multi-index $\alpha=(\alpha_x,\alpha_v)\in\mathbb N_0^3\times\mathbb N_0^3$ with $|\alpha|\le m$, applying $\partial_{x,v}^\alpha$ to the transport equation for $f^{n+1}$ produces
\begin{align*}
 &\big(\partial_t+v\cdot\nabla_x+E[f^n]\cdot\nabla_v\big)\partial_{x,v}^\alpha f^{n+1}\\
 &\qquad = -\sum_{j=1}^3 \alpha_{v,j}\,\partial_{x_j}\partial_{x,v}^{\alpha-e_{v,j}}f^{n+1}
           -\sum_{\substack{0<\beta\le\alpha\\ \beta_v=0}}\binom{\alpha}{\beta}
            \big(\partial_x^\beta E[f^n]\big)\cdot\nabla_v\partial_{x,v}^{\alpha-\beta}f^{n+1}.
\end{align*}
Put $A_n(t):=\|f^n(t)\|_{C^m_{x,v}}$. On the right-hand side, the first sum has total order $|\alpha|\le m$ and norm at most $C_m A_{n+1}$. In the commutator sum, at most one factor can carry $m$ derivatives:
\begin{itemize}[leftmargin=1.6em,itemsep=0.1em]
 \item $|\beta|=1$: $\|\partial_x^\beta E[f^n]\|_\infty\le E_1$ and $|\nabla_v\partial_{x,v}^{\alpha-\beta}f^{n+1}|\le A_{n+1}$;
 \item $|\beta|=m$ (hence $\alpha-\beta=0$): $\|\partial_x^\beta E[f^n]\|_\infty\le C_m A_n$ and $|\nabla_v f^{n+1}|\le M_1$;
 \item $2\le|\beta|\le m-1$: both $|\beta|\le m-1$ and $1+|\alpha-\beta|\le m-1$, so Step~1 and the inductive $C^{m-1}$ bound bound the product by a constant $C_m$ independent of $n$.
\end{itemize}
Integrating along characteristics of $(v,E[f^n])$ and summing over $|\alpha|\le m$ yields
\begin{equation*}
 A_{n+1}(t)\le C_m + C_m\int_0^t\big(A_{n+1}(s)+A_n(s)\big)\dd s
\end{equation*}
for a constant $C_m$ independent of $n$. Defining the finite maximum $\overline A_k(t):=\max_{0\le n\le k}A_n(t)$ and noting $A_0(t)=\|f_0\|_{C^m}\le C_m$, taking the maximum over $0\le n\le k-1$ gives
\begin{equation*}
 \overline A_k(t)\le C_m + 2C_m\int_0^t \overline A_k(s)\dd s
 \;\Longrightarrow\;
 \overline A_k(t)\le C_m e^{2C_m t_1}
\end{equation*}
uniformly in $k\ge 0$ and $t\in[0,t_1]$. By induction on $m$, the iterates $(f^n)$ are uniformly bounded in $C([0,t_1];C^m(\R^6))$ for every $m\ge 0$. Standard interpolation $\|g\|_{C^k}\le C_k\|g\|_\infty^{1/2}\|g\|_{C^{2k}}^{1/2}$ then upgrades uniform convergence $f^n\to f$ to convergence in $C([0,t_1];C^k(\R^6))$ for every $k\ge 0$, whence $E[f^n]\to E[f]$ in $C([0,t_1];C^k(\R^3))$ for every $k\ge 0$. Passing to the limit in the PDE gives $\partial_t f = -v\cdot\nabla_x f-E[f]\cdot\nabla_v f\in C([0,t_1];C^\infty(\R^6))$, and differentiating repeatedly in $t$ shows $f\in C^\infty([0,t_1]\times\R^6)$.

Finally, suppose a smooth compactly supported solution exists on $[0,t_*)$ ($t_*<\infty$) with phase support inside a fixed compact set $\mathcal K_*$ and $I_*:=\int_0^{t_*}\|\nabla_x E(t)\|_\infty\dd t<\infty$. The characteristic gradient bound of Step~2 keeps
\begin{equation*}
 \sup_{t\in[0,t_*)}\|f(t)\|_{C^1}
 \le \|f_0\|_\infty + \|\nabla_{x,v}f_0\|_\infty e^{t_*+I_*} < \infty.
\end{equation*}
Applying Step~2 starting at any $t_0\in[0,t_*)$ yields a smooth solution on $[t_0,t_0+\delta]$ with a uniform lifespan $\delta>0$ depending only on $\mathcal K_*$ and $\sup_{[0,t_*)}\|f(t)\|_{C^1}$. Choosing $t_0>t_*-\delta/2$ and matching on $[t_0,t_*)$ by uniqueness continues the smooth solution past $t_*$.
\end{proof}

\begin{lemma}[Initial time bound]\label{l:window}
With the constants in \eqref{eq:window}, the classical solution
exists through $T_0(f_0)$. On that interval we have
$\|\nabla_x E(t)\|_\infty\le H$ in operator norm and
\begin{equation*}
 \int_0^{T_0(f_0)}t\|\nabla_x E(t)\|_\infty\dd t
 \le 1/128 .
\end{equation*}
\end{lemma}

\begin{proof}
\emph{Step 1 (Bootstrap assumptions and spatial density bounds).}
Let $[0,T_{\max})$ be the maximal existence interval of the smooth solution from Proposition~\ref{p:classical}, and let $T_*\in(0,\min(T_{\max},T_0)]$ be the supremum of times $t\le \min(T_{\max},T_0)$ such that for all $s\in[0,t]$,
\begin{equation*}
 \operatorname{supp}_v(f_s)\subset\overline B(0,V_0+1),\qquad
 \|\nabla_{x,v}f_s\|_\infty\le 2D.
\end{equation*}
Since $V_0<V_0+1$ and $D<2D$ at $s=0$, continuity guarantees $T_*>0$. Because the characteristic flow is volume-preserving, $\|f_s\|_\infty=F$ and $\iint f_s\dd x\dd v=1$. Integrating over the velocity ball $\{|v|\le V_0+1\}$ of volume $A=\frac{4\pi}{3}(V_0+1)^3$ gives, for every $s\in[0,T_*)$,
\begin{equation*}
 \|\rho_s\|_{L^1(\R^3)}=1,\qquad
 \|\rho_s\|_\infty\le AF,\qquad
 \|\nabla_x\rho_s\|_\infty\le 2AD.
\end{equation*}

\smallskip\noindent\emph{Step 2 (Splitting the field and its gradient at unit radius).}
Split $E(s,x)=-\int_{\R^3}K(y)\rho_s(x-y)\dd y$ into $\{|y|<1\}$ and $\{|y|\ge 1\}$. Using $\int_{|y|<1}|K(y)|\dd y=4\pi$ and $|K(y)|\le 1$ on $\{|y|\ge 1\}$,
\begin{align*}
 |E(s,x)|
 &\le \left(\int_{|y|<1}|K(y)|\dd y\right)\|\rho_s\|_\infty
      + \int_{|y|\ge 1}\rho_s(x-y)\dd y \\
 &\le 4\pi\|\rho_s\|_\infty + \|\rho_s\|_{L^1}
  \le 4\pi AF + 1 = M.
\end{align*}
For $\nabla_x E(s,x)$, differentiate $\rho_s$ inside $\{|y|<1\}$ and integrate by parts in $y$ on $\{|y|>1\}$, where $\nabla_x\rho_s(x-y)=-\nabla_y\rho_s(x-y)$ and the outward unit normal to $\{|y|>1\}$ on the sphere $\{|y|=1\}$ is $\nu=-y$:
\begin{align*}
 \partial_{x_k}E_j(s,x)
 &= -\int_{|y|<1}K_j(y)\,\partial_{x_k}\rho_s(x-y)\dd y
    +\int_{|y|>1}K_j(y)\,\partial_{y_k}\rho_s(x-y)\dd y \\
 &= -\int_{|y|<1}K_j(y)\,\partial_{x_k}\rho_s(x-y)\dd y
    -\int_{|y|=1}y_j y_k\,\rho_s(x-y)\dd S(y) \\
 &\quad -\int_{|y|>1}\big(\partial_{y_k}K_j(y)\big)\rho_s(x-y)\dd y.
\end{align*}
Estimate the operator norm of each $3\times 3$ matrix term:
\begin{itemize}[leftmargin=1.6em,itemsep=0.1em]
 \item \emph{Interior ($|y|<1$):} bounded by $\big(\int_{|y|<1}|K(y)|\dd y\big)\|\nabla_x\rho_s\|_\infty=4\pi\|\nabla_x\rho_s\|_\infty$.
 \item \emph{Boundary ($|y|=1$):} since $\|y\otimes y\|_{\rm op}=|y|^2=1$ and $|\mathbb S^2|=4\pi$, bounded by $4\pi\|\rho_s\|_\infty$.
 \item \emph{Exterior ($|y|>1$):} with $\hat y=y/|y|$, the matrix $\nabla K(y)=|y|^{-3}(\mathrm{Id}-3\hat y\otimes\hat y)$ has eigenvalues $|y|^{-3},|y|^{-3},-2|y|^{-3}$, so $\|\nabla K(y)\|_{\rm op}=2|y|^{-3}\le 2$, giving the bound $2\|\rho_s\|_{L^1}=2$.
\end{itemize}
Combining the three terms yields
\begin{equation*}
 \|E(s)\|_\infty\le M,\qquad
 \|\nabla_x E(s)\|_\infty
 \le 4\pi\|\nabla_x\rho_s\|_\infty + 4\pi\|\rho_s\|_\infty + 2
 \le 8\pi AD + 4\pi AF + 2 = H.
\end{equation*}

\smallskip\noindent\emph{Step 3 (Closing the bootstrap and continuation through $T_0$).}
By Step~2 and the characteristic estimates of Proposition~\ref{p:classical}, on $[0,T_*)$ the velocity support and phase gradient satisfy $|v|\le V_0+Ms$ and $\|\nabla_{x,v}f_s\|_\infty\le D e^{(1+H)s}$. Because $s\le T_0$ obeys $Ms\le \frac12$ and $(1+H)s\le \frac12\log 2$ by~\eqref{eq:window}, both bootstrap hypotheses improve strictly:
\begin{equation*}
 V_0+Ms \le V_0+\tfrac12 < V_0+1,\qquad
 D e^{(1+H)s} \le \sqrt{2}\,D < 2D.
\end{equation*}
Moreover, on $[0,T_*)$ the spatial support stays bounded by $R_0+(V_0+1)T_0$ and $\int_0^{T_*}\|\nabla_x E(s)\|_\infty\dd s\le H T_0<\infty$. Proposition~\ref{p:classical} therefore continues the solution past $T_*$; by continuity of the strict inequalities, $T_*$ cannot be strictly less than $T_0$. Thus the smooth solution exists through $T_0(f_0)$ with $\|\nabla_x E(t)\|_\infty\le H$, and $T_0\le(8\sqrt H)^{-1}$ gives
\begin{equation*}
 \int_0^{T_0(f_0)} t\|\nabla_x E(t)\|_\infty\dd t
 \le H\int_0^{T_0} t\dd t
 = \frac{H T_0^2}{2}
 \le \frac{H}{2}\cdot\frac{1}{64 H}
 = \frac{1}{128}. \qedhere
\end{equation*}
\end{proof}

We take $\bar T=T\le T_0(f_0)$ and extend $E$ by zero at negative times. Since $HT^2\le 1/64$,
\begin{equation}\label{eq:fieldnorm}
 D_0(t)=\|\nabla_x E(t)\|_\infty,\qquad
 \int_0^T(t+\bar T)D_0(t)\dd t
 \le H\int_0^T(t+T)\dd t = \frac{3}{2}HT^2 \le \frac{3}{128} \le 1/16\,.
\end{equation}
All spatial derivatives used below, including third derivatives (used in Lemma~\ref{l:binarytube}), and the first time derivatives of $E,\nabla_x E$ on the positive side $[0,T]$ are uniformly bounded on the full interval by Proposition~\ref{p:classical} and Lemma~\ref{l:window}.

\subsection{Initial pairs}\label{s:occupation}

We use the term \emph{prefix} for a closed interval $[0,s]$, $0\le s\le T$, on which~\eqref{eq:physical} is regular. Put $L=\log N$, $N\ge 3$. For an edge $e=ij$ of the complete graph of particle labels, write (adding the subscript $e$ when needed)
\begin{equation}\label{eq:q}
 y=X_i-X_j,\quad v=V_i-V_j,\quad r=|y|,\quad
 q=\min\big(1,\,r+|v|+(Nr)^{-1/2}\big),\quad Q_e=q_e^0=q(0)\,.
\end{equation}
Note that by AM--GM, $r+(Nr)^{-1/2}=r+\frac12(Nr)^{-1/2}+\frac12(Nr)^{-1/2}\ge 3\cdot 4^{-1/3}N^{-1/3}>N^{-1/3}$, so $q\ge N^{-1/3}$ everywhere. With $F_{ik}=-K(X_i-X_k)/N$ and $F_{\rm ext}=\sum_{k\ne i,j}(F_{ik}-F_{jk})$, subtracting the equations of motion for $i$ and $j$ (using $K(-y)=-K(y)$) gives
\begin{equation*}
 y'=v,\qquad v'=-\frac{2}{N}K(y)+F_{\rm ext},\qquad
 \left(\frac{V_i+V_j}{2}\right)'=\frac12\sum_{k\ne i,j}(F_{ik}+F_{jk}),
\end{equation*}
so the mutual force drops out of the centre velocity equation. Taking dot and cross products with $v$ and $y$ (using $v\cdot K(y)=y'\cdot y/r^3=r'/r^2=-(1/r)'$ and $y\times K(y)=0$) yields the relative work and torque identities
\begin{equation}\label{eq:torque}
 \frac{\dd}{\dd t}\left(\frac{|v|^2}2-\frac2{Nr}\right)=v\cdot F_{\rm ext},
 \qquad (y\times v)'=y\times F_{\rm ext}\,.
\end{equation}

Bounding all relative forces in absolute value is too expensive for tight pairs. On a circular Keplerian binary of radius $p$ in relative coordinates ($v'=-2K(y)/N$), balancing centripetal and gravitational accelerations gives $|v|^2/p=2/(Np^2)$, hence orbital speed $\sqrt{2/(Np)}$ and angular frequency $\sqrt{2/(Np^3)}$. The absolute impulse on one member over time $T$ is $T/(Np^2)$, whereas its velocity change on any subinterval is at most $\sqrt{2/(Np)}$. At $p=N^{-1}$ one would need at least $TN$ intervals of length $p$ to cover the visit to this radius.

The scale where an orbital period becomes of order one is $S=N^{-1/3}$ (so $NS^3=1$). Choose a positive constant $\kappa$ sufficiently small as specified in Section~\ref{s:combine} and write $\bk=N^\kappa$. We call the following pairs \emph{slow at the binary scale}, or simply \emph{binaries}, in this proof:
\begin{equation}\label{eq:binary}
 \tinyset=\{e:Q_e\le S\bk\}\,.
\end{equation}
This terminology specifies initial data only; in particular it includes either sign of relative energy. The wider family used for phase measurements will be defined separately. The part of the sample used in the proof has
\begin{equation}\label{eq:startsep}
 r_e(0)>1/N\quad\text{for all }e,\qquad
 N r_e(0)Q_e^2>\bk^{1/2}\quad(e\notin\tinyset)\,.
\end{equation}
Let us bound the failure probability of~\eqref{eq:startsep} explicitly:
\begin{itemize}[leftmargin=1.6em,itemsep=0.2em]
 \item \emph{First exclusion:} Conditioning on $(X_i(0),V_i(0))$, the spatial marginal $\rho_0(x)=\int f_0(x,v)\dd v$ is bounded, so each pair satisfies
 \begin{equation*}
  \pr\big(r_e(0)\le 1/N\big)
  = \iint_{|x-x'|\le 1/N}\rho_0(x)\rho_0(x')\dd x\dd x'
  \le \|\rho_0\|_\infty\cdot\tfrac{4\pi}{3}N^{-3}
  \le C N^{-3}.
 \end{equation*}
 Summing over all $\binom{N}{2}\le N^2/2$ pairs gives probability at most $C N^{-1}$.
 \item \emph{Second exclusion:} Suppose $e\notin\tinyset$ (so $Q_e>S\bk$) violates $N r_e(0)Q_e^2>\bk^{1/2}$. Using $NS^2=S^{-1}$,
 \begin{equation*}
  r_e(0)\le \frac{\bk^{1/2}}{N Q_e^2} < \frac{\bk^{1/2}}{N S^2\bk^2} = S\bk^{-3/2},
  \qquad
  Q_e\le \bk^{1/4}\big(N r_e(0)\big)^{-1/2}.
 \end{equation*}
 Moreover $|v_e(0)|\le C_v\min\big\{1,\,\bk^{1/4}(N r_e(0))^{-1/2}\big\}$ with $C_v=\max(1,2V_0)$: if $Q_e<1$ this follows from $|v_e(0)|\le Q_e$, while if $Q_e=1$ compact support of $f_0$ gives $|v_e(0)|\le 2V_0=2V_0 Q_e$. Conditioning on the first phase $(X_i(0),V_i(0))$, integrating the second phase against $\|f_0\|_\infty=F$ over the spatial shell $r\le S\bk^{-3/2}$ and velocity ball of volume $O\big(\min\{1,\bk^{3/4}(Nr)^{-3/2}\}\big)$, and summing over all $\binom{N}{2}$ pairs yields failure probability at most
 \begin{align*}
  C N^2\int_0^{S\bk^{-3/2}} r^2\min\!\big\{1,\,\bk^{3/4}(Nr)^{-3/2}\big\}\dd r
  &\le C N^2 \bk^{3/4} N^{-3/2}\int_0^{S\bk^{-3/2}} r^{1/2}\dd r \\
  &= \tfrac{2}{3} C N^{1/2}\bk^{3/4}\big(S\bk^{-3/2}\big)^{3/2}
  = \tfrac{2}{3} C\bk^{-3/2},
 \end{align*}
 since $N^{1/2}S^{3/2}=(NS^3)^{1/2}=1$.
\end{itemize}
This estimate uses independence at time zero only and does not propagate by independence.

\paragraph{Asymptotic notation.}
Use $a\lesssim b$ for $a\le Cb$, $a\preceq b$ for $a\le CL^C b$, and $a\pk b$ for $a\le CL^C\bk^C b$. A two-sided bound of the first or third kind is written $a\asymp b$ or $a\ak b$, respectively. Constants may depend on the field, the support, $T$, and fixed parameters. The powers of $\bk$ in this notation are bounded independently of $\kappa$ and of the smaller exponents chosen after it. We use $\pk$ only for a bounded number of factors, or give a separate bound on their product. In particular, the notation never absorbs a power of $\bk$ per edge of a tree of unbounded size.

\subsection{A comparison for slow pairs}\label{s:ks}

\subsubsection{Scaled two-body comparison and avoidance of deep radius}

For each $e\in\tinyset$, start a comparison from the two actual initial phases, retaining their mutual attraction and using $E$ for the other accelerations. For the binary comparisons in this subsection and Sections~\ref{s:signed}--\ref{s:binarycover}, $y,v,r$ denote the relative variables \emph{divided by} $S$,
\begin{equation*}
 y=(X_i^{\rm cmp}-X_j^{\rm cmp})/S,\qquad
 v=(V_i^{\rm cmp}-V_j^{\rm cmp})/S,\qquad r=|y|,
\end{equation*}
while the centre position $c=(X_i^{\rm cmp}+X_j^{\rm cmp})/2$ and mean velocity $a=(V_i^{\rm cmp}+V_j^{\rm cmp})/2$ remain in physical units. Write
\begin{align*}
 F(t,y,c)&=S^{-1}\big(E(t,c+Sy/2)-E(t,c-Sy/2)\big)
          =\int_{-1/2}^{1/2}\nabla_x E(t,c+\theta Sy)\,y\,\dd\theta,\\
 J(t,y,c)&=\tfrac12\big(E(t,c+Sy/2)+E(t,c-Sy/2)\big)\,.
\end{align*}
By Lemma~\ref{l:window} and the smoothness of $E$ on $[0,T]$, this integral representation immediately gives
\begin{equation*}
 |F|\le H r,\qquad \|F_y\|\le H,\qquad |F_t|+\|F_c\|\le C r.
\end{equation*}
Since $NS^3=1$, the scaled mutual acceleration is $S^{-1}\cdot(-2/N)K(Sy)=-2K(y)$, so the comparison solves
\begin{equation}\label{eq:smoothpair}
 c'=a,\qquad a'=J,\qquad y'=v,\qquad v'=-2K(y)+F\,.
\end{equation}
Let $h=|v|^2/2-2/r$ be the scaled relative energy. Differentiating $h$ and $y\cdot v$ along~\eqref{eq:smoothpair} yields the work and virial identities
\begin{equation}\label{eq:ksenergy}
 h'=v\cdot F,\qquad (y\cdot v)'=|v|^2-\frac{2}{r}+y\cdot F=2h+\frac{2}{r}+y\cdot F\,.
\end{equation}

\begin{lemma}\label{l:binaryvolume}
Except on a set of probability at most $C\bk^{-18}$, all the comparisons from $\tinyset$ exist through $T$, with $r>2\bk^{-20}$, $|h|+r^2\le C\bk^2$ and bounded centre phases.
\end{lemma}

\begin{proof}
\emph{Step 1 (A priori energy and radius envelope).}
Because $|J|\le\|E\|_\infty\le M$ and initial phases are compactly supported, $|a(t)|\le V_0+MT$ and $|c(t)|\le R_0+(V_0+MT)T$ stay uniformly bounded on any existence interval in $[0,T]$. For the relative variables, $|v|^2=2h+4/r\ge 0$ gives
\begin{align*}
 r|v|
 = r\sqrt{2h+\frac{4}{r}}
 &\le \sqrt{2}\,r\sqrt{|h|} + 2\sqrt{r} \\
 &\le \frac{1}{\sqrt{2}}\big(r^2+|h|\big) + (1+r)
  \le \frac{1}{\sqrt{2}}\big(r^2+|h|\big) + \Big(\frac{3}{2}+\frac{r^2}{2}\Big)
  \le 4\big(1+r^2+|h|\big).
\end{align*}
Since $|h'|=|v\cdot F|\le Hr|v|$ and $|(r^2)'|=2|y\cdot v|\le 2r|v|$, we obtain the differential inequality
\begin{equation*}
 |h'|+|(r^2)'|\le (H+2)r|v|\le 4(H+2)\big(1+r^2+|h|\big).
\end{equation*}
For $e\in\tinyset$, using $(NSr)^{-1/2}=Sr^{-1/2}$ in~\eqref{eq:binary} gives
\begin{equation*}
 S\big(r(0)+|v(0)|+r(0)^{-1/2}\big)=Q_e\le S\bk
 \;\Longrightarrow\;
 r(0)+|v(0)|+r(0)^{-1/2}\le \bk.
\end{equation*}
In particular $r(0)\ge\bk^{-2}$, $r(0)^2\le\bk^2$, and $|h(0)|\le\frac12|v(0)|^2+2/r(0)\le\frac52\bk^2$. Put $R:=2\bk^{-20}$ and let $\tau_R:=\inf\{t\in[0,T]:r(t)\le R\}$ (with $\tau_R=\infty$ if no hit occurs). Applying Gr\"onwall's inequality to $1+r^2+|h|$ on $[0,T\wedge\tau_R)$ gives
\begin{equation*}
 1+r(t)^2+|h(t)|\le \big(1+\tfrac72\bk^2\big)e^{4(H+2)T}\le C\bk^2\qquad (0\le t<T\wedge\tau_R),
\end{equation*}
which also bounds $|v|\le\sqrt{2C\bk^2+4/R}$ on $\{r\ge R\}$ and prevents any earlier breakdown before reaching $r=R$.

\smallskip\noindent\emph{Step 2 (Last-traverse time, spherical velocity shell, and Fubini).}
Fix a pair $e=ij$. On the event $\{e\in\tinyset,\ \tau_R\le T\}$, since $r(0)\ge\bk^{-2}>4\bk^{-20}=2R$ and $r(\tau_R)=R$, continuity supplies a last inward traversal $[t_1,\tau_R]\subset[0,\tau_R]$ with $r(t_1)=2R$, $r(\tau_R)=R$, and $R<r(t)<2R$ on $(t_1,\tau_R)$. On this annulus, $|h|\le C\bk^2\ll R^{-1}$ gives
\begin{equation*}
 |r'(t)|\le |v(t)|=\sqrt{2h(t)+\frac{4}{r(t)}}\le \sqrt{2C\bk^2+\frac{4}{R}}\le C_0 R^{-1/2},
\end{equation*}
so integrating $R=r(t_1)-r(\tau_R)\le C_0 R^{-1/2}(\tau_R-t_1)$ yields a residence time of at least $\tau_R-t_1\ge c_1 R^{3/2}$ (with $c_1=C_0^{-1}$).

On the open surviving domain $\{r>R\}$,~\eqref{eq:smoothpair} is smooth, divergence-free in physical phase space, and unique in both time directions, hence preserves physical phase volume. Since $X_i=c+\frac12 Sy$, $X_j=c-\frac12 Sy$ (and likewise for $V_i,V_j$), the Jacobian is $S^6$, so the preserved volume element is $S^6\dd c\dd a\dd y\dd v$. At every fixed $t\in[0,T]$, the pushforward of $f_0^{\otimes 2}\ind_{\{e\in\tinyset,\,t<\tau_R\}}$ therefore has density at most $F^2$ with respect to $S^6\dd c\dd a\dd y\dd v$ on the accessible set
\begin{equation*}
 \mathcal A_R := \Big\{(c,a,y,v): |c|+|a|\le C_c,\ R\le |y|\le 2R,\ \Big||v|^2-\frac{4}{|y|}\Big|\le 2C\bk^2\Big\}.
\end{equation*}
For any fixed $y$ with $r=|y|\in[R,2R]$, put $v_\pm:=\sqrt{4/r\pm 2C\bk^2}$ (noting $4/r\ge 2/R=\bk^{20}\gg 2C\bk^2$). The three-dimensional volume of the spherical velocity shell $\{v_- \le |v| \le v_+\}$ is
\begin{align*}
 \frac{4\pi}{3}\big(v_+^3-v_-^3\big)
 &= \frac{4\pi}{3}\big(v_+^2-v_-^2\big)\,\frac{v_+^2+v_+v_-+v_-^2}{v_++v_-} \\
 &\le C\big(4C\bk^2\big)\cdot r^{-1/2}
  \le C\bk^2 R^{-1/2}.
\end{align*}
Integrating over bounded $(c,a)$ (volume $O(1)$) and over the spatial annulus $R\le |y|\le 2R$ (volume $\frac{28\pi}{3}R^3$) gives, for every $t\in[0,T]$,
\begin{equation*}
 \pr\big(e\in\tinyset,\ t<\tau_R,\ R\le r(t)\le 2R\big)
 \le F^2 S^6\operatorname{Vol}(\mathcal A_R)
 \le C S^6\cdot R^3\cdot \bk^2 R^{-1/2}
 = C S^6\bk^2 R^{5/2}.
\end{equation*}
Since $\int_0^T\ind_{\{t<\tau_R,\,R\le r(t)\le 2R\}}\dd t\ge c_1 R^{3/2}\ind_{\{\tau_R\le T\}}$ on $\{e\in\tinyset\}$, taking expectations and applying Fubini's theorem yields
\begin{equation*}
 c_1 R^{3/2}\,\pr\big(e\in\tinyset,\ \text{hit by }T\big)
 \le \int_0^T \pr\big(e\in\tinyset,\ t<\tau_R,\ R\le r(t)\le 2R\big)\dd t
 \le C T S^6\bk^2 R^{5/2}.
\end{equation*}
Dividing by $c_1 R^{3/2}$, summing over all $\binom{N}{2}\le N^2/2$ pairs, and using $N^2 S^6=(NS^3)^2=1$ gives total failure probability at most
\begin{equation*}
 C N^2 S^6\bk^2 R = C\bk^2\cdot 2\bk^{-20} = C'\bk^{-18}.
\end{equation*}
This argument counts only the first traverse into $[R,2R]$, regardless of the number of prior orbits.
\end{proof}

\subsubsection{A work estimate in either system of units}

For later use (both in scaled units in Section~\ref{s:signed} and in physical units in Section~\ref{s:fast}), consider a separation $y$ on a prefix $[0,s]\subseteq[0,T]$, with $r=|y|>0$ and force coefficient $m>0$, satisfying
\begin{equation*}
 y'=u+g,\qquad u'=-2mK(y)+F,\qquad |F|\le Hr,\qquad
 \mathcal H=|u|^2/2-2m/r.
\end{equation*}
Since $(1/r)'=-r'/r^2=-(u+g)\cdot K(y)$ and $y\times K(y)=0$, direct differentiation gives the work and torque identities
\begin{equation}\label{eq:work}
 \mathcal H'=u\cdot F+2m g\cdot K(y),\qquad
 (y\times u)'=g\times u+y\times F.
\end{equation}
Assume that $a=\sqrt{2\mathcal H(0)}>0$ and
\begin{equation}\label{eq:worktest}
 r(0)\le3.1\,T a,\quad \frac{m}{T a^3}\le10^{-6},\quad
 \sup|g|\le a/100,\quad
 2\sup|g|\int m r^{-2}\dd t\le a^2/100.
\end{equation}
Then throughout the prefix,
\begin{equation}\label{eq:workgain}
 r\le5Ta,\qquad |\mathcal H-\mathcal H(0)|\le a^2/6,\qquad
 2\mathcal H+y\cdot F\ge a^2/4.
\end{equation}
To prove~\eqref{eq:workgain}, bootstrap the first two inequalities, which hold strictly at $t=0$ ($r(0)\le 3.1Ta<5Ta$ and $|\mathcal H(0)-\mathcal H(0)|=0<a^2/6$). Suppose they hold on $[0,s']\subseteq[0,s]$, so $\mathcal H\le \mathcal H(0)+\frac16 a^2=\frac23 a^2$ on $[0,s']$:
\begin{itemize}[leftmargin=1.6em,itemsep=0.2em]
 \item \emph{Strict improvement of $r\le 5Ta$:} Whenever $r(t)\ge Ta$, using $m/(Ta^3)\le 10^{-6}$ and $\sup|g|\le a/100$,
 \begin{align*}
  |u(t)| &= \sqrt{2\mathcal H(t)+\frac{4m}{r(t)}}
          \le a\sqrt{\frac{4}{3}+\frac{4m}{Ta^3}}
          \le a\sqrt{\frac{4}{3}+4\cdot 10^{-6}} < 1.16\,a,\\
  |r'(t)| &\le |y'(t)| \le |u(t)|+|g(t)| < 1.16\,a + 0.01\,a < 1.18\,a.
 \end{align*}
 For any $t\in[0,s']$ with $r(t)>Ta$, let $t_0\in[0,t]$ be the last crossing $r(t_0)=Ta$ (or $t_0=0$ if $r>Ta$ on $[0,t]$, where $r(0)\le 3.1Ta$). Integrating $|r'|<1.18\,a$ over $[t_0,t]$ gives
 \begin{equation*}
  r(t)\le \max(Ta,\,3.1Ta)+1.18\,a(t-t_0) \le (3.1+1.18)Ta = 4.28\,Ta < 5Ta.
 \end{equation*}
 \item \emph{Strict improvement of $|\mathcal H-\mathcal H(0)|\le a^2/6$:} Since $r\le 5Ta$, $\mathcal H\le\frac23 a^2$, and $\sqrt{mTa}\le 10^{-3}Ta^2$ (by~\eqref{eq:worktest}),
 \begin{align*}
  r|u| = r\sqrt{2\mathcal H+\frac{4m}{r}}
  &\le r\sqrt{\frac{4}{3}a^2}+2\sqrt{mr}
   \le 5Ta^2\sqrt{4/3}+2\sqrt{5mTa} \\
  &\le \big(5\sqrt{4/3}+2\sqrt{5}\cdot 10^{-3}\big)Ta^2 < 6Ta^2,
 \end{align*}
 since $5\sqrt{4/3}<5.774$ and $2\sqrt{5}\cdot 10^{-3}<0.005$. Integrating~\eqref{eq:work} with $|F|\le Hr$, $|K(y)|=r^{-2}$, $HT^2\le 1/64$, and~\eqref{eq:worktest} therefore gives
 \begin{align*}
  |\mathcal H(t)-\mathcal H(0)|
  &\le \int_0^t H r|u|\dd\tau + 2\sup|g|\int_0^t m r^{-2}\dd\tau \\
  &\le \big(6HT^2+\tfrac{1}{100}\big)a^2
   \le \big(\tfrac{6}{64}+\tfrac{1}{100}\big)a^2
   = \frac{83}{800}a^2 < \frac{a^2}{6}.
 \end{align*}
\end{itemize}
By continuity, both bounds hold on the entire prefix $[0,s]$. Finally, $\mathcal H\ge\frac12 a^2-\frac16 a^2=\frac13 a^2$, $|y\cdot F|\le H r^2\le 25HT^2 a^2$, and $HT^2\le 1/64$ yield
\begin{equation*}
 2\mathcal H+y\cdot F
 \ge \left(\frac{2}{3}-25HT^2\right)a^2
 \ge \left(\frac{2}{3}-\frac{25}{64}\right)a^2
 = \frac{53}{192}a^2 > \frac{a^2}{4},
\end{equation*}
completing the proof of~\eqref{eq:workgain}.

\subsection{Signed propagation through repeated orbits}\label{s:signed}

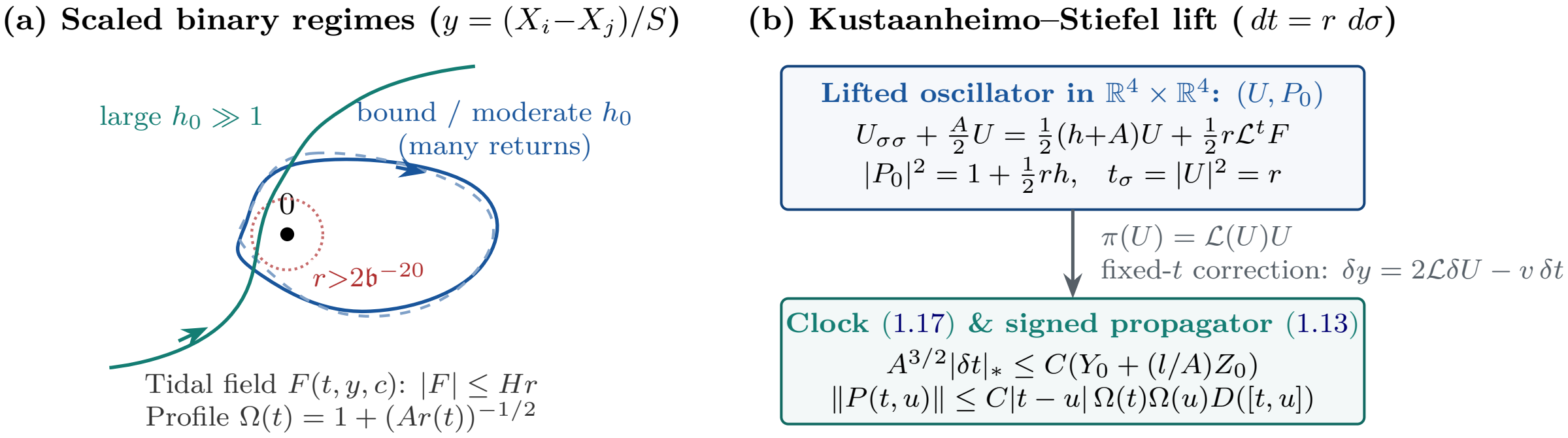
\begin{figure}[htbp]
\centering
\begin{tikzpicture}[>=Stealth, font=\footnotesize]
% Left panel: Physical scaled orbit (bound binary vs fast hyperbolic)
\begin{scope}[xshift=0cm]
  \node[font=\footnotesize\bfseries] at (0,2.35) {(a) Scaled binary regimes ($y=(X_i{-}X_j)/S$)};
  \fill[black] (-0.55,0.2) circle (2.0pt) node[above=2pt] {$0$};
  % Guard circle r = 2 b^{-20}
  \draw[figred!70, densely dotted, line width=0.8pt] (-0.55,0.2) circle (0.36);
  \node[figred, font=\scriptsize, fill=white, fill opacity=0.88, text opacity=1, inner sep=1pt] at (0.28,-0.22) {$r{>}2\bk^{-20}$};
  % Precessing bound elliptic orbit (many revolutions)
  \draw[figblue, line width=1.0pt]
    plot[smooth cycle, tension=0.75] coordinates {(-0.98,0.28) (-0.42,0.92) (1.28,0.72) (1.42,-0.12) (0.25,-0.58) (-0.86,-0.18)};
  \draw[figblue!55, dashed, line width=0.8pt]
    plot[smooth cycle, tension=0.75] coordinates {(-0.94,0.42) (-0.28,1.02) (1.36,0.58) (1.26,-0.28) (0.12,-0.62) (-0.88,-0.04)};
  \draw[->, figblue, line width=1.0pt] (0.55,0.88) -- (0.85,0.82);
  \node[figblue, font=\scriptsize, align=center] at (1.55,1.25) {bound / moderate $h_0$\\(many returns)};
  % High-energy hyperbolic branch
  \draw[figteal, line width=1.0pt]
    plot[smooth, tension=0.85] coordinates {(-2.35,-1.15) (-1.15,-0.65) (-0.65,0.68) (0.15,1.55) (1.35,1.90)};
  \draw[->, figteal, line width=1.0pt] (-1.65,-0.88) -- (-1.35,-0.74);
  \node[figteal, font=\scriptsize] at (-1.62,1.38) {large $h_0\gg 1$};
  \node[font=\scriptsize, align=center, text=black!80] at (0,-1.50) {Tidal field $F(t,y,c)$: $|F|\le Hr$\\Profile $\Omega(t)=1+(Ar(t))^{-1/2}$};
\end{scope}

% Right panel: Kustaanheimo-Stiefel quadratic lift
\begin{scope}[xshift=7.4cm]
  \node[font=\footnotesize\bfseries] at (0,2.35) {(b) Kustaanheimo--Stiefel lift ($\dd t = r\,\dd\sigma$)};
  % Lifted phase circle/oscillator box
  \draw[draw=figblue!80!black, fill=figblue!4, rounded corners=2pt, line width=0.75pt]
    (-2.95,0.45) rectangle (2.95,1.90);
  \node[font=\scriptsize\bfseries, figblue] at (0,1.62) {Lifted oscillator in $\R^4\times\R^4$: $(U,P_0)$};
  \node[font=\scriptsize, align=center] at (0,1.00)
    {$U_{\sigma\sigma}+\tfrac{A}{2}U = \tfrac{1}{2}(h{+}A)U + \tfrac{1}{2}r\mathcal L^t F$\\
     $|P_0|^2=1+\tfrac12 r h$,\quad $t_\sigma = |U|^2 = r$};

  % Projection arrow down
  \draw[->, line width=0.95pt, figgray!90!black] (0,0.45) -- node[right=4pt, font=\scriptsize, align=left] {$\pi(U)=\mathcal L(U)U$\\fixed-$t$ correction: $\delta y = 2\mathcal L\delta U - v\,\delta t$} (0,-0.45);

  % Output bound box
  \draw[draw=figteal!85!black, fill=figteal!5, rounded corners=2pt, line width=0.75pt]
    (-2.95,-1.72) rectangle (2.95,-0.45);
  \node[font=\scriptsize\bfseries, figteal] at (0,-0.72) {Clock \eqref{eq:clock} \& signed propagator \eqref{eq:binarykernel}};
  \node[font=\scriptsize, align=center] at (0,-1.28)
    {$A^{3/2}|\delta t|_*\le C(Y_0+(l/A)Z_0)$\\
     $\|P(t,u)\|\le C|t-u|\,\Omega(t)\Omega(u)D([t,u])$};
\end{scope}
\end{tikzpicture}
\caption{Control of slow binaries in Section~\ref{sec:part1}. (a) In $S$-scaled relative coordinates, surviving comparisons avoid $r\le 2\bk^{-20}$ (Lemma~\ref{l:binaryvolume}) and split into a single-passage high-energy regime ($h_0\gg 1$) and a bound/moderate regime where many orbits can occur. (b) In the bound/moderate regime, the Kustaanheimo--Stiefel lift $\pi:\R^4\to\R^3$ with lifted time $\dd\sigma=\dd t/r$ converts the singular Kepler flow into a regular harmonic oscillator of frequency $\sqrt{A/2}$, yielding the integrable signed propagator bound~\eqref{eq:binarykernel} without accumulating powers of $\bk$ across returns.}
\label{fig:binary_ks}
\end{figure}

We need more than a bare $\bk^C$ bound on the derivative of the binary flow: if a $\bk^C$ factor were incurred afresh between successive external perturbations, the chronological series of Section~\ref{sec:part3} would fail to converge uniformly. For each surviving comparison of Lemma~\ref{l:binaryvolume}, let $P(t,u)$ be the $3\times 3$ matrix mapping a velocity impulse at time $u$ (with zero initial position perturbation) to the position at time $t$ in the linearized relative equation
\begin{equation}\label{eq:relvar}
 d''=\big(-2DK(y)+F_y(t,y,c(t))\big)d\,,
\end{equation}
in either direction of time, with the centre path $c(t)$ prescribed (Figure~\ref{fig:binary_ks}).

\begin{proposition}\label{p:binarytransfer}
There exist a profile $\Omega\ge1$ and factors $D(I)\ge1$ on subintervals of $[0,T]$, determined by the comparison, such that
\begin{align}
 \int_0^T\Omega^2\dd t&\le C,\qquad \sup\Omega\le\bk^C,\qquad
 \prod_{I\in\mathcal I} D(I)\le\bk^C,\label{eq:omega}\\
 \|P(t,u)\|&\le C|t-u|\,\Omega(t)\Omega(u) D([t,u])\,.\label{eq:binarykernel}
\end{align}
Here $\mathcal I$ is any finite family with disjoint interiors, intervals are unoriented, and $D=1$ or $\Omega=1$ identically. The full phase transfer on every subinterval has norm at most $\bk^C$. These bounds hold also for the direct sum with a free centre and after adding a uniformly bounded matrix acting on positions in the acceleration equations.
\end{proposition}

\begin{proof}
\emph{Step 1 (Separation of regimes).}
Write $r_0=r(0)$ and $h_0=h(0)$. We distinguish three exhaustive cases:

\begin{enumerate}[label=\emph{Case 1\alph*:},leftmargin=4.8em,itemsep=0.35em]
\item \emph{Well-separated data ($r_0\ge 1$ and $r_0\ge 3T|v(0)|$).}
Until first exit of $r(t)$ from $[r_0/2,2r_0]$, the acceleration in~\eqref{eq:smoothpair} obeys
\begin{equation*}
 |v'(t)|\le \frac{2}{r^2}+Hr \le \frac{8}{r_0^2}+2Hr_0 \le 8+2Hr_0.
\end{equation*}
Integrating twice from $t=0$ and using $T|v(0)|\le r_0/3$, $r_0\ge 1$, $T<0.089$, and $HT^2\le 1/64$ bounds the displacement by
\begin{equation*}
 |y(t)-y(0)|
 \le T|v(0)|+\tfrac12 T^2(8+2Hr_0)
 \le \frac{r_0}{3}+4T^2+HT^2 r_0
 < \frac{r_0}{2},
\end{equation*}
since $4T^2<0.032$ and $HT^2<0.016$. Thus $r(t)\ge r_0/2\ge 1/2$ throughout $[0,T]$, so the coefficient matrix in~\eqref{eq:relvar} has operator norm at most $4r^{-3}+H\le 32+H$. Standard Gr\"onwall gives~\eqref{eq:omega}--\eqref{eq:binarykernel} and an $O(1)$ full phase transfer with $\Omega\equiv 1$ and $D\equiv 1$.

\item \emph{High positive energy (outside Case~1a, with $h_0\ge h_*(T)$ sufficiently large).}
Put $a=\sqrt{2h_0}$. Outside Case~1a, either $r_0<1\le 3.1Ta$ (for $h_*(T)$ large), or $r_0\ge 1$ and $r_0<3T|v(0)|=3T\sqrt{a^2+4/r_0}\le 3T\sqrt{a^2+4}\le 3.1Ta$. Also $1/(Ta^3)\le 10^{-6}$ for $h_0\ge h_*(T)$. Hence~\eqref{eq:worktest} holds with $m=1$ and $g=0$, so~\eqref{eq:ksenergy} and~\eqref{eq:workgain} yield
\begin{equation*}
 (r^2)'' = 2(y\cdot v)' = 4h+\frac{4}{r}+2y\cdot F
 = 2(2h+y\cdot F)+\frac{4}{r}
 \ge \frac{a^2}{2}+\frac{4}{r} = h_0+\frac{4}{r}.
\end{equation*}
Let $\tau\in[0,T]$ minimize $r$ on $[0,T]$ and put $p=r(\tau)>2\bk^{-20}$. Strict convexity of $r^2$ gives $(r^2)'(\tau)(t-\tau)\ge 0$ for all $t\in[0,T]$ (including at a boundary minimum) and shows that $r$ increases strictly away from $\tau$ in each direction. For every $w$ between $\tau$ and $t$, we have $r(w)\le r(t)$, so integrating $(r^2)''(w)\ge h_0+4/r(t)$ twice from $\tau$ to $t$ gives
\begin{equation*}
 r(t)^2-p^2 \ge \frac{1}{2}\left(h_0+\frac{4}{r(t)}\right)(t-\tau)^2
 \;\Longrightarrow\;
 r(t)\gtrsim p+\sqrt{h_0}\,|t-\tau|+|t-\tau|^{2/3},
\end{equation*}
since $r(t)^2\ge \frac12 h_0(t-\tau)^2$ and $r(t)^3\ge 2(t-\tau)^2$. Let $b(t):=C(1+r(t)^{-3})$ dominate $\|-2DK(y)+F_y\|_{\rm op}$ in~\eqref{eq:relvar}. Splitting at $|t-\tau|=p^{3/2}$ and using $p>2\bk^{-20}$ yields
\begin{align*}
 \int_0^T |t-\tau|b(t)\dd t
 &\lesssim 1 + \int_{|t-\tau|\le p^{3/2}}\frac{|t-\tau|}{p^3}\dd t
            + \int_{p^{3/2}<|t-\tau|\le T}\frac{|t-\tau|}{|t-\tau|^2}\dd t
  \le C(1+\log\bk),\\
 \int_0^T b(t)\dd t
 &\lesssim 1 + \int_{|t-\tau|\le p^{3/2}} p^{-3}\dd t
            + \int_{|t-\tau|>p^{3/2}}|t-\tau|^{-2}\dd t
  \lesssim p^{-3/2} \le \bk^C.
\end{align*}
To bound the full phase transfer of~\eqref{eq:relvar} on each side of $\tau$:
\begin{itemize}[leftmargin=1.4em,itemsep=0.15em]
 \item \emph{Towards $\tau$ ($|t-\tau|\le|u-\tau|$):} for $s$ between $u$ and $t$, every $w$ between $u$ and $s$ obeys $|s-w|\le |w-\tau|$. Twice-integrating $d''$ gives
 \begin{equation*}
  |d(s)|\le |d(u)|+T|d'(u)| + \int_{[u,s]}|w-\tau|b(w)|d(w)|\dd w.
 \end{equation*}
 Gr\"onwall bounds $\sup_{[u,t]}|d|$ by $\exp(\int_0^T|w-\tau|b)\big(|d(u)|+T|d'(u)|\big)\le\bk^C(|d(u)|+|d'(u)|)$, and integrating $|d''|\le b|d|$ once gives $|d'(t)|\le |d'(u)|+(\int_0^T b)\sup|d|\le\bk^C(|d(u)|+|d'(u)|)$.
 \item \emph{Away from $\tau$ ($|t-\tau|\ge|u-\tau|$):} setting $\phi(s):=\sup_{[u,s]}|d'|$, for $w$ between $u$ and $s$ we have $|d(w)|\le|d(u)|+|w-u|\phi(w)\le|d(u)|+|w-\tau|\phi(w)$, whence
 \begin{equation*}
  \phi(s)\le |d'(u)|+|d(u)|\int_0^T b(w)\dd w + \int_{[u,s]}|w-\tau|b(w)\phi(w)\dd w.
 \end{equation*}
 Gr\"onwall bounds $\phi(t)$ (and hence $|d(t)|\le|d(u)|+T\phi(t)$) by $\bk^C(|d(u)|+|d'(u)|)$.
\end{itemize}
Composing both sides bounds the full phase transfer across $\tau$ by $\bk^C$. Now take $d(u)=0$, $|d'(u)|=1$ on an unoriented interval $I=[u,t]$, and set $q(s):=|d(s)|/|s-u|$ for $s\in I\setminus\{u\}$. Dividing the twice-integrated equation by $|s-u|$ yields
\begin{equation*}
 q(s) \le 1 + \int_{[u,s]}\frac{|s-w|\,|w-u|}{|s-u|}\,b(w)\,q(w)\dd w,
 \qquad
 \frac{|s-w|\,|w-u|}{|s-u|}\le \min(|t-w|,|w-u|).
\end{equation*}
If $\tau\notin\operatorname{int}I$, then $\min(|t-w|,|w-u|)\le|w-\tau|$ for all $w\in I$, so Gr\"onwall gives $|d(t)|\le|t-u|\exp(\int_I|w-\tau|b)$. If $\tau\in\operatorname{int}I$, integrating $\sup_I|d'|\le\bk^C$ once from $u$ to $t$ gives $|d(t)|\le\bk^C|t-u|$. Thus setting $\Omega\equiv 1$ and
\begin{equation*}
 D(I):=\exp\!\left(\int_I |w-\tau|b(w)\dd w\right)\bk^{C\ind_{\{\tau\in\operatorname{int}I\}}}
\end{equation*}
verifies~\eqref{eq:omega} and~\eqref{eq:binarykernel}, since $\tau$ lies in the interior of at most one interval of any interior-disjoint family $\mathcal I$.

\item \emph{Bounded or large negative energy (remaining case).}
Here $h_0<h_*(T)$ is bounded above, and $r_0$ is bounded above (for if $r_0\ge 1$, then being outside Case~1a gives $r_0<3T|v(0)|$, so $r_0^2\le 9T^2(2h_0+4/r_0)\le 9T^2(2h_*(T)+4)\le C$). Set $A:=\max(1,-h_0)\in[1,C\bk^2]$. When $A=-h_0$ is sufficiently large, bootstrap $h\le -A/2$: while $h\le -A/2$, $2/r=|v|^2/2-h\ge A/2$ gives $r\le 4/A$, $|v|\le 2/\sqrt{r}$, and $|h'|\le Hr|v|\le 2H\sqrt{r}\le 4HA^{-1/2}$; integrating over $[0,T]$ yields $|h(t)+A|\le 4HT A^{-1/2}<A/2$, closing the bootstrap. When $A$ is bounded, the Step~1 envelope of Lemma~\ref{l:binaryvolume} from $O(1)$ initial data keeps $r$ and $|h|$ bounded. In both subcases,
\begin{equation}\label{eq:ksregime}
 r\le C/A,\qquad |v|\le C/\sqrt r,\qquad |h+A|\le C/\sqrt A\,.
\end{equation}
Since $|y\cdot v|\le r|v|\le C\sqrt{r}\le C A^{-1/2}$ and $|2h+y\cdot F|\le 2|h|+Hr^2\le CA$, integrating the virial identity~\eqref{eq:ksenergy} over any subinterval $I\subseteq[0,T]$ gives
\begin{equation}\label{eq:kstime}
 \int_I\frac{2\dd t}{r}
 = [y\cdot v]_{\partial I}-\int_I(2h+y\cdot F)\dd t
 \;\Longrightarrow\;
 \int_I\frac{\dd t}{r}\le C\big(A|I|+A^{-1/2}\big)\,.
\end{equation}
Take $D\equiv 1$ and $\Omega(t):=1+(A r(t))^{-1/2}$. Then $\sup\Omega\le 1+(2A\bk^{-20})^{-1/2}\le\bk^C$ and
\begin{equation*}
 \int_0^T\Omega(t)^2\dd t
 \le 2T+\frac{2}{A}\int_0^T\frac{\dd t}{r(t)}
 \le 2T+2C\big(T+A^{-3/2}\big)\le C',
\end{equation*}
establishing~\eqref{eq:omega} in Case~1c.
\end{enumerate}

\smallskip\noindent\emph{Step 2 (The Kustaanheimo--Stiefel quadratic lift).}
In Case~1c, introduce Kustaanheimo--Stiefel variables \cite{ks}. For $U=(U_1,U_2,U_3,U_4)^t\in\R^4$, define $\pi:\R^4\to\R^3$ and $\mathcal L(U):=\frac12 D\pi(U)$ by
\begin{align*}
 \pi(U)&=\big(2(U_1U_3+U_2U_4),\,2(U_2U_3-U_1U_4),\,
               U_1^2+U_2^2-U_3^2-U_4^2\big)^t,\\
 \mathcal L(U)&=\begin{pmatrix}
  U_3 & U_4 & U_1 & U_2 \\
  -U_4 & U_3 & U_2 & -U_1 \\
  U_1 & U_2 & -U_3 & -U_4
 \end{pmatrix}.
\end{align*}
Direct multiplication verifies the algebraic spinor identities:
\begin{enumerate}[label=\textup{(\roman*)},leftmargin=2em,itemsep=0.15em]
 \item $\mathcal L(U)U=\pi(U)$, and the three rows of $\mathcal L(U)$ are mutually orthogonal with squared norm $|U|^2$, so $\mathcal L(U)\mathcal L(U)^t=|U|^2\mathrm{Id}_{\R^3}$.
 \item The vector $J_0 U:=(U_2,-U_1,U_4,-U_3)^t$ has $|J_0 U|^2=|U|^2$, satisfies $J_0 U\cdot U=0$, and is orthogonal to all three rows of $\mathcal L(U)$. Hence the $4\times 4$ matrix $\binom{\mathcal L(U)}{(J_0 U)^t}$ is $|U|$ times an orthogonal matrix, giving
 \begin{equation*}
  \mathcal L(U)^t\mathcal L(U) + (J_0 U)(J_0 U)^t = |U|^2\mathrm{Id}_{\R^4}
  \;\Longrightarrow\;
  \mathcal L(U)^t\pi(U)=|U|^2 U,\quad |\pi(U)|=|U|^2.
 \end{equation*}
 \item For any $v=(v_1,v_2,v_3)^t\in\R^3$, the map $U\mapsto\mathcal L(U)^t v$ is multiplication by the symmetric matrix
 \begin{equation*}
  M_v := \begin{pmatrix}
   v_3 & 0 & v_1 & -v_2 \\
   0 & v_3 & v_2 & v_1 \\
   v_1 & v_2 & -v_3 & 0 \\
   -v_2 & v_1 & 0 & -v_3
  \end{pmatrix},
  \qquad M_v^2 = |v|^2\mathrm{Id}_{\R^4},
 \end{equation*}
 so $\mathcal L\big(\mathcal L(U)^t v\big)^t v = M_v^2 U = |v|^2 U$.
\end{enumerate}
Every $y\ne 0$ admits a smooth local lift: away from the south pole ($r+y_3>0$) set $U_1=\sqrt{(r+y_3)/2}$, $U_2=0$, $U_3=y_1/(2U_1)$, $U_4=-y_2/(2U_1)$; near the south pole ($r-y_3>0$) interchange coordinate pairs by setting $U_3=\sqrt{(r-y_3)/2}$, $U_4=0$, $U_1=y_1/(2U_3)$, $U_2=y_2/(2U_3)$.

Along the orbit introduce lifted time $\sigma$ via $t_\sigma=r$, start with $\pi(U)=y$, and lift the velocity by $U_\sigma=P_0:=\frac12\mathcal L(U)^t v$. Since
\begin{equation*}
 \big(\pi(U)-y\big)_\sigma = 2\mathcal L(U)U_\sigma - r v
 = \mathcal L(U)\mathcal L(U)^t v - r v = \big(|U|^2-r\big)v,
\end{equation*}
the constraints $\pi(U)=y$ and $|U|^2=r$ (hence $t_\sigma=|U|^2$) are preserved identically. Physical velocity is recovered via $2\mathcal L P_0=\mathcal L\mathcal L^t v=rv$, i.e.\ $v=2\mathcal L P_0/r$, and
\begin{equation*}
 |P_0|^2 = \tfrac14 v^t\mathcal L(U)\mathcal L(U)^t v = \tfrac14 r|v|^2 = 1+\tfrac12 rh.
\end{equation*}
Differentiating $P_0=\frac12\mathcal L(U)^t v$ using $v_\sigma=r(-2y/r^3+F)=-2y/r^2+rF$, $\mathcal L^t y=rU$, and $\mathcal L(U_\sigma)^t v=\frac12\mathcal L(\mathcal L(U)^t v)^t v=\frac12|v|^2 U$ gives
\begin{equation*}
 (P_0)_\sigma
 = \tfrac12\mathcal L(U_\sigma)^t v + \tfrac12\mathcal L(U)^t v_\sigma
 = \tfrac14|v|^2 U - \frac{1}{r^2}(rU) + \tfrac12 r\mathcal L(U)^t F
 = \tfrac12 hU + \tfrac12 r\mathcal L(U)^t F.
\end{equation*}
Together with $h_\sigma=r\,v\cdot F=2\mathcal L P_0\cdot F$, we obtain the lifted system (writing $\mathcal L=\mathcal L(U)$)
\begin{align}
 U_\sigma=P_0,\qquad
 (P_0)_\sigma&=\tfrac12 hU+\tfrac12 r \mathcal L^t F,\qquad
 |P_0|^2=1+rh/2,\notag\\
 h_\sigma&=2\mathcal L P_0\cdot F,\qquad t_\sigma=|U|^2\,.\label{eq:ks}
\end{align}
Along the orbit,~\eqref{eq:ksregime} gives $|U|=\sqrt r\le C A^{-1/2}$ and $|P_0|=\sqrt{1+rh/2}\le C$.

\smallskip\noindent\emph{Step 3 (The clock variation and fixed-time conversion).}
Fix the starting physical time $u$ (at $\sigma=0$) and freeze $A$ in the variation ($\delta A=0$). Vary~\eqref{eq:ks} first at \emph{fixed lifted time} $\sigma$; at an outer endpoint $0$ or $T$ use a smooth local extension of the prescribed field and centre, or take a one-sided limit in the transfer. Denote the lifted arc length by $l=|\sigma(t)-\sigma(u)|$, mark suprema over the segment by a star, and put
\begin{equation*}
 Y(\sigma):=\sqrt A\,|\delta U(\sigma)|+|\delta P_0(\sigma)|,\qquad
 Z(\sigma):=\sqrt A\,|\delta h(\sigma)|.
\end{equation*}
Rewrite the linearized $(U,P_0)$ system as a harmonic oscillator of frequency $\sqrt{A/2}$ forced by the tidal and energy-drift terms:
\begin{equation*}
 (\delta U)_\sigma = \delta P_0,\qquad
 (\delta P_0)_\sigma + \frac{A}{2}\delta U
 = \frac{h+A}{2}\delta U + \frac{U}{2}\delta h + \frac{1}{2}\delta\big(r\mathcal L^t F\big).
\end{equation*}
Because the homogeneous oscillator preserves $\frac{A}{2}|\delta U|^2+|\delta P_0|^2\asymp Y^2$ over arbitrarily many revolutions, Duhamel's formula bounds $Y(\sigma)$ by $C Y_0$ plus $C$ times the integral of the forcing norm in absolute lifted time. Using $|U|\lesssim A^{-1/2}$, $r\lesssim A^{-1}$, $|P_0|\lesssim 1$, $|h+A|\lesssim A^{-1/2}$, $|F|\lesssim A^{-1}$, $\|F_y\|\le H$, $|F_t|+\|F_c\|\lesssim A^{-1}$, and $|c'|\le C$, every variation term satisfies
\begin{align*}
 |\delta U|&\le A^{-1/2}Y,\qquad |\delta\mathcal L|\lesssim A^{-1/2}Y,\qquad |\delta r|=|2U\cdot\delta U|\lesssim A^{-1}Y,\\
 |\delta y|&=|2\mathcal L\delta U|\lesssim A^{-1}Y,\qquad
 |\delta F|\le \|F_y\||\delta y|+\big(|F_t|+\|F_c\||c'|\big)|\delta t|\lesssim A^{-1}(Y+|\delta t|),\\
 \big|\tfrac12(h+A)\delta U\big|&\lesssim A^{-1}Y,\qquad
 \big|\tfrac12 U\,\delta h\big|\lesssim A^{-1}Z,\\
 \big|\tfrac12\delta(r\mathcal L^t F)\big|
 &\lesssim |\delta r||\mathcal L||F|+r|\delta\mathcal L||F|+r|\mathcal L||\delta F|
  \lesssim A^{-5/2}(Y+|\delta t|),\\
 \big|\delta(2\mathcal L P_0\cdot F)\big|
 &\lesssim |\delta\mathcal L||P_0||F|+|\mathcal L||\delta P_0||F|+|\mathcal L||P_0||\delta F|
  \lesssim A^{-3/2}(Y+|\delta t|).
\end{align*}
Multiplying the $h_\sigma$-variation by $\sqrt{A}$ and integrating from $\sigma=0$ (with $\delta t(0)=0$ and $|\delta t_\sigma|=|\delta r|\lesssim A^{-1}Y$) yields
\begin{align*}
 Y&\le C Y_0 + C A^{-1}\int(Y+Z+|\delta t|)\dd\sigma,\\
 Z&\le Z_0 + C A^{-1}\int(Y+|\delta t|)\dd\sigma,\qquad
 |\delta t|\le C A^{-1}\int Y\dd\sigma\,.
\end{align*}
By~\eqref{eq:kstime}, $l=\int_I r^{-1}\dd t\le CA$. Substituting the $Z$ inequality into the $Y$ inequality (producing an initial term $(l/A)Z_0$ and an iterated integral bounded via $l/A\le C$) gives
\begin{equation*}
 Y(\sigma)+|\delta t(\sigma)|
 \le C\big(Y_0+(l/A)Z_0\big) + C A^{-1}\int_0^\sigma(Y+|\delta t|)\dd\sigma',
\end{equation*}
so Gr\"onwall on $[0,l]$ yields
\begin{equation*}
 Y_*+|\delta t|_*\le C\big(Y_0+(l/A)Z_0\big),\qquad Z_*\le C(Y_0+Z_0).
\end{equation*}

To gain the factor $A^{3/2}$ in $|\delta t|_*$, compute the lifted virial identity from~\eqref{eq:ks} using $|P_0|^2=1+\frac12 rh$ and $U\cdot\mathcal L^t F=y\cdot F$:
\begin{equation*}
 (U\cdot P_0)_\sigma
 = |P_0|^2 + U\cdot\big(\tfrac12 hU+\tfrac12 r\mathcal L^t F\big)
 = 1 + \big(h+\tfrac12 y\cdot F\big)t_\sigma.
\end{equation*}
Write $h=-A+(h+A)$ and integrate from $0$ to any \emph{fixed lifted} endpoint $\sigma$ ($|\sigma|\le l$):
\begin{equation*}
 A\big(t(\sigma)-t(0)\big)
 = \sigma - [U\cdot P_0]_0^\sigma
   + \int_0^\sigma\big((h+A)+\tfrac12 y\cdot F\big)t_\sigma\dd\sigma'.
\end{equation*}
Taking the variation $\delta$ at fixed $\sigma$ (with $\delta A=0$ and $\delta t(0)=0$) gives four pieces:
\begin{align*}
 \big|\delta[U\cdot P_0]_0^\sigma\big| &\le 2\big(|U||\delta P_0|+|P_0||\delta U|\big)_* \le C A^{-1/2}Y_*,\\
 \left|\int_0^\sigma(\delta h)\,t_\sigma\dd\sigma'\right| &\le l\cdot(A^{-1/2}Z_*)\cdot C A^{-1} = C l A^{-3/2}Z_*,\\
 \left|\int_0^\sigma\tfrac12\delta(y\cdot F)\,t_\sigma\dd\sigma'\right| &\le l\cdot C A^{-2}(Y_*+|\delta t|_*)\cdot C A^{-1} = C l A^{-3}(Y_*+|\delta t|_*),\\
 \left|\int_0^\sigma\big((h+A)+\tfrac12 y\cdot F\big)\delta t_\sigma\dd\sigma'\right| &\le l\cdot C A^{-1/2}\cdot C A^{-1}Y_* = C l A^{-3/2}Y_*.
\end{align*}
Multiplying $A|\delta t|_*$ by $A^{1/2}$ and using $l/A\le C$ with the bounds on $Y_*,Z_*,|\delta t|_*$ yields
\begin{equation}\label{eq:clock}
 A^{3/2}|\delta t|_*\le C\big(Y_0+(l/A)Z_0\big)\,.
\end{equation}

For an initial physical variation $(\delta y(u),\delta v(u))$, lift $\delta y(u)$ via the transverse local section $\delta U(0):=\mathcal L(U(u))^t\delta y(u)/(2r(u))$ (so $2\mathcal L\delta U(0)=\delta y(u)$) and differentiate $P_0=\frac12\mathcal L^t v$, $h=|v|^2/2-2/r$ at $u$. At output, differentiating the identity $y_{\rm phys,\varepsilon}(t_\varepsilon(\sigma))=\pi(U_\varepsilon(\sigma))$ (and the analogous velocity identity) at fixed $\sigma$ produces the fixed-physical-time variations
\begin{equation*}
 \delta_{\rm phys} y(t) = 2\mathcal L\delta U - v\,\delta t,\qquad
 \delta_{\rm phys} v(t) = \delta(2\mathcal L P_0/r) - v'\,\delta t.
\end{equation*}
Since $r\ge 2\bk^{-20}$, $A\le C\bk^2$, and $|v'|\le 2/r^2+Hr\le C\bk^{40}$, every input lift and output conversion costs fixed powers of $\bk$, proving the full phase transfer bound $\bk^C$ in Case~1c.

\smallskip\noindent\emph{Step 4 (A velocity impulse on long and short arcs).}
Now put $r_u=r(u)$, $d_0=|t-u|$, and specialize to $\delta y(u)=0$, $|\delta v(u)|=1$. Then $\delta U(0)=0$, $\delta P_0(0)=\frac12\mathcal L(U(u))^t\delta v(u)$ has norm
\begin{equation*}
 Y_0 = |\delta P_0(0)| = \tfrac12\sqrt{r_u}\le C A^{-1/2},
\end{equation*}
and $\delta h(0)=v(u)\cdot\delta v(u)$ satisfies
\begin{equation*}
 Z_0 = \sqrt{A}\,|\delta h(0)| \le C\sqrt{A/r_u} \le C A\,\Omega(u).
\end{equation*}
Combining $|\mathcal L(U(t))|_{\rm op}=\sqrt{r(t)}\le C A^{-1/2}$, $|\delta U|\le A^{-1/2}Y_*$, $|v(t)|\le C/\sqrt{r(t)}$,~\eqref{eq:clock}, and $l/A\le C(d_0+A^{-3/2})$ from~\eqref{eq:kstime} yields
\begin{align*}
 |\delta_{\rm phys} y(t)|
 &\le 2\sqrt{r(t)}\,|\delta U| + |v(t)|\,|\delta t|_*
  \le C A^{-1}\big(1+(Ar(t))^{-1/2}\big)\big(Y_0+(l/A)Z_0\big) \\
 &\le C A^{-1}\Omega(t)\Big(\sqrt{r_u}+(d_0+A^{-3/2})\,A\,\Omega(u)\Big)
  \le C\Omega(t)\Omega(u)\big(d_0+A^{-3/2}\big),
\end{align*}
since $A^{-1}\sqrt{r_u}\le C A^{-3/2}\le C A^{-3/2}\Omega(u)$. This proves~\eqref{eq:binarykernel} whenever $d_0\ge c_1 A^{-3/2}$.

For a short lifted arc $l\le c_2/\sqrt A$ (with $c_2>0$ small), set $R:=\sqrt{r_u}+l$. Along this arc, $|U_\sigma|=|P_0|\le C$ gives $\sqrt{r(w)}=|U(w)|\le\sqrt{r_u}+Cl\le CR$ and hence $d_0=\int_0^l|U|^2\dd s\le ClR^2$. For the lower bound, write $x=U(u)$ and $p=\pm P_0(u)$ in the lifted direction of travel, with elapsed lifted time $s\in[0,l]$. By~\eqref{eq:ks} and~\eqref{eq:ksregime}, $|(P_0)_\sigma|\le\frac12|h||U|+\frac12 r|U||F|\le C\sqrt A$, so Taylor's theorem gives
\begin{equation*}
 |U(s)-(x+sp)|\le \tfrac12 s^2\sup|(P_0)_\sigma| \le C\sqrt A\,l^2 \le \frac{l}{32}
\end{equation*}
for $c_2$ sufficiently small. Completing the square explicitly,
\begin{equation*}
 \int_0^l |x+sp|^2\dd s
 = l|x|^2 + l^2(x\cdot p) + \frac{l^3}{3}|p|^2
 = l\left(\frac{|x|^2}{8}+\frac{l^2|p|^2}{21}
             +\frac78\left|x+\frac47 lp\right|^2\right).
\end{equation*}
Applying $|a+b|^2\ge\frac12|a|^2-|b|^2$ with $a=x+sp$ and $b=U(s)-(x+sp)$ yields
\begin{equation*}
 d_0 = \int_0^l|U(s)|^2\dd s
 \ge l\left(\frac{r_u}{16}+\frac{l^2|p|^2}{42}-\frac{l^2}{1024}\right)
 \ge \frac{l R^2}{512}.
\end{equation*}
Indeed, $R^2\le 2(r_u+l^2)$: if $r_u\ge l^2$, then $r_u/16-l^2/1024\ge\frac{63}{1024}r_u\ge\frac{63}{4096}R^2>\frac{R^2}{512}$; if instead $r_u<l^2\le c_2^2/A$, then~\eqref{eq:ks} and $|h|\le CA$ give $|p|^2=1+r_u h(u)/2\ge 1-Cc_2^2\ge\frac14$ for small $c_2$, so $\frac{r_u}{16}+(\frac{1}{168}-\frac{1}{1024})l^2\ge\frac{r_u+l^2}{256}\ge\frac{R^2}{512}$. Thus $d_0\asymp lR^2$ for $l\le c_2/\sqrt A$. Any longer lifted arc ($l>c_2/\sqrt A$) already accumulates $d_0\ge\frac{1}{512}(c_2/\sqrt A)^3=:c_1 A^{-3/2}$ on its initial segment of length $c_2/\sqrt A$, so $d_0<c_1 A^{-3/2}$ forces $l\le c_2/\sqrt A$.

On this short arc, bound the drive $\frac12 U\,\delta h$ directly by $|U||\delta h|\le C R Z_*/\sqrt A$. Since $Z_*\le C(Y_0+Z_0)\le C\sqrt{A/r_u}$ and $l/A\le c_2 A^{-3/2}\ll 1$, Duhamel's formula gives
\begin{equation*}
 Y_* \le C\left(Y_0 + l\,\frac{R}{\sqrt A}\,Z_*\right)
     \le C\left(\sqrt{r_u}+\frac{lR}{\sqrt{r_u}}\right).
\end{equation*}
Since $\delta U(0)=0$, $|\delta U_\sigma|=|\delta P_0|\le Y_*$, and $|\delta t_\sigma|=|2U\cdot\delta U|\le 2CR|\delta U|$, integration gives $|\delta U|\le lY_*$ and $|\delta t|\le Cl^2 RY_*$. Substituting into $\delta_{\rm phys}y(t)=2\mathcal L\delta U-v\delta t$ (with $|\mathcal L|=\sqrt{r(t)}\le CR$ and $|v(t)|\le C/\sqrt{r(t)}$) and using $\sqrt{r_u}+lR/\sqrt{r_u}\le R(1+l/\sqrt{r_u})$, $lR^2\asymp d_0$, and $l/\sqrt r\le c_2(Ar)^{-1/2}\le C\Omega$ yields
\begin{align*}
 |\delta_{\rm phys} y(t)|
 &\le C l R\left(1+\frac{l}{\sqrt{r(t)}}\right)\left(\sqrt{r_u}+\frac{lR}{\sqrt{r_u}}\right)\\
 &\le C l R^2\left(1+\frac{l}{\sqrt{r_u}}\right)\left(1+\frac{l}{\sqrt{r(t)}}\right)
  \le C d_0\,\Omega(u)\Omega(t)\,.
\end{align*}

\smallskip\noindent\emph{Step 5 (Free centre and bounded extra position matrices).}
A free centre ($c''=0$) has position transfer $(t-u)\mathrm{Id}$ and phase transfer norm $\le 1+T$, so the direct sum obeys the same bounds. Fix a uniform bound $B$ before choosing the constants, and add a continuous position matrix $M(t)$ with $\|M(t)\|_{\rm op}\le B$ to the acceleration equation. Expanding the perturbed velocity-to-position transfer $P_M(t,u)$ by variation of constants (for $u<t$; the reverse direction is identical) over $m$ ordered times $u=t_0<t_1<\cdots<t_m<t_{m+1}=t$ gives
\begin{align*}
 \|P_M(t,u)\|
 &\le \sum_{m=0}^\infty \int_{u<t_1<\cdots<t_m<t}
      B^m\prod_{j=0}^m\Big(C|t_{j+1}-t_j|\,\Omega(t_{j+1})\Omega(t_j)\,D([t_j,t_{j+1}])\Big)\dd t_1\cdots\dd t_m \\
 &\le C|t-u|\,\Omega(t)\Omega(u)\,D([u,t])
      \sum_{m=0}^\infty \frac{1}{m!}\left(CB\int_0^T\Omega(s)^2\dd s\right)^m \\
 &\le C'|t-u|\,\Omega(t)\Omega(u)\,D([u,t]),
\end{align*}
where we used $\prod_{j=0}^m|t_{j+1}-t_j|\le|t-u|^{m+1}\le|t-u|$ (as $T<1$), $\prod_{j=0}^m D([t_j,t_{j+1}])\le D([u,t])$ by construction of $D$, symmetry in $(t_1,\dots,t_m)$ for the factor $1/m!$, and $\int_0^T\Omega^2\dd s\le C$.

For the full phase transfer $\Phi_M(t,u)$, write $\Phi(t,u)$ for the unperturbed phase transfer (norm $\le\bk^{C_0}$) and $\mathcal M(s)=\binom{0\;\;0}{M(s)\;\;0}$. Isolating the $m=0,1$ terms and summing all intermediate insertions between the first and last perturbation times $(s_1,s_2)$ produces
\begin{align*}
 \Phi_M(t,u)
 &= \Phi(t,u) + \int_u^t \Phi(t,s)\mathcal M(s)\Phi(s,u)\dd s \\
 &\quad + \int_{u<s_1<s_2<t}\Phi(t,s_2)\begin{pmatrix}0\\ M(s_2)\end{pmatrix}
          P_M(s_2,s_1)\begin{pmatrix}M(s_1)&0\end{pmatrix}\Phi(s_1,u)\dd s_1\dd s_2.
\end{align*}
Since $\|P_M(s_2,s_1)\|\le C'T\bk^{C_1}\Omega(s_2)\Omega(s_1)$ and $\iint_{[0,T]^2}\Omega(s_1)\Omega(s_2)\dd s_1\dd s_2\le T\int_0^T\Omega^2\le C$, taking norms gives $\|\Phi_M(t,u)\|\le \bk^{C'}$ uniformly on all subintervals.

Finally, for a bounded measurable matrix $M$ with $\|M\|_\infty\le B$, extend $M$ by zero outside $[0,T]$ and convolve with nonnegative smooth approximate identities $\eta_\epsilon$ to form $M_\epsilon=\eta_\epsilon*M$. Then each $M_\epsilon$ is continuous with $\|M_\epsilon\|_\infty\le B$ and $\|M_\epsilon-M\|_{L^1([0,T])}\to 0$. On any fixed regular orbit the unperturbed coefficient matrix of~\eqref{eq:relvar} is bounded (by an orbit-dependent constant), so the integral equation for $\Phi_{M_\epsilon}(t,u)-\Phi_M(t,u)$ and Gr\"onwall's inequality give
\begin{equation*}
 \sup_{t,u\in[0,T]}\|\Phi_{M_\epsilon}(t,u)-\Phi_M(t,u)\|
 \le C_{\rm orb}\|M_\epsilon-M\|_{L^1([0,T])}\longrightarrow 0.
\end{equation*}
Passing to the limit $\epsilon\downarrow 0$ preserves all transfer bounds with their original uniform constants.
\end{proof}

As a sharpness check, on a collision-free elliptic orbit with $h=-A<0$ and $F=0$,~\eqref{eq:ks} gives $U_{\sigma\sigma}+\frac{A}{2}U=0$. Since $\pi(-U)=\pi(U)$, one physical period corresponds to the half-lifted period $\Delta\sigma=\pi/\sqrt{A/2}=\pi\sqrt{2}\,A^{-1/2}$; integrating the clock identity $(U\cdot P_0)_\sigma=1-At_\sigma$ over $\Delta\sigma$ (where $[U\cdot P_0]=0$) yields $\Delta t(h)=\pi\sqrt{2}\,(-h)^{-3/2}$. At any integer multiple $d=k\Delta t$, differentiating the return identity $y(u+k\Delta t(h))=y(u)$ at fixed $y(u)$ (using $\delta(k\Delta t)=\frac{3d}{2A}\,v(u)\cdot\delta v(u)$ and $|v(u)|^2=4/r(u)-2A$) gives
\begin{gather*}
 P(u+d,u)=-\frac{3d}{2A}\,v(u)\otimes v(u),\\
 \frac{\|P(u+d,u)\|}{d\,\Omega(u)^2}
 = \frac{6/(Ar(u))-3}{\big(1+(Ar(u))^{-1/2}\big)^2}
 \longrightarrow 6\qquad (Ar(u)\to 0).
\end{gather*}
A bound by elapsed time alone would therefore lose the dependence on orbital eccentricity.

\subsection{Stability and a finite cover}\label{s:binarycover}

The actual equations supply errors small only after time integration. Say that an added acceleration has \emph{primitive bounded by $e_0$} if its integral from the starting point has Euclidean norm at most $e_0$ throughout. In the next lemma this size is in physical units for each member.

\begin{lemma}\label{l:binarytube}
Let a comparison of Lemma~\ref{l:binaryvolume} be given. Use the ordinary norm in $(c,a,y,v)$ of \eqref{eq:smoothpair}. There exists a fixed $P_1\ge100$ such that if the initial error $\delta_0$ in that norm and the added accelerations satisfy
\begin{equation}\label{eq:tubesmall}
 \delta_0+e_0/S\le \bk^{-5P_1},
\end{equation}
the perturbed motion on its interval differs by at most $C\bk^{P_1}(\delta_0+e_0/S)$ from the reference. This holds in either direction starting on the reference arc. For two nearby histories in a common $\bk^{-3P_1}$ neighbourhood of that reference, with centre positions differing by at most $D_c$, the physical relative phase error is at most
\begin{equation}\label{eq:relativedifference}
 C\bk^{P_1}(\delta_{\rm rel}+e_0+S D_c)\,,
\end{equation}
where $\delta_{\rm rel}$ is the physical relative phase error at the starting time and each primitive is based there. There is a cover by at most $C\bk^{60P_1+6}$ sets of initial data, with one reference per set, on which these comparisons hold for histories satisfying \eqref{eq:tubesmall} with respect to their own initial data and $e_0/S\le\bk^{-5P_1}/4$. The reference profile $\Omega$ is comparable at every time to all comparison profiles in its set.
\end{lemma}

\begin{proof}
\emph{Step 1 (Full linearization and second-derivative bounds).}
Linearizing the coupled $12$-dimensional system~\eqref{eq:smoothpair} around the reference $(c,a,y,v)$ gives
\begin{align*}
 \delta c' &= \delta a, & \delta a' &= J_c\,\delta c + J_y\,\delta y,\\
 \delta y' &= \delta v, & \delta v' &= \big(-2DK(y)+F_y\big)\delta y + F_c\,\delta c,
\end{align*}
with position Jacobian bounds (using $r\le C\bk$ from Lemma~\ref{l:binaryvolume})
\begin{equation*}
 \|F_y\|\le H,\qquad \|F_c\|\le \|\nabla_x^2 E\|_\infty r\le C\bk,\qquad
 \|J_c\|\le H,\qquad \|J_y\|\le \tfrac12 HS.
\end{equation*}
Rescaling centre variations by $(\tilde c,\tilde a):=(\bk\,\delta c,\bk\,\delta a)$ while keeping $(\delta y,\delta v)$ unchanged replaces the off-diagonal blocks by $\bk J_y$ (norm $\le\frac12 HS\bk\le C$) and $\bk^{-1}F_c$ (norm $\le C$). The rescaled linearization therefore differs from the direct sum of~\eqref{eq:relvar} and a free centre by a uniformly bounded position matrix. Applying Proposition~\ref{p:binarytransfer} and undoing the $\bk$-rescaling bounds the unrescaled full phase transfer $\Phi_{\rm full}(t,u)$ by $\bk^{C_0}$.

On the unit neighbourhood of the reference with $r\ge\bk^{-20}$ (since the reference satisfies $r>2\bk^{-20}$), every second derivative of the accelerations in~\eqref{eq:smoothpair} is bounded by a fixed power of $\bk$:
\begin{gather*}
 |\nabla^2 K(y)|\le C r^{-4}\le C\bk^{80},\qquad
 \|F_{cc}\|\le \|\nabla_x^3 E\|_\infty r\le C\bk,\\
 \|F_{cy}\|+\|F_{yy}\|+\|J_{cc}\|+\|J_{cy}\|+\|J_{yy}\|\le C,
\end{gather*}
using the bounded third spatial derivative of $E$ from Section~\ref{s:classical}. Choose a fixed $P_1\ge 100$ large enough that $\bk^{P_1-1}$ dominates both the full and relative phase transfers and all these second-derivative bounds (leaving room for at least one extra power of $\bk$).

\smallskip\noindent\emph{Step 2 (Subtracting primitives and nonlinear bootstrap).}
Let $(c_*,a_*,y_*,v_*)$ be a perturbed history starting at $t_0$ on the reference arc with initial error $\delta_0$ and physical acceleration primitives bounded by $e_0$. Write $(\Delta c,\Delta a,\Delta y,\Delta v)=(c_*-c,a_*-a,y_*-y,v_*-v)$ and let $g_c,g_{\rm rel}$ be the centre and $S$-scaled relative velocity primitives based at $t_0$, so $|g_c|\le e_0$ and $|g_{\rm rel}|\le 2e_0/S$. Setting $\Delta\tilde a:=\Delta a-g_c$ and $\Delta\tilde v:=\Delta v-g_{\rm rel}$ eliminates the raw added accelerations and moves $(g_c,g_{\rm rel})$ into the position equations:
\begin{align*}
 \Delta c' &= \Delta\tilde a + g_c, &
 \Delta\tilde a' &= J_c\Delta c + J_y\Delta y + R_J,\\
 \Delta y' &= \Delta\tilde v + g_{\rm rel}, &
 \Delta\tilde v' &= \big(-2DK(y)+F_y\big)\Delta y + F_c\Delta c + R_F,
\end{align*}
where $R_J,R_F$ are the second-order Taylor remainders. Let $X$ denote the supremum of $|\Delta c|+|\Delta a|+|\Delta y|+|\Delta v|$ up to first exit from $X<\bk^{-3P_1}$ (in either time direction). Before exit, $r_*>2\bk^{-20}-\bk^{-3P_1}>\bk^{-20}$, so $|R_J|+|R_F|\le C\bk^{P_1}X^2$. Applying Duhamel's formula with $\Phi_{\rm full}$ (norm $\le\bk^{P_1}$) and adding back $|g_c|+|g_{\rm rel}|\le 3e_0/S$ gives
\begin{equation*}
 X\le C\bk^{P_1}\big(\delta_0+e_0/S\big)+C\bk^{2P_1}X^2.
\end{equation*}
Under~\eqref{eq:tubesmall}, $C\bk^{2P_1}X\le C\bk^{-P_1}\le\frac12$ (for large $N$), so absorbing the quadratic term gives
\begin{equation*}
 X\le 2C\bk^{P_1}\big(\delta_0+e_0/S\big)\le 2C\bk^{-4P_1}\ll\bk^{-3P_1},
\end{equation*}
closing the continuity bootstrap in either time direction.

\smallskip\noindent\emph{Step 3 (Relative difference of two nearby histories).}
Consider two histories $(c^{(1)},a^{(1)},y^{(1)},v^{(1)})$ and $(c^{(2)},a^{(2)},y^{(2)},v^{(2)})$ in the common $\bk^{-3P_1}$ tube around the reference with $|c^{(1)}-c^{(2)}|\le D_c$, initial physical relative error $\delta_{\rm rel}$, and physical acceleration primitives (based at the starting time $t_0$) bounded by $e_0$. Put $\Delta y_{\rm diff}=y^{(1)}-y^{(2)}$, $\Delta v_{\rm diff}=v^{(1)}-v^{(2)}$, and $\Delta\tilde v_{\rm diff}=\Delta v_{\rm diff}-(g_{\rm rel}^{(1)}-g_{\rm rel}^{(2)})$ (where $|g_{\rm rel}^{(1)}-g_{\rm rel}^{(2)}|\le 4e_0/S$). Splitting the tidal difference as
\begin{equation*}
 F(t,y^{(1)},c^{(1)})-F(t,y^{(2)},c^{(2)})
 = \big(F(t,y^{(1)},c^{(1)})-F(t,y^{(2)},c^{(1)})\big)
   + \big(F(t,y^{(2)},c^{(1)})-F(t,y^{(2)},c^{(2)})\big),
\end{equation*}
linearizing around the common reference $(c,y)$ gives
\begin{equation*}
 \Delta y_{\rm diff}' = \Delta\tilde v_{\rm diff} + \big(g_{\rm rel}^{(1)}-g_{\rm rel}^{(2)}\big),\qquad
 \Delta\tilde v_{\rm diff}' = \big(-2DK(y)+F_y(t,y,c)\big)\Delta y_{\rm diff} + \mathcal R_{\rm rel} + \mathcal R_c,
\end{equation*}
where by the fundamental theorem of calculus and Step~1 (since both histories stay within $\bk^{-3P_1}$ of the reference),
\begin{equation*}
 |\mathcal R_{\rm rel}|\le C\bk^{P_1-3P_1}|\Delta y_{\rm diff}|=C\bk^{-2P_1}|\Delta y_{\rm diff}|,\qquad
 |\mathcal R_c|\le \|F_c\|\,|c^{(1)}-c^{(2)}|\le C\bk D_c.
\end{equation*}
Applying variation of constants with the relative transfer of~\eqref{eq:relvar} (norm $\le\bk^{P_1-1}$) to $X_{\rm rel}:=\sup(|\Delta y_{\rm diff}|+|\Delta v_{\rm diff}|)$ yields
\begin{equation*}
 X_{\rm rel}\le C\bk^{P_1-1}\left(\frac{\delta_{\rm rel}}{S}+\frac{e_0}{S}+\bk D_c+\bk^{-2P_1}X_{\rm rel}\right).
\end{equation*}
Since $C\bk^{P_1-1}\bk^{-2P_1}=C\bk^{-P_1-1}\le\frac12$, absorbing the last term and multiplying by $S$ establishes~\eqref{eq:relativedifference}.

\smallskip\noindent\emph{Step 4 (Finite Borel cover and profile comparability).}
By Lemma~\ref{l:binaryvolume}, surviving initial phases lie in a bounded cube $[-K_0,K_0]^6$ for $(c(0),a(0))$ and in $[-\bk,\bk]^6$ for $(y(0),v(0))$. Partition $[-K_0,K_0]^6\times[-\bk,\bk]^6$ into disjoint half-open cubes of side length $\eta:=c_1\bk^{-5P_1}$ with $c_1>0$ chosen so small that $\sqrt{12}\,c_1\le 1/2$, and refine each cube into at most a fixed number of Borel pieces by the explicit initial-data thresholds separating the regimes of Proposition~\ref{p:binarytransfer} (and a fixed large threshold for $-h_0$). The number of cubes along each centre coordinate is $O(\bk^{5P_1})$ and along each scaled relative coordinate is $O(\bk^{5P_1+1})$, so the total number of cells is at most
\begin{equation*}
 C\big(\bk^{5P_1}\big)^6\big(\bk^{5P_1+1}\big)^6 = C\bk^{30P_1}\cdot\bk^{30P_1+6} = C\bk^{60P_1+6}.
\end{equation*}
Choose one realizing comparison of Lemma~\ref{l:binaryvolume} as reference in each nonempty cell; the cells, references, and profiles can be taken Borel.

Any initial datum in a cell lies within $\delta_{\rm cell}\le\sqrt{12}\,c_1\bk^{-5P_1}\le\frac12\bk^{-5P_1}$ of the cell reference. Thus for any history with initial data in that cell satisfying~\eqref{eq:tubesmall} with respect to its own initial data and $e_0/S\le\bk^{-5P_1}/4$, the hypothesis~\eqref{eq:tubesmall} holds relative to the cell reference (with $\delta_{\rm cell}+e_0/S\le\frac34\bk^{-5P_1}<\bk^{-5P_1}$), so Step~2 confines the history within $C\bk^{-4P_1}\ll\bk^{-3P_1}$ of that reference and Step~3 applies to any pair of such histories. Finally, for any comparison in the same cell ($e_0=0$), both belong to the same regime of Proposition~\ref{p:binarytransfer}: in Cases~1a--1b, $\Omega\equiv 1\equiv\Omega_{\rm ref}$; in Case~1c, Step~2 gives $|y(t)-y_{\rm ref}(t)|\le C\bk^{-4P_1}\ll \bk^{-20}<\frac12 r_{\rm ref}(t)$ for all $t\in[0,T]$, while at $t=0$ (where $r_0\ge\bk^{-2}$ and $|v(0)|\le\bk$), $|\nabla h(y_0,v_0)|\le |v_0|+2/r_0^2\le 3\bk^4$ gives $|h_0-h_{0,\rm ref}|\le C\bk^{4-5P_1}\ll 1$. Thus $r(t)\asymp r_{\rm ref}(t)$ and $A\asymp A_{\rm ref}$, making $\Omega(t)=1+(Ar(t))^{-1/2}$ uniformly comparable to $\Omega_{\rm ref}(t)$ at every time $t\in[0,T]$.
\end{proof}

In physical coordinates, scaling invariance of $K(x)=x/|x|^3$ implies that the mutual force Jacobian $DK(Sy)/N=(NS^3)^{-1}DK(y)$ equals $DK(y)$. Within each cell of Lemma~\ref{l:binarytube}, $|\nabla^2 K(y)|\le Cr^{-4}\le C\bk^{80}$ on the $\bk^{-3P_1}$ tube around $r>2\bk^{-20}$, so any secant matrix of the form~\eqref{eq:secantmatrix} below differs from the corresponding reference derivative by $O(\bk^{80}\cdot\bk^{-3P_1})=o(1)$ (as $P_1\ge 100$). Thus the bounded-position-perturbation assertion of Proposition~\ref{p:binarytransfer} applies to both derivatives and differences of trajectories.

\section{Geometry up to a first failure}\label{s:weights}

On a regular prefix $[0,s]$, every particle pair belongs to one of three regimes:
\begin{itemize}[leftmargin=1.8em,itemsep=0.15em]
 \item \emph{Slow binaries ($e\in\tinyset$):} tracked across arbitrary returns via Section~\ref{s:ks}--\ref{s:binarycover}, giving~\eqref{eq:tracked}.
 \item \emph{Isolated passages ($e\notin\tinyset$, weak neighbours):} governed by positive relative energy, yielding the radial law $r(t)\asymp p+Q|t-\tau|+S|t-\tau|^{2/3}$ (Lemma~\ref{l:pulse}) and $O(1/N)$ velocity-spike windows~\eqref{eq:spike}--\eqref{eq:travel}.
 \item \emph{Nonisolated pairs:} controlled by excising $O(1)$ passage windows of radius $O(1/(NU^3))$ and projecting onto relative velocity (Proposition~\ref{p:occupation} and Lemma~\ref{l:weight}).
\end{itemize}
Sections~\ref{s:pulse}--\ref{s:stops} define the enhanced encounter weights, the five local tests, and controlled prefixes; Sections~\ref{s:externalprimitive}--\ref{s:occupationproof} prove the dynamical bounds and strictly improve the impulse and binary-radius stops; Sections~\ref{s:secants}--\ref{s:repeat} prove the blockwise secant and first-moment estimates.

\subsection{Time measures}\label{s:pulse}

\subsubsection{Raw measures and negative-time shear}
Return to physical variables~\eqref{eq:q}. On $(0,s]\subseteq(0,T]$, set
\begin{equation}\label{eq:bweight}
 \dd I=\frac{\dd t}{N r^2},\qquad
 \dd D=\frac{\dd t}{N r^3},\qquad
 \dd W=\frac{(1+|\log q|)^2}{q}\,\dd D,
\end{equation}
using the same letters for total masses on subintervals. Partition $[0,T]$ into $m=\lceil L\rceil$ equal blocks $J_l=[(l-1)\ell,l\ell]$ of length $\ell=T/m$, write $J_l^s=J_l\cap[0,s]$, and fix $0<A_0\le 1$ (chosen in Section~\ref{s:combine}). The raw block weights of~\cite{coulomb} are
\begin{equation}\label{eq:w}
 \raw_l(s)=\frac1{A_0 L}
 \left[\frac{\ind_{\{l=1\}}}{N r(0)^2 q(0)^2}
    +\ell^{-1} I(J_l^s)+ W(J_l^s)\right],
 \qquad \raw(s)=\sum_{l=1}^m \raw_l(s)\,.
\end{equation}

Extend trajectories linearly to $[-\bar T,0]$ by $X_i(t)=X_i(0)+tV_i(0)$, $V_i(t)=V_i(0)$, and set
\begin{equation*}
 b_0=\min\!\big(\bar T,\,r(0)/q^0\big),\qquad
 t_+=\max(t,0),\qquad
 \widehat r(t)=r(t_+),\qquad
 \widehat q(t)=q(t_+).
\end{equation*}
Define the extended raw measure $\omraw$ (total mass $\raw(s)$, with all negative-time mass assigned to stamp $l=1$) and extended cubic measure $D^*$ on $[-\bar T,s]$ by
\begin{align}
 \dd\omraw(t)&=\frac{1}{A_0 L}\left[\frac{\ind_{[-b_0,0]}(t)}{b_0 N r(0)^2 (q^0)^2}\,\dd t
 +\ind_{(0,s]}(t)\big(\ell^{-1}\dd I+\dd W\big)\right],\notag\\
 \dd D^*(t)&=\frac{\ind_{[-b_0,0]}(t)}{b_0 N r(0)^2 q^0}\,\dd t
 +\frac{\ind_{(0,s]}(t)}{N r(t)^3}\,\dd t .\label{eq:Dstar}
\end{align}
Since $(1+|\log q|)^2/q\ge 1/q$ on $(0,s]$ and $(q^0)^{-1}=q^0(q^0)^{-2}$ on $[-b_0,0]$,
\[
 \dd D^*\le A_0 L\,\widehat q\,\dd\omraw .
\]
A \emph{pin} is a time $t\in[-\bar T,s]$ together with $(y(t),v(t))$. On $[-b_0,0]$, $(y(t),v(t))=(y(0)+tv(0),v(0))$ is a unit-Jacobian shear obeying $|t|\le r(0)/q^0$ and $|v(0)|\le C q^0$ (by compact initial support when $q^0=1$), whence
\[
 |y(t)|\le r(0)+b_0|v(0)|\le C\widehat r(t)\qquad (t\in[-b_0,0]).
\]

\subsubsection{Enhanced weights and dyadic speed shells}
Fix small constants $0<d_g<d_f<\kappa<c_f/4$ and a large constant $C_f$ with $C_f d_f<\kappa$ (ordered in Section~\ref{s:combine}). Let $\psi:[0,\infty)\to[0,1]$ be continuous, piecewise linear, with
\[
 \psi(x)=0\quad (x\le N^{0.06}),\qquad
 \psi(x)=1\quad (x\ge N^{0.08}).
\]
Define the deep-passage boost factor
\begin{equation*}
 \Lambda_e=
 \begin{cases}
  1+N^{C_f d_f}\psi\big(\omraw_e((0,s])\big), & e\notin\tinyset\text{ and }Q_e<N^{-c_f},\\
  1, & \text{otherwise}.
 \end{cases}
\end{equation*}

On the initial event of Lemma~\ref{l:binaryvolume}, exclude also any pair of distinct binaries in $\tinyset$ sharing a vertex. Conditioning on the shared label, each other endpoint lies in a phase ball of radius $S\bk$ (volume $O((S\bk)^6)$), so
\[
 \pr(\tinyset\text{ is not a matching})
 \le C N^3(S\bk)^{12} = C N^{-1}\bk^{12}.
\]
Thus $\tinyset$ is a matching, and each edge $e$ meets at most two binaries $b\in\tinyset$ ($b\sim e$ denotes distinct edges sharing a vertex).

With $\Omega_b$ the comparison profile of $b\in\tinyset$ from Proposition~\ref{p:binarytransfer}, define the enhanced measure $\omega_e$, total weight $w_e$, and stamped block weights $w_{e,l}$ by
\begin{equation}\label{eq:enhance}
 \dd\omega_e=\Lambda_e\,\dd\omraw_e+
    \frac1{A_0L}\sum_{b\in\tinyset:\, b\sim e}\Omega_b^2\,\dd D_e,
 \qquad w_e=\|\omega_e\|,\qquad
 w_{e,l}=\omega_e\big(J_l^s\cup([-b_0,0]\text{ if }l=1)\big).
\end{equation}
Because $\Lambda_e$ is continuous and nondecreasing in $s$ with $\Lambda_e(0)=1$, and the sum vanishes at $s=0$, $\omega_e$ increases continuously in total variation with $s$ and matches~\eqref{eq:w} at $s=0$. Using $\Lambda_e\le 1+N^{C_f d_f}\le 2\bk$, $\sup\Omega_b\le \bk^C$ from~\eqref{eq:omega}, and $(A_0 L)^{-1}\dd D_e\le \widehat q\,\dd\omraw_e\le \dd\omraw_e$ yields
\begin{equation}\label{eq:enhbound}
 \omraw_e\le\omega_e\le\bk^{C}\omraw_e\,.
\end{equation}
For each dyadic scale $U=2^{-n}$ ($n\ge 0$), write
\[
 w_e(U)=\omega_e\big(\{t\in[-\bar T,s]: U/2<\widehat q_e(t)\le U\}\big),\qquad
 D_e^*(U)=D_e^*\big(\{t\in[-\bar T,s]: U/2<\widehat q_e(t)\le U\}\big).
\]
Since $q\ge cS=cN^{-1/3}$, at most $O(L)$ dyadic scales are nonempty.

\subsection{The five local tests}\label{s:local}

Fix small constants satisfying
\begin{gather*}
 0<\lambda<10^{-8},\qquad 100\lambda\le\lambda_*<10^{-5},\qquad
 \rho_*=\lambda_*/100,\qquad \sigma=\lambda/100,\\
 \rho=\sigma/100,\qquad a=\rho/100,\qquad
 0<\beta=\gamma/2,\qquad \gamma<a/100,
\end{gather*}
together with a finite list of slow-edge scales $0<\nu<a/100$, setting $\chi=\nu/1000$ and $H_\nu=N^{-\nu}$. Assume the two-edge bound
\begin{equation}\label{eq:localtree}
 w_e w_f\le N^{1+\delta_*}\qquad(f\sim e),\qquad 0<\delta_*<a/100 .
\end{equation}
Extend the positive-time measures by zero to $[-\bar T,T]$, set $\Delta_0=N^{-3/100}$, and define
\begin{equation*}
 R_e=\inf_{t_0\in[-\bar T,T]}\omega_e\{|t-t_0|>\Delta_0\},\qquad
 D_f(J)=\frac{1}{N}\int_{J\cap[0,s]} r_f^{-3}\dd t .
\end{equation*}
(The infimum for $R_e$ is attained because $\omega_e$ is atomless on $[-\bar T,s]$.)

The five local tests trigger whenever all inequalities in any one of the following lines hold simultaneously for some incident pair $e\sim f$, dyadic scale $Q$, and (in the fifth line) listed $\nu$ and closed interval $J\subset[-\bar T,T]$ of length $|J|\le H_\nu$:
\begin{align}
 &w_e(Q)\ge N^\lambda,\qquad
 w_f\ge N^{1-\rho} Q^2 ;\label{eq:Wtestloc}\\
 &D_e^*(Q)\ge N^{-a},\qquad
 w_f\ge N^{1-\rho} Q^2,\qquad Q\le N^{-\sigma} ;\label{eq:Dtestloc}\\
 &w_f\ge N^{1-3\sigma},\qquad
 D_e^*\ge N^{-a/2},\qquad R_e\ge N^{-1/1000};
 \label{eq:Rtestloc}\\
 &w_e\ge N^{1-\rho_*}(q_e^0)^2,\qquad
 w_f\ge N^{\lambda_*};\label{eq:Ptestloc}\\
 &\omega_e(J)\ge N^{1-4\chi}(q_e^0)^2,\qquad
 \sum_{f\sim e}D_f(J)\ge N^{-10\chi},\qquad
 q_e^0\ge N^{-1/3+\nu} .\label{eq:Itestloc}
\end{align}
A \emph{strict occurrence} means that every mass inequality above is strict while the non-mass constraints ($Q\le N^{-\sigma}$, $q_e^0\ge N^{-1/3+\nu}$, $|J|\le H_\nu$) are kept weak.

\begin{remark}[Continuity and first occurrences]
For fixed $N$ and a fixed regular trajectory:
\begin{itemize}[leftmargin=1.8em,itemsep=0.1em]
 \item all masses in~\eqref{eq:Wtestloc}--\eqref{eq:Itestloc} (and $R_e(s)$) are continuous and nondecreasing in $s$, uniformly over $J$ (since $\dd\omega_e/\dd t$ and $r_f^{-3}$ are locally bounded and $\Lambda_e(s)$ is continuous and nondecreasing);
 \item consequently, if none of~\eqref{eq:Wtestloc}--\eqref{eq:Itestloc} occurs at $s=0$, then at the first occurrence time $s>0$ there is no strict occurrence.
\end{itemize}
We work below on prefixes without strict occurrences of~\eqref{eq:Wtestloc}--\eqref{eq:Itestloc}, assuming no statistical independence.
\end{remark}

\subsection{Continuous bounds on prefixes}\label{s:stops}

Fix $C_*>0$ and $K_0=\lceil 4/\beta\rceil$. Assume the two structural graph bounds (later implied by~\eqref{eq:rankcontrol}):
\begin{enumerate}[label=\textup{(\roman*)}]
 \item\label{it:tree}
 Every tree on distinct particle indices with $K_0$ edges has weight product at most $N^2$.
 \item\label{it:arms}
 For each index $i$, the sum of weight products over all unordered collections of at most $\lfloor L\rfloor$ \emph{arms} (paths $ij$ or $ijk$ starting at $i$ that are pairwise disjoint off $i$) is at most $N^{C_*}$.
\end{enumerate}
Call $e$ \emph{strong} if $w_e>N^\beta$. Even components of $\{w_e\ge N^\beta/2\}$ have size at most $K_0$: any component of size $\ge K_0+1$ contains a $K_0$-edge subtree of weight product
\[
 \prod_{e\in T}w_e \ge (N^\beta/2)^{K_0} \ge 2^{-K_0} N^4 > N^2,
\]
contradicting~\ref{it:tree}.

Set $h=L^{-4/5}$ and $\varrho(t)=N^{-1/2+\gamma}e^{t/h}$. Define the continuous piecewise-linear ramps $\xi,\phi:[0,\infty)\to[0,1]$ by
\[
 \xi(x)=\begin{cases} 0, & x\le N^\beta/2,\\ 1, & x\ge N^\beta, \end{cases}
 \qquad
 \phi(x)=\begin{cases} 0, & x\le N^{0.08},\\ 1, & x\ge N^{0.1}, \end{cases}
\]
linear on the intervening intervals, and set $\phi_e=\phi(w_e)$. With $C_1$ chosen in Proposition~\ref{p:bulk}, impose the masked exterior-primitive bound (holding $\xi(w_{ij}(s))$ fixed at the prefix endpoint $s$)
\begin{equation}\label{eq:smoothmask}
 \left|\int_0^t
 \left(\sum_{j\ne i}\big(1-\xi(w_{ij}(s))\big) F_{ij}(u)-E(u,X_i(u))\right)\dd u\right|
 \le C_1 L\sqrt h\,\varrho(t),\qquad 0\le t\le s\,.
\end{equation}

For each pair $e$, let $p=p_e=\min_{[0,s]}r_e$ (attained at $\tau=\tau_e\in[0,s]$), and define the passage duration, focusing depth, and amplitude:
\begin{equation}\label{eq:theta}
 h_e=\frac{p}{Q_e},\qquad \theta_e=\frac{1}{N p Q_e^2},\qquad
 A_e=\frac{1}{N p^2Q_e^2}=N Q_e^2\theta_e^2\,.
\end{equation}
Impose the pairwise impulse, focusing-depth, and binary-radius stops, together with the aggregate logarithmic depth stop (with $C_\dagger\ge 2$ chosen in Proposition~\ref{p:aggregate}):
\begin{align}
 I_e&\le \bk^{100}\sqrt{A_0 L w_e/N}\quad\text{for all } e,\notag\\
 I_e&\le \bk^{100} Q_e,\qquad
 \phi_e\theta_e\le N^{d_f}\quad(e\notin\tinyset),\label{eq:impstop}\\
 r_e&\ge S\bk^{-20}\qquad(e\in\tinyset),\notag\\
 \sum_{e:\,Q_e\ge N^{-c_f}}&\log^+(\theta_e/C_\dagger)\le d_g L\,.\label{eq:aggregate}
\end{align}
All bounds~\eqref{eq:smoothmask}--\eqref{eq:aggregate} vary continuously in $s$ and hold \emph{strictly} at $s=0$:
\begin{itemize}[leftmargin=1.8em,itemsep=0.1em]
 \item at $s=0$, the integral in~\eqref{eq:smoothmask} and every $I_e(0)$ equal $0$;
 \item for $e\in\tinyset$,~\eqref{eq:binary} gives $r_e(0)\ge \bk^{-2}S > S\bk^{-20}$;
 \item for $e\notin\tinyset$,~\eqref{eq:startsep} gives $\theta_e(0)=(Nr_e(0)Q_e^2)^{-1}<\bk^{-1/2}\ll 1<C_\dagger$.
\end{itemize}

\paragraph{Controlled prefix.}
A regular prefix $[0,s]$ is called \emph{controlled} if it satisfies: (i) compact initial support,~\eqref{eq:startsep}, the binary event of Lemma~\ref{l:binaryvolume}, and matching of $\tinyset$; (ii) the two-edge bound~\eqref{eq:localtree} and graph bounds~\ref{it:tree}--\ref{it:arms}; (iii) no strict occurrence of~\eqref{eq:Wtestloc}--\eqref{eq:Itestloc}; and (iv) the continuous stops~\eqref{eq:smoothmask}--\eqref{eq:aggregate}. All exponents in $\pk$ are fixed before choosing $\kappa$ small compared with $\beta,\rho$, and all listed $\chi$.

\subsection{The size of the external primitive}\label{s:externalprimitive}

On any controlled prefix, split the relative motion of a pair $e=ij$ into mutual gravity, tidal field, and exterior primitive $g$:
\begin{equation}\label{eq:iso}
 y'=v=u+g,\qquad u'=-\frac{2}{N}K(y)+E(t,X_i)-E(t,X_j),\qquad g(0)=0\,.
\end{equation}

\subsubsection{Primitive bound from the smooth mask}
Write $g(t)=g_i(t)-g_j(t)$ where $g_i(t):=\int_0^t\big(\sum_{k\ne i,j}F_{ik}-E(u,X_i)\big)\dd u$. Comparing with the masked integral $M_i(t)$ in~\eqref{eq:smoothmask} gives
\[
 g_i(t) = M_i(t)
 + \sum_{\substack{k\ne i,j\\ w_{ik}(s)>N^\beta/2}}\xi(w_{ik}(s))\int_0^t F_{ik}\,\dd u
 - \big(1-\xi(w_{ij}(s))\big)\int_0^t F_{ij}\,\dd u .
\]
We bound the three terms using $A_0\le 1$, the component-size cap $\#\{k:w_{ik}(s)>N^\beta/2\}\le K_0$, and the first bound of~\eqref{eq:impstop}:
\begin{itemize}[leftmargin=1.8em,itemsep=0.1em]
 \item $|M_i(t)|\le C_1 L\sqrt h\,\varrho(T)$ by~\eqref{eq:smoothmask};
 \item the masked-neighbour sum has norm at most $K_0\bk^{100}\sqrt{\frac{L}{N}\max_{f\sim e}w_f}$;
 \item the mutual-force remainder vanishes unless $w_{ij}(s)<N^\beta$, where
 \[
  I_e\le \bk^{100}\sqrt{L}\,N^{-(1-\beta)/2}=o\big(L\sqrt h\,\varrho(T)\big)
  \qquad(\beta=\gamma/2).
 \]
\end{itemize}
Summing at $i$ and $j$ yields (for both $g$ and each individual $g_i,g_j$)
\begin{equation}\label{eq:otherprimitive}
 \sup_{[0,s]} |g|\lesssim L\sqrt h\,\varrho(T)
              +\bk^{100}\sqrt{\frac{L}{N}\max_{f\sim e} w_f}\,.
\end{equation}
In particular, if $w_e>N^{7/10}$, then~\eqref{eq:localtree} forces $\max_{f\sim e}w_f\le N^{3/10+\delta_*}$, whence
\[
 \sup_{[0,s]}|g| + \sup_{[0,s]}|g_i| + \sup_{[0,s]}|g_j|
 \lesssim \bk^{100}\sqrt L\, N^{-7/20+\delta_*/2} \le N^{-3/10}.
\]

\subsubsection{Isolated versus nonisolated edges}
Call $e$ \emph{isolated} if there exists a dyadic shell $U$ with $w_e(U)>0$ and $\max_{f\sim e}w_f\le N^{1-\rho}U^2$.
\begin{itemize}[leftmargin=1.8em,itemsep=0.2em]
 \item \emph{If $e$ is isolated:} since $U/2<\widehat q_e(t)\le U$ somewhere, $cS\le U\le 2\sup q_e$, so~\eqref{eq:otherprimitive} and $\gamma\ll\rho$ yield
 \[
  \sup_{[0,s]}|g|
  \lesssim L\sqrt h\,\varrho(T)+\bk^{100}\sqrt L\,N^{-\rho/2}U
  \le N^{-\rho/3}\sup q_e .
 \]
 \item \emph{If $e$ is nonisolated:} every occupied shell $U$ has some $f\sim e$ with $w_f>N^{1-\rho}U^2$. Absence of strict~\eqref{eq:Wtestloc} and~\eqref{eq:Dtestloc} forces
 \[
  w_e(U)\le N^\lambda\quad(\forall\,U),\qquad
  D_e^*(U)\le N^{-a}\quad(\forall\,U\le N^{-\sigma}).
 \]
 Summing over the $O(L)$ occupied scales gives $w_e<N^{2\lambda}$. If moreover $D_e^*>N^{-a/2}$, the shells $U\le N^{-\sigma}$ contribute $O(LN^{-a})\ll N^{-a/2}$, so some shell $U>N^{-\sigma}$ is occupied; nonisolation supplies $f\sim e$ with $w_f>N^{1-\rho-2\sigma}>N^{1-3\sigma}$. Combining~\eqref{eq:localtree} with the absence of strict~\eqref{eq:Rtestloc} yields
 \begin{equation}\label{eq:recent}
  w_e\le \frac{N^{1+\delta_*}}{N^{1-3\sigma}}\le N^{4\sigma},
  \qquad R_e\le N^{-1/1000}\,.
 \end{equation}
\end{itemize}

\subsubsection{Tracking slow binaries}
For every binary $e=ij\in\tinyset$,~\eqref{eq:binary} gives $r_e(0),Q_e\le S\bk$, so~\eqref{eq:w} yields
\[
 w_e \ge \raw_e(0) = \frac{1}{A_0 L N r_e(0)^2 Q_e^2}
 \ge \frac{1}{L N S^4\bk^4} = \frac{N^{1/3}\bk^{-4}}{L}.
\]
Consequently:
\begin{enumerate}[label=\textup{(\arabic*)},leftmargin=2em,itemsep=0.15em]
 \item $w_e>N^{2\lambda}$ implies $e$ is isolated, and $w_e>N^{1-\rho_*}(S\bk)^2\ge N^{1-\rho_*}Q_e^2$ triggers the absence of strict~\eqref{eq:Ptestloc}, forcing $w_f\le N^{\lambda_*}$ for all $f\sim e$.
 \item By~\eqref{eq:otherprimitive}, both individual primitives satisfy $\sup(|g_i|+|g_j|)\le e_0:=N^{-1/2+\lambda_*}$ (since $\gamma<\lambda_*/2$). Because $e_0/S=N^{-1/6+\lambda_*}\ll \bk^{-5P_1}$, Lemma~\ref{l:binarytube} (with $\delta_0=0$) compares $e$ with its smooth comparison from Lemma~\ref{l:binaryvolume}, yielding $S$-scaled relative error $O(\bk^{P_1}e_0/S)$, i.e.\ physical relative error $O(\bk^{P_1}e_0)\pk N^{-1/2+\lambda_*}$.
 \item For the physical centre $(c,a)$ solving $c'=a$, $a'=\frac12(E(t,X_i)+E(t,X_j))+g_c'$ with $|g_c|\le e_0$, Lipschitzness of $E$ and Gronwall propagate the same error $O(\bk^{P_1}e_0)\pk N^{-1/2+\lambda_*}$. Together with $r^{\rm cmp}>2\bk^{-20}$ and $|h^{\rm cmp}|+(r^{\rm cmp})^2\le C\bk^2$ (giving $|v^{\rm cmp}|\lesssim\bk^{10}$), we obtain
 \begin{align}
  \sup_{[0,s]}\big(|\Delta X_i|+|\Delta V_i|+|\Delta X_j|+|\Delta V_j|\big)
      &\pk N^{-1/2+\lambda_*},\notag\\
  r_e&\ge \tfrac32 S\bk^{-20},\qquad
  r_e+|v_e|\le C S\bk^{10}\,.\label{eq:tracked}
 \end{align}
\end{enumerate}
In particular, $r_e\ge\frac32 S\bk^{-20}$ strictly improves the binary stop in~\eqref{eq:impstop}, and integrating $r_e\ge\frac32 S\bk^{-20}$ (with $q_e\ge cS$ and~\eqref{eq:enhbound}) gives the uniform bounds
\[
 I_e\le \frac{T}{N(\frac32 S\bk^{-20})^2}\le S\bk^{40},\qquad
 D_e^*\lesssim \frac{1}{N(S\bk^{-20})^3}=\bk^{60},\qquad
 w_e\pk N^{1/3}.
\]

\subsection{Isolated passages}\label{s:fast}

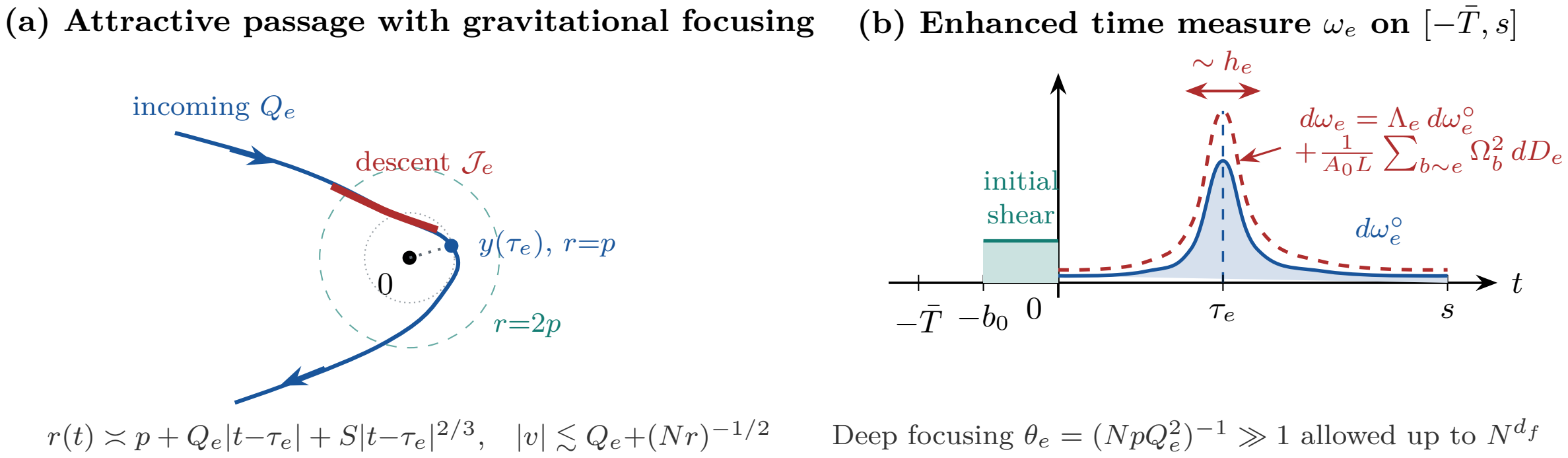
\begin{figure}[htbp]
\centering
\begin{tikzpicture}[>=Stealth, font=\footnotesize]
% Left panel: Attractive gravitational focusing passage
\begin{scope}[xshift=0cm]
  \node[font=\footnotesize\bfseries] at (0,2.35) {(a) Attractive passage with gravitational focusing};
  \fill[black] (0,0) circle (2.0pt) node[below left=1pt] {$0$};
  % Circles p and 2p
  \draw[figgray!65, densely dotted] (0,0) circle (0.45);
  \draw[figteal!65, dashed] (0,0) circle (0.90);
  \node[figteal, font=\scriptsize] at (1.18,-0.68) {$r{=}2p$};
  % Attractive hyperbolic curve bending TOWARD origin
  \draw[figblue, line width=1.15pt]
    plot[smooth, tension=0.75] coordinates {(-2.35,1.25) (-1.10,0.88) (-0.15,0.43) (0.42,0.12) (0.36,-0.32) (-0.30,-0.88) (-1.75,-1.45)};
  % Highlight final descent J_e from 2p to p
  \draw[figred, line width=2.1pt]
    plot[smooth, tension=0.75] coordinates {(-0.78,0.72) (-0.42,0.55) (-0.15,0.43) (0.28,0.28)};
  \draw[->, figblue, line width=1.05pt] (-1.80,1.08) -- (-1.35,0.95);
  \draw[->, figblue, line width=1.05pt] (-0.85,-1.10) -- (-1.30,-1.28);
  % Pericentre mark
  \draw[figgray, dotted, line width=0.8pt] (0,0) -- (0.42,0.12);
  \fill[figblue] (0.42,0.12) circle (2.0pt);
  \node[right=3pt, figblue, font=\scriptsize] at (0.45,0.14) {$y(\tau_e)$, $r{=}p$};
  \node[figred, font=\scriptsize, above right=1pt] at (-0.70,0.68) {descent $\mathcal J_e$};
  \node[figblue, font=\scriptsize] at (-1.95,1.50) {incoming $Q_e$};
  \node[font=\scriptsize, align=center, text=black!80] at (0,-1.78) {$r(t)\asymp p+Q_e|t{-}\tau_e|+S|t{-}\tau_e|^{2/3}$,\quad $|v|\lesssim Q_e{+}(Nr)^{-1/2}$};
\end{scope}

% Right panel: Enhanced time measure omega_e on [-Tbar, s]
\begin{scope}[xshift=7.55cm, yshift=-0.25cm]
  \node[font=\footnotesize\bfseries] at (0.25,2.60) {(b) Enhanced time measure $\omega_e$ on $[-\bar T,s]$};
  \draw[->, line width=0.7pt] (-2.75,0) -- (3.35,0) node[right] {$t$};
  \draw[->, line width=0.7pt] (-1.05,-0.15) -- (-1.05,2.10);
  \draw (-2.45,0.08) -- (-2.45,-0.08) node[below] {$-\bar T$};
  \draw (-1.80,0.08) -- (-1.80,-0.08) node[below] {$-b_0$};
  \node[below left=1pt] at (-1.05,0) {$0$};
  \draw (2.85,0.08) -- (2.85,-0.08) node[below] {$s$};
  % Initial shear mass on [-b_0, 0]
  \fill[figteal!22] (-1.80,0) rectangle (-1.05,0.42);
  \draw[figteal, line width=0.95pt] (-1.80,0.42) -- (-1.05,0.42);
  \node[figteal, font=\scriptsize, align=center] at (-1.42,0.86) {initial\\ shear};
  % Raw positive pulse
  \fill[figblue!18]
    (-1.05,0) -- (-1.05,0.07)
    plot[smooth, tension=0.7] coordinates {(-1.05,0.07) (-0.20,0.11) (0.28,0.34) (0.60,1.22) (0.94,0.34) (1.65,0.11) (2.85,0.07)}
    -- (2.85,0) -- cycle;
  \draw[figblue, line width=1.0pt]
    plot[smooth, tension=0.7] coordinates {(-1.05,0.07) (-0.20,0.11) (0.28,0.34) (0.60,1.22) (0.94,0.34) (1.65,0.11) (2.85,0.07)};
  % Boosted envelope Lambda_e * omega^circ + Omega_b^2 dD
  \draw[figred, dashed, line width=1.0pt]
    plot[smooth, tension=0.7] coordinates {(-1.05,0.13) (-0.20,0.20) (0.28,0.58) (0.60,1.72) (0.94,0.58) (1.65,0.20) (2.85,0.13)};
  \draw[figblue, dashed, line width=0.65pt] (0.60,0) -- (0.60,1.72);
  \draw (0.60,0.08) -- (0.60,-0.08) node[below] {$\tau_e$};
  \draw[<->, figred, line width=0.75pt] (0.22,1.92) -- (0.98,1.92) node[above=1pt, midway, font=\scriptsize] {$\sim h_e$};
  \node[figred, font=\scriptsize, align=left, anchor=west] at (1.18,1.42) {$\dd\omega_e=\Lambda_e\dd\omraw_e$\\$+\frac{1}{A_0 L}\sum_{b\sim e}\Omega_b^2\dd D_e$};
  \draw[->, figred, line width=0.6pt] (1.18,1.35) -- (0.76,1.22);
  \node[figblue, font=\scriptsize] at (2.15,0.52) {$\dd\omraw_e$};
  \node[font=\scriptsize, align=center, text=black!80] at (0.25,-1.52) {Deep focusing $\theta_e=(NpQ_e^2)^{-1}\gg 1$ allowed up to $N^{d_f}$};
\end{scope}
\end{tikzpicture}
\caption{Attractive passage geometry and enhanced encounter measure (Section~\ref{s:weights}). (a) Under mutual gravity, an unbound passage curves \emph{inward} around the origin, accelerating to speed $Q_p=(Np)^{-1/2}$ inside the focusing zone $r\lesssim (NQ_e^2)^{-1}$ where $r(t)$ follows the $S|t-\tau_e|^{2/3}$ law; the last descent $\mathcal J_e$ from $2p$ to $p$ is used for deep-passage volume measurements in Section~\ref{s:manydeep}. (b) The measure $\omega_e$ augments the raw encounter weight $\omraw_e$ with the deep-passage boost $\Lambda_e$ and incident-binary profile terms $\Omega_b^2\dd D_e$.}
\label{fig:passage_omega}
\end{figure}

An isolated edge outside $\tinyset$ is called a \emph{passage} (including pairs that remain far apart throughout $[0,s]$). For a single passage we abbreviate $Q=Q_e$, $\theta=\theta_e$, $p=p_e$, $\tau=\tau_e$, and $h_e=p/Q$ (Figure~\ref{fig:passage_omega}).

\begin{lemma}\label{l:pulse}
For every passage,
\begin{align}
 cQ\le q(t)&\le C(1+\sqrt\theta)Q,\qquad
 |v(t)|\le C\big(Q+(Nr(t))^{-1/2}\big),\notag\\
 r(t)&\asymp p+Q|t-\tau|+S|t-\tau|^{2/3},
 \qquad \theta\le N^{d_f}\,,\label{eq:radlaw}\\
 D^*&\ak Q A_e,\qquad w\ak A_e,\qquad
 I\le C Q\min(\theta,\sqrt\theta)\,,\label{eq:pheight}\\
 \int |t-\tau|\dd D(t)&\le C\min\{\theta,1+\log^+\theta\}\,.\label{eq:pmoment}
\end{align}
If $p=o(Q)$ then throughout the prefix
\begin{equation}\label{eq:trueH}
 cQ^2\le |v|^2/2-2/(Nr)\le C Q^2\,.
\end{equation}
The constants in \eqref{eq:radlaw}, the impulse and moment bounds and \eqref{eq:trueH} are independent of $A_0,C_\dagger$ for sufficiently large $N$. A passage with $w\le N^{0.1}$ has $\theta=o(1)$. For every $d>0$,
\begin{equation}\label{eq:impulsetail}
 I\{|t-\tau|\ge d\}\le C\min\{(NQ^2d)^{-1},(Nd)^{-1/3}\}\,.
\end{equation}
\end{lemma}

\begin{proof}
\emph{Step 1: Primitive bound and focusing depth $\theta\le N^{d_f}$.}
Set $U_*:=\sup_{[0,s]}(r+|v|+(Nr)^{-1/2})$. Integrating~\eqref{eq:iso} with $|E(t,X_i)-E(t,X_j)|\le Hr$ and differentiating $(Nr)^{-1}$ via $\big|((Nr)^{-1})'\big|\le |v|/(Nr^2)$ gives, by Gronwall and compact initial support ($r(0)+|v(0)|\lesssim Q$),
\begin{align*}
 \sup_{[0,s]}(r+|v|)&\le C\big(Q+I+\sup |g|\big),\\
 (Nr(t))^{-1}&\le (Nr(0))^{-1}+I\sup_{[0,s]}|v|\,.
\end{align*}
Taking the square root of the second line (using $(Nr(0))^{-1/2}\le Q$ and $\sqrt{I\sup|v|}\le I+\sup|v|$), inserting the isolation bound $\sup|g|\le N^{-\rho/3}U_*$, and then applying $I\le\bk^{100}Q$ from~\eqref{eq:impstop} gives
\[
 U_*\le C(Q+I+\sup|g|)
 \;\Longrightarrow\;
 U_*\le C(Q+I)\le C\bk^{100}Q
 \;\Longrightarrow\;
 \sup_{[0,s]}|g|\le N^{-\rho/4}Q .
\]
For the depth bound $\theta\le N^{d_f}$:
\begin{itemize}[leftmargin=1.8em,itemsep=0.15em]
 \item If $w\le N^{0.1}$, the first bound in~\eqref{eq:impstop} gives $I\le \bk^{100}\sqrt{L}\,N^{-0.45}=o(S)=o(Q)$, hence $\sup|v|\lesssim Q$, and~\eqref{eq:startsep} yields
 \[
  \theta = \frac{1}{NpQ^2} \le \frac{1}{Nr(0)Q^2}+\frac{I\sup|v|}{Q^2}
  < \bk^{-1/2}+\frac{CI}{Q} = o(1).
 \]
 \item If $w>N^{0.1}$, then $\phi_e=1$, so~\eqref{eq:impstop} directly gives $\theta\le N^{d_f}$.
\end{itemize}

\medskip\noindent\emph{Step 2: Relative work, virial lower bound, and radial law~\eqref{eq:radlaw}.}
We split by the initial ratio $r(0)/(3T|v(0)|)$:

\emph{Case 2a: $r(0)\ge 3T|v(0)|$.}
By~\eqref{eq:startsep}, $(Nr(0))^{-1/2}<\bk^{-1/4}Q$, so $r(0)\asymp Q$. While $r\in[r(0)/2,2r(0)]$, the mutual acceleration is at most $8/(Nr(0)^2)\lesssim (NQ^3)^{-1}Q<\bk^{-3}Q=o(Q)$ (as $Q>S\bk$). Integrating~\eqref{eq:iso} twice with $HT^2\le 1/64$ gives
\[
 |y(t)-y(0)|
 \le T|v(0)| + \frac12 T^2\big(2Hr(0)+o(Q)\big) + T\sup|g|
 \le \Big(\frac13+\frac{1}{64}\Big)r(0)+o(Q) < \frac{r(0)}{2}.
\]
Hence $r(t)\asymp p\asymp Q$ on $[0,s]$ (with $S|t-\tau|^{2/3}<S<Q$), proving~\eqref{eq:radlaw}. More precisely,~\eqref{eq:q} and~\eqref{eq:startsep} give
\[
 (1-\bk^{-1/4})TQ\le T\big(r(0)+|v(0)|\big)\le (T+1/3)r(0)
 \;\Longrightarrow\;
 p\ge \frac{r(0)}{2}\ge \frac{TQ}{2}
\]
for large $N$ (as $T+1/3<1$ by~\eqref{eq:window}). Thus for fixed $T>0$, whenever $p=o(Q)$ we have $p<TQ/2$ eventually, so only Case~2b can occur.

\emph{Case 2b: $r(0)<3T|v(0)|$.}
Here $|v(0)|\asymp Q$ (using compact initial support for the upper bound). Apply~\eqref{eq:work}--\eqref{eq:workgain} with $m=1/N$ and $F=E(t,X_i)-E(t,X_j)$; no derivative of $g$ is charged, the variation of $y\times u$ is bounded by $\int(|g||u|+Hr^2)\dd t$, and angular momentum may approach zero. Its four hypotheses~\eqref{eq:worktest} hold because:
\begin{align*}
 2/(Nr(0))&<2\bk^{-1/2}Q^2 \implies a=\sqrt{2\mathcal H(0)}=(1+o(1))|v(0)|\asymp Q,\quad r(0)<3.1Ta,\\
 m/(Ta^3)&\lesssim (NQ^3)^{-1}<\bk^{-3}\le 10^{-6},\qquad
 \sup|g|\le N^{-\rho/4}Q\le a/100,\\
 2I\sup|g|&\le 2\bk^{100}Q\cdot N^{-\rho/4}Q = o(Q^2)\le a^2/100.
\end{align*}
Thus~\eqref{eq:workgain} gives $r\le 5Ta$, $\mathcal H\asymp Q^2$, $|u|=\sqrt{2\mathcal H+4/(Nr)}\asymp Q+(Nr)^{-1/2}$, and $2\mathcal H+y\cdot F\ge a^2/4$. Using $|g\cdot u|\le C N^{-\rho/4}Q(Q+N^{d_f/2}Q)=o(Q^2)$ (since $d_f<\rho/2$) gives
\begin{equation}\label{eq:virial}
 (y\cdot u)'
 = \big(2\mathcal H+y\cdot F\big) + \frac{2}{Nr} + g\cdot u
 \ge c\left(Q^2+\frac{1}{Nr}\right)\,.
\end{equation}
To recover the physical kinetic energy from $v=u+g$, combine Step~1 ($\sup|g|\le N^{-\rho/4}Q$, $\theta\le N^{d_f}$) with $|u|\lesssim(1+\sqrt\theta)Q$: uniformly on $[0,s]$,
\[
 \tfrac12\big|\,|v|^2-|u|^2\,\big|
 \le |g|\big(|u|+|g|/2\big)
 \le C N^{-\rho/4}\big(1+N^{d_f/2}\big)Q^2 = o(Q^2)
\]
since $d_f<\rho/2$. Hence $|v|^2/2-2/(Nr)=\mathcal H+o(Q^2)\asymp Q^2$, proving~\eqref{eq:trueH} and the $q,|v|$ bounds in~\eqref{eq:radlaw}.

Now take any $[t_1,t_2]\subseteq[0,s]$ of length $d=t_2-t_1$ with $r(t_1),r(t_2)\le b$. Since $y\cdot u$ is strictly increasing by~\eqref{eq:virial}, $r'=y\cdot u/r+y\cdot g/r$ yields $r(t)\le b+d\sup|g|$ on $[t_1,t_2]$. Integrating~\eqref{eq:virial} over $[t_1,t_2]$ and bounding $[y\cdot u]_{t_1}^{t_2}\le C(bQ+\sqrt{b/N})$ gives
\[
 c d\left(Q^2+\frac{1}{N(b+d\sup|g|)}\right)
 \le C\left(bQ+\sqrt{\frac{b}{N}}\right).
\]
\begin{itemize}[leftmargin=1.8em,itemsep=0.15em]
 \item If $b\ge (NQ^2)^{-1}$, then $\sqrt{b/N}\le bQ$, so $cQ^2 d\le 2CbQ\implies d\le C' b/Q$, which also implies $S d^{2/3}\lesssim (NQ^2 b)^{-1/3}b\le b$.
 \item If $b<(NQ^2)^{-1}$, then $bQ<\sqrt{b/N}$, so
 \[
  \frac{cd}{N(b+d\sup|g|)}\le 2C\sqrt{\frac{b}{N}}
  \;\Longrightarrow\;
  d\le C'\sqrt{Nb^3}+C'\sqrt{Nb}\,\sup|g|\,d.
 \]
 Because $\sqrt{Nb}\,\sup|g|\le Q^{-1}\cdot N^{-\rho/4}Q=o(1)$, absorption yields $d\le 2C'\sqrt{Nb^3}$, which also implies $Qd\lesssim (NQ^2 b)^{1/2}b<b$.
\end{itemize}
Taking $[t_1,t_2]$ between $\tau$ and $t$ with $b=r(t)$ (since $r(\tau)=p\le r(t)$) yields $r(t)\gtrsim p+Q|t-\tau|+S|t-\tau|^{2/3}$. Conversely, integrating $|v(t)|\lesssim Q+(NS|t-\tau|^{2/3})^{-1/2}=Q+S|t-\tau|^{-1/3}$ from $\tau$ to $t$ gives $r(t)\le p+C(Q|t-\tau|+S|t-\tau|^{2/3})$, proving~\eqref{eq:radlaw}.

\medskip\noindent\emph{Step 3: Tail, impulse, first moment, and weight comparability.}
Integrating~\eqref{eq:radlaw} over $\{|t-\tau|\ge d\}$ gives~\eqref{eq:impulsetail}:
\[
 I\{|t-\tau|\ge d\}
 \lesssim \frac{1}{N}\min\!\left\{\int_d^\infty\frac{\dd u}{Q^2 u^2},\;\int_d^\infty\frac{\dd u}{S^2 u^{4/3}}\right\}
 \lesssim \min\!\left\{\frac{1}{NQ^2 d},\;\frac{1}{(Nd)^{1/3}}\right\}.
\]
For $I([0,s])$, splitting at $d=p/Q$ and at $d=\sqrt{Np^3}$ yields respectively
\[
 I \lesssim \frac{p/Q}{Np^2}+\frac{1}{NQ^2(p/Q)}\asymp\theta Q,\qquad
 I \lesssim \frac{\sqrt{Np^3}}{Np^2}+\frac{1}{(N\sqrt{Np^3})^{1/3}}\asymp \sqrt\theta\,Q.
\]
For~\eqref{eq:pmoment}, the linear term $r\gtrsim p+Q|t-\tau|$ gives
\[
 \int_0^s\frac{|t-\tau|}{Nr(t)^3}\dd t
 \lesssim \frac{1}{N}\int_0^\infty\frac{u\,\dd u}{(p+Qu)^3}
 = \frac{1}{2NpQ^2} = \frac{\theta}{2},
\]
while for $\theta>1$, splitting at $u_1=\sqrt{Np^3}<u_2=(NQ^3)^{-1}$ (with $u_2/u_1=\theta^{3/2}$ and $NS^3=1$) gives
\[
 \int_0^s\frac{|t-\tau|}{Nr(t)^3}\dd t
 \lesssim \frac{1}{N}\left(\int_0^{u_1}\frac{u\,\dd u}{p^3}
 +\int_{u_1}^{u_2}\frac{u\,\dd u}{S^3 u^2}
 +\int_{u_2}^\infty\frac{u\,\dd u}{Q^3 u^3}\right)
 \lesssim 1+\log\!\frac{u_2}{u_1} \lesssim 1+\log^+\theta .
\]

Finally, since $\theta\le N^{d_f}\le\bk$ implies $q\ak Q$ and $r(t)\ak p+Q|t-\tau|=p(1+x)$ (with $x=|t-\tau|/h_e$, $x_0=\tau/h_e$),
\[
 \frac{\dd D}{\dd t}\ak \frac{Q A_e}{h_e(1+x)^3},\qquad
 \frac{\dd W}{\dd t}\ak \frac{A_e}{h_e(1+x)^3},\qquad
 \text{initial masses }\ak \frac{Q A_e}{(1+x_0)^2},\;\frac{A_e}{(1+x_0)^2}.
\]
Integrating over $[0,s]$ (with $\ell^{-1}I\lesssim L\theta Q=L pQ A_e\lesssim LA_e$) yields the upper bounds $D^*\pk Q A_e$ and $A_0L\omraw\pk A_e$. For matching lower bounds:
\begin{itemize}[leftmargin=1.8em,itemsep=0.1em]
 \item if $s<h_e$, then $x_0<1$, so the initial mass already contributes $\gtrsim Q A_e$ (resp.\ $\gtrsim A_e$);
 \item if $s\ge h_e$, then $[0,s]$ contains an interval of length $\ge h_e/2$ adjacent to $\tau$ where $x\le 1$, supplying the same lower bounds.
\end{itemize}
Applying~\eqref{eq:enhbound} completes~\eqref{eq:pheight}.
\end{proof}

Combining Lemma~\ref{l:pulse} with~\eqref{eq:tracked} yields, for \emph{every} isolated edge $e$ (passages and binaries alike),
\begin{align}
 q&\ak Q_e,\qquad r\ak p+Q_e|t-\tau|,\qquad
 D^*\ak Q_e A_e,\qquad w_e\ak A_e,\label{eq:isolatedscales}\\
 \dd\omega_e/\dd t&\pk w_e/h_e,\qquad
 \omega_e\{|t-\tau|>M_1h_e\}\pk (M_1^{-2}+p Q_e)w_e
       \quad(M_1\ge1)\,.\label{eq:ptail}
\end{align}
Let us verify~\eqref{eq:ptail}:
\begin{itemize}[leftmargin=1.8em,itemsep=0.15em]
 \item \emph{Passage density:} on $(0,s]$, $\dd W/\dd t\pk A_e/h_e$ and $\ell^{-1}/(Np^2)\lesssim L pQ_e A_e/h_e\pk A_e/h_e$; on $[-b_0,0]$, $b_0\asymp_T r(0)/Q_e\ak h_e(1+\tau/h_e)$ and initial mass $\ak A_e/(1+\tau/h_e)^2$ give density $\pk A_e/(h_e(1+\tau/h_e)^3)\pk w_e/h_e$.
 \item \emph{Passage tail ($M_1\ge 1$):} the averaged impulse contributes $\ell^{-1}I/(A_0L)\pk pQ_e w_e$; the $W$-tail integrates $\int_{x>M_1}(1+x)^{-3}\dd x\lesssim M_1^{-2}$; and $[-b_0,0]$ meets $\{|t-\tau|>M_1 h_e\}$ only when $1+\tau/h_e\gtrsim_\kappa M_1$, where its total mass is $\pk (1+\tau/h_e)^{-2}w_e\pk M_1^{-2}w_e$.
 \item \emph{Binary ($e\in\tinyset$):} \eqref{eq:tracked} gives $Q_e\ak S$, $p\ak S$, $h_e\ak 1$, and $A_e\ak N^{1/3}\ak w_e$, so~\eqref{eq:isolatedscales}--\eqref{eq:ptail} hold trivially on $[-\bar T,s]$.
\end{itemize}

\begin{proposition}\label{p:local}
The following conclusions hold on a controlled prefix.
\begin{enumerate}[label=\textup{(\alph*)}]
\item\label{it:large} All edges with $w_e\ge N^{2\lambda}$ are isolated. Each edge has at least one of the properties
\begin{enumerate}[label=\textup{(\roman*)}]
 \item\label{it:iso} it is isolated,
 \item\label{it:weakD} $D_e^*\le N^{-a/2}$,
 \item\label{it:recent} it satisfies \eqref{eq:recent}.
\end{enumerate}
For $w_e>N^{7/10}$ the primitive in \eqref{eq:iso} has norm at most $N^{-3/10}$.
\item\label{it:angle} For any listed $\nu$, isolated edges with $\theta_e\ge N^{-\chi}$ form a matching, and have $w_f\le N^{\lambda_*}$ for every $f\sim e$. If $Q_e\ge N^{-1/3+\nu}$, then
\begin{equation}\label{eq:angularwindow}
 h_e\le N^{-3\nu+\chi},\qquad
 \sum_{f\sim e}D_f\{|t-\tau_e|\le H_\nu/4\}\le N^{-10\chi}\,.
\end{equation}
At an occurrence of \eqref{eq:Itestloc}, $e$ is isolated, $h_e\le N^{-3\nu+3\chi}$ and the witnessing interval meets $|t-\tau_e|\le H_\nu/10$.
\item\label{it:fuse} For any listed $\nu$, edges with $Q_e\le N^{-1/3+\nu}$ are isolated and form a matching. They satisfy
\begin{align}
 N^{1/3-5\nu}\le w_e&\le N^{1/3+3\nu},\qquad
 D_e^*\le N^{3\nu}\bk^C,\qquad h_e,\theta_e\ge N^{-3\nu}\bk^{-C},
       \label{eq:fusescale}\\
 \max_{f\sim e}w_f&\le N^{1/3-\rho/2}\,.\label{eq:fusemax}
\end{align}
\end{enumerate}
\end{proposition}

\begin{proof}
\emph{Part~\ref{it:large}:} Proved directly in Section~\ref{s:externalprimitive}.

\medskip\noindent\emph{Part~\ref{it:angle}:}
If $e$ is isolated with $\theta_e\ge N^{-\chi}$, then~\eqref{eq:isolatedscales} gives (since $Q_e\ge cS$ and $\kappa\ll\chi$)
\[
 w_e\ak A_e = N Q_e^2\theta_e^2 \ge N^{1-2\chi}Q_e^2
 \;\Longrightarrow\;
 w_e > N^{1-3\chi}Q_e^2 \ge N^{1/3-3\chi} > N^{\lambda_*}.
\]
Because $3\chi<\rho_*$, absence of strict~\eqref{eq:Ptestloc} forces $w_f\le N^{\lambda_*}$ for every $f\sim e$, which also implies that such edges form a matching.

At an occurrence of~\eqref{eq:Itestloc}, $w_e\ge \omega_e(J)\ge N^{1-4\chi}Q_e^2\ge N^{1/3-4\chi}>N^{2\lambda}$ implies isolation by~\ref{it:large}, and comparing with $w_e\ak N Q_e^2\theta_e^2$ gives $\theta_e\ge N^{-3\chi}$. Whenever $Q_e\ge N^{-1/3+\nu}$ (so $e\notin\tinyset$):
\begin{align*}
 h_e &= \frac{1}{N Q_e^3\theta_e} \le \begin{cases} N^{-3\nu+\chi}, & \theta_e\ge N^{-\chi},\\ N^{-3\nu+3\chi}, & \text{occurrence of~\eqref{eq:Itestloc}}, \end{cases}\\
 p Q_e &= \frac{1}{N Q_e\theta_e} \le N^{-2/3-\nu+3\chi}.
\end{align*}
Applying~\eqref{eq:ptail} with $M_1=(H_\nu/10)/h_e=\frac{1}{10}H_\nu N Q_e^3\theta_e$ (so $h_e^2 A_e=(NQ_e^4)^{-1}$ cancels $\theta_e^2$ identically, giving $M_1^{-2}w_e\ak H_\nu^{-2}(NQ_e^4)^{-1}\le N^{-4\nu}\cdot NQ_e^2$, while $pQ_e w_e\ak \theta_e Q_e\le N^{d_f-2/3-\nu}\cdot NQ_e^2$) yields
\[
 \omega_e\{|t-\tau_e|>H_\nu/10\}
 \pk \big(N^{-4\nu}+N^{d_f-2/3-\nu}\big)NQ_e^2
 = o\big(N^{1-4\chi}Q_e^2\big),
\]
uniformly over all $\theta_e\in[N^{-3\chi},N^{d_f}]$.
Hence at an occurrence of~\eqref{eq:Itestloc}, $J$ must meet $|t-\tau_e|\le H_\nu/10$. Likewise, when $\theta_e\ge N^{-\chi}$, the clipped window $J_0=[-\bar T,T]\cap[\tau_e-H_\nu/4,\tau_e+H_\nu/4]$ has $|J_0|\le H_\nu$ and $\omega_e(J_0)\ge\frac12 w_e>N^{1-4\chi}Q_e^2$, so absence of strict~\eqref{eq:Itestloc} on $J_0$ forces~\eqref{eq:angularwindow}.

\medskip\noindent\emph{Part~\ref{it:fuse}:}
If $Q_e\le N^{-1/3+\nu}$, then $r_e(0)\le Q_e$, so on the initial shell $U\asymp Q_e$,
\[
 w_e(U)\ge \frac{1}{A_0 L N r_e(0)^2 Q_e^2}\ge \frac{1}{L N Q_e^4}\ge N^{1/3-5\nu} > N^\lambda.
\]
Absence of strict~\eqref{eq:Wtestloc} therefore forces, for every $f\sim e$,
\[
 w_f\le N^{1-\rho}U^2\lesssim N^{1/3-\rho+2\nu}\le N^{1/3-\rho/2},
\]
proving~\eqref{eq:fusemax}, isolation, and the matching property ($1/3-5\nu>1/3-\rho/2$). Using $p\le Q_e\le N^{-1/3+\nu}$ and $p\ge \bk^{-C}/(NQ_e^2)$ (from~\eqref{eq:tracked} for $e\in\tinyset$ or $\theta_e\le N^{d_f}$ for $e\notin\tinyset$) gives
\begin{gather*}
 h_e=\frac{p}{Q_e}\ge \bk^{-C}N^{-3\nu},\qquad
 \theta_e=\frac{1}{NpQ_e^2}\ge N^{-3\nu},\qquad
 w_e\ak NQ_e^2\theta_e^2\le N^{1/3+2\nu+2d_f}\le N^{1/3+3\nu},\\
 D_e^*\lesssim \frac{1}{Nr(0)^2Q_e}+\frac{1}{Np^2Q_e}\lesssim \bk^{2C}N Q_e^3\le N^{3\nu}\bk^{2C}\quad(e\notin\tinyset),
\end{gather*}
while $D_e^*\lesssim\bk^{60}$ for $e\in\tinyset$, proving~\eqref{eq:fusescale}.
\end{proof}

\subsubsection{Large speeds and transient spikes}
For every edge $e$, we have $I_e\le N^{-1/2+2\lambda}$ if $w_e<N^{2\lambda}$ (by~\eqref{eq:impstop}), $I_e\le C$ if $e$ is a passage with $\theta_e<1$ (by Lemma~\ref{l:pulse}), and $I_e\le S\bk^{40}$ if $e\in\tinyset$ (by~\eqref{eq:tracked}). By Proposition~\ref{p:local}\ref{it:angle}, each particle $i$ meets \emph{at most one} isolated passage $e=ij$ with $\theta_e\ge 1$.
\begin{itemize}[leftmargin=1.8em,itemsep=0.15em]
 \item \emph{No incident passage with $\theta_e\ge 1$:} restoring the at most $K_0$ masked neighbours in~\eqref{eq:smoothmask} gives $|V_i(t)|\le C$ uniformly on $[0,s]$.
 \item \emph{One incident passage $e=ij$ with $\theta_e\ge 1$:} Proposition~\ref{p:local}\ref{it:angle} gives $w_f\le N^{\lambda_*}$ for all $f\sim e$, so~\eqref{eq:otherprimitive} bounds the exterior primitives at $i,j$ by $N^{-1/2+\lambda_*}$. Hence the centre $(X_i+X_j)/2,(V_i+V_j)/2$ stays uniformly bounded (with constants independent of $K_0$), while $|v_e|\le C(Q_e+(Nr_e)^{-1/2})$ by~\eqref{eq:radlaw}.
\end{itemize}
In particular, $|X_i|\le C$ uniformly, and for every label $i$,
\begin{equation}\label{eq:spike}
 |V_i(t)|\le C
 \quad\text{except possibly on } |t-\tau_e|\le C/N
 \text{ for one incident passage with }Q_e\ge N^{-c_f}\,.
\end{equation}
Indeed:
\begin{itemize}[leftmargin=1.8em,itemsep=0.1em]
 \item if $Q_e<N^{-c_f}$, then $(Np_e)^{-1/2}=\sqrt{\theta_e}\,Q_e\le N^{d_f/2-c_f}=o(1)$, so $|v_e|\le C$;
 \item if $Q_e\ge N^{-c_f}$, then $|v_e|\gg 1$ forces $r_e(t)\lesssim 1/N$, and $r_e(t)\gtrsim S|t-\tau_e|^{2/3}$ in~\eqref{eq:radlaw} forces $|t-\tau_e|\le C/N$.
\end{itemize}
Using $(Nr_e(t))^{-1/2}\le \min\big((Np_e)^{-1/2},\,C(N|t-\tau_e|)^{-1/3}\big)$ on that window (whose integral over $|t-\tau_e|\le C/N$ is $O(N^{-1})$) yields, for every interval $J\subseteq[0,s]$,
\begin{equation}\label{eq:travel}
 |V_i|\le C(1+\sqrt{\theta_e}),\qquad
 |V_i|\le C\big(1+(N|t-\tau_e|)^{-1/3}\big)\,,
 \qquad \int_{J}|V_i|\dd t\le C(|J|+N^{-1})\,,
\end{equation}
with constants independent of $A_0,C_\dagger$ (and independent of $K_0$ for the centre of an isolated edge with $\theta_e\ge 1$).

\subsection{Occupation and impulse on all other edges}\label{s:occupationproof}

Set $U_{\min}:=S N^{10\lambda}$. On a controlled prefix, moving the smooth-mask error~\eqref{eq:smoothmask} and any masked binary ($I_b\le S\bk^{40}$) or nonisolated neighbour ($I_f\le N^{-1/2+2\lambda}$) into a velocity error $g_i$ decomposes every trajectory $X_i$ as
\[
 X_i'=u_i+g_i,\qquad u_i'=E(t,X_i)+\sum_{k\in \mathcal P_i}\xi_k F_{ik},\qquad
 \sup|g_i|=O(S\bk^{40})=o(U_{\min}),
\]
where $\mathcal P_i$ consists of at most $K_0$ isolated passages with weights $\xi_k\in[0,1]$.

\begin{proposition}\label{p:occupation}
Suppose two paths from controlled prefixes are compared on a common time interval, allowing either path to be a characteristic of $E$ in the bounded support. For $U\ge U_{\min}$ delete intervals of radius $C_2/(NU^3)$ about their passage centres as above. On each remaining component a hit with relative position of norm at most $p\le U$ and speed at least $U/6$ implies that the time spent at radii at most $p$ is at most $C p/U$ there. The number of deleted intervals and $C_2$ are fixed independently of $N$.
\end{proposition}

\begin{proof}
\emph{Step 1: Excising passage impulses.}
At most $2K_0$ isolated passages act on the two paths combined. By~\eqref{eq:impulsetail}, outside radius $d=C_2/(NU^3)$ around each pericentre $\tau_f$, each passage contributes impulse at most $C(Nd)^{-1/3}=CC_2^{-1/3}U$. Choosing $C_2$ large (depending only on $K_0$ and~\eqref{eq:impulsetail}) bounds the total non-field velocity-error oscillation on every surviving component $I$ by $U/1000$ (absorbing the $o(U_{\min})$ terms).

\medskip\noindent\emph{Step 2: Velocity stability and projection.}
If $p\ge U/20$, then $p/U\ge 1/20\gtrsim T$ is trivial. Assume $p<U/20$ and $|y(t_*)|\le p$, $|v_*|=|y'(t_*)|\ge U/6$ at some $t_*\in I$. Put $B:=\sup_{t\in I}|y'(t)-v_*|$. Since $|y(t)|\le p+T(|v_*|+B)$ and $|E(t,X_1)-E(t,X_2)|\le H|y(t)|$, integrating over $I$ yields
\[
 B \le \frac{U}{1000} + HT\big(p+T(|v_*|+B)\big)
 \le \Big(\frac{6}{1000}+\frac{6}{20}HT+HT^2\Big)|v_*| + HT^2 B.
\]
By~\eqref{eq:window}, $HT<0.347$ and $HT^2\le 1/64$, so $B\le |v_*|/2$. Projecting onto $e_*:=v_*/|v_*|$ gives $(y\cdot e_*)'\ge |v_*|-B\ge |v_*|/2\ge U/12$ on $I$, so $y\cdot e_*$ crosses $[-p,p]$ in time at most $2p/(U/12)=24p/U$.
\end{proof}

\begin{lemma}\label{l:weight}
For every $e\notin\tinyset$, every dyadic $U$ and $b>0$,
\begin{equation}\label{eq:distfn}
 |\{t\in[0,s]:U/2<q(t)\le U,\ r(t)\le b\}|\le C b/U\,.
\end{equation}
Consequently for any measurable $J\subset[0,s]$ such an edge satisfies
\begin{equation}\label{eq:impulse}
 I(J)^2\le C W(J)/N,\qquad I(J)\le C(D(J)/N)^{1/3}\,.
\end{equation}
The constants are independent of $A_0$ for large enough $N$. The first two impulse bounds of \eqref{eq:impstop} are strict on every controlled prefix.
\end{lemma}

\begin{proof}
\emph{Step 1: Proof of~\eqref{eq:distfn}.}
Let $E:=\{t\in[0,s]: U/2<q(t)\le U,\,r(t)\le b\}$.

\emph{Case 1 ($e$ is a passage):} Fix $C_3$ large.
\begin{itemize}[leftmargin=1.8em,itemsep=0.15em]
 \item If $U\le C_3 Q_e$, then $r\gtrsim Q_e|t-\tau|$ in~\eqref{eq:radlaw} gives $|E|\lesssim b/Q_e\lesssim b/U$.
 \item If $U>C_3 Q_e$, then $q>U/2$ together with $r\lesssim Q_e$ and $|v|\lesssim Q_e+(Nr)^{-1/2}$ forces $(Nr)^{-1/2}\gtrsim U$, i.e., $r\le b':=\min(b,C/(NU^2))$. By $r\gtrsim S|t-\tau|^{2/3}$,
 \[
  |E|\lesssim (b'/S)^{3/2} = \sqrt{N(b')^3} \le b'\sqrt{N\cdot\frac{C}{NU^2}} \lesssim \frac{b}{U}.
 \]
\end{itemize}

\emph{Case 2 ($e$ is nonisolated):} Here $w_e<N^{2\lambda}$, so $r(0)^{-1}\le \sqrt{L}\,N^{1/2+\lambda}$; using~\eqref{eq:impstop} and $\sup|v|\le CN^{d_f/2}$ from~\eqref{eq:travel} gives
\begin{equation*}
 r(t)^{-1}\le r(0)^{-1}+N I_e\sup|v|
 \le \sqrt{L}\,N^{1/2+\lambda}+C\bk^{100}\sqrt L\,N^{1/2+\lambda+d_f/2}
 \le N^{1/2+3\lambda}.
\end{equation*}
Assume $b<U/6$ (else $b/U\gtrsim T$) and $E\ne\varnothing$.
\begin{itemize}[leftmargin=1.8em,itemsep=0.15em]
 \item If $U\le U_{\min}=S N^{10\lambda}$, then $\dd W/\dd t\ge (N b^3 U)^{-1}$ on $E$ and $W([0,s])\le L N^{2\lambda}$ give
 \[
  |E|\le N b^3 U\cdot L N^{2\lambda}
  \le \frac{b}{U}\big(N U_{\min}^4 L N^{2\lambda}\big)
  = \frac{b}{U}\big(N^{-1/3+42\lambda}L\big) = o(b/U).
 \]
 \item If $U>U_{\min}$, then $b\ge (NU^2)^{-1}$ (for $U<1$, $(Nr)^{-1/2}\le q\le U$; for $U=1$, $r\ge N^{-1/2-3\lambda}\ge N^{-1}$). Hence the $O(1)$ deleted windows of radius $C_2/(NU^3)$ in Proposition~\ref{p:occupation} have total length $O(1/(NU^3))=O(b/U)$. On the surviving components:
 \begin{enumerate}[label=\textup{(\arabic*)},leftmargin=1.6em,itemsep=0.1em]
  \item on $E\cap\{|v|\ge U/6\}$, Proposition~\ref{p:occupation} bounds the duration by $O(b/U)$;
  \item on $E\cap\{|v|<U/6\}$, $r<U/6$ and $q>U/2$ force $(Nr)^{-1/2}>U/6$, so $r\le b':=\min(b,36/(NU^2))$; since $I_e\le N^{-1/2+2\lambda}=o(U)$,
  \[
   \big|E\cap\{|v|<U/6\}\big|
   \le N(b')^2 I_e \le N b'\cdot\frac{36}{NU^2}\cdot I_e
   = 36\frac{b'}{U}\frac{I_e}{U} \lesssim \frac{b}{U}.
  \]
 \end{enumerate}
\end{itemize}

\medskip\noindent\emph{Step 2: Ordered-impulse inequality and proof of~\eqref{eq:impulse}.}
Whenever $r>0$ on measurable $B$ with $|B\cap\{r\le p\}|\lesssim p/Q$ for all $p>0$, dyadic decomposition and symmetry give, for every $d>0$ and $\nu\in\{2,3\}$,
\begin{equation}\label{eq:orderedimpulse}
 \int_{B\cap\{r\ge d\}}r^{-\nu}\dd t\lesssim \frac{d^{1-\nu}}{Q},
 \qquad
 \left(\int_B r^{-2}\dd t\right)^2\lesssim \frac{1}{Q}\int_B r^{-3}\dd t .
\end{equation}
Indeed,
\begin{align*}
 \int_{B\cap\{r\ge d\}}r^{-\nu}\dd t
 &\le \sum_{k=0}^\infty (2^k d)^{-\nu}\cdot C\frac{2^{k+1}d}{Q} \lesssim \frac{d^{1-\nu}}{Q},\\
 \left(\int_B r^{-2}\dd t\right)^2
 &\le 2\int_B r(t)^{-2}\!\left(\int_{B\cap\{r(u)\ge r(t)\}}r(u)^{-2}\dd u\right)\dd t
 \lesssim \frac{1}{Q}\int_B r(t)^{-3}\dd t.
\end{align*}
Applying~\eqref{eq:orderedimpulse} to $B_n:=J\cap\{2^{-n-1}<q\le 2^{-n}\}$ ($U=2^{-n}$) via~\eqref{eq:distfn} gives $I(B_n)\lesssim\sqrt{D(B_n)/(NU)}$. By Cauchy--Schwarz with weights $(1+n)^{\pm 1}$ (using $1+n\asymp 1+|\log q|$ on $B_n$),
\[
 I(J)=\sum_{n\ge 0}I(B_n)
 \lesssim \left(\sum_{n\ge 0}\frac{1}{(1+n)^2}\right)^{1/2}
          \left(\sum_{n\ge 0}\frac{(1+n)^2 D(B_n)}{N\cdot 2^{-n}}\right)^{1/2}
 \lesssim \sqrt{\frac{W(J)}{N}}.
\]
For $I(J)\lesssim (D(J)/N)^{1/3}$:
\begin{itemize}[leftmargin=1.8em,itemsep=0.15em]
 \item \emph{Nonisolated edge:} $r\gtrsim (NU^2)^{-1}$ on $B_n$ and~\eqref{eq:orderedimpulse} give $I(B_n)\lesssim \min\big(U,\sqrt{D(J)/(NU)}\big)$; summing over dyadic $U$ across $U_0=(D(J)/N)^{1/3}$ yields $I(J)\lesssim U_0$.
 \item \emph{Passage:} for any cutoff $b>0$, $I(J\cap\{r\le b\})\le b D(J)$, while $r\gtrsim S|t-\tau|^{2/3}$ gives duration $O(\sqrt{N(2^k b)^3})$ in $\{2^k b<r\le 2^{k+1}b\}$ and hence $I(J\cap\{r>b\})\lesssim (Nb)^{-1/2}$. Minimizing at $b=(ND(J)^2)^{-1/3}$ (or $b\to\infty$ when $D(J)=0$) yields $I(J)\lesssim (D(J)/N)^{1/3}$.
\end{itemize}

\medskip\noindent\emph{Step 3: Strict improvement of the impulse stops.}
Every constant above is independent of $A_0$. We check both impulse bounds in~\eqref{eq:impstop}:
\begin{align*}
 e\notin\tinyset:&\quad I_e\le C\sqrt{W([0,s])/N}\le C\sqrt{A_0 L w_e/N} < \bk^{100}\sqrt{A_0 L w_e/N},\\
 e\text{ passage}:&\quad I_e\le C Q_e\sqrt\theta\le C N^{d_f/2}Q_e < \bk^{100}Q_e,\\
 e\text{ nonisolated}:&\quad I_e\le C\sqrt{L N^{2\lambda}/N}\ll S\le Q_e < \bk^{100}Q_e,\\
 e\in\tinyset:&\quad I_e\le S\bk^{40} = \bk^{42}\sqrt{\frac{N^{1/3}\bk^{-4}}{N}} \le \bk^{42}\sqrt{\frac{A_0 L w_e}{N}} < \bk^{100}\sqrt{\frac{A_0 L w_e}{N}}. \qedhere
\end{align*}
\end{proof}

\subsubsection{Two consequences for deep passages}
\begin{enumerate}[label=\textup{(\arabic*)},leftmargin=2em,itemsep=0.2em]
 \item \emph{Descent lower bound and boost activation.}
 On any passage with $\theta\ge 1$,~\eqref{eq:startsep} gives $r(0)>\bk^{1/2}\theta p\gg 2p$, so $r$ executes a final descent $\mathcal J_e$ from $2p$ to $p$ before $\tau$. On $\mathcal J_e$, $r\in[p,2p]$ and $|v|\lesssim Q_e\sqrt\theta$, so $|\mathcal J_e|\ge cp/(Q_e\sqrt\theta)$ and $\mathcal J_e\subseteq\{|t-\tau|\le Cp/(Q_e\sqrt\theta)\}$. Integrating $\dd W$ over $\mathcal J_e$ yields
 \begin{equation}\label{eq:boosted}
  \omraw_e((0,s])
  \ge \frac{1}{A_0 L}\int_{\mathcal J_e}\frac{\dd t}{N r^3 q}
  \ge \frac{c}{A_0 L}\cdot\frac{p/(Q_e\sqrt\theta)}{N p^3\cdot Q_e\sqrt\theta}
  = \frac{c N Q_e^2\theta}{A_0 L}\,.
 \end{equation}
 When $\theta\ge 1$ and $Q_e<N^{-c_f}$, $Q_e>S\bk$ gives $\omraw_e((0,s])\gtrsim N^{1/3}/L\gg N^{0.08}$, activating $\psi=1$ and $\Lambda_e\ge N^{C_f d_f}$. Conversely, $\Lambda_e>1$ implies $\omraw_e((0,s])>N^{0.06}$, hence $e$ is a passage with $Q_e<N^{-c_f}$ and every pin velocity satisfies $|v_e|\le C(Q_e+\sqrt\theta\,Q_e)\le C N^{d_f/2-c_f}\le N^{-c_f/2}$ (including $t<0$ since $|v_e(0)|\le Q_e$).

 \item \emph{Automatic isolation for fast deep approaches.}
 If $e\notin\tinyset$ has $Q_e\ge N^{-c_f}$ and $\theta_e\ge 1$, then $p\le (NQ_e^2)^{-1}\le N^{-1+2c_f}$, while~\eqref{eq:travel} and~\eqref{eq:impstop} give $p^{-1}\le r(0)^{-1}+N I_e\sup|v|\pk \sqrt{N w_e}$, forcing $w_e\pk^{-1}N^{1-4c_f}\gg N^{2\lambda}$. Hence $e$ is automatically a passage, and~\eqref{eq:boosted} sharpens this to $w_e\gtrsim N^{1-2c_f}/L$.
\end{enumerate}

\subsection{Block estimates for force differences}\label{s:secants}

Given two controlled histories on prefixes $[0,s]$ and $[0,\tilde s]$ (tildes denote the second history), set $s_*=\min(s,\tilde s)$ and integrate force kernels over nonnegative times only. For $y,\tilde y\in\R^3\setminus\{0\}$ ($r=|y|$, $\tilde r=|\tilde y|$), write
\begin{equation}\label{eq:secantmatrix}
 \frac{K(y)-K(\tilde y)}N=\mathcal A(y,\tilde y)(y-\tilde y),
 \qquad k(t)=\frac{C}{N r\tilde r}\left(\frac1r+\frac1{\tilde r}\right).
\end{equation}
Explicitly, setting $n=y/r$, $\tilde n=\tilde y/\tilde r$, and $d=(y+\tilde y)/(r+\tilde r)$ (so $d\cdot(y-\tilde y)=r-\tilde r$),
\begin{align*}
 r\tilde r\big(K(y)-K(\tilde y)\big)
 &= (n-\tilde n)-(r-\tilde r)\left(\frac{n}{r}+\frac{\tilde n}{\tilde r}\right),\\
 (r+\tilde r)(n-\tilde n)
 &= 2(y-\tilde y)-(r-\tilde r)(n+\tilde n),
\end{align*}
giving~\eqref{eq:secantmatrix} with
\begin{equation*}
 \mathcal A(y,\tilde y)=\frac1{Nr\tilde r}
 \left[\frac{2\mathrm{Id}}{r+\tilde r}-
 \left(\frac{n+\tilde n}{r+\tilde r}+\frac n r+\frac{\tilde n}{\tilde r}\right)\otimes d\right].
\end{equation*}
Then $\|\mathcal A(y,\tilde y)\|_{\rm op}\le k(t)$ with $C=5$; $\mathcal A$ is continuous on $(\R^3\setminus\{0\})^2$, symmetric in $(y,\tilde y)$ and under $(y,\tilde y)\mapsto(-y,-\tilde y)$, and satisfies $\mathcal A(y,y)=DK(y)/N$. The attractive force difference $-N^{-1}(K(y)-K(\tilde y))$ has matrix $-\mathcal A(y,\tilde y)$.

Set $a_e^+:=1+\theta_e$ for a passage and $a_e^+:=1$ for a nonisolated edge. All constants in Lemma~\ref{l:secant} are independent of $A_0$.

\begin{lemma}\label{l:secant}
With stamp zero of mass zero, on any nonempty $J_l^s$ and any edge $e\notin\tinyset$,
\begin{align}
 \sup_{J_l^s}r^{-1}&\le C\sqrt{a_e^+ A_0 NL(\raw_{l-1}+\raw_l)},&
 I(J_l^s)&\le C\sqrt{A_0 L\raw_l/N}\,.\label{eq:trace}
\end{align}
The same bounds hold on the whole prefix with $\raw$ in place of the block masses. If the edge belongs to neither binary set, then on the common block $J_l^{s_*}$,
\begin{equation}\label{eq:secant}
 \int_{J_l^{s_*}} k(t)\dd t\le C A_0 L
 \sqrt{\frac{a_e^+\tilde a_e^+}{\Lambda_e\tilde\Lambda_e}}\,
 \sqrt{(w_{l-1}+w_l)(\tilde w_{l-1}+\tilde w_l)}\,.
\end{equation}
For all edges including binaries the whole-prefix estimates hold with an extra factor $\bk^C$ and with $a_e^+,\Lambda_e$ omitted.
\end{lemma}

\begin{proof}
\emph{Step 1: Block impulse and inverse-distance bounds~\eqref{eq:trace}.}
The impulse bound follows directly from~\eqref{eq:impulse} and~\eqref{eq:w}. For $\sup_{J_l^s}r^{-1}$, pick $t_0\in J_{l-1}\cup\{0\}$ with $r(t_0)^{-2}\le A_0 N L(\raw_{l-1}+\raw_l)$:
\begin{itemize}[leftmargin=1.8em,itemsep=0.1em]
 \item for $l=1$, take $t_0=0$ (since $q(0)\le 1$ gives $r(0)^{-2}\le A_0 N L\raw_1$);
 \item for $l\ge 2$, $J_{l-1}=J_{l-1}^s$ is full, so the minimum $t_0\in J_{l-1}$ obeys
 \[
  r(t_0)^{-2} = \min_{J_{l-1}}r^{-2} \le \frac{1}{\ell}\int_{J_{l-1}}r^{-2}\dd t = \frac{N}{\ell}I(J_{l-1})\le A_0 N L\raw_{l-1}.
 \]
\end{itemize}
Integrate $|(r^{-1})'|\le |v|/r^2$ from $t_0$ to $t\in J_l^s$:
\begin{itemize}[leftmargin=1.8em,itemsep=0.15em]
 \item \emph{Passage:} $|v|\le C\sqrt{a_e^+}$ by~\eqref{eq:radlaw}, whence
 \[
  r(t)^{-1}\le r(t_0)^{-1}+C\sqrt{a_e^+}\,N\big(I(J_{l-1}^s)+I(J_l^s)\big)
  \lesssim \sqrt{a_e^+ A_0 NL(\raw_{l-1}+\raw_l)}.
 \]
 \item \emph{Nonisolated edge:} by~\eqref{eq:spike}, $|v|\le C$ outside at most two $O(1/N)$ spike windows of other incident passages. Across each window,~\eqref{eq:travel} bounds the displacement by $C/N$, whereas $r\ge N^{-1/2-3\lambda}\gg C/N$ (Step~1 of Lemma~\ref{l:weight}), so $r^{-1}$ changes by at most a factor $2$ across each window and increases by at most $CN(I(J_{l-1}^s)+I(J_l^s))$ outside them, proving~\eqref{eq:trace} with $a_e^+=1$.
\end{itemize}
Taking $t_0=0$ gives the whole-prefix form.

\medskip\noindent\emph{Step 2: Secant integral~\eqref{eq:secant} and binary version.}
Pulling $\sup\tilde r^{-1}$ and $\sup r^{-1}$ out of $k(t)=CN^{-1}(r^{-2}\tilde r^{-1}+r^{-1}\tilde r^{-2})$ and using~\eqref{eq:trace}, $\raw_l\le w_l/\Lambda_e$, and $\sqrt{a_e^+}+\sqrt{\tilde a_e^+}\le 2\sqrt{a_e^+\tilde a_e^+}$ gives
\begin{align*}
 \int_{J_l^{s_*}}k(t)\dd t
 &\le C\Big(\big(\sup_{J_l^{s_*}}\tilde r^{-1}\big)I(J_l^{s_*})+\big(\sup_{J_l^{s_*}}r^{-1}\big)\tilde I(J_l^{s_*})\Big)\\
 &\lesssim A_0 L\sqrt{\frac{a_e^+\tilde a_e^+}{\Lambda_e\tilde\Lambda_e}}\,\sqrt{(w_{l-1}+w_l)(\tilde w_{l-1}+\tilde w_l)}.
\end{align*}
For a binary $e\in\tinyset$,~\eqref{eq:tracked} and $A_0L\raw\ge S^{-1}\bk^{-4}$ give $\sup r^{-1}\le S^{-1}\bk^{20}\le \bk^{22}\sqrt{A_0NL\raw}$ and $I\le S\bk^{40}\le \bk^{42}\sqrt{A_0L\raw/N}$, yielding the whole-prefix bounds with an extra $\bk^C$.
\end{proof}

\subsubsection{An outreach tail bound}
On every edge $e$ and for every $b>0$,
\begin{equation}\label{eq:outreach}
 \omega_e\{\widehat r\widehat q>b\}\pk \frac{1}{N b^2}\,.
\end{equation}
Indeed, by Markov's inequality $\omraw_e\{\widehat r\widehat q>b\}\le b^{-2}\int (\widehat r\widehat q)^2\dd\omraw_e$, where
\[
 N A_0 L\int (\widehat r\widehat q)^2\,\dd\omraw_e
 \le 1 + \ell^{-1}\int_0^s q^2\dd t + CL^2\int_0^s\frac{q}{r}\dd t
 \lesssim L + L^2\int_0^s\frac{q}{r}\dd t.
\]
For $e\notin\tinyset$, decomposing into $O(L^2)$ dyadic boxes $r\asymp p$, $q\asymp U$ and applying~\eqref{eq:distfn} gives $\int_0^s(q/r)\dd t\lesssim \sum_{p,U}(U/p)(p/U)=O(L^2)$. For $e\in\tinyset$,~\eqref{eq:tracked} gives $\int_0^s(q/r)\dd t\lesssim \bk^{30}$. Dividing by $NA_0L$ and using~\eqref{eq:enhbound} proves~\eqref{eq:outreach}.

\subsection{First moments and repetitions}\label{s:repeat}

\subsubsection{One- and two-centre first-moment Gronwall inequalities}
Fix $a$ in a compact interval of length at most $1$. Let $x$ be absolutely continuous with $x'=v$ a.e.\ and
\begin{equation*}
 v(t)=v(a)+g(t)-g(a)+\int_a^t F(u)\dd u,\qquad |F|\le b|x|\,,
\end{equation*}
where $b\ge 0$ is integrable and $g$ is bounded and measurable. Set
\begin{equation*}
 E_0=|v(a)|+\sup_{t,u}|g(t)-g(u)|,\qquad B=\int b,\qquad M_c=\int |t-c|b(t)\dd t.
\end{equation*}
Then, in either direction from $a$ (with implicit constants depending only on the fixed moment bound $C$),
\begin{equation}\label{eq:firstmoment}
 \sup |v|+\int |F|\lesssim
 \begin{cases}
 E_0+B|x(a)| & \text{if } M_a\le C,\\
 (1+B)(E_0+|x(a)|) & \text{if } M_c\le C\ \text{for some }c .
 \end{cases}
\end{equation}
By time reversal about $a$, it suffices to work on $[a,b_1]$.
\begin{itemize}[leftmargin=1.8em,itemsep=0.15em]
 \item \emph{First line ($M_a\le C$):} Setting $\phi(t):=\int_a^t|F|$, $|v(u)|\le E_0+\phi(u)$ implies $|x(t)|\le |x(a)|+(t-a)(E_0+\phi(t))$, so
 \[
  \phi(t)\le B|x(a)|+M_a E_0+\int_a^t(u-a)b(u)\phi(u)\dd u
  \;\Longrightarrow\;
  \phi(t)\le (B|x(a)|+M_a E_0)e^{M_a}.
 \]
 \item \emph{Second line ($M_c\le C$):} Project $c$ to $c'=\max(a,\min(c,b_1))$ (so $M_{c'}\le M_c$). On $[a,c']$, $t-a\le 1$ and $t-u\le c'-u$ give
 \[
  |x(t)|\le |x(a)|+E_0+\int_a^t (c'-u)b(u)|x(u)|\dd u
  \;\Longrightarrow\;
  \sup_{[a,c']}|x|\le (|x(a)|+E_0)e^{M_{c'}}
 \]
 and $\int_a^{c'}|F|\le B\sup_{[a,c']}|x|$. Applying the first line forward from $c'$ completes~\eqref{eq:firstmoment} (with explicit prefactors $C e^{CM_a}$ and $C e^{CM_c}$).
\end{itemize}

When $x(a)=0$ and $b\le b_1+b_2$ with two centres $c_1,c_2$, we have the sharper bound
\begin{equation}\label{eq:twocentres}
 \sup |v|+\int |F|
 \le C E_0\exp\!\left(C\sum_{i=1}^2\int |t-c_i| b_i(t)\dd t\right)
      \prod_{i=1}^2\left(1+\int |t-a| b_i(t)\dd t\right).
\end{equation}
Indeed, iterating $|x(t)|\le (t-a)E_0+\int_a^t(t-u)b(u)|x(u)|\dd u$ on $[a,b_1]$ and expanding $b\le b_1+b_2$ gives
\[
 \int_a^{b_1} b|x|\dd t
 \le E_0\sum_{m=1}^\infty\sum_{\gamma\in\{1,2\}^m}
     \int_{a<t_1<\cdots<t_m<b_1} (t_1-a)\prod_{j=1}^{m-1}(t_{j+1}-t_j)\prod_{j=1}^m b_{\gamma_j}(t_j)\dd t_1\cdots\dd t_m.
\]
For each nonempty colour $i\in\{1,2\}$, retain the point $t_{j_i}$ minimizing $|t_j-c_i|$, and delete every remaining point $t_j$ one by one:
\begin{itemize}[leftmargin=1.8em,itemsep=0.1em]
 \item an interior deletion with adjacent gaps $g_-,g_+$ replaces $g_-g_+$ by $(g_-+g_+)\min(g_-,g_+)$, where $\min(g_-,g_+)\le |t_j-t_{j_i}|\le 2|t_j-c_i|$;
 \item a rightmost deletion discards $t_m-t_-\le |t_m-t_{j_i}|\le 2|t_m-c_i|$.
\end{itemize}
At most one point per colour survives, with gap product $\le \prod_{i\text{ used}}|t_{j_i}-a|$ (since $(s_1-a)(s_2-s_1)\le (s_1-a)(s_2-a)$). Keeping deleted points ordered within each colour preserves the full chronological order a.e., so summing the two simplex series gives
\[
 \int_a^{b_1}b|x|\dd t
 \le E_0\prod_{i=1}^2\left[\left(1+\int_a^{b_1}|t-a|b_i\dd t\right)\exp\!\left(2\int_a^{b_1}|t-c_i|b_i\dd t\right)\right],
\]
proving~\eqref{eq:twocentres} (also when $g$ has jumps).

\subsubsection{Mixed-kernel moments and repetition exceptions}

\begin{lemma}\label{l:mixedpulse}
If the first edge is isolated, the mixed kernel of \eqref{eq:secantmatrix} on the common prefix satisfies
\begin{equation}\label{eq:widthmix}
 \int (1+|t-\tau|/h_e) k(t)\dd t\pk\sqrt{w\tilde w}\,.
\end{equation}
If it is a passage then
\begin{equation}\label{eq:onetau}
 \int |t-\tau| k(t)\dd t\lesssim
      (\sqrt{I\tilde I}+\tilde I)/Q_e\,.
\end{equation}
\end{lemma}

\begin{proof}
Multiplying $k(t)=CN^{-1}(r^{-2}\tilde r^{-1}+r^{-1}\tilde r^{-2})$ by $r$ and applying Cauchy--Schwarz yields
\[
 \int r k(t)\dd t
 = \frac{C}{N}\int\frac{\dd t}{r\tilde r} + \frac{C}{N}\int\frac{\dd t}{\tilde r^2}
 \lesssim \sqrt{I\tilde I}+\tilde I.
\]
For a passage, $|t-\tau|\lesssim r/Q_e$ from~\eqref{eq:radlaw} immediately gives~\eqref{eq:onetau}.

For~\eqref{eq:widthmix} on any isolated first edge (including binaries),~\eqref{eq:isolatedscales} gives $1+|t-\tau|/h_e\ak r/p$ and $(pQ_e\sqrt N)^{-1}\ak\sqrt w$, while~\eqref{eq:trace} gives $\sup\tilde r^{-1}\pk\sqrt{N\tilde w}$ and $\tilde I\pk\sqrt{\tilde w/N}$. Using $\int_0^{s_*}r^{-1}\dd t\pk\int_0^{s_*}(p+Q_e|t-\tau|)^{-1}\dd t\pk Q_e^{-1}$ yields
\[
 \int (1+|t-\tau|/h_e) k(t)\dd t
 \pk \frac{1}{p}\left(\frac{\sup\tilde r^{-1}}{N}\int\frac{\dd t}{r}+\tilde I\right)
 \pk \frac{\sqrt{\tilde w/N}}{p Q_e} \ak \sqrt{w\tilde w}. \qedhere
\]
\end{proof}

\begin{lemma}\label{l:repeat}
On an edge outside both binary sets let $m_e=\min_c\int|t-c|k_e(t)\dd t$. For a listed $\nu$ we have $m_e\le N^{-\chi/5}$ unless both histories give passages with $\theta_e,\tilde\theta_e\ge N^{-\chi}$. These exceptions are a matching. On any two passages
\begin{equation}\label{eq:twomixed}
 m_e\lesssim (1+\theta_e)(1+\tilde\theta_e),\qquad
 \int\min(|t-\tau|,|t-\tilde\tau|)\,k_e(t)\dd t
 \lesssim 1+\log^+\theta_e+\log^+\tilde\theta_e\,.
\end{equation}
The constants in \eqref{eq:twomixed} are independent of $A_0,C_\dagger$.
\end{lemma}

\begin{proof}
\emph{Step 1: Two passages.}
Assume $I\le\tilde I$. Applying~\eqref{eq:onetau} at $c=\tau$ and (symmetrically) at $c=\tilde\tau$, then using $\min(x,y)\le x^{1/3}y^{2/3}$ and~\eqref{eq:pheight}, yields
\[
 m_e\lesssim \min\!\left\{\frac{\tilde I}{Q_e},\;\frac{\sqrt{I\tilde I}}{\tilde Q_e}\right\}
 \le \left(\frac{I}{Q_e}\right)^{1/3}\left(\frac{\tilde I}{\tilde Q_e}\right)^{2/3}
 \lesssim \min(\theta_e,\sqrt{\theta_e})^{1/3}\min(\tilde\theta_e,\sqrt{\tilde\theta_e})^{2/3}.
\]
This immediately proves the first bound in~\eqref{eq:twomixed}. If $\min(\theta_e,\tilde\theta_e)<N^{-\chi}$, then $\max(\theta_e,\tilde\theta_e)\le N^{d_f}$ ($d_f<\kappa\ll\chi$) gives
\[
 m_e\lesssim \big(N^{-\chi}\big)^{1/3}\big(N^{d_f/2}\big)^{2/3}
 = N^{-\chi/3+d_f/3} \le N^{-\chi/5}.
\]
Thus exceptions require $\theta_e,\tilde\theta_e\ge N^{-\chi}$, which form a matching by Proposition~\ref{p:local}\ref{it:angle}. For the second bound of~\eqref{eq:twomixed}, AM--GM gives $k_e\dd t\le C(\dd D_e+\dd\widetilde D_e)$, so~\eqref{eq:pmoment} yields
\[
 \int\min(|t-\tau|,|t-\tilde\tau|)\,k_e(t)\dd t
 \le C\int|t-\tau|\dd D_e + C\int|t-\tilde\tau|\dd\widetilde D_e
 \lesssim 1+\log^+\theta_e+\log^+\tilde\theta_e.
\]

\medskip\noindent\emph{Step 2: At least one nonisolated copy.}
\begin{itemize}[leftmargin=1.8em,itemsep=0.2em]
 \item \emph{One passage, one nonisolated:} Say the second is nonisolated, so $\tilde I\le N^{-1/2+2\lambda}$, while $Q_e>S\bk$ and $I\le CN^{d_f/2}Q_e$. Then~\eqref{eq:onetau} gives
 \[
  m_e\lesssim \frac{\sqrt{I\tilde I}+\tilde I}{Q_e}
  \lesssim N^{d_f/4}\sqrt{\frac{\tilde I}{Q_e}}+\frac{\tilde I}{Q_e}
  \lesssim N^{d_f/4-1/12+\lambda} \ll N^{-\chi/5}.
 \]
 \item \emph{Both nonisolated:} H\"older's inequality with exponents $(3/2,3)$ on $r^{-2}\tilde r^{-1}$ and $(3,3/2)$ on $r^{-1}\tilde r^{-2}$ gives, for every measurable $B\subseteq J=[0,s_*]$,
 \begin{equation}\label{eq:mixholder}
  \int_{J\cap B} k_e
  \lesssim D_e(B)^{2/3}\widetilde D_e(B)^{1/3}
           +D_e(B)^{1/3}\widetilde D_e(B)^{2/3}.
 \end{equation}
 \begin{enumerate}[label=\textup{(\arabic*)},leftmargin=1.6em,itemsep=0.15em]
  \item If both copies are of type~\ref{it:weakD} in Proposition~\ref{p:local}\ref{it:large} ($D_e^*,\widetilde D_e^*\le N^{-a/2}$), setting $B=J$ gives $m_e\le T\int_J k_e\lesssim N^{-a/2}\ll N^{-\chi/5}$.
  \item Otherwise, at least one copy (say the first) is of type~\ref{it:recent} ($w_e\le N^{4\sigma}$, $R_e\le N^{-1/1000}$), and both copies satisfy $D_e^*,\widetilde D_e^*\le L N^{4\sigma}$. Let $B_0=\{|t-t_0|\le\Delta_0\}$ minimize $R_e$ ($\Delta_0=N^{-3/100}$, $D_e(J\setminus B_0)\le L N^{-1/1000}$). Choosing $c=t_0$ and splitting~\eqref{eq:mixholder} into $B_0$ and $J\setminus B_0$ yields
  \begin{align*}
   m_e&\le \Delta_0\int_{J\cap B_0}k_e + T\int_{J\setminus B_0}k_e
   \lesssim L\Big(\Delta_0 N^{4\sigma} + \big(N^{-1/1000}\big)^{1/3}\big(N^{4\sigma}\big)^{2/3}\Big)\\
   &= L\big(\Delta_0 N^{4\sigma}+N^{-1/3000+8\sigma/3}\big)
   = o(N^{-\chi/5}),
  \end{align*}
  since $\sigma<\lambda<10^{-8}$ and $\chi<\nu<a/100$. \qedhere
 \end{enumerate}
\end{itemize}
\end{proof}

\section{Comparison with independent characteristics}\label{sec:probe}

At time zero, the particle phases are independent samples from $f_0$, and their associated Vlasov characteristics $(Y_j,U_j)$ remain independent at every $t\in[0,T]$ with common density $f_t$. However, when we test the exact force exerted on a particle $X_i$ by the remaining particles outside its strong cluster, the path $X_i$ depends on the \emph{entire} initial sample. To apply concentration inequalities despite this full-sample dependence, we first cover all admissible cluster trajectories by a deterministic net of representatives (Section~\ref{s:net}), then establish uniform concentration against the independent Vlasov characteristics across the entire net (Section~\ref{s:probe}), and finally feed this uniform probe bound into a bootstrap to strictly improve the masked exterior-primitive stop~\eqref{eq:smoothmask} (Section~\ref{s:bulk}).

The same deterministic trajectory-covering principle serves a second purpose in Sections~\ref{s:kernels}--\ref{s:paths}: combined with iterated path-integral bounds along chains of independent characteristics (Section~\ref{s:kernels}), a coarser polynomial-size net yields a high-probability uniform upper bound $M_0$ on the number of internally vertex-disjoint short paths of present edges between any two vertices (Proposition~\ref{p:fan}), which will later feed into the combinatorial chord-packing lemma of Section~\ref{s:pack}.

\subsection{Covering trajectories}\label{s:net}

In a controlled prefix $[0,s]$, take a strong connected component (or a union of two strong components) and denote its vertex set by $A$ (so $\#A\le 2K_0$). Writing $g_i$ for the integrated force remainder from all particles outside $A$ minus the smooth Vlasov field, the corrected velocity $u_i:=V_i-g_i$ solves
\begin{equation}\label{eq:modified}
 X_i'=u_i+g_i,\qquad u_i'=E(t,X_i)+\sum_{j\in A\setminus\{i\}}F_{ij},
 \qquad g_i(0)=0\quad(i\in A)\,.
\end{equation}
Comparing $g_i$ with the masked integral~\eqref{eq:smoothmask} adds or removes at most $2K_0$ nonstrong neighbours (of weight $w_{ij}\le N^\beta$), each contributing impulse at most $\bk^{100}\sqrt{L N^\beta/N}=o(N^{-1/2+\gamma})$ by~\eqref{eq:impstop} (since $\beta=\gamma/2$ and $\kappa\ll\gamma$). Hence
\begin{equation}\label{eq:prebulk}
 |g_i(t)|\le C_1 L\sqrt h\,\varrho(t)+o(N^{-1/2+\gamma})\qquad(0\le t\le s)\,.
\end{equation}
All trajectory nets constructed below apply to restrictions to any common subinterval $[0,s_0]$ ($0\le s_0\le s$) of controlled prefixes, where the group $A$ may be selected on the longer prefix $[0,s]$. Identity~\eqref{eq:modified} defines the corrected velocities $u_i$ throughout.

\begin{figure}[htbp]
\centering
\begin{tikzpicture}[>=Stealth, font=\footnotesize]
% Left panel: Adaptive dyadic time partition
\begin{scope}[xshift=0cm]
  \node[font=\footnotesize\bfseries] at (0,2.30) {(a) Adaptive dyadic net (Lemma~\ref{l:poly})};
  % Time axis [0, s_0]
  \draw[line width=0.9pt] (-2.6,0.45) -- (2.6,0.45);
  \foreach \x/\lbl in {-2.6/0, 2.6/s_0} {
    \draw[line width=0.8pt] (\x,0.33) -- (\x,0.57);
    \node[below=2pt] at (\x,0.33) {$\lbl$};
  }
  % Dyadic splits concentrated around a close approach at x = 0.25
  \foreach \x in {0.0, -1.3, 1.3, 0.65, 0.325, 0.1625, 0.4875} {
    \draw[figblue, line width=0.75pt] (\x,0.35) -- (\x,0.55);
  }
  % Highlight fine leaf near encounter
  \draw[figred, line width=2.2pt] (0.1625,0.45) -- (0.325,0.45);
  \node[figred, font=\scriptsize, fill=white, inner sep=1pt] at (0.24,0.84) {close hit: $|J|^2B(J)\le 1$};
  % Binary tree above
  \coordinate (r0) at (0,1.95);
  \coordinate (l1) at (-1.3,1.58);
  \coordinate (r1) at (1.3,1.58);
  \coordinate (r2l) at (0.45,1.22);
  \coordinate (r2r) at (1.95,1.22);
  \draw[figgray!80, line width=0.75pt] (r0)--(l1) (r0)--(r1) (r1)--(r2l) (r1)--(r2r);
  \foreach \p in {r0,l1,r1,r2l,r2r}{\fill[figblue] (\p) circle (1.8pt);}
  % Grid recording dots at left endpoints
  \foreach \x in {-2.6, -1.3, 0.0, 0.1625, 0.325, 0.4875, 0.65, 1.3} {
    \fill[figteal] (\x,0.45) circle (1.7pt);
  }
  \node[figteal, font=\scriptsize, align=center] at (0,-0.48) {Record $(X_i,u_i)$ at each leaf left endpoint\\on cubic meshes $(ab,\,b)$, $a=\max(|J|,N^{-2})$};
  \node[font=\scriptsize, align=center, text=black!80] at (0,-1.32) {Total leaves $\le O(\bk^{30}L+\delta^{-1})$\\Net size $\le \exp(C(\bk^{30}L+\delta^{-1}))$};
\end{scope}

% Right panel: Probe tube and cutoff geometry
\begin{scope}[xshift=7.55cm]
  \node[font=\footnotesize\bfseries] at (0,2.30) {(b) Probe cutoff $d_j=R/b_j$ (Proposition~\ref{p:test})};
  % Shaded tube around probe X(t)
  \fill[figblue!10]
    plot[smooth, tension=0.7] coordinates {(-2.45,0.25) (-0.85,0.72) (0.85,0.62) (2.45,1.02)} --
    plot[smooth, tension=0.7] coordinates {(2.45,0.02) (0.85,-0.38) (-0.85,-0.28) (-2.45,-0.75)} -- cycle;
  % Probe curve X(t)
  \draw[figblue, line width=1.25pt]
    plot[smooth, tension=0.7] coordinates {(-2.45,-0.25) (-0.85,0.22) (0.85,0.12) (2.45,0.52)};
  \node[figblue, font=\scriptsize, right=1pt] at (2.45,0.52) {$X$};
  % Representative X_* dashed
  \draw[figteal, dashed, line width=0.95pt]
    plot[smooth, tension=0.7] coordinates {(-2.45,-0.35) (-0.85,0.12) (0.85,0.04) (2.45,0.42)};
  \node[figteal, font=\scriptsize, right=1pt] at (2.45,0.28) {$X_*$};
  % Close characteristic Y_j in A (red)
  \draw[figred, line width=1.05pt]
    plot[smooth, tension=0.7] coordinates {(-2.05,1.35) (-0.55,0.35) (0.95,-0.85)};
  \fill[figred] (-0.55,0.35) circle (1.9pt);
  \node[figred, font=\scriptsize] at (-1.55,1.45) {$Y_j\in\mathcal A$ ($r_j\le 10d_j$)};
  % Far characteristic Y_k not in A (gray)
  \draw[figgray!90!black, line width=0.95pt]
    plot[smooth, tension=0.7] coordinates {(-2.25,-1.05) (0.15,-0.82) (2.35,-0.58)};
  \node[figgray!90!black, font=\scriptsize, fill=white, fill opacity=0.85, text opacity=1, inner sep=1pt] at (1.50,-0.32) {$Y_k\notin\mathcal A$ ($r_k>10d_k$)};
  % Width arrow
  \draw[<->, figblue!80!black, line width=0.7pt] (1.35,0.20) -- (1.35,0.72) node[midway, right=2pt, font=\scriptsize] {$10d_j$};
  \node[font=\scriptsize, align=center, text=black!80] at (0,-1.52) {Bernstein concentration over net of $X_*$\\controls $\#\mathcal A$ and far integrals on $J'$ ($|J'|\le h$)};
\end{scope}
\end{tikzpicture}
\caption{Deterministic covering and probe concentration (Section~\ref{sec:probe}). (a) Lemma~\ref{l:poly} bisects $[0,s_0]$ adaptively so every leaf $J$ obeys $|J|\le\delta$ and $|J|^2 B(J)\le 1$, confining Gronwall growth on each leaf to $O(1)$ and encoding the full trajectory by grid records at leaf endpoints. (b) Proposition~\ref{p:test} applies exponential concentration across the net of representatives $X_*$ to control the close-characteristic count $\#\mathcal A$ and the truncated force integrals along arbitrary sample-dependent probes $X$.}
\label{fig:adaptive_net}
\end{figure}
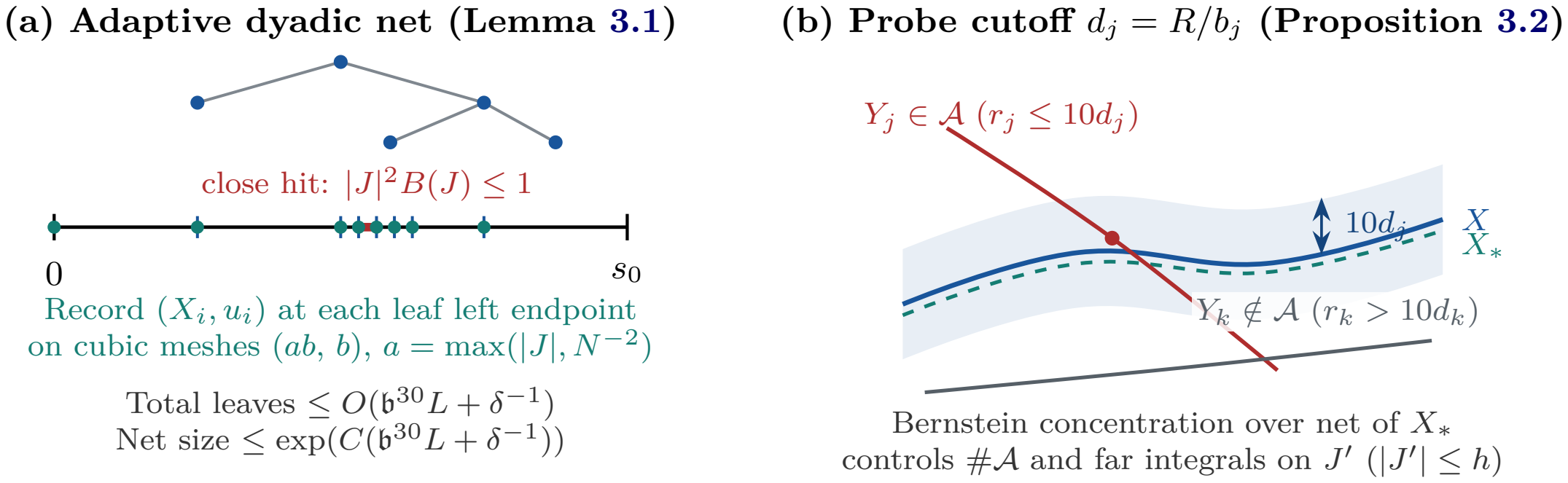

\begin{lemma}\label{l:poly}
For fixed $s_0$ and $N^{-1}\le b,\delta\le1$, the groups with $\|g_i\|_\infty\le b$ have representatives in that class with
\begin{equation}\label{eq:polynet}
 \max_i\sup_{[0,s_0]}|X_i-X_i^*|\le C\delta b,\qquad
 \max_i\sup_{[0,s_0]}|V_i-V_i^*|\le C b\,.
\end{equation}
Their number is bounded by $\exp(C(\bk^{30}L+\delta^{-1}))$.

Set $\gamma_0=10^{-7}$, $\beta_0=\gamma_0/2$ and assume $\lambda_*<\beta_0/10$. Suppose every tree of $\lceil4/\beta_0\rceil$ edges has product at most $N^2$. For any two endpoints in one history, there are joint representatives with phase error $O(N^{-1/2+2\gamma_0})$ and cardinality at most $N^{C_4}$, where $C_4$ depends only on $\beta_0$, the support, time and field bounds. The representatives come from realizing histories and the count includes the choice of endpoints.
\end{lemma}

\begin{proof}
We first construct the fine net in Steps 1--3 (see Figure~\ref{fig:adaptive_net}(a)), and then adapt the encoding to obtain the coarse polynomial net in Step 4.

\medskip
\noindent\emph{Step 1: Adaptive dyadic time partition and node count.}
Recursively bisect $[0,s_0]$ into dyadic subintervals until every leaf $J$ satisfies
\begin{equation}\label{eq:steps}
 |J|\le\delta,\qquad |J|^2 B(J)\le1,\qquad
 B(J)=1+H+\sup_{t\in J}\sum_{i<j,\ i,j\in A}\frac1{N r_{ij}(t)^3}\,.
\end{equation}
(If $s_0=0$, take the single degenerate leaf $[0,0]$.) On any controlled prefix, every pairwise distance satisfies $r_{ij}\ge N^{-1-d_f}$ for large $N$: indeed, for binaries~\eqref{eq:tracked} gives $r\ge\frac32 S\bk^{-20}$; for passages~\eqref{eq:radlaw} gives $p=(NQ^2\theta)^{-1}\ge N^{-1-d_f}$; and for nonisolated edges Step 1 of Lemma~\ref{l:weight} gives $r\ge N^{-1/2-3\lambda}$. Hence $B(J)\le C N^{2+3d_f}$, so the recursion terminates at depth $O(L)$ (as soon as $|J|\le c N^{-1-3d_f/2}$).

We count the total number of internal splits across all dyadic levels:
\begin{itemize}
 \item Splits triggered by $|J|>\delta$ sum over a geometric series to $O(s_0/\delta)=O(\delta^{-1})$.
 \item Coarse levels with $d^2(1+H)>1/2$ contribute $O(\sqrt{1+H})=O(1)$ splits.
 \item At any finer level of interval length $d$ with $d^2(1+H)\le 1/2$, a failure of $d^2 B(J)\le 1$ requires $\sup_J \sum_{i<j\in A}(Nr_{ij}^3)^{-1}>(2d^2)^{-1}$, so some pair $e=ij$ in $A$ (at most $\binom{2K_0}{2}=O(1)$ pairs) must hit radius
 \[
  r_e(t)\le p := C_5 S d^{2/3},\qquad C_5:=\big(2\tbinom{2K_0}{2}\big)^{1/3}.
 \]
 We bound how many dyadic intervals of length $d$ at this level can contain such a hit:
 \begin{enumerate}[label=\textup{(\arabic*)}]
  \item \emph{Binary ($e\in\tinyset$):}~\eqref{eq:tracked} enforces $r_e\ge \frac32 S\bk^{-20}$, so a hit $r_e\le C_5 S d^{2/3}$ is possible only if $d\ge c\bk^{-30}$. Since the total time interval has length $s_0\le T$, at most $T/d\le C\bk^{30}$ dyadic intervals exist at that level!
  \item \emph{Passage:} the $2/3$-power lower bound $r_e(t)\gtrsim S|t-\tau_e|^{2/3}$ of~\eqref{eq:radlaw} forces $|t-\tau_e|\le C d$, confining all hits to $O(1)$ dyadic intervals of length $d$ around $\tau_e$.
  \item \emph{Nonisolated edge:} set $U:=\max(p/d,\,U_{\min})$, so $p\le d U$ and $U\ge U_{\min}$. Apply Proposition~\ref{p:occupation} (enlarging its deletion constant $C_2$ if necessary). Because $p=C_5 S d^{2/3}$ gives $U\ge p/d=C_5 S d^{-1/3}$, each deleted interval has radius $C_2/(NU^3)\le C_2/(N C_5^3 S^3 d^{-1})=O(d)$, covering only $O(1)$ dyadic intervals of length $d$. On each of the $O(1)$ remaining components $I$, consider any hit time $t_*\in I$ with $r_e(t_*)\le p$:
  \begin{itemize}
   \item if $|v_e(t_*)|\ge U/6$, the projection argument of Proposition~\ref{p:occupation} keeps the relative velocity aligned with $v_e(t_*)$, confining \emph{all} hits on $I$ to a single interval of length $O(p/U)\le O(d)$ (hence $O(1)$ dyadic intervals);
   \item if $|v_e(t_*)|<U/6$, then either $t_*$ lies within distance $Cd$ of an endpoint of $I$ (at most $O(1)$ dyadic intervals), or there exists a one-sided subinterval $I_1\subset I$ of length $c p/U$ adjacent to $t_*$ (with $c$ small). On $I_1$, the remaining primitive oscillation is $\le U/1000$ and the Lipschitz field contributes at most $HT(2p+(cp/U)\cdot 2U)\ll U$ by bootstrap, so $r_e\le 2p$ and $|v_e|\le 2U$ throughout $I_1$. Moreover, $(Np)^{-1/2}=(NC_5 S d^{2/3})^{-1/2}=C_5^{-1/2}S d^{-1/3}\lesssim p/d\le U$, so $q_e\le r_e+|v_e|+(Nr_e)^{-1/2}\lesssim U$ (and $r_e^3 q_e\le C' p^3 U$) on $I_1$. Integrating $\dd W$ over $I_1$ yields
   \[
    W([0,s])\ge \int_{I_1}\frac{\dd t}{N r_e^3 q_e}
    \gtrsim \frac{c p/U}{N p^3 U}
    = \frac{c}{N p^2 U^2}.
   \]
   Whether $U=p/d$ (where $Np^2 U^2=Np^4/d^2\asymp NS^4 d^{2/3}=N^{-1/3}d^{2/3}\lesssim N^{-1/3}$) or $U=U_{\min}=SN^{10\lambda}$ (where $p=C_5 S d^{2/3}\le C_5 S$ gives $Np^2 U_{\min}^2\le C N S^4 N^{20\lambda}=C N^{-1/3+20\lambda}$), we obtain $W([0,s])\gtrsim N^{1/3-20\lambda}$, contradicting $W([0,s])\le A_0 L w_e\le L N^{2\lambda}$ for a nonisolated edge. (The argument applies verbatim even if the minimizer of $r_e$ lies outside the restricted prefix $[0,s_0]$.)
  \end{itemize}
 \end{enumerate}
\end{itemize}
Summing over the $O(L)$ levels gives at most $O(\bk^{30}L+\delta^{-1})$ nodes (and leaves) in the binary tree.

\medskip
\noindent\emph{Step 2: Stability within each leaf.}
On each leaf $J=[t_0,t_1]$, set $a:=\max(|J|,N^{-2})$. Then $a\le \delta$ (as $N^{-2}<N^{-1}\le\delta$) and $a^2 B(J)\lesssim 1$ (indeed, if $|J|\ge N^{-2}$ then $a^2B(J)=|J|^2B(J)\le 1$; if $|J|<N^{-2}$ then $B(J)\le C N^{2+3d_f}$ gives $a^2 B(J)\le C N^{-2+3d_f}=o(1)$). At the left endpoint $t_0$ of every leaf, record $(X_i(t_0),u_i(t_0))$ for each $i\in A$ on cubic coordinate grids of meshes $ab$ and $b$ in $\R^3$, respectively.

Consider any two groups sharing the same label set, dyadic tree, and leaf records. On any leaf $J=[t_0,t_1]$, both satisfy $a^2 B(J)\lesssim 1$ and $a^2\widetilde B(J)\lesssim 1$. Define $W_1(t):=\max_{i\in A}(|\Delta X_i(t)|/a+|\Delta u_i(t)|)$. By~\eqref{eq:modified}, $\|g_i\|_\infty\le b$, the secant bound~\eqref{eq:secantmatrix}, and $r^{-2}\tilde r^{-1}\le r^{-3}+\tilde r^{-3}$, we have almost everywhere on $J$:
\begin{align*}
 \frac{|\Delta X_i'|}{a}&\le \frac{|\Delta u_i|+2b}{a}\le \frac{W_1+2b}{a},\\
 |\Delta u_i'|&\le H|\Delta X_i|+\frac{C}{N}\sum_{j\in A\setminus\{i\}}\big(r_{ij}^{-3}+\tilde r_{ij}^{-3}\big)\big(|\Delta X_i|+|\Delta X_j|\big)
 \lesssim a\big(B(J)+\widetilde B(J)\big)W_1\lesssim \frac{W_1}{a}.
\end{align*}
Hence $W_1'\le C(W_1+b)/a$ almost everywhere on $J$, with $W_1(t_0)\le 2\sqrt 3\,b$ from the cubic grid meshes. Integrating by Gronwall over $|J|\le a$ yields $\sup_J W_1\le C' b$, which implies $|\Delta X_i|\le C' ab\le C'\delta b$ and $|\Delta V_i|\le |\Delta u_i|+2b\le (C'+2)b$, proving~\eqref{eq:polynet}.

\medskip
\noindent\emph{Step 3: Counting realized records.}
Encoding the dyadic tree shape costs at most $2$ bits per node (by preorder traversal), giving $2^{O(\bk^{30}L+\delta^{-1})}$ tree shapes. Fixing the vertex labels ($N^{O(1)}$ choices) and initial record at $t=0$ (bounded phase support and mesh $a_1 b\ge N^{-3}$ give $N^{O(1)}$ choices) costs $O(L)$ bits. Proceeding leaf by leaf from left to right along the $K=O(\bk^{30}L+\delta^{-1})$ leaves $J_1,\dots,J_K$ (with scales $a_r=\max(|J_r|,N^{-2})$), once a prefix of records on $J_1,\dots,J_r$ is fixed, Step 2 confines any realizing group at the right endpoint $t_r$ of $J_r$ to within $O(a_r b)$ in position and $O(b)$ in corrected velocity of a single fixed realizing group. Hence the next grid record at $t_r$ on meshes $(a_{r+1}b,b)$ has at most $C(1+a_r/a_{r+1})^{C}$ possibilities. Since $a_r/a_{r+1}\le 2^{|d_r-d_{r+1}|}$ (where $d_r$ is the tree depth of leaf $J_r$) and a depth-first Euler tour traverses each tree edge at most twice (so $\sum_{r=1}^{K-1}|d_r-d_{r+1}|\le 4K$), the product of transition counts is at most $\exp(C K)\le \exp(C(\bk^{30}L+\delta^{-1}))$. Choosing one realizing group per realized record (including at $s_0=0$) proves the first assertion.

\medskip
\noindent\emph{Step 4: The coarse polynomial net for endpoint pairs.}
Now take $\gamma_0=10^{-7}$, $\beta_0=\gamma_0/2$, $\lambda_*<\beta_0/10$, and assume every tree of $\lceil 4/\beta_0\rceil$ edges has product at most $N^2$. Form the connected components of the coarse strong graph $\{w_e>N^{\beta_0}\}$; each component has size at most $K_0^{\rm coarse}:=\lceil 4/\beta_0\rceil$ (independent of the fine parameters $\beta,\gamma$). Put $b_0:=N^{-1/2+2\gamma_0}$. Restoring or removing at most $O(K_0)$ edges of weight $\le N^{\beta_0}$ in~\eqref{eq:smoothmask} costs $O(\bk^{100}\sqrt{L N^{\beta_0}/N})=o(b_0)$ (for $\kappa$ small), so on each coarse component $A_0$, moving all non-coarse internal edges ($w_e\le N^{\beta_0}$) into $g_i$ keeps $\|g_i\|_\infty\le b_0$ in~\eqref{eq:modified} while retaining only edges with $w_e>N^{\beta_0}\gg N^{2\lambda}$, every one of which is isolated by Proposition~\ref{p:local}\ref{it:large}.

Each coarse component $A_0$ is one of two types:
\begin{itemize}
 \item \emph{$A_0$ contains a binary $e\in\tinyset$:} since $\lambda_*<\beta_0/10$,~\eqref{eq:Ptestloc} bounds every neighbour of $e$ by $N^{\lambda_*}\ll N^{\beta_0}$, so $A_0$ consists solely of the binary $e$. Cover $A_0$ by recording its initial centre and $S$-scaled relative phases on a cubic grid of mesh $N^{-4}$ (at most $N^{O(1)}$ cells). Since $b_0/S=N^{-1/6+2\gamma_0}\ll \bk^{-5P_1}$ and $N^{-4}\ll \bk^{-5P_1}$ (for $\kappa$ small), Lemma~\ref{l:binarytube} and~\eqref{eq:tracked} guarantee that any two histories in the same cell differ by $O(\bk^{P_1}(N^{-4}S+b_0))=o(b_0)$ in physical phase throughout $[0,s_0]$.
 \item \emph{$A_0$ contains no binary:} every retained edge is an isolated passage. Run Steps 1--3 with $\delta=1$, $b=b_0$, and only the retained edges inside $B(J)$ in~\eqref{eq:steps}. Because only passages enter $B(J)$, Step 1 requires only $O(1)$ splits per level (with constant depending solely on $K_0^{\rm coarse}=\lceil 4/\beta_0\rceil$, independent of $\kappa$ and the fine parameters), giving $O(L)$ nodes and hence at most $N^{C}$ codes.
\end{itemize}
Include the fixed vertex labels and retained edge subsets of the one or two coarse components containing the two designated endpoints in the code (encoding the two components separately if they are distinct), and select one \emph{jointly} realizing history per nonempty code. This yields at most $N^{C_4}$ joint endpoint representatives (with $C_4$ depending only on $\beta_0$, the support, time, and field bounds) achieving phase error $O(b_0)$ and preserving all pairwise estimates for the actual endpoint distance even when no mutual force between the two components was retained.
\end{proof}

\subsection{Uniform tests against independent characteristics}\label{s:probe}

We now apply exponential concentration over the fine net of Lemma~\ref{l:poly} to control the discrete force sums of the independent Vlasov characteristics $(Y_j,U_j)$ along arbitrary sample-dependent probe trajectories (see Figure~\ref{fig:adaptive_net}(b)).

By transport and Liouville volume preservation, the $N$ independent characteristics solving~\eqref{eq:introVP} have common density $f_t$ at every $t\in[0,T]$. Fix a deterministic list of at most $N$ spatial scales $R$ in the range
\begin{equation}\label{eq:scale}
 N^{-1/2+\gamma}\le R\le N^{-1/2+2\gamma}\,.
\end{equation}
A \emph{probe} at scale $R$ is any member path $X$ of any group from the first family of Lemma~\ref{l:poly} on an interval $[0,s]\subseteq[0,T]$ (possibly a restriction of a longer controlled prefix) satisfying
\begin{equation}\label{eq:gscale}
 \max_i\sup_{[0,s]}|g_i|\le R L^2\,.
\end{equation}
Notice that $X$ may depend arbitrarily on the entire initial sample. For each characteristic $(Y_j,U_j)$, define the relative distance, clipped speed, and adaptive spatial cutoff
\begin{equation*}
 r_j=|X-Y_j|,\qquad
 b_j=\min\!\big(1,\,\max(\sqrt R,|X'-U_j|)\big),\qquad
 d_j=R/b_j.
\end{equation*}
Thus $R\le d_j\le\sqrt R$. This cutoff is used purely in the independent-sample integrals below.

\begin{proposition}\label{p:test}
There exist Borel events of probability at least $1-\exp(-N^\gamma)$ for all sufficiently large $N$ on which the following bounds hold simultaneously for all listed scales $R$, all $0\le s\le T$, all probes $X$ at scale $R$, and all intervals $J'\subset[0,s]$ of length at most $h$. Writing $\cA=\{j:r_j(t)\le 10d_j(t)\text{ for some }t\in J'\}$, we have
\begin{align}
 \#\cA &\le C N R^2 h, \label{eq:count}\\
 \frac1N\sum_j\int_{J'\cap\{r_j\ge d_j\}} r_j^{-\nu}\dd t
 &\le
 \begin{cases}
 C h &(\nu=2),\\
 C Lh &(\nu=3),
 \end{cases} \label{eq:abs}\\
 \left|\frac1N\sum_j\int_{J'\cap\{r_j\ge d_j\}} (-K)(X-Y_j)\dd t
          -\int_{J'} E(t,X)\dd t\right|
 &\le C R L h . \label{eq:signed}
\end{align}
Moreover, for each individual characteristic, we have the deterministic bounds
\begin{equation}\label{eq:single}
 \int_{[0,s]\cap\{r_j\ge d_j/2\}} r_j^{-2}\dd t\le C L/R,\qquad
 \int_{[0,s]\cap\{r_j\ge d_j/2\}} r_j^{-3}\dd t\le C L/R^2 .
\end{equation}
\end{proposition}

\begin{proof}
\emph{Step 1: Occupation durations and hitting probabilities.}
Fix a deterministic probe $X$ and suppress the index $j$. Partition $[\sqrt R,1]$ into the $O(L)$ dyadic shells $b\asymp Q:=\{Q/2<b\le Q\}$ ($Q=2^{-n}$). We first claim that for every such $Q$ and every $p\ge R/(2Q)$,
\begin{equation}\label{eq:duration}
 |\{t\in[0,s]:b\asymp Q,\ r\le p\}|\le C p/Q .
\end{equation}
If $Q\le 2\sqrt R$, then $p/Q\ge R/(2Q^2)\ge 1/8\ge s/8$, so~\eqref{eq:duration} is trivial. If $Q>2\sqrt R$, then $b>Q/2>\sqrt R$ forces $|X'-U|=b>Q/2$ (or $|X'-U|\ge 1>Q/2$ when $b=1$). For $p>Q$ we again have $p/Q>1\ge s$; for $p\le Q$, Proposition~\ref{p:occupation} applies to the controlled path $X$ and the characteristic $Y$ (note $Q>2\sqrt R\ge 2N^{-1/4+\gamma/2}\gg U_{\min}$), deleting $O(1)$ intervals of radius $C_2/(NQ^3)$. Since $NRQ\ge N R^{3/2}\ge N^{1/4}\gg 1$, we have $(NQ^3)^{-1}=(NRQ)^{-1}\cdot R/Q^2\ll p/Q$, so the deleted intervals contribute $o(p/Q)$ and Proposition~\ref{p:occupation} gives~\eqref{eq:duration}. On the set $B_Q:=\{t\in[0,s]:r\ge d/2,\ b\asymp Q\}$, we have $r\ge R/(2Q)$ (so $\{r<R/(2Q)\}\cap B_Q=\varnothing$), whence~\eqref{eq:duration} gives $|B_Q\cap\{r\le p\}|\le Cp/Q$ for \emph{all} $p>0$. Applying~\eqref{eq:orderedimpulse} with cutoff $R/(2Q)$ and summing over the $O(L)$ shells yields~\eqref{eq:single} deterministically (even for random probes):
\[
 \int_{[0,s]\cap\{r\ge d/2\}}r^{-\nu}\dd t
 \lesssim \sum_{\sqrt R\le Q\le 1}\frac{(R/Q)^{1-\nu}}{Q}
 = \begin{cases}
  \sum_Q R^{-1}\lesssim L/R & (\nu=2),\\
  \sum_Q Q/R^2\lesssim R^{-2}\le L/R^2 & (\nu=3).
 \end{cases}
\]

Next, for any closed subinterval $J'\subset[0,s]$ of length $|J'|\le 2h$ and $p=40R/Q$, we prove the hitting probability bound
\begin{equation}\label{eq:grid}
 \pr\{\exists t\in J': b\asymp Q,\ r\le p\}
 \le C\big(1+\bk^{101}Q^{-1}+hQ/p\big)Q^3p^3\,.
\end{equation}
Consider two cases for the dyadic scale $Q$:
\begin{itemize}
 \item \emph{Case $Q<1$:} By~\eqref{eq:modified}, the impulse stop~\eqref{eq:impstop}, and the binary bound~\eqref{eq:tracked}, the corrected velocity $u$ of $X$ has total variation $\TV_{J'}u\le H|J'|+\sum_{k\in A\setminus\{i\}}I_{ik}\le C\bk^{100}$ (note that the $O(1)$ retained neighbours have impulse $\le \bk^{100}$ by~\eqref{eq:impstop}). Partition $J'$ into $O(1+\bk^{100}Q^{-1}+h/\min(Q,p/Q))=O(1+\bk^{101}Q^{-1}+hQ/p)$ deterministic subintervals $I=[t_-,t_+]$ of length at most $\min(Q,p/Q)$ on each of which $\osc_I u\le Q$. If a hit $t\in I$ occurs with $b(t)\le Q<1$, then $|X'(t)-U(t)|\le Q$; since $|g|\le RL^2=o(\sqrt R)=o(Q)$ and $|U'|=|E|\le M$, the relative speed stays $O(Q)$ throughout $I$, forcing $|X(t_-)-Y(t_-)|\le p+CQ|I|\lesssim p$ and $|X'(t_-)-U(t_-)|\lesssim Q$ at the left endpoint $t_-$. Since $f_{t_-}\le F$, each subinterval has probability $O(p^3 Q^3)$.
 \item \emph{Case $Q=1$:} Partition $J'$ into $O(1+h/p)$ subintervals $I=[t_-,t_+]$ of length at most $p$. By~\eqref{eq:travel}, $\int_I|X'|\dd\tau\le C(p+N^{-1})\lesssim p$ (as $p=40R\gg N^{-1}$), while $|U|\le C$ on the compact support; hence a hit $r(t)\le p$ on $I$ forces $|X(t_-)-Y(t_-)|\lesssim p$, which has spatial probability $O(p^3)=O(p^3 Q^3)$.
\end{itemize}
Summing over all subintervals proves~\eqref{eq:grid}. Summing~\eqref{eq:grid} over dyadic $Q\in[\sqrt R,1]$ with $pQ=40R$ yields
\[
 \pr\{\exists t\in J': r\le 20d\}
 \lesssim \sum_{\sqrt R\le Q\le 1}\left(1+\frac{\bk^{101}}{Q}+\frac{hQ^2}{R}\right)R^3
 \lesssim R^3\left(1+\frac{\bk^{101}}{\sqrt R}+\frac{h}{R}\right)
 = O(R^2 h),
\]
since $\bk^{101}\sqrt R\ll h=L^{-4/5}$ (for $\kappa$ small enough that $101\kappa<1/4-\gamma$).

\medskip
\noindent\emph{Step 2: Exponential concentration for a fixed probe.}
Set $D_a:=J'\cap\{r\ge ad\}$ and $A:=\int_{D_{1/2}}r^{-2}\dd t$, and form the $\R^6$-valued i.i.d.\ random vectors
\[
 Z_j=\left(R^{-1}\ind_{\{\exists t\in J':\,r_j\le 20d_j\}},\
       A_j,\ R\int_{D_{1/2}}r_j^{-3}\dd t,\
       -\int_{D_1} K(X-Y_j)\dd t\right).
\]
Step 1 gives $\E Z^{(1)}\lesssim R^{-1}\cdot R^2 h=Rh$, and spatial integration against bounded compactly supported $f_t$ gives
\[
 \E Z^{(2)}\lesssim h,\qquad
 \E Z^{(3)}\lesssim R h\log(C/R)\lesssim R L h.
\]
For $Z^{(4)}$, note that for each fixed $(t,w)$ the cutoff radius $R/b(t,w)$ is independent of $y$, so oddness of $K$ cancels $f_t(X(t),w)$ on the ball $\{|X(t)-y|<R/b(t,w)\}$. Using $|f_t(y,w)-f_t(X(t),w)|\lesssim |y-X(t)|$ on the compact velocity support $\{|w|\le C_0\}$ yields
\[
 \left|\E Z^{(4)}-\int_{J'}E(t,X)\dd t\right|
 \lesssim \int_{J'}\int_{|w|\le C_0}\int_{|X-y|<R/b}|X-y|^{-1}\dd y\dd w\dd t
 \lesssim \int_{J'}\int_{|w|\le C_0}\frac{R^2}{b^2}\dd w\dd t
 \lesssim h R^2,
\]
because $b^{-2}\le 1+|X'-w|^{-2}$ is uniformly integrable over $\{|w|\le C_0\}$.

By~\eqref{eq:single}, every scalar coordinate satisfies $|Z^{(\alpha)}|\le M_{\max}:=CL/R$ (since $|Z^{(2)}|,|Z^{(3)}|,|Z^{(4)}|\le 2A$ on $D_{1/2}$ where $r\ge R/2$). Moreover, $\E(Z^{(1)})^2\lesssim R^{-2}\cdot R^2 h=h$. On each shell $B_Q=D_{1/2}\cap\{Q/2<b\le Q\}$, the velocity support has volume $O(Q^3)$ (using compact velocity support when $Q=1$), so spatial integration from $R/(2Q)$ gives $\E\int_{B_Q}r^{-3}\dd t\lesssim hLQ^3$. Applying the squared bound of~\eqref{eq:orderedimpulse} on $B_Q$ and Minkowski's inequality over the shells yields
\[
 \E\left(\int_{B_Q}r^{-2}\dd t\right)^2
 \lesssim Q^{-1}\E\int_{B_Q}r^{-3}\dd t \lesssim hL Q^2
 \;\Longrightarrow\;
 (\E A^2)^{1/2}\lesssim \sum_Q\sqrt{hL}\,Q \lesssim \sqrt{hL}.
\]
Thus every centred scalar coordinate $\widetilde Z=Z^{(\alpha)}-\E Z^{(\alpha)}$ satisfies $|\widetilde Z|\le 2M_{\max}=2CL/R$ and $\E\widetilde Z^2\le ChL$. Setting $z=\pm c_1 R/L$ with $c_1>0$ small ensures $|z\widetilde Z|\le 1$, so $e^x\le 1+x+x^2$ ($|x|\le 1$) gives $\E e^{z\widetilde Z}\le 1+z^2\E\widetilde Z^2\le \exp(C z^2 hL)$. Multiplying over the $N$ independent copies and applying Markov's inequality at deviation $Rh$ in both signs (cf.~Bernstein's inequality~\cite[Theorem~2.9.5]{vershynin}) yields failure probability at most
\[
 12\exp\!\left(-c_1\frac{R}{L}\cdot N Rh + C\left(c_1\frac{R}{L}\right)^2 N hL\right)
 \le 12\exp\!\left(-c\frac{N R^2 h}{L}\right)
\]
for $c_1$ sufficiently small.

\medskip
\noindent\emph{Step 3: Uniformity over random probes and intervals.}
For every prefix endpoint $s_0$ on the time grid of step $N^{-20}$ (including $s_0=0$) and every listed scale $R$, invoke the fine net of Lemma~\ref{l:poly} with $b=R L^2$ and $\delta=c_0 L^{-2}$ ($c_0>0$ small). This produces at most $\exp(C(\bk^{30}L+L^2))$ deterministic representatives $X_*$ per $(s_0,R)$ satisfying
\begin{equation}\label{eq:repr}
 \sup_{[0,s_0]} |X-X_*|\le R/10,\qquad \sup_{[0,s_0]}|X'-X_*'|\le C R L^2.
\end{equation}
Intersect the probability-$1$ compact-support event with the Step 2 events over all representatives $X_*$, all $\le N$ listed scales $R$, all $\le TN^{20}+1$ grid endpoints $s_0$, and all $\le (TN^{20}+1)^2$ closed grid intervals $J_*\subset[0,s_0]$ of length $\le 2h$ (including singletons). Each hitting event is Borel by continuity on compact intervals and the restricted integrals are Borel by Fubini/Tonelli. Since $N R^2\ge N^{2\gamma}$ and $30\kappa<\gamma$, the union bound costs at most
\[
 N^{O(1)}\exp\!\big(C(\bk^{30}L+L^2)-c N^{2\gamma}h/L\big)\le \exp(-N^\gamma)
\]
for large $N$.

Now take an arbitrary probe $X$ on $[0,s]$ and any interval $J'\subset[0,s]$ with $|J'|\le h$ (replacing $J'$ by its closure without changing integrals or enlarging $\cA$). Round $s$ down to $s_0=\lfloor sN^{20}\rfloor N^{-20}$, pick the representative $X_*$ of $X|_{[0,s_0]}$ satisfying~\eqref{eq:repr}, and round $J'$ outward to a grid interval $J_*\subset[0,s_0]$ of length $\le h+2N^{-20}\le 2h$ (taking $J_*=\{s_0\}$ if $J'\subset[s_0,s]$). For any $t\in J'$, set $t'=\min(t,s_0)\in J_*$ (so $0\le t-t'\le N^{-20}$). On $[t',t]$,~\eqref{eq:physical}, the minimum-distance bound $r_{i\ell}\ge N^{-1-d_f}$ from Lemma~\ref{l:poly} (yielding $|V_i'|\le N\cdot N^{-1}(N^{1+d_f})^2=N^{2+2d_f}$), and the speed bound $|V_i|\le CN^{d_f/2}$ from~\eqref{eq:travel} bound position and velocity increments by $O(N^{-17})$. Combining this with~\eqref{eq:repr} gives
\[
 |r_j(t)-r_j^*(t')|\le \frac{R}{10}+O(N^{-17})\le \frac{R}{5},\qquad
 |b_j(t)-b_j^*(t')|\le C RL^2 + O(N^{-17}) = o(\sqrt R) = o(b_j(t)),
\]
so $d_j^*(t')/d_j(t)=1+o(1)$ uniformly. Consequently:
\begin{itemize}
 \item $r_j(t)\le 10 d_j(t)\implies r_j^*(t')\le 20 d_j^*(t')$, transferring~\eqref{eq:count} from $X_*$ on $J_*$;
 \item $r_j(t)\ge d_j(t)\implies r_j^*(t')\ge d_j^*(t')/2$ with $r_j(t)\asymp r_j^*(t')$, while any sliver $J'\setminus J_*$ or $J_*\setminus J'$ has length $\le 2N^{-20}$ and integrand $\le R^{-3}$ (costing $O(N^{-20}R^{-3})=o(RLh)$), proving~\eqref{eq:abs};
 \item for~\eqref{eq:signed}, splitting off the $O(N^{-20}R^{-2})$ slivers and discarding the representative's close set $\cA_*=\{j:\exists\tau\in J_*,\,r_j^*(\tau)\le 20d_j^*(\tau)\}$ (of size $\#\cA_*\lesssim N R^2 h$) on both sides costs $O(N^{-1}\cdot\#\cA_*\cdot L/R)=O(RLh)$ by~\eqref{eq:single}. On $j\notin\cA_*$ and $J'\cap J_*$, both cutoffs retain the full interval with $r_j\asymp r_j^*\ge 10R$, so~\eqref{eq:secantmatrix},~\eqref{eq:repr}, the Step 2 bound for $Z^{(3)}$, and Lipschitzness of $E$ yield
 \begin{align*}
  &\frac1N\sum_{j\notin\cA_*}\int_{J'\cap J_*}\big|K(X-Y_j)-K(X_*-Y_j)\big|\dd t
  + \int_{J'\cap J_*}\big|E(t,X)-E(t,X_*)\big|\dd t\\
  &\qquad \lesssim \frac{R}{N}\sum_j\int_{J_*\cap\{r_j^*\ge d_j^*/2\}}(r_j^*)^{-3}\dd t + Rh
  \lesssim R L h,
 \end{align*}
 proving~\eqref{eq:signed}. \qedhere
\end{itemize}
\end{proof}

\subsection{Improvement of the primitive bound}\label{s:bulk}

Armed with Proposition~\ref{p:test}, we now prove that on every controlled prefix the masked exterior-primitive stop~\eqref{eq:smoothmask} holds \emph{strictly} (in fact with half its constant $C_1$), and deduce the uniform phase and impulse envelope~\eqref{eq:truebounds}.

\begin{proposition}\label{p:bulk}
On the event of Proposition~\ref{p:test} for the scales $2^jN^{-1/2+\gamma}$, $j\ge0$, in \eqref{eq:scale}, the bound \eqref{eq:smoothmask} holds strictly on every controlled prefix, for $C_1$ sufficiently large. Moreover, for each $i$ and every $A$ containing its strong neighbours at $s$, with $i\notin A$ and $\#A<2K_0$,
\begin{equation}\label{eq:remainder}
 \left|\int_0^t
  \left(\sum_{j\notin A\cup\{i\}}F_{ij}(u)-E(u,X_i(u))\right)\dd u\right|
 \le \tfrac12 C_1 L\sqrt h\,\varrho(t)\quad(0\le t\le s)\,.
\end{equation}
The nonstrong impulses at any vertex have bounded sum. Uniformly in $i$,
\begin{equation}\label{eq:truebounds}
 \sup |X_i|\le C,\quad
 \sup |V_i|+\TV V_i+\sum_{j\ne i}I_{ij}\le C N^{d_f/2},\quad
 \min_{j\ne i}\inf r_{ij}\ge N^{-1-d_f}\,.
\end{equation}
\end{proposition}

\begin{proof}
\emph{Step 1: Strong-component sizes and arm sums.}
As noted in Section~\ref{s:stops}, any strong connected component ($w_e>N^\beta$) has size at most $K_0=\lceil 4/\beta\rceil$, since a larger one would contain a $K_0$-edge tree of product $>N^{\beta K_0}\ge N^4$, contradicting~\ref{it:tree}. For any family of arms starting at $i$ that are pairwise disjoint off $i$, let $a_1,\dots,a_M\in[0,1]$ be their weight products clipped at $1$, and set $S=\sum_{r=1}^M a_r$. Taking $m'=\lfloor L\rfloor$, summing over ordered $m'$-tuples of distinct arms and applying~\ref{it:arms} gives
\begin{align*}
 (S-m')_+^{m'}
 &\le \prod_{r=0}^{m'-1}(S-r)_+
 \le \sum_{\text{distinct }r_1,\dots,r_{m'}}\prod_{q=1}^{m'}a_{r_q}
 \le m'!\,N^{C_*}
 \le (m')^{m'}N^{C_*}\\
 &\;\Longrightarrow\;
 S\le m'\big(1+N^{C_*/m'}\big)\lesssim L.
\end{align*}
Taking all length-$1$ arms $ij$ gives
\begin{equation}\label{eq:row}
 \sum_{j\ne i}\min(1,w_{ij})\le C L .
\end{equation}
For each $j$, define $W_j:=\max_{k\ne j}w_{jk}$ and choose a maximizer $k(j)$. If $W_j>N^\beta$, then $j$ and $k(j)$ lie in the same strong component (of size $\le K_0$). Colouring each length-$2$ arm $ijk(j)$ (with $W_j>N^\beta$ and $k(j)\ne i$) by the rank of $j$ in label order within its strong component partitions these arms into at most $K_0$ classes that are pairwise disjoint off $i$ (since $j$ uniquely determines its component and rank, and any two arms in the same colour class come from distinct strong components!). Summing the arm bound over the $K_0$ colours yields
\begin{equation}\label{eq:row2}
 \sum_{\substack{j\ne i,\ W_j>N^\beta\\ k(j)\ne i}}
       \min(1,w_{ij}W_j)\le C L .
\end{equation}

\medskip
\noindent\emph{Step 2: Trajectory shifts relative to independent characteristics.}
For each label $j$, apply~\eqref{eq:prebulk} to its strong component (or remove only its $<K_0$ strong neighbours from~\eqref{eq:smoothmask}). Writing $V_j(t)-U_j(t)=\int_0^t(E(u,X_j)-E(u,Y_j))\dd u+\sum_{k\text{ strong}}\int_0^t F_{jk}\dd u + g_j(t)$ and integrating once more in time, the strong impulses contribute at most $K_0\cdot\bk^{100}\sqrt{L W_j/N}\,\ind_{\{W_j>N^\beta\}}$, while integrating the bound~\eqref{eq:prebulk} over $[0,t]$ gains a factor $h$ from $\int_0^t e^{u/h}\dd u\le h e^{t/h}$ and costs $O(C_1 L h^{3/2}\varrho(t))+o(\varrho(t))=o(\varrho(t))$ (since $Lh^{3/2}=L^{-1/5}\to 0$ for fixed $C_1$ as $N\to\infty$). Gronwall's inequality for the Lipschitz field $E$ therefore yields
\begin{equation}\label{eq:shift}
 |X_j(t)-Y_j(t)|\le o(\varrho(t))+\Delta_j,\qquad
 \Delta_j=C\bk^{100}\sqrt{L W_j/N}\,\ind_{\{W_j>N^\beta\}},\quad t\le s\,.
\end{equation}

\medskip
\noindent\emph{Step 3: Short-interval force remainder.}
Fix an index $i$, an admissible set $A$ ($\#A<2K_0$, containing all strong neighbours of $i$), and a subinterval $J'\subset[0,s]$ of length $|J'|\le h$ ending at $\sigma\le T\le 1$. Because $1/h=L^{4/5}=o(L)$, choosing $j=\lceil\sigma/(h\log 2)\rceil$ selects a listed scale $R=2^j N^{-1/2+\gamma}\in[\varrho(\sigma),2\varrho(\sigma)]$ inside~\eqref{eq:scale}. On the strong component of $i$ restricted to $[0,\sigma]$,~\eqref{eq:prebulk} gives $|g_p|\le C_1 L\sqrt h\,\varrho(\sigma)+o(N^{-1/2+\gamma})\le R L^2$ for large $N$, so $X_i$ is a probe at scale $R$ on $[0,\sigma]$. Set $r_j=|X_i-Y_j|$ and define the exceptional index set
\[
 S_1:=\cA\cup(A\cup\{i\})\cup\{j\ne i:w_{ij}\ge 1\}
 \cup\{j\ne i:W_j>N^\beta,\ k(j)\ne i,\ w_{ij}W_j\ge N^{-\beta/2}\}.
\]
By~\eqref{eq:row}--\eqref{eq:row2}, the third and fourth sets have cardinalities at most $CL$ and $CL N^{\beta/2}$ respectively, so~\eqref{eq:count} gives $\#S_1\le C N R^2 h + 2K_0 + C L N^{\beta/2}\lesssim N R^2 h$ (as $N R^2 h\ge N^{2\gamma}L^{-4/5}\gg L N^{\beta/2}$ since $\beta=\gamma/2$). We split the remainder integral over $J'$ into the signed probe error~\eqref{eq:signed} plus the contributions of $j\in S_1$ and $j\notin S_1$:
\begin{itemize}
 \item \emph{Terms $j\in S_1$:} Removing the retained characteristic integrals for $j\in S_1$ from~\eqref{eq:signed} costs at most $N^{-1}\cdot\#S_1\cdot CL/R\lesssim R L h$ by~\eqref{eq:single}. For the actual particle terms $j\in S_1\setminus(A\cup\{i\})$, every such edge has $w_{ij}\le N^\beta$ (hence lies outside $\tinyset$, since binaries satisfy $w_b\gtrsim N^{1/3}\bk^{-4}/L\gg N^\beta$). Splitting at $w_{ij}=1$ and applying the impulse bound of~\eqref{eq:trace} (which carries no $\bk^C$ loss!), Cauchy--Schwarz on $\{w_{ij}<1\}$, and~\eqref{eq:row} yields
 \begin{align*}
  \sum_{j\in S_1\setminus(A\cup\{i\})} I_{ij}(J')
  &\le C\sqrt{\frac{L}{N}}\left(\sqrt{\#S_1\sum_{w_{ij}<1}w_{ij}} + \#\{w_{ij}\ge 1\}\,N^{\beta/2}\right)\\
  &\le C\sqrt{\frac{L}{N}}\Big(\sqrt{L\,\#S_1}+L N^{\beta/2}\Big)
  \le C' R L\sqrt h,
 \end{align*}
 since $L^{3/2}N^{-(1-\beta)/2}=o(R L\sqrt h)$ ($\beta<\gamma$).

 \item \emph{Terms $j\notin S_1$:} Here $r_j>10d_j\ge 10R$ throughout $J'$, so $\{r_j\ge d_j\}$ retains all of $J'$. Whenever $\Delta_j>0$, we have $W_j>N^\beta$ and $k(j)\ne i$ (as $j\notin A$), so $j\notin S_1$ implies $w_{ij}W_j<N^{-\beta/2}$. Applying~\eqref{eq:trace} gives $r_{ij}^{-1}\lesssim \sqrt{N L w_{ij}}$ (since $w_{ij}\le N^\beta<N^{2\lambda}$ is nonisolated or has $\theta=o(1)$ by Lemma~\ref{l:pulse}, so $a_{ij}^+=O(1)$), hence
 \[
  \frac{\Delta_j}{r_{ij}}\pk \sqrt{w_{ij}W_j} < N^{-\beta/4}\ll \frac14.
 \]
 Together with~\eqref{eq:shift} (for large $N$ depending on $C_1$), we obtain $|r_{ij}-r_j|\le |X_j-Y_j|\le R+r_{ij}/4\le r_j/10+r_{ij}/4$, so $r_{ij}\asymp r_j$ on $J'$. Using the secant inequality~\eqref{eq:secantmatrix},~\eqref{eq:abs} ($\nu=3$), $D_{ij}(J')\le A_0 L w_{ij}$, $\sqrt{W_j}\le W_j N^{-\beta/2}$ (on $\{W_j>N^\beta\}$), and~\eqref{eq:row2} yields
 \begin{align*}
  \sum_{j\notin S_1}\int_{J'}\big|F_{ij}+N^{-1}K(X_i-Y_j)\big|\dd t
  &\lesssim \frac{o(R)}{N}\sum_{j\notin S_1}\int_{J'}r_j^{-3}\dd t
            + \sum_{\substack{j\notin S_1,\,W_j>N^\beta\\ k(j)\ne i}}\Delta_j D_{ij}(J')\\
  &\lesssim o(R)Lh + \bk^{100}L^{3/2}N^{-(1+\beta)/2}\sum_{\substack{j\ne i,\,W_j>N^\beta\\ k(j)\ne i}}\min(1,w_{ij}W_j)\\
  &\lesssim o(R)Lh + \bk^{100}L^{5/2}N^{-(1+\beta)/2}
   = o(R L\sqrt h).
 \end{align*}
\end{itemize}
Combining the two sums with~\eqref{eq:signed} shows that the integral in~\eqref{eq:remainder} over $J'$ is bounded by $C_2 L\sqrt h\,\varrho(\sigma)$, where $C_2$ is independent of $C_1$ for large $N$ (the constants in Proposition~\ref{p:occupation}, Lemma~\ref{l:poly}, and Proposition~\ref{p:test} are independent of $C_1$ because $C_1 L\sqrt h\,\varrho(T)=o(U_{\min})$).

\medskip
\noindent\emph{Step 4: Geometric summation and~\eqref{eq:truebounds}.}
Partition $[0,t]$ ($t\le s$) backward from $t$ into subintervals of length $h$ (shortening only the earliest). Summing the Step 3 bound over these intervals gives
\[
 \left|\int_0^t\left(\sum_{j\notin A\cup\{i\}}F_{ij}(u)-E(u,X_i(u))\right)\dd u\right|
 \le \sum_{m=0}^\infty C_2 L\sqrt h\,\varrho(t)e^{-m}
 = \frac{C_2}{1-e^{-1}}L\sqrt h\,\varrho(t).
\]
Choosing $C_1>2C_2/(1-e^{-1})$ establishes~\eqref{eq:remainder}. Comparing~\eqref{eq:remainder} (with $A$ equal to the strong neighbours of $i$) with the interpolated mask~\eqref{eq:smoothmask} differs by at most $K_0$ nonstrong neighbours ($N^\beta/2\le w_{ij}\le N^\beta$), which contribute at most $K_0\cdot C\sqrt{L N^\beta/N}=o(N^{-1/2+\gamma})$, strictly improving~\eqref{eq:smoothmask}.

Finally, taking $A$ to be the strong neighbours of $i$, on each $h$-interval $J'$ the Step 3 decomposition with~\eqref{eq:abs} ($\nu=2$) and $r_{ij}\asymp r_j$ off $S_1$ gives
\[
 \sum_{j\notin A\cup\{i\}}I_{ij}(J')
 \lesssim R L\sqrt h + \frac{1}{N}\sum_{j\notin S_1}\int_{J'}r_j^{-2}\dd t
 \lesssim R L\sqrt h + h \lesssim h.
\]
Summing over at most $1+T/h$ intervals shows that the total nonstrong impulse at $i$ is $O(1)$. Adding the at most $K_0$ strong impulses—each bounded by $O(N^{d_f/2})$ by~\eqref{eq:pheight},~\eqref{eq:tracked}, and Lemma~\ref{l:weight}—gives $\sum_{j\ne i}I_{ij}\le CN^{d_f/2}$ and hence $\TV V_i\le\sum_{j\ne i}I_{ij}\le CN^{d_f/2}$. Together with the position bound,~\eqref{eq:travel} ($\sup|V_i|\le C N^{d_f/2}$), and the minimum-distance bound $r_{ij}\ge N^{-1-d_f}$ from Lemma~\ref{l:poly}, this proves~\eqref{eq:truebounds}.
\end{proof}

\subsection{Tests along paths}\label{s:kernels}

We adopt the separation and path-integral framework of~\cite{coulomb}, allowing the short-time displacement bound~\eqref{eq:travel} produced by Newtonian velocity spikes; all implicit constants below are uniform for fixed bounds on the support, the smooth field, and the indicated displacements.

\begin{lemma}\label{l:separation}
Let $a,b\in[-\bar T,T]$. Suppose that $y$ is a vector-valued function with absolutely continuous derivative on the interval between $a$ and $b$ satisfying
\begin{equation*}
 y(a)=0,\qquad y'(a)=v,\qquad |y''(t)|\le D_0(t)|y(t)|
 \quad\text{almost everywhere}.
\end{equation*}
Then we have
\begin{equation}\label{eq:lowerflow}
 |y(b)-(b-a)v|\le |b-a|\,|v|/15 .
\end{equation}
In particular, for any $t\ne t'$, the joint density of the two positions $Y(t)$ and $Y(t')$ of an independent characteristic is at most
\begin{equation}\label{eq:twotime}
 C|t-t'|^{-3}.
\end{equation}
\end{lemma}

\begin{proof}
For $a=b$ the bound~\eqref{eq:lowerflow} is trivial. For $a\ne b$, let $I$ be the closed interval between $a$ and $b$, and define $M:=\sup_{t\in I\setminus\{a\}}|y(t)|/|t-a|<\infty$ (finite since $y(a)=0$ and $y'$ is continuous on $I$). Integrating $y''$ twice from $a$ to $t\in I\setminus\{a\}$ (in either direction of time) yields
\[
 y(t)-(t-a)v=\int_a^t(t-s)y''(s)\dd s,
\]
so by $|y''(s)|\le D_0(s)|y(s)|\le M D_0(s)|s-a|$ and the elementary bound
\[
 \frac{|t-s|\,|s-a|}{|t-a|}
 \le \min(|t-s|,|s-a|)
 \le s+\bar T
 \qquad(s\text{ between }a\text{ and }t,\ D_0(s)=0\text{ for }s<0),
\]
we obtain from~\eqref{eq:fieldnorm} that
\[
 \frac{|y(t)-(t-a)v|}{|t-a|}
 \le M\int_{\min(a,t)}^{\max(a,t)}\frac{|t-s|\,|s-a|}{|t-a|}D_0(s)\dd s
 \le M\int_0^T(s+\bar T)D_0(s)\dd s
 \le \frac{M}{16}.
\]
Taking the supremum over $t\in I\setminus\{a\}$ gives $M-|v|\le M/16$, hence $M\le\frac{16}{15}|v|$, and inserting this back at $t=b$ proves $|y(b)-(b-a)v|\le \frac{1}{15}|b-a|\,|v|$, establishing~\eqref{eq:lowerflow}.

For~\eqref{eq:twotime}, fix $t\ne t'$ and condition on the position $x=Y(t)$. For any two characteristics starting from $(x,v_1)$ and $(x,v_2)$ at time $t$, their difference $y(\tau)=Y_1(\tau)-Y_2(\tau)$ satisfies $y(t)=0$, $y'(t)=v_1-v_2$, and $|y''(\tau)|=|E(\tau,Y_1(\tau))-E(\tau,Y_2(\tau))|\le D_0(\tau)|y(\tau)|$. Applying~\eqref{eq:lowerflow} with $a=t$, $b=t'$ gives
\[
 |Y_1(t')-Y_2(t')|
 \ge |t'-t|\,|v_1-v_2| - \frac{1}{15}|t'-t|\,|v_1-v_2|
 = \frac{14}{15}|t-t'|\,|v_1-v_2|.
\]
Hence the smooth map $v\mapsto Y(t')$ (at fixed $Y(t)=x$) is globally injective with differential expanding every tangent vector by at least $\frac{14}{15}|t-t'|$, so its Jacobian determinant has magnitude at least $(\frac{14}{15}|t-t'|)^3$. Changing variables from $(Y(t),U(t))$ (which has bounded joint density $f_t\le F$ by Liouville preservation, including on $[-\bar T,0]$ under free transport) to $(Y(t),Y(t'))$ yields a joint density bounded by $F(\frac{15}{14})^3|t-t'|^{-3}$, proving~\eqref{eq:twotime}.
\end{proof}

Note that the same lower bound~\eqref{eq:lowerflow} remains valid when both trajectories share the same prescribed integrable additional acceleration, and when both phases are translated by the same vector at finitely many fixed times in monotone order between $a$ and $b$ (since position and velocity differences remain continuous across those jump times). On steps of arbitrary direction, Gronwall's inequality implies that the characteristic phase map and its inverse are Lipschitz with constants at most $\exp(Cl)$ for total elapsed length $l$. These observations apply purely to comparison trajectories and introduce no new force in~\eqref{eq:physical}.

Let $J\subset[-\bar T,T]$ be an interval, let $0<b<1/2$, and let $X,Z$ be fixed bounded Lipschitz paths whose displacements over any time gap $d$ satisfy $|X(t)-X(t')|+|Z(t)-Z(t')|\le C(d+b)$ (matching~\eqref{eq:travel} with $b\ge N^{-1}$, with no uniform Lipschitz bound required). For a fixed constant $C_3$, define the encounter and proximity functionals
\begin{align}
 \cW_{p,q}(X,Z)
 &=\int_J\frac{\ind_{\{|X-Z|\le C_3p,\ |X'-Z'|\le C_3 q\}}}
                 {p^3 q}\dd t ,\label{eq:Wtest}\\
 \cB_\lambda(X,Z)
 &=\frac{\lambda}{b}\int_J(\lambda+|X-Z|)^{-2}\dd t .
 \label{eq:Btest}
\end{align}
We restrict to $0<p,q\le 1$ and $b\le\lambda\le 1$. Constant enlargements of $C_3$ are allowed (in particular the velocity restriction may be omitted when $q=1$), and we put $\Lambda=1+|\log b|$. Whenever $\E_Y$ appears, $Y$ denotes an independent characteristic while all other trajectories are held fixed, and implicit constants may depend on the common trajectory bounds and on $C_3$.

\begin{lemma}\label{l:two}
For all scales in the ranges above, we have
\begin{align}
 \E_Y\cW_{p,q}(X,Y)&\le C q^2,\label{eq:Wone}\\
 \E_Y\big[\cW_{p,q}(X,Y)\cB_\lambda(Y,Z)^2\big]
 &\le C b^{-2} . \label{eq:WB2}
\end{align}
Moreover, given a second test with scales $p',q'$, set $l=\max(p/q',p'/q)$ and $l_*=\min(1,l)$. If $l\ge b$, then
\begin{equation}\label{eq:WW}
 \E_Y\big[\cW_{p,q}(X,Y)\cW_{p',q'}(Y,Z)\big]
 \le \frac{C b}{q q' l}\cB_{l_*}(X,Z).
\end{equation}
In particular, the coefficient on the right-hand side is bounded whenever either $pq\ge b$ or $p'q'\ge b$. Furthermore, $\E_Y[\cB_\lambda(X,Y)\cW_{p',q'}(Y,Z)]$ is bounded by a positive linear combination of at most $C\Lambda$ kernels $\cB_{\lambda'}(X,Z)$ with $b\le\lambda'\le1$, whose coefficients sum to at most $C$.
\end{lemma}

\begin{proof}
\emph{Step 1: Pushforward mass and spatial density of one test integrand.}
Write $H_t:=\frac{1}{p^3 q}\ind_{\{|X(t)-Y(t)|\le C_3 p,\ |X'(t)-Y'(t)|\le C_3 q\}}$ for the integrand of $\cW_{p,q}(X,Y)$. At any fixed $t\in J$, the bounded phase density $f_t\le F$ (using compact velocity support when $q=1$) bounds the total mass of the measure $\mu_t:=H_t\dd\pr$ by
\[
 \E_Y[H_t]
 \le \frac{F}{p^3 q}\cdot \big(\tfrac{4\pi}{3}(C_3 p)^3\big)\big(\tfrac{4\pi}{3}(C_3 q)^3\big)
 \le C q^2.
\]
Integrating over $t\in J$ yields $\E_Y\cW_{p,q}(X,Y)\le C|J|q^2$, proving~\eqref{eq:Wone} with an extra factor $|J|$. Next, for any $t'\ne t$ with $d:=|t-t'|>0$, the pushforward of $\mu_t$ to $Y(t')$ has spatial density at $y'\in\R^3$ bounded via~\eqref{eq:twotime} by
\[
 \frac{1}{p^3 q}\int_{|y-X(t)|\le C_3 p} C d^{-3}\dd y
 \le \frac{C'}{q d^3}.
\]

\medskip
\noindent\emph{Step 2: Proof of~\eqref{eq:WW}.}
Let $H'_{t'}$ denote the integrand of $\cW_{p',q'}(Y,Z)$ at time $t'$. Bounding $\E_Y[H_t H'_{t'}]$ in three ways—using the total mass of $\mu_t$ times $\|H'_{t'}\|_\infty=(p')^{-3}(q')^{-1}$, symmetrically using the total mass of $\mu'_{t'}$ times $\|H_t\|_\infty=p^{-3}q^{-1}$, and integrating the pushforward spatial density $C/(qd^3)$ of $\mu_t$ over the ball $\{|Y(t')-Z(t')|\le C_3 p'\}$ (volume $O((p')^3)$) times $(p')^{-3}(q')^{-1}$—gives
\[
 \E_Y[H_t H'_{t'}]
 \le \frac{C}{qq'}\min\!\left\{\Big(\frac{q}{p'}\Big)^3,\;\Big(\frac{q'}{p}\Big)^3,\;\frac{1}{d^3}\right\}
 = \frac{C}{qq'}\min\!\left\{l^{-3},\,d^{-3}\right\}
 \lesssim \frac{1}{qq'(l+d)^3},
\]
where $l=\max(p/q',p'/q)$. Whenever $H_t H'_{t'}\ne 0$, the uniform speed bound on $Y$, the displacement bound $|Z(t')-Z(t)|\le C(d+b)$, and $l\ge b$ force
\[
 r:=|X(t)-Z(t)|
 \le |X(t)-Y(t)|+|Y(t)-Y(t')|+|Y(t')-Z(t')|+|Z(t')-Z(t)|
 \lesssim p+d+p'+b \lesssim l+d.
\]
More generally, whenever $\E_Y[H_t H'_{t'}]\le C/(qq'(a+d)^3)$ is supported on $\{r\lesssim v(a+d)\}$ (so $a+d\gtrsim a+r/v+d$ up to halving $d$), integrating over $t'\in J$ yields
\[
 \int_J \E_Y[H_t H'_{t'}]\dd t'
 \lesssim \frac{1}{qq'}\int_0^\infty\frac{\dd d}{(a+r/v+d)^3}
 \lesssim \frac{1}{qq'(a+r/v)^2}
 = \frac{v^2}{qq'(va+r)^2}.
\]
Setting $(a,v)=(l,1)$ and integrating over $t\in J$ gives
\begin{align*}
 \E_Y\big[\cW_{p,q}(X,Y)\cW_{p',q'}(Y,Z)\big]
 &\lesssim \frac{1}{qq'}\int_J\frac{\dd t}{(l+|X(t)-Z(t)|)^2}\\
 &\lesssim \frac{b}{qq' l}\cdot\frac{l_*}{b}\int_J\frac{\dd t}{(l_*+|X(t)-Z(t)|)^2}
 = \frac{b}{qq' l}\cB_{l_*}(X,Z),
\end{align*}
where for $l>1$ (so $l_*=1$) we used $l(l+r)^{-2}\le l^{-1}\lesssim (1+r)^{-2}$ because $X,Z$ are bounded. This proves~\eqref{eq:WW}. Note also that if $pq\ge b$ then $q q' l\ge q q'(p/q')=pq\ge b$ (and symmetrically if $p'q'\ge b$), making the prefactor $Cb/(qq'l)\le C$.

\medskip
\noindent\emph{Step 3: Proof of~\eqref{eq:WB2} and the mixed $\cB\cW$ bound.}
Fix $t\in J$. For any $t'\ne t$ with $d=|t-t'|$, bounding $\E_Y[H_t(\lambda+|Y(t')-Z(t')|)^{-4}]$ both by the total mass $Cq^2$ of $\mu_t$ times $\lambda^{-4}$ and by the pushforward spatial density $C/(qd^3)$ times $\int_{\R^3}(\lambda+|x|)^{-4}\dd x = C_0/\lambda$ yields
\[
 \Big(\E_Y\big[H_t(\lambda+|Y(t')-Z(t')|)^{-4}\big]\Big)^{1/2}
 \lesssim \min\!\left(\frac{q}{\lambda^2},\;\frac{1}{\sqrt{q\lambda}\,d^{3/2}}\right).
\]
By Minkowski's integral inequality over $t'\in J$ (splitting at $d_0:=\lambda/q$),
\begin{align*}
 \big(\E_Y[H_t\cB_\lambda(Y,Z)^2]\big)^{1/2}
 &\le \frac{\lambda}{b}\int_J \Big(\E_Y\big[H_t(\lambda+|Y(t')-Z(t')|)^{-4}\big]\Big)^{1/2}\dd t'\\
 &\lesssim \frac{\lambda}{b}\left(\int_0^{d_0}\frac{q}{\lambda^2}\dd d
   + \int_{d_0}^\infty\frac{\dd d}{\sqrt{q\lambda}\,d^{3/2}}\right)
 \lesssim \frac{\lambda}{b}\cdot\frac{1}{\lambda} = \frac{1}{b}.
\end{align*}
Squaring and integrating over $t\in J$ proves $\E_Y[\cW_{p,q}(X,Y)\cB_\lambda(Y,Z)^2]\le C|J|b^{-2}$, establishing~\eqref{eq:WB2} with an extra factor $|J|$. Finally, Cauchy--Schwarz combining~\eqref{eq:Wone} and~\eqref{eq:WB2} (both retaining $|J|$) yields the last assertion with a single kernel $\lambda'=1$:
\begin{align*}
 \E_Y\big[\cB_\lambda(X,Y)\cW_{p',q'}(Y,Z)\big]
 &\le \big(\E_Y[\cW_{p',q'}(Y,Z)]\big)^{1/2}
      \big(\E_Y[\cW_{p',q'}(Y,Z)\cB_\lambda(X,Y)^2]\big)^{1/2}\\
 &\lesssim \frac{q'|J|}{b}
 \lesssim \cB_1(X,Z),
\end{align*}
since $X,Z$ are uniformly bounded so $\cB_1(X,Z)\asymp |J|/b$.
\end{proof}

\begin{lemma}\label{l:path}
For fixed endpoint paths $X,Z$ and a fixed integer $d\ge2$, let $Z_0=X$, $Z_d=Z$, and let $Z_1,\ldots,Z_{d-1}$ be independent characteristics. Assign to each consecutive pair a test $\cW_j=\cW_{p_j,q_j}$ with $p_j q_j\ge b$. Then
\begin{equation}\label{eq:path}
 \E\prod_{j=1}^d\cW_j(Z_{j-1},Z_j)
 \le C_d\sup_{b\le\lambda\le1}\cB_\lambda(X,Z).
\end{equation}
Moreover, for $d\ge3$ the right-hand side may be replaced by $C_d/b$, even when $Z=X$.
\end{lemma}

\begin{proof}
Since $p_1 q_1\ge b$ and $q_2\le 1$, we have $l=\max(p_1/q_2,p_2/q_1)\ge p_1/q_2\ge b/(q_1q_2)\ge b$ and $b/(q_1 q_2 l)\le b/(p_1 q_1)\le 1$. Integrating out $Z_1$ via~\eqref{eq:WW} therefore yields $C\cB_{l_*}(X,Z_2)$ with $l_*\in[b,1]$, proving~\eqref{eq:path} for $d=2$. When $d\ge 3$, integrating out $Z_2$ next via the last assertion of Lemma~\ref{l:two} gives $C\cB_1(X,Z_3)\le C'|J|/b\le C''/b$, and integrating out $Z_3,\dots,Z_{d-1}$ iteratively via~\eqref{eq:Wone} costs only a constant factor per vertex (even when $Z=X$).
\end{proof}

\paragraph{A later encounter.}
We also record an unknown-time hitting bound that will be invoked repeatedly in Sections~\ref{s:rough}, \ref{s:singlechord}, \ref{s:velocity}, and~\ref{s:onechord}. Vary a velocity $u$ at a fixed position and time $a$, and test the resulting trajectory $X_u(t)$ against a fixed path $Z(t)$, with fixed integrable additional forces, intermediate times, and phase translations as after~\eqref{eq:twotime} (independent of $u$ and $t$). Suppose the final trajectory (uniformly over $u$ in the hit set) and $Z$ have speeds bounded by $V_*\ge 1$. Require all time steps from $a$ to $t$ to be monotone, except that after reaching a time $b$ we allow one final reversal satisfying $|t-b|\le c|b-a|$ for a sufficiently small fixed constant $c>0$. If a measure $\mu$ assigns mass at most $A r^2$ to every velocity ball of radius $r$, then for all $0<p\le D$,
\begin{equation}\label{eq:hitcost}
 \mu\{u:\ |X_u(t)-Z(t)|\le p,\ |t-a|\ge D
                 \text{ for some such }t\}\lesssim A V_*p/D\,.
\end{equation}
Indeed, in the monotone case~\eqref{eq:lowerflow} shows that two velocities $u_1,u_2$ separate by $|X_{u_1}(t)-X_{u_2}(t)|\ge \frac{14}{15}|t-a||u_1-u_2|$. When a final reversal $b\to t$ occurs, applying~\eqref{eq:lowerflow} at $b$ and subtracting the Lipschitz velocity drift $C|t-b||u_1-u_2|$ over $|t-b|\le c|b-a|$ still preserves $|X_{u_1}(t)-X_{u_2}(t)|\ge c_0|t-a||u_1-u_2|$ for $c$ small. For each dyadic scale $d=2^n D$ ($n\ge 0$), cover $\{t:d\le|t-a|\le 2d\}$ by $O(V_* d/p)$ subintervals $I_m$ of length $p/V_*$. If $u_1,u_2$ both hit within $I_m$ at times $t_1,t_2\in I_m$, then by the speed bound $V_*$,
\[
 c_0 d|u_1-u_2|
 \le |X_{u_1}(t_1)-X_{u_2}(t_1)|
 \le 2p + 2V_*|t_1-t_2|
 \le 4p
 \;\Longrightarrow\;
 |u_1-u_2|\lesssim \frac{p}{d}.
\]
Thus all hits in $I_m$ lie in a velocity ball of radius $O(p/d)$, which has $\mu$-measure $O(A(p/d)^2)$. Summing over $I_m$ and over $d=2^n D$ gives
\[
 \sum_{n=0}^\infty \frac{V_* 2^n D}{p}\cdot A\left(\frac{p}{2^n D}\right)^2
 \lesssim \frac{A V_* p}{D},
\]
proving~\eqref{eq:hitcost}.

\subsection{Many short paths with common endpoints}\label{s:paths}

Combining the coarse polynomial net of Lemma~\ref{l:poly} with the path-integral bounds of Section~\ref{s:kernels}, we now rule out large fans of internally vertex-disjoint short paths of present edges. Call an edge \emph{present} if $w_e\ge N^{-\alpha_0}$, where we recall $\gamma_0=10^{-7}$, $\beta_0=\gamma_0/2$, and set $\alpha_0=10^{-5}\beta_0$ and $m_0=\lceil 12/\beta_0\rceil$. All paths below are simple, except that the two endpoints may coincide (a simple cycle).

\begin{proposition}\label{p:fan}
Assume $\lambda_*<\beta_0/10$ and $\kappa$ sufficiently small as in Lemma~\ref{l:poly}. There is a fixed integer $M_0$ and an event of probability at least $1-O(N^{-2})$ on which the following holds on every controlled prefix satisfying
\begin{equation}\label{eq:largertree}
 \prod_{ij\in D}w_{ij}(s)\le N^2
 \quad\text{for every tree $D$ with at most $302m_0$ edges}.
\end{equation}
Between any two vertices, possibly equal, there are at most $M_0$ internally vertex-disjoint paths of length between $2$ and $300$ made of present edges. The integer $M_0$ depends only on the coarse parameters, support, time and field bounds.
\end{proposition}

\begin{proof}
Call a vertex \emph{exceptional} if some incident edge has weight $>N^{\beta_0}$.

\medskip
\noindent\emph{Step 1: Excluding paths through exceptional internal vertices.}
Suppose for contradiction that $m_0$ internally vertex-disjoint present paths of length $\le 300$ between two vertices each contain an exceptional internal vertex. Pick one such vertex and an incident strong edge ($w>N^{\beta_0}$) per path. These strong edges cover at least $m_0$ vertices, so a spanning forest of them has at least $m_0/2$ edges. Extending this forest to a spanning tree $D$ of the union of the $m_0$ paths and chosen strong edges uses at most $300m_0+m_0=301m_0\le 302m_0$ edges, all of which are present ($w\ge N^{-\alpha_0}$). Its weight product therefore satisfies
\[
 \prod_{e\in D} w_e(s)
 \ge \big(N^{\beta_0}\big)^{m_0/2}\big(N^{-\alpha_0}\big)^{301m_0}
 = N^{(\beta_0/2-301\alpha_0)m_0} > N^2,
\]
since $301\alpha_0<0.01\beta_0$ and $\beta_0 m_0\ge 12$, contradicting~\eqref{eq:largertree}. Hence at most $m_0-1$ paths can contain an exceptional internal vertex.

\medskip
\noindent\emph{Step 2: Deterministic endpoint directory and hit condition.}
Set $b_0=N^{-1/2+2\gamma_0}$ and $b=N^{-1/2+3\gamma_0}$. Every nonexceptional vertex has all incident weights $\le N^{\beta_0}$; restoring the at most $K_0$ masked neighbours in~\eqref{eq:smoothmask} via~\eqref{eq:impstop} and applying Gronwall shows that its trajectory stays within $O(b_0)$ in phase of its independent characteristic $(Y_i,U_i)$ throughout $[0,s]$. Round $s$ down to $s_0=\lfloor sN^{20}\rfloor N^{-20}$ (losing $O(N^{-17})$ in phase on $[s_0,s]$, as in Proposition~\ref{p:test}), and invoke the coarse polynomial net of Lemma~\ref{l:poly} jointly for both endpoints on $J=[0,s_0]$. Taking the union over all grid points $s_0$ yields at most $N^{C_4}$ deterministic endpoint pairs (enlarging $C_4$ by $20$).

Every present edge $e$ ($w_e\ge N^{-\alpha_0}$) must contain a time $t\in[0,s]$ satisfying
\begin{equation}\label{eq:present}
 r_e(t) q_e(t)\le b_0 .
\end{equation}
Indeed,~\eqref{eq:outreach} bounds $\omega_e\{\widehat r\widehat q>b_0\}\pk (Nb_0^2)^{-1}=N^{-4\gamma_0}\ll N^{-\alpha_0}\le w_e$, so some point in the support of $\omega_e$ satisfies $\widehat r\widehat q\le b_0$ (and by definition $\widehat r(t)\widehat q(t)=r(0)q(0)$ if $t<0$, so we may take $t\in[0,s]$). Replacing the endpoints by their net representatives and every nonexceptional internal vertex by its independent characteristic, let $Z,\widetilde Z$ denote any consecutive pair of replacement paths along a path, and set $B:=\min(1,\max(\sqrt b,|\dot Z-\dot{\widetilde Z}|))$. Evaluating at $t_*=\min(t,s_0)\in[0,s_0]$, the $O(b_0)$ phase error satisfies $O(b_0)\ll b$, giving $B(t_*)\le 2\max(q(t),\sqrt b)$ while $r(t)\le\min(q(t),b_0/q(t))$. Checking the three cases $q(t)=1$, $q(t)\le\sqrt b$, and $\sqrt b<q(t)<1$ shows in every case that
\begin{equation}\label{eq:hit}
 |Z(t_*)-\widetilde Z(t_*)|\le \frac{C b}{B(t_*)} .
\end{equation}

\medskip
\noindent\emph{Step 3: Expected path count at a fixed length $d\in[2,300]$.}
Fix an endpoint pair from the directory and a length $d\in[2,300]$ ($d\ge 3$ if the endpoints coincide). For a single edge joining a fixed path $X$ (an endpoint representative or previously fixed characteristic) to an independent characteristic $Y$, let $Q\in[\sqrt b,1]$ be dyadic ($Q/2<B\le Q$) and set $p=b/Q$, $a=p/Q$. We claim
\[
 \pr_Y\big\{\text{hit~\eqref{eq:hit} at scale }Q,\ \cW_{p,Q}(X,Y)<b^{-2}\big\}
 \lesssim \bk^{101}\frac{b^3}{Q}.
\]
For $Q<1$, partition $[0,s_0]$ into $O(\bk^{101}/Q)$ deterministic intervals $I=[t_-,t_+]$ of length at most $Q$ on which the corrected velocity of $X$ oscillates by at most $Q$ (using the coarse version of~\eqref{eq:modified} with error $\le b_0$). On any $I$ containing a hit, the relative speed remains $O(Q)$ throughout $I$: if $|I|\ge a$, a subinterval of length $a$ containing the hit achieves $|X-Y|\lesssim p$ and $|X'-Y'|\lesssim Q$, contributing at least $a/(p^3 Q)=b^{-2}$ to $\cW_{p,Q}$ (for $C_3$ large); if $|I|<a$, then $|X(t_-)-Y(t_-)|\lesssim p$ and $|X'(t_-)-Y'(t_-)|\lesssim Q$, which has probability $O(p^3Q^3)=O(b^3)$. For $Q=1$, omit the velocity constraint and use the displacement bound~\eqref{eq:travel} on a subinterval of length $a=b$ (or use the initial position if $s_0<b$, including $s_0=0$). Summing over the $O(\bk^{101}/Q)$ intervals proves the claim.

Summing over dyadic $Q\in[\sqrt b,1]$ and combining with Markov's inequality and~\eqref{eq:Wone} gives
\begin{align*}
 \pr_Y\big(\text{hit},\ \forall Q:\cW_{p,Q}<b^{-2}\big)&\lesssim \bk^{101}b^{5/2},\\
 \pr_Y(\text{hit})&\lesssim \bk^{101}b^{5/2}+\sum_Q b^2\E_Y\cW_{p,Q}\lesssim b^2.
\end{align*}
We now bound the expected number of ordered $(d-1)$-tuples of distinct internal labels ($\le N^{d-1}$ choices) whose paths satisfy~\eqref{eq:hit} on all $d$ edges:
\begin{itemize}
 \item \emph{Some edge has a hit with no large $\cW$-test:} delete a different edge (the last edge if the bad edge is not last, or the first edge otherwise) and integrate out the internal characteristics sequentially from the leaves toward the fixed endpoints (or root for a broken cycle). This costs $C_d b^{2(d-1)}\bk^{101}\sqrt b$ per tuple.
 \item \emph{Every edge has $\cW_{p_j,Q_j}\ge b^{-2}$ with $p_j Q_j=b$:} for $d=2$, the distinct endpoint representatives $X,Z$ come from a realizing history, so either they form a binary (where $r\ge S\bk^{-20}$ by~\eqref{eq:tracked}), or summing~\eqref{eq:distfn} over $U\ge cS$ bounds the duration of $\{r\le p\}$ by $O(p/S)$; summing dyadically from $\lambda$ in~\eqref{eq:Btest} yields
 \begin{equation}\label{eq:BXZ}
  \sup_{b\le\lambda\le 1}\cB_\lambda(X,Z)
  \lesssim \frac{\lambda}{b}\left(\frac{\lambda/S}{\lambda^2}+\sum_{m\ge 0}\frac{2^m\lambda/S}{(2^m\lambda)^2}\right)\bk^{20}
  \pk \frac{N^{1/3}}{b}\,.
 \end{equation}
 For $d\ge 3$, Lemma~\ref{l:path} directly gives $C_d/b$. Summing over the $O_d(L^d)$ dyadic scale choices via Markov's inequality and Lemma~\ref{l:path} costs $C_d L^d b^{2d}\cdot\bk^C N^{1/3}/b$ per tuple.
\end{itemize}
Combining both classes and multiplying by $N^{d-1}$, the expected number of hit paths of length $d$ for a fixed endpoint pair is at most
\[
 C_d\bk^C(N b^2)^{d-1}\big(\sqrt b + L^d b N^{1/3}\big) \le N^{-1/7},
\]
since $N b^2 = N^{6\gamma_0}$ with $d\le 300$ ($6\cdot 299\gamma_0<2\cdot 10^{-4}$), while $\sqrt b\approx N^{-1/4}$ and $b N^{1/3}\approx N^{-1/6}$.

\medskip
\noindent\emph{Step 4: Bootstrapping to internally disjoint paths.}
Summing over $2\le d\le 300$ bounds the expected count of hit paths for a fixed deterministic endpoint pair by $N^{-1/8}$. Because internally vertex-disjoint paths use disjoint sets of independent internal characteristics, the expected number of ordered $m$-tuples of internally vertex-disjoint hit paths for that fixed endpoint pair is unconditionally at most $(N^{-1/8})^m=N^{-m/8}$. Choosing $m>8(C_4+2)$ and taking a union bound over all $\le N^{C_4}$ deterministic endpoint pairs gives failure probability at most $N^{C_4}N^{-m/8}=O(N^{-2})$. By continuity of the unrestricted hit condition~\eqref{eq:hit} on the compact interval $[0,s_0]$, the excluded event is Borel. Combining with Step 1 yields $M_0=m_0+m$.
\end{proof}

\section{Selecting the interactions to measure}\label{sec:part2}

To estimate failures of the prefix bounds, we sum products of the nonnegative encounter weights~\eqref{eq:enhance} over connected graphs. Two combinatorial obstacles must be overcome: long paths must not suffer large ordering losses, and cycles of heavy interactions must not force us to measure the same degree of freedom twice. We establish and apply the two finite-graph theorems of~\cite{coulomb} with full self-contained proofs; every argument in this section concerns finite nonnegative sums, and the attractive sign enters only later through the estimates for individual summands. The section proceeds in four stages:
\begin{itemize}[leftmargin=1.8em,itemsep=0.15em]
 \item \emph{Abstract graph theorems (Section~\ref{s:weightedgraphs}):} rank-bound propagation via exact covers and discrete Loomis--Whitney (Theorem~\ref{thm:rank}), and selection with controlled extensions and cycle-edge weights (Theorem~\ref{thm:extract}).
 \item \emph{Particle-system weights and terminal ranks (Section~\ref{s:pressure}):} double-pruned stamp variation $u(H)$ (Lemma~\ref{l:join}), cycle capping $b(H)$, large-complexity tails (Lemma~\ref{l:tails}), and strict improvement at high ranks (Proposition~\ref{p:terminal}).
 \item \emph{Dominant-graph extraction (Section~\ref{s:dominant}):} small-tree and arm consequences, selection of controlled stamped graphs and non-exceptional times (Proposition~\ref{p:selection}), boundary-edge bounds, and binary star sums.
 \item \emph{Temporal cycle spans and forest reduction (Sections~\ref{s:sync}--\ref{s:reduce}):} separated quantile windows (Lemma~\ref{l:span}), recovery of $b(D)$ from sorted time gaps (Lemma~\ref{l:lags}), specified-subgraph enlargement (Lemma~\ref{l:grow}), and sequential reduction to a spanning forest (Proposition~\ref{p:reduce}).
\end{itemize}

\subsection{Two theorems on weighted graphs}\label{s:weightedgraphs}

We prove two abstract finite-graph estimates. Theorem~\ref{thm:rank} propagates decay from an initial band of ranks via exact covers and projection inequalities (cf.~\cite{mt}), while Theorem~\ref{thm:extract} selects subgraphs with controlled extension weights, optionally containing a prescribed subgraph.

\subsubsection{Graphs, ranks, and exact covers}

Consider an arbitrary finite simple ambient graph equipped with a finite set of possible \emph{stamps} on each edge (an auxiliary label; one choice per edge recovers ordinary graphs). Fix a distinguished subset~$\mathcal F$ of ambient edges. For any nonempty connected stamped subgraph~$H$, define its edge count, \emph{rank}, and total weight at rank~$j$ by
\begin{equation}\label{eq:abstractrank}
 k(H)=|E(H)|,\qquad g(H)=k(H)-|V(H)|+1+|E(H)\cap\mathcal F|,\qquad
 \mathsf Z_j=\sum_{g(H)=j}\mathsf W(H)\,,
\end{equation}
where~$\mathsf W\ge 0$ is any nonnegative weight function, each connected stamped subgraph is counted once (including single vertices, which have~$k=0$ and~$g=0$), and subgraphs always inherit the edge stamps of their supergraphs. We refer to~$g(H)$ as the \emph{rank} of~$H$ and to~$k(H)-|V(H)|+1$ as its \emph{cycle rank}; setting~$\mathcal F=\varnothing$ recovers the ordinary cycle rank throughout.

Let~$H$ be a connected graph with~$k(H)\ge 1$. An \emph{exact $p$-fold cover} of~$H$ ($p\ge 1$) is a list of connected subgraphs~$J_i\subseteq H$, each with~$k(J_i)\ge 1$, such that every edge of~$H$ appears in exactly~$p$ of the~$J_i$. For a weight~$Q$, we consider the submultiplicativity condition over all such exact $p$-fold covers:
\begin{equation}\label{eq:exactcover}
 Q(H)^p\le\prod_i Q(J_i)\,.
\end{equation}
Products of edge weights satisfy~\eqref{eq:exactcover} with equality. Moreover, one may multiply such a product by a penalty factor~$e^{-F(H)}$ whenever, for each~$H$, there exist nonnegative allocations~$a_e\ge 0$ ($e\in E(H)$) such that
\begin{equation}\label{eq:allocation}
 F(H)=\sum_{e\in H}a_e,\qquad F(J)\le\sum_{e\in J}a_e\quad(J\subseteq H)\,.
\end{equation}
Indeed, summing the second inequality over any exact $p$-fold cover counts each~$a_e$ exactly~$p$ times:
\begin{equation*}
 \sum_i F(J_i)
 \le \sum_i\sum_{e\in J_i} a_e
 = p\sum_{e\in H} a_e
 = p F(H)
 \quad\Longrightarrow\quad
 \big(e^{-F(H)}\big)^p \le \prod_i e^{-F(J_i)}\,.
\end{equation*}
Penalties satisfying~\eqref{eq:allocation} are closed under addition, and setting~$Q=0$ above a size cutoff preserves~\eqref{eq:exactcover} because the class of graphs below the cutoff is closed under taking subgraphs.

\begin{theorem}[Propagation of bounds for weighted graph sums]\label{thm:rank}
Fix integers~$K\ge 1$ and~$R\ge 5K$, and let~$D\ge 1$ and~$\lambda_0\ge 0$. Assume that $Q(H)=e^{\lambda_0 k(H)^2}\mathsf W(H)$ satisfies~\eqref{eq:exactcover}, and that either~$\lambda_0\ge 1/D$ or~$\mathsf W(H)=0$ whenever~$k(H)>D$.

Then there exist constants~$C_R<\infty$ and~$\eta_R>0$, depending only on~$R$, with the following property. Let~$\phi_j>0$ for~$K\le j\le R$ be a sequence such that~$\phi_j$ is nondecreasing and~$\phi_j/j^{1/3}$ is nonincreasing. If~$\phi_K\ge C_R\log(2+D)$, then
\begin{equation}\label{eq:propagate}
 \mathsf Z_j\le e^{-\phi_j}\quad(K\le j<5K)
 \quad\Longrightarrow\quad
 \mathsf Z_g\le e^{-(1+\eta_R)\phi_g}\quad(5K\le g\le R)\,.
\end{equation}
\end{theorem}

As an illustration, suppose that~$\log(2+D)=o(\log N)$ and that~$\mathsf Z_j\le N^{-a}$ for~$K\le j<5K$ and some fixed~$a>0$. Setting~$\phi_j=a(j/(5K))^{1/3}\log N$ (which is nondecreasing with~$\phi_j/j^{1/3}$ constant and~$\phi_K=a 5^{-1/3}\log N\ge C_R\log(2+D)$ for large~$N$), Theorem~\ref{thm:rank} yields
\begin{equation}\label{eq:cuberank}
 \mathsf Z_g\le N^{-a(g/(5K))^{1/3}}\qquad(5K\le g\le R)
\end{equation}
for any fixed~$R$ and all sufficiently large~$N$. Note that estimates below rank~$K$ play no role, and the ambient graph, edge weights, and stamp sets may all vary with~$N$.

\begin{proof}[Proof of Theorem~\ref{thm:rank}]
We proceed by induction on~$5K\le g\le R$, assuming~$\mathsf Z_j\le e^{-\phi_j}$ for all~$K\le j<g$. Consider a connected stamped graph~$H$ of rank~$g$ with~$\mathsf W(H)>0$. Its \emph{blocks}~$B_1,\dots,B_q$ are the connected components left after deleting all bridges of~$H$, so that
\begin{equation*}
 \sum_{a=1}^q g(B_a) + |\{\text{bridges of }H\}\cap\mathcal F| = g\,.
\end{equation*}
All choices below are made deterministically.

\emph{Step 1 (Tree splitting).}
Suppose a finite tree~$T$ carries nonnegative masses~$m(v\to w)\ge 0$ on all oriented edges~$v\to w$ (each branch including its first edge~$vw$) such that, for some~$t>0$,
\begin{align*}
 \sum_{w\sim v} m(v\to w) &\ge 4t &&(\forall v\in V(T)),\\
 m(v\to w) + m(w\to v) &\le 6t &&(\forall vw\in E(T)).
\end{align*}
Draw an arrow~$v\to w$ whenever~$m(v\to w)>3t$. No edge receives arrows in both directions, since~$m(v\to w)>3t$ and~$m(w\to v)>3t$ would contradict~$m(v\to w)+m(w\to v)\le 6t$. Because~$T$ is acyclic, this partial orientation has a sink~$v$ with no outgoing arrow, so
\begin{equation*}
 m(v\to w)\le 3t\quad(\forall w\sim v),\qquad
 \sum_{w\sim v} m(v\to w)\ge 4t\,.
\end{equation*}
Partition the neighbors of~$v$ into~$S\sqcup S^{\mathrm c}$ as follows:
\begin{itemize}[leftmargin=1.8em,itemsep=0.1em]
 \item if some~$w_0\sim v$ satisfies~$m(v\to w_0)\ge t$, set~$S=\{w_0\}$ (giving~$t\le m(v\to w_0)\le 3t$);
 \item otherwise~$m(v\to w)<t$ for all~$w\sim v$; ordering the neighbors~$w_1,\dots,w_\ell$ of~$v$ and letting~$s$ be the first index with~$\sum_{i=1}^s m(v\to w_i)\ge t$, set~$S=\{w_1,\dots,w_s\}$, so that~$t\le \sum_{w\in S} m(v\to w) < t+t = 2t \le 3t$.
\end{itemize}
In either case,
\begin{equation*}
 t \le \sum_{w\in S} m(v\to w) \le 3t,\qquad
 \sum_{w\notin S} m(v\to w)
 = \sum_{w\sim v} m(v\to w) - \sum_{w\in S} m(v\to w)
 \ge 4t - 3t = t\,.
\end{equation*}

\emph{Step 2 (Small blocks).}
Suppose every block~$B$ of~$H$ satisfies~$g(B)<t:=g/5$. Fix a spanning tree~$T$ of~$H$. Because deleting any bridge separates~$H$ with each block lying entirely on one side, no simple path in~$T$ can leave a block and re-enter it; thus~$T$ spans every block internally. For each oriented edge~$v\to w$ of~$T$, let~$H_{v\to w}$ be the subgraph induced on the~$w$-side of~$T\setminus\{vw\}$ together with the edge~$vw$, and set~$m(v\to w)=g(H_{v\to w})$.

Every block not containing~$v$ has its internal spanning tree avoiding~$v$ and therefore lies wholly inside a single branch~$H_{v\to w}$, and every distinguished bridge is counted (including~$vw$ itself when~$vw\in\mathcal F$). Conversely, for any tree edge~$vw$, the opposite branches~$H_{v\to w}$ and~$H_{w\to v}$ share only the edge~$vw$ (contributing at most~$+1$ if~$vw\in\mathcal F$) and their vertex sets outside~$vw$ are disjoint. Since~$g\ge 5K\ge 5$ gives~$t=g/5\ge 1$,
\begin{align*}
 \sum_{w\sim v} m(v\to w) &\ge g - g(\text{block of }v) > g - t = 4t,\\
 m(v\to w) + m(w\to v) &\le g + 1 \le g + t = 6t\,.
\end{align*}
Apply Step~1 at the resulting sink~$v$ to split the neighbors of~$v$ into~$S\sqcup S^{\mathrm c}$. Take the union of~$H_{v\to w}$ over~$w\in S$ and over~$w\in S^{\mathrm c}$, and assign each remaining edge of~$H$ to a part containing one of its endpoints (adjoining the other endpoint if needed). This produces two connected subgraphs~$H_1,H_2\subseteq H$ satisfying~$E(H)=E(H_1)\sqcup E(H_2)$ and~$v\in V(H_1)\cap V(H_2)$, so~$H=H_1\cup H_2$ with inherited stamps (hence~$H\mapsto(H_1,H_2)$ is injective) and~$|V(H_1)|+|V(H_2)|=|V(H)|+|V(H_1)\cap V(H_2)|\ge |V(H)|+1$. Consequently,
\begin{align*}
 g(H_1) + g(H_2)
 &= k(H_1)-|V(H_1)|+1 + k(H_2)-|V(H_2)|+1 + |E(H)\cap\mathcal F|\\
 &\le k(H)-|V(H)|+1 + |E(H)\cap\mathcal F| = g\,,
\end{align*}
while~$g(H_1)\ge t$ and~$g(H_2)\ge t$, giving~$K\le \lceil g/5\rceil \le g(H_i)\le g-t < g$ and~$k(H_i)\ge 1$ for~$i=1,2$. By~\eqref{eq:exactcover} with~$p=1$ and superadditivity~$k(H)^2=(k(H_1)+k(H_2))^2\ge k(H_1)^2+k(H_2)^2$, we obtain~$\mathsf W(H)\le \mathsf W(H_1)\mathsf W(H_2)$. Using the induction hypothesis together with monotonicity of~$\phi_j$ and~$\phi_j/j^{1/3}$ (which gives~$\phi_j\ge\phi_g(j/g)^{1/3}\ge\phi_g/5^{1/3}$ for~$j\ge g/5$), the total contribution of small-block graphs is at most
\begin{equation*}
 \sum_{H\text{ small-block}}\mathsf W(H)
 \le \left(\sum_{\lceil g/5\rceil\le j<g}\mathsf Z_j\right)^2
 \le \left(R e^{-\phi_g/5^{1/3}}\right)^2
 = R^2 e^{-2\phi_g/5^{1/3}}\,.
\end{equation*}

\emph{Step 3 (Large block: mark set and chain decomposition).}
Otherwise pick a block~$B_0$ of rank~$h=r+f\ge g/5\ge 1$, where~$r=k(B_0)-|V(B_0)|+1$ is its cycle rank and~$f=|E(B_0)\cap\mathcal F|$. Because~$B_0$ is bridgeless with positive rank, we have~$E(B_0)\ne\varnothing$, $|V(B_0)|\ge 2$, $\deg_{B_0}(v)\ge 2$ for every~$v\in V(B_0)$, and~$r\ge 1$. Moreover, each connected component of~$H\setminus E(B_0)$ attaches to~$V(B_0)$ at a unique vertex (otherwise~$H$ would contain a cycle through a bridge), so the exterior branch ranks sum to~$g-h$.

Form the initial mark set~$M_0\subseteq V(B_0)$ consisting of: (i)~all vertices with~$\deg_{B_0}(v)>2$, (ii)~both endpoints of every distinguished edge in~$E(B_0)\cap\mathcal F$, and (iii)~all vertices supporting a positive-rank \emph{exterior branch} (a component beyond an incident bridge of~$H$, with that bridge included). Since~$\deg_{B_0}(v)\ge 2$ on~$V(B_0)$, the degree-excess identity
\begin{equation*}
 \sum_{v\in V(B_0)}\big(\deg_{B_0}(v)-2\big) = 2k(B_0)-2|V(B_0)| = 2r-2
\end{equation*}
bounds the number of vertices of block degree~$>2$ by~$2r-2$, whence
\begin{equation*}
 |M_0| \le (2r-2) + 2f + (g-h) = g + h - 2\,.
\end{equation*}
If~$|M_0|<2$, add arbitrary vertices of~$B_0$ (possible since~$|V(B_0)|\ge 2$) to obtain a mark set~$M\supseteq M_0$ with~$|M|=\max(|M_0|,2)$. Because~$B_0$ is connected and~$M\ne\varnothing$, no component of~$B_0[V(B_0)\setminus M]$ can be an isolated unmarked cycle; every component is an open path of degree-$2$ vertices with two boundary edges incident to~$M$. Suppressing unmarked vertices of block degree~$2$ therefore splits~$B_0$ into~$d$ edge-disjoint chains between marks (possibly returning to their starting mark). Viewing the chains as edges on the vertex set~$M$ preserves the cycle rank~$r$, so
\begin{equation*}
 d = |M| + r - 1 \ge 2 + 1 - 1 = 2,\qquad
 d + f \le g + 2h - 3\,.
\end{equation*}
Indeed, when~$|M|=|M_0|$ we have~$d+f\le (g+h-2)+r-1+f=g+2h-3$; when~$|M|=2$ we have~$d+f=1+r+f=h+1\le g+2h-3$ since~$g\ge 5$ and~$h\ge 1$ imply~$g+h-4\ge 2$.

Encode~$H$ by a tuple of labelled stamped edge sets:
\begin{itemize}[leftmargin=1.8em,itemsep=0.1em]
 \item For~$1\le i\le d$, let~$X_i$ consist of the~$i$-th chain together with all exterior branches attached at its interior unmarked vertices (which by construction are trees containing no distinguished edges).
 \item Set~$\beta=\ind_{\{h<g\}}$ and~$p=d-1+\beta\ge 1$. When~$h<g$, at least one positive-rank exterior branch attaches at a mark, so let~$X_0$ be the nonempty union of all exterior branches attached at marks; when~$h=g$, all exterior branches at marks have rank~$0$, so merge them into~$X_1$ instead.
\end{itemize}
This yields~$p+1$ nonempty coordinates partitioning~$E(H)$. Dropping any single coordinate~$X_i$ leaves a connected subgraph~$J_i=H\setminus X_i\subseteq H$ containing all marks and at least one chain (hence~$k(J_i)\ge 1$, as~$d\ge 2$), with strictly smaller rank:
\begin{equation*}
 g(J_0)=h\quad(\beta=1),\qquad
 g(J_i)=
 \begin{cases}
  g-2, & \text{if }X_i\text{ is a distinguished edge ($f$ indices)},\\
  g-1, & \text{otherwise ($d-f$ indices)}.
 \end{cases}
\end{equation*}
Indeed,~$J_0$ (when~$\beta=1$) retains~$B_0$ and only rank-$0$ interior trees, giving~$g(J_0)=h$. For~$1\le i\le d$, removing~$X_i$ cannot disconnect~$B_0$: if~$B_0\setminus X_i$ split into two or more components, some component would attach to the interior path of chain~$i$ by at most one boundary edge, making that edge a bridge of~$B_0$, a contradiction. Thus deleting~$X_i$ keeps all marks connected and lowers the cycle rank by~$1$, while each of the~$f$ distinguished edges of~$B_0$ has both endpoints in~$M$, hence forms a single-edge chain whose deletion also lowers~$|E\cap\mathcal F|$ by~$1$.

\emph{Step 4 (Projection bound, multiplicity count, and discrete Loomis--Whitney).}
Every edge of~$H$ appears in exactly~$p$ of the subgraphs~$J_i$, so~$\{J_i\}$ forms an exact $p$-fold cover of~$H$. Writing~$k=k(H)$ and~$x_i=|X_i|=k-k(J_i)$, we have~$\sum_i x_i=k$ and~$k-x_i=k(J_i)\ge 1$, whence
\begin{align*}
 pk^2 - \sum_i k(J_i)^2
 &= pk^2 - \sum_i (k-x_i)^2
  = pk^2 - (p+1)k^2 + 2k\sum_i x_i - \sum_i x_i^2\\
 &= k^2 - \sum_i x_i^2
  = \sum_i x_i(k-x_i)
  \ge \sum_i x_i
  = k
  = \frac{1}{p}\sum_i k(J_i)\,.
\end{align*}
Substituting~$Q(H)=e^{\lambda_0 k(H)^2}\mathsf W(H)$ into~\eqref{eq:exactcover} therefore gives
\begin{equation}\label{eq:logdeletion}
 \mathsf W(H)^p\le\prod_i \left(e^{-\lambda_0 k(J_i)/p}\mathsf W(J_i)\right).
\end{equation}

Fix the discrete class determined by~$h,d,f$ and the indices of the~$f$ distinguished chains. We bound the number of projected coordinate tuples mapping to a given subgraph~$J_i$ of edge count~$k_i=k(J_i)$. All marks survive in~$J_i$, with~$|M|\le \max(g+h-2,2)\le 2R$, $d\le g+2h-3\le 3R$, and~$|V(J_i)|\le k_i+1$. Record the mark set~$M\subseteq V(J_i)$ and, for each retained chain index~$\ell\in\{1,\dots,d\}\setminus\{i\}$, its first oriented edge. The number of possible records is at most
\begin{equation*}
 (2R+1)(k_i+1)^{2R}(2k_i+1)^{3R} \le C_R(1+k_i)^{5R}\,.
\end{equation*}
Given this record, recursively prune unmarked vertices of degree~$\le 1$ from~$J_i$. Because every retained chain starts and ends at marks and its interior vertices support only rank-$0$ exterior trees, no chain edge is ever pruned, while every interior exterior tree is removed completely, leaving every interior chain vertex of degree~$2$. Starting from each recorded first oriented edge and stepping through unmarked degree-$2$ vertices up to the next mark uniquely identifies every retained chain. Returning to the unpruned~$J_i$, each remaining exterior branch attaches at a unique vertex via a bridge: branches at interior vertices follow their chains, while branches at marks go to~$X_0$ (when~$h<g$ and~$i\ne 0$) or to~$X_1$ (when~$h=g$ and~$i\ne 1$), and are absent if that coordinate was dropped. All edge stamps are inherited from~$J_i$. Hence at most~$C_R(1+k_i)^{5R}$ projected tuples map to~$J_i$.

Define~$F_i$ on projected tuples to equal~$e^{-\lambda_0 k(J_i)/p}\mathsf W(J_i)$ on valid projections~$J_i$ of rank~$j=g(J_i)$, and~$0$ elsewhere. Since~$p=d-1+\beta\le d\le 3R$, either~$k(J_i)\le D$ (so~$(1+k_i)^{5R}\le (2+D)^{5R}$) or~$\lambda_0/p\ge 1/(3RD)$, in which case~$\sup_{x\ge 0}(1+x)^{5R}e^{-x/(3RD)}\le C_R(2+D)^{5R}$. Thus in both cases,
\begin{equation*}
 \|F_i\|_1
 \le \sum_{g(J)=j} C_R(1+k(J))^{5R} e^{-\lambda_0 k(J)/p}\mathsf W(J)
 \le C_R(2+D)^{C_R}\mathsf Z_j\,.
\end{equation*}
Full tuples uniquely determine~$H$. Writing~$x_{\widehat i}$ for the tuple omitting~$x_i$, summing~$\mathsf W(H)\le \prod_i F_i(x_{\widehat i})^{1/p}$ over all tuples and applying H\"older's inequality successively in each coordinate~$x_m$ to the~$p$ factors~$F_i$ ($i\ne m$) depending on~$x_m$ (the discrete Loomis--Whitney inequality; cf.~\cite{guth,finner}) yields
\begin{equation*}
 \sum_H \mathsf W(H)
 \le \sum_{x}\prod_i F_i(x_{\widehat i})^{1/p}
 \le \prod_i \|F_i\|_1^{1/p}\,.
\end{equation*}
Raising to the~$p$-th power gives
\begin{equation}\label{eq:conditionalentropy}
 \left(\sum_H\mathsf W(H)\right)^p
 \le \prod_i\|F_i\|_1
 \le C_R(2+D)^{C_R}\mathsf Z_h^\beta\mathsf Z_{g-1}^{d-f}\mathsf Z_{g-2}^{f}\,,
\end{equation}
omitting powers with zero exponent. Since~$g\ge 5K$ ($K\ge 1$), we have~$K\le h<g$ (when~$\beta=1$) and~$K\le g-2<g-1<g$, so every factor on the right-hand side of~\eqref{eq:conditionalentropy} lies inside the induction range~$[K,g-1]$.

\emph{Step 5 (Closing the induction).}
For~$i\in\{1,2\}$ and~$5\le g\le R$, put~$u=(1-i/g)^{1/3}$. By AM--GM and~$g\ge 5$, we have~$u+u^2\ge 2u^{3/2}=2\sqrt{1-i/g}\ge 2\sqrt{1-2/g}>2-3/g$ (squaring gives~$4-8/g>4-12/g+9/g^2\iff 4g>9$). Factoring~$1-u^3=(1-u)(1+u+u^2)$ therefore shows that the~$\phi$-independent margin
\begin{equation*}
 \varepsilon_i(g)
 := \frac{i}{3g-3} - \left(1-\left(1-\frac{i}{g}\right)^{1/3}\right)
 = \frac{i}{3g-3} - \frac{i/g}{1+u+u^2} > 0
\end{equation*}
attains a strictly positive minimum~$\varepsilon_R:=\min_{5\le g\le R,\,i\in\{1,2\}}\varepsilon_i(g)>0$ depending only on~$R$. By monotonicity of~$\phi_j/j^{1/3}$, we have~$1-\phi_{g-i}/\phi_g\le 1-(1-i/g)^{1/3}=\frac{i}{3g-3}-\varepsilon_i(g)$.

Set~$x=h/g\in[1/5,1]$. Because~$h\le g$ implies~$h-1\le x(g-1)$, the bound~$d+f\le g+2h-3$ gives
\begin{equation*}
 \frac{d+f}{3g-3}
 \le \frac{(g-1)+2(h-1)}{3(g-1)}
 \le \frac{1+2x}{3}\,.
\end{equation*}
Moreover,~$(1+2x)/3\le x^{1/3}$ holds on~$[1/5,1]$ by concavity of~$x^{1/3}$ and endpoint checks: at~$x=1$ both equal~$1$, while at~$x=1/5$ we have~$((1+2/5)/3)^3=(7/15)^3=343/3375<675/3375=1/5$. Combining these inequalities yields
\begin{align*}
 (d-f)\left(1-\frac{\phi_{g-1}}{\phi_g}\right)
 + f\left(1-\frac{\phi_{g-2}}{\phi_g}\right)
 &\le \frac{d+f}{3g-3} - (d-f)\varepsilon_1(g) - f\varepsilon_2(g)\\
 &\le \frac{1+2x}{3} - d\,\varepsilon_R
 \le x^{1/3} - d\,\varepsilon_R
 \le \frac{\phi_h}{\phi_g} - d\,\varepsilon_R\,.
\end{align*}
Since~$\beta=0$ occurs only when~$h=g$, we have~$(1-\beta)\phi_h=(1-\beta)\phi_g$, so~$\beta\phi_h+d\phi_g=(d-1+\beta)\phi_g+\phi_h=p\phi_g+\phi_h$. Fixing~$\eta_R>0$ depending only on~$R$ with~$2\eta_R\le\min\{\varepsilon_R,\,2/5^{1/3}-1\}$ (note~$2/5^{1/3}=(8/5)^{1/3}>1$) and using~$d\ge p$, the total decay exponent on the right-hand side of~\eqref{eq:conditionalentropy} satisfies
\begin{align*}
 \beta\phi_h + (d-f)\phi_{g-1} + f\phi_{g-2}
 &= p\phi_g + \phi_g\left[\frac{\phi_h}{\phi_g}
    - (d-f)\left(1-\frac{\phi_{g-1}}{\phi_g}\right)
    - f\left(1-\frac{\phi_{g-2}}{\phi_g}\right)\right]\\
 &\ge p\phi_g + d\,\varepsilon_R\phi_g
  \ge (1+2\eta_R)p\phi_g\,.
\end{align*}
Taking~$p$-th roots in~\eqref{eq:conditionalentropy}, summing over the finitely many discrete classes, and adding the small-block estimate from Step~2 (since~$2/5^{1/3}\ge 1+2\eta_R$) gives
\begin{equation*}
 \mathsf Z_g \le C_R(2+D)^{C_R} e^{-(1+2\eta_R)\phi_g}\,.
\end{equation*}
Since~$\phi_g\ge\phi_K\ge C_R'\log(2+D)$, choosing the constant~$C_R'$ sufficiently large absorbs~$C_R(2+D)^{C_R}$ into~$e^{\eta_R\phi_g}$, yielding~$\mathsf Z_g\le e^{-(1+\eta_R)\phi_g}$ and closing the induction.
\end{proof}

\subsubsection{Selecting graphs by their extensions}

We retain the finite graph setting of~\eqref{eq:abstractrank} and fix a nonnegative integer~$R$. Let~$A$ be either empty or a prescribed unstamped subgraph, with containment~$H\supseteq A$ ignoring stamps. Given nonnegative weights~$a_0,\ldots,a_R$, define a probability law~$\pi$ on connected stamped subgraphs~$H\supseteq A$ of rank at most~$R$ by
\begin{equation}\label{eq:selectlaw}
 z_g=\sum_{\substack{H\supseteq A\\g(H)=g}}\mathsf W(H),\qquad
 Z=\sum_{g=0}^R a_g z_g>0,\qquad
 \pi(H)=\frac{a_{g(H)}\mathsf W(H)}{Z}\,,
\end{equation}
setting~$z_g=0$ for~$g\notin[0,R]$ and~$\pi=0$ off the indicated family. For an integer~$n\ge 1$ and any~$H$ with~$\mathsf W(H)>0$, define its extension weight of rank increment~$j$ by
\begin{equation}\label{eq:extensionabstract}
 \mathcal E_j^{(n)}(H)=
 \sum_{\substack{J\supseteq H,\ k(J)\le n\\g(J)=g(H)+j}}
     \frac{\mathsf W(J)}{\mathsf W(H)}\,,
\end{equation}
where~$J$ retains the stamps of~$H$ and~$J=H$ is permitted. Write~$C_A(H)$ for the set of edges of~$H$ outside~$A$ that lie on at least one cycle of~$H$.

\begin{theorem}[Selection by extension and deletion]\label{thm:extract}
In the setting of~\eqref{eq:selectlaw}--\eqref{eq:extensionabstract}, let~$v_e>0$ be numbers satisfying
\begin{equation}\label{eq:delhyp}
 \sum_l\mathsf W(J+e_l)\le v_e\mathsf W(J)
\end{equation}
for every connected stamped subgraph~$J$ and every ambient edge~$e\notin E(J)$ joining two vertices of~$J$, where~$e_l$ denotes~$e$ equipped with stamp~$l$. For arbitrary thresholds~$T_{g,j}>0$ and~$s_g\ge 0$, consider the event that~$k(H)\le n$ and, setting~$g=g(H)$, either
\begin{itemize}
 \item $\mathcal E_j^{(n)}(H)>T_{g,j}$ for some~$0\le j\le R-g$, or
 \item $v_e<s_g$ for some~$e\in C_A(H)$.
\end{itemize}
Then the probability of this event under~$\pi$ is at most
\begin{equation}\label{eq:selectioncost}
 \frac1Z\sum_{g=0}^R a_g
 \left((n+1)2^n\sum_{j=0}^{R-g}\frac{z_{g+j}}{T_{g,j}}
       +(n+1)^2s_g(z_{g-1}+z_{g-2})\right)\,.
\end{equation}
Moreover, when~$s_g=0$ for all~$g$, the extension bound holds for arbitrary nonnegative weights without assuming~\eqref{eq:delhyp}.
\end{theorem}

\begin{proof}
We bound the two violating events separately at each rank~$0\le g\le R$ and sum against~$a_g/Z$.

\emph{Step 1 (Extension event).}
Fix~$0\le g\le R$ and~$0\le j\le R-g$. Any connected subgraph~$J$ with~$k(J)\le n$ satisfies~$|V(J)|\le k(J)+1\le n+1$. Every connected subgraph~$H\subseteq J$ (with inherited stamps) is either a singleton vertex or uniquely determined by a nonempty subset of~$E(J)$, so
\begin{equation*}
 \#\{H\subseteq J:\,H\supseteq A,\ g(H)=g\}
 \le (2^{k(J)}-1) + |V(J)|
 \le (2^n-1) + (n+1)
 \le (n+1)2^n\,.
\end{equation*}
Applying Markov's inequality, expanding~\eqref{eq:extensionabstract}, cancelling~$\mathsf W(H)>0$, and exchanging the order of summation gives
\begin{align*}
 \sum_{\substack{H\supseteq A,\ k(H)\le n\\ g(H)=g,\ \mathcal E_j^{(n)}(H)>T_{g,j}}}\mathsf W(H)
 &\le \frac{1}{T_{g,j}}
      \sum_{\substack{H\supseteq A,\ k(H)\le n\\ g(H)=g,\ \mathsf W(H)>0}}
      \mathsf W(H)\mathcal E_j^{(n)}(H)\\
 &\le \frac{1}{T_{g,j}}
      \sum_{\substack{J\supseteq A,\ k(J)\le n\\ g(J)=g+j}}
      \mathsf W(J)\cdot\#\{H\subseteq J:\,H\supseteq A,\ g(H)=g\}\\
 &\le \frac{(n+1)2^n}{T_{g,j}}\,z_{g+j}\,.
\end{align*}

\emph{Step 2 (Cycle-edge deletion event).}
If~$H\supseteq A$ has~$g(H)=g$, $k(H)\le n$, and contains an edge~$e\in C_A(H)$ with~$v_e<s_g$, then deleting~$e$ leaves a connected stamped subgraph~$J=H\setminus\{e\}\supseteq A$ with
\begin{equation*}
 k(J)=k(H)-1<n,\qquad
 0\le g(J)=g-1-\ind_{\{e\in\mathcal F\}}\in\{g-1,g-2\}
\end{equation*}
(nonnegativity holds because a cyclic edge forces~$g(H)\ge 1$, and a cyclic edge in~$\mathcal F$ forces~$g(H)\ge 2$). Moreover,~$e$ joins two vertices of~$J$, and since~$|V(J)|\le k(J)+1\le n+1$, there are at most~$\binom{|V(J)|}{2}\le (n+1)^2$ choices for~$e$. Applying~\eqref{eq:delhyp} to sum over all stamps~$l$ on~$e$ yields
\begin{align*}
 \sum_{\substack{H\supseteq A,\ k(H)\le n,\ g(H)=g\\ \exists e\in C_A(H):\,v_e<s_g}}\mathsf W(H)
 &\le \sum_{\substack{J\supseteq A,\ k(J)<n\\ g(J)\in\{g-1,g-2\}}}
      \sum_{\substack{e\notin E(J)\\ e\subseteq V(J),\ v_e<s_g}}
      \sum_l \mathsf W(J+e_l)\\
 &\le \sum_{\substack{J\supseteq A,\ k(J)<n\\ g(J)\in\{g-1,g-2\}}}
      \binom{|V(J)|}{2}\,s_g\mathsf W(J)
  \le (n+1)^2 s_g(z_{g-1}+z_{g-2})\,.
\end{align*}

Multiplying the bounds of Steps~1 and~2 by~$a_g/Z$ and summing over~$g$ and~$j$ gives~\eqref{eq:selectioncost}. Only Step~2 uses~\eqref{eq:delhyp}; when~$s_g=0$ for all~$g$, the event~$\{v_e<0\}$ is empty (as~$v_e>0$), so the extension bound holds for arbitrary nonnegative weights.
\end{proof}

\subsection{Weights and rank thresholds for the particle system}\label{s:pressure}\label{s:terminal}

We work in the setup of~\eqref{eq:abstractrank} on the complete graph on~$N$ labels with stamps~$1,\ldots,m$, and set~$L=\log N$. Throughout this subsection, the edge weights~$w_{e,l}\ge 0$ with~$w_e=\sum_l w_{e,l}>0$ and the distinguished edge set~$\mathcal F$ may be completely arbitrary; they will be specified from the particle trajectories in Section~\ref{s:sync}.

\subsubsection{Variation of the stamps}

Given a stamped graph~$H$, simultaneously delete all vertices of degree at most~$1$ to form~$H^{(1)}$, and repeat this pruning operation once more to obtain the \emph{double-pruned core}~$H^{(2)}$. Letting~$d_v=\deg_{H^{(2)}}(v)$, define
\begin{equation}\label{eq:complex}
 u(H)=\sum_{v\in H^{(2)}} \left((d_v-2)_+
      +\ind_{\{d_v=2\}}\frac{|l_e-l_f|}{m}\right),
\end{equation}
where~$e,f$ are the two edges incident to~$v$ when~$d_v=2$. Any tree of depth at most~$2$ loses all of its edges after two rounds of pruning, so~$u(H)=0$. On any simple path~$e_0,e_1,\dots,e_{k-1}$ in~$H$, only the first two and last two edges can be pruned; among the~$k-1$ consecutive transitions~$(e_r,e_{r+1})$, the at most~$4$ boundary transitions~$r\in\{0,1,k-3,k-2\}$ each satisfy~$|l_{e_r}-l_{e_{r+1}}|/m\le 1$, while every remaining interior vertex~$v\in H^{(2)}$ has~$|l_{e_r}-l_{e_{r+1}}|/m$ bounded by its summand in~\eqref{eq:complex}. Hence
\begin{equation*}
 \sum_{r=0}^{k-2}\frac{|l_{e_r}-l_{e_{r+1}}|}{m} \le 4 + u(H)\,.
\end{equation*}
Because each time~$t_e$ chosen in~$J_{l_e}$ (applying this to~$(t_e)_+$ for extended negative pins of stamp~$1$, where~$(t_e)_+=0\in J_1$) satisfies~$|(t_e)_+-l_e\ell|\le\ell=T/m$, the triangle inequality gives
\begin{equation*}
 \sum_{r=0}^{k-2}\big|(t_{e_r})_+-(t_{e_{r+1}})_+\big|
 \le \ell\sum_{r=0}^{k-2}\big(|l_{e_r}-l_{e_{r+1}}|+2\big)
 \le T\left(4+u(H)+\frac{2k(H)}{m}\right).
\end{equation*}

\begin{lemma}\label{l:join}
The quantity~$u$ is nondecreasing under graph inclusion. Moreover, if~$H$ is the edge-disjoint union of two graphs~$H_1$ and~$H_2$ sharing at most~$d$ vertices, then
\begin{equation*}
 |u(H)-u(H_1)-u(H_2)|\le C d\,.
\end{equation*}
In fact, $u(H)$ can be distributed in nonnegative amounts of size at most~$2$ among the edges of~$H$ so that the sum of the amounts on the edges of either part~$H_i$ differs from~$u(H_i)$ by at most~$C d$. For disconnected subgraphs, the formula for~$u$ is applied component by component.
\end{lemma}

\begin{proof}
\emph{Step 1 (Edge allocation and monotonicity).}
At each surviving vertex~$v\in H^{(2)}$ of degree~$q=d_v\ge 2$, order the normalized stamps~$s_i=l_i/m\in[0,1]$ of its incident edges in~$H^{(2)}$ as~$s_1\le\cdots\le s_q$, and let~$a$ be a median of~$\{s_1,\dots,s_q\}$. Assign initial local masses~$\alpha_{v,i}^{(0)}=|s_i-a|\in[0,1]$. By the triangle inequality, any pair of incident edges satisfies
\begin{equation*}
 \alpha_{v,i}^{(0)}+\alpha_{v,j}^{(0)} = |s_i-a|+|s_j-a| \ge |s_i-s_j|\,,
\end{equation*}
with equality when~$q=2$, matching~\eqref{eq:complex} identically. For~$q\ge 3$, pairing opposite order statistics~$(s_i,s_{q+1-i})$ gives
\begin{equation*}
 \sum_{i=1}^q \alpha_{v,i}^{(0)}
 = \sum_{i=1}^{\lfloor q/2\rfloor}(s_{q+1-i}-s_i)
 \le \lfloor q/2\rfloor
 \le q-2 \le q\,.
\end{equation*}
We may therefore increase these values to~$\alpha_{v,i}\in[\alpha_{v,i}^{(0)},1]$ obeying~$\sum_{i=1}^q\alpha_{v,i}=q-2$. For every subset~$I$ of~$j=|I|\ge 3$ incidences at~$v$,
\begin{equation*}
 \sum_{i\in I}\alpha_{v,i}
 = j - \sum_{i\in I}(1-\alpha_{v,i})
 \ge j - \sum_{i=1}^q(1-\alpha_{v,i})
 = j - \big(q-(q-2)\big)
 = j-2\,,
\end{equation*}
while for~$|I|=2$ we retain~$\sum_{i\in I}\alpha_{v,i}\ge\sum_{i\in I}\alpha_{v,i}^{(0)}\ge |s_{i_1}-s_{i_2}|$.

Set~$\alpha_{v,e}=0$ for all remaining vertex--edge incidences, and define~$a_e=\alpha_{v,e}+\alpha_{w,e}\in[0,2]$ for each edge~$e=vw\in E(H)$. Because double pruning preserves inclusion ($J\subseteq H\implies J^{(1)}\subseteq H^{(1)}\implies J^{(2)}\subseteq H^{(2)}$), summing the local dominance bounds over~$v\in J^{(2)}$ gives
\begin{equation*}
 u(H)=\sum_{e\in E(H)}a_e,\qquad
 u(J)\le\sum_{e\in E(J)}a_e\quad(J\subseteq H)\,,
\end{equation*}
verifying~\eqref{eq:allocation} for~$u$ and in particular monotonicity under inclusion.

\emph{Step 2 (Discrepancy on edge-disjoint unions).}
Fix~$i\in\{1,2\}$ and let~$a_r$ ($r=0,1,2$) be the number of extra edges of~$H_i$ surviving~$r$ pruning rounds inside~$H$ that were deleted after~$r$ rounds in~$H_i$ alone; thus~$a_0=0$. At round~$r\to r+1$, a previously common edge of~$H_i$ deleted in~$H_i^{(r+1)}$ has an endpoint~$v$ of degree~$1$ in~$H_i^{(r)}$. To survive inside~$H^{(r+1)}$, that specific degree-$1$ endpoint~$v$ must belong to the set~$B_r$ of shared vertices ($\le d$) and endpoints of the~$a_r$ extra edges ($\le 2a_r$). Because each~$v\in B_r$ has at most one incident edge in~$H_i^{(r)}$ when it is a degree-$1$ endpoint, mapping each saved common edge to its saving endpoint is injective into~$B_r$, so at most~$|B_r|\le d+2a_r$ common edges are saved. Hence
\begin{equation*}
 a_{r+1} \le a_r + d + 2a_r = 3a_r + d
 \quad\Longrightarrow\quad
 a_1\le d,\quad a_2\le 4d\,.
\end{equation*}

Let~$U\subseteq V(H_i)$ consist of the~$\le d$ shared vertices together with the~$\le 2a_2\le 8d$ endpoints of the extra surviving edges in~$H^{(2)}\cap H_i$, so~$|U|\le 9d$. For every~$v\notin U$, the surviving~$H_i$-incidences and local masses at~$v$ agree identically with~$H_i^{(2)}$. For~$v\in U$, set~$d_v^{\mathrm{in}}=\deg_{H^{(2)}\cap H_i}(v)$, $d_v^{(i)}=\deg_{H_i^{(2)}}(v)$, $s_v=\sum_{e\in E(H_i)\text{ at }v}\alpha_{v,e}$, and write~$u_v(H_i)$ for the~$v$-summand in~\eqref{eq:complex} for~$H_i$. Because~$0\le\alpha_{v,e}\le 1$ and~$\sum_{e\in E(H^{(2)})\text{ at }v}(1-\alpha_{v,e})\le 2$, we have~$d_v^{\mathrm{in}}-2\le s_v\le d_v^{\mathrm{in}}$, and by~\eqref{eq:complex} likewise~$|u_v(H_i)-d_v^{(i)}|\le 2$:
\begin{equation*}
 |s_v-d_v^{\mathrm{in}}|\le 2,\qquad
 |u_v(H_i)-d_v^{(i)}|\le 2,\qquad
 \sum_{v\in U}\big|d_v^{\mathrm{in}}-d_v^{(i)}\big| = 2a_2 \le 8d\,.
\end{equation*}
Therefore,
\begin{equation*}
 \left|\sum_{e\in E(H_i)}a_e - u(H_i)\right|
 \le \sum_{v\in U}\Big(|s_v-d_v^{\mathrm{in}}| + |d_v^{\mathrm{in}}-d_v^{(i)}| + |d_v^{(i)}-u_v(H_i)|\Big)
 \le 4\cdot 9d + 8d = 44d\,.
\end{equation*}
Summing over~$i=1,2$ yields~$|u(H)-u(H_1)-u(H_2)|\le 88d$.
\end{proof}

\subsubsection{Large weights on cycles}

Fix a capping parameter~$\zeta>0$ and define the cycle-capping factor
\begin{equation}\label{eq:cap}
 b(H)=\prod_{e\notin D,\ e\in E(H)}\min(1,N^\zeta/w_e),
\end{equation}
where~$D$ is a maximum spanning tree of~$H$ with respect to the edge weights~$w_e$, extended component by component to disconnected graphs. Letting~$r_x(H)$ denote the cycle rank of the subgraph~$\{e\in E(H):w_e>x\}$ summed over connected components, we have the exact integral representation
\begin{equation}\label{eq:capintegral}
 -\log b(H)=\int_{N^\zeta}^{\infty} r_x(H)\,\frac{\dd x}{x}\,.
\end{equation}
Indeed, by the exchange property of maximum spanning trees, the edges of~$D$ with~$w_e>x$ span every connected component of~$\{w_e>x\}$, leaving exactly~$r_x(H)$ edges outside~$D$ above level~$x$. Integrating~$\log^+(w_e/N^\zeta)=\int_{N^\zeta}^\infty\ind_{\{w_e>x\}}\,\dd x/x$ over~$e\notin D$ gives~\eqref{eq:capintegral}. Any other spanning tree misses at least~$r_x(H)$ edges above~$x$ and therefore gives a no larger product in~\eqref{eq:cap}; hence~$b(H)$ is the maximum of finitely many continuous products (including at ties), with strictly positive denominators~$w_e>0$ by the initial term in~\eqref{eq:w} even when individual stamped weights vanish.

Allocating~$a_e=\log^+(w_e/N^\zeta)$ to each chord~$e\notin D$ and~$a_e=0$ to each~$e\in D$, the inherited forest~$D\cap E(J)$ on any~$J\subseteq H$ misses at least~$r_x(J)$ edges of~$J$ with~$w_e>x$; integrating over~$x>N^\zeta$ verifies~\eqref{eq:allocation} for~$F=-\log b$. In particular,~$b$ is submultiplicative on edge-disjoint unions. Moreover, for any pairwise disjoint edge sets~$P_j\subseteq E(H)$,
\begin{equation}\label{eq:capdeletion}
 \sum_j\big(\log b(H)-\log b(H\setminus P_j)\big)
      \le \log b\!\left(\bigcup_j P_j\right),
\end{equation}
because~$F(H\setminus P_j)\le \sum_{e\notin P_j}a_e = F(H)-\sum_{e\in P_j}a_e$ implies
\begin{equation*}
 \sum_j\big(F(H)-F(H\setminus P_j)\big)
 \ge \sum_{e\in\bigcup_j P_j}a_e
 \ge F\!\left(\bigcup_j P_j\right).
\end{equation*}

\subsubsection{Penalized sums and large-complexity tails}

Fix constants~$c\in(0,1)$ and~$B>1$ independent of~$N$, and define
\begin{align}
 S(H)&=\frac{k(H)^2}{c^2 L}+\frac{L u(H)^2}{B^2},
 &P(H)&=e^{-S(H)} b(H)\prod_{e\in E(H)}w_{e,l_e},
 &Z_g&=\sum_{H:\,g(H)=g}P(H).\label{eq:sums}
\end{align}
The sum counts each connected stamped labelled graph once, including the~$N$ singletons in~$Z_0$, with no size cutoff. Define the normalized size complexity
\begin{equation*}
 d(H)=\max\left(\frac{k(H)}{cL},\,\frac{u(H)}{B}\right).
\end{equation*}

\begin{lemma}\label{l:tails}
Fix an integer~$R$, and let~$B$ be sufficiently large depending on~$R$. Suppose that~$Z_g\le N^2$ for all~$0\le g\le R$. Then, for every~$D\ge 100$ and all sufficiently large~$N$, we have
\begin{equation}\label{eq:tails}
 \sum_{\substack{g(H)\le R\\d(H)\ge D}}P(H)
       \le (R+1)^2 N^{4-D^2/100}.
\end{equation}
\end{lemma}

\begin{proof}
\emph{Step 1 (Splitting by the dominant coordinate).}
Write~$x(H)=k(H)/(cL)$ and~$y(H)=u(H)/B$, so that~$S(H)=L\big(x(H)^2+y(H)^2\big)$ and~$d(H)=\max\{x(H),y(H)\}$. Allocate~$x(H)$ by giving each edge mass~$1/(cL)$, and allocate~$y(H)$ by giving each edge mass~$a_e/B$ from Lemma~\ref{l:join} (each at most~$2/B$). For~$B\ge 2$ and~$N$ large ($cL\ge 1$), every edge mass~$\mu(e)$ in either coordinate satisfies~$\mu(e)\le 1$.

For any~$H$ with~$g(H)\le R$ and~$d:=d(H)\ge D\ge 100$, choose a coordinate attaining~$d$ (say~$x(H)=d$; the case~$y(H)=d$ is identical). Fix a spanning tree of~$H$ and temporarily detach one endpoint of each non-tree edge to a fresh leaf while keeping its mass~$\mu(e)$. In the resulting tree~$T$, setting~$t=d/4$, the oriented branch masses~$m(v\to w)$ satisfy
\begin{equation*}
 \sum_{w\sim v} m(v\to w) = d = 4t,\qquad
 m(v\to w) + m(w\to v) = d + \mu(vw) \le d + 1 \le \frac{3}{2}d = 6t
\end{equation*}
(since~$d\ge 100$ and the separating edge~$vw$ is counted once extra). Let~$v_0$ be the sink returned by Step~1 of Theorem~\ref{thm:rank}. Note that~$v_0$ cannot be a fresh detached leaf: any leaf has degree~$1$ in~$T$, so its sole outgoing branch has mass~$d>3t$, contradicting~$m(v_0\to w)\le 3t$. Thus~$v_0\in V(H)$. Restoring the detached chord endpoints preserves connectivity of both parts~$H_1,H_2\subseteq H$ (since the retained endpoint of every chord already connects to~$v_0$ inside its part), and subgraph monotonicity of~$g$ gives~$g(H_1),g(H_2)\le g(H)\le R$, with each side carrying allocated mass at least~$t=d/4$ in the chosen coordinate.

\emph{Step 2 (Superadditivity of~$S$ and summation).}
Let~$x_i,y_i$ denote the total allocated masses of the two coordinates on~$E(H_i)$. By construction~$x_1+x_2=x(H)$, $y_1+y_2=y(H)$, and~$x_1,x_2\ge d/4$. By~\eqref{eq:allocation}, $x(H_i)\le x_i$ and~$y(H_i)\le y_i$, whence
\begin{align*}
 S(H) - S(H_1) - S(H_2)
 &\ge L\big(x(H)^2 + y(H)^2 - x_1^2 - x_2^2 - y_1^2 - y_2^2\big)\\
 &= 2L(x_1 x_2 + y_1 y_2)
  \ge 2L x_1 x_2
  \ge 2L\left(\frac{d}{4}\right)^2
  = \frac{L d^2}{8}
  \ge \frac{L D^2}{8}\,.
\end{align*}
Since~$d(H)\ge D\ge 100>0$ forces~$E(H)\ne\varnothing$, the connected graph~$H$ is uniquely recovered from~$(H_1,H_2)$ as~$H_1\cup H_2$ with inherited stamps. By submultiplicativity of~$b$ on the edge-disjoint union~$H=H_1\cup H_2$, we obtain
\begin{equation*}
 P(H) \le e^{-LD^2/8} P(H_1)P(H_2) = N^{-D^2/8} P(H_1)P(H_2)\,.
\end{equation*}
Summing over~$(H_1,H_2)$ with~$g(H_1),g(H_2)\le R$ yields
\begin{equation*}
 \sum_{\substack{g(H)\le R\\ d(H)\ge D}} P(H)
 \le N^{-D^2/8}\left(\sum_{j=0}^R Z_j\right)^2
 \le (R+1)^2 N^{4-D^2/8}
 \le (R+1)^2 N^{4-D^2/100}\,,
\end{equation*}
proving~\eqref{eq:tails}.
\end{proof}

\subsubsection{The rank thresholds}

If~$a_e$ allocates~$u$ as in Lemma~\ref{l:join}, then monotonicity of~$u$ implies~$u(J)^2\le u(H)u(J)\le\sum_{e\in J}u(H)a_e$ for every~$J\subseteq H$ (with equality at~$J=H$), so~$u(H)a_e$ allocates~$u^2$. Combining this with the allocation for~$-\log b$ and the edge-weight product verifies~\eqref{eq:exactcover} for~$Q(H)=e^{\lambda_0 k(H)^2}P(H)$ with~$\lambda_0=1/(c^2L)\ge 1/D$, where~$D=L\ge 1$.

Fix an integer~$K_*\ge 10$ and a parameter~$0<\delta<1/10$, and define the rank threshold exponents
\begin{equation}\label{eq:threshold}
 t_j=
 \begin{cases}
 1+\delta-(1+\delta+1/20)j/K_* , & 0\le j\le K_*,\\
 -1/20-\xi\log(j/K_*), & j\ge K_*,
 \end{cases}
 \qquad \xi=10^{-6}.
\end{equation}
Let~$G$ be the first integer for which~$t_G\le -30$, and~$R$ be the first integer for which~$t_R\le -64$. Both~$G$ and~$R$ are fixed integers independent of~$N$ (the large upper ranks serve merely to make the bootstrap argument finite). Note that~$t_j\ge t_{K_*}=-1/20>-30$ for~$0\le j\le K_*$ and~$t_{5K_*}=-1/20-\xi\log 5>-1/10>-30$, so~$5K_*<G$. By minimality of~$G$, we have~$t_{G-1}>-30$ and~$t_{G-1}-t_G=\xi\log\frac{G}{G-1}\le\frac{\xi}{K_*}<1$, whence~$t_G>-31$ and, for all~$G\le j\le 10G$,
\begin{equation*}
 t_j = t_G - \xi\log(j/G) > -31 - 10^{-6}\log 10 > -64\,,
\end{equation*}
forcing~$R>10G$ (and in particular~$2G\le R$ and~$G+1\le R$).

\begin{proposition}\label{p:terminal}
Let~$B$ be sufficiently large depending on~$R$, and let~$N$ be sufficiently large. Suppose that
\begin{equation*}
 Z_j\le N^{t_j}\qquad(0\le j\le R).
\end{equation*}
Then we have the strict inequality~$Z_j<N^{t_j}$ for all~$G\le j\le R$.
\end{proposition}

\begin{proof}
Set~$\phi_j=-t_j L=\big(1/20+\xi\log(j/K_*)\big)L>0$ for~$K_*\le j\le R$, so that~$e^{-\phi_j}=N^{t_j}$. Then~$\phi_j$ is strictly increasing in~$j$, while for~$x=j/K_*\ge 1$, the function~$F(x):=x^{-1/3}(1/20+\xi\log x)$ obeys
\begin{equation*}
 F'(x)
 = x^{-4/3}\!\left(\xi - \frac{1}{3}\Big(\frac{1}{20}+\xi\log x\Big)\right)
 \le x^{-4/3}\!\left(\xi - \frac{1}{60}\right) < 0
\end{equation*}
because~$\xi=10^{-6}<1/60$ and~$\log x\ge 0$. Thus~$\phi_j/j^{1/3}=(L/K_*^{1/3})F(j/K_*)$ is strictly decreasing on~$[K_*,R]$. Moreover, with~$D=L$ and~$\lambda_0=1/(c^2L)\ge 1/D$, we have~$\phi_{K_*}=L/20\ge C_R\log(2+L)$ for all sufficiently large~$N$. Theorem~\ref{thm:rank} (applied with~$K=K_*$) requires only the input bounds~$Z_j\le N^{t_j}$ for~$K_*\le j<5K_*$ and outputs~$Z_j\le e^{-(1+\eta_R)\phi_j}<e^{-\phi_j}=N^{t_j}$ for every~$5K_*\le j\le R$. Since~$5K_*<G$, the strict inequality holds for all~$G\le j\le R$.
\end{proof}

\subsection{Extracting graphs from large sums}\label{s:dominant}

Throughout this subsection, we retain the setup of Section~\ref{s:pressure} and the rank thresholds~\eqref{eq:threshold}, and assume the rank-control bounds
\begin{equation}\label{eq:rankcontrol}
  Z_j\le N^{t_j}\qquad (0\le j\le R).
\end{equation}

\subsubsection{Consequences for small trees and arms}

We claim that for every fixed integer~$k_1$ and every~$\delta_*>\delta$, provided~$B$ is chosen sufficiently large depending also on~$k_1$ and~$\delta_*$ (and~$N$ is sufficiently large),
\begin{equation}\label{eq:smalltree}
 \prod_{e\in D} w_e\le N^{1+\delta_*}
 \quad\text{for every tree $D$ with at most $k_1$ edges.}
\end{equation}
To establish both~\eqref{eq:smalltree} and the arm bound of Section~\ref{s:stops}\ref{it:arms}, root~$D$ arbitrarily (or at the common root~$i$ for a collection of arms) and sweep upward from the leaves. At each vertex, accumulate incoming child remainders together with their attaching edges, setting aside a completed piece and restarting whenever the count of distinguished edges reaches or exceeds~$G$ (for arms, all grouping occurs directly at~$i$). Because each incoming branch contributes at most~$(G-1)+1=G$ distinguished edges, every completed piece is a tree of rank~$j\in[G,2G]$, and the final remainder has rank~$j<G$. Every piece is acyclic, so~$b=1$ on each piece, and the union of pieces uniquely recovers~$D$ (hence the unordered collection of arms when the root is fixed). Summing products of penalized piece weights~$P$ over all stampings and all ordered piece lists gives
\begin{equation*}
 \left(1+\sum_{j=0}^{G-1}Z_j\right)\sum_{q=0}^{\infty}
 \left(\sum_{j=G}^{2G} Z_j\right)^q
 \le \big(1+G N^{1+\delta}\big)\sum_{q=0}^\infty\big((G+1)N^{-30}\big)^q
 \le C_G N^{1+\delta}\,,
\end{equation*}
since~$2G\le R$ and~$Z_j\le N^{-30}$ for~$G\le j\le 2G$ by~\eqref{eq:rankcontrol}. Removing the penalties~$e^{-S}$:
\begin{itemize}[leftmargin=1.8em,itemsep=0.1em]
 \item \emph{Small trees~\eqref{eq:smalltree}:} by~\eqref{eq:complex}, every piece satisfies~$u\le 2k$, so superadditivity of squares gives
 \begin{equation*}
  \sum_{\text{pieces}} S
  \le \frac{k_1^2}{c^2 L} + \frac{4L k_1^2}{B^2}
  \le \frac{\delta_*-\delta}{2}\,L
 \end{equation*}
 once~$4k_1^2/B^2<(\delta_*-\delta)/2$ and~$N$ is large. Multiplying~$C_G N^{1+\delta}$ by~$e^{\sum S}\le N^{(\delta_*-\delta)/2}$ and absorbing~$C_G\le N^{(\delta_*-\delta)/2}$ yields~\eqref{eq:smalltree}.
 \item \emph{Arms of Section~\ref{s:stops}\ref{it:arms}:} each piece has depth at most~$2$, hence~$u=0$; with at most~$2L$ edges in total,
 \begin{equation*}
  \sum_{\text{pieces}} S \le \frac{(2L)^2}{c^2 L} = \frac{4L}{c^2}\,,
 \end{equation*}
 yielding the arm bound with~$C_*=5+4/c^2$ (absorbing~$C_G N^{1+\delta}\le N^5$ for large~$N$).
\end{itemize}

\subsubsection{Two families of graphs and selection}

Fix a rank-tilt exponent~$\alpha$ satisfying
\begin{equation*}
 0<\alpha<\min\Big\{R^{-1},\ 
         \min_{1\le j\le R}(t_{j-1}-t_j)\Big\}.
\end{equation*}
Consider either of the following two graph sums~$\mathcal Z=\sum_H P_\circ(H)$:
\begin{enumerate}[label=\textup{(\roman*)}]
\item\label{it:plain}
For a rank~$0\le g_0\le R$ attaining the bound~$Z_{g_0}=N^{t_{g_0}}$, take~$\mathcal Z=Z_{g_0}$ and~$P_\circ=P$.
\item\label{it:seed}
For a fixed unstamped connected \emph{specified subgraph}~$A$ of bounded size with~$g(A)\le R$, assume that
\begin{equation*}
 b(A)\prod_{e\in E(A)}w_e\ge N^{-2}.
\end{equation*}
Sum over all connected stamped graphs~$H\supseteq A$ (including stampings of~$A$ itself) of rank at most~$R$, and set
\begin{equation*}
 P_\circ(H)=P(H)N^{\alpha(g(H)-g(A))},
 \qquad \mathcal Z=\sum_H P_\circ(H).
\end{equation*}
Below,~$B$ is required to be sufficiently large also in terms of the fixed upper bound on~$k(A)$.
\end{enumerate}
In case~\ref{it:plain}, Proposition~\ref{p:terminal} automatically guarantees~$g_0<G$. In case~\ref{it:seed}, for any fixed~$0<\epsilon<1$, retaining only the stampings of~$A$ itself (where~$u(A)\le 2k(A)=O(1)$) and taking~$B$ sufficiently large that~$4k(A)^2/B^2<\epsilon/2$ (and then~$N$ large) gives
\begin{equation}\label{eq:seedlower}
 \mathcal Z
 \ge e^{-k(A)^2/(c^2L)-Lu(A)^2/B^2}\,b(A)\prod_{e\in E(A)}w_e
 \ge N^{-\epsilon} b(A)\prod_{e\in E(A)}w_e
 \ge N^{-3}.
\end{equation}

For a stamped graph~$H$ of positive weight with~$d(H)\le 100$ (so~$k(H)\le 100cL$ and~$u(H)\le 100B$), call~$H'$ an \emph{extension} of~$H$ if~$H'$ is connected, contains~$H$ with its stamps, and satisfies~$k(H')\le 300cL$; here~$H'=H$ is permitted. Define the extension sums
\begin{equation}\label{eq:ratio}
 \mathcal E_j(H)=
 \sum_{\substack{H'\ \mathrm{extension}\\g(H')=g(H)+j}}
       \frac{P(H')}{P(H)},\qquad 0\le j\le R-g(H).
\end{equation}

\begin{proposition}\label{p:selection}
Fix~$0<\epsilon<\alpha/10$, and allow at each edge~$e$ a set of exceptional times of measure at most~$N^{-d_1}w_e$ for a fixed constant~$d_1>0$. Here ``time measure'' refers to any measure assigning the prescribed masses~$w_{e,l}$ to the stamp classes; in~\eqref{eq:enhance} we use~$\omega_e$ with the convention on negative times from Section~\ref{s:pulse}. In each positive-mass term~$P_\circ(H)$, we assign times to the edges independently according to these measures conditioned on the stamps.

Then, for~$B$ sufficiently large, $c$ sufficiently small, and~$N$ sufficiently large (in that order), at least half of the total mass~$\mathcal Z$ remains under the following three restrictions:
\begin{enumerate}[label=\textup{(\alph*)}]
 \item\label{it:sized}
 $g(H)<G$, $d(H)\le 100$,
 and~$\mathcal E_j(H)\le N^{\epsilon-\alpha j}$
 for all indices~$j$ in~\eqref{eq:ratio}. If~$t_{g(H)+j}\le -60$,
 we additionally have~$\mathcal E_j(H)\le N^{-20}$.
 \item\label{it:present}
 Every edge belonging to a cycle of~$H$ and lying outside the specified subgraph (that is, every cyclic edge in case~\ref{it:plain}) satisfies~$w_e\ge N^{-4/K_*}$ in case~\ref{it:plain}, and~$w_e\ge N^{-4\alpha}$ in case~\ref{it:seed}.
 \item\label{it:assigned}
 No assigned edge time is exceptional.
\end{enumerate}
\end{proposition}

\begin{proof}
We show that each excluded event carries relative mass~$o(1)$ under the probability law~$\pi$ associated with~$\mathcal Z$.

\emph{Step 1 (Setup, complexity tails, and high ranks).}
Set
\begin{equation*}
 (A,a_g,s_g)=
 \begin{cases}
 (\varnothing,\ind_{\{g=g_0\}},N^{-4/K_*}) &\text{in case~\ref{it:plain}},\\
 (A,N^{\alpha(g-g(A))},N^{-4\alpha}) &\text{in case~\ref{it:seed}}.
 \end{cases}
\end{equation*}
Since~$\alpha R<1$, we have~$a_g\le N$, $z_g\le Z_g\le N^{t_g}$, and~$\mathcal Z>N^{-30}$ (from~$g_0<G$, hence~$t_{g_0}>-30$, in case~\ref{it:plain}, and from~\eqref{eq:seedlower} in case~\ref{it:seed}). Applying Lemma~\ref{l:tails} with~$D=100$, the graphs with~$d(H)>100$ carry relative mass at most
\begin{equation*}
 \frac{1}{\mathcal Z}\sum_{d(H)>100} a_{g(H)} P(H)
 \le \frac{N\cdot (R+1)^2 N^{4-100}}{\mathcal Z}
 \le (R+1)^2 N^{-65} = o(1)\,.
\end{equation*}
Ranks~$g\ge G$ are absent in case~\ref{it:plain} (by Proposition~\ref{p:terminal}), while in case~\ref{it:seed}, using~$z_g\le Z_g\le N^{-30}$ for~$g\ge G$ and~\eqref{eq:seedlower},
\begin{equation*}
 \frac{1}{\mathcal Z}\sum_{g=G}^R a_g z_g
 \le \frac{(R+1)N\cdot N^{-30}}{N^{-3}}
 = (R+1)N^{-26} = o(1)\,.
\end{equation*}

\emph{Step 2 (Extension and cycle-edge bounds via Theorem~\ref{thm:extract}).}
Apply Theorem~\ref{thm:extract} with~$\mathsf W=P$, $n=\lfloor 300cL\rfloor$, and~$v_e=w_e$. Hypothesis~\eqref{eq:delhyp} holds because~$S$ and~$-\log b$ are nondecreasing under graph inclusion (Lemma~\ref{l:join} and~\eqref{eq:capintegral}):
\begin{equation*}
 \sum_l P(J+e_l)
 \le e^{-S(J)}b(J)\left(\prod_{f\in E(J)} w_{f,l_f}\right)\sum_l w_{e,l}
 = w_e P(J)\,.
\end{equation*}
We next bound the shifted rank sums appearing in~\eqref{eq:selectioncost}:
\begin{itemize}[leftmargin=1.8em,itemsep=0.1em]
 \item \emph{Case~\ref{it:plain}:} each forward step lowers~$t_g$ by at least~$\alpha$, so~$z_{g_0+j}\le N^{-\alpha j}Z_{g_0}=N^{-\alpha j}\mathcal Z$ for~$j\ge 0$. For~$i\in\{1,2\}$, we have~$z_{g_0-i}=0$ if~$g_0-i<0$; otherwise the single-step drop~$t_{r-1}-t_r$ equals~$(1+\delta+1/20)/K_*$ for~$r\le K_*$ and~$\xi\log\frac{r}{r-1}\le\xi/K_*\ll(1+\delta+1/20)/K_*$ for~$r>K_*$, whence
 \begin{equation*}
  t_{g_0-i}-t_{g_0}
  \le \frac{2(1+\delta+1/20)}{K_*} < \frac{3}{K_*},\qquad
  s_{g_0} z_{g_0-i}
  \le N^{-4/K_*+3/K_*} Z_{g_0}
  = N^{-1/K_*}\mathcal Z\,.
 \end{equation*}
 \item \emph{Case~\ref{it:seed}:} shifting the tilt gives~$a_g = N^{-\alpha j} a_{g+j}$ for~$j\ge 0$ and~$a_g s_g = N^{\alpha i - 4\alpha} a_{g-i} \le N^{-2\alpha} a_{g-i}$ for~$i\in\{1,2\}$.
\end{itemize}
In both cases, therefore,
\begin{equation*}
 \sum_{g=0}^R a_g z_{g+j} \le N^{-\alpha j}\mathcal Z\quad(j\ge 0),\qquad
 \sum_{g=0}^R a_g s_g z_{g-i} \le N^{-\min(1/K_*,2\alpha)}\mathcal Z\quad(i=1,2).
\end{equation*}
For each~$(g,j)$, take~$T_{g,j}$ to be the smaller applicable threshold from~\ref{it:sized} (note~$\epsilon-\alpha j>-1>-20$, so~$N^{-20}<N^{\epsilon-\alpha j}$ whenever~$t_{g+j}\le -60$). Wherever~$t_{g+j}\le -60$, the extra threshold~$N^{-20}$ contributes, prior to the subgraph factor~$(n+1)2^n$, at most
\begin{equation*}
 \frac{a_g z_{g+j} N^{20}}{\mathcal Z}
 \le \frac{N\cdot N^{-60}\cdot N^{20}}{N^{-30}}
 = N^{-9}\,.
\end{equation*}
Substituting these estimates into~\eqref{eq:selectioncost} yields a relative loss of at most
\begin{equation*}
 C_R\left((n+1)2^n(N^{-\epsilon}+N^{-9}) + (n+1)^2 N^{-\min(1/K_*,2\alpha)}\right) = o(1)
\end{equation*}
once~$c$ is chosen small enough that~$300c\log 2<\epsilon/2$ (giving~$2^n\le N^{\epsilon/2}$). This establishes~\ref{it:sized} and~\ref{it:present} up to~$o(1)$ relative mass.

\emph{Step 3 (Avoiding exceptional edge times).}
By Step~1 we restrict to graphs with~$d(H)\le 100$, hence~$k(H)\le 100cL$ and~$u(H)\le 100B$. Fix an unstamped graph, a single edge~$e$, and all stamps and times on the remaining edges, writing~$H_l$ for the graph with stamp~$l$ on~$e$. Changing~$l$ alters at most the two degree-$2$ endpoint summands of~$e$ in~\eqref{eq:complex}, changing~$u$ by at most~$2$. Whenever a stamp~$l$ gives~$u(H_l)\le 100B$, every stamp~$l'$ satisfies~$u(H_{l'})\le u(H_l)+2$, so
\begin{align*}
 S(H_{l'}) - S(H_l)
 &\le \frac{L}{B^2}\big((u(H_l)+2)^2 - u(H_l)^2\big)
  = \frac{4u(H_l)+4}{B^2}L
  \le \frac{400B+4}{B^2}L
  \le \frac{404}{B}L,\\
 \max_{l:\,u(H_l)\le 100B} e^{-S(H_l)}
 &\le N^{404/B}\min_{l'} e^{-S(H_{l'})}\,.
\end{align*}
Since~$b(H_l)$ is stamp-independent and the exceptional time set~$E_e$ has total measure at most~$N^{-d_1}w_e=N^{-d_1}\sum_{l'}w_{e,l'}$, summing over the stamps~$l$ of~$e$ with their conditional time laws bounds the exceptional-time mass at~$e$ (restricted to~$u(H_l)\le 100B$) by~$N^{404/B-d_1}\sum_{l'}P(H_{l'})$. Summing over all~$k(H)\le 100cL$ edges~$e$ and all graphs with~$k(H)\le 100cL$ bounds the total relative loss from~\ref{it:assigned} by
\begin{equation*}
 100cL\,N^{404/B-d_1} = o(1)
\end{equation*}
once~$B$ is large enough that~$404/B<d_1/2$. Combining Steps~1--3 leaves~$(1-o(1))\mathcal Z\ge \mathcal Z/2$ for large~$N$.
\end{proof}

\subsubsection{One-edge extensions and binary star sums}

\paragraph{One-edge extensions.}
Let~$H$ satisfy Proposition~\ref{p:selection}\ref{it:sized}. Group all missing edges~$e\notin E(H)$ touching~$V(H)$ by their rank increment
\begin{equation*}
 j(e)=\ind_{\{e\subseteq V(H)\}}+\ind_{\{e\in\mathcal F\}}\in\{0,1,2\}\,,
\end{equation*}
and set~$v_e'=w_e$ if~$e$ joins~$V(H)$ to a fresh vertex, and~$v_e'=\min(w_e,N^\zeta)$ if~$e\subseteq V(H)$ is internal. Then, for each~$j\in\{0,1,2\}$,
\begin{equation}\label{eq:boundarysum}
 \sum_{e:\,j(e)=j} v_e'\le N^\epsilon\mathcal E_j(H)\le N^{2\epsilon-\alpha j}\,,
\end{equation}
where the sum runs over all missing edges touching~$V(H)$ with~$j(e)=j$. Indeed,~$g(H)<G$ and~$d(H)\le 100$ give~$g(H)+2\le G+1\le R$ and~$k(H)+1\le\lfloor 300cL\rfloor$ for large~$N$, so every stamped one-edge addition~$H+e_l$ is admissible in~\eqref{eq:ratio}. Attaching a new leaf leaves~$b$ unchanged, while adding an internal edge raises~$r_x$ by at most~$\ind_{\{x<w_e\}}$, so~\eqref{eq:capintegral} gives~$b(H+e)/b(H)\ge\min(1,N^\zeta/w_e)$. By Lemma~\ref{l:join} (with~$H_1=H$, $H_2=\{e\}$ sharing at most~$2$ vertices, and~$u(\{e\})=0$), we have~$u(H+e)-u(H)\le C$, whence
\begin{equation*}
 S(H+e)-S(H)
 \le \frac{2k(H)+1}{c^2 L} + \frac{L\big(2Cu(H)+C^2\big)}{B^2}
 \le \frac{201}{c} + \frac{C'L}{B}
 \le \epsilon L
\end{equation*}
for~$B$ sufficiently large and then~$N$ sufficiently large at fixed~$c$. Consequently,~$\sum_l P(H+e_l)/P(H)\ge N^{-\epsilon}v_e'$, and summing over all missing edges~$e$ with~$j(e)=j$ in~\eqref{eq:ratio} proves~\eqref{eq:boundarysum}. In particular, deterministically for~$H$ (even after examining all weights),
\begin{align}
 w_e&\le N^{2\epsilon}
  &&(\text{every missing edge from }H\text{ to a fresh vertex}),\label{eq:outside}\\
 \min(w_e,N^\zeta)&\le N^{2\epsilon-\alpha}
  &&(\text{every missing internal edge }e\subseteq V(H)).\label{eq:inside}
\end{align}

\paragraph{An additional sum at a binary.}
For~$b\in\tinyset$, set
\begin{equation}\label{eq:starstop}
 Z(b)=\sum_{H\supseteq b,\ g(H)\le R}P(H)N^{\alpha(g(H)-1)},
 \qquad Z(b)\le N^{b_*}w_b\,,
\end{equation}
with the distinguished set~$\mathcal F$ of Section~\ref{s:sync} below (so~$g(b)=1$). Here~$b_*>0$ is small compared with~$\epsilon$ and fixed before~$\kappa$. We include the continuous inequality in~\eqref{eq:starstop} among the stops; the quotient bounds the full series of interactions with outside labels at each binary even across many orbital periods. In particular, for either endpoint~$i$ of~$b$ and every integer~$j\ge 0$,
\begin{equation}\label{eq:starsymmetric}
 \sum_{|J|=j}\prod_{k\in J}w_{ik}
 \le N^{b_*}\exp\!\left(\frac{(j+1)^2}{c^2 L}\right),
\end{equation}
where~$J$ ranges over~$j$-element sets of labels outside~$b$. Indeed, adjoining~$\{ik:k\in J\}$ to~$b$ yields a tree~$H$ of~$j+1$ edges and depth at most~$2$ (so~$u(H)=0$ and~$b(H)=1$) of rank~$g(H)=1$, because distinguished edges form a matching by Proposition~\ref{p:local}\ref{it:fuse}. Summing~$P(H)$ over all stampings gives
\begin{equation*}
 e^{-(j+1)^2/(c^2L)}\,w_b\sum_{|J|=j}\prod_{k\in J}w_{ik}
 \le Z(b) \le N^{b_*}w_b\,,
\end{equation*}
and dividing by~$w_b$ yields~\eqref{eq:starsymmetric}.

\subsection{Times on cycles}\label{s:sync}

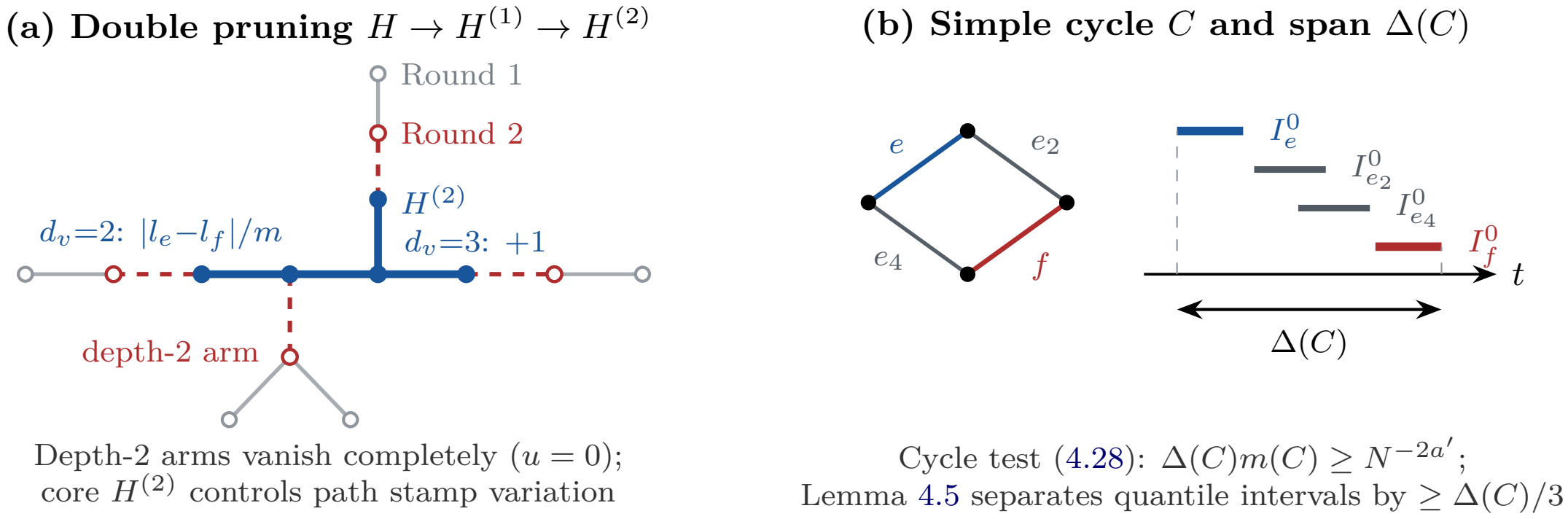
\begin{figure}[htbp]
\centering
\begin{tikzpicture}[>=Stealth, font=\footnotesize]
% Panel (a): Double pruning H -> H^(1) -> H^(2)
\begin{scope}[xshift=0cm]
  \node[font=\footnotesize\bfseries] at (0,2.45) {(a) Double pruning $H\to H^{(1)}\to H^{(2)}$};
  \coordinate (v0) at (-2.75,0.20);
  \coordinate (v1) at (-1.95,0.20);
  \coordinate (v2) at (-1.15,0.20);
  \coordinate (v3) at (-0.35,0.20);
  \coordinate (v4) at (0.45,0.20);
  \coordinate (v5) at (1.25,0.20);
  \coordinate (v6) at (2.05,0.20);
  \coordinate (v7) at (2.85,0.20);

  % Depth-2 arm at v3 (pruned completely)
  \coordinate (a1) at (-0.35,-0.55);
  \coordinate (a2) at (-0.90,-1.12);
  \coordinate (a3) at (0.20,-1.12);
  % Depth-3 branch at v4 (first edge survives in H^(2))
  \coordinate (b1) at (0.45,0.88);
  \coordinate (b2) at (0.45,1.48);
  \coordinate (b3) at (0.45,2.02);

  % Round 1 pruned (gray)
  \draw[figgray!55, line width=1.0pt] (v0)--(v1) (v6)--(v7) (a1)--(a2) (a1)--(a3) (b2)--(b3);
  % Round 2 pruned (red dashed)
  \draw[figred, dashed, line width=1.15pt] (v1)--(v2) (v5)--(v6) (v3)--(a1) (b1)--(b2);
  % Surviving core H^(2) (bold blue)
  \draw[figblue, line width=2.0pt] (v2)--(v3)--(v4)--(v5) (v4)--(b1);

  \foreach \p in {v0,v7,a2,a3,b3}{\draw[figgray!70, fill=white, line width=0.8pt] (\p) circle (1.8pt);}
  \foreach \p in {v1,v6,a1,b2}{\draw[figred, fill=white, line width=0.85pt] (\p) circle (1.9pt);}
  \foreach \p in {v2,v3,v4,v5,b1}{\fill[figblue] (\p) circle (2.3pt);}

  \node[figblue, font=\scriptsize, above left=2pt and -2pt] at (v3) {$d_v{=}2$: $|l_e{-}l_f|/m$};
  \node[figblue, font=\scriptsize, above right=1pt and 3pt] at (v4) {$d_v{=}3$: $+1$};
  \node[figred, font=\scriptsize, left=2pt] at (-0.42,-0.52) {depth-2 arm};
  \node[figgray!85, font=\scriptsize, right=2pt] at (b3) {Round~1};
  \node[figred, font=\scriptsize, right=2pt] at (b2) {Round~2};
  \node[figblue, font=\scriptsize\bfseries, right=2pt] at (b1) {$H^{(2)}$};
  \node[font=\scriptsize, align=center, text=black!80] at (0,-1.62) {Depth-2 arms vanish completely ($u=0$);\\core $H^{(2)}$ controls path stamp variation};
\end{scope}

% Panel (b): Simple cycle C and temporal span Delta(C)
\begin{scope}[xshift=7.45cm]
  \node[font=\footnotesize\bfseries] at (0.15,2.45) {(b) Simple cycle $C$ and span $\Delta(C)$};
  % Cycle C
  \coordinate (c1) at (-2.55,0.85);
  \coordinate (c2) at (-1.65,1.50);
  \coordinate (c3) at (-0.75,0.85);
  \coordinate (c4) at (-1.65,0.20);
  \draw[figblue, line width=1.25pt] (c1) -- node[above left=-1pt, font=\scriptsize] {$e$} (c2);
  \draw[figgray!90!black, line width=1.0pt] (c2) -- node[above right=-1pt, font=\scriptsize] {$e_2$} (c3);
  \draw[figred, line width=1.25pt] (c3) -- node[below right=-1pt, font=\scriptsize] {$f$} (c4);
  \draw[figgray!90!black, line width=1.0pt] (c4) -- node[below left=-1pt, font=\scriptsize] {$e_4$} (c1);
  \foreach \p in {c1,c2,c3,c4}{\fill[black] (\p) circle (2.0pt);}

  % Time axis showing interquartile intervals I^0 and separated intervals
  \draw[->, line width=0.7pt] (-0.05,0.20) -- (3.15,0.20) node[right] {$t$};
  \draw[figblue, line width=2.2pt] (0.25,1.50) -- (0.85,1.50) node[right=2pt, font=\scriptsize] {$I_e^0$};
  \draw[figgray!85!black, line width=1.7pt] (0.95,1.15) -- (1.60,1.15) node[right=2pt, font=\scriptsize] {$I_{e_2}^0$};
  \draw[figgray!85!black, line width=1.7pt] (1.35,0.80) -- (2.00,0.80) node[right=2pt, font=\scriptsize] {$I_{e_4}^0$};
  \draw[figred, line width=2.2pt] (2.05,0.45) -- (2.65,0.45) node[right=2pt, font=\scriptsize] {$I_f^0$};
  \draw[dashed, figgray!70] (0.25,0.20) -- (0.25,1.50);
  \draw[dashed, figgray!70] (2.65,0.20) -- (2.65,0.45);
  \draw[<->, black, line width=0.8pt] (0.25,-0.12) -- node[below=1pt, font=\scriptsize] {$\Delta(C)$} (2.65,-0.12);
  \node[font=\scriptsize, align=center, text=black!80] at (0.30,-1.62) {Cycle test~\eqref{eq:span}: $\Delta(C)m(C)\ge N^{-2a'}$;\\Lemma~\ref{l:span} separates quantile intervals by $\ge \Delta(C)/3$};
\end{scope}
\end{tikzpicture}
\caption{Key combinatorial structures in Section~\ref{sec:part2}. (a) Double pruning $H\to H^{(1)}\to H^{(2)}$ trims depth-2 branches so that arms incur $u=0$, while retaining the core $H^{(2)}$ on which the stamp variation~\eqref{eq:complex} is evaluated. (b) On a simple cycle $C$, the temporal span $\Delta(C)$ measures the diameter of the union of interquartile intervals $I_e^0$ of the enhanced measures $\omega_e/w_e$; Lemma~\ref{l:span} selects two edges $e,f\in C$ with quantile intervals separated by at least $\Delta(C)/3$.}
\label{fig:doubleprune_cycle}
\end{figure}

Write~$I_e[p,r]$ for the interval between the~$p$- and~$r$-quantiles of~$\omega_e/w_e$ ($0<p<r<1$), and~$I_e^0=I_e[1/4,3/4]$. These quantiles vary continuously with the prefix~$s$ by total-variation continuity and strict increase of the continuous distribution function on~$[-b_0,s]$. For a simple cycle~$C$, define its \emph{temporal span} and minimum edge weight by
\begin{equation}\label{eq:span}
 \Delta(C)=\diam\bigcup_{e\in C} I_e^0,\qquad
 m(C)=\min_{e\in C}w_e\,
\end{equation}
(illustrated in Figure~\ref{fig:doubleprune_cycle} alongside the double-pruning core of~\eqref{eq:complex}).

We now specialize~\eqref{eq:rankcontrol} to the weights~\eqref{eq:enhance}, and take the distinguished edge set to be~$\mathcal F=\{e:q_e^0\le N^{-1/3+\nu_1}\}$, where~$\nu_1$ is the largest parameter in the list of Section~\ref{s:local}. Throughout this subsection, we assume~\eqref{eq:rankcontrol}, a controlled prefix, and~\eqref{eq:starstop}. Choose the capping exponent~$\zeta$ in the range
\begin{equation*}
 10\lambda\le\zeta<1/100\,.
\end{equation*}
For a finite collection of parameter pairs~$0<a'<b'<\lambda/10$, set~$k'=\lceil 10^4(G+1)^2/b'\rceil$ and assume~$a'k'\le 1/100$. For each such choice, we test for the existence of a simple cycle~$C$ satisfying~$\Delta(C)m(C)\ge N^{-2a'}$ together with either of the following two properties:
\begin{enumerate}[label=\textup{(\roman*)}]
\item\label{it:syncsingle}
 the cycle~$C$ has at most~$k'$ edges and satisfies~$w_e\ge N^{b'}$ on every edge; or
\item\label{it:syncmulti}
 the cycle~$C$ lies inside a connected graph with at most~$k'$ edges, cycle rank at least~$2$, and~$w_e\ge N^{-a'}$ on all of its edges.
\end{enumerate}
A \emph{strict occurrence} requires strict inequalities for all weight and span thresholds. Continuity excludes a strict occurrence at a first occurrence after time zero, even though~$\Delta(C)$ need not be monotone.

\begin{lemma}\label{l:span}
At an occurrence of the cycle test, one can select two distinct edges~$e,f$ of~$C$ such that any times chosen from two designated quantile intervals on~$e$ and~$f$ are separated by at least~$\Delta(C)/3$. Specifically, on~$e$ this interval can be taken to be either~$I_e[1/10,1/5]$ or~$I_e[4/5,9/10]$, and on~$f$ either~$I_f[2/5,1/2]$ or~$I_f[1/2,3/5]$.

Moreover, for any isolated edge~$e$ with~$w_e\ge N^{-1/10}$, we have
\begin{equation}\label{eq:centralspan}
 I_e[1/10,9/10]\subset [\tau_e-\bk^{C} h_e,\tau_e+\bk^{C} h_e],
 \qquad h_e\pk \diam I_e^0\,.
\end{equation}
For an edge of type~\ref{it:recent} in Proposition~\ref{p:local} with~$D_e^*>N^{-a/2}$, the interval~$I_e[1/10,9/10]$ is contained in a window of radius~$\Delta_0$ outside which the~$\omega_e$-mass is at most~$N^{-1/1000}$.
\end{lemma}

\begin{proof}
\emph{Step 1 (Selecting separated edges~$e,f\in C$).}
Set~$t_{\min}=\min\bigcup_{e'\in C}I_{e'}^0$ and~$t_{\max}=\max\bigcup_{e'\in C}I_{e'}^0$, so that~$t_{\max}-t_{\min}=\Delta(C)>0$ (forced by~$\Delta(C)m(C)\ge N^{-2a'}>0$). Reserve edges~$e_{\min},e_{\max}\in C$ attaining~$t_{\min}$ and~$t_{\max}$ (possibly~$e_{\min}=e_{\max}$). Because~$C$ is a simple cycle,~$|E(C)|\ge 3$, so we may pick a distinct edge~$f\in E(C)\setminus\{e_{\min},e_{\max}\}$. Its median~$m_f\in I_f^0\subset[t_{\min},t_{\max}]$ obeys
\begin{equation*}
 \max\{m_f-t_{\min},\,t_{\max}-m_f\}
 \ge \frac{t_{\max}-t_{\min}}{2}
 = \frac{\Delta(C)}{2}
 > \frac{\Delta(C)}{3}\,.
\end{equation*}
Since quantile intervals are ordered along the distribution function,~$I_{e_{\min}}[1/10,1/5]\subset(-\infty,t_{\min}]$, $I_f[1/2,3/5]\subset[m_f,\infty)$, $I_{e_{\max}}[4/5,9/10]\subset[t_{\max},\infty)$, and~$I_f[2/5,1/2]\subset(-\infty,m_f]$. Thus:
\begin{itemize}[leftmargin=1.8em,itemsep=0.1em]
 \item if~$m_f-t_{\min}\ge\Delta(C)/2$, take~$e=e_{\min}$, giving
 \begin{equation*}
  \inf I_f[1/2,3/5] - \sup I_e[1/10,1/5] \ge m_f-t_{\min} \ge \frac{\Delta(C)}{2} > \frac{\Delta(C)}{3}\,;
 \end{equation*}
 \item if~$t_{\max}-m_f\ge\Delta(C)/2$, take~$e=e_{\max}$, giving
 \begin{equation*}
  \inf I_e[4/5,9/10] - \sup I_f[2/5,1/2] \ge t_{\max}-m_f \ge \frac{\Delta(C)}{2} > \frac{\Delta(C)}{3}\,.
 \end{equation*}
\end{itemize}

\emph{Step 2 (Isolated and type~\ref{it:recent} edges).}
For an isolated edge~$e$ with~$w_e\ge N^{-1/10}$,~\eqref{eq:theta} and~\eqref{eq:isolatedscales} give~$A_e=(Np^2Q_e^2)^{-1}\ak w_e\ge N^{-1/10}$, hence
\begin{equation*}
 p Q_e = (N A_e)^{-1/2} \pk (N w_e)^{-1/2} \le N^{-9/20}\,.
\end{equation*}
Applying the tail estimate in~\eqref{eq:ptail} with~$M_1=\bk^C$ for a sufficiently large fixed exponent~$C$ yields
\begin{equation*}
 \omega_e\big(\R\setminus[\tau_e-\bk^C h_e,\tau_e+\bk^C h_e]\big)
 \pk \big(\bk^{-2C} + N^{-9/20}\big) w_e
 < \frac{w_e}{10}
\end{equation*}
for large~$N$, which forces~$I_e[1/10,9/10]\subset[\tau_e-\bk^C h_e,\tau_e+\bk^C h_e]$. Conversely, integrating the density bound~$\dd\omega_e/\dd t\pk w_e/h_e$ from~\eqref{eq:ptail} over~$I_e^0$ (which has mass~$w_e/2$) gives
\begin{equation*}
 \frac{w_e}{2} = \omega_e(I_e^0) \pk \frac{w_e}{h_e}\,\diam I_e^0
 \quad\Longrightarrow\quad
 h_e \pk \diam I_e^0\,,
\end{equation*}
completing~\eqref{eq:centralspan}. Finally, for an edge of type~\ref{it:recent} in Proposition~\ref{p:local} with~$D_e^*>N^{-a/2}$, using~$\widehat q\le 1$ in~\eqref{eq:Dstar} and~\eqref{eq:enhance} gives~$w_e\ge D_e^*/(A_0L)>N^{-a/2}/(A_0L)$. By~\eqref{eq:recent}, there is a window of radius~$\Delta_0$ outside which the~$\omega_e$-mass is at most~$N^{-1/1000}$. Since~$a/2<1/1000$, we have~$N^{-1/1000}<w_e/10$ for large~$N$, forcing~$I_e[1/10,9/10]$ inside that window.
\end{proof}

Only the shortest gaps, up to the cycle rank, are needed to recover the factor~$b(D)$ of~\eqref{eq:cap}.

\begin{lemma}\label{l:lags}
Suppose that there is no strict occurrence of the cycle test for one of the parameter choices above, and take the fixed tree size in~\eqref{eq:smalltree} to be at least~$k'$, with~$\delta_*<1/10$. Let~$D$ be any simple graph on the~$N$ labels of cycle rank at most~$R$ (possibly disconnected), and assign to its~$n\ge 1$ edges times~$s_e\in[0,s]$. Let~$J$ be the set of indices of the~$\min(R,n-1)$ shortest successive gaps~$d_j$ in the sorted list of these times, and let~$U$ denote the set of edges in~$D$ that belong to some cycle of~$D$ whose edges all have weight greater than~$N^\zeta$. Then
\begin{equation}\label{eq:lagcap}
 \prod_{j\in J}\min(1,N^\zeta d_j)
 \ \le\ b(D)\prod_{e\in U}
          \big(1+|s_e-\tau_e|/h_e\big),\qquad |U|\le R k'.
\end{equation}
\end{lemma}

\begin{proof}
\emph{Step 1 (Component size, $|U|\le Rk'$, and isolation).}
Let~$D_{>\zeta}=\{e\in E(D):w_e>N^\zeta\}$. Every connected component of~$D_{>\zeta}$ has fewer than~$k'$ vertices: otherwise it would contain a tree~$T$ of~$k'-1$ edges satisfying
\begin{equation*}
 \prod_{e\in T} w_e > N^{(k'-1)\zeta} > N^{1+\delta_*}\,,
\end{equation*}
since~$\zeta\ge 10\lambda>10b'$, $k'\ge 10^4/b'$, and~$\delta_*<1/10$, contradicting~\eqref{eq:smalltree}. By subgraph monotonicity of cycle rank,~$D_{>\zeta}$ has cycle rank at most~$R$; inductively deleting one edge from a simple cycle lowers the cycle rank by~$1$ and removes only that cycle's edges from~$U$, so~$U$ is covered by at most~$R$ simple cycles of length~$<k'$, giving~$|U|\le Rk'$. Moreover, since~$N^\zeta\ge N^{10\lambda}\ge N^{2\lambda}$, every edge in~$D_{>\zeta}$ is isolated by Proposition~\ref{p:local}\ref{it:large}.

\emph{Step 2 (Temporal span of surviving cycles at level~$x>N^\zeta$).}
Fix~$x>N^\zeta$, write~$D_{>x}=\{e\in E(D):w_e>x\}$, and temporarily delete
\begin{equation*}
 B_x=\big\{e\in U:w_e>x,\quad h_e\le (4x)^{-1}<h_e+|s_e-\tau_e|\big\}.
\end{equation*}
Every simple cycle~$C\subseteq D_{>x}\setminus B_x$ lies inside a component of fewer than~$k'$ vertices and satisfies~$w_e>x>N^\zeta>N^{b'}$ on every edge. Absence of a strict occurrence of~\ref{it:syncsingle} therefore forces~$\Delta(C)x\le \Delta(C)m(C)\le N^{-2a'}$. By~\eqref{eq:centralspan}, every~$e\in C$ obeys
\begin{equation*}
 h_e \pk \diam I_e^0 \le \Delta(C) \le N^{-2a'} x^{-1}\,.
\end{equation*}
For the fixed exponent~$C$ in the inclusion of~\eqref{eq:centralspan}, smallness of~$\kappa$ relative to~$a'$ yields~$x\bk^C h_e = o(1)$, and in particular~$h_e\le (4x)^{-1}$ for large~$N$. Survival outside~$B_x$ then forces~$|s_e-\tau_e|\le (4x)^{-1}$. Letting~$m_e\in I_e^0$ be the median of~$\omega_e/w_e$, we have~$|m_e-\tau_e|\le\bk^C h_e=o(x^{-1})$ by~\eqref{eq:centralspan} and~$|m_e-m_{e'}|\le\Delta(C)=o(x^{-1})$ for all~$e,e'\in C$. Hence every pair~$e,e'\in C$ satisfies
\begin{align*}
 |s_e-s_{e'}|
 &\le |s_e-\tau_e|+|\tau_e-m_e|+|m_e-m_{e'}|+|m_{e'}-\tau_{e'}|+|\tau_{e'}-s_{e'}|\\
 &\le \frac{1/2+o(1)}{x}
  \le \frac{1}{x}\,.
\end{align*}

\emph{Step 3 (Gap counting and integration).}
Split the full sorted list of~$n$ times~$\{s_e:e\in E(D)\}$ into contiguous runs by cutting at every successive gap~$d_j>1/x$. By Step~2, every simple cycle in~$D_{>x}\setminus B_x$ lies inside a single run. Deleting all non-first edges of~$D_{>x}\setminus B_x$ within every run removes at most~$\#\{j:d_j\le 1/x\}$ edges (each deleted non-first edge is immediately preceded by an intra-run gap~$d_j\le 1/x$) and destroys every cycle. Since the cycle rank of~$D_{>x}\setminus B_x$ is also bounded by~$R$, it is at most
\begin{equation*}
 \min\!\big(R,\,\#\{j:d_j\le 1/x\}\big) = \#\{j\in J:d_j\le 1/x\}\,.
\end{equation*}
Because each deletion in~$B_x$ lowers cycle rank by at most~$1$,
\begin{equation*}
 r_x(D) \le |B_x| + \#\{j\in J:d_j\le 1/x\}\,.
\end{equation*}
If~$d_j=0$ for some~$j\in J$, then~\eqref{eq:lagcap} is trivial. Assuming~$d_j>0$ for all~$j\in J$, integrate against~$\dd x/x$ over~$(N^\zeta,\infty)$ and invoke~\eqref{eq:capintegral}. Using
\begin{align*}
 \int_{N^\zeta}^\infty \ind_{\{e\in B_x\}}\,\frac{\dd x}{x}
 &\le \int_{(4(h_e+|s_e-\tau_e|))^{-1}}^{(4h_e)^{-1}}\frac{\dd x}{x}
  = \log\!\left(1+\frac{|s_e-\tau_e|}{h_e}\right)
  &&(e\in U),\\
 \int_{N^\zeta}^\infty \ind_{\{d_j\le 1/x\}}\,\frac{\dd x}{x}
 &= \log^+\!\left(\frac{1}{N^\zeta d_j}\right)
  = -\log\min(1,N^\zeta d_j)
  &&(j\in J),
\end{align*}
we obtain
\begin{equation*}
 -\log b(D)
 \le \sum_{e\in U}\log\!\left(1+\frac{|s_e-\tau_e|}{h_e}\right)
     - \sum_{j\in J}\log\min(1,N^\zeta d_j)\,.
\end{equation*}
Exponentiating yields~\eqref{eq:lagcap}.
\end{proof}

\subsection{Choosing which relative phases to keep}\label{s:reduce}

The forest edges will supply relative-phase coordinates; omitted edges are estimated with those coordinates fixed, treating a specified connected subgraph~$A$ separately in case~\ref{it:seed}.

Retain the controlled prefix,~\eqref{eq:rankcontrol}, and~\eqref{eq:starstop} of Section~\ref{s:sync}, and assume throughout that the cycle tests of Section~\ref{s:sync} have no strict occurrences for a finite collection of parameter choices. From this collection fix an ordered list of~$4G+10$ triples~$(b_j,a_j,k_j)$ in place of~$(b',a',k')$. Write~$b_{\min}=\min b'$ and~$k_{\max}=\max k'$ across the entire collection, and assume~$b_{\min}\le b_j<\lambda/10$ and~$a_j<\alpha$ for every~$j$, where~$\alpha<10^{-7}(G+1)^{-4}$. Fix~$0<\eta_0<1/100$, and invoke~\eqref{eq:smalltree} for all trees of size up to
\begin{equation*}
 k_{\mathrm{lim}}=\lceil (G+4)(k_{\max}+2)+100/\eta_0\rceil
\end{equation*}
with~$\delta_*<a/100$, taking~$B$ sufficiently large in terms of~$k_{\mathrm{lim}}$.

\subsubsection{Enlarging a specified subgraph}

For any edge set~$E$, define its \emph{negative contribution} by~$\nu^-(E):=\sum_{e\in E}(-\log_N w_e)_+$. We construct the specified subgraph~$A$ from a local or cycle-test occurrence starting from an initial seed~$A_0'$:
\begin{itemize}[leftmargin=1.8em,itemsep=0.1em]
 \item for an occurrence in~\eqref{eq:Wtestloc}--\eqref{eq:Itestloc}, take~$A_0'$ to be the two edges~$e,f$ (choosing any~$f\sim e$ in~\eqref{eq:Itestloc});
 \item for an occurrence in Section~\ref{s:sync}, take~$A_0'$ to be the simple cycle~$C$ in~\ref{it:syncsingle} or the connected graph in~\ref{it:syncmulti}.
\end{itemize}
Every seed obeys~$\nu^-(E(A_0'))\le 6/5$:
\begin{itemize}[leftmargin=1.8em,itemsep=0.1em]
 \item by the initial term of~\eqref{eq:w}, $q_e(0)\le 1$, and compact initial support ($r(0)\le 2C_0$), every edge satisfies the universal floor
 \begin{equation*}
  w_e \ge \raw_e(0) \ge \frac{1}{A_0 L N r(0)^2 q_e(0)^2} \ge \frac{1}{4C_0^2 A_0 L N} \ge N^{-6/5}
 \end{equation*}
 for large~$N$, so any single edge contributes at most~$6/5$;
 \item in each local test~\eqref{eq:Wtestloc}--\eqref{eq:Itestloc}, at least one of the two edges~$e,f$ has weight~$\ge 1$ (since~$Q,q^0\gtrsim N^{-1/3}$ on nonempty dyadic sets gives~$N^{1-\rho}Q^2\gg 1$ and~$N^{1-4\chi}(q^0)^2\gg 1$; in~\eqref{eq:Rtestloc}~$w_f\ge N^{1-3\sigma}\gg 1$ and~$w_e\ge D_e^*/(A_0L)$; in~\eqref{eq:Itestloc}~$w_e\ge\omega_e(J)\ge N^{1-4\chi}(q_e^0)^2\gg 1$), so at most one edge contributes to~$\nu^-(E(A_0'))$;
 \item in the cycle tests, every edge satisfies~$w_e\ge N^{-a'}$ and there are at most~$k'$ edges, giving~$\nu^-(E(A_0'))\le a'k'\le 1/100<6/5$.
\end{itemize}

Starting from~$A=A_0'$, iteratively enlarge~$A$ by applying either operation whenever possible:
\begin{enumerate}[label=\textup{(\arabic*)}]
\item\label{it:growone}
 Adjoin a new edge~$e$ incident to a vertex of~$A$ with~$w_e>N^{\eta_0}$.
\item\label{it:growcycle}
 Adjoin at most~$k_{\max}$ new edges so that the resulting union is connected and has strictly larger cycle rank, subject to the requirement that all new edges satisfy~$w_e\ge N^{-4\alpha}$, and all but at most~$100(G+1)^2$ of them satisfy~$w_e\ge N^{b_{\min}}$.
\end{enumerate}

\begin{lemma}\label{l:grow}
The enlargement procedure terminates, and the resulting graph~$A$ satisfies
\begin{equation*}
 k(A)\le k_{\mathrm{lim}},\qquad g(A)<G,\qquad
 b(A)\prod_{e\in E(A)}w_e\ge N^{-2}.
\end{equation*}
Moreover, the total negative contribution added during the enlargement is at most~$400(G+1)^3\alpha$.
\end{lemma}

\begin{proof}
\emph{Step 1 (Connected exposure and stopping counts).}
Expose~$A_0'$ and then each enlargement step edge by edge in connected order (repeatedly selecting an unexposed edge incident to the current vertex set), keeping every intermediate subgraph connected and raising~$g$ by at most~$2$ per edge. Stop early at the first occurrence of either:
\begin{itemize}[leftmargin=1.8em,itemsep=0.1em]
 \item a \emph{rank stop}: $g\ge G$; or
 \item a \emph{vertex stop}: operation~\ref{it:growone} introduces its~$\lceil 100/\eta_0\rceil$-th new vertex.
\end{itemize}
Every completed application of~\ref{it:growcycle} and every application of~\ref{it:growone} joining two existing vertices raises the cycle rank (hence~$g$) by at least~$1$. Thus up to a stop (including at most one partial addition), each of these two kinds occurs at most~$G+1$ times. Counting edges from~$A_0'$ ($\le k_{\max}+2$), rule~\ref{it:growone} ($\le\lceil 100/\eta_0\rceil$ new-vertex edges and~$\le G+1$ chord edges), and rule~\ref{it:growcycle} ($\le (G+1)k_{\max}$ edges) gives
\begin{equation*}
 k(A)
 \le (k_{\max}+2) + (G+1)k_{\max} + (G+1) + \lceil 100/\eta_0\rceil
 \le k_{\mathrm{lim}}\,.
\end{equation*}
Operation~\ref{it:growone} adds only edges with~$w_e>N^{\eta_0}>1$, while each application of~\ref{it:growcycle} adds at most~$100(G+1)^2$ edges with~$w_e<1$ (each obeying~$w_e\ge N^{-4\alpha}$). Since~$\alpha<10^{-7}(G+1)^{-4}$,
\begin{align*}
 \nu^-\big(E(A)\setminus E(A_0')\big)
 &\le (G+1)\cdot 100(G+1)^2\cdot 4\alpha = 400(G+1)^3\alpha,\\
 \nu^-(E(A))
 &\le \frac{6}{5} + 400(G+1)^3\alpha < \frac{3}{2}\,.
\end{align*}

\emph{Step 2 (Excluding the vertex stop).}
The~$\lceil 100/\eta_0\rceil$ new-vertex edges from~\ref{it:growone} form a forest whose edge weights exceed~$N^{\eta_0}$. Extending this forest to a spanning tree~$T$ of the current graph (so~$k(T)\le k_{\mathrm{lim}}$) adds only edges of total negative contribution at most~$\nu^-(E(A))<3/2$, giving
\begin{equation*}
 \prod_{e\in T} w_e
 > N^{\lceil 100/\eta_0\rceil\eta_0 - \nu^-(E(A))}
 > N^{100-3/2} = N^{98.5} > N^{1+\delta_*}\,,
\end{equation*}
contradicting~\eqref{eq:smalltree}.

\emph{Step 3 (Excluding the rank stop).}
At a rank stop,~$g(A)\in\{G,G+1\}$ (as each edge raises~$g$ by at most~$2$) and~$G+1\le R$. Because~$N^\zeta\ge 1$, the capping factor~\eqref{eq:cap} never lowers any edge weight above~$1$ below~$1$, so
\begin{equation*}
 b(A)\prod_{e\in E(A)} w_e
 \ge \prod_{e\in E(A)}\min(w_e,1)
 = N^{-\nu^-(E(A))}
 \ge N^{-3/2}\,.
\end{equation*}
From~$k(A)\le k_{\mathrm{lim}}$ and~$u(A)\le 2k(A)\le 2k_{\mathrm{lim}}$, taking~$B$ large ($4k_{\mathrm{lim}}^2/B^2\le 1/4$) and then~$N$ large ($k_{\mathrm{lim}}^2/(c^2L)\le L/4$) ensures~$S(A)\le L/2$ for every stamping of~$A$. Summing~$P$ over all stampings yields
\begin{equation*}
 Z_{g(A)}
 \ge e^{-L/2}\,b(A)\prod_{e\in E(A)} w_e
 \ge N^{-1/2-3/2} = N^{-2}\,,
\end{equation*}
contradicting~\eqref{eq:rankcontrol} (since~$t_{g(A)}\le -30$). Thus neither stop occurs, and finiteness of the ambient graph implies termination with~$k(A)\le k_{\mathrm{lim}}$, $g(A)<G$, and~$b(A)\prod_{e\in E(A)}w_e\ge N^{-3/2}\ge N^{-2}$.
\end{proof}

\subsubsection{Reduction to a forest}

Now take a graph~$H$ satisfying Proposition~\ref{p:selection}\ref{it:sized}--\ref{it:present}, using the enlarged graph~$A$ from Lemma~\ref{l:grow} for the local and cycle tests in case~\ref{it:seed}, and assume~$2\epsilon<\min(\eta_0,\zeta,1/10)$. By~\eqref{eq:fusescale},~\eqref{eq:outside}, and~\eqref{eq:inside}, every distinguished edge incident to~$H$ already lies in~$H$; likewise, every distinguished edge incident to~$A$ already lies in~$A$ by maximality of~$A$ under~\ref{it:growone}. Because the distinguished edges form a matching, we may contract any chosen subset of them into blocks of two vertices while all remaining vertices form singleton blocks; these contracted edges are retained permanently for the final forest. In the resulting block multigraph, parallel edges are permitted and vertex degrees are counted with multiplicity, while no loops are present initially.

For any connected component of a block multigraph, its \emph{core} is the subgraph formed by all edges remaining after recursively pruning all vertices of degree at most~$1$. During the exterior reduction in case~\ref{it:seed}, we collapse~$A$ into a single distinguished \emph{retained root} vertex~$r_A$ (allowing loops at~$r_A$) and retain~$r_A$ during pruning even if its degree drops to~$1$ or~$0$. Prior to lifting back to~$H$, the core and its vertex degrees follow this convention, and neither endpoint in rule~\ref{it:unord} below is allowed to be~$r_A$.

\begin{proposition}\label{p:reduce}
There exists a spanning forest on the vertex set of~$H$, equipped with a root for each component, with the following properties. Every contracted edge belongs to the forest. At most~$2G$ edges of~$H$ are omitted, and a subset of these omitted edges can be restored to yield a spanning tree~$D$ of~$H$ (which restricts to a spanning tree of~$A$ in case~\ref{it:seed}). The omitted edges are removed sequentially according to the following rules, applied in order, using each successive index~$j$ from the list at most once:
\begin{enumerate}[label=\textup{(\alph*)}]
 \item\label{it:unweak} Remove an edge with~$w_e\le N^{-a_j}$.
 \item\label{it:unord} Remove an edge with~$w_e\le N^{b_j}$ joining two blocks of degree two in the current core. The other edge incident to each of these two blocks remains in the forest and enters that block in the orientation away from the root. If these two other edges coincide, then one of the two blocks is the root and that common edge enters the other block.
 \item\label{it:unsync} In a remaining connected core, simultaneously omit all chords of a maximum spanning tree. For each such chord~$e$, the path between its endpoints uses forest edges satisfying~$w_f\ge w_e$, including any contracted edges needed to lift the path back to~$H$. On the resulting simple cycle~$C_e$ in the original graph, we have
 \begin{equation}\label{eq:syncchord}
   \Delta(C_e) w_e\le N^{-2a_j}.
 \end{equation}
\end{enumerate}
One may additionally prescribe the removal of a single edge~$e$ lying on a cycle of~$A$, with~$w_e\le N^{2\lambda}$, prior to the reductions internal to~$A$. The spanning tree~$D$ is obtained by restoring precisely those removed edges that were bridges at the moment of their removal. In particular, every edge outside~$D$ with weight greater than~$N^{2\lambda}$ is handled by rule~\ref{it:unsync}; in fact, the same holds for every edge of weight greater than~$N^{\max b_j}$, with the sole possible exception of the prescribed removal.

In the specified case~\ref{it:seed}, all reductions outside~$A$ precede the reductions internal to~$A$. Every forest component meeting~$A$ is rooted in~$A$, and all paths in the forest between its vertices in~$A$ remain inside~$A$. For any edge outside~$D$ and outside~$A$, its path in~$D$ either uses no edge of~$A$ or contains at least eight edges outside~$A$. Finally, if~$A$ has cycle rank one and no removal is prescribed, we may always omit a least-weight edge of its unique cycle.
\end{proposition}

\begin{proof}
\emph{Step 1 (Algorithm and potential-function budget).}
Retain all pruned edges permanently. In case~\ref{it:seed}, first process the exterior~$H/A$ with~$A$ collapsed to the retained root~$r_A$ (allowing loops at~$r_A$), then execute any prescribed deletion in~$A$ (which is uncontracted since~$w_e\le N^{2\lambda}$ whereas contracted edges satisfy~$w_f\ge N^{1/3-5\nu_1}>N^{2\lambda}$ by~\eqref{eq:fusescale}), and finally process~$A$ without a retained root. Detached components and case~\ref{it:plain} are unrooted throughout; an isolated retained root terminates. On each connected core with at least one edge, apply the first applicable rule among~\ref{it:unweak}--\ref{it:unsync}, advance the list index~$j$, and recursively prune again.

Assign to each connected component~$C$ of cycle rank~$d(C)$ the potential
\begin{equation*}
 \Phi(C)=
 \begin{cases}
  2d(C), & \text{if }C\text{ carries }r_A,\\
  (2d(C)-1)_+, & \text{if }C\text{ is unrooted}.
 \end{cases}
\end{equation*}
Recursive pruning preserves~$d(C)$ and~$\Phi(C)$, while every edge deletion lowers~$\sum_C\Phi(C)$ by at least~$1$:
\begin{itemize}[leftmargin=1.8em,itemsep=0.1em]
 \item \emph{Bridge deletion:} splits a core~$C$ into~$C_1,C_2$ with~$d(C_1)+d(C_2)=d(C)$ and creates an unrooted side~$C_2$ with~$d(C_2)\ge 1$ (any finite unrooted tree has a prunable leaf); when~$C$ is unrooted, both~$d(C_1),d(C_2)\ge 1$. Hence
 \begin{equation*}
  \Phi(C_1)+\Phi(C_2)
  = \begin{cases}
   2d(C_1)+(2d(C_2)-1) = \Phi(C)-1, & \text{if }C\text{ carries }r_A,\\
   (2d(C_1)-1)+(2d(C_2)-1) = \Phi(C)-1, & \text{if }C\text{ is unrooted}.
  \end{cases}
 \end{equation*}
 \item \emph{Nonbridge deletion} (including a prescribed edge or each chord of~\ref{it:unsync} counted sequentially): lowers~$d(C)$ by~$1$, decreasing~$\Phi(C)$ by at least~$1$.
\end{itemize}
Because~$A$ and~$H$ are connected,~\eqref{eq:abstractrank} gives~$d(H/A)+d(A)=d(H)\le g(H)<G$. The total initial budget across both phases is at most~$2d(H/A)+(2d(A)-1)_+\le 2d(H)<2G$, so fewer than~$2G$ omissions occur (and the~$4G+10$ list indices suffice).

\emph{Step 2 (Bridge restoration, spanning tree~$D$, and bridge count).}
Reversing the deletions and restoring precisely those removed edges that were bridges at their deletion step inductively preserves a spanning tree of each component prior to each deletion, producing the spanning tree~$D$ of~$H$. In case~\ref{it:seed}, write~$X$ for the exterior deletions and~$Y$ for the interior deletions:
\begin{itemize}[leftmargin=1.8em,itemsep=0.1em]
 \item by connectivity of~$A$, an exterior edge~$e$ is a bridge in~$(H/A)\setminus X_{<e}$ if and only if it is a bridge in~$H\setminus X_{<e}$;
 \item after removing~$X$, the collapsed graph~$(H/A)\setminus X$ is acyclic (no cycles and no loops at~$r_A$), so no exterior path in~$H\setminus X$ joins two distinct vertices of~$A$; hence an interior edge~$f\in E(A)$ is a bridge in~$H\setminus(X\cup Y_{<f})$ if and only if it is a bridge in~$A\setminus Y_{<f}$.
\end{itemize}
Restoring the interior bridges therefore makes~$D\cap A$ a spanning tree of~$A$. Moreover, each unit of the original ordinary cycle rank~$d(H)$ requires one nonbridge omission before a forest remains; subtracting these~$d(H)$ nonbridge omissions from the initial budget~$\le 2d(H)$ shows that the number of restored bridges is at most~$d(H)<G$.

\emph{Step 3 (Size bound and unrootedness when~\ref{it:unweak} and~\ref{it:unord} fail).}
Suppose rules~\ref{it:unweak} and~\ref{it:unord} both fail on a nonempty connected core~$K$ of cycle rank~$d$. Any finite tree with at least two vertices has a non-root prunable leaf, so~$1\le d<G$ and every edge of~$K$ obeys~$w_e>N^{-a_j}$. Only~$r_A$ can have degree~$1$ in~$K$ (and each loop at~$r_A$ contributes~$2$ to~$\deg r_A$ and~$1$ to~$|E(K)|$), so the handshake identity yields
\begin{align*}
 \sum_{v\in V(K)}(\deg v-2)_+
 &= \sum_{v\in V(K)}(\deg v-2) + \ind_{\{\deg r_A=1\}}\\
 &= 2\big(|E(K)|-|V(K)|\big) + \ind_{\{\deg r_A=1\}}
  = 2d - 2 + \ind_{\{\deg r_A=1\}} \le 2d-1\,.
\end{align*}
Set aside all edges incident to~$r_A$ or to any vertex of degree~$\ge 3$. Since~$\deg v\le 3(\deg v-2)$ whenever~$\deg v\ge 3$, these vertices contribute at most~$3\sum_v(\deg v-2)_+\le 3(2d-1)$ incident edges, and~$r_A$ contributes at most~$2$ additional edges if~$\deg r_A\le 2$; thus at most~$3(2d-1)+2=6d-1\le 6d$ edges are set aside. Every remaining edge joins two non-root blocks of degree~$2$ and hence obeys~$w_e>N^{b_j}$.

Deleting these~$\le 6d$ edges leaves at most~$6d+1$ connected components, each having at most~$m'=\lceil 2/b_j\rceil$ blocks: otherwise it would contain an~$m'$-edge tree of blocks, whose lift to~$H$ (including at most one contracted edge per block, obeying~$w_f\ge N^{1/3-5\nu_1}>1$ by~\eqref{eq:fusescale}) would yield a tree of at most~$2m'+1\le k_{\mathrm{lim}}$ edges with weight product~$>N^{m' b_j}\ge N^2>N^{1+\delta_*}$, contradicting~\eqref{eq:smalltree}. Consequently,~$K$ has~$v\le(6d+1)m'$ blocks and~$v+d-1$ multigraph edges; lifting contracted pairs outside~$r_A$ adds at most~$v$ edges, giving at most
\begin{equation*}
 2v+d-1 \le 2(6d+1)\lceil 2/b_j\rceil + d - 1 < k_j
\end{equation*}
edges. If~$K$ carried~$r_A$, lifting~$J=A\cup\mathrm{lift}(K)\subseteq H$ would satisfy every requirement of enlargement rule~\ref{it:growcycle}:
\begin{align*}
 d(J)-d(A) &\ge d \ge 1, & |E(J)\setminus E(A)| &< k_j \le k_{\max},\\
 w_e &> N^{-a_j} > N^{-4\alpha}, & \#\{e\in E(J)\setminus E(A):w_e<N^{b_{\min}}\} &\le 6d \le 100(G+1)^2,
\end{align*}
contradicting maximality of~$A$. Hence~$K$ must be unrooted.

\emph{Step 4 (MST chords and~\eqref{eq:syncchord} in rule~\ref{it:unsync}).}
On the unrooted core~$K$, retain a maximum spanning tree permanently and omit all of its chords simultaneously. By spanning-tree exchange on the block multigraph, every chord~$e$ obeys~$w_e\le w_g$ for every uncontracted edge~$g$ on its lifted fundamental cycle~$C_e\subset H$. Because contracted edges form a matching, every contracted edge~$f\in C_e$ meets an uncontracted edge~$g\in C_e$, so~\eqref{eq:fusescale}--\eqref{eq:fusemax} give~$w_f\ge N^{1/3-5\nu_1}>N^{1/3-\rho/2}\ge w_g\ge w_e$. Thus~$w_e=m(C_e)$ and every forest edge on the lifted tree path of~$e$ satisfies~$w_f\ge w_e$. We verify~\eqref{eq:syncchord} in two cases:
\begin{itemize}[leftmargin=1.8em,itemsep=0.1em]
 \item \emph{Case~$d=1$:} the unrooted core is loopless (as~$H$ is simple) and every block has degree~$2$, so every edge (even in a parallel pair before lifting) joins two distinct degree-$2$ blocks and is eligible for~\ref{it:unord}, forcing~$w_f>N^{b_j}$ on all~$f\in C_e$ (contracted edges also obey~$w_f\ge N^{1/3-5\nu_1}>N^{b_j}$). Since~$|E(C_e)|<k_j$, absence of a strict occurrence of~\ref{it:syncsingle} on~$C_e$ yields~\eqref{eq:syncchord}.
 \item \emph{Case~$d\ge 2$:} the lifted core is connected with~$<k_j$ edges, cycle rank~$d\ge 2$, and all weights~$>N^{-a_j}$, so absence of a strict occurrence of~\ref{it:syncmulti} yields~\eqref{eq:syncchord}.
\end{itemize}

\emph{Step 5 (Orientations, expanding~$A$, $8$-edge dichotomy, and rank-$1$ choice).}
After~\ref{it:unord}, both endpoints of the removed edge become leaves; prune them first, orienting their remaining incident edges into them. If they share that remaining edge~$f$, choose either block as root and prune the other along~$f$ so that~$f$ enters the other block, leaving the root block isolated and never touched by subsequent cores. Prune all other non-root leaves inward toward the surviving core or~$r_A$, choosing a final remaining vertex as root whenever an unrooted component reduces to a tree. Reattaching the pruned leaves in reverse order preserves all orientations. In case~\ref{it:seed}, because~$(H/A)\setminus X$ is acyclic, each exterior branch attaches at a single vertex of~$A$; expanding~$r_A$ into the forest components of~$A$ preserves all orientations, keeps every component meeting~$A$ rooted in~$A$, and keeps all forest paths between vertices of~$A$ inside~$A$.

Next, suppose in case~\ref{it:seed} that an edge~$e\notin E(D)\cup E(A)$ has a~$D$-path~$p$ using at least one edge of~$A$ and at most~$7$ exterior edges. Then~$S=\{e\}\cup(E(p)\setminus E(A))$ forms a connected addition to~$A$ with
\begin{equation*}
 d(A\cup S)\ge d(A)+1,\qquad
 |S|\le 8 \le \min\big(k_{\max},\,100(G+1)^2\big),
\end{equation*}
and every~$f\in S$ lies on the cycle~$p\cup\{e\}$ of~$H$ outside~$A$, hence satisfies~$w_f\ge N^{-4\alpha}$ by Proposition~\ref{p:selection}\ref{it:present}, contradicting maximality of~$A$ under~\ref{it:growcycle}.

Finally, when~$A$ has cycle rank~$1$ and no deletion is prescribed, let~$e_*$ attain~$\min_{f\in C}w_f$ on the unique cycle~$C$ of~$A$. Because every edge of~$C$ meets another edge of~$C$,~\eqref{eq:fusescale}--\eqref{eq:fusemax} force~$e_*$ to be uncontracted. Pruning~$A$ unrooted leaves a loopless degree-$2$ core~$K\subseteq C$ containing~$e_*$ with~$w_{e_*}=\min_{f\in K}w_f$, so~$e_*$ is selected under whichever rule applies:
\begin{equation*}
 \begin{cases}
  w_{e_*}\le N^{-a_j} &\Longrightarrow\ e_*\text{ is eligible for~\ref{it:unweak}},\\
  N^{-a_j}<w_{e_*}\le N^{b_j} &\Longrightarrow\ \text{\ref{it:unweak} fails on }K\text{ and }e_*\text{ is eligible for~\ref{it:unord}},\\
  w_{e_*}>N^{b_j} &\Longrightarrow\ \text{\ref{it:unweak},\,\ref{it:unord} fail on }K\text{ and~\ref{it:unsync} omits the min-weight chord }e_*.
 \end{cases}
\end{equation*}
This completes the proof.
\end{proof}

\subsubsection{A single specified edge}

For~\eqref{eq:starstop} and the individual penetration test, we also apply selection with a single specified edge~$h$, using the \emph{unrooted} reduction of case~\ref{it:plain} throughout (ignoring~$h$ during reduction; no maximality of the single-edge graph is used). The two cases are:
\begin{itemize}[leftmargin=1.8em,itemsep=0.1em]
 \item $h\in\tinyset$, which is contracted and therefore permanently retained in the forest;
 \item $h$ is an uncontracted passage with~$w_h\ge N^{1/3-o(1)}$ and all neighbours satisfying~$w_f\le N^{\lambda_*}$; then~$h$ is never omitted, because~$w_h\gg N^{b_j}$ excludes rules~\ref{it:unweak}--\ref{it:unord} and~$w_h>\max_{f\sim h}w_f$ prevents~$h$ from being a lightest edge of any cycle under rule~\ref{it:unsync}.
\end{itemize}
All other edges of every fundamental cycle satisfy the lower weight bound of Proposition~\ref{p:selection}\ref{it:present} with~$4\alpha<\alpha_0$; we will prove a separate estimate when such a cycle passes through~$h$.

Finally, a binary edge~$b\in\tinyset$ cannot lie on any cycle~$C$ whose edges all have weight~$>N^\zeta$. Indeed,~\eqref{eq:smalltree} would bound~$|E(C)|<k'$ exactly as in Lemma~\ref{l:lags} (with all edge weights~$>N^\zeta>N^{b'}$). Meanwhile,~\eqref{eq:tracked} ($p_b\ge\frac{3}{2}S\bk^{-20}$ and~$Q_b\le S\bk$, giving~$h_b=p_b/Q_b\ge\frac{3}{2}\bk^{-21}$) together with~\eqref{eq:centralspan} ($h_b\pk\diam I_b^0$) implies~$\diam I_b^0\ge\bk^{-C}$ for a fixed exponent~$C$, whence
\begin{equation*}
 \Delta(C)\,m(C) \ge \bk^{-C} N^\zeta \gg N^{-2a'}\,,
\end{equation*}
contradicting the absence of a strict cycle-test occurrence~\ref{it:syncsingle}. In particular, adjoining binary edges to any graph leaves its capping factor~$b(\cdot)$ unchanged on these prefixes.

\section{Response through the other particles}\label{sec:part3}

\begin{figure}[htbp]
\centering
\begin{tikzpicture}[>=Stealth, font=\footnotesize]
% Panel (a): Dressed binary block (Lemma l:dressed)
\begin{scope}[xshift=0cm]
  \node[font=\footnotesize\bfseries] at (0,2.30) {(a) Dressed binary block (Lemma~\ref{l:dressed})};
  % Shaded binary block ellipse
  \draw[draw=figblue!85!black, fill=figblue!7, line width=0.95pt] (0,0.45) ellipse (1.85cm and 0.92cm);
  \coordinate (bi) at (-0.95,0.45);
  \coordinate (bip) at (0.95,0.45);
  % Signed mutual interaction
  \draw[figblue, double, double distance=1.5pt, line width=0.9pt] (bi) -- node[above=2pt, font=\scriptsize] {$A_{ii'}$ (signed KS)} (bip);
  \fill[figblue] (bi) circle (2.4pt) node[below=4pt] {$i$};
  \fill[figblue] (bip) circle (2.4pt) node[below=4pt] {$i'$};
  % Diagonal exterior stays (4 lists)
  \foreach \ang/\lbl in {135/$j_1$, 170/$j_2$, 215/$j_3$} {
    \draw[figred, dashed, line width=0.85pt] (bi) -- ++(\ang:1.25cm) node[font=\scriptsize, figred] {};
  }
  \foreach \ang in {45, 10, -35} {
    \draw[figred, dashed, line width=0.85pt] (bip) -- ++(\ang:1.25cm);
  }
  \node[figred, font=\scriptsize, align=center] at (-2.15,1.52) {diagonal stays\\$\sum_{j\in J_i}A_{ij}z_i$};
  \node[figred, font=\scriptsize, align=center] at (2.15,1.52) {weighted by\\$\Omega_b^2\dd D_f\le A_0 L\dd\omega_f$};
  \node[font=\scriptsize, align=center, text=black!80] at (0,-1.35) {Binary-star stop~\eqref{eq:starstop} sums all stays;\\dressed transfer $\le N^{6b_*}$ (position $\le N^{6b_*}|t-u|$)};
\end{scope}

% Panel (b): Exterior response walk in V^c (Proposition p:outside)
\begin{scope}[xshift=7.40cm]
  \node[font=\footnotesize\bfseries] at (0.10,2.30) {(b) Exterior response walks in $V^c$ (Prop.~\ref{p:outside})};
  % Selected set V box on left
  \draw[draw=figteal!85!black, fill=figteal!6, rounded corners=2pt, line width=0.85pt]
    (-3.12,-0.80) rectangle (-1.52,1.60);
  \node[figteal, font=\scriptsize\bfseries] at (-2.32,1.35) {Selected $V$};
  \coordinate (v1) at (-1.85,0.82);
  \coordinate (v2) at (-1.85,-0.28);
  \fill[figteal] (v1) circle (2.3pt) node[left=2pt, font=\scriptsize] {$v_1$};
  \fill[figteal] (v2) circle (2.3pt) node[left=2pt, font=\scriptsize] {$v_2$};

  % Exterior singletons and dressed binary block in V^c
  \coordinate (s1) at (-0.12,1.15);
  \coordinate (b1) at (1.82,0.52);
  \coordinate (s2) at (0.28,-0.45);
  \fill[black] (s1) circle (2.1pt);
  \fill[black] (s2) circle (2.1pt) node[below=2pt, font=\scriptsize] {singleton};
  \draw[draw=figblue!85!black, fill=figblue!8, line width=0.85pt] (b1) ellipse (0.76cm and 0.40cm);
  \node[figblue, font=\scriptsize, align=center] at (b1) {binary $b$\\($N^{6b_*}$)};

  % Walk arrows from V -> V^c -> V
  \draw[->, figred, line width=1.05pt] (v1) -- node[below=2pt, font=\scriptsize] {$k_{e_1}(t_1)$} (s1);
  \draw[->, figred, line width=1.05pt] (s1) -- node[above right=0pt, font=\scriptsize] {$t_2{-}t_1$} (1.08,0.68);
  \draw[->, figred, line width=1.05pt] (1.18,0.22) -- node[below right=0pt, font=\scriptsize] {$t_3{-}t_2$} (s2);
  \draw[->, figred, line width=1.05pt] (s2) -- node[below=1pt, font=\scriptsize] {return} (v2);
  % Self-stay loop at singleton
  \draw[->, figgray!80!black, dashed, line width=0.8pt] (s1) .. controls (-0.42,1.68) and (0.18,1.68) .. (s1);
  \node[font=\scriptsize] at (-0.12,1.82) {singleton};

  \node[font=\scriptsize, align=center, text=black!80] at (0.10,-1.35) {Stop at $n_*$ edges, $M$ repeats, or rank $G$;\\total feedback into $V$: $\le N^{-\min(\alpha,\sigma_0)/2}$};
\end{scope}
\end{tikzpicture}
\caption{Exterior response with dressed slow binaries (Section~\ref{sec:part3}). (a) Lemma~\ref{l:dressed} solves the signed binary dynamics together with all diagonal exterior terms $\sum_{j\in J_i}A_{ij}z_i$ by absorbing the eccentricity profile $\Omega_b^2$ into the enhanced edge weights~\eqref{eq:enhance} and summing via the binary-star stop~\eqref{eq:starstop}. (b) Proposition~\ref{p:outside} expands the exterior Volterra majorant in $V^c$ across singletons and dressed binary blocks, stopping at $n_*$, $M$, or rank $G$ to bound the total feedback returning to $V$.}
\label{fig:exterior_walks}
\end{figure}
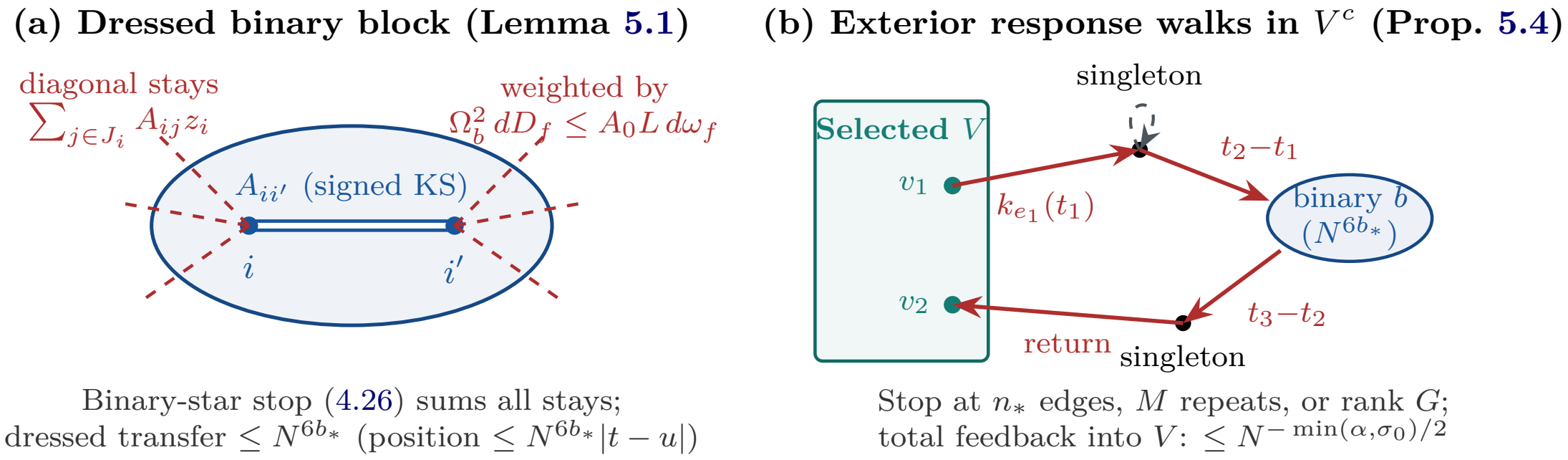

We measure phases on a vertex set $V$ at distinct times while holding only the \emph{initial} phases on $V^c$ fixed. A variation leaving $V$ can propagate through $V^c$ and return. We bound this indirect response by chronological expansion as in~\cite{coulomb}, with two Newtonian refinements: inside every exterior binary $b\in\tinyset$, we sum the \emph{signed} linearized dynamics before taking absolute values so that the number of orbital revolutions never enters an exponential; and on deeply focused nonregular passages, we split repeated hits by the nearer pericentre before exponentiating (Figure~\ref{fig:exterior_walks}):
\begin{itemize}[leftmargin=1.8em,itemsep=0.15em]
 \item \emph{Chronological products (Section~\ref{s:words}):} delete repeated times on regular and nonregular edges and aggregate blockwise secant and focusing costs across $n$ distinct edges.
 \item \emph{Dressed binaries (Section~\ref{s:binarydiag}):} sum all diagonal exterior terms at a binary $b=ii'$ against the signed binary transfer (Lemma~\ref{l:dressed}), bounding each block visit by $N^{6b_*}$.
 \item \emph{Walk supports (Section~\ref{s:walksupport}):} bound binary visits and stamp complexity $u(D^+)$ (Lemma~\ref{l:walkshape}) and integrate chronological products on a fixed support $D^+$ (Lemma~\ref{l:walkintegral}).
 \item \emph{Exterior response and selected paths (Sections~\ref{s:external}--\ref{s:diagonal}):} close the exterior Volterra majorant to bound the return feedback into $V$ (Proposition~\ref{p:outside}), and control diagonal and joint transfers along paths in $V$ (Proposition~\ref{p:diag}).
\end{itemize}

\subsection{Chronological products}\label{s:words}

Compare two controlled prefixes $[0,s]$ and $[0,\tilde s]$ satisfying~\eqref{eq:rankcontrol}, \eqref{eq:starstop}, and the hypotheses of Section~\ref{s:reduce}, with no strict cycle occurrence. Work on the shorter common prefix $[0,s_*]$, where $s_*=\min(s,\tilde s)$, and require that $\mathcal F$ and $\tinyset$ agree between the two histories. Set
\begin{equation*}
 \chi_1=\nu_1/1000,\qquad \sigma_0=\chi_1/5,\qquad
 M=\lceil 40/\sigma_0\rceil,\qquad n_*=\lceil c L\rceil,
\end{equation*}
and impose the exponent hierarchy
\begin{equation}\label{eq:extpowers}
 0<\epsilon<\min(\sigma_0,\alpha,\eta_0)/100,\qquad
 \delta_*,c_f<\epsilon/10,\qquad
 0<b_*<\epsilon/\big(1000(R+M+1)\big)\,.
\end{equation}
Here $M$ denotes a repetition cutoff, distinct from the initial field bound in~\eqref{eq:window}. Throughout this section, choose $\kappa$ small compared also to $b_*$ and the finite list of parameters in the cycle tests; further constant choices are recorded in Section~\ref{s:combine}.

Call an edge $e\notin\tinyset$ \emph{regular} if
\begin{equation*}
 m_e=\min_a\int_0^{s_*}|t-a|k_e(t)\,\dd t \le N^{-\sigma_0}\,.
\end{equation*}
By Lemma~\ref{l:repeat} (applied at $\nu=\nu_1$), the nonregular edges outside $\tinyset$ form a matching of passages with $\theta_e,\tilde\theta_e\ge N^{-\chi_1}$. Because $e\notin\tinyset$ satisfies $Q_e>S\bk=N^{-1/3}\bk$, the scale bounds~\eqref{eq:theta} and~\eqref{eq:isolatedscales} give (with $\kappa\ll\chi_1$)
\begin{equation*}
 w_e \ak A_e = N Q_e^2\theta_e^2 > N(N^{-1/3}\bk)^2 N^{-2\chi_1}
     = N^{1/3-2\chi_1}\bk^2 > N^{1/3-4\chi_1}\,,
\end{equation*}
and identically $\tilde w_e>N^{1/3-4\chi_1}$. Moreover, nonregular edges are vertex-disjoint from $\tinyset$: every binary $b\in\tinyset$ satisfies $p_b\le r_b(0)\le S\bk$ and $Q_b\le S\bk$, hence $\theta_b=(N p_b Q_b^2)^{-1}\ge \bk^{-3}\ge N^{-\chi_1}$, and Proposition~\ref{p:local}\ref{it:angle} ensures that isolated edges with $\theta\ge N^{-\chi_1}$ form a matching. Every edge touching $V$ and used in the exterior expansion will satisfy $w_e,\tilde w_e\le N^{2\epsilon}\ll N^{1/3-4\chi_1}$ in both copies and is therefore automatically regular.

A \emph{walk} of length $l\ge 1$ consists of successive steps on edges $e_1,\ldots,e_l$, where each step either changes the vertex (a \emph{transition}) or stays at the current endpoint (a \emph{stay}). At ordered times $t_1,\ldots,t_l\in[0,s_*]$, increasing or decreasing, its integrand outside the binary blocks is the chronological product
\begin{equation}\label{eq:word}
 \prod_{j=1}^l k_{e_j}(t_j)
 \prod_{j=1}^{l-1}|t_{j+1}-t_j|\,.
\end{equation}
The gaps $|t_{j+1}-t_j|$ arise from converting each velocity impulse into a position displacement at the next interaction time. Fix a universal constant multiplier per step large enough to cover the matrix norms, choices of member, direction, and stay/cross branching below, including the fixed numerical constants in the gap inequalities; this choice precedes the determination of $C_{\rm rep}$ and hence of $C_f$.

\subsubsection{Repeated times on one edge}

Let $D$ denote the set of $n\ge 1$ distinct edges visited by a walk. For each $e\in D$, fix a minimizing centre $\tau_e^*$ of $m_e$ and retain the single occurrence $j_*(e)\in\{j:e_j=e\}$ whose time $t_e^{\rm kept}:=t_{j_*(e)}$ minimizes $|t_j-\tau_e^*|$ (breaking ties deterministically). Write $d_1,\ldots,d_{n-1}$ for the successive gaps between the $n$ kept times in chronological order. Then
\begin{equation}\label{eq:lagword}
 \prod_{j=1}^{l-1}|t_{j+1}-t_j|
 \le \prod_{p=1}^{n-1} d_p
       \prod_{j\ \mathrm{not\ kept}}2|t_j-\tau_{e_j}^*|\,.
\end{equation}
To verify~\eqref{eq:lagword}, delete the $l-n$ non-kept indices one by one in any order. When deleting a non-kept time $t_j$ from the currently surviving chronological list:
\begin{itemize}[leftmargin=1.8em,itemsep=0.15em]
 \item \emph{Interior deletion:} if $t_j$ lies between surviving neighbours $t_-$ and $t_+$, setting $a=|t_j-t_-|$ and $b=|t_+-t_j|$ (so $a+b=|t_+-t_-|$) and applying $ab\le(a+b)\min(a,b)$ gives
 \begin{equation*}
  |t_j-t_-|\,|t_+-t_j| \le |t_+-t_-|\min\big(|t_j-t_-|,\,|t_+-t_j|\big)\,.
 \end{equation*}
 Since the kept time $t_{e_j}^{\rm kept}$ of the same edge $e_j$ survives on one side of $t_j$ (beyond $t_-$ or beyond $t_+$), the gap toward $t_{e_j}^{\rm kept}$ obeys
 \begin{equation*}
  \min\big(|t_j-t_-|,\,|t_+-t_j|\big)
  \le |t_j-t_{e_j}^{\rm kept}|
  \le |t_j-\tau_{e_j}^*|+|t_{e_j}^{\rm kept}-\tau_{e_j}^*|
  \le 2|t_j-\tau_{e_j}^*|\,,
 \end{equation*}
 by minimality of $|t_{e_j}^{\rm kept}-\tau_{e_j}^*|$ among all occurrences of $e_j$.
 \item \emph{Endpoint deletion:} if $t_j$ is an endpoint of the surviving list with unique neighbour $t_\pm$, then $t_{e_j}^{\rm kept}$ lies beyond $t_\pm$ (inclusive), so discarding the single gap $|t_j-t_\pm|$ extracts the same factor $|t_j-t_\pm|\le |t_j-t_{e_j}^{\rm kept}|\le 2|t_j-\tau_{e_j}^*|$.
\end{itemize}
Iterating over all $l-n$ deletions produces~\eqref{eq:lagword}.

We now sum over arbitrary numbers of repeated occurrences separately on regular and nonregular edges:
\begin{itemize}[leftmargin=1.8em,itemsep=0.2em]
 \item \emph{Regular edges:} Assign an auxiliary factor $z=N^{\sigma_0}$ to each occurrence of a regular edge $e\in D$ after its first. Hold the $n$ retained times fixed, apply~\eqref{eq:lagword}, drop the nearest-time constraint $|t_j-\tau_e^*|\ge |t_e^{\rm kept}-\tau_e^*|$, and integrate the $r_e\ge 0$ extra occurrences $(s_1,\ldots,s_{r_e})$ on edge $e$ subject only to their own chronological order ($0\le s_1\le\cdots\le s_{r_e}\le s_*$, or reversed for decreasing walks). Merging these per-edge ordered lists with the $n$ retained times uniquely recovers the full chronological order $(t_1,\ldots,t_l)$ almost everywhere. Given the ordered edge list, the initial endpoint, traversal directions, stay/cross choices, and member choices cost at most a fixed constant $C$ per step (covered by the universal step multiplier). Integrating over the $r_e$-dimensional ordered simplex and summing $r_e\ge 0$ therefore yields
 \begin{align*}
  \sum_{r_e=0}^{\infty} (C z)^{r_e}
  \int_{0\le s_1\le\cdots\le s_{r_e}\le s_*}
  \prod_{q=1}^{r_e} 2|s_q-\tau_e^*|k_e(s_q)\,\dd s_q
  &= \sum_{r_e=0}^{\infty}\frac{(2C z m_e)^{r_e}}{r_e!}\\
  &= \exp(2C z m_e) \le \exp(2C)\,,
 \end{align*}
 since $z m_e\le N^{\sigma_0}\cdot N^{-\sigma_0}=1$. Thus summing repetitions costs at most a constant per distinct regular edge, and removing the auxiliary weights $z$ yields a net gain of $N^{-\sigma_0}$ for every extra regular occurrence. The same rule at $z=1$ gives the $O(1)$ factor per edge without tracking extra occurrences.

 \item \emph{Nonregular edges:} Because the full first moment $m_e$ may be too large to exponentiate directly, partition $[0,s_*]=I_e^{(1)}\sqcup I_e^{(2)}$ according to the nearer pericentre,
 \begin{equation*}
  I_e^{(1)}=\{t\in[0,s_*]:|t-\tau_e|\le |t-\tilde\tau_e|\},\qquad
  I_e^{(2)}=[0,s_*]\setminus I_e^{(1)}\,,
 \end{equation*}
 breaking ties deterministically. On each nonempty sub-list of occurrences in $I_e^{(\iota)}$ ($\iota\in\{1,2\}$), retain the time closest to its own centre ($\tau_e$ or $\tilde\tau_e$) and apply~\eqref{eq:lagword} at $z=1$ within that sub-list alone. Integrating the ordered extra times in $I_e^{(1)}$ and $I_e^{(2)}$ and applying the second bound of~\eqref{eq:twomixed} gives
 \begin{align}
  &\exp\!\left(2C\int_{I_e^{(1)}}|t-\tau_e|k_e(t)\,\dd t\right)
   \exp\!\left(2C\int_{I_e^{(2)}}|t-\tilde\tau_e|k_e(t)\,\dd t\right)\notag\\
  &\qquad = \exp\!\left(2C\int_0^{s_*}\min(|t-\tau_e|,|t-\tilde\tau_e|)\,k_e(t)\,\dd t\right)
   \le C\big((1+\theta_e)(1+\tilde\theta_e)\big)^{C_{\rm rep}}\,.\label{eq:focuspower}
 \end{align}
 If both sub-lists are nonempty (leaving two surviving times on $e$), keep the one nearer a minimizer $\tau_e^*$ of the \emph{full} mixed moment $m_e$ and delete the other by one further step of~\eqref{eq:lagword}; integrating that deleted time over $[0,s_*]$ costs at most $2C m_e\lesssim (1+\theta_e)(1+\tilde\theta_e)$ by the first bound of~\eqref{eq:twomixed}, which is absorbed into~\eqref{eq:focuspower} upon increasing $C_{\rm rep}$ by $1$. All constants here are independent of $A_0$ and $C_\dagger$. The same argument handles any single passage edge without performing the regularity test, and is preserved under interval restriction, translation, and reflection.
\end{itemize}

\subsubsection{Cost over many different edges}

For the multi-edge estimate, assume that every exterior edge $e\in D$ in use satisfies the dichotomy (verified in Section~\ref{s:external} in our applications):
\begin{enumerate}[label=\textup{(\alph*)},leftmargin=2.2em,itemsep=0.15em]
 \item both weights satisfy $w_e,\tilde w_e\le N^{2\epsilon}$; or
 \item the initial phases on $e$ agree in both histories, so $Q_e=\tilde Q_e$.
\end{enumerate}
We bound the focusing factors $\sqrt{a_e^+\tilde a_e^+/(\Lambda_e\tilde\Lambda_e)}$ from~\eqref{eq:secant} together with~\eqref{eq:focuspower} across all three regimes:
\begin{itemize}[leftmargin=1.8em,itemsep=0.15em]
 \item \emph{Case~(a) ($w_e,\tilde w_e\le N^{2\epsilon}$):} Since $2\epsilon<1/3-4\chi_1$, $e$ is regular (so~\eqref{eq:focuspower} does not arise). Moreover, $w_e,\tilde w_e\le N^{2\epsilon}<N^{0.1}$ forces $\theta_e,\tilde\theta_e=o(1)$ whenever $e$ is a passage (Lemma~\ref{l:pulse}), so $a_e^+,\tilde a_e^+=O(1)$ in~\eqref{eq:secant}.

 \item \emph{Case~(b) with $Q_e<N^{-c_f}$:} If $e$ is a passage with $1+\theta_e>2$ (i.e., $\theta_e>1$), then $\theta_e\le N^{d_f}$ by~\eqref{eq:radlaw} yields $1+\theta_e\le 2N^{d_f}$, while~\eqref{eq:boosted} gives $\omraw_e((0,s])\ge c N Q_e^2\theta_e/(A_0 L)\gg N^{0.08}$ (since $Q_e>S\bk$), hence $\Lambda_e\ge N^{C_f d_f}$. Choosing $C_f>2C_{\rm rep}+4$ ensures that
 \begin{equation*}
  \frac{(a_e^+)^{1/2}(1+\theta_e)^{C_{\rm rep}}}{\Lambda_e^{1/2}}
  = \frac{(1+\theta_e)^{C_{\rm rep}+1/2}}{\Lambda_e^{1/2}}
  \le \frac{(2 N^{d_f})^{C_{\rm rep}+1/2}}{N^{(C_f/2)d_f}}
  \le C\,,
 \end{equation*}
 and symmetrically in the tilded history. Thus the denominators $(\Lambda_e\tilde\Lambda_e)^{-1/2}$ in~\eqref{eq:secant} pay all such focusing powers, including~\eqref{eq:focuspower}.

 \item \emph{Case~(b) with $Q_e\ge N^{-c_f}$:} Since $C_\dagger\ge 2$, every $\theta\ge 0$ satisfies $1+\theta\le 2C_\dagger\exp(\log^+(\theta/C_\dagger))$. Applying~\eqref{eq:aggregate} separately in each history gives
 \begin{align*}
  &\prod_{\substack{e\in D\\ Q_e\ge N^{-c_f}}}
   \big((1+\theta_e)(1+\tilde\theta_e)\big)^{C_{\rm rep}+1/2}\\
  &\qquad \le (2C_\dagger)^{(2C_{\rm rep}+1)n}
   \exp\!\left((C_{\rm rep}+\tfrac12)\sum_{Q_e\ge N^{-c_f}}
   \big(\log^+(\theta_e/C_\dagger)+\log^+(\tilde\theta_e/C_\dagger)\big)\right)\\
  &\qquad \le C^n N^{(2C_{\rm rep}+1)d_g}\,.
 \end{align*}
\end{itemize}
Combining the three regimes, across $n$ distinct exterior edges the total cost beyond the $A_0 L$ block-mass geometric means in~\eqref{eq:secant} is at most
\begin{equation}\label{eq:aggwalk}
 C^n N^{C' d_g}\,,
\end{equation}
where the base $C$ may depend on $C_\dagger$ (but is independent of $A_0$) and the exponent $C'$ is independent of both $A_0$ and $C_\dagger$. On a fixed bounded number of edges, one can instead simply pay $\bk^C$ for all of these costs using $\theta_e,\tilde\theta_e\le N^{d_f}\le\bk$.

\subsection{The diagonal terms at a binary}\label{s:binarydiag}

We first record the factorial summation weights over the number of distinct edges $n$. Put
\begin{equation*}
 J_n=(n-1-R)_+,\qquad L_n(t)=(t/J_n)^{J_n},\qquad
 B_n=(C_8 A_0 L)^n e^{210n/c} L_n(C_9 T),
\end{equation*}
setting $L_n=1$ when $J_n=0$, where $C_8,C_9\ge 1$ are arbitrarily large fixed constants chosen before $A_0$. For sufficiently small $A_0$,
\begin{equation}\label{eq:factorials}
 \sum_{n=1}^{n_*} B_n \le \sum_{n=1}^{n_*} e^{41n/c} B_n \le N^{b_*},
 \qquad B_{n_*} \le N^{-40}\,.
\end{equation}
Indeed, since $k!\le k^k$ implies $L_n(t)=(t/J_n)^{J_n}\le t^{J_n}/J_n!$, setting $x:=C_8 A_0 L e^{251/c}$ and taking $A_0$ small enough that $C_9 T C_8 A_0 e^{251/c}\le b_*/2$ (so $C_9 T x\le \frac12 b_* L$) gives
\begin{align*}
 \sum_{n=1}^{n_*} e^{41n/c} B_n
 &\le \sum_{n=1}^{R+1} x^n + x^{R+1}\sum_{k=1}^{\infty}\frac{(C_9 T x)^k}{k!}\\
 &\le (R+1)(1+x)^{R+1}\exp(C_9 T x)
  \le (R+1)(1+x)^{R+1} N^{b_*/2}
  \le N^{b_*}
\end{align*}
for large $N$. For the tail bound at $n_*=\lceil cL\rceil$, we have $J_{n_*}=n_*-1-R\ge cL/2$ for large $N$, hence $L/J_{n_*}\le 2/c$ and
\begin{align*}
 B_{n_*}
 &= (C_8 A_0 L e^{210/c})^{R+1}
    \left(\frac{C_8 C_9 T A_0 e^{210/c} L}{J_{n_*}}\right)^{J_{n_*}}\\
 &\le (C_8 A_0 L e^{210/c})^{R+1}
      \left(\frac{2 C_8 C_9 T A_0 e^{210/c}}{c}\right)^{cL/2}
  \le N^{-40}
\end{align*}
once $A_0$ is chosen small enough that $2 C_8 C_9 T A_0 e^{210/c}/c \le e^{-82/c}$.

Let $A_{ij}=A_{ji}$ denote the signed matrices $-\mathcal A$ from~\eqref{eq:secantmatrix} for the two histories (including identical ones, where $A_{ij}=-DK/N$). We retain the actual sign within a binary; on all other edges, the bounds below use only $\|A_{ij}\|\le k_{ij}$.

\begin{lemma}\label{l:dressed}
For a common binary $b=ii'$ require a common chart of Lemma~\ref{l:binarytube}. On the two members retain the mutual terms and any subset of the other diagonal terms. Thus at $i$ the system is
\begin{equation}\label{eq:binarydiag}
 z_i''=A_{ii'}(z_i-z_{i'})+\sum_{j\in J_i}A_{ij}z_i,
 \qquad J_i\subseteq\{1,\ldots,N\}\setminus b
\end{equation}
and the analogous equation holds at $i'$. On every subinterval in either direction, its phase transfer has norm at most $N^{6b_*}$. Its position response from a velocity impulse is bounded by $N^{6b_*}|t-u|$.
\end{lemma}

\begin{proof}
\emph{Step 1 (Unperturbed binary transfer).}
Drop the two diagonal sums in~\eqref{eq:binarydiag} and change coordinates to mean $z_+=\tfrac12(z_i+z_{i'})$ and difference $z_-=z_i-z_{i'}$. Since $A_{ii'}=A_{i'i}$, the system decouples into
\begin{equation*}
 z_+''=0,\qquad z_-''=2A_{ii'}z_-\,.
\end{equation*}
Thus the mean is free. For the difference, both histories lie in a common chart of Lemma~\ref{l:binarytube}. By the final observation of Section~\ref{s:binarycover}, the mutual derivative has the same value in physical and $S$-scaled coordinates, and within the chart $2A_{ii'}$ differs from $-2DK(y_{\rm ref})$---and hence from the coefficient $-2DK(y_{\rm ref})+F_y$ of~\eqref{eq:relvar}, since the smooth field derivative $F_y$ is uniformly bounded---by a uniformly bounded matrix acting on positions. Proposition~\ref{p:binarytransfer} therefore applies to the unperturbed two-particle system with the common reference profile $\Omega\ge 1$ (comparable at every time to both $\Omega_b$ and $\widetilde\Omega_b$ by Lemma~\ref{l:binarytube}) and interval factors $D(I)$: its full phase transfer $\Phi_0(t,u)$ has norm at most $\bk^C$ on every subinterval in either direction, and its impulse-to-position response $P(t,u)$ obeys~\eqref{eq:binarykernel}.

\smallskip\noindent\emph{Step 2 (Variation of constants and kernel multiplication).}
Write the diagonal sums in~\eqref{eq:binarydiag} as a position-to-acceleration matrix $B(t)=\sum_f B_f(t)$ (where each $B_f(t)$ acts on one member $i$ or $i'$ with $\|B_f(t)\|\le k_f(t)$) and let $\Phi(t,u)$ denote the full phase transfer of~\eqref{eq:binarydiag}. Inserting $B$ by variation of constants gives, in the backwards direction from $t$ to $u$ (and symmetrically forward),
\begin{equation*}
 \Phi(t,u)=\Phi_0(t,u)+\int_u^t \Phi_0(t,t_1)\,B(t_1)\,\Phi(t_1,u)\,\dd t_1\,.
\end{equation*}
At fixed $N$, all kernels $k_f$ are bounded on $[0,s_*]$ by~\eqref{eq:truebounds}, so all iterated series converge absolutely by the ordered simplex bound. Expanding to $l\ge 1$ insertions at ordered times $t_1,\ldots,t_l$ between $t$ and $u$:
\begin{itemize}[leftmargin=1.8em,itemsep=0.1em]
 \item the first segment (between $t$ and $t_1$) and last segment (between $t_l$ and $u$) use the full phase transfer bound $\|\Phi_0\|\le\bk^C$;
 \item between consecutive insertions $t_j$ and $t_{j+1}$ ($1\le j\le l-1$), only the impulse-to-position response $P(t_j,t_{j+1})$ enters.
\end{itemize}
Multiplying~\eqref{eq:binarykernel} over the $l-1$ disjoint interior intervals $[t_{j+1},t_j]$ and using $\prod_{j=1}^{l-1}D([t_{j+1},t_j])\le\bk^C$ from~\eqref{eq:omega} together with $\Omega(t_1)\Omega(t_l)\le\Omega(t_1)^2\Omega(t_l)^2$ (as $\Omega\ge 1$) yields
\begin{align*}
 \|\Phi_0(t,t_1)\|\,\|\Phi_0(t_l,u)\|\prod_{j=1}^{l-1}\|P(t_j,t_{j+1})\|
 &\le \bk^C \prod_{j=1}^{l-1}\Big(C|t_j-t_{j+1}|\,\Omega(t_j)\Omega(t_{j+1})D([t_{j+1},t_j])\Big)\\
 &\le \bk^{C'} C^l \left(\prod_{j=1}^l \Omega(t_j)^2\right)
      \left(\prod_{j=1}^{l-1}|t_j-t_{j+1}|\right)
\end{align*}
alongside the $l$ inserted coefficients $k_{f_j}(t_j)$, with no power of $\bk$ paid per gap. The exact same estimate (with $\|\Phi_0(t_l,u)\|$ replaced by $Y:=\sup\|\Phi\|$) holds when the backwards expansion is stopped right after the $l$-th insertion and the remaining transfer $\Phi(t_l,u)$ is bounded by its supremum $Y$.

\smallskip\noindent\emph{Step 3 (Four-list decomposition and repeat summation).}
At each incidence $f=ij$ ($j\in J_i$) or $f=i'j$ ($j\in J_{i'}$), Young's inequality in~\eqref{eq:secantmatrix} ($k_f\,\dd t\le C(\dd D_f+\dd\widetilde D_f)$) and the comparability $\Omega\asymp\Omega_b\asymp\widetilde\Omega_b$ majorize
\begin{equation*}
 \Omega(t)^2 k_f(t)\,\dd t
 \le C\big(\Omega_b(t)^2\,\dd D_f(t) + \widetilde\Omega_b(t)^2\,\dd\widetilde D_f(t)\big)\,.
\end{equation*}
Split the insertions into four lists ($a=1,2,3,4$), one per member ($i$ or $i'$) and history (untilded or tilded), defining a repeated index to mean the same edge $f$ recurring in the \emph{same} list. Because $b\in\tinyset$, the matching property of $\tinyset$ and Proposition~\ref{p:local}\ref{it:angle} (or~\eqref{eq:Ptestloc}) ensure that $f\sim b$ is neither a binary nor an exceptional passage adjacent to $b$. Thus in its own history, each weighted measure $\Omega_b^2\,\dd D_f$ (or $\widetilde\Omega_b^2\,\dd\widetilde D_f$) obeys:
\begin{itemize}[leftmargin=1.8em,itemsep=0.1em]
 \item total mass at most $A_0 L w_f$ (or $A_0 L\tilde w_f$) directly by~\eqref{eq:enhance};
 \item first moment about some centre bounded via Lemma~\ref{l:repeat} (applied to that history paired with itself) and $\sup\Omega_b^2\le C\bk^{20}$ (by Lemma~\ref{l:binaryvolume} and Proposition~\ref{p:binarytransfer}) by
 \begin{equation*}
  \min_c\int_0^{s_*}|t-c|\Omega_b(t)^2\,\dd D_f(t)
  \le \big(\sup\Omega_b^2\big) N^{-\sigma_0}
  \le C\bk^{20} N^{-\sigma_0} \le 1\,.
 \end{equation*}
\end{itemize}
Because edges in different lists are treated as distinct indices, different minimizing centres across lists cause no difficulty. Applying the deletion rule~\eqref{eq:lagword} and repeat summation of Section~\ref{s:words} at $z=1$ independently to each index sums all repetitions at cost $O(1)$ per distinct list-index.

\smallskip\noindent\emph{Step 4 (Truncation at $n_*$, star summation, and absorption).}
Stop the backwards expansion as soon as $n_*=\lceil cL\rceil$ distinct list-indices have appeared. For $1\le n\le n_*$ distinct indices with retained gaps $d_1,\ldots,d_{n-1}$, discard at most $\min(R,n-1)$ gaps (each of length $\le T\le 1$) and apply the arithmetic--geometric mean inequality to the remaining $J_n=(n-1-R)_+$ gaps:
\begin{equation*}
 \prod_{p=1}^{n-1} d_p
 \le \left(\frac{1}{J_n}\sum_{\text{kept }p} d_p\right)^{J_n}
 \le \left(\frac{T}{J_n}\right)^{J_n} = L_n(T)\,.
\end{equation*}
Unordered index sets in the four lists suffice, because once the $n$ retained times and per-index ordered extra times are given, merging uniquely determines the full chronological order almost everywhere. Letting $n_1+\cdots+n_4=n$ be the four list sizes (at most $\binom{n+3}{3}\le C^n$ choices) and applying~\eqref{eq:starsymmetric} on each list yields
\begin{align*}
 \prod_{a=1}^4\left(\sum_{|J_a|=n_a}\prod_{f\in J_a} w_f^{(a)}\right)
 &\le N^{4b_*}\exp\!\left(\frac{\sum_{a=1}^4(n_a+1)^2}{c^2 L}\right)\\
 &\le N^{4b_*}\exp\!\left(\frac{n^2+2n+4}{c^2 L}\right)
  \le N^{4b_*}\exp(3n/c)
  \qquad (1\le n\le n_*)\,,
\end{align*}
since $\sum_{a=1}^4(n_a+1)^2\le n^2+2n+4$ and $n\le\lceil cL\rceil$ (for large $N$). Let $Y$ be the supremum of the phase norm over all partial transfers for unit initial data. Choosing $C_8$ in $B_n$ large enough to absorb all geometric constants $C^n$, combining the $n=0$ unperturbed transfer, the completed terms $1\le n<n_*$, and the stopped terms $n=n_*$ with~\eqref{eq:factorials} and~\eqref{eq:binarykernel} gives
\begin{equation*}
 Y \le C\bk^C N^{4b_*}\left(1+\sum_{n=1}^{n_*-1}B_n + B_{n_*}Y\right)
   \le C\bk^C N^{4b_*}\big(1+N^{b_*}+N^{-40}Y\big)\,.
\end{equation*}
Taking $\kappa$ sufficiently small compared with $b_*$ (so $C\bk^C\ll N^{b_*}$ and $C\bk^C N^{4b_*-40}\le \tfrac12$) and absorbing the last term yields $Y\le N^{6b_*}$. Finally, starting from zero position and a unit velocity impulse at $u$, integrating the velocity bound $|z'(w)|\le N^{6b_*}$ over $[u,t]$ gives $|z(t)|\le N^{6b_*}|t-u|$.
\end{proof}

\subsection{The support of a chronological product}\label{s:walksupport}

For the exterior calculation, view each binary in $V^c$ as a single \emph{binary block} and every other vertex as a \emph{singleton}, requiring that no binary crosses between $V$ and $V^c$:
\begin{itemize}[leftmargin=1.8em,itemsep=0.1em]
 \item At a singleton, a step on a nonbinary edge may be a \emph{stay} or a \emph{transition}. A stay at a singleton along an edge to a binary does not visit that binary.
 \item At a binary block, only \emph{transitions} are used, entering or leaving at either member; all diagonal terms there are already included in~\eqref{eq:binarydiag}, and each visit to such a block costs at most $N^{6b_*}$ by Lemma~\ref{l:dressed}.
\end{itemize}
Write $D$ for the graph of the $n$ distinct nonbinary edges used and $D^+$ for its union with the binary edges of the visited blocks (included for counting only). Then $D^+$ is connected. Throughout this subsection suppose
\begin{equation*}
 g(D^+)\le R,\qquad 1\le n\le n_*,\qquad
 \text{at most $M$ extra occurrences of regular edges}
\end{equation*}
(counting multiplicities after the first on each edge).

\begin{lemma}\label{l:walkshape}
There are at most $2R+M$ binary visits. Give each nonbinary edge the stamp of its retained time in Section~\ref{s:words}, or the preceding stamp when available. Give binary edges arbitrary stamps. Then $u(D^+)\le C_{R,M}$.
\end{lemma}

\begin{proof}
\emph{Step 1 (Bound on binary visits).}
Contract all binary edges in $D^+$ together with all repeated nonregular edges in $D$; by Section~\ref{s:words}, these edges form a matching. Forget stays and suppress consecutive occurrences of the same block in the walk, leaving $q$ visits to $v$ distinct visited blocks via $q-1$ transitions. Every transition that repeats an already-traversed edge must be an extra regular occurrence (since repeated nonregular edges were contracted), so at least $q-1-M$ transitions traverse distinct edges of the contracted graph. Contracting edges never increases the ordinary cycle rank, which is at most $g(D^+)\le R$; hence the $e_{\rm tr}$ distinct transition edges spanning the $v$ visited blocks obey
\begin{equation*}
 q-1-M \le e_{\rm tr} \le (v-1)+R
 \qquad\Longrightarrow\qquad
 q-v \le R+M\,.
\end{equation*}
Let $v_{\rm bin}$ be the number of visited binary blocks and $q_{\rm bin}$ the number of binary visits. Each visited binary lies in $\tinyset\subseteq\mathcal F$ and contributes $+1$ to $g(D^+)$, so $v_{\rm bin}\le R$. Moreover, every binary visit survives into the $q$-visit count because there are no stays at a binary block and no nonregular edge is incident to a binary. Since each of the $v-v_{\rm bin}$ nonbinary visited blocks is visited at least once, $q-q_{\rm bin}\ge v-v_{\rm bin}$, and therefore
\begin{equation*}
 q_{\rm bin} \le v_{\rm bin}+(q-v) \le R+(R+M) = 2R+M\,.
\end{equation*}

\smallskip\noindent\emph{Step 2 (Lifted walk and quotient pruning).}
For the stamp bound, lift the block walk to a vertex walk on $D^+$ by inserting a step on the binary edge during each binary visit (either as a stay or as a change of member) at a time chosen in chronological order (allowing equality), and give each binary a temporary stamp at one such time. In this lifted walk, the set $E_{\rm rep}$ of repeated edges consists of part of a matching (binaries and repeated nonregular edges) together with at most $M$ repeated regular edges.

Contract all edges in $E_{\rm rep}$ (keeping loops and parallel edges among the remaining single-use edges) and suppress consecutive duplicate blocks in the walk, leaving $q$ visits to $v$ visited blocks and $q-1$ distinct transitions. Every unvisited block is a singleton attached by one or more stays; retain one attachment edge per unvisited block (say $v_0$ such edges) and temporarily discard the $a$ remaining edges outside the transitions and contracted edges, forming $D_{\rm red}^+$. Before discarding, the quotient had $v+v_0$ blocks and $(q-1)+v_0+a$ edges, so its cycle rank satisfied
\begin{equation*}
 \big((q-1)+v_0+a\big) - (v+v_0) + 1 = q-v+a \le R\,,
\end{equation*}
whence $q-v\le R$ and $a\le R$. By Lemma~\ref{l:join}, restoring the $a$ discarded edges changes $u$ by at most $O(R)$.

\smallskip\noindent\emph{Step 3 (Marked blocks and degree bound).}
In the reduced quotient corresponding to $D_{\rm red}^+$, mark the at most $2$ end blocks, all revisited blocks, and all blocks containing a repeated regular edge:
\begin{itemize}[leftmargin=1.8em,itemsep=0.1em]
 \item Letting $m_x\ge 1$ be the visit count of block $x$, revisited blocks account for at most
 \begin{equation*}
  \sum_{x:\,m_x\ge 2} m_x \le 2\sum_{x:\,m_x\ge 2}(m_x-1) = 2(q-v) \le 2R
 \end{equation*}
 visits, while the other marked blocks are visited once each and account for at most $2+M$ visits; hence marked blocks carry at most $2(2R+2+M)$ transition incidences.
 \item Every repeated edge in the matching (including any repeated binary placeholder) either forms its own block (at most $2+2R$ marked blocks of this type) or shares a vertex with a repeated regular edge (at most $2M$ such matching edges by the matching property, since the $\le M$ repeated regular edges have $\le 2M$ endpoints).
\end{itemize}
After Round~1 of pruning removes the unvisited leaf attachments, the marked blocks therefore have total degree $O(1+R+M)$ (counting internal edges as well), contributing at most $O(1+R+M)$ to $u(D_{\rm red}^+)$.

\smallskip\noindent\emph{Step 4 (Unmarked blocks, variation, and binary stamp shifts).}
Each unmarked visited block is visited exactly once and is either a singleton or a single matching edge $e_B=ii'$, joining entrance $e_{\rm in}$ to exit $e_{\rm out}$ directly or through $e_B$. If $e_{\rm in}$ and $e_{\rm out}$ meet the same member $i$ of a matching edge, then the unused member $i'$ loses all leaf attachments in Round~1 of pruning and is itself pruned (with $e_B$) in Round~2; hence even a matching edge traversed repeatedly within this unique visit produces at most one internal join (placed chronologically between $e_{\rm in}$ and $e_{\rm out}$).

Every surviving term of~\eqref{eq:complex} off the marks therefore has $d_v=2$ and compares distinct consecutive edges $(f_r,f_{r+1})$ in the chronological list $f_1,\ldots,f_s$ of transitions and internal joins. Let $l^*(f_r)\in\{1,\ldots,m\}$ be the nondecreasing retained/temporary stamps along this list, and let $l(f_r)$ be the assigned stamps (allowing each nonbinary edge $e\in D$ to shift down by at most $1$ while keeping binary stamps unshifted for the moment). Since each nonbinary edge appears at most once in $(f_r)$ and affects at most two consecutive pairs,
\begin{align*}
 \sum_{r=1}^{s-1}\frac{|l(f_{r+1})-l(f_r)|}{m}
 &\le \sum_{r=1}^{s-1}\frac{l^*(f_{r+1})-l^*(f_r)}{m}
      + \sum_{r=1}^{s-1}\frac{|l(f_{r+1})-l^*(f_{r+1})|+|l(f_r)-l^*(f_r)|}{m}\\
 &\le 1+\frac{2n}{m} \le 401\,.
\end{align*}
Finally, changing the at most $R$ binary edges from their temporary stamps to arbitrary stamps alters degree-two costs in~\eqref{eq:complex} only at their at most $2R$ endpoints (each summand in $[0,1]$), adding at most $2R$ to $u$. Combining all four contributions gives $u(D^+)\le C_{R,M}$.
\end{proof}

For any connected stamped support with stamps to be summed, define
\begin{equation*}
 F(D^+)=b(D^+)
       \sum_{\substack{\text{stamps on }D^+\\u(D^+)\le C_*'}}
                 \prod_{e\in D^+} w_{e,l_e}\,,
\end{equation*}
where $C_*'$ is sufficiently large in terms of the fixed rank, repetition, and cycle-test parameters, and define $\widetilde F(D^+)$ analogously in the second history.

\begin{lemma}\label{l:walkintegral}
Assume the preceding hypotheses on the supports and the dichotomy of Section~\ref{s:words} for exterior edges, namely identical initial data or both weights at most $N^{2\epsilon}$. For fixed $D^+$ sum the integrals of~\eqref{eq:word} over such walks of all lengths with at least $m_1$ extra regular occurrences, $0\le m_1\le M$. Include the visit costs $N^{6b_*}$ and the multiplier fixed in Section~\ref{s:words}. The result is at most
\begin{equation}\label{eq:wordbound}
 N^{\epsilon-m_1\sigma_0}(C A_0 L)^n L_n(T)
          \sqrt{F(D^+)\widetilde F(D^+)}\,,
\end{equation}
with $C$ independent of $A_0$ for sufficiently large $N$.
\end{lemma}

\begin{proof}
\emph{Step 1 (Visit cost and repeat summation).}
The nonbinary edge set $D$ is uniquely determined by $D^+$ because $D^+\setminus D=E(D^+)\cap\tinyset$ consists precisely of the binaries. By Lemma~\ref{l:walkshape}, every admissible walk makes at most $2R+M$ binary visits, contributing a total dressed-block factor at most $N^{6b_*(2R+M)}$. Apply the repeat summation of Section~\ref{s:words} (at $z=N^{\sigma_0}$ on regular edges and~\eqref{eq:focuspower} on nonregular edges), which gains $N^{-m_1\sigma_0}$ from the at least $m_1$ extra regular occurrences. Given the ordered sequence of nonbinary steps, initial endpoint, and stay/cross choices, the visited blocks are uniquely determined up to at most two member choices upon entering or leaving a binary block (all absorbed into the fixed step multiplier $C^n$); no factor for inserting times on binary edges is needed.

\smallskip\noindent\emph{Step 2 (Bounding the retained gap product via Lemma~\ref{l:lags}).}
Let $(t_e)_{e\in D}$ be the $n$ retained times, with sorted successive gaps $d_1,\ldots,d_{n-1}$, and let $J\subset\{1,\ldots,n-1\}$ index the $\min(R,n-1)$ shortest gaps. On the remaining $J_n=(n-1-R)_+$ gaps, AM--GM yields $\prod_{p\notin J} d_p\le (T/J_n)^{J_n}=L_n(T)$. On $p\in J$, each gap has length $\le T\le 1$, so $d_p\le\min(1,N^\zeta d_p)$ (or up to $\max(1,T)^R\le C_T$). Applying Lemma~\ref{l:lags} in each history, taking the geometric mean, and using $b(D)=b(D^+)$ and $\widetilde b(D)=\widetilde b(D^+)$ from the end of Section~\ref{s:reduce} gives
\begin{equation*}
 \prod_{p=1}^{n-1} d_p
 \le L_n(T)\sqrt{b(D^+)\widetilde b(D^+)}
       \prod_{e\in D}\sqrt{a_e(t_e)\widetilde a_e(t_e)}\,,
\end{equation*}
where $U,\widetilde U\subseteq D$ are the cycle-edge sets of Lemma~\ref{l:lags} (each of size at most $Rk'$), $a_e(t)=1+|t-\tau_e|/h_e$ for $e\in U$ ($a_e\equiv 1$ otherwise), and $\widetilde a_e$ is defined analogously on $\widetilde U$.

\smallskip\noindent\emph{Step 3 (Exceptional versus remaining edges).}
Set $E_{\rm exc}:=U\cup\widetilde U$, which has $|E_{\rm exc}|\le 2Rk'$.
\begin{itemize}[leftmargin=1.8em,itemsep=0.15em]
 \item \emph{Exceptional edges ($e\in E_{\rm exc}$):} Since $a_e,\tilde a_e\ge 1$ and $a_e=1$ off $U$ (resp.\ $\tilde a_e=1$ off $\widetilde U$), we have the pointwise bound $\sqrt{a_e\tilde a_e}\le \ind_U(e)a_e+\ind_{\widetilde U}(e)\tilde a_e$. Every $e\in U$ (resp.\ $\widetilde U$) is isolated in the first (resp.\ second) history by Lemma~\ref{l:lags}, so Lemma~\ref{l:mixedpulse}~\eqref{eq:widthmix} yields
 \begin{equation*}
  \int_0^{s_*}\sqrt{a_e(t_e)\widetilde a_e(t_e)}\,k_e(t_e)\,\dd t_e
  \le \ind_U(e)\int_0^{s_*}a_e k_e\,\dd t
      + \ind_{\widetilde U}(e)\int_0^{s_*}\tilde a_e k_e\,\dd t
  \pk \sqrt{w_e\tilde w_e}\,.
 \end{equation*}
 On this bounded list of at most $2Rk'$ edges, any nonregular factor~\eqref{eq:focuspower} is paid directly by $\bk^C$ using $\theta_e,\tilde\theta_e\le N^{d_f}\le\bk$. Give these edges arbitrary stamps via $w_e=\sum_{l_e} w_{e,l_e}$.

 \item \emph{Remaining edges ($e\in D\setminus E_{\rm exc}$):} Here $\sqrt{a_e\tilde a_e}=1$. Decompose the retained times into time blocks $\prod_{e\in D\setminus E_{\rm exc}} J_{l_e}^{s_*}$, retaining only the family $\mathcal R(D^+)$ of stamp tuples $\mathbf l=(l_e)_{e\in D\setminus E_{\rm exc}}$ realizable by some admissible chronological walk on $D^+$. Integrating each block via~\eqref{eq:secant} and paying all focusing factors via~\eqref{eq:aggwalk} costs $(C A_0 L)^{|D\setminus E_{\rm exc}|}N^{C' d_g}$ times
 \begin{align*}
  &\sum_{\mathbf l\in\mathcal R(D^+)}
   \prod_{e\in D\setminus E_{\rm exc}}
   \sqrt{(w_{e,l_e-1}+w_{e,l_e})(\tilde w_{e,l_e-1}+\tilde w_{e,l_e})}\\
  &\quad\le \left(\sum_{\mathbf l\in\mathcal R(D^+)}
            \prod_{e\in D\setminus E_{\rm exc}}(w_{e,l_e-1}+w_{e,l_e})\right)^{1/2}
           \left(\sum_{\mathbf l\in\mathcal R(D^+)}
            \prod_{e\in D\setminus E_{\rm exc}}(\tilde w_{e,l_e-1}+\tilde w_{e,l_e})\right)^{1/2}
 \end{align*}
 by Cauchy--Schwarz. Expanding each factor $(w_{e,l_e-1}+w_{e,l_e})$ into current or preceding stamps assigns each resulting stamp list $(l'_e)$ multiplicity at most $2^n$ (since $l_e\in\{l'_e,l'_e+1\}$).
\end{itemize}

\smallskip\noindent\emph{Step 4 (Stamp complexity and prefactor budget).}
Starting from the realizable (or preceding) stamps on $D$ and arbitrary stamps on $D^+\setminus D$, Lemma~\ref{l:walkshape} gives $u(D^+)\le C_{R,M}$. Replacing the stamps on the at most $2Rk'$ edges of $E_{\rm exc}$ by arbitrary stamps alters at most $2$ degree-two summands in~\eqref{eq:complex} per edge, raising $u(D^+)$ by at most $4Rk'$; thus every resulting stamp assignment obeys $u(D^+)\le C_{R,M}+4Rk'\le C_*'$. Each binary edge $b\in D^+\setminus D$ satisfies $w_b,\tilde w_b\ge 1$ and may likewise be summed over all stamps, so combining both histories produces $\sqrt{F(D^+)\widetilde F(D^+)}$. Finally, collecting all factors outside $N^{-m_1\sigma_0}(C A_0 L)^n L_n(T)\sqrt{F(D^+)\widetilde F(D^+)}$ (including the $\pk$ factors and $(A_0 L)^{-|E_{\rm exc}|}$ on the bounded set $E_{\rm exc}$, the factor $N^{C' d_g}$ from~\eqref{eq:aggwalk}, and the binary visit factor) gives
\begin{equation*}
 C_T L^{C'}\bk^{C'}N^{C' d_g+6b_*(2R+M)} \le N^\epsilon
\end{equation*}
by~\eqref{eq:extpowers} and the parameter ordering (taking $\kappa$ small after $b_*$, and $d_g$ small after $\kappa$). Here the exponents $C'$ are independent of $A_0, C_\dagger$, and the smaller exponents, while the prefactor $C_T$ may depend on all fixed data, and $C$ in $(C A_0 L)^n$ is independent of $A_0$. This proves~\eqref{eq:wordbound}.
\end{proof}

\subsection{The exterior response}\label{s:external}

We shall use two choices of measured vertices $V$, subject in both cases to the hypotheses of Section~\ref{s:words}, holding identical initial phases on $V^c$ in both histories:
\begin{enumerate}[label=\textup{(\roman*)}]
\item\label{it:selectedV}
Take $V=V(H)$, where $H$ satisfies Proposition~\ref{p:selection}\ref{it:sized} in both histories, possibly with different witnessing stamps.
\item\label{it:deepV}
Take $V$ to consist of the disjoint endpoints of at most $C L$ prescribed pairs with $Q_e\ge N^{-c_f}$ and $\theta_e\ge 1$ in both histories. These pairs need not have a common encounter time.
\end{enumerate}

Let us verify the boundary weight bound, binary alignment, and dichotomy of Section~\ref{s:words} in both cases:
\begin{itemize}[leftmargin=1.8em,itemsep=0.15em]
 \item In case~\ref{it:selectedV}, \eqref{eq:outside}--\eqref{eq:inside} bound every missing edge from $V$ to $V^c$ by $w_e,\tilde w_e\le N^{2\epsilon}$ and every missing internal edge by $\min(w_e,N^\zeta)\le N^{2\epsilon-\alpha}$. Because every distinguished edge $e\in\mathcal F$ satisfies $w_e\ge N^{1/3-5\nu_1}\gg N^{2\epsilon}$ by~\eqref{eq:fusescale}, all distinguished edges touching $V$ lie in $H$.
 \item In case~\ref{it:deepV}, each prescribed edge $e$ is a passage with $w_e,\tilde w_e\ge N^{1-2c_f-o(1)}$ by~\eqref{eq:boosted} and lies outside $\mathcal F$ (as $Q_e\ge N^{-c_f}\gg N^{-1/3+\nu_1}$). Any other edge $f$ meeting a prescribed pair $e$ obeys
 \begin{equation*}
  w_f \le \frac{N^{1+\delta_*}}{w_e} \le N^{2c_f+\delta_*+o(1)} \le N^{2\epsilon}
 \end{equation*}
 by~\eqref{eq:smalltree} and~\eqref{eq:extpowers} (and identically for $\tilde w_f$), so no distinguished edge meets $V$.
 \item Consequently, in both cases every edge between $V$ and $V^c$ has weights at most $N^{2\epsilon}$ (hence no binary crosses between $V$ and $V^c$), while every edge inside $V^c$ has identical initial phases in both histories; this verifies the dichotomy of Section~\ref{s:words}. Moreover, every exterior binary $b\subset V^c$ shares identical initial phases in the two histories and therefore lies in a common chart of Lemma~\ref{l:binarytube} by~\eqref{eq:tracked}.
\end{itemize}

\begin{proposition}\label{p:outside}
For bounded measurable position signals $z_i$ on $V$ of norm at most one, solve
\begin{equation}\label{eq:exterior}
 z_i''=\sum_{j\ne i}A_{ij}(z_i-z_j),\qquad z_i(0)=z_i'(0)=0
             \quad(i\in V^c)
\end{equation}
with the coefficients of Section~\ref{s:binarydiag}. There are nonnegative measurable functions $X_i$ on $V^c$, independent of the signals, with $|z_i(t)|\le X_i(t)$ and
\begin{equation}\label{eq:return}
 \sup_{i,t}X_i(t)\le N^2,\qquad
 \int_0^{s_*}\sum_{i\in V,\ j\in V^c}k_{ij}(t)X_j(t)\,\dd t
 \le N^{-\min(\alpha,\sigma_0)/2}\,.
\end{equation}
\end{proposition}

\begin{proof}
\emph{Step 1 (Support sums).}
Write $D^+$ as in Section~\ref{s:walksupport}. For $n\le n_*=\lceil cL\rceil$ nonbinary edges and $g(D^+)=j\le R$, at most $R$ edges of $D^+$ are binaries, so $k(D^+)\le n+R$. On every stamping with $u(D^+)\le C_*'$, the penalty in~\eqref{eq:sums} is at most $(n+R)^2/(c^2 L)+L(C_*')^2/B^2$. Because the constants restricting $u$ are fixed before $B,c,A_0$, taking $B$ large (so $(C_*')^2/B^2\le \epsilon/2$) and then $N$ large at fixed $c$ (so $(n+R)^2/(c^2 L)\le 3n/c+\epsilon L/2$) yields, by~\eqref{eq:rankcontrol},
\begin{equation}\label{eq:abswords}
 \sum_{D^+} F(D^+)
 \le e^{(n+R)^2/(c^2 L)+L(C_*')^2/B^2} Z_j
 \le e^{3n/c} N^{\epsilon+t_j}\,.
\end{equation}
In case~\ref{it:selectedV}, for connected supports $D^+$ touching $V=V(H)$ and edge-disjoint from $H$, compute the relative rank increment from~\eqref{eq:abstractrank}:
\begin{equation*}
 j = g(H\cup D^+)-g(H) = g(D^+)+|V(D^+)\cap V|-1 \le R-g(H)\,.
\end{equation*}
Every edge of $D^+$ incident to $V$ has weight $\le N^{2\epsilon}<N^\zeta$, so at every threshold $x\ge N^\zeta$ the subgraphs of $H$ and $D^+$ above level $x$ are vertex-disjoint; hence $r_x(H\cup D^+)=r_x(H)+r_x(D^+)$ and~\eqref{eq:capintegral} gives $b(H\cup D^+)=b(H)b(D^+)$. Since $|V(D^+)\cap V|\le j+1\le R+1$, Lemma~\ref{l:join} bounds $\Delta u:=u(H\cup D^+)-u(H)\le C_*'+O(R+1)$. Fixing witnessing stamps on $H$ with $k(H)\le 100cL$ and $u(H)\le 100B$ (Proposition~\ref{p:selection}\ref{it:sized}) and writing $k_1:=k(D^+)\le n+R$, the penalty increase satisfies
\begin{align*}
 S(H\cup D^+)-S(H)
 &= \frac{2k(H)k_1+k_1^2}{c^2 L} + \frac{L\big(2u(H)\Delta u+(\Delta u)^2\big)}{B^2}\\
 &\le \frac{200cL(n+R)+(n+R)^2}{c^2 L} + \frac{L\big(200B\,\Delta u+(\Delta u)^2\big)}{B^2}
  \le \frac{203n}{c}+\epsilon L
\end{align*}
for $B$ large and then $N$ large at fixed $c$ (using $n\le\lceil cL\rceil$, where replacing $n$ by $n+R$ adds only a constant depending on $c,R$). Each stamped extension $H\cup D^+$ has $k(H\cup D^+)\le 100cL+n_*+R\le 300cL$ edges and uniquely determines the added stamped support $D^+$, whence Proposition~\ref{p:selection}\ref{it:sized} yields
\begin{equation}\label{eq:relwords}
 \sum_{D^+} F(D^+)
 \le e^{203n/c} N^\epsilon \mathcal E_j(H)
 \le e^{203n/c} N^{2\epsilon-\alpha j}\,.
\end{equation}
Whenever $t_{g(H)+j}\le -60$, Proposition~\ref{p:selection}\ref{it:sized} gives $\mathcal E_j(H)\le N^{-20}$, improving the last bound to $e^{203n/c}N^{\epsilon-20}$. By Cauchy--Schwarz over $D^+$, both~\eqref{eq:abswords} and~\eqref{eq:relwords} (with this refinement) also hold for $\sum_{D^+}\sqrt{F(D^+)\widetilde F(D^+)}$.

\smallskip\noindent\emph{Step 2 (Appending one or two prescribed pairs in case~\ref{it:deepV}).}
In case~\ref{it:deepV}, take a walk starting and ending in $V$ with all intermediate vertices in $V^c$. Form $D_{\rm aug}^+$ by appending the prescribed pair(s) of $V$ containing its start and end vertices (appending just one edge if both lie in the same pair), and let $a\in\{1,2\}$ be their count and $d:=g(D_{\rm aug}^+)-g(D^+)$ the increment in rank. These are new edges not in $D^+$; no cap changes ($b(D_{\rm aug}^+)=b(D^+)$) because every edge of $D^+$ incident to the prescribed pairs has weight $\le N^{2\epsilon}<N^\zeta$. By Lemma~\ref{l:join}, $u$ increases by $O(1)$ even with arbitrary stamps on the appended edges. Summing those stamps, dividing by the product of the appended weights ($\ge N^{a(1-2c_f)-o(1)}$ by~\eqref{eq:boosted}), and using that $D_{\rm aug}^+$ uniquely determines $D^+$ for fixed end pairs, the proof of~\eqref{eq:abswords} at rank $j+d\le R$ (where $g(D^+)=j$ and $k(D_{\rm aug}^+)\le n+R+2$) yields
\begin{equation}\label{eq:appended}
 \sum_{D^+} F(D^+)
 \le \frac{e^{(n+R+2)^2/(c^2 L)+L(C_*'+O(1))^2/B^2} Z_{j+d}}{N^{a(1-2c_f)-o(1)}}
 \le e^{4n/c} N^{\epsilon+t_{j+d}-a(1-2c_f)+o(1)}
 \qquad (j+d\le R)\,.
\end{equation}
There are only $O(L^2)$ choices of the prescribed end pairs and endpoints. We check the net gain across the three exhaustive possibilities (using~\eqref{eq:extpowers}):
\begin{itemize}[leftmargin=1.8em,itemsep=0.15em]
 \item \emph{$a=2$:} since $t_{j+d}\le t_0=1+\delta$, we have $t_{j+d}-2(1-2c_f)\le -1+\delta+4c_f<-1/2$.
 \item \emph{$a=1$ and $j+d\ge 1$:} by the first rank drop $t_{j+d}\le t_1<1+\delta-\alpha$, we have
 \begin{equation*}
  t_{j+d}-(1-2c_f) \le -\alpha+\delta+2c_f \le -\alpha+2\epsilon\,.
 \end{equation*}
 \item \emph{$a=1$ and $j+d=0$:} here $g(D_{\rm aug}^+)=0$, so $D^+$ is a tree meeting the prescribed pair at only one endpoint (meeting both would force $d=1$). A closed walk in a tree that traverses its first edge---even after contracting binary edges---must traverse that first edge again. Since the first edge crosses $V\leftrightarrow V^c$, it is regular by the boundary bound, which supplies $m_1\ge 1$ and the gain $N^{-\sigma_0}$ in~\eqref{eq:wordbound} (while~\eqref{eq:appended} costs at most $e^{4n/c}N^{\epsilon+\delta+2c_f+o(1)}\le e^{4n/c}N^{2\epsilon}$).
\end{itemize}
By Cauchy--Schwarz, the identical bounds apply to $\sum_{D^+}\sqrt{F(D^+)\widetilde F(D^+)}$.

\smallskip\noindent\emph{Step 3 (Volterra majorant, stopping rules, and closure).}
At each exterior singleton $i\in V^c$, integrate~\eqref{eq:exterior} twice from $z_i(0)=z_i'(0)=0$ and bound $\|A_{ij}\|\le k_{ij}$, majorizing the two terms on $ij$ by $k_{ij}(X_i+X_j)$. At each exterior binary $b\subset V^c$, rewrite~\eqref{eq:exterior} by retaining all diagonal nonmutual sums on the left as in~\eqref{eq:binarydiag} (with $J_i=\{1,\ldots,N\}\setminus b$) and treating the remaining off-diagonal terms $-A_{ij}z_j$ ($j\notin b$) as forcing:
\begin{equation*}
 z_i''-A_{ii'}(z_i-z_{i'})-\sum_{j\notin b}A_{ij}z_i
 = -\sum_{j\notin b}A_{ij}z_j
 \qquad (i\in b)\,.
\end{equation*}
Applying the impulse-to-position bound of Lemma~\ref{l:dressed} (summing the signed binary dynamics before taking absolute values) yields $|z_i(t)|\le N^{6b_*}\int_0^t(t-u)\sum_{r\in b,\,j\notin b}k_{rj}(u)|z_j(u)|\,\dd u$ for both $i\in b$. Explicitly, set $X_v\equiv 1$ on $V$, assign one common signal $X_b$ to both members of each exterior binary $b\subset V^c$, and solve the positive linear Volterra system
\begin{align*}
 X_i(t)&=\int_0^t(t-u)\sum_{j\ne i}k_{ij}(u)\big(X_i(u)+X_j(u)\big)\,\dd u
        &&\text{(exterior singletons }i\in V^c\text{)},\\
 X_b(t)&=N^{6b_*}\int_0^t(t-u)
          \sum_{i\in b,\ j\notin b} k_{ij}(u)X_j(u)\,\dd u
        &&\text{(exterior binaries }b\subset V^c\text{)}.
\end{align*}
At fixed $N$, all kernels $k_{ij}$ are bounded on $[0,s_*]$ by~\eqref{eq:truebounds}, so simplex iteration produces a unique bounded nonnegative measurable solution $(X_i,X_b)$ majorizing $|z_i(t)|\le X_i(t)$ simultaneously for all measurable $|z_v|\le 1$ ($v\in V$).

Expand backwards from an exterior signal $X_i(t)$ (to bound $Y:=\max(1,\sup_{i,t}X_i(t))$) or from the return integral $\int_0^{s_*}\sum_{i\in V,\,j\in V^c}k_{ij}X_j\,\dd t$ (whose first step enters $V^c$ from $V$). Stop a branch upon reaching $V$ or upon hitting the first of three limits (giving limits priority on ties):
\begin{enumerate}[label=\textup{(\arabic*)}]
 \item\label{it:nstop} There are $n_*$ distinct nonbinary edges.
 \item\label{it:mstop} There have been $M$ extra occurrences of regular edges.
 \item\label{it:gstop} We have $g(D^+)\ge G$ in the position expansion or in case~\ref{it:deepV}. For the return in case~\ref{it:selectedV} use instead $t_{g(H\cup D^+)}\le -60$.
\end{enumerate}
Adjoin the binary edge of a visited exterior binary block to $D^+$ immediately upon visiting it. A single step (including adjoining a newly visited binary) raises $g(D^+)$ by at most $4$ (at most $2$ from the nonbinary edge and at most $2$ from the binary), so the reserve in~\eqref{eq:threshold} keeps all stopped ranks at most $R$ (including up to two appended edges below $G$ in case~\ref{it:deepV}). Each partial walk is bounded by the integral of~\eqref{eq:word} with binary visit factors (dropping an initial gap of length $\le 1$), multiplied by $Y$ if stopped at a limit; infinite walk sequences hitting no limit contribute zero by absolute convergence of the Volterra series at fixed $N$.

Apply Lemma~\ref{l:walkintegral} and~\eqref{eq:factorials} (taking $C_8$ in $B_n$ large enough to cover the constant $C$ in~\eqref{eq:wordbound}), paired with~\eqref{eq:abswords} (for positions and case~\ref{it:deepV} limits) or~\eqref{eq:relwords} (for case~\ref{it:selectedV} returns):
\begin{itemize}[leftmargin=1.8em,itemsep=0.15em]
 \item \emph{Terms hitting a limit:}
 \begin{align*}
  \text{limit~\ref{it:nstop} ($n=n_*$):}\quad
  &\le (R+1)N^\epsilon B_{n_*}\cdot N^{\epsilon+1+\delta} Y
   \le (R+1)N^{1+\delta+2\epsilon-40}Y,\\
  \text{limit~\ref{it:mstop} ($m_1=M$):}\quad
  &\le (R+1)N^{\epsilon-M\sigma_0}\Big(\sum_{n=1}^{n_*}B_n\Big)N^{\epsilon+1+\delta} Y
   \le (R+1)N^{1+\delta+2\epsilon+b_*-40}Y,\\
  \text{limit~\ref{it:gstop}:}\quad
  &\le (R+1)N^\epsilon\Big(\sum_{n=1}^{n_*}B_n\Big)
       \max\big(N^{\epsilon-30},\,N^{\epsilon-20}\big)Y
   \le (R+1)N^{2\epsilon+b_*-20}Y,
 \end{align*}
 using $B_{n_*}\le N^{-40}$, $N^{-M\sigma_0}\le N^{-40}$, and $Z_j\le N^{-30}$ or $\mathcal E_j\le N^{-20}$ at the stopping rank. Together, all limit terms cost at most $N^{-15}Y$ in either expansion.

 \item \emph{Completed position terms:} Every remaining walk in the $X_i(t)$ expansion terminates at $V$ with $j=g(D^+)<G$ (so $t_j\le 1+\delta$). Summing~\eqref{eq:wordbound} ($m_1=0$) against~\eqref{eq:abswords} and~\eqref{eq:factorials} gives
 \begin{equation*}
  \sum_{j=0}^{G-1}\sum_{n=1}^{n_*} N^\epsilon B_n\cdot N^{\epsilon+t_j}
  \le G N^{2\epsilon+b_*+1+\delta} \le N^{1+\delta+4\epsilon}\,.
 \end{equation*}
 Hence $Y\le 1+N^{1+\delta+4\epsilon}+N^{-15}Y$, which closes by absorption to $Y\le N^2$.

 \item \emph{Completed return terms:} In case~\ref{it:selectedV}, each completed return either has relative rank increment $j\ge 1$ (gaining $N^{-\alpha}$ in~\eqref{eq:relwords}) or has $j=0$, in which case $g(D^+)=0$ and $|V(D^+)\cap V|=1$, so $D^+$ is a tree meeting $V$ only at its starting vertex and the walk retraces its regular first edge (gaining $N^{-\sigma_0}$ via $m_1\ge 1$ in~\eqref{eq:wordbound}). In case~\ref{it:deepV}, Step~2 provides the same gain $\le N^{2\epsilon-\min(\alpha,\sigma_0)}$.
\end{itemize}
Summing over the bounded rank range and possible endpoints, and using $N^{-15}Y\le N^{-13}$ together with $\epsilon<\min(\alpha,\sigma_0)/100$ from~\eqref{eq:extpowers}, bounds the return integral by
\begin{equation*}
 \int_0^{s_*}\sum_{i\in V,\ j\in V^c}k_{ij}(t)X_j(t)\,\dd t
 \le N^{6\epsilon-\min(\alpha,\sigma_0)}+N^{-13}
 \le N^{-\min(\alpha,\sigma_0)/2}\,,
\end{equation*}
proving~\eqref{eq:return}.
\end{proof}

\subsection{Propagation along selected paths}\label{s:diagonal}

Retain the same $V$ and signed matrices $A_{ij}$, and consider at each $i\in V$ the transfer in either time direction for the exterior-diagonal system
\begin{equation}\label{eq:diagonal}
 z_i''=\sum_{j\in V^c}A_{ij} z_i\,.
\end{equation}
A \emph{joint transfer} on a distinguished edge $ii'\in\mathcal F$ also includes $A_{ii'}(z_i-z_{i'})$ at $i$ and the corresponding term $A_{i'i}(z_{i'}-z_i)$ at $i'$. Written in first-order phase form $(z,z')$, every such system has zero trace and hence determinant identically equal to $1$.

\begin{proposition}\label{p:diag}
In case~\ref{it:selectedV}, concatenate one singleton transfer~\eqref{eq:diagonal} at each successive vertex of a simple path of $H$, on arbitrary subintervals of the common prefix and in either direction. If the sum of lengths is at most $C_9 T$, the ordered product has norm at most $N^{6\epsilon}$. A single joint transfer on a distinguished edge with $Q_e\le N^{-1/3+\nu'}$ in both copies, for a listed $\nu'$, has norm at most $N^{6\epsilon+3\nu'}$. For a joint binary require a common chart from Lemma~\ref{l:binarytube}.

In case~\ref{it:deepV} a single transfer~\eqref{eq:diagonal} has norm at most $N^{6\epsilon}$, and $\sum_{j\in V^c}\int k_{ij}\le N^{4\epsilon}$ at each measured vertex.
\end{proposition}

\begin{proof}
\emph{Step 1 (Joint binary and elapsed-time chronological expansion).}
For a joint transfer on a binary $b\in\tinyset$ sharing a common chart of Lemma~\ref{l:binarytube}, Lemma~\ref{l:dressed} directly gives phase transfer norm at most $N^{6b_*}\le N^{6\epsilon}$ by~\eqref{eq:extpowers}.

In all other cases---a concatenation along a simple path $P$ of $H$, a joint transfer on a distinguished passage $e\in\mathcal F$, or a single transfer in case~\ref{it:deepV}---lay the subintervals end to end along a single elapsed-time axis $[0,L_{\rm tot}]$ of total length $L_{\rm tot}\le C_9 T$, equipping each subinterval with its time-direction sign $\sigma(s)\in\{+1,-1\}$ in both first-order phase equations ($\dd z/\dd s=\sigma z'$, $\dd z'/\dd s=\sigma A z$). Expand by variation of constants around the free evolution $\Psi_0$:
\begin{equation*}
 \Psi_0(s_{j+1},s_j)
 = \begin{pmatrix} \mathrm{Id} & \tau(s_{j+1},s_j)\mathrm{Id} \\ 0 & \mathrm{Id} \end{pmatrix},
 \qquad
 \tau(s_{j+1},s_j)=\int_{s_j}^{s_{j+1}}\sigma(u)\,\dd u\,,
\end{equation*}
so between consecutive insertions at $s_j\le s_{j+1}$, the velocity-to-position coefficient is the signed duration satisfying $|\tau(s_{j+1},s_j)|\le |s_{j+1}-s_j|$. The initial and final free phase transfers together cost at most $C(1+C_9 T)^2$. Thus the $l$-insertion term is bounded by $C(1+C_9 T)^2 C^l$ times the chronological product~\eqref{eq:word} along $[0,L_{\rm tot}]$.

\smallskip\noindent\emph{Step 2 (Repeat summation and fixed-support bound).}
Let $D'$ denote the set of $n$ distinct exterior edges $ij$ ($i\in V, j\in V^c$) inserted in an expansion term. Because $P$ is a simple path, each edge of $D'$ is incident to a unique vertex of $P$ and therefore belongs to just one subinterval on $[0,L_{\rm tot}]$, even when physical subintervals overlap. Every $e\in D'$ crosses $V\leftrightarrow V^c$, so by Section~\ref{s:external} it is regular with $w_e,\tilde w_e\le N^{2\epsilon}$ and $a_e^+,\tilde a_e^+=O(1)$. Summing~\eqref{eq:secant} over blocks and applying Cauchy--Schwarz gives
\begin{equation*}
 \int_0^{s_*} k_e(t)\,\dd t
 \le C A_0 L \sum_{l=1}^m\sqrt{(w_{e,l-1}+w_{e,l})(\tilde w_{e,l-1}+\tilde w_{e,l})}
 \le 2C A_0 L\sqrt{w_e\tilde w_e}\,.
\end{equation*}
Apply the repeat-summation rule of Section~\ref{s:words} at $z=1$ on $[0,L_{\rm tot}]$ (preserved under interval restriction, translation, and reflection), which sums all repeats on $D'$ at cost $O(1)$ per edge.

For a joint transfer on a distinguished passage $e=ii'\in\mathcal F$ with $Q_e\le N^{-1/3+\nu'}$ in both copies, include the mutual edge $e$ in the same $z=1$ repeat rule: by~\eqref{eq:focuspower} (with $\theta_e,\tilde\theta_e\le N^{d_f}\le\bk$) all repeats of $e$ cost at most $\bk^C$, and using $k_e\,\dd t\le C(\dd D_e+\dd\widetilde D_e)$ and~\eqref{eq:fusescale}, its single retained integral obeys
\begin{equation*}
 \int_0^{s_*} k_e(t)\,\dd t \le C\big(D_e^*+\widetilde D_e^*\big) \le \bk^C N^{3\nu'}\,.
\end{equation*}
For $n\ge 1$, there are at most $n$ retained gaps (at most $n-1$ from $D'$, plus at most $1$ if the mutual passage edge appears). Apply AM--GM to $J_n=(n-1-R)_+$ gaps (sum $\le C_9 T$) and bound each of the remaining at most $R+1$ gaps by $1+C_9 T$, giving
\begin{equation*}
 \prod_p d_p \le (1+C_9 T)^{R+1} L_n(C_9 T)\,.
\end{equation*}
Thus each fixed $n$-edge support $D'$ ($n\ge 1$) contributes at most
\begin{equation*}
 C_{R,C_9,T}(C A_0 L)^n L_n(C_9 T)\prod_{e\in D'}\sqrt{w_e\tilde w_e}
\end{equation*}
times the optional joint passage factor $\Gamma\in\{1,\bk^C N^{3\nu'}\}$; for $n=0$, only $C_{R,C_9,T}\Gamma$ remains.

\smallskip\noindent\emph{Step 3 (Support sums).}
Separate the two histories by Cauchy--Schwarz over $D'$.
\begin{itemize}[leftmargin=1.8em,itemsep=0.15em]
 \item \emph{Case~\ref{it:selectedV}:} Write $j:=g(H\cup D')-g(H)$. We prove that for arbitrary stamps on $D'$,
 \begin{equation}\label{eq:stays}
  u(H\cup D') \le u(H) + C(1+j)\,.
 \end{equation}
 Keep one edge of $D'$ per new exterior vertex in $V(D')\setminus V(H)$, forming a leaf forest $D'_0\subseteq D'$. Every remaining edge in $D'\setminus D'_0$ joins two vertices already in $H\cup D'_0$ and therefore raises cycle rank by $1$, so $|D'\setminus D'_0|\le j$; by Lemma~\ref{l:join}, restoring $D'\setminus D'_0$ changes $u$ by at most $O(j)$. Now compare double pruning of $H\cup D'_0$ and $H$: every edge of $D'_0$ is a leaf attached to the simple path $P$ and disappears in Round~1 of pruning. Among old vertices $v\in V(H)$, only those on $P$ with $\deg_H(v)\le 1$ can change survival in Round~1, and since internal vertices of the simple path $P$ already have $\deg_H(v)\ge 2$, at most the two endpoints of $P$ can be affected. Hence $(H\cup D'_0)^{(1)}$ and $H^{(1)}$ differ by at most two edges, and their second prunings differ by $O(1)$ just as in the proof of Lemma~\ref{l:join}, establishing~\eqref{eq:stays}.

 Because~\eqref{eq:outside} gives $w_e\le N^{2\epsilon}<N^\zeta$ on all $e\in D'$, no new cycle cap occurs ($b(H\cup D')=b(H)$). Since $H\cup D'$ is connected even when $D'$ is disconnected, summing over arbitrary stamps on $D'$ via~\eqref{eq:stays} lets us apply the derivation of~\eqref{eq:relwords} with $\prod_{e\in D'}w_e$ replacing $F(D^+)$:
 \begin{equation*}
  \sum_{D':\,g(H\cup D')-g(H)=j}\prod_{e\in D'}w_e
  \le e^{203n/c} N^\epsilon\mathcal E_j(H)
  \le e^{203n/c} N^{2\epsilon-\alpha j}\,,
 \end{equation*}
 improving to $e^{203n/c} N^{\epsilon-20}$ whenever $t_{g(H)+j}\le -60$.

 \item \emph{Case~\ref{it:deepV}:} Here $D'$ is a single star of $n$ exterior stays at a measured vertex $i\in V$ belonging to a prescribed pair $h$. Appending $h$ produces a tree $D'\cup\{h\}$ of depth at most $2$, which has $u=0$, $b=1$, and rank $g=0$ (as no distinguished edge meets $V$). Applying the proof of~\eqref{eq:appended} with $a=1$, $j=d=0$, $t_0=1+\delta$, and $w_h\ge N^{1-2c_f-o(1)}$ gives
 \begin{equation*}
  \sum_{D'}\prod_{e\in D'} w_e
  \le \frac{e^{(n+1)^2/(c^2 L)} Z_0}{N^{1-2c_f-o(1)}}
  \le e^{4n/c} N^{\epsilon+\delta+2c_f+o(1)}
  \qquad (1\le n\le n_*)\,.
 \end{equation*}
 At $n=1$, applying~\eqref{eq:secant} summed over stamps and Cauchy--Schwarz over $j\in V^c$ immediately yields
 \begin{equation*}
  \sum_{j\in V^c}\int_0^{s_*} k_{ij}(t)\,\dd t
  \le 2C A_0 L\sum_{j\in V^c}\sqrt{w_{ij}\tilde w_{ij}}
  \le 2C A_0 L\, e^{4/c} N^{\epsilon+\delta+2c_f+o(1)}
  \le N^{4\epsilon}\,,
 \end{equation*}
 since $\delta+2c_f<3\epsilon/10$ by~\eqref{eq:extpowers}.
\end{itemize}

\smallskip\noindent\emph{Step 4 (Truncation and absorption).}
In either case, stop the backwards expansion on $[0,L_{\rm tot}]$ at $n=n_*$, and in case~\ref{it:selectedV} also at $t_{g(H\cup D')}\le -60$ (each exterior edge raises rank by at most $1$, so all stopped ranks remain $\le R$). Let $Y$ denote the supremum of the phase norm over partial concatenations with unit initial data. Choosing $C_8$ in $B_n$ large enough and combining Steps~2--3 with~\eqref{eq:factorials} yields
\begin{align*}
 Y &\le C_{R,C_9,T}\Gamma\left[
         1 + (R+1)N^{2\epsilon}\sum_{n=1}^{n_*-1}B_n
           + (R+1)\Big(B_{n_*}N^{2\epsilon}
                       + N^{\epsilon-20}\sum_{n=1}^{n_*}B_n\Big)Y\right]\\
   &\le \Gamma\big(N^{4\epsilon}+N^{-14}Y\big)\,,
\end{align*}
using $N^{\epsilon+\delta+2c_f+o(1)}\le N^{2\epsilon}$, $b_*<\epsilon$, $B_{n_*}\le N^{-40}$, and $\sum_{n=1}^{n_*}B_n\le N^{b_*}$. Because $\Gamma N^{-14}\le \bk^C N^{3\nu'-14}\ll 1/2$ (as every listed $\nu'$ obeys $\nu'<a/100$) and $\bk^C\ll N^\epsilon$, absorbing the $\Gamma N^{-14}Y$ term yields $Y\le 2\Gamma N^{4\epsilon}$, proving $Y\le N^{6\epsilon}$ in the singleton cases and $Y\le N^{6\epsilon+3\nu'}$ for a joint passage transfer.
\end{proof}

\section{Measurements at different times}\label{sec:pins}

Having controlled the exterior response through $V^c$ in Section~\ref{sec:part3}, we now treat the multi-time relative phases along the spanning forest of a selected subgraph $H$ (together with one absolute phase at each forest root) as an invertible coordinate system on the initial phase space of $V$. Because different forest edges are measured at different encounter times $t_e$, single-time Liouville volume preservation does not apply directly; instead, we prove injectivity and a uniform lower Jacobian bound $|\det D|\ge 1/2$ by a staged homotopy from the unit-determinant reference transfers of Section~\ref{s:diagonal}, exploiting the vanishing of the instantaneous position response on the diagonal of Jacobi's trace formula~\eqref{eq:detformula}.

The section proceeds in six steps. Section~\ref{s:pins} defines the multi-time coordinate system, block anchors, and admissible time restrictions (Lemma~\ref{l:goodtimes}). Section~\ref{s:pinmoments} collects the first-moment bounds at the measurement times (Lemma~\ref{l:pinmoments}). Section~\ref{s:jacobian} executes the staged homotopy to prove injectivity and $|\det D|\ge 1/2$ (Proposition~\ref{p:coordinates}). Section~\ref{s:manydeep} establishes the parallel Jacobian and volume estimate for simultaneous deep-passage descents, proving the aggregate log-penetration bound (Propositions~\ref{p:deep}--\ref{p:aggregate}) and ruling out deep slow-incident passages (Lemma~\ref{l:earlydepth}). Section~\ref{s:restore} restores deleted bridges at the coarser grid scale $P_0$ (Proposition~\ref{p:restore}). Finally, Section~\ref{s:vol} dominates the resulting phase-space integrals by independent pin reference measures $\dd\nu_e$ (Proposition~\ref{p:vol}).

\subsection{Coordinates and their times}\label{s:pins}

\paragraph{Scales and paired blocks.}
Retain the hypotheses of Sections~\ref{s:reduce}--\ref{s:diagonal}. Choose a strictly decreasing scale list $\nu_1>\cdots>\nu_{G+2}>0$ with $\nu_1<\alpha/100$ for Section~\ref{s:local}, and between each consecutive pair $\nu>\nu'$ place an intervening cycle-test list $(b_j,a_j,k_j)_{1\le j\le J_*}$ as in Section~\ref{s:reduce}, with $J_*=4G+10$, satisfying
\begin{gather}
 b_1<\chi/10^4,\qquad
 b_{j+1}<a_j/10^4,\qquad \chi=\nu/1000,\notag\\
 100(G+1)(\epsilon+\nu')<a_{J_*}/1000 .
 \label{eq:coordpowers}
\end{gather}
These are chosen sequentially from top to bottom with $\epsilon$ last, and the cycle tests of Section~\ref{s:sync} are enforced for the union of all $G+1$ lists.

In case~\ref{it:selectedV} of Section~\ref{s:external}, take $H$ satisfying Proposition~\ref{p:selection}\ref{it:sized}--\ref{it:present}. Because $H$ contains fewer than $G$ distinguished edges ($g(H)<G$), by the pigeonhole principle there exists a consecutive pair $\nu>\nu'$ in the $G+1$ gaps such that no edge of $H$ has $q_e^0\in(N^{-1/3+\nu'},N^{-1/3+\nu}]$. Contract all edges of $H$ with $q_e^0\le N^{-1/3+\nu'}$—called \emph{paired edges}—into two-vertex blocks called \emph{pairs}, and apply Proposition~\ref{p:reduce} using the intervening list $(b_j,a_j,k_j)$ and its rooting convention. In each component, finish leaf pruning completely before the next removal, breaking leaf ties deterministically and applying rules~\ref{it:unweak},~\ref{it:unord},~\ref{it:unsync} in decreasing priority. Whenever an extra prescribed removal inside $A$ is invoked, require additionally
\begin{equation}\label{eq:prescribedD}
 D_e^*\le N^{-a/2}.
\end{equation}

\paragraph{Measurements, anchors, and binary charts.}
Assign to each edge $e\in E(H)$ a time $t_e\in[-\bar T,s]$ in the support of $\omega_e$, and set its positive-prefix anchor time $\pi_e:=(t_e)_+=\max(t_e,0)$. On every forest edge joining two distinct blocks, measure the relative phase $(y_e(t_e),v_e(t_e))$ at $t_e$ (since negative times add only a unit-Jacobian linear shear, equality of measurements and Jacobians depend only on $\pi_e$). Orient each forest component away from its root; each entering forest edge sets the child block's \emph{anchor time} $\pi_e$. Root anchor times are arbitrary fixed times in $[0,s]$, with the sole exception that when rule~\ref{it:unord} freezes a two-block component sharing a common edge $e$, the root block also uses $\pi_e$ as its anchor.

At each block's anchor time, measure one designated member's absolute phase if the block is a root, and measure the relative phase between the two members if the block is a pair. This defines exactly $6\#V$ scalar coordinates (see Figure~\ref{fig:pins_jacobian}(a)), with all discrete choices and measurement times fixed before comparing histories. Setting all $6\#V$ linear measurement increments to zero sets every root block to zero at its anchor and copies the parent member's phase to both child members at the child's anchor. Notice that every binary $b\in\tinyset$ touching $V$ is a paired edge (as $S\bk\ll N^{-1/3+\nu'}$); we include its chart from Lemma~\ref{l:binarytube} among the discrete choices (fewer than $G$ edges), while exterior binaries already have fixed charts from the fixed initial data on $V^c$.

\paragraph{Admissible times.}
Fix an exponent $0<d_2<\nu_{G+2}/10^5$. A time assignment $\{t_e\}_{e\in E(H)}$ is called \emph{admissible} if:
\begin{enumerate}[label=\textup{(\roman*)}]
\item\label{it:pathvar}
Along every simple path in $H$, the sum of $|\pi_{e_r}-\pi_{e_{r+1}}|$ over consecutive path edges is at most $C_{10}T$ (where $C_{10}$ may depend on $B$ but is fixed before $A_0$; take $C_9\ge C_{10}+4$ in Proposition~\ref{p:diag}).
\item\label{it:centretime}
On every isolated edge with $w_e\ge N^{-1/10}$, $|t_e-\tau_e|\le N^{d_2}h_e$; if moreover $w_e>N^{7/10}$ or $\theta_e\ge N^{-\chi}$, then $|t_e-\tau_e|\le\bk^{C_{11}}h_e$ for a fixed sufficiently large $C_{11}$.
\item\label{it:recenttime}
On every nonisolated edge of type~\ref{it:recent} in Proposition~\ref{p:local}\ref{it:large} with $D_e^*>N^{-a/2}$, $t_e$ lies in a minimizing window of radius $\Delta_0$ as in Lemma~\ref{l:span}.
\end{enumerate}
Additionally, for every chord handled by rule~\ref{it:unsync} of Proposition~\ref{p:reduce}, we require every nonisolated edge of type~\ref{it:weakD} along its forest path to be measured in $I_e^0$. No causality ordering among the times $\{t_e\}$ is imposed.

\begin{lemma}\label{l:goodtimes}
In Proposition~\ref{p:selection}, we may drop the factor $e^{-S(H)}$ in the retained sum and restrict to admissible times, at a cost of at most $C^k$ on graphs with $k$ edges, in the following precise sense. Sum over unstamped graphs $H$ that satisfy Proposition~\ref{p:selection}\ref{it:sized}--\ref{it:present} for some witnessing stamps. For each such graph, choose its reduction as above, independently of the times being integrated. Integrate against $\prod_e\dd\omega_e$ over admissible times, multiplying by $b(H)$ and by the additional factor of Section~\ref{s:dominant} if used. With the extra factor $C^k$, the resulting sum is at least $\mathcal Z/2$.

Moreover, we may simultaneously require
\begin{equation}\label{eq:pointscale}
 \widehat r_e(t_e)\widehat q_e(t_e)
       \le N^{-1/2+d_2}w_e^{-1/2}
\end{equation}
on every edge, and restrict the times on a bounded number of edges to prescribed measurable sets---one per edge, chosen for the given graph and history independently of all time draws---each having probability at least $1/20$ under $\omega_e/w_e$. On a path subject to the additional convention above, any such prescribed set must be contained in $I_e^0$ for the edges governed by that convention. On any prescribed isolated edge of weight at least $N^{-1/10}$ require the stronger bound in \ref{it:centretime}, with $C_{11}$ sufficiently large. The bound on the number of prescribed edges is fixed before $B,c,A_0,N$, and the constant $C$ in $C^k$ can be taken to be absolute. Finally, in all of these assertions we may also require that, with respect to the stamps of the \emph{new} time list, the graph satisfies
\begin{equation}\label{eq:retainu}
 u(H)\le U_*,
\end{equation}
where $U_*$ is fixed independently of $N$. Note that \eqref{eq:retainu} does not require the extension bounds to hold for the new stamp list. Those bounds continue to use the original witnessing stamps.
We may also require $|v_e(t_e)|\le C_{\rm sp}$ for every edge of weight $\le N^{7/10}$, for a fixed sufficiently large $C_{\rm sp}$. In the single-seed case for a passage $h$ with $\theta_h\ge1$ and $w_h\ge N^{1/3}/L^2$, keeping $w_h$ in the product we may replace its normalized time law by the following finite measure of mass at least one,
\begin{equation}\label{eq:newtime}
 \frac{Q_p}{c_1 p}\ind_{\mathcal J_h}(t)\dd t,\qquad
 Q_p=(Np)^{-1/2},
\end{equation}
where $\mathcal J_h$ is the last traverse from $2p$ to $p$ before a minimum, and $c_1>0$ is sufficiently small. In this replacement no other set is prescribed on $h$.
\end{lemma}

\begin{proof}
\emph{Step 1: Bounding the exceptional-time sets.}
First check the speed exclusion $\{|v_e(t)|>C_{\rm sp}\}$ on an edge $e$ with $w_e\le N^{7/10}$ (negative-time velocities are bounded by compact initial support). By~\eqref{eq:spike}, $|v_e(t)|>C_{\rm sp}$ can occur only during an $O(1/N)$ spike window of a different incident deep passage $f\sim e$ with $\theta_f\ge 1$ and $Q_f\ge N^{-c_f}$ (the edge $e$ itself cannot have both $\theta_e\ge 1$ and $Q_e\ge N^{-c_f}$, since~\eqref{eq:boosted} would force $w_e\gtrsim N^{1-2c_f}/L\gg N^{7/10}$). By Proposition~\ref{p:local}\ref{it:angle}, at most two such incident passages can meet $e$, so the union of their spike windows has Lebesgue measure $O(N^{-1})$, and~\eqref{eq:Ptestloc} gives $w_e\le N^{\lambda_*}$ (which is outside $\tinyset$ and has $a_e^+=O(1)$). Using $\sup r_e^{-1}\lesssim \sqrt{A_0 N L w_e}$ from~\eqref{eq:trace}, $q_e\ge cS$,~\eqref{eq:bweight}, and~\eqref{eq:enhbound} yields
\begin{align}
 \frac{\omega_e\{|v_e|>C_{\rm sp}\}}{w_e}
 &\pk \frac{1}{w_e A_0 L}\cdot N^{-1}\left(\frac{\ell^{-1}}{N}\sup r_e^{-2} + \frac{L^2}{N S}\sup r_e^{-3}\right)\notag\\
 &\pk N^{-1}\big(L + N^{1/3}\sup r_e^{-1}\big)
 \pk N^{-1/6+\lambda_*}\,.\label{eq:spikemass}
\end{align}
Next,~\eqref{eq:outreach} bounds the failure of~\eqref{eq:pointscale} by $\pk (N\cdot N^{-1+2d_2}w_e^{-1})^{-1}=N^{-2d_2}w_e$;~\eqref{eq:ptail} with $M_1=N^{d_2}$ and $pQ_e\pk N^{-9/20}$ (for $w_e\ge N^{-1/10}$) bounds the failure of the $N^{d_2}h_e$ bound in~\ref{it:centretime} by $\pk (N^{-2d_2}+N^{-9/20})w_e$; and Lemma~\ref{l:span} bounds the failure of~\ref{it:recenttime} by $N^{-1/1000}\ll N^{-d_2}w_e$ (since $w_e\ge D_e^*/(A_0L)>N^{-a/2}/(A_0L)$). Choosing $\kappa\ll d_2$, all four exclusions together have $\omega_e$-mass at most $N^{-d_2}w_e$, so Proposition~\ref{p:selection} applies with $d_1=d_2$ and retains at least $\mathcal Z/2$.

For the single-seed replacement~\eqref{eq:newtime}, the traverse estimate preceding~\eqref{eq:boosted} ensures $|\mathcal J_h|\ge c_1 p/Q_p$ for $c_1>0$ small, so the measure~\eqref{eq:newtime} has total mass at least $1$. Every $t\in\mathcal J_h$ obeys $|t-\tau_h|\lesssim p/Q_p\le h_h$ (hence~\ref{it:centretime}) and $r_h(t)q_h(t)\lesssim p Q_p=p^{1/2}N^{-1/2}$. Meanwhile $w_h^{-1/2}\ak N^{1/2}p Q_h=N^{1/2}p^{1/2}(p Q_h^2)^{1/2}\ge N^{1/2}p^{1/2}(N\theta_h)^{-1/2}=p^{1/2}\theta_h^{-1/2}$, so $r_h(t)q_h(t)w_h^{1/2}\pk \theta_h^{1/2}N^{-1/2}\le N^{-1/2+d_f/2}\ll N^{-1/2+d_2}$, verifying~\eqref{eq:pointscale}. And if $w_h\le N^{7/10}$, then $Q_h<N^{-c_f}$ by~\eqref{eq:boosted}, so $|v_h|\le C N^{d_f/2-c_f}=o(1)\le C_{\rm sp}$ automatically.

\medskip
\noindent\emph{Step 2: Redrawing selected coordinates and preserving~\eqref{eq:retainu}--\ref{it:pathvar}.}
Drop the factor $e^{-S(H)}\le 1$ from the retained sum of Proposition~\ref{p:selection}. For each unstamped graph $H$, the assigned time tuple $(t_e)_{e\in E(H)}$ determines the witnessing stamp list almost everywhere, giving a restricted product integral over $\prod_e\dd\omega_e(t_e)$. Partition $E(H)$ into the unchanged edges and the \emph{replaced} edges (prescribed edges, edges requiring the stronger $\bk^{C_{11}}h_e$ centre condition, edges needing $I_e^0$ on a synchronized path, or the single edge $h$ under~\eqref{eq:newtime}). Project the retained set onto the unchanged edges, and over each projected tuple replace the discarded coordinates by independent draws satisfying their respective exclusions and stronger/prescribed/interquartile restrictions (or~\eqref{eq:newtime}). By compatibility of the prescribed sets ($\omega_e$-probability $\ge 1/20$), interquartile probability $1/2$, and~\eqref{eq:ptail} with $C_{11}$ large, every replaced coordinate has normalized probability at least $1/40$, while the original fibre had normalized probability at most $1$; hence the replacement loses at most $40^k$ per $k$-edge graph, and the original witnessing stamps still exist for every lift.

Finally, we verify~\eqref{eq:retainu} and~\ref{it:pathvar} for the \emph{new} stamps determined by the redrawn times:
\begin{itemize}
 \item The prescribed edges, the optional replacement~\eqref{eq:newtime}, paired edges ($<G$), and edges on the at most $G$ synchronized cycles (each of length $\le k_{\max}$) comprise $O(1)$ edges whose stamps may change arbitrarily, altering $u(H)$ by at most $O(1)$.
 \item Every other replaced edge $e$ is an unpaired isolated edge obeying either $\theta_e\ge N^{-\chi}$ (where $Q_e\ge N^{-1/3+\nu}$ gives $h_e\le N^{-3\nu+\chi}\le N^{-2\nu}$ by~\eqref{eq:angularwindow}) or $w_e>N^{7/10}$ (where $w_e\ak (Np^2Q_e^2)^{-1}$ and $\theta_e=(NpQ_e^2)^{-1}\le N^{d_f}$ give $pQ_e\pk N^{-17/20}$ and $Q_e^{-1}=\sqrt{\theta_e N p}\pk N^{d_f/2}\cdot N^{1/2}\cdot(pQ_e)^{1/2}\cdot Q_e^{-1/2}$, i.e., $Q_e^{-1}\pk N^{3/20}$ and $h_e=p/Q_e\pk N^{-11/20}\le N^{-2\nu}$). Thus both the original and redrawn times lie within $N^{d_2}h_e\le N^{d_2-2\nu}\ll \ell=T/m$ of $\tau_e$, so each such edge shifts by at most $1$ stamp block!
\end{itemize}
By~\eqref{eq:complex}, shifting stamps by at most $1$ changes $u(H)$ by at most $2k(H)/m\le 200c$, so
\[
 u_{\rm new}(H)\le u_{\rm old}(H)+O(1)+\frac{2k(H)}{m}\le 100B+O(1)+200c \le U_*
\]
for a fixed $U_*$ independent of $N$. The path-variation bound in Section~\ref{s:pressure} then yields~\ref{it:pathvar} with $C_{10}$ fixed before $A_0$, and Lemma~\ref{l:join} passes~\eqref{eq:retainu} to any subtree.
\end{proof}

\subsection{Moment bounds at the measurements}\label{s:pinmoments}

In case~\ref{it:selectedV}, compare two controlled prefixes sharing the same graph $H$, distinguished edges $E(H)\cap\mathcal F$, gap $(\nu,\nu')$, paired edges, reduction rules/order, roots, admissible times, anchors, binary subset $E(H)\cap\tinyset$, and common binary charts. Require also that the matching of high-deflection nonpaired forest edges
\begin{equation*}
 \mathcal M=\{e\text{ in the nonpaired forest}:\ e\text{ is isolated and }\theta_e\ge N^{-\chi}\}
\end{equation*}
agrees in both copies (it is a matching by Proposition~\ref{p:local}\ref{it:angle}). For each $e\in\mathcal M$, define its local window
\begin{equation*}
 U_e=\{t\in[0,s_*]: |t-\pi_e|\le H_\nu/8\}.
\end{equation*}
All integrals of $k_e$ below are over the common prefix $[0,s_*]$ unless restricted further.

\begin{lemma}\label{l:pinmoments}
For all sufficiently large $N$, the following bounds hold.
\begin{enumerate}[label=\textup{(\alph*)}]
\item\label{it:pinsmall}
For every nonpaired forest edge $e\notin\mathcal M$,
\begin{equation*}
 \int |t-\pi_e| k_e(t)\dd t\le N^{-\chi/2}.
\end{equation*}
For every edge $e\in\mathcal M$,
\begin{equation}\label{eq:matchpin}
 \int |t-\pi_e| k_e(t)\dd t\le \bk^C,\qquad
 \int_{[0,s_*]\setminus U_e}|t-\pi_e| k_e(t)\dd t\le N^{-\nu},
 \qquad
 \sum_{f\sim e}\int_{U_e} k_f\le C N^{-10\chi}.
\end{equation}
\item\label{it:pinremoved}
For an edge $e$ removed by Proposition~\ref{p:reduce}\ref{it:unweak} or \ref{it:unord} at stage $j$, the total integral of $k_e$ is at most $C L N^{-a_j}$ or $C L N^{b_j}$, respectively. Moreover, in the case of rule \ref{it:unord} of Proposition~\ref{p:reduce}, we have $m_e\le N^{-\sigma_0}$. For the extra prescribed removal, the total integral of $k_e$ is at most $C N^{-a/2}$.
\item\label{it:pinsync}
For a chord $e$ removed by Proposition~\ref{p:reduce}\ref{it:unsync} at stage $j$, the forest path $P_e$ contains no paired edge. Moreover,
\begin{equation}\label{eq:syncmoment}
 \int\sum_{f\in P_e}|t-\pi_f| k_e(t)\dd t\le N^{-3a_j/2}.
\end{equation}
\end{enumerate}
\end{lemma}

\begin{proof}
By AM--GM, $k_e(t)\dd t\le C(\dd D_e+\dd\widetilde D_e)$, so it suffices to prove each bound for $\dd D_e$ in a single history (applying the same argument to $\dd\widetilde D_e$).

\medskip
\noindent\emph{Part~\ref{it:pinsmall}:}
We establish the one-history moment bound for $\dd D_e$ both around $\pi_e=(t_e)_+$ and around the projected median $\bar m_e:=(m_e^{\rm med})_+$ of $\omega_e/w_e$ (the latter will be used in part~\ref{it:pinsync}). Note that $|\pi_e-\tau_e|\le |t_e-\tau_e|$ since $\tau_e\ge 0$.
\begin{itemize}
 \item \emph{Small weights ($w_e<N^{-1/10}$):} $\int|t-\pi_e|\dd D_e\le T D_e^*\le T A_0 L w_e\le L N^{-1/10}\ll N^{-\chi/2}$.
 \item \emph{Type~\ref{it:weakD} ($D_e^*\le N^{-a/2}$):} $\int|t-\pi_e|\dd D_e\le T N^{-a/2}\ll N^{-\chi/2}$.
 \item \emph{Type~\ref{it:recent} ($w_e\le N^{4\sigma}$, $R_e\le N^{-1/1000}$):} by~\ref{it:recenttime} and Lemma~\ref{l:span}, both $\pi_e$ and $\bar m_e$ lie inside a projected minimizing window $W_0$ of radius $\Delta_0=N^{-3/100}$. Splitting at $W_0$ gives
 \[
  \int|t-\pi_e|\dd D_e\le 2\Delta_0 D_e^* + T A_0 L R_e
  \lesssim L\big(\Delta_0 N^{4\sigma}+N^{-1/1000}\big)\ll N^{-\chi/2}.
 \]
 \item \emph{Isolated passage with $w_e\ge N^{-1/10}$:} by~\eqref{eq:pmoment} and $h_e D_e^*\ak h_e Q_e A_e=\theta_e$ from~\eqref{eq:isolatedscales},
 \[
  \int|t-\pi_e|\dd D_e
  \le \int|t-\tau_e|\dd D_e + |\pi_e-\tau_e|D_e^*
  \lesssim \theta_e + \frac{|\pi_e-\tau_e|}{h_e}\cdot h_e D_e^*
  \pk \big(1+|\pi_e-\tau_e|/h_e\big)\theta_e.
 \]
 Off $\mathcal M$, $\theta_e<N^{-\chi}$ and~\ref{it:centretime} (or~\eqref{eq:centralspan} for $\bar m_e$) give $|\pi_e-\tau_e|/h_e\le N^{d_2}$, costing $\pk N^{d_2-\chi}\le N^{-\chi/2}$ (since $d_2\ll\chi$).
\end{itemize}
For $e\in\mathcal M$, the stronger bound in~\ref{it:centretime} gives $|\pi_e-\tau_e|\le\bk^{C_{11}}h_e$, while $\theta_e\le N^{d_f}\le\bk$, proving the first bound in~\eqref{eq:matchpin}. Furthermore, because $e$ is unpaired, the empty gap $(\nu',\nu)$ forces $Q_e\ge N^{-1/3+\nu}$, so Proposition~\ref{p:local}\ref{it:angle} gives $h_e\le N^{-3\nu+\chi}\ll H_\nu$ and places $U_e=\{|t-\pi_e|\le H_\nu/8\}$ strictly inside $\{|t-\tau_e|\le H_\nu/4\}$; hence~\eqref{eq:angularwindow} yields the third bound in~\eqref{eq:matchpin}. Outside $U_e$, $|t-\tau_e|\gtrsim H_\nu$, so the linear radial bound $r(t)\gtrsim Q_e|t-\tau_e|$ of~\eqref{eq:radlaw} gives
\[
 \int_{[0,s_*]\setminus U_e}|t-\pi_e|\dd D_e
 \lesssim \int_{|t-\tau_e|\gtrsim H_\nu}\frac{|t-\tau_e|}{N Q_e^3 |t-\tau_e|^3}\dd t
 \lesssim \frac{1}{N Q_e^3 H_\nu}
 = \frac{\theta_e h_e}{H_\nu}
 \le N^{d_f-3\nu+\chi+\nu} \le N^{-\nu},
\]
proving~\eqref{eq:matchpin}.

\medskip
\noindent\emph{Part~\ref{it:pinremoved}:}
Using $\int k_e\le C(D_e^*+\widetilde D_e^*)\le CA_0 L(w_e+\tilde w_e)$ directly gives $CLN^{-a_j}$ for~\ref{it:unweak}, $CLN^{b_j}$ for~\ref{it:unord}, and $CN^{-a/2}$ from~\eqref{eq:prescribedD} for the prescribed removal. Moreover, for~\ref{it:unord}, $w_e,\tilde w_e\le N^{b_j}\ll N^{1/3-4\chi_1}$ excludes the nonregular matching of Section~\ref{s:words} (since $b_j<\chi/10^4<\sigma_0/2000$), giving $m_e\le N^{-\sigma_0}$.

\medskip
\noindent\emph{Part~\ref{it:pinsync}:}
Put $\Delta:=\Delta(C_e)$. Because rule~\ref{it:unweak} did not fire before~\ref{it:unsync}, we have $w_e>N^{-a_j}$, so~\eqref{eq:syncchord} gives $\Delta\le w_e^{-1}N^{-2a_j}<N^{-a_j}$. If the forest path $P_e$ contained a paired edge $f$ ($q_f^0\le N^{-1/3+\nu'}$), then~\eqref{eq:fusescale} and~\eqref{eq:centralspan} would give $\Delta\ge \diam I_f^0\ge \bk^{-C}h_f\ge \bk^{-C'}N^{-3\nu'}$, contradicting $\Delta<N^{-a_j}$ by~\eqref{eq:coordpowers} ($100(G+1)\nu'<a_{J_*}/1000$). Next, $e$ cannot be an isolated edge with $\theta_e\ge N^{-\chi}$: otherwise $w_e>N^{1/3-4\chi}$, and since $P_e$ has every edge weight $w_f\ge w_e$ (Proposition~\ref{p:reduce}\ref{it:unsync}), the neighbour of $e$ on $P_e$ would violate $w_f\le N^{\lambda_*}$ in Proposition~\ref{p:local}\ref{it:angle}.

Hence $e$ obeys the small median moment $\int|t-\bar m_e|\dd D_e\le N^{-\chi/2}\ll N^{-3a_j/2}$ from part~\ref{it:pinsmall}. For each $f\in P_e$ (at most $k_j=O(1)$ edges), $|\bar m_e-\bar m_f|\le \Delta$, and we bound $|\pi_f-\bar m_f|$:
\begin{itemize}
 \item if $f$ is isolated with $w_f\ge N^{-1/10}$,~\ref{it:centretime} and~\eqref{eq:centralspan} give $|\pi_f-\bar m_f|\pk N^{d_2}h_f\pk N^{d_2}\Delta$;
 \item if $f$ is nonisolated of type~\ref{it:weakD}, our admissibility convention places $t_f\in I_f^0$, so $|\pi_f-\bar m_f|\le \Delta$;
 \item if $f$ is nonisolated of type~\ref{it:recent} with $D_f^*>N^{-a/2}$, then $w_e\le w_f\le N^{4\sigma}$ and both $\pi_f,\bar m_f$ lie in the $\Delta_0$-window of~\ref{it:recenttime}, giving $|\pi_f-\bar m_f|\le 2\Delta_0$.
\end{itemize}
Thus shifting the centre from $\bar m_e$ to $\pi_f$ costs at most
\[
 |\pi_f-\bar m_e|D_e^*
 \le \bk^C L^C\big(N^{d_2}w_e\Delta + N^{4\sigma}\Delta_0\big)
 \le \bk^C L^C\big(N^{d_2-2a_j}+N^{4\sigma-3/100}\big)
 \ll N^{-3a_j/2},
\]
by~\eqref{eq:syncchord} and~\eqref{eq:coordpowers} ($d_2\ll a_{J_*}\le a_j$). Summing over $f\in P_e$ proves~\eqref{eq:syncmoment}.
\end{proof}

\subsection{The Jacobian of the measurements}\label{s:jacobian}

In case~\ref{it:selectedV}, keep the hypotheses of Sections~\ref{s:words}--\ref{s:pinmoments} and exclude initial coincidences. For each fixed list of measurement times, work on the open set of initial phases where the regular Newtonian flow exists past the largest measurement time; smooth dependence on initial data follows directly from the ODEs on the open collision-free domain, without assuming global existence.

\begin{figure}[htbp]
\centering
\begin{tikzpicture}[>=Stealth, font=\footnotesize]
% Panel (a): Coordinates, paired blocks, and restored bridges
\begin{scope}[xshift=0cm]
  \node[font=\footnotesize\bfseries] at (-0.15,2.70) {(a) Forest coordinates and restored bridges};
  % Component 1: root + child paired block + child singleton
  \coordinate (r1) at (-2.15,1.25);
  \coordinate (p1a) at (-0.65,1.45);
  \coordinate (p1b) at (-0.65,0.85);
  \coordinate (c1) at (0.85,1.15);
  % Component 2: root + child
  \coordinate (r2) at (-1.55,-0.55);
  \coordinate (c2) at (0.55,-0.55);

  % Paired block ellipse
  \draw[draw=figblue!80!black, fill=figblue!8, line width=0.8pt] (-0.65,1.15) ellipse (0.42cm and 0.62cm);
  \draw[figblue, double, double distance=1.2pt, line width=0.8pt] (p1a)--(p1b);

  % Forest directed edges
  \draw[->, line width=1.0pt, black!85] (r1) -- node[above=2pt, font=\scriptsize] {$\pi_{e_1}$} (p1a);
  \draw[->, line width=1.0pt, black!85] (p1b) -- node[below=2pt, font=\scriptsize] {$\pi_{e_2}$} (c1);
  \draw[->, line width=1.0pt, black!85] (r2) -- node[below=2pt, font=\scriptsize] {$\pi_{e_3}$} (c2);

  % Restored bridge (red dashed)
  \draw[figred, dashed, line width=1.25pt] (c1) -- node[right=2pt, font=\scriptsize, align=left] {restored bridge\\(scale $P_0$)} (c2);

  % Root squares and vertices
  \fill[figteal] ($(r1)+(-0.11,-0.11)$) rectangle ($(r1)+(0.11,0.11)$);
  \fill[figteal] ($(r2)+(-0.11,-0.11)$) rectangle ($(r2)+(0.11,0.11)$);
  \foreach \p in {p1a,p1b,c1,c2}{\fill[black] (\p) circle (2.1pt);}

  \node[figteal, font=\scriptsize, left=3pt] at (r1) {root $z_1$};
  \node[figteal, font=\scriptsize, left=3pt] at (r2) {root $z_2$};
  \node[figblue, font=\scriptsize, above=2pt] at (-0.65,1.76) {paired block};
  \node[font=\scriptsize, align=center, text=black!80] at (-0.25,-1.58) {Each entering edge sets child anchor $\pi_e=(t_e)_+$;\\restoring bridges replaces root $z_2$ by a $P_0$-cube};
\end{scope}

% Panel (b): Jacobian homotopy and trace-diagonal cancellation
\begin{scope}[xshift=7.05cm]
  \node[font=\footnotesize\bfseries] at (0.05,2.70) {(b) Staged homotopy for $|\det D|\ge 1/2$};
  \node[draw=figblue!80!black, fill=figblue!5, rounded corners=2pt, text width=2.15cm, align=center, inner sep=2.2pt, font=\scriptsize] (dref) at (-2.22,1.65) {\textbf{$D_{\rm ref}$}\\$|\det|{=}1$\\{\fontsize{6}{7}\selectfont$\|\cG_{\rm ref}\|{\le}N^{a_{J_*}/10^3}$}};
  \node[draw=figteal!85!black, fill=figteal!5, rounded corners=2pt, text width=1.95cm, align=center, inner sep=2.2pt, font=\scriptsize] (dold) at (0.14,1.65) {\textbf{Omitted edges}\\reverse order\\{\fontsize{6}{7}\selectfont$\|\cG_{\rm old}\|{\le}N^{\chi/10^3}$}};
  \node[draw=figred!85!black, fill=figred!5, rounded corners=2pt, text width=1.68cm, align=center, inner sep=2.2pt, font=\scriptsize] (dfull) at (2.28,1.65) {\textbf{Full $D$}\\feedback $+$ $\mathcal M$\\$|\det D|{\ge}1/2$};
  \draw[->, line width=0.9pt] (dref) -- (dold);
  \draw[->, line width=0.9pt] (dold) -- (dfull);

  % Trace formula box (compact single node well below top boxes)
  \node[draw=figgray!85!black, fill=figgray!4, rounded corners=2pt, text width=6.05cm, align=center, inner sep=3.5pt, font=\scriptsize] at (0.05,-0.32)
    {$\frac{\dd}{\dd r}\log|\det D_r|=-\int_0^{s_*}\operatorname{tr}\big(\cB(t)Z_r(t,t)\big)\dd t$\\[3pt]
     Forcing bound $P{+}\eta Y$ vs.\ trace bound $\eta Y$: large term $P$\\
     vanishes on diagonal $u=t$ (zero instantaneous position jump)};
  \node[font=\scriptsize, align=center, text=black!80] at (0.05,-1.80) {Each stage shifts $\log|\det D_r|$\\by $O(A(1{+}P)\eta)=o(1)$};
\end{scope}
\end{tikzpicture}
\caption{Multi-time phase-space coordinates and Jacobian control (Section~\ref{sec:pins}). (a) Paired edges are contracted into blocks with fixed binary charts, each forest edge prescribes a relative measurement at anchor $\pi_e=(t_e)_+$, and Proposition~\ref{p:restore} replaces surplus roots by $P_0$-scale bridge pins. (b) Proposition~\ref{p:coordinates} deforms $D_{\rm ref}$ to the full measurement matrix $D$ in stages, splitting each perturbation into a diagonal-vanishing term $P$ and a rowwise envelope $\eta Y$ so that $H_1=2A(1+P)\eta=o(1)$ prevents $|\det D_r|$ from approaching zero.}
\label{fig:pins_jacobian}
\end{figure}
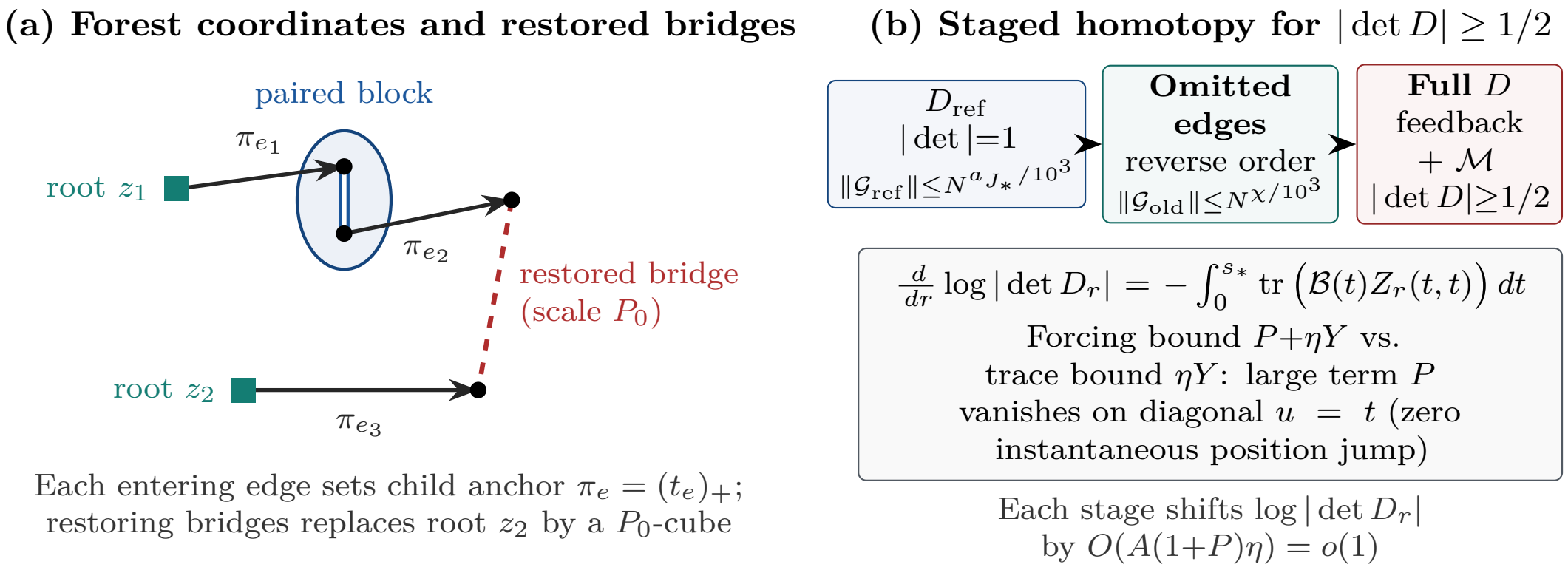

\begin{proposition}\label{p:coordinates}
Let us fix the initial phases on $V^c$, the underlying graph $H$, the
discrete choices of Section~\ref{s:pinmoments} (including the set
$\mathcal M$), as well as all measurement times and orientations. Then, on
the set of initial phases of $V$ admitting a prefix and witnesses as in
those sections, the map to the coordinates of Section~\ref{s:pins} is
one-to-one, with absolute Jacobian at least $1/2$ for all sufficiently
large $N$. Here, the map is understood as the restriction of the ordinary
smooth map given by taking these measurements at those fixed times. In
particular, derivatives are computed without differentiating an endpoint of
a prefix.
\end{proposition}

\begin{proof}
We establish a uniform lower determinant bound $|\det D|\ge 1/2$ simultaneously for the linear secant map between any two admitting histories (yielding injectivity, since zero measurements force zero initial differences) and for the true differential (identical histories), in five steps (see Figure~\ref{fig:pins_jacobian}(b)).

\medskip
\noindent\emph{Step 1: Linear reduction and unit-determinant reference map.}
On the common prefix $[0,s_*]$, differences of two admitting histories (or derivatives for identical copies) solve
\begin{equation}\label{eq:fullvar}
 z_i''=\sum_{j\ne i}A_{ij}(t)(z_i-z_j),
 \qquad z_j(0)=z_j'(0)=0\quad(j\in V^c),
 \qquad \|A_{ij}\|\le k_{ij},
\end{equation}
with $A_{ij}=-\mathcal A$ from~\eqref{eq:secantmatrix}. Both $\mathcal F$ and $\tinyset$ agree between the two copies (distinguished edges meeting $V$ lie in $H$ with fixed membership, while edges inside $V^c$ share identical initial data). Stripping the unit-Jacobian negative-time shears places every measurement on $[0,s_*]$. At $s_*=0$, lower-triangularity in root-to-leaf order gives $|\det D|=1$, so assume $s_*>0$.

Keep the exact exterior equations on $V^c$ unchanged throughout. As the unperturbed \emph{reference} system on $V$, retain only the singleton diagonal transfers~\eqref{eq:diagonal} on singleton blocks and the joint transfers (diagonal exterior plus mutual force) on paired blocks, with zero feedback from $V^c$ and zero interaction between distinct blocks of $V$. Transferring each block from time $0$ to its anchor has determinant $1$ (zero trace); subtracting the already-determined parent phase and taking within-pair differences are unit-diagonal triangular maps in root order. Hence the reference measurement matrix satisfies $|\det D_{\rm ref}|=1$.

\medskip
\noindent\emph{Step 2: Zero-measurement response of the reference system.}
For any invertible linear measurement map $D$, let $\cG(u)$ denote the matrix of phase histories on $V$ resulting from applying a unit velocity impulse on $V$ at time $u\in(0,s_*)$ (off the measurement times) and adjusting the initial phases on $V$ so that all $6\#V$ measurements remain identically zero. Define $\|\cG\|$ as the supremum entry norm of $\cG(u)$ on $V$ over all input times $u$, observation times $t$ (including one-sided limits at $u$), and coordinate indices; by superposition, $\|\cG\|$ bounds the phase response on $V$ to any integrable forcing of total scalar $\ell^1$ norm $1$. We claim
\begin{equation}\label{eq:Gzero}
 \|\cG_{\rm ref}\|\le N^{100(G+1)(\epsilon+\nu')}\,.
\end{equation}
Indeed, under the reference system, an impulse applied to a block $B_0$ affects only $B_0$ and its forest descendants in $V$: $B_0$ vanishes at its anchor, picks up the unit impulse upon crossing $u$ (with a minus sign moving backward), and each descendant block copies its parent's phase at its entering anchor and propagates under its own transfer. Any path from $B_0$ to a descendant lifts to a simple path in $H$ whose sequence of block anchor times is a subsequence of the path's edge times; because skipping times does not increase total variation,~\ref{it:pathvar} bounds the total elapsed transfer length by $(C_{10}+4)T\le C_9 T$. Because the path meets fewer than $G$ paired blocks, it decomposes into at most $G$ paired transfers (each $\le N^{6\epsilon+3\nu'}$) interleaved with at most $G+1$ singleton runs (each $\le N^{6\epsilon}$) by Proposition~\ref{p:diag}. Multiplying these at most $2G+1$ bounds together with bounded duplication/projection factors yields~\eqref{eq:Gzero}.

\medskip
\noindent\emph{Step 3: General homotopy perturbation criterion.}
To deform the reference system to~\eqref{eq:fullvar}, insert groups of linear acceleration terms $r\cB(t)z(t)$ ($0\le r\le 1$) on $V$ in stages, where $z$ lists all positions on $V\cup V^c$ and the full set of terms to insert at $i\in V$ is
\begin{equation}\label{eq:pertterms}
 A_{ij}(z_i-z_j)\quad(j\in V,\ ij\text{ not paired}),\qquad
 -\sum_{j\in V^c} A_{ij} z_j\,.
\end{equation}
Along a stage, write $D_r$ for the measurement matrix, $\cG_r$ for the zero-measurement response (when $D_r$ is invertible), and $Z_r(t,u)$ for the position rows of $\cG_r(u)$ across all labels $V\cup V^c$ at time $t$. Let $F_r(t)$ map initial phases on $V$ to all positions at $t$, and let $J_r(t)$ map velocity impulses on $V$ at $t$ to measurements from zero initial data. Differentiating $D_r$ by variation of constants gives $D_r'=\int_0^{s_*}J_r(t)\cB(t)F_r(t)\dd t$. On the other hand, because a velocity impulse at $t$ produces zero instantaneous position jump at $t$ itself, the position response $Z_r(t,t)$ equals purely the initial-phase adjustment $-D_r^{-1}J_r(t)$ propagated by $F_r(t)$, i.e., $Z_r(t,t)=-F_r(t)D_r^{-1}J_r(t)$ for a.e.\ $t$. By Jacobi's formula and cyclicity of trace,
\begin{equation}\label{eq:detformula}
 \frac{\dd}{\dd r}\log|\det D_r|
 = \operatorname{tr}\big(D_r^{-1}D_r'\big)
 = \int_0^{s_*}\operatorname{tr}\big(\cB(t)F_r(t)D_r^{-1}J_r(t)\big)\dd t
 = -\int_0^{s_*}\operatorname{tr}\big(\cB(t)Z_r(t,t)\big)\dd t\,.
\end{equation}
Set $A:=\|\cG_0\|$ and $Y:=\|\cG_r\|$. Treating $r\cB(t)z(t)$ on each column $z(\cdot)$ of $Z_r(\cdot,u)$ as an external forcing on the $r=0$ system (both responses having zero measurements) gives
\begin{equation}\label{eq:resformula}
 Y\le A\left(1+\sup_{u,\text{ column}}\int_0^{s_*}|\cB(t)z(t)|_1\dd t\right)\,.
\end{equation}
Suppose we exhibit nonnegative constants $P,\eta$ uniform in $r\in[0,1]$ such that
\[
 \sup_{u,\text{ column}}\int_0^{s_*}|\cB(t)z(t)|_1\dd t\le P+\eta Y,\qquad
 \int_0^{s_*}\big|\operatorname{tr}\big(\cB(t)Z_r(t,t)\big)\big|\dd t\le \eta Y,\qquad
 A(1+P)\eta=o(1).
\]
Then whenever $D_r$ is invertible,~\eqref{eq:resformula} gives $Y\le A(1+P)+A\eta Y$, hence $Y\le 2A(1+P)$ (since $A\eta=o(1)$), and~\eqref{eq:detformula} bounds $\big|\frac{\dd}{\dd r}\log|\det D_r|\big|\le H_1:=2A(1+P)\eta=o(1)$. Setting $f(r):=\det D_r$ (smooth in $r\in[0,1]$), wherever $f(r)\ne 0$ we have $\frac{\dd}{\dd r}(e^{H_1 r}f(r))^2\ge 0$ and $\frac{\dd}{\dd r}(e^{-H_1 r}f(r))^2\le 0$, and both derivatives vanish trivially at any zero of $f$; hence $(e^{H_1 r}f(r))^2$ is nondecreasing and $(e^{-H_1 r}f(r))^2$ is nonincreasing on $[0,1]$, yielding
\[
 e^{-H_1 r}|f(0)|\le |f(r)|\le e^{H_1 r}|f(0)|
 \qquad(0\le r\le 1).
\]
This rules out any zero of $f$ and multiplies $|\det D|$ by $1+o(1)$ while updating the response norm to at most $2A(1+P)$. Crucially, any rowwise bound independent of the input coordinate and time $u$ whose integral sums to $\eta Y$ satisfies both the forcing and trace bounds without dimension factors, while $P$ absorbs larger contributions that vanish identically on the trace diagonal $u=t$.

\medskip
\noindent\emph{Step 4: Inserting omitted edges in reverse removal order.}
Insert the edges omitted by Proposition~\ref{p:reduce} in reverse removal order (grouping each simultaneous MST chord batch of rule~\ref{it:unsync} into a single stage). By~\eqref{eq:Gzero} and~\eqref{eq:coordpowers}, $A=\|\cG_{\rm ref}\|\le N^{a_{J_*}/1000}$. Assume inductively that before stage $j$ we have $A\le N^{a_j/100}$: because edges are inserted in reverse order ($j$ decreasing from $J_*$ down to $1$) and $b_{j+1}<a_j/10^4$, achieving $Y\le N^{2b_{j+1}}$ at stage $j+1$ directly supplies $A\le N^{a_j/100}$ for stage $j$. We check all four omission types:
\begin{itemize}
 \item \emph{Rule~\ref{it:unweak} (stage $j$):} take $P=0$ and $\eta\lesssim L N^{-a_j}$ by Lemma~\ref{l:pinmoments}\ref{it:pinremoved}, giving $A\eta\ll 1$ and $Y\le 2A\le N^{2b_j}$.
 \item \emph{Rule~\ref{it:unsync} (stage $j$):} on each omitted chord $e$ with forest path $P_e$, every forest edge $f\in P_e$ is nonpaired (Lemma~\ref{l:pinmoments}\ref{it:pinsync}) and has zero relative position at $\pi_f$, so $|z_e(t)|\le \sum_{f\in P_e}|z_f(t)|\le CY\sum_{f\in P_e}|t-\pi_f|$. By~\eqref{eq:syncmoment}, taking $P=0$ and $\eta\lesssim N^{-3a_j/2}$ gives $A\eta\ll 1$ and $Y\le 2A\le N^{2b_j}$.
 \item \emph{Extra prescribed removal:} take $P=0$ and $\eta\lesssim N^{-a/2}$ by Lemma~\ref{l:pinmoments}\ref{it:pinremoved} (since $a\gg \chi_1\gg b_1$).
 \item \emph{Rule~\ref{it:unord} (stage $j$):} write $e=ij$, $z_e=z_i-z_j$, and $K_e:=\int k_e\lesssim L N^{b_j}$ (Lemma~\ref{l:pinmoments}\ref{it:pinremoved}). Consider the old response $z_e^{\rm old}(t)$ (at $r=0$ of this stage) to an impulse at either endpoint $i$ or $j$ at time $u$. By Proposition~\ref{p:reduce}\ref{it:unord}, the two end blocks of $e$ were stripped into leaves immediately after removing $e$ (or formed a frozen two-block component sharing one edge), so neither of their carried subtrees contains any endpoint of an edge removed \emph{later} (i.e., already inserted earlier in our reverse order!). Because exterior feedback is not yet inserted, the reference response inside these two subtrees annihilates every previously inserted term and therefore coincides with the old response; moreover, both end blocks have zero phase at their anchors (either from unaffected parents or from the frozen root anchor). Consequently, an impulse at $i$ or $j$ at time $u$ produces zero position at $u$ and velocity $\le CA$, giving
 \begin{equation}\label{eq:ordlarge}
  |z_e^{\rm old}(t)|\le C A |t-u|\,.
 \end{equation}
 For general inputs (possibly outside $\{i,j\}$), $|z_e^{\rm old}(t)|\le CA$ integrates against $k_e$ to $P:=CAK_e$, while on the trace diagonal ($u=t$, with input necessarily at $i$ or $j$ since $\cB$ acts only on $z_i-z_j$)~\eqref{eq:ordlarge} vanishes identically! Because the new forcing $rA_{ij}z_e$ acts solely at $i$ and $j$, applying~\eqref{eq:ordlarge} to the forcing integral gives the uniform rowwise bound
 \[
  |z_e(t)-z_e^{\rm old}(t)|
  \le CAY\int_0^{s_*}|t-v|k_e(v)\dd v.
 \]
 Splitting $|t-v|\le |t-\tau_e^*|+|v-\tau_e^*|$ at the minimizing centre of $m_e$ gives $\iint|t-v|k_e(t)k_e(v)\dd t\dd v\le 2K_e m_e$, allowing $\eta:=CA K_e m_e$. Since $m_e\le N^{-\sigma_0}$ (Lemma~\ref{l:pinmoments}\ref{it:pinremoved}) and $a_j<b_j<\sigma_0/2000$, we have $A(1+P)\eta\lesssim A^3 K_e^2 m_e\lesssim L^2 N^{3a_j/100+2b_j-\sigma_0}=o(1)$ and $2A(1+P)\lesssim L N^{a_j/100+b_j}\le N^{2b_j}$, closing the induction.
\end{itemize}
After all omitted edges are inserted (ending at stage $1$ with $b_1<\chi/10^4$), we arrive at
\begin{equation}\label{eq:respbefore}
 \|\cG_{\rm old}\|\le N^{2b_1}\le N^{\chi/1000}\,.
\end{equation}

\medskip
\noindent\emph{Step 5: Final simultaneous insertion of feedback, missing internal edges, and forest edges.}
Insert all remaining terms of~\eqref{eq:pertterms} in one final homotopy stage, setting $\rho_f:=N^{-\min(\alpha,\sigma_0)/2}\le N^{-\chi/10}$:
\begin{itemize}
 \item \emph{Exterior feedback $-\sum_{j\in V^c}A_{ij}z_j$:} on $V$, every position column has norm $\le CY$, so scaling the signal-independent majorant $X_j$ of Proposition~\ref{p:outside} by $CY$ gives a uniform rowwise integral bound $C\rho_f Y$ by~\eqref{eq:return}.
 \item \emph{Missing internal edges $e\subseteq V$ ($e\notin E(H)$):} by~\eqref{eq:boundarysum} ($j\in\{1,2\}$, with no binding cap since $N^{2\epsilon-\alpha}<N^\zeta$), their weights sum to $O(N^{2\epsilon-\alpha})$ in each copy, so~\eqref{eq:secant} and Cauchy--Schwarz yield rowwise integral bound $O(L N^{2\epsilon-\alpha}Y)$.
 \item \emph{Nonpaired forest edges $e\notin\mathcal M$:} zero relative position at $\pi_e$ gives $|z_e(t)|\le 2Y|t-\pi_e|$, so Lemma~\ref{l:pinmoments}\ref{it:pinsmall} yields total rowwise integral $C k(H)N^{-\chi/2}Y$.
 \item \emph{Matching edges $e=ij\in\mathcal M$:} here the entire relative phase $(z_e,z_e')$ vanishes at $\pi_e$. Put
 \begin{equation}\label{eq:freeimp}
  \iota_e(t,u)=\ind_{\{\text{input at }i\text{ or }j,\ \min(\pi_e,t)<u<\max(\pi_e,t)\}}.
 \end{equation}
 On the window $U_e=\{|t-\pi_e|\le H_\nu/8\}$, apply the two-centre first-moment inequality~\eqref{eq:twocentres} from $a=\pi_e$ to $t$ with $2k_e\dd t\le C(\dd D_e+\dd\widetilde D_e)$: the moments about $\tau_e,\tilde\tau_e$ are $O(1+\log^+\theta_e+\log^+\tilde\theta_e)$ by~\eqref{eq:pmoment} (exponentiating to $\bk^C$ since $\theta_e,\tilde\theta_e\le N^{d_f}\le\bk$), and the moments about $\pi_e$ are $\le \bk^C$ by~\eqref{eq:matchpin}. All other incident terms at $i,j$ on $U_e$ have primitives bounded by $C N^{-10\chi}Y$ (from the third bound of~\eqref{eq:matchpin}) plus $C\rho_f Y$ (from exterior feedback), while the input impulse enters precisely when $\iota_e(t,u)=1$ (taking the velocity limit from inside the segment when $u=t$, since a jump at the endpoint does not change position at $t$). Integrating the resulting velocity bound from $\pi_e$ to $t$ gives
 \begin{equation}\label{eq:freeresp}
  |z_e(t)|\le \bk^C |t-\pi_e|\big(\iota_e(t,u)+(N^{-10\chi}+\rho_f)Y\big)
        \qquad (t\in U_e)\,.
 \end{equation}
 Outside $U_e$, use $|z_e(t)|\le 2Y|t-\pi_e|$ and the tail bound in~\eqref{eq:matchpin} (costing $2N^{-\nu}Y$). Because $\mathcal M$ is a matching, each input coordinate hits at most one edge $e\in\mathcal M$, so the $\iota_e$ term integrates via~\eqref{eq:matchpin} to $P=\bk^C$ and vanishes identically on the trace diagonal $u=t$ (where $\min(\pi_e,t)<t<\max(\pi_e,t)$ is impossible!).
\end{itemize}
Summing all uniform rowwise envelopes gives $\eta:=\bk^C(1+k(H))N^{-\chi/10}$. Together with $A\le N^{\chi/1000}$ from~\eqref{eq:respbefore} and $P=\bk^C$, we have $A(1+P)\eta=o(1)$ (as $\kappa\ll\chi$) and $Y\le N^{\chi/500}$. Combining the bounded number of $(1+o(1))$ determinant factors from Steps 4 and 5 gives $|\det D|\ge 1/2$, completing the proof of Proposition~\ref{p:coordinates}.
\end{proof}

\subsection{Simultaneous measurements of deep passages}\label{s:manydeep}

We now apply the same Jacobian technique to case~\ref{it:deepV} of Section~\ref{s:external}—measuring the absolute phases of up to $O(L)$ disjoint deep passages during their final descents $\mathcal J_e$—in order to bound the aggregate log-penetration stop~\eqref{eq:aggregate} and rule out deep slow-incident passages.

\paragraph{Measurability of prefix projections.}
Here and below, probabilities of the existence of a prefix with stated properties are taken under the initial product measure, using completed Lebesgue measure for intermediate integrals. On the open collision-free domain, the flow is continuous, so tests on prefixes, graphs, integrals, finite orderings, and closed constraints on compact intervals are Borel (exhausting the regular domain by compact subsets); first and last hitting times defining a traverse $\mathcal J_e$ are likewise Borel by testing minima on compact subintervals. To justify Tonelli's theorem when projecting out an existential witness (such as a prefix endpoint $s$), recall Suslin's classical representation: every Borel subset of Euclidean space can be written as $\bigcup_{\alpha\in\mathbb N^{\mathbb N}}\bigcap_{n\ge 1}K_{\alpha_1,\dots,\alpha_n}$ with compact sets nested along each branch (this class contains open/closed sets by compact exhaustion, is closed under countable unions via the first index and countable intersections via interlacing branches, and is preserved under continuous projections by compactness of nested fibres). For any finite Borel measure (and locally finite measures by restriction), taking a Borel hull of equal outer measure at each finite string (intersected with its ancestors and compact constraint) yields a set differing from the union of its child hulls by a null set; outside the countable union of these null sets, every point of the top hull traces an infinite branch inside the projected set. Hence every such projection (and strict superlevel set of suprema over witnesses) is measurable in the completion. For fixed exterior data, fixing those data inside the Borel relation before projecting proves section measurability; taking a Borel version of a nonnegative supremum over witnesses equal to it off a product null set (whose sections are null for a.e.\ exterior datum by Tonelli) then integrates the section bounds without selecting a prefix as a function of the initial phases. Similarly, covering the open nonsingular domain of a fixed-time measurement map by countably many open invertibility charts (each a locally Lipschitz homeomorphism preserving Borel sets and null sets) and assigning each admissible point to its first chart produces disjoint Lebesgue-measurable images (by global injectivity even across differing witnessing prefixes), so the Jacobian lower bound $1/2$ costs a single factor of $2$ after summation.

\begin{proposition}\label{p:deep}
In case \ref{it:deepV}, fix the exterior initial data. For each prescribed $e=ij$ measure the absolute phases of $i,j$ at the same time $a_e\in\mathcal J_e$ as in \eqref{eq:newtime}. At fixed times, on all the admitting prefixes the map of the initial phases on $V$ to these measurements is one-to-one, with absolute Jacobian at least $1/2$ for all sufficiently large $N$.
\end{proposition}

\begin{proof}
Work with the linear comparison~\eqref{eq:fullvar}. Fixing the exterior initial data on $V^c$ guarantees the hypotheses of Section~\ref{s:words} on $V^c$, and as verified in Section~\ref{s:external} no distinguished edge meets $V$. For the unit-determinant reference map, use independent singleton diagonal transfers~\eqref{eq:diagonal} at every vertex $i\in V$ from time $0$ to its pair's measurement time $a_e$. By Proposition~\ref{p:diag}, a unit impulse on $V$ with zero measurements propagates across only one vertex transfer, giving $A=\|\cG_{\rm ref}\|\le C N^{6\epsilon}$.

Insert exterior feedback and all internal edges on $V$ in a single homotopy stage using~\eqref{eq:detformula}--\eqref{eq:resformula}:
\begin{itemize}
 \item \emph{Exterior feedback:} costs $C\rho_f Y$ uniformly by Proposition~\ref{p:outside}.
 \item \emph{Cross edges between distinct prescribed pairs:} any edge $f$ joining two distinct prescribed pairs $e_1,e_2$ forms with $e_1,e_2$ a $3$-edge tree, so~\eqref{eq:smalltree} and~\eqref{eq:boosted} ($w_{e_1},w_{e_2}\ge N^{1-2c_f-o(1)}$) force $w_f\le N^{1+\delta_*}/N^{2-4c_f-o(1)}=N^{-1+4c_f+\delta_*+o(1)}$. Summing~\eqref{eq:secant} over the $O(L^2)$ cross edges costs $O(N^{-1/2}Y)$.
 \item \emph{Prescribed edges $e=ij$:} put $U_e:=\{t\in[0,s_*]:|t-a_e|\le N^{-\nu_1}/8\}$. In either history, $Q_e\ge N^{-c_f}$ and $\theta_e\ge 1$ give $h_e=(NQ_e^3\theta_e)^{-1}\le N^{-1+3c_f}$ and $|a_e-\tau_e|\lesssim h_e/\sqrt{\theta_e}$ (from $\mathcal J_e$ preceding~\eqref{eq:boosted}). As in~\eqref{eq:matchpin}, the moment of $k_e$ about $a_e$ is at most $\bk^C$, with tail outside $U_e$ at most $N^{-\nu_1}$ by~\eqref{eq:radlaw}. Because both endpoints' positions vanish at $a_e$ in the zero-measurement response, on $U_e$ the diagonal exterior accelerations at $i$ and $j$ have primitives bounded by $\sum_{k\in V^c}\int_{U_e}k_{ik}|z_i|\dd t\le N^{4\epsilon}\cdot CY\cdot N^{-\nu_1}$ (by Proposition~\ref{p:diag}). Applying~\eqref{eq:twocentres} from $a_e$ therefore reproduces~\eqref{eq:freeresp} with $\pi_e=a_e$ and $\chi=\chi_1$, giving diagonal-vanishing term $P=\bk^C$ and rowwise envelope $\eta=\bk^C L N^{-\chi_1/10}$.
\end{itemize}
By~\eqref{eq:extpowers} ($\epsilon\ll\sigma_0<\chi_1$), $A(1+P)\eta=o(1)$, proving injectivity and $|\det D|\ge 1/2$.
\end{proof}

\paragraph{Volume of a gravitational focusing descent.}
Consider a single deep passage $e$ with $Q_e\in(q/2,q]$, $p\asymp P$, $\theta_e\ge 1$, and $p=o(Q_e)$ (see Figure~\ref{fig:deep_focusing}(a) in Section~\ref{sec:chords}). For $a_e\in\mathcal J_e$ (so $P\le r\le 8P$), the centre phase stays in a fixed box by~\eqref{eq:otherprimitive} and~\eqref{eq:Ptestloc} (volume $O(1)$), the relative position $x$ ranges over a shell of volume $O(P^3)$, and by~\eqref{eq:trueH} the relative velocity $u$ satisfies $\big||u|^2/2-2/(N|x|)\big|\lesssim q^2$—a spherical shell of radius $Q_P:=(NP)^{-1/2}$ and radial thickness $O(q^2/Q_P)$, hence velocity volume $O(Q_P^2\cdot q^2/Q_P)=O(q^2 Q_P)$. Passing from $(Z_i,Z_j)$ to centre and relative phases has Jacobian $1$, and multiplying by the time-law density $Q_P/(c_1 P)$ from~\eqref{eq:newtime} (integrated over $a_e\in[0,T]$) yields total phase-and-time volume cost
\begin{equation}\label{eq:deepcost}
 C P^3\cdot q^2 Q_P\cdot \frac{Q_P}{P}
 = \frac{C P q^2}{N}
 \asymp \frac{1}{N^2\theta_e}\,,
\end{equation}
with constants independent of $C_\dagger$ and $A_0$ for large $N$.

\begin{proposition}\label{p:aggregate}
For sufficiently large fixed $C_\dagger$, the probability of an admitting prefix of Section~\ref{s:words} at equality in \eqref{eq:aggregate} is $O(N^{-d_g/4})$.
\end{proposition}

\begin{proof}
At equality in~\eqref{eq:aggregate}, every positive summand comes from an edge $e$ with $Q_e\ge N^{-c_f}$ and $\theta_e>C_\dagger\ge 2$; by~\eqref{eq:boosted} and Proposition~\ref{p:local}\ref{it:angle}, these edges are vertex-disjoint passages. For each such edge set $j_e:=\lceil\log_2(\theta_e/C_\dagger)\rceil\ge 1$ (so $\theta_e\in(C_\dagger 2^{j_e-1},C_\dagger 2^{j_e}]$), and accumulate edges in any order until $\sum j_e$ first reaches or exceeds $d_g L/\log 2$. The selected set $E_0$ has cardinality $n=\#E_0\le \lceil d_g L/\log 2\rceil$, and satisfies $\prod_{e\in E_0}2^{j_e}\ge N^{d_g}$.

Fix the unordered set $E_0$ (at most $N^{2n}/n!$ choices of $n$ disjoint pairs), the integers $(j_e)_{e\in E_0}$, and the dyadic speed classes $q_e/2<Q_e\le q_e$ (at most $C(1+c_f L)$ classes per pair since $N^{-c_f}\le Q_e\le 1$). For each $e\in E_0$, set $P_e:=(N q_e^2 C_\dagger 2^{j_e})^{-1}$, so $p_e$ lies within a factor $8$ of $P_e$. Multiplying the indicator by the product of descent time measures~\eqref{eq:newtime} (each of mass $\ge 1$), enlarging to all admitting prefixes at fixed times $(a_e)_{e\in E_0}$, and applying Proposition~\ref{p:deep} once to $V=\bigcup_{e\in E_0}e$ (conditional on $V^c$, with initial density $\le F^{2n}$ and inverse Jacobian $\le 2$) bounds the probability for this choice via~\eqref{eq:deepcost} by
\[
 2\prod_{e\in E_0}\frac{C}{N^2 C_\dagger\,2^{j_e}}.
\]
Insert the factor $N^{-d_g/2}\prod_{e\in E_0}2^{j_e/2}\ge 1$, sum over $j_e\ge 1$ ($\sum_{j\ge 1}2^{-j/2}=O(1)$), speed classes, and unordered sets $E_0$ of size $n\ge 1$:
\begin{equation}\label{eq:aggtail}
 \pr\big(\text{equality in~\eqref{eq:aggregate}}\big)
 \le 2 N^{-d_g/2}\sum_{n=1}^\infty\frac{1}{n!}\left(\frac{C(1+c_f L)}{C_\dagger}\right)^n
 \le 2 N^{-d_g/2}\exp\!\left(\frac{C(1+c_f L)}{C_\dagger}\right).
\end{equation}
Choosing $C_\dagger$ large enough that $C c_f/C_\dagger < d_g/4$ yields $O(N^{-d_g/4})$, using independence only at time zero.
\end{proof}

\begin{lemma}\label{l:earlydepth}
The probability of a controlled prefix with a passage satisfying $Q_e\le N^{-0.28}$ and $\theta_e=N^{d_f}$ is $O(LN^{-d_f})$.
\end{lemma}

\begin{proof}
Let $e=ij$ be such a passage, so $p=(NQ_e^2\theta_e)^{-1}\ge N^{-0.44-d_f}$. By Proposition~\ref{p:local}\ref{it:angle} and~\eqref{eq:otherprimitive}, both individual velocity errors after retaining the mutual force and smooth field $E$ have primitives of norm at most $e_0=N^{-1/2+\lambda_*}$. Compare the exact pair $(X_i,V_i),(X_j,V_j)$ against the idealized smooth two-body pair started from the exact same initial phases (in physical units) on $[0,\tau]$, up to the first time the relative position error reaches $r/2$. Letting $X(t)$ denote the maximum of the two particles' position errors, integrating twice with the secant bound~\eqref{eq:secantmatrix} (and $|t-u|\le \tau-u$ on $[0,\tau]$) gives
\[
 X(t)\le C e_0 + C\int_0^t (\tau-u)\!\left(H+\frac{1}{N r(u)^3}\right)X(u)\dd u.
\]
By~\eqref{eq:pmoment}, $\int_0^\tau(\tau-u)(H+(Nr^3)^{-1})\dd u\lesssim 1+\log^+\theta_e\lesssim L$, so Gronwall bounds $X(t)\le \bk^C e_0=\bk^C N^{-1/2+\lambda_*}\ll N^{-0.44-d_f}\le p$ (for $\kappa,\lambda_*$ small). Thus the comparison closes up to $\tau$, and the smooth two-body comparison must hit radius $2p$ while starting from $r(0)>\bk^{1/2}/(NQ_e^2)\gg 4p$ (by~\eqref{eq:startsep}).

Write $R,V$ for the separation and relative velocity of this smooth two-body comparison, and $\mathcal H_0=|V|^2/2-2/(NR)$. Up to the first hit of $2p$, since $S\le Q_e$ gives $N^{-1}=S^3$ and hence $2\sqrt{R/N}=2 R^{1/2}S^{3/2}\le \frac12 R^2+\frac32 S^2\le \frac12 R^2+\frac32 Q_e^2$ by Young's inequality, we have $R|V|\le R\sqrt{2|\mathcal H_0|}+2\sqrt{R/N}\le C(R^2+|\mathcal H_0|+Q_e^2)$. Gronwall on $|\mathcal H_0'|+|(R^2)'|\lesssim R|V|$ then gives $|\mathcal H_0|+R^2\lesssim Q_e^2$ while the centre phase stays bounded. On the last inward traverse of $[2p,4p]$ prior to hitting $2p$, $|V|\lesssim (Np)^{-1/2}$, so the traverse takes time at least $c p\sqrt{Np}$. Because the fixed-time two-body flow preserves phase volume and is injective on its regular domain, integrating the time spent in the annulus $R\in[2p,4p]$ and energy shell $|\mathcal H_0|\lesssim q^2$ (for each of the $O(L)$ dyadic classes $q/2<Q_e\le q$) gives the exact volume calculation~\eqref{eq:deepcost} with $P=(Nq^2 N^{d_f})^{-1}$, costing at most $C N^{-2-d_f}$ per pair and class. Summing over $\binom{N}{2}$ pairs and $O(L)$ classes yields $O(L N^{-d_f})$.
\end{proof}

\subsection{Restoring a deleted bridge}\label{s:restore}

The edges of the spanning tree $D$ of Proposition~\ref{p:reduce} that lie outside the spanning forest—called \emph{restored bridges}—allow us to trade surplus root measurements for coarse relative-phase measurements at grid scale $P_0$. Set
\begin{equation*}
 R_0=N^{-1/2},\qquad b_+=\max b_j
\end{equation*}
over all lists in Section~\ref{s:pins} (with $\epsilon,\gamma<b_{\min}/100$), fix $d:=b_+$ (or $d:=2\lambda$ if an extra prescribed removal is active), and put
\begin{equation}\label{eq:boxscale}
 P_0=R_0 N^{3d}.
\end{equation}
We keep the discrete choices and times of Section~\ref{s:pinmoments}, now allowing arbitrary changes to the exterior initial phases on $V^c$ (all estimates in Lemma~\ref{l:pinmoments} use only per-edge weights and single-history bounds, so they remain valid), and assume Proposition~\ref{p:bulk} in both histories.

\begin{lemma}\label{l:slowtransfer}
Suppose $e=ij$ is distinguished in both histories, with
$q^0_e\le N^{-1/3+\nu'}$ in both for a listed $\nu'$. Throughout this
lemma, we use $\delta$ to denote a difference between the two copies.
Assume either that both are passages or that both belong to $\tinyset$ with a common chart as above. Suppose that on a subinterval of $[0,s_*]$ the relative velocity
satisfies, in both copies,
\begin{equation*}
 v'=-2K(y)/N+E(t,X_i)-E(t,X_j)+g',\qquad
 y=X_i-X_j,\quad v=y',
\end{equation*}
with $g$ absolutely continuous. If the phase differences at both
endpoints $i,j$ are bounded by $Y$ throughout the interval, then for
any $t_0$ in this interval we have
\begin{equation}\label{eq:slowresponse}
 \sup(|\delta y|+|\delta v|)\ \pk\
 N^{3\nu'}\big(|\delta y(t_0)|+|\delta v(t_0)|+
           \sup|\delta g|+N^{-1/3+\nu'}Y\big).
\end{equation}
\end{lemma}

\begin{proof}
Write each relative smooth field as the segment average
\[
 E(t,X_i)-E(t,X_j)=\left(\int_0^1\nabla E(t,X_j+\theta y)\dd\theta\right)y.
\]
Subtracting the two histories gives a uniformly bounded matrix times $\delta y$ plus an error bounded by $\|\nabla^2 E\|_\infty\cdot Y\cdot\sup|y|\lesssim \bk^C N^{-1/3+\nu'}Y$ (using $|y|\le \bk^C N^{-1/3+\nu'}$ from~\eqref{eq:radlaw} and~\eqref{eq:tracked}). Absorb the primitive of this latter error into $\delta g$, so $\sup|\delta\tilde g|\le \sup|\delta g|+C\bk^C N^{-1/3+\nu'}Y$.

\begin{itemize}
 \item \emph{Both copies are binaries in a common chart:} subtract $\delta\tilde g$ from the velocity difference; by the observation at the end of Section~\ref{s:binarycover}, the signed secant plus the bounded tidal matrix obeys Proposition~\ref{p:binarytransfer} with full phase transfer norm $\le \bk^C$, so variation of constants immediately yields~\eqref{eq:slowresponse} (without even needing $N^{3\nu'}$).
 \item \emph{Both copies are passages:} the combined coefficient norm is bounded by $b(t):=2k_e(t)+C$, whose total integral obeys $\int b\le C(D_e^*+\widetilde D_e^*+1)\pk N^{3\nu'}$ by~\eqref{eq:fusescale}. Expand the homogeneous phase transfer from $t_0$ in either direction into chronological series~\eqref{eq:word} with $b$ in place of $k_e$. Splitting repeated times on this single edge by the nearer of $\tau_e,\tilde\tau_e$ and applying the two-list deletion of Section~\ref{s:words} costs at most $\bk^C$ for all repeats (via~\eqref{eq:focuspower} and~\eqref{eq:twomixed}, with the bounded term $C$ adding $O(1)$ to each moment) times one single integral $\int b\pk N^{3\nu'}$. Subtracting $\delta\tilde g$ and applying variation of constants gives~\eqref{eq:slowresponse}. \qedhere
\end{itemize}
\end{proof}

\begin{proposition}\label{p:restore}
Let us fix a root block of one component of the forest. Suppose that the
two copies agree in all measurements except possibly the absolute phases at
the other roots, and that the relative phases of each restored bridge at
its assigned time agree to within $C_{12}P_0$. Then on the common prefix,
\begin{equation}\label{eq:compareroot}
 Y:=\max_{i\in V}\sup_{[0,s_*]}
      \big(|X_i-\widetilde X_i|+|V_i-\widetilde V_i|\big)
       \le C P_0 .
\end{equation}
Here the constant $C$ may depend on $C_{12}$ and on the fixed graph
parameters.
\end{proposition}

\begin{proof}
\emph{Step 1: Bounding the non-retained force primitives.}
In each history, retain the mutual forces along the forest edges and synchronized chords (rule~\ref{it:unsync}), and place all other forces minus $E(t,X_i)$ into a remainder primitive at each $i\in V$. Applying~\eqref{eq:remainder} (with $A$ equal to the strong neighbours of $i$) gives exterior primitive $O(R_0 N^{\gamma+o(1)})$. Restoring strong neighbours that were omitted by rules~\ref{it:unweak},~\ref{it:unord}, or a prescribed removal—or removing weak retained edges—adjusts by at most $O(L)$ edges, none of which belongs to $\tinyset$ and every one of which has weight at most $N^d$ (by~\eqref{eq:outside},~\eqref{eq:inside}, and the removal rules). By~\eqref{eq:trace}, each such edge contributes impulse $O(\sqrt{L N^d/N})=O(R_0\sqrt L\,N^{d/2})$, so the total remainder primitive at each $i\in V$ is $\preceq R_0 N^d$ (as $N^\gamma e^{T/h}=o(N^d)$).

\medskip
\noindent\emph{Step 2: Force differences on retained edges.}
Subtract the two histories at each vertex $i\in V$:
\begin{itemize}
 \item \emph{Nonpaired forest edges off $\mathcal M$ and synchronized chords:} every nonpaired forest edge $f$ has zero relative position difference at $\pi_f$, giving $|(X_f-\widetilde X_f)(t)|\le 2Y|t-\pi_f|$; summing along forest paths for synchronized chords and invoking Lemma~\ref{l:pinmoments}\ref{it:pinsmall},~\ref{it:pinsync} bounds the total $L^1$ force difference from all such edges by $C L N^{-a_{J_*}}Y$.
 \item Thus only the disjoint matching of paired edges and edges in $\mathcal M$ remains, with ambient primitive discrepancy at most $M_1:=CL^C(R_0 N^d+N^{-a_{J_*}}Y)$:
 \begin{itemize}
  \item on $e\in\mathcal M$, relative phase difference vanishes at $\pi_e$. On $U_e$, applying~\eqref{eq:twocentres} (exactly as in~\eqref{eq:freeresp}) and~\eqref{eq:matchpin} bounds the integrated force difference by $O(\bk^C(M_1+H_\nu Y))$ (the field difference contributes $O(H_\nu Y)$ over $U_e$); off $U_e$,~\eqref{eq:matchpin} gives $2Y\int_{[0,s_*]\setminus U_e}|t-\pi_e|k_e\le 2N^{-\nu}Y$;
  \item on a paired edge $e$, starting from zero relative phase difference at its anchor with $\sup|\delta g|\le 2M_1$, Lemma~\ref{l:slowtransfer} gives $\sup(|\delta y|+|\delta v|)\pk N^{3\nu'}(M_1+N^{-1/3+\nu'}Y)$; integrating the relative equation with the same field decomposition then bounds the primitive of its mutual force difference by $C\bk^C N^{3\nu'}(M_1+N^{-1/3+\nu'}Y)$.
 \end{itemize}
\end{itemize}
By~\eqref{eq:coordpowers} ($3\nu'<d$, $\nu'\ll a_{J_*}\ll \nu$, and $\kappa\ll a_{J_*}$), the total acceleration primitive difference after subtracting $E(t,X_i)-E(t,\widetilde X_i)$ is bounded uniformly on $V$ by
\[
 P = o(P_0/L) + o(L^{-2})Y.
\]

\medskip
\noindent\emph{Step 3: Propagation along the spanning tree $D$.}
Writing $y_i(t):=|X_i(t)-\widetilde X_i(t)|+|V_i(t)-\widetilde V_i(t)|$, subtracting the primitive discrepancy and applying Gronwall for the Lipschitz field $E$ in either time direction yields $y_i(t_2)\le e^{C|t_2-t_1|}(y_i(t_1)+2P)$. Iterating across $m'$ time transfers of total length $l$ interspersed with crossing errors $b_r$ gives final error at most $e^{Cl}(y_{\rm initial}+2m'P+\sum_r b_r)$. Starting from zero error at the designated root member and following the spanning tree $D$ to any vertex $i\in V$ and time $t\in[0,s_*]$ (crossing at positive-prefix edge times $\pi_e$ or block anchors),~\ref{it:pathvar} gives $l\le (C_{10}+2G+4)T$ and $m'=O(L)$, while crossing errors vanish on all forest edges and cost at most $O(P_0)$ on each of the at most $G$ restored bridges (also after undoing negative-time shears). Thus $Y\le o(1)Y+C P_0$, proving~\eqref{eq:compareroot}.
\end{proof}

\subsection{Integration in tree variables}\label{s:vol}

We now convert the coordinate and bridge-restoration bounds into a general phase-space integration inequality~\eqref{eq:vol} against explicit, sample-independent pin reference measures $\dd\nu_e$.

Fix a Borel prefix $s$ and the graph and discrete choices of Proposition~\ref{p:coordinates} (adding the hypotheses of Proposition~\ref{p:restore} whenever restored bridges are present). Root the spanning tree $D$ at the member of the root block in Proposition~\ref{p:restore} whose absolute phase is $z$, and prescribe anchor times as Borel functions of $(t_e)_{e\in D}$ alone (such as $0$ or $(t_e)_+$). Impose the admissibility conditions of Section~\ref{s:pins} on $D$ and its simple paths, together with the synchronized-path convention and the speed exclusions of Lemma~\ref{l:goodtimes} (unless specified otherwise).

Orient $D$ away from its root, assigning child-minus-parent pins $(t_e,x_e,u_e)$ with $t_e\in[-\bar T,T]$ by three conventions:
\begin{enumerate}[label=\textup{(\roman*)}]
 \item For a nonpaired forest edge, $(x_e,u_e)$ is the true relative phase at $t_e$ (including the shear for $t_e<0$).
 \item For a paired edge, $(x_e,u_e)$ is the true relative phase at the block anchor (allowing the negative-time shear to $t_e$ when the anchor is $(t_e)_+$ and $t_e<0$).
 \item For a restored bridge, the true relative phase at $t_e$ and $(x_e,u_e)$ lie in the same six-dimensional cube of a fixed grid of side $P_0$.
\end{enumerate}
Reversing a forest orientation has unit Jacobian. By~\eqref{eq:spike}--\eqref{eq:travel} and~\eqref{eq:aggregate}, all positions lie in fixed balls and all absolute (hence also pin) speeds obey
\begin{equation}\label{eq:rootrange}
 |V_i|\le C(1+\sqrt{C_\dagger})N^{d_g/2}\,,
 \qquad \int\dd z\le C N^{3d_g/2}\,.
\end{equation}

\paragraph{Constructing the dominating pin measures $\dd\nu_e$.}
For each fixed discrete choice (including common binary charts), we construct sample-independent measures $\nu_e$ on $(t,x,u)$ obeying both total-mass bounds and pointwise bounds of the form
\begin{equation}\label{eq:roughdensity}
 \|\nu_e\|\le C_6,\qquad
 \dd\nu_e(t,x,u)\le \bk^C L^C\dd\mu_e(x)
                         \frac{\dd u}{|u|}\dd t
\end{equation}
for some probability measure $\mu_e$ on a bounded position ball (constants $C_6,C_{13}$ may depend on fixed data including $A_0$):
\begin{itemize}
 \item \emph{Nonpaired forest edges:} start from $N\dd\omraw_e(t)\dd x\dd u$ (dropping the positive-time prefix cutoff), restricted to $N^{-1-d_f}\le\widehat r\le C$ and~\eqref{eq:rootrange} on velocities (using $\widehat r=|x-tu|$ and the initial velocity bound at $t<0$). Multiply by $1+N^{C_f d_f}\ind_{\{|u|\le N^{-c_f/2}\}}$ to dominate $\Lambda_e$ (justified after~\eqref{eq:boosted}), add $C\Omega_b(t)^2/(A_0 L|x|^3)$ at positive times for each incident binary $b\in H$ (using its fixed chart reference profile from Lemma~\ref{l:binarytube}), and finally multiply the entire density by $(1+|u|)^{-8}$. Returning from $(1+|u|)^{-8}$ back to the true product over all edges of $D$ costs at most
 \begin{equation}\label{eq:velcost}
  \prod_{e\in D}(1+|u_e|)^8\le C^k N^{4d_g}\,.
 \end{equation}
 Indeed, every edge with $w_e\le N^{7/10}$ obeys $|u_e|\le C_{\rm sp}$ by Lemma~\ref{l:goodtimes}, while any larger edge is a passage whose speed exceeds a fixed constant only if $Q_e\ge N^{-c_f}$, where $|u_e|\lesssim \sqrt{1+\theta_e}$ by~\eqref{eq:radlaw}; multiplying $(1+\theta_e)^4$ over distinct edges via~\eqref{eq:aggregate} gives~\eqref{eq:velcost} once for the entire tree.

 Clearly $\nu_e$ is invariant under simultaneous rotations of $(x,u)$. Integrating $\widehat r^{-3}$ over $N^{-1-d_f}\le\widehat r\le C$ gives $O(L)$, integrating $\widehat r^{-2}$ gives $O(1)$, the velocity factor $(1+|\log|u||)^2/|u|$ times $(1+|u|)^{-8}$ is integrable on $\R^3$, the boost $N^{C_f d_f}\ind_{\{|u|\le N^{-c_f/2}\}}$ integrates in velocity to $O(N^{C_f d_f-c_f}L^2)=o(1)$ (and $O(N^{C_f d_f-c_f/2})=o(1)$ in the initial term after undoing the unit-Jacobian shear), and $\int\Omega_b^2\le C$. Dividing by $A_0 L$ yields
 \begin{equation}\label{eq:pinmasses}
  \|\nu_e\|\le C/A_0,\qquad
  \nu_e(\text{one stamp})\le C/(m A_0)
        \quad\text{if no incident binary}.
 \end{equation}
 Taking $\dd\mu_e(x)\propto (N^{-1-d_f}+|x|)^{-3}\dd x$ (normalizing constant $\asymp L$) verifies~\eqref{eq:roughdensity}. On dyadic restrictions $\widehat r\asymp p,\ \widehat q\asymp q$, the density (even without $(1+|u|)^{-8}$) obeys
 \begin{equation}\label{eq:markdensity}
  \frac{\bk^C L^C}{p^3 q}
  \ind_{\{|x|\le C_{13}p,\ |u|\le\bk^C q\}},
  \qquad cN^{-1-d_f}\le p\le C,\quad
  cS\le q\le C,\quad p\le C q
 \end{equation}
 (with $|u|\le C_{13}q$ when $w_e\le N^{7/10}$, and $O(L^2)$ dyadic choices per edge).

 \item \emph{Restored bridges:} use density
 \begin{equation}\label{eq:bridgepin}
  \frac{1}{L(P_0+|x|)^3 |u|}
 \end{equation}
 on fixed bounded balls for $x,u$, paying an outside factor $\bk^C L^C N^{12d}$ per bridge. Since a prescribed removal lies on a still-intact cycle in $A$, it is never a restored bridge, so every restored bridge satisfies $w_e\le N^{b_+}$ and hence $\widehat r\ge R_0 N^{-b_+}$ by~\eqref{eq:trace}. Throughout its $P_0$-cube, $P_0+|x|\le C N^{4d}\widehat r$ and $|u|\le C\widehat q$ (as $P_0=o(S)$), so~\eqref{eq:bridgepin} with the factor $\bk^C L^C N^{12d}$ dominates~\eqref{eq:markdensity} and obeys~\eqref{eq:roughdensity}. At fixed true dyadic scales $p,q$, we may alternatively use
 \begin{equation}\label{eq:bridgealternative}
  \frac{\ind_{\{|x|\le C_{13}(p+P_0),\
                  |u|\le C_{13}q\}}}{(p+P_0)^3 q},
 \end{equation}
 since $(p+P_0)^3/p^3\le CN^{12d}$ is already covered by the outside bridge factor.

 \item \emph{Distinguished (including paired) edges:} setting $S_0=N^{-1/3+\nu_1}$, every distinguished edge stays in the forest (as~\eqref{eq:fusescale}--\eqref{eq:fusemax} forbid removal by~\ref{it:unweak}--\ref{it:unsync}), and we may always use
 \begin{equation}\label{eq:slowpin}
  N^{4/3+8\nu_1}\ind_{\{|x|+|u|\le \bk^C S_0\}}.
 \end{equation}
 Indeed,~\eqref{eq:ptail} and~\eqref{eq:fusescale} bound the time density of $N\omega_e$ by $N^{4/3+8\nu_1}$, while~\eqref{eq:radlaw} and~\eqref{eq:tracked} confine $|x|+|u|\le\bk^C S_0$ (and~\eqref{eq:slowpin} also dominates~\eqref{eq:markdensity} since $\widehat r\ge \bk^{-C}SN^{-2\nu_1}$). Its total mass is $O(N^{4/3+8\nu_1}(\bk^C S_0)^6)\le N^{-2/3+15\nu_1}$, and dividing by $N^{13\nu_1}$ satisfies~\eqref{eq:roughdensity}. When measured at its assigned time, the nonpaired measure above also remains available.
\end{itemize}

\paragraph{Two single-edge replacements.}
On a single specified forest edge $h$ integrated against $\dd\omega_h/w_h$ or~\eqref{eq:newtime}, we may replace $\nu_h$ (keeping $N^{-1}$ outside the integral) by:
\begin{enumerate}[label=\textup{(\roman*)}]
\item\label{it:starmeasure}
For $h\in\tinyset$: constant density $N\bk^C$ on $|x|+|u|\le S\bk^C$ (justified by~\eqref{eq:ptail} with $h_h\ak 1$ and~\eqref{eq:tracked}), of total mass at most $N^{-1}\bk^C$.
\item\label{it:depthmeasure}
For a nonpaired passage with $N^{-0.28}<Q_h<N^{-c_f}$ and $\theta_h=N^{d_f}$, using~\eqref{eq:newtime} at fixed dyadic $q$ for $Q_h$, $P=(Nq^2 N^{d_f})^{-1}$, $Q_P=(NP)^{-1/2}$: density $C N Q_P/P$ on $t\in[0,T]$, $P\le |x|\le 8P$, $\big||u|^2/2-2/(N|x|)\big|\le Cq^2$, of total mass at most $C N^{-1-d_f}$ by~\eqref{eq:deepcost} (with \emph{no} $\bk^C$ factor!).
\end{enumerate}

\begin{proposition}\label{p:vol}
Let us fix a Borel restriction $\mathcal R$ on the initial sample and
assigned tree times such that the preceding hypotheses and conventions hold,
and let $F\ge0$ be a Borel function on this restriction. Suppose that
$\bar F$ is a nonnegative Borel function of the root and tree pin
variables that dominates $F$ at every related set of variables under the
three conventions above. Let $n_b$ denote the number of restored bridges,
and set $k=k(H)$. With the same convention on the left for a normalized or replaced measure as above,
\begin{align}
 &\int\dd\pr\int\ind_{\mathcal R} F
                         \prod_{e\in D}\dd\omega_e(t_e)
 \notag\\
 &\qquad\le C_G C_{14}^{\,k+1} N^{4d_g-\#E(D)}
      (\bk^C L^C N^{12d})^{n_b}
          \int \bar F\,\dd z\prod_{e\in D}\dd\nu_e.
 \label{eq:vol}
\end{align}
Here $C_G$ may depend on all fixed parameters, as may $C_{14}$. On the right-hand side, one may integrate
over any Borel superset of the configurations admitting a true history in
$\mathcal R$. Alternatively, it suffices to prove uniform bounds with
compact restrictions on the left-hand side and their compact projections on
the right-hand side. We shall always adopt this last convention when
imposing the existence of a history, including for sections with certain
pins fixed.
\end{proposition}

\begin{proof}
\emph{Step 1: Change of variables and bridge-cube spreading.}
Hold the exterior initial data on $V^c$ and all tree times $(t_e)_{e\in D}$ fixed (all discrete choices—binary charts, matching $\mathcal M$, orientations, and insertion order—are fixed, while original witnessing stamps need not be specified). By Proposition~\ref{p:coordinates}, the measurement map from initial phases on $V$ to the forest and root coordinates is injective on the admitting set with $|\det D|\ge 1/2$; changing variables on local inverse charts shows that the pushed-forward initial probability measure on $V$ has density at most $2\max(1,\|f_0\|_\infty)^{k+1}$ (with signs and negative-time shears having unit Jacobian).

Now hold the designated root phase $z$ and all forest pins fixed. For each tuple of $n_b$ bridge cubes from the $P_0$-grid, let $Q$ denote their product (volume $P_0^{6n_b}$) and $U_Q\subset\R^{6n_b}$ the set of the $n_b$ remaining surplus root phases whose histories realize that tuple of bridge cubes. By Proposition~\ref{p:restore}, any two realizations in $U_Q$ agree to within $C P_0$ at all vertices and times, so $U_Q$ has diameter $O(P_0)$ and Lebesgue volume $|U_Q|\le C_G P_0^{6n_b}=C_G|Q|$. Redistributing the mass of $U_Q$ uniformly over $Q$ multiplies the density by at most $|U_Q|/|Q|\le C_G$ on each disjoint product cube $Q$, while $F\le\bar F$ throughout $Q$ by hypothesis. Dominating the product of time densities by $N^{-\#E(D)}(\bk^C L^C N^{12d})^{n_b}$ times the product of $\nu_e$ densities, paying~\eqref{eq:velcost} once for the $(1+|u_e|)^{-8}$ factors, and integrating over the exterior sample and tree times proves~\eqref{eq:vol}.

\medskip
\noindent\emph{Step 2: Compact restriction convention.}
To avoid measurability issues when imposing the existence of a witnessing history on sections, adjoin the Borel witness variables (prefix endpoint $s$, anchor times, comparison paths in separable $C([-\bar T,T],\R^6)$) via their graphs, truncate the integrand if needed, and pass by inner regularity to a compact subset on each of the finitely many bridge-cube lists. On each compact subset, the flow and measurements at recorded times are continuous, so adjoining the closures of the bridge cubes (whose boundaries have measure zero) gives compact projections both globally and on every fixed pin section.
\end{proof}

\paragraph{Arbitrary-time variation on a weak-$D^*$ forest edge.}
In Section~\ref{s:localinterval}, we will also need one minor variation of Proposition~\ref{p:vol}: on a single designated nonpaired forest edge $e$ obeying $D_e^*\le N^{-a/2}$ and lying on no synchronized path $P_f$ of Proposition~\ref{p:reduce}\ref{it:unsync}, we allow an \emph{arbitrary} assigned time $t_e$ in the support of $\omega_e$. Enlarging the path-variation bound by $2T$, $U_*$ in~\eqref{eq:retainu} by $2$, and $C_9$ in Proposition~\ref{p:diag} accordingly accommodates this edge. Note that $e$ can be neither hard (as $w_e>N^{7/10}$ gives $D_e^*\ge\bk^{-C}N^{7/10-1/3}$) nor in $\mathcal M$ (where $D_e^*\ge\bk^{-C}NQ_e^3\theta_e^2\ge\bk^{-C}N^{3\nu-2\chi}$); its first-moment bound in Lemma~\ref{l:pinmoments}\ref{it:pinsmall} follows directly from $D_e^*\le N^{-a/2}$ without any centre restriction, and it never enters~\eqref{eq:syncmoment}. Thus Propositions~\ref{p:coordinates},~\ref{p:restore}, and~\ref{p:vol} remain valid, allowing integration on $e$ against $\dd D_e(t)$ at cost $A_0 L$ (paying an extra $C N^{4d_g}$ in~\eqref{eq:velcost} via~\eqref{eq:rootrange} even at times excluded by Lemma~\ref{l:goodtimes}).

\section{Volume gained from cycles}\label{sec:chords}

The pin mass per tree edge in Section~\ref{s:vol} pays for one particle label, which suffices to sum trees of rank zero. To extract a negative power of~$N$ whenever cycles are present---and a growing power when many chords appear simultaneously---we adapt the short- and long-path phase-space tests of~\cite{coulomb} to attractive Newtonian dynamics. Here, predicting a large impulse on a heavy (``hard'') edge from a single pin requires an extra safeguard, because a pure Kepler trajectory continued beyond the measured prefix can plunge into a binary collision.

We proceed in five steps:
\begin{itemize}[leftmargin=1.8em,itemsep=0.15em]
 \item \emph{Section~\ref{s:predict} (Harmonic-core predictor):} continue each hard pin ($w_e>N^{7/10}$) via a globally Lipschitz, $O(3)$-equivariant harmonic-core Kepler ODE staying within~$N^{-1/8}$ of the true impulse (Lemma~\ref{l:hardpredict}).
 \item \emph{Section~\ref{s:pack} (Tree chord packing):} prove directly that $K(n,M_0)$ chords with present cycles yield either $n$~vertex-disjoint short cycles or $n$~separated radius-$32$ balls containing clean degree-two bands in the spanned subtree (Lemma~\ref{l:pack}).
 \item \emph{Section~\ref{s:rough} (Comparison-tree volume bounds):} prove $N^{-2d_0}$ (single chord) and $N^{-2d_0 r}$ (many chords) phase-space gains via ordinary velocity perturbations, rotational averaging of hard kick vectors, and four-edge outward phase cuts (Proposition~\ref{p:rough}).
 \item \emph{Section~\ref{s:treecompare} (Transfer to admitting histories):} verify comparison-trajectory accuracy and transfer the bounds of Proposition~\ref{p:rough} to true particle histories (Proposition~\ref{p:usecoarse}).
 \item \emph{Section~\ref{s:singlechord} (Cycle through one prescribed pair):} treat a cycle containing a single specified edge of type~\ref{it:starmeasure} or~\ref{it:depthmeasure} via a triangle-tube velocity estimate without losing a power of~$N$ on its upper density (Proposition~\ref{p:singlechord}).
\end{itemize}

\subsection{A prediction on a hard edge}\label{s:predict}

Call an edge \emph{hard} if $w_e>N^{7/10}$. It is necessarily a passage. Throughout this section we use the core time width $H_c=N^{-1/4}$.

\begin{lemma}\label{l:hardpredict}
Let $t$ be a hard pin satisfying~\ref{it:centretime}. Put $t_1=t_+$, $Q=Q_e$. There are functions $q_K\in(0,1]$ and $B_e\in L^1([-\bar T,T],\R^3)$ of this pin alone, Borel and respectively invariant and equivariant under every orthogonal transformation, with $B_e=0$ on negative times,
\begin{align}
 q_K&\asymp Q,\qquad
 |y(t)|+|v(t)|+\int|B_e|\pk Q,\notag\\
 \int_0^s |B_e(u)+K(y(u))/N|\dd u&\le N^{-1/8},\qquad
 h_e\pk N^{-11/20}\,.\label{eq:hardimp}
\end{align}
On each side for which $t_1\pm H_c\in[0,T]$,
\begin{equation}\label{eq:keplerside}
 \left|v(t)+2\int_{t_1}^{t_1\pm H_c} B_e(u)\dd u\right|\gtrsim Q,\qquad
 \int_{\{\pm(u-t_1)\ge H_c\}}|B_e(u)|\dd u\lesssim H_c\,.
\end{equation}
\end{lemma}

\begin{figure}[htbp]
\centering
\begin{tikzpicture}[>=Stealth, font=\footnotesize]
% ================= Panel (a): Deep focusing descent shell =================
\begin{scope}[xshift=0cm]
  \node[anchor=west, font=\footnotesize\bfseries, text=figblue] at (0.05, 4.22) {(a) Focusing descent shell~\eqref{eq:deepcost}};

  % Outer frame / coordinate axes for relative radius r vs speed |v|
  \draw[->, thick, figgray] (0.2, 0.45) -- (6.05, 0.45) node[below left, font=\scriptsize, text=black] {separation $r$};
  \draw[->, thick, figgray] (0.2, 0.45) -- (0.2, 3.72);
  \node[anchor=west, font=\scriptsize, text=black] at (0.30, 3.65) {speed $|v|$};

  % Energy shell band: |v|^2/2 - 2/(Nr) in [-cQ^2, cQ^2]
  \fill[figblue!14]
    plot[domain=0.85:5.65, samples=60] (\x, {0.45 + 1.55/sqrt(\x-0.15) + 0.34})
    -- plot[domain=5.65:0.85, samples=60] (\x, {max(0.48, 0.45 + 1.55/sqrt(\x-0.15) - 0.34)})
    -- cycle;

  % Highlighted annulus [2P, 4P] intersected with energy shell
  \fill[figteal!30]
    plot[domain=1.25:2.45, samples=30] (\x, {0.45 + 1.55/sqrt(\x-0.15) + 0.34})
    -- plot[domain=2.45:1.25, samples=30] (\x, {0.45 + 1.55/sqrt(\x-0.15) - 0.34})
    -- cycle;

  % Upper & lower boundary curves of energy shell
  \draw[thick, figblue] plot[domain=0.85:5.65, samples=60] (\x, {0.45 + 1.55/sqrt(\x-0.15) + 0.34});
  \draw[thick, figblue] plot[domain=0.85:5.65, samples=60] (\x, {max(0.48, 0.45 + 1.55/sqrt(\x-0.15) - 0.34)});
  \draw[dashed, figblue!70] plot[domain=0.85:5.65, samples=60] (\x, {0.45 + 1.55/sqrt(\x-0.15)});

  % Vertical guides at r=P, 2P, 4P
  \draw[dashed, figred, line width=0.8pt] (0.75, 0.45) -- (0.75, 3.32);
  \draw[thick, figteal!85!black] (1.25, 0.45) -- (1.25, 3.18);
  \draw[thick, figteal!85!black] (2.45, 0.45) -- (2.45, 2.50);

  \node[below, font=\scriptsize, text=figred] at (0.75, 0.43) {$P$};
  \node[below, font=\scriptsize, text=figteal!85!black] at (1.25, 0.43) {$2P$};
  \node[below, font=\scriptsize, text=figteal!85!black] at (2.45, 0.43) {$4P$};

  % Sample inward trajectory plunging across [2P, 4P]
  \draw[very thick, figred, ->] (4.75, 1.32) .. controls (3.45, 1.44) and (2.58, 1.62) .. (1.28, 2.02);
  \node[font=\scriptsize, text=figred, fill=white, fill opacity=0.85, text opacity=1, inner sep=1pt] at (3.95, 1.98) {last inward traverse};
  \draw[->, figred, line width=0.55pt] (3.45, 1.85) -- (3.05, 1.55);

  % Energy shell annotation
  \node[align=left, font=\scriptsize, text=figblue, fill=white, fill opacity=0.85, text opacity=1, inner sep=1.5pt] at (4.85, 2.82) {energy shell\\$|\mathcal H_0|\lesssim Q_e^2$};
  \draw[->, figblue] (4.45, 2.50) -- (4.20, 1.62);

  % Annulus transit & volume callout
  \node[align=left, font=\scriptsize, text=figteal!80!black, fill=white, fill opacity=0.9, text opacity=1, inner sep=1.5pt] at (3.35, 3.55) {transit time $\gtrsim P\sqrt{NP}$\\shell vol.\ $\lesssim P^{5/2}N^{-1/2}Q_e^2$};
  \draw[->, figteal!80!black] (2.15, 3.25) -- (1.85, 2.15);

  % Bottom summary box
  \node[draw=figblue!45, fill=figblue!5, rounded corners=2pt, inner sep=3.5pt, font=\scriptsize, align=center] at (3.12, -0.35) {ratio (vol.\ / transit) $\;\Longrightarrow\;$ cost $\lesssim P Q_e^2 / N$ per pair};
\end{scope}

% ================= Panel (b): Guarded Kepler predictor on a hard edge =================
\begin{scope}[xshift=7.15cm]
  \node[anchor=west, font=\footnotesize\bfseries, text=figblue] at (0.05, 4.22) {(b) Guarded Kepler predictor (Lemma~\ref{l:hardpredict})};

  % Collision guard ball r_* and true minimum radius p
  \coordinate (O) at (3.05, 1.65);
  \fill[figred!18] (O) circle (0.36);
  \draw[thick, figred] (O) circle (0.36);
  \fill[figred] (O) circle (1.3pt);
  \node[font=\scriptsize, text=figred!90!black, fill=white, fill opacity=0.85, text opacity=1, inner sep=1pt] at (2.35, 1.02) {$r_*=o(p)$};

  \draw[dashed, figgray] (O) circle (0.95);
  \node[font=\scriptsize, text=figgray] at (4.45, 2.02) {$|y|\sim p$};

  % True relative trajectory y(u) sweeping around origin outside p
  \draw[very thick, figblue, ->]
    (0.45, 3.22) .. controls (1.75, 2.75) and (2.15, 2.42) .. (2.85, 2.58)
    .. controls (3.85, 2.78) and (4.75, 2.38) .. (5.95, 2.86);
  \node[below, font=\scriptsize, text=figblue] at (1.15, 2.82) {true $y(u)$};

  % Guarded Kepler predictor z(u) closely tracking y(u)
  \draw[thick, dashed, figteal!90!black, ->]
    (0.55, 3.10) .. controls (1.80, 2.66) and (2.20, 2.34) .. (2.85, 2.50)
    .. controls (3.82, 2.69) and (4.72, 2.31) .. (5.88, 2.76);
  \node[above, font=\scriptsize, text=figteal!85!black] at (5.15, 2.84) {Kepler $z(u)$};

  % Pin mark at t_1
  \fill[figblue] (2.85, 2.54) circle (2.2pt);
  \node[above, font=\scriptsize, text=black] at (2.88, 2.64) {pin at $t_1$};

  % Core bracket [t_1 - H_c, t_1 + H_c]
  \draw[<->, thick, figteal!80!black] (1.15, 3.68) -- (4.75, 3.68)
    node[midway, fill=white, inner sep=1.5pt, font=\scriptsize] {core $|u-t_1|\le H_c = N^{-1/4}$};

  % Hypothetical radial/near-radial plunge entering harmonic core r_*
  \draw[thick, figred!80!black, dotted, ->] (0.85, 0.72) -- (2.72, 1.48);
  \draw[thick, figred!80!black, ->] (2.72, 1.48) -- (4.85, 0.45);
  \fill[figred] (2.72, 1.48) circle (1.8pt);
  \node[align=left, font=\scriptsize, text=figred!85!black] at (5.48, 1.28) {if $|z|\le r_*$:\\harmonic core};
  \draw[->, figred!80!black, line width=0.55pt] (4.58, 1.12) -- (4.16, 0.84);

  % Bottom summary box
  \node[draw=figteal!55, fill=figteal!6, rounded corners=2pt, inner sep=3.5pt, font=\scriptsize, align=center] at (3.20, -0.35) {$\int_0^s |B_e+K(y)/N|\le N^{-1/8}$,\quad $|V_e^\pm|\gtrsim Q$,\quad tail $\lesssim H_c$};
\end{scope}
\end{tikzpicture}
\caption{Two Newtonian-specific geometric ingredients for Sections~\ref{sec:pins}--\ref{sec:chords}. \textbf{(a)}~The phase-space descent calculation~\eqref{eq:deepcost}: a close approach to radius~$P$ with energy $|\mathcal H_0|\lesssim Q_e^2$ must cross the annulus $[2P,4P]$ for time $\gtrsim P\sqrt{NP}$, yielding a volume-to-transit ratio $O(PQ_e^2/N)$. \textbf{(b)}~The guarded Kepler predictor of Lemma~\ref{l:hardpredict}: solving $z''=-2z/(N\max(r_*,|z|)^3)$ from the unsheared pin at~$t_1$ (a smooth harmonic continuation inside the guard ball $r_*=o(p)$) tracks the true hard edge within $N^{-1/8}$ in impulse while remaining globally Lipschitz and $O(3)$-equivariant even for radial data.}
\label{fig:deep_focusing}
\end{figure}
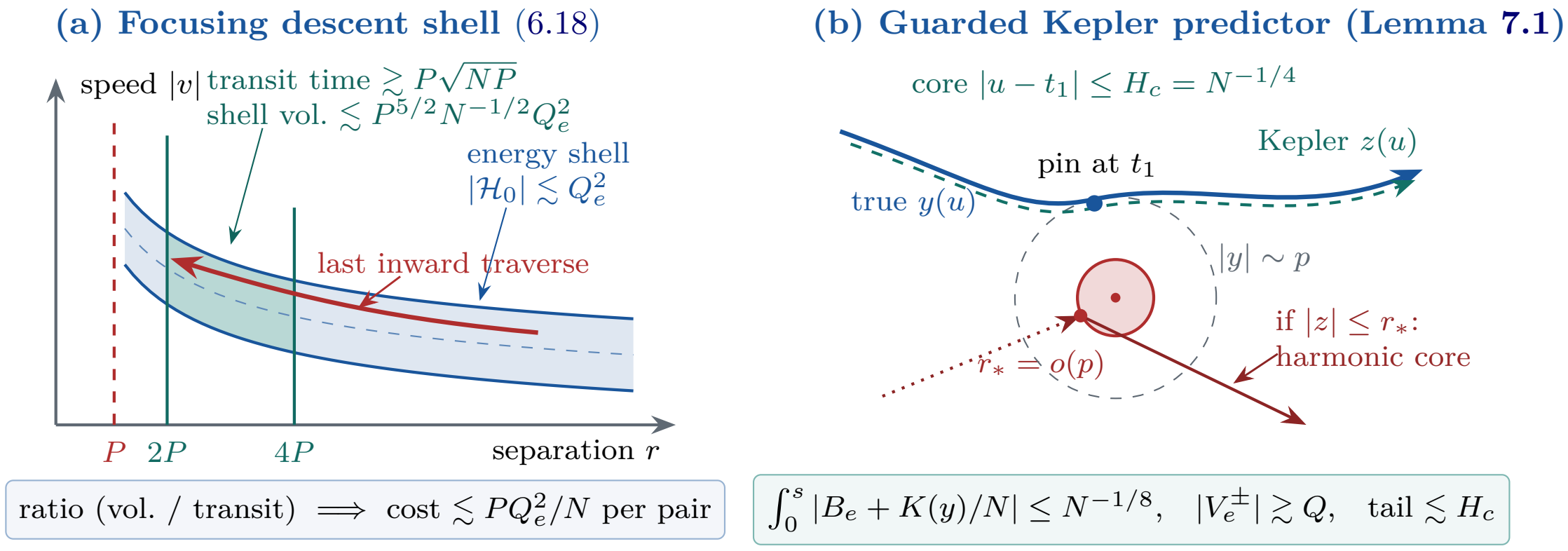

\begin{proof}
We construct the predictor by evolving the unsheared pin data under an attractive Kepler force regularized by a $C^1$ harmonic core inside a sub-pericentre guard radius $r_*=o(p)$, then derive its energy, virial, tail, and Gronwall comparison bounds.

\medskip\noindent\emph{Step 1 (Scale relations and definition of the harmonic-core predictor).}
Because $e$ is a hard passage ($w_e>N^{7/10}$) with $\theta\le N^{d_f}$ (where $N^{d_f}\le\bk$ since $C_f d_f\le\kappa$), the isolated-scale relations~\eqref{eq:isolatedscales} ($w_e\ak (Np^2 Q^2)^{-1}$ and $\theta=(NpQ^2)^{-1}$) yield
\begin{align*}
 pQ &\ak (N w_e)^{-1/2} < N^{-1/2-7/20} = N^{-17/20},\\
 Q  &= \frac{pQ^2}{pQ} = \frac{(N\theta)^{-1}}{pQ}
       \gtrsim \bk^{-C} N^{-1-d_f+17/20} = \bk^{-C} N^{-3/20-d_f},\\
 p  &= \frac{pQ}{Q} \pk N^{-17/20+3/20} = N^{-7/10},\\
 h_e &= \frac{p}{Q} \pk N^{-7/10+3/20} = N^{-11/20}.
\end{align*}
Since $H_c Q = N^{-1/4}Q \gtrsim \bk^{-C} N^{-1/4-3/20} = \bk^{-C} N^{-2/5} \gg N^{-7/10}$, these bounds combine as
\begin{equation}\label{eq:hardscales}
 pQ\pk N^{-17/20},\qquad Q^{-1}\pk N^{3/20},
 \qquad p\pk N^{-7/10}=o(H_c Q)\,.
\end{equation}

Undo any negative-time shear at $t_1=t_+$ by setting
\begin{equation*}
 z(t_1)=y(t)+(t_1-t)v(t),\qquad z'(t_1)=v(t).
\end{equation*}
These are the true relative data at~$t_1$, and satisfy $|z(t_1)|\pk p$ by~\eqref{eq:radlaw} and Section~\ref{s:pins}\ref{it:centretime}. Define the Kepler energy and speed proxy
\begin{equation*}
 \mathcal H_z=\frac12|z'(t_1)|^2-\frac{2}{N|z(t_1)|},\qquad
 q_K=\min\big(1,\sqrt{\mathcal H_z}\big)\,.
\end{equation*}
By~\eqref{eq:hardscales} we have $p=o(Q)$, so~\eqref{eq:trueH} gives $\mathcal H_z\asymp Q^2$ (in particular $\mathcal H_z>0$) and $q_K\asymp Q$. Continue the auxiliary orbit on~$[0,T]$ through a small guard ball via a harmonic core (Figure~\ref{fig:deep_focusing}(b)): set the guard radius~$r_*$ and solve
\begin{equation*}
 r_*=\frac{N^{-2d_f}}{Nq_K^2}\,,\qquad
 z''=-\frac{2z}{N\max(r_*,|z|)^3}\,,\qquad B_e=\tfrac12 z''\,.
\end{equation*}
By~\eqref{eq:radlaw} (which gives $p=(N\theta Q^2)^{-1}$),
\begin{equation*}
 \frac{r_*}{p}
 =\frac{N^{-2d_f}}{Nq_K^2}\cdot N\theta Q^2
 =N^{-2d_f}\theta\left(\frac{Q}{q_K}\right)^2
 \lesssim N^{-d_f}\ll 1,
\end{equation*}
so $|z(t_1)|\ge p>r_*$ for large~$N$: the initial point lies strictly outside the guard ball. This harmonic extension enters solely into the predictor; the physical force in~\eqref{eq:physical} is unchanged.

\medskip\noindent\emph{Step 2 (Global Lipschitz regularity, Borel measurability, and $O(3)$-equivariance).}
Set $B_e=0$ on $[-\bar T,0)$. To define the map on all pins, put $q_K=1$ whenever $z(t_1)=0$ or $\mathcal H_z\le 0$, so that $r_*>0$ always. Consider the auxiliary vector field $F_{r_*}(z)=-2z/(N\max(r_*,|z|)^3)$ for any fixed $r_*>0$:
\begin{itemize}[leftmargin=1.8em,itemsep=0.15em]
 \item For $|z|<r_*$, $F_{r_*}(z)=-\frac{2}{Nr_*^3}z$, whose Jacobian $-\frac{2}{Nr_*^3}I$ has operator norm $\frac{2}{Nr_*^3}$.
 \item For $|z|>r_*$, differentiating $F_{r_*}(z)=-\frac{2z}{N|z|^3}$ yields
 \begin{equation*}
  \nabla F_{r_*}(z) = -\frac{2}{N|z|^3}\left(I-3\frac{z\otimes z}{|z|^2}\right),
 \end{equation*}
 which has eigenvalues $-\frac{2}{N|z|^3}$ (multiplicity~$2$) and $+\frac{4}{N|z|^3}$ (multiplicity~$1$), hence operator norm $\frac{4}{N|z|^3}\le\frac{4}{Nr_*^3}$.
\end{itemize}
Since $F_{r_*}$ is continuous across the sphere $|z|=r_*$ and piecewise $C^1$ along every line segment, integrating along segments gives the global Lipschitz bound
\begin{equation*}
 |F_{r_*}(z_1)-F_{r_*}(z_2)|\le\frac{4}{Nr_*^3}|z_1-z_2|
 \qquad\text{for all }z_1,z_2\in\R^3.
\end{equation*}
Consequently the ODE $z''=F_{r_*}(z)$ has a unique global solution on~$[0,T]$ depending continuously on $(t_1,z(t_1),z'(t_1),r_*)$ in $C^1([0,T],\R^3)$, so $B_e=\frac12 F_{r_*}(z)$ depends continuously on these parameters in $L^1([0,T],\R^3)$. Because $(t,y(t),v(t))\mapsto(t_1,z(t_1),z'(t_1),q_K,r_*)$ is Borel, the predictor defines a Borel map into $(0,1]\times L^1([-\bar T,T],\R^3)$. For any $O\in O(3)$ (including orientation-reversing maps such as~$-I$), $|Oz|=|z|$ and $|Oz'|=|z'|$, so $\mathcal H_z$, $q_K$, and $r_*$ are $O$-invariant and $F_{r_*}(Oz)=OF_{r_*}(z)$. Thus $u\mapsto Oz(u)$ solves the same ODE from $(Oz(t_1),Oz'(t_1))$, and uniqueness gives $O(3)$-equivariance of~$z$ and~$B_e$.

\medskip\noindent\emph{Step 3 (Regularized potential $U_*$, virial convexity, velocity floor, and global $L^1$ bound).}
For $r\ge 0$, define the $C^1$ regularized potential
\begin{equation*}
 U_*(r)=
 \begin{cases}
  \dfrac{3r_*^2-r^2}{2r_*^3}, & 0\le r\le r_*,\\[1.2ex]
  \dfrac{1}{r}, & r>r_*.
 \end{cases}
\end{equation*}
At $r=r_*$, both formulas agree to first order: $U_*(r_*^-)=1/r_*=U_*(r_*^+)$ and $U_*'(r_*^-)=-1/r_*^2=U_*'(r_*^+)$. Hence $\nabla\big(U_*(|z|)\big)=-z/\max(r_*,|z|)^3$ everywhere on~$\R^3$, so $z''=\frac{2}{N}\nabla\big(U_*(|z|)\big)$. Along the predictor from a hard pin (where $|z(t_1)|>r_*$, so $U_*(|z(t_1)|)=1/|z(t_1)|$), energy is conserved:
\begin{equation*}
 \frac{\dd}{\dd u}\left(\frac12|z'(u)|^2-\frac{2}{N}U_*(|z(u)|)\right)
 =z'\cdot\left(z''-\frac{2}{N}\nabla U_*(|z|)\right)=0,
\end{equation*}
whence
\begin{equation*}
 \frac12|z'(u)|^2-\frac{2}{N}U_*(|z(u)|)=\mathcal H_z
 \qquad\text{for all }u\in[0,T].
\end{equation*}
Because $U_*(r)>0$ for all $r\ge 0$, this immediately gives the uniform velocity lower bound $|z'(u)|\ge\sqrt{2\mathcal H_z}\gtrsim Q$ on~$[0,T]$. In particular, whenever $t_1\pm H_c\in[0,T]$,
\begin{equation*}
 v(t)+2\int_{t_1}^{t_1\pm H_c}B_e(u)\dd u
 =z'(t_1)+\int_{t_1}^{t_1\pm H_c}z''(u)\dd u
 =z'(t_1\pm H_c),
\end{equation*}
whose norm is $\ge\sqrt{2\mathcal H_z}\gtrsim Q$, proving the first inequality in~\eqref{eq:keplerside}.

Next write $R(u)=\max(r_*,|z(u)|)$ and compute the virial derivative:
\begin{equation*}
 \frac12\frac{\dd^2}{\dd u^2}|z|^2
 =(z\cdot z')'
 =|z'|^2+z\cdot z''
 =2\mathcal H_z+\frac{4U_*(|z|)}{N}-\frac{2|z|^2}{N R^3}.
\end{equation*}
We check the potential--virial combination in both radial regimes:
\begin{equation*}
 \frac{4U_*(|z|)}{N}-\frac{2|z|^2}{NR^3}
 =
 \begin{cases}
  \dfrac{6r_*^2-4|z|^2}{Nr_*^3}\ge\dfrac{2r_*^2}{Nr_*^3}=\dfrac{2}{NR}, & |z|\le r_*,\\[1.4ex]
  \dfrac{4}{N|z|}-\dfrac{2}{N|z|}=\dfrac{2}{NR}, & |z|>r_*.
 \end{cases}
\end{equation*}
Therefore, uniformly on~$[0,T]$,
\begin{equation*}
 \frac12\frac{\dd^2}{\dd u^2}|z|^2
 =(z\cdot z')'
 \ge 2\mathcal H_z+\frac{2}{NR}>0.
\end{equation*}
In particular $u\mapsto|z(u)|^2$ is strictly convex on~$[0,T]$, so for every $a\ge r_*$ the sublevel set $I_a:=\{u\in[0,T]:|z(u)|\le a\}$ is an interval (possibly empty). On~$I_a$ we have $R\le a$, hence $(|z|^2)''\ge 4/(Na)$. If $I_a=[u_-,u_+]$ has midpoint $u_0=\frac12(u_-+u_+)$ and half-length $h=\frac12(u_+-u_-)$, then convexity of $u\mapsto |z(u)|^2-\frac{2}{Na}(u-u_0)^2$ gives
\begin{equation*}
 a^2\ge\frac{|z(u_-)|^2+|z(u_+)|^2}{2}
 \ge |z(u_0)|^2+\frac{2}{Na}h^2
 \ge\frac{2}{Na}h^2,
\end{equation*}
so $|I_a|=2h\le\sqrt{2Na^3}$. Partition~$[0,T]$ into the dyadic shells $S_j:=\{u\in[0,T]:2^j r_*\le R(u)<2^{j+1}r_*\}$ ($j\ge 0$). Since $S_j\subseteq I_{2^{j+1}r_*}$ and $|B_e|=|z|/(NR^3)\le 1/(NR^2)\le 1/(N(2^j r_*)^2)$ on~$S_j$, summing over $a=2^j r_*$ ($j\ge 0$) yields
\begin{align*}
 \int_0^T |B_e(u)|\dd u
 &\le\sum_{j=0}^\infty |I_{2^{j+1}r_*}|\cdot\frac{1}{N(2^j r_*)^2}
 \le\sum_{j=0}^\infty\frac{\sqrt{2N(2^{j+1}r_*)^3}}{N(2^j r_*)^2}\\
 &=\frac{4}{\sqrt{Nr_*}}\sum_{j=0}^\infty 2^{-j/2}
 \lesssim (Nr_*)^{-1/2}=N^{d_f}q_K\pk Q,
\end{align*}
using $r_*=N^{-2d_f}/(Nq_K^2)$ and $N^{d_f}\le\bk$. For the pin itself, $|v(t)|\pk Q$ by~\eqref{eq:radlaw}, and $|y(t)|\le |z(t_1)|+|t-t_1|\,|v(t)|\pk p+\bk^{C_{11}}h_e Q=(1+\bk^{C_{11}})p\pk p=o(Q)$ since $|t-t_1|\le\bk^{C_{11}}h_e$ and $h_e Q=p$. This proves the first line of~\eqref{eq:hardimp}.

\medskip\noindent\emph{Step 4 (Outer impulse tails for $|u-t_1|\ge H_c$).}
Let $d=|u-t_1|\ge H_c$. Integrating $(|z|^2)''\ge 4\mathcal H_z$ twice from~$t_1$ on either side yields
\begin{equation*}
 |z(u)|^2
 \ge |z(t_1)|^2+2\big(z(t_1)\cdot z'(t_1)\big)(u-t_1)+2\mathcal H_z d^2
 \ge 2\mathcal H_z d^2-2d\,|z(t_1)\cdot z'(t_1)|.
\end{equation*}
By~\eqref{eq:hardscales}, $|z(t_1)\cdot z'(t_1)|\pk pQ\pk N^{-17/20}$, whereas $H_c Q^2\gtrsim \bk^{-C}N^{-1/4-3/10}=\bk^{-C}N^{-11/20}$, so $|z(t_1)\cdot z'(t_1)|=o(H_c Q^2)=o(d\mathcal H_z)$. Consequently $|z(u)|^2\gtrsim d^2 Q^2$, i.e.\ $|z(u)|\gtrsim dQ\ge H_c Q\gg p\gg r_*$. Integrating $|B_e(u)|\le 1/(N|z(u)|^2)$ over $d\ge H_c$ gives
\begin{equation*}
 \int_{\{\pm(u-t_1)\ge H_c\}}|B_e(u)|\dd u
 \lesssim\int_{H_c}^\infty\frac{\dd d}{N Q^2 d^2}
 =\frac{1}{N Q^2 H_c}
 =O(H_c),
\end{equation*}
where the last step uses $N Q^2 H_c^2 = N^{1/2}Q^2\gtrsim \bk^{-C}N^{1/2-3/10}=\bk^{-C}N^{1/5}\gg 1$ by~\eqref{eq:hardscales}. This establishes the tail bound in~\eqref{eq:keplerside}. For the true trajectory~$y$, Section~\ref{s:pins}\ref{it:centretime} gives $|t_1-\tau|\le\bk^{C_{11}}h_e\pk N^{-11/20}=o(H_c)$, so $|u-t_1|\ge H_c$ implies $|u-\tau|\ge H_c/2$; hence~\eqref{eq:impulsetail} yields the same $O(1/(NQ^2 H_c))=O(H_c)$ bound for the true impulse tail on $\{u\in[0,s]:|u-t_1|\ge H_c\}$.

\medskip\noindent\emph{Step 5 (Core comparison with the true trajectory on $|u-t_1|\le H_c$).}
Put $x=y-z$ on the maximal subinterval $I_{\mathrm{cmp}}\subseteq[0,s]\cap[t_1-H_c,t_1+H_c]$ containing~$t_1$ on which $|x|\le r/2$ (where $r=|y|$). Throughout~$I_{\mathrm{cmp}}$,
\begin{equation*}
 |z|\ge |y|-|x|\ge \frac{r}{2}\ge\frac{p}{2}>r_*
\end{equation*}
for large~$N$, so the predictor obeys the exact Kepler equation $z''=-2K(z)/N$ on~$I_{\mathrm{cmp}}$. At~$t_1$ we have $x(t_1)=0$ and $x'(t_1)=0$, while on~$I_{\mathrm{cmp}}$ the difference $x''=y''-z''$ splits into the mutual force difference $-2(K(y)-K(z))/N$, the macroscopic field difference $E(u,X_i)-E(u,X_j)$, and the non-mutual force remainders.

Apply the two-centre Gronwall estimate~\eqref{eq:twocentres} with base point $a=t_1$, centre~$\tau$, and single secant weight $b(u)=C/(Nr(u)^3)$ from~\eqref{eq:secantmatrix}:
\begin{itemize}[leftmargin=1.8em,itemsep=0.15em]
 \item The first moment of~$b$ about~$\tau$ is $O(1+\log^+\theta)$ by~\eqref{eq:pmoment}, whose exponential is at most $\theta^C\le N^{Cd_f}\le\bk^{C'}$.
 \item For the first moment about~$t_1$, using $|u-t_1|\le |u-\tau|+|t_1-\tau|$, $|t_1-\tau|\le\bk^{C_{11}}h_e=\bk^{C_{11}}p/Q$, and~\eqref{eq:isolatedscales} ($\int b\dd u\lesssim (Np^2Q)^{-1}$, so $h_e\int b\dd u\lesssim (NpQ^2)^{-1}=\theta\le N^{d_f}$), we obtain
 \begin{equation*}
  \int |u-t_1|b(u)\dd u
  \le \int |u-\tau|b(u)\dd u + |t_1-\tau|\int b(u)\dd u
  \le \bk^C.
 \end{equation*}
 \item On $|u-t_1|\le H_c$, the non-mutual force remainder primitive has oscillation at most $C N^{-3/10}$ by~\eqref{eq:iso} and Proposition~\ref{p:local}\ref{it:large}, while $|E(u,X_i)-E(u,X_j)|\lesssim r(u)\le\bk^C(p+QH_c)$ contributes at most $C\bk^C H_c(p+QH_c)\le C\bk^C(N^{-19/20}+N^{-1/2})$. Hence the total external primitive oscillation is at most
 \begin{equation*}
  C N^{-3/10}+C\bk^C H_c(p+QH_c)\lesssim N^{-3/10}.
 \end{equation*}
\end{itemize}
Inequality~\eqref{eq:twocentres} therefore yields
\begin{equation*}
 \sup_{I_{\mathrm{cmp}}}|x'|\le\bk^C N^{-3/10},\qquad
 \int_{I_{\mathrm{cmp}}}\left|B_e(u)+\frac{K(y(u))}{N}\right|\dd u
 \le\int_{I_{\mathrm{cmp}}} b(u)|x(u)|\dd u
 \le\bk^C N^{-3/10}.
\end{equation*}
Since $x(t_1)=0$, integrating~$|x'|$ gives $|x(u)|\le\bk^C N^{-3/10}d$ for $d=|u-t_1|$. By~\eqref{eq:radlaw}, \ref{it:centretime}, and~\eqref{eq:hardscales}, $r(u)\ge\bk^{-C}(p+Qd)$ with $Q\gtrsim\bk^{-C}N^{-3/20}\gg\bk^C N^{-3/10}$, so $|x(u)|=o(r(u))$. By continuity, the bootstrap $|x|\le r/2$ closes all the way to the endpoints of $[0,s]\cap[t_1-H_c,t_1+H_c]$. Adding the core error $\bk^C N^{-3/10}$ to the two $O(H_c)=O(N^{-1/4})$ tail bounds from Step~4 gives
\begin{equation*}
 \int_0^s\left|B_e(u)+\frac{K(y(u))}{N}\right|\dd u
 \le\bk^C N^{-3/10}+C N^{-1/4}\le N^{-1/8}
\end{equation*}
for large~$N$, completing~\eqref{eq:hardimp}.
\end{proof}

\subsection{Finding separated parts of a tree}\label{s:pack}

In this subsection we record a purely combinatorial packing lemma for chords of a rooted tree. Let $D$ be a rooted tree, and assume all graphs considered here are simple. A \emph{chord} is an edge between two vertices of~$D$ that is not itself a tree edge; its \emph{path} refers to the unique tree path in~$D$ connecting its endpoints, and its \emph{cycle} is the union of the chord and its path. Suppose that the edges of an ambient graph containing~$D$ are each designated as \emph{present} or \emph{absent}, and that the present edges satisfy the conclusion of Proposition~\ref{p:fan}. We shall use only this combinatorial bound, allowing arbitrary graphs with that property. Throughout this subsection, distances are measured in the tree~$D$ by counting edges.

\begin{lemma}\label{l:pack}
For each positive integer~$n$, there exists an integer $K(n,M_0)$ with the following property. Suppose there are at least $K(n,M_0)$ chords whose cycles consist entirely of present edges. Then at least one of the following holds:
\begin{enumerate}[label=\textup{(\alph*)}]
 \item\label{it:short} There exist $n$ vertex-disjoint such cycles, each of length at most~$300$.
 \item\label{it:long} There exists a list of $m\ge 2n$ such chords $z_i w_i$ with the following properties. The tree balls of radius~$32$ centred at the vertices~$z_i$ are pairwise disjoint and contain neither the root nor any~$w_j$. Moreover, in the subtree $U\subseteq D$ spanned by the root and all endpoints $z_i,w_i$, at least $n$ of these balls satisfy the following additional condition: for some integer $b_i\in[2,26]$, the part of~$U$ at distances~$b_i$ through~$b_i+4$ from~$z_i$ consists of between one and five disjoint paths of length four, all of whose vertices have degree two in~$U$, each joining the two boundary levels.
\end{enumerate}
\end{lemma}

\begin{proof}
We establish the dichotomy in four combinatorial steps: an inductive upper bound on short simple present paths, a packing of separated centres for long chords, an independent-set pruning to avoid all opposite endpoints~$w_j$, and a degree-excess pigeonhole argument in the spanned subtree~$U$.

\medskip\noindent\emph{Step 1 (Inductive bound on short simple present paths).}
Set $A=1+299^2 M_0$. For any ordered pair of vertices $(u,v)$ in the ambient graph (allowing $u=v$, in which case a simple path from $u$ to~$u$ means a simple cycle based at~$u$), let $N_j(u,v)$ denote the number of simple present paths from $u$ to~$v$ of length at most~$j$. We prove by induction on~$j$ that
\begin{equation*}
 N_j(u,v)\le A^{j-1}\qquad\text{for all }1\le j\le 300.
\end{equation*}
For $j=1$, simplicity of the graph allows at most one direct edge between $u$ and~$v$ (and none if $u=v$), so $N_1(u,v)\le 1=A^0$.

For $2\le j\le 300$, assume the bound holds for all lengths strictly less than~$j$. Let $\mathcal P$ be a maximal family of internally vertex-disjoint simple present paths from $u$ to~$v$ of lengths in $\{2,\ldots,j\}$. By Proposition~\ref{p:fan}, $|\mathcal P|\le M_0$, and each path in~$\mathcal P$ has at most $j-1\le 299$ internal vertices; hence the set~$W$ of all internal vertices of paths in~$\mathcal P$ obeys $|W|\le 299 M_0$. By maximality of~$\mathcal P$, every non-direct simple present path $\gamma=(w_0,w_1,\ldots,w_\ell)$ from $w_0=u$ to $w_\ell=v$ of length $\ell\in\{2,\ldots,j\}$ meets~$W$ at some internal vertex $w_i=w$ with $i\in\{1,\ldots,\ell-1\}\subseteq\{1,\ldots,j-1\}$. Splitting~$\gamma$ at~$w_i$ decomposes it uniquely into a simple present path from $u$ to~$w$ of length $i\le j-1$ and a simple present path from $w$ to~$v$ of length $\ell-i\le j-i$. Applying the induction hypothesis to both subpaths gives
\begin{align*}
 N_j(u,v)
 &\le 1+\sum_{w\in W}\sum_{i=1}^{j-1} N_i(u,w)\,N_{j-i}(w,v)\\
 &\le 1+|W|(j-1)\cdot A^{i-1}A^{j-i-1}\\
 &\le 1+299^2 M_0\,A^{j-2}
  = 1+(A-1)A^{j-2}
 \le A^{j-1},
\end{align*}
since $|W|(j-1)\le 299 M_0\cdot 299=A-1$ and $1\le A^{j-2}$ for $j\ge 2$.

\medskip\noindent\emph{Step 2 (Bounding short chords and extracting $6n+1$ separated centres).}
Call a chord with an all-present cycle \emph{short} if its cycle has length at most~$300$, and \emph{long} if its cycle has length at least~$301$ (equivalently, its endpoints lie at tree distance at least~$300$). Suppose~\ref{it:short} fails, and choose a maximal vertex-disjoint family~$\mathcal C$ of short cycles of the specified chords. Then $|\mathcal C|\le n-1$, so the union $V(\mathcal C)$ of their vertices satisfies $|V(\mathcal C)|<300n$. By maximality, every short chord's cycle contains at least one vertex $x\in V(\mathcal C)$, and each cycle determines its unique non-tree edge (its chord). Applying Step~1 to simple cycles of length at most~$300$ based at each $x\in V(\mathcal C)$ gives
\begin{equation*}
 \#\{\text{short chords}\}
 \le\sum_{x\in V(\mathcal C)} N_{300}(x,x)
 \le 300n\,A^{299}.
\end{equation*}

Let $S_{\mathrm{long}}$ be the set of all endpoints of the remaining (long) chords, and select a maximal subset $Z\subseteq S_{\mathrm{long}}$ whose elements have pairwise tree distance strictly greater than~$64$:
\begin{equation*}
 \dist_D(z,z')>64\qquad\text{for all distinct }z,z'\in Z.
\end{equation*}
By maximality, the tree balls $B_D(z,64):=\{v\in V(D):\dist_D(v,z)\le 64\}$ ($z\in Z$) cover~$S_{\mathrm{long}}$. No long chord can have both endpoints in the same ball $B_D(z,64)$, since any two vertices in $B_D(z,64)$ lie at tree distance at most $128<300$.

Now fix two distinct centres $z,z'\in Z$ whose radius-$64$ balls are joined by at least one long chord $xy$ with $x\in B_D(z,64)$ and $y\in B_D(z',64)$. By the triangle inequality,
\begin{equation*}
 \dist_D(z,z')
 \ge \dist_D(x,y)-\dist_D(x,z)-\dist_D(y,z')
 \ge 300-64-64=172.
\end{equation*}
On the unique tree path $\pi(z,z')$ in~$D$, mark the vertex~$m$ at distance~$64$ from~$z$ and the vertex~$m'$ at distance~$64$ from~$z'$. Because $\dist_D(z,z')\ge 172>128$, the vertices $z,m,m',z'$ appear in strict order along $\pi(z,z')$. Deleting the edge immediately following~$m$ toward~$m'$ separates~$D$ into two components, with $B_D(z,64)$ lying entirely in the component of~$z$ (every vertex at distance $\le 64$ from~$z$ cannot cross beyond~$m$); symmetrically, $B_D(z',64)$ lies entirely on the $z'$-side of~$m'$. Hence the unique tree path $\pi(x,y)$ in~$D$ passes through~$m$, follows $\pi(m,m')$, and continues from~$m'$ to~$y$. In particular, the two outer tree segments $\pi(m,x)$ and $\pi(y,m')$ are vertex-disjoint and have lengths
\begin{equation*}
 \dist_D(m,x)\le\dist_D(m,z)+\dist_D(z,x)\le 128,\quad
 \dist_D(y,m')\le\dist_D(y,z')+\dist_D(z',m')\le 128.
\end{equation*}
Concatenating $\pi(m,x)$, the chord~$xy$, and $\pi(y,m')$ therefore produces a simple present path from~$m$ to~$m'$ of length at most $2\cdot 128+1=257$, and distinct chords $xy$ produce distinct paths (each path recovers $xy$ as its unique non-tree edge). By Step~1, at most $A^{256}$ long chords join $B_D(z,64)$ and $B_D(z',64)$. Summing over all unordered pairs $\{z,z'\}\subseteq Z$ shows that if $|Z|\le 6n$, then the total number of chords is at most $300n A^{299}+\binom{6n}{2}A^{256}$. Consequently, setting
\begin{equation*}
 K(n,M_0)=1+300n A^{299}+\binom{6n}{2}A^{256}
\end{equation*}
guarantees $|Z|\ge 6n+1$.

\medskip\noindent\emph{Step 3 (Independent selection of $m\ge 2n$ chords).}
Because $\dist_D(z,z')>64$ for distinct $z,z'\in Z$, the radius-$32$ balls $B_D(z,32)$ ($z\in Z$) are pairwise disjoint. In particular, at most one centre $z\in Z$ lies within distance~$32$ of the root~$r_0$. Discard that at most one centre, leaving $M\ge 6n$ centres $z_1,\ldots,z_M$.

Since each $z_i\in S_{\mathrm{long}}$, pick one long chord $z_i w_i$ incident to each~$z_i$, and form a directed graph~$\Gamma$ on $\{1,\ldots,M\}$ by drawing $i\to j$ whenever $w_i\in B_D(z_j,32)$.
\begin{itemize}[leftmargin=1.8em,itemsep=0.15em]
 \item $\Gamma$ has no self-loops, because $\dist_D(z_i,w_i)\ge 300>32$.
 \item Every vertex~$i$ has outdegree at most~$1$, because the balls $B_D(z_j,32)$ are pairwise disjoint.
\end{itemize}
In the underlying undirected simple graph~$\overline{\Gamma}$, every nonempty induced subgraph~$H$ satisfies
\begin{equation*}
 \sum_{i\in V(H)}\deg_H(i)=2|E(H)|\le 2\sum_{i\in V(H)}\deg_\Gamma^+(i)\le 2|V(H)|,
\end{equation*}
so every nonempty induced subgraph has average degree at most~$2$ and therefore contains a vertex of total degree at most~$2$. Repeatedly select a remaining vertex of degree at most~$2$, add it to~$I$, and remove it together with its at most two neighbours (deleting at most~$3$ vertices per round). Starting from $M\ge 6n$ vertices, this produces an independent set~$I$ of size $m=|I|\ge\lceil M/3\rceil\ge 2n$. By construction, the retained chords $\{z_i w_i:i\in I\}$ have pairwise disjoint balls $B_D(z_i,32)$ containing neither the root~$r_0$ nor any~$w_j$ ($j\in I$).

\medskip\noindent\emph{Step 4 (Extracting $n$ clean degree-two bands in $U$).}
Let $U\subseteq D$ be the subtree spanned by~$r_0$ and the $2m$ retained endpoints $\{z_i,w_i:i\in I\}$. Every leaf of~$U$ belongs to this spanning set, so $U$ has at most $2m+1$ leaves. Because $\sum_{v\in U}(\deg_U v-2)=-2$ in any finite tree, separating leaves ($\deg_U v=1$) from vertices of degree $\ge 2$ yields the degree-excess identity
\begin{equation*}
 \sum_{v\in U}(\deg_U v-2)_+=\#\{\text{leaves of }U\}-2\le 2m-1.
\end{equation*}
Write $B_i:=B_D(z_i,32)$ and $E_i:=\sum_{v\in B_i\cap U}(\deg_U v-2)_+$. Since the $m$ balls~$B_i$ are pairwise disjoint, $\sum_{i\in I}E_i\le 2m-1$. Letting $k_{\mathrm{good}}:=\#\{i\in I:E_i\le 3\}$, every remaining index satisfies $E_i\ge 4$, so
\begin{equation*}
 4(m-k_{\mathrm{good}})\le\sum_{i\in I}E_i\le 2m-1
 \quad\Longrightarrow\quad
 k_{\mathrm{good}}\ge\left\lceil\frac{m}{2}\right\rceil\ge n.
\end{equation*}

Fix any of these at least~$n$ balls~$B_i$ with $E_i\le 3$. Because $B_i$ contains neither~$r_0$, nor any~$w_j$, nor any~$z_j$ ($j\ne i$), the centre~$z_i$ is the only possible leaf of~$U$ in~$B_i$. Moreover, each branch vertex ($\deg_U v\ge 3$) in $B_i\cap U$ contributes at least~$1$ to~$E_i$, so there are at most three branch vertices in $B_i\cap U$. Consider the four disjoint five-level bands of distances from~$z_i$:
\begin{equation*}
 \{2,\ldots,6\},\qquad \{7,\ldots,11\},\qquad \{12,\ldots,16\},\qquad \{17,\ldots,21\}
\end{equation*}
(corresponding to $b_i\in\{2,7,12,17\}\subset[2,26]$, all contained inside~$B_i$). By the pigeonhole principle, at least one of these four bands avoids all branch vertices (and~$z_i$ itself), so every vertex of~$U$ at distances $b_i$ through $b_i+4$ from~$z_i$ has $\deg_U v=2$.

Rooting $U\cap B_D(z_i,b_i+4)$ at~$z_i$, every vertex at distance $d\in[1,b_i+3]$ has a unique parent at distance~$d-1$ and $\deg_U v-1\ge 1$ children at distance~$d+1$ (as no leaves exist outside~$z_i$). Inside the band $[b_i,b_i+4]$, every vertex has $\deg_U v=2$, hence exactly one parent and one child in~$U$; therefore the band consists of pairwise disjoint paths of length~$4$ joining level~$b_i$ to level~$b_i+4$, one for each vertex of~$U$ at distance~$b_i$ from~$z_i$. Let $L(b_i)$ be the number of such paths:
\begin{itemize}[leftmargin=1.8em,itemsep=0.15em]
 \item $L(b_i)\ge 1$, since $U$ is connected and $r_0\notin B_i$, so the tree path from~$z_i$ to~$r_0$ crosses level~$b_i$.
 \item Counting branches outward from~$z_i$ across levels $0,1,\ldots,b_i-1$, each vertex at distance $d\in[1,b_i-1]$ replaces $1$ incoming branch by $\deg_U v-1$ outgoing branches (net gain $\deg_U v-2=(\deg_U v-2)_+$ since $\deg_U v\ge 2$), while $\deg_U z_i\le 2+(\deg_U z_i-2)_+$. Thus
 \begin{equation*}
  L(b_i)
  =\deg_U z_i+\sum_{\substack{v\in U\\ 1\le\dist_D(z_i,v)\le b_i-1}}(\deg_U v-2)
  \le 2+\sum_{v\in B_i\cap U}(\deg_U v-2)_+
  =2+E_i\le 5.
 \end{equation*}
\end{itemize}
This verifies~\ref{it:long} and completes the proof.
\end{proof}

\subsection{Volume estimates for a comparison on a tree}\label{s:rough}

We retain the bounded field~$E$ of~\eqref{eq:fieldnorm} with its two bounded spatial derivatives and symmetric spatial derivative ($\nabla E=(\nabla E)^{\mathsf T}$). Constants in these field bounds do not grow with~$N$. In the following path tests let $M_p=\bk^{C_p}$ with any fixed exponent~$C_p$ large enough to absorb the pin, prediction, and speed bounds; thus $\kappa$ is chosen sufficiently small also in terms of~$C_p$. Put
\begin{equation*}
 \eta=N^{-1/20},\qquad \delta=N^{-1/3000}.
\end{equation*}
Here $\delta$ is local to this subsection. The letter~$Q_e$ in the tests denotes an assigned speed, for which we will use~$q_K$ of Lemma~\ref{l:hardpredict}; it is comparable to the original~$Q_e$ for admitting histories.

Let $D$ be a rooted tree with $k$~edges. To each edge~$e$ we associate a \emph{pin}, namely a variable $(t,x,u)\in[-\bar T,T]\times\R^3\times\R^3$, whose geometric meaning is that at time~$t$ the child's phase is obtained from the parent's phase by translation by~$(x,u)$. We integrate over the pins against a product of measures~$\nu_e$ satisfying~\eqref{eq:roughdensity} and supported in the region $|x|,|u|\le M_p$.

We also fix a subset of edges of~$D$, called \emph{hard} edges in this subsection, which we assume form a matching. For each hard edge~$e$ with pin $(t_e,x_e,u_e)$, let~$B_e$ be an integrable vector-valued forcing and let $Q_e\in(0,1]$, both measurable functions of the pin $(t_e,x_e,u_e)$ alone. We assign the forcing $B_i=B_e$ at the child vertex of~$e$ and $B_i=-B_e$ at the parent vertex of~$e$, while setting $B_i=0$ at all vertices not incident to any hard edge. We assume that every hard edge satisfies
\begin{equation}\label{eq:harddata}
 t_e\ge-\delta,\qquad
 |x_e|+|u_e|+\int_{-\bar T}^T |B_e(t)|\dd t\le M_p Q_e
 \qquad(e\text{ hard}).
\end{equation}
On the interior time range $\delta\le t_e\le T-\delta$, we assume further that
\begin{equation}\label{eq:kick}
 \int_{|t-t_e|\ge H_c}|B_e(t)|\dd t\le M_p H_c,\qquad
 \left|V_e^\pm\right|\ge Q_e/M_p,\qquad
 V_e^\pm=u_e+2\int_{t_e}^{t_e\pm H_c} B_e(t)\dd t .
\end{equation}
On this range, we additionally assume that the hard pin measure~$\nu_e$ is invariant under simultaneous rotations of~$(x_e,u_e)$, that~$Q_e$ is rotationally invariant, and that~$B_e$ transforms equivariantly as a vector. Note that this rotational symmetry will hold for the dominating measures used in our relative-phase integrations and imposes no symmetry requirement on the initial density.

Given a fixed root phase at time~$0$, we construct the trajectories $(Z_i,P_i)$ inductively along the tree away from the root by solving the ODE system
\begin{equation*}
 Z_i'=P_i,\qquad P_i'=E(t,Z_i)+B_i(t)
\end{equation*}
forward and backward in time from the phase assigned at each vertex~$i$. We restrict the integration to configurations satisfying $\max_i\sup_{[-\bar T,T]}(|Z_i|+|P_i|)\le M_p$. We emphasize that the auxiliary forces~$B_i$ appear solely as part of a change-of-variables estimate, while the underlying particle dynamics remains~\eqref{eq:physical}.

On each chord to be tested, with endpoints~$z$ and~$w$, we impose the close-encounter condition
\begin{equation}\label{eq:roughclose}
 \min_{[0,T]}|Z_z-Z_w|\le M_p\eta
       \qquad\text{for its endpoints }z,w .
\end{equation}
For a chord whose cycle has length at most~$300$, we impose the following additional restrictions: its tree path contains at most one hard edge, every pin on its tree path satisfies $|x|\le M_p\eta$, and any hard edge $e=ij$ on that path satisfies
\begin{equation}\label{eq:roughsep}
 Q_e|t-t_e|\le M_p|Z_i(t)-Z_j(t)|+M_p\eta
\end{equation}
at some witnessing time $t\in[0,T]$ for~\eqref{eq:roughclose}. In these short-cycle tests, we also require $\sup_{[-\bar T,T]}|P_i|\le M_p$ for every vertex~$i$ of the cycle.

Conceptually, there are two mechanisms by which we extract a small factor. On a short path, we either vary the velocity of an ordinary (nonhard) pin or average over the rotational direction of one of the two effective kick vectors~$V_e^\pm$ in~\eqref{eq:kick}. On a long path, we instead use two ordinary velocities to vary an entire phase-space coordinate, keeping all hard pins fixed.

\begin{proposition}\label{p:rough}
There exists an absolute constant $d_0>0$ with the following properties.
\begin{enumerate}[label=\textup{(\roman*)}]
 \item\label{it:roughone}
 For any single tested chord, the integral of the indicator of the above restrictions is at most $C^k N^{-2d_0}$. The same bound continues to hold when the root phase and the pins in any subtree containing the root are held fixed and the remaining pins are integrated against their original product measure, provided that either the chord path has no edge in that fixed subtree, or there are at least eight edges of the chord path outside that subtree. In particular, the root trajectory itself is recomputed if it depends on a remaining hard pin. Moreover, when there are at least eight exterior path edges, the condition~\eqref{eq:roughclose} alone suffices without the additional short-cycle restrictions, and the fixed subtree may consist of the root alone.
 \item\label{it:roughmany}
 Given an integer $r\ge 1$, suppose there are at least $K(2r,M_0)$ tested chords with present cycles as in Lemma~\ref{l:pack}. Then the integral of the indicator is at most $C^k N^{-2d_0 r}$ for sufficiently large~$N$.
\end{enumerate}

Here $d_0=10^{-5}$, the constants may depend on fixed bounds in~\eqref{eq:roughdensity} and on the field, and $N$ is taken sufficiently large for each fixed~$r$.
\end{proposition}

\begin{proof}
We track powers of~$M_p=\bk^{C_p}$ and logarithms only on a bounded number of edges per tested path; on every other integrated edge we use only the total-mass bound in~\eqref{eq:roughdensity} (costing a factor~$C$ per edge, absorbed into~$C^k$).

\medskip\noindent\emph{Step 1 (Short cycles: time separation and selection of the active edge).}
Consider a single free short cycle whose tree path has $p\in[2,299]$ edges, oriented away from the path vertex nearest the root in one or two outward branches. Exclude configurations in which either:
\begin{itemize}[leftmargin=1.8em,itemsep=0.15em]
 \item two distinct path pin times satisfy $|t_e-t_f|<\delta$; or
 \item the (at most one) hard path pin~$e$ obeys $Q_e<\delta$ or $t_e\notin[\delta,T-\delta]$.
\end{itemize}
Because $\int_{|u|\le M_p}\dd u/|u|=2\pi M_p^2$, integrating the density bound in~\eqref{eq:roughdensity} over $|u|\le M_p$ shows that each time restriction of length $O(\delta)$ costs at most $\bk^C L^C\delta$. Moreover, by~\eqref{eq:harddata}, $Q_e<\delta$ implies $|u_e|\le M_p\delta$, whose $\dd u/|u|$-mass is $2\pi M_p^2\delta^2\le \bk^C\delta$. Summing over the $O(p^2)$ excluded pairs gives total excluded mass at most $C^p\bk^C L^C\delta$.

On the complementary event, let $t\in[0,T]$ witness~\eqref{eq:roughclose} and, if a hard edge is present,~\eqref{eq:roughsep}. Since distinct path pin times are separated by at least $\delta\gg 2\delta^3$, at most one path pin satisfies $|t_f-t|\le\delta^3$. Because $p\ge 2$, at least one outward branch contains an edge with $|t_f-t|>\delta^3$; choose~$f$ to be the \emph{last} (deepest) such edge on that branch. Set $b=t$ if $f$ is terminal on its branch, and otherwise let~$b$ be the pin time of the unique successor of~$f$ on that branch. In the latter case we necessarily have $|b-t|\le\delta^3$ and $|t_f-b|\ge\delta$. We sum over the at most~$p$ choices of~$f$.

\medskip\noindent\emph{Step 2 (Short cycles: ordinary velocity test, rotational kick averaging, and disjoint cycles).}
We split according to whether an ordinary edge can be chosen as~$f$:
\begin{itemize}[leftmargin=1.8em,itemsep=0.25em]
 \item \emph{Case 2a ($f$ is ordinary).} Hold all pins other than~$f$ fixed and vary~$u_f$. The opposite chord endpoint trajectory is fixed, and under $\dd u/|u|$ every Euclidean ball $B(w,r)$ has mass
 \begin{equation*}
  \int_{B(w,r)}\frac{\dd u}{|u|}
  \le\int_{B(0,r)}\frac{\dd u}{|u|}
  =2\pi r^2=O(r^2)
 \end{equation*}
 uniformly in $w\in\R^3$ (by symmetric rearrangement). Applying the unknown-time hitting bound~\eqref{eq:hitcost} with $a=t_f$, $D=\delta^3$, tolerance $M_p\eta$, and speed ceiling $V_*=M_p$ yields conditional cost at most $C^p\bk^C L^C\eta/\delta^3$. (Any pin dependence in the admissible indicator is harmless, because~\eqref{eq:hitcost} uses only the two speed bounds at the velocities that actually admit the hit.)

 \item \emph{Case 2b (the only choice is the unique hard edge $e$).} We first verify that $e$ has a predecessor on its branch. Suppose for contradiction that $e$ had no predecessor. Since $p\ge 2$ and at most one path pin lies within~$\delta^3$ of~$t$, the path would consist solely of~$e$ and one other edge~$g$ with $|t_g-t|\le\delta^3$, whence $|t-t_e|\ge |t_g-t_e|-|t_g-t|\ge\delta-\delta^3$. Because $|x_g|\le M_p\eta$ and all cycle speeds are at most~$M_p$, the separation across~$g$ at time~$t$ is at most $M_p\eta+2M_p|t-t_g|\le M_p(\eta+2\delta^3)$. Combining with~\eqref{eq:roughclose} via the triangle inequality around the triangle formed by $e,g$ and the chord forces the separation across~$e$ at time~$t$ to be at most $2M_p(\eta+\delta^3)$, so
 \begin{equation*}
  M_p|Z_i(t)-Z_j(t)|+M_p\eta\lesssim M_p^2(\delta^3+\eta)\ll \delta(\delta-\delta^3)\le Q_e|t-t_e|,
 \end{equation*}
 contradicting~\eqref{eq:roughsep}.

 Let $j$ be the immediate predecessor of~$e$ on its branch (ordinary since hard edges form a matching). If $t_e$ lies between~$t_j$ and~$b$, then $|t_j-b|\ge |t_j-t_e|\ge\delta>\delta^3$, so keeping the hard pin~$e$ (and all other pins) fixed and varying~$u_j$ applies~\eqref{eq:hitcost} exactly as in Case~2a.

 It remains that $t_j$ and~$b$ lie on the same side of~$t_e$, with sign $\pm\in\{+,-\}$ (meaning $\pm(t_j-t_e)\ge\delta$ and $\pm(b-t_e)\ge\delta$). Hold all pins except $(x_e,u_e)$ fixed. Since the parent enters through~$j$, its entry phase at~$t_j$ and the opposite chord endpoint trajectory are completely fixed. Transport that entry phase from~$t_j$ to~$t_e$ under the smooth field~$E$ alone to obtain $(\widehat x,\widehat v)$. We claim that up to $O(M_p(H_c+\eta))$, the child's phase at time~$b$ coincides with the smooth $E$-evolution from
 \begin{equation}\label{eq:outvelocity}
  (\widehat x,\widehat v+V_e^\pm)\qquad\text{at time }t_e\,.
 \end{equation}
 Indeed, on each leg with additive forcing $\sigma B_e$ ($\sigma=-1$ on the parent leg between $t_j$ and~$t_e$, and $\sigma=+1$ on the child leg between $t_e$ and~$b$), introduce the impulse-corrected velocity
 \begin{equation*}
  \bar P(v)=P(v)+\sigma\int_v^{t_e\pm H_c}B_e(u)\dd u .
 \end{equation*}
 Differentiating yields $\bar P'(v)=P'(v)-\sigma B_e(v)=E(v,Z(v))$ exactly, while~\eqref{eq:harddata}--\eqref{eq:kick} bound the velocity discrepancy by
 \begin{equation*}
  |Z'(v)-\bar P(v)|=\left|\int_v^{t_e\pm H_c}B_e(u)\dd u\right|
  \le
  \begin{cases}
   M_p, & |v-t_e|\le H_c,\\
   M_p H_c, & |v-t_e|>H_c,
  \end{cases}
 \end{equation*}
 since for $|v-t_e|>H_c$ on the $\pm$-side the integration domain lies inside $\{|u-t_e|\ge H_c\}$. Integrating $|Z'-\bar P|$ across either leg (both outer times $t_j,b$ lie at distance $\ge\delta\gg H_c$ from~$t_e$) incurs at most $H_c\cdot M_p+(T+\bar T)M_p H_c\lesssim M_p H_c$, and the endpoint discrepancy $|\bar P-P|$ at both $t_j$ and~$b$ is at most $M_p H_c$. By Gronwall's inequality for the Lipschitz field~$E$, the phase error relative to smooth $E$-evolution is $O(M_p H_c)$ on each leg. Across~$t_e$, the position jump is $|x_e|\le M_p\eta$ and the corrected velocity jump is
 \begin{align*}
  \bar P_{\mathrm{child}}(t_e)-\bar P_{\mathrm{parent}}(t_e)
  &=\big(P_{\mathrm{child}}(t_e)-P_{\mathrm{parent}}(t_e)\big)+2\int_{t_e}^{t_e\pm H_c}B_e(u)\dd u\\
  &=u_e+2\int_{t_e}^{t_e\pm H_c}B_e(u)\dd u=V_e^\pm,
 \end{align*}
 proving the approximation~\eqref{eq:outvelocity}.

 Because $H_c=N^{-1/4}\le\eta=N^{-1/20}$, the $E$-trajectory started from~\eqref{eq:outvelocity} (followed by the fixed successor step if $b\ne t$) hits within $C M_p\eta$ of the opposite chord endpoint. Retain only this necessary approximate hit and the rotation-invariant restrictions, drop all other restrictions, and average the majorant over simultaneous rotations $O\in SO(3)$ of~$(x_e,u_e)$. By~\eqref{eq:kick} and equivariance of~$B_e$, the rotated vector $O V_e^\pm$ is uniform on the sphere of radius $R_e=|V_e^\pm|\ge Q_e/M_p\ge \delta/M_p$. Any Euclidean ball of radius~$r$ intersects this sphere in a set of diameter at most~$2r$, hence inside a spherical cap of chord radius $\min(2R_e,2r)$ and area at most $\min(4\pi R_e^2,\,4\pi r^2)$, whose normalized surface area is at most $\min(1,r^2/R_e^2)\le M_p^2 r^2/\delta^2$. Applying~\eqref{eq:hitcost} at $a=t_e$, $D=\delta^3$, $V_*=CM_p$ with this ball-mass bound yields conditional cost $O(M_p^2\delta^{-2}\cdot\eta\delta^{-3})=O(M_p^2\eta\delta^{-5})$. Combining with the Step~1 exclusion cost gives a total per-cycle bound of
 \begin{equation*}
  C^p\bk^C L^C\big(\delta+\eta\delta^{-5}\big)\le C^p\delta^{1/3},
 \end{equation*}
 since $\eta=N^{-1/20}=\delta^{150}$ gives $\eta\delta^{-5}=\delta^{145}\ll\delta$ and $\bk^C L^C\ll\delta^{-2/3}$.
\end{itemize}

This proves~\ref{it:roughone} for a free short path (since $\delta^{1/3}=N^{-1/9000}\ll N^{-2d_0}=N^{-1/50000}$). For $2r$ vertex-disjoint short cycles from Lemma~\ref{l:pack}\ref{it:short}, hold all off-path pins fixed and integrate the cycles in decreasing order of the tree depth of each cycle's vertex nearest the root. A path pin can affect only its endpoints and their descendants (including the parent for a hard pin); every disjoint cycle meeting those descendants must have its nearest-to-root vertex strictly deeper, since reaching the original depth would force it to intersect the first cycle. Thus the conditional bounds multiply sequentially across the $2r$ cycles, yielding $C^k\delta^{2r/3}\le C^k N^{-2d_0 r}$ after integrating over the off-path pins.

\medskip\noindent\emph{Step 3 (A phase-space cut across four consecutive outward edges).}
Consider four consecutive edges of~$D$ oriented away from the root. Because the hard edges form a matching, at most two of the four edges can be hard, so there exist two ordinary edges $e_1,e_2$ among them that are either adjacent or separated by a single hard edge. Hold all other pins, both times $t_1,t_2$, and both position offsets $x_1,x_2$ fixed. We change variables from the two ordinary velocities $(u_1,u_2)\in\R^3\times\R^3$ to the time-$0$ phase $(Z_c(0),P_c(0))\in\R^6$ of the child vertex of~$e_2$.

Let $M(t_2)=\partial_{u_1}Z_{\mathrm{par}}(t_2)$ and $P(t_2)=\partial_{u_1}P_{\mathrm{par}}(t_2)$ be the $3\times 3$ derivative matrices of the position and velocity of the \emph{parent} of~$e_2$ with respect to~$u_1$, evaluated at a variable time~$t_2$. The parent's trajectory depends on $u_1,t_1$ (and any fixed intervening pin) but is independent of~$t_2$ and~$u_2$. Immediately after the translation $(Z_c(t_2),P_c(t_2))=(Z_{\mathrm{par}}(t_2)+x_2,\,P_{\mathrm{par}}(t_2)+u_2)$, the $6\times 6$ Jacobian is block lower-triangular:
\begin{equation*}
 \frac{\partial(Z_c(t_2),P_c(t_2))}{\partial(u_1,u_2)}
 =\begin{pmatrix} M(t_2) & 0 \\ P(t_2) & I_3 \end{pmatrix}.
\end{equation*}
Flowing back to time~$0$ under the divergence-free vector field $(P,E(t,Z)+B_c(t))$ preserves phase volume, so the absolute Jacobian of $(u_1,u_2)\mapsto(Z_c(0),P_c(0))$ is $|\det M(t_2)|$.

Starting from $(M(t_1),P(t_1))=(0,I)$ at~$t_1$, the variational matrices obey $M'=P$, $P'=RM$ with $R=\nabla E=R^{\mathsf T}$, and pass unchanged across any fixed translation and any fixed additive forcing~$B_i$. Two-sided phase Lipschitz bounds over total time at most~$4T$ give $c^2 I\le M^{\mathsf T}M+P^{\mathsf T}P\le C^2 I$, while differentiating with $R^{\mathsf T}=R$ gives
\begin{equation*}
 (M^{\mathsf T}P-P^{\mathsf T}M)'
 =P^{\mathsf T}P+M^{\mathsf T}RM-M^{\mathsf T}R^{\mathsf T}M-P^{\mathsf T}P=0.
\end{equation*}
Since $M^{\mathsf T}P=P^{\mathsf T}M=0$ at~$t_1$, we have uniformly across the interval
\begin{equation*}
 c^2 I\le M^{\mathsf T}M+P^{\mathsf T}P\le C^2 I,\qquad
 M^{\mathsf T}P=P^{\mathsf T}M.
\end{equation*}

We claim that for fixed $u_1,t_1$, the set $\{t_2\in[-\bar T,T]:\sigma_{\min}(M(t_2))\le\delta\}$ has Lebesgue measure $O(\delta)$. Set $D=1+\|R\|_\infty$ and subdivide $[-\bar T,T]$ into a bounded number of sufficiently short subintervals $[a,a']$. At the left endpoint~$a$, the symplectic identity $M^{\mathsf T}P=P^{\mathsf T}M$ gives
\begin{equation*}
 (P+\mathrm{i}M)^*(P+\mathrm{i}M)
 =P^{\mathsf T}P+M^{\mathsf T}M+\mathrm{i}(P^{\mathsf T}M-M^{\mathsf T}P)
 =P^{\mathsf T}P+M^{\mathsf T}M\ge c^2 I,
\end{equation*}
so $|\det(P(a)+\mathrm{i}M(a))|\ge c^3$. Since $z\mapsto\det(P(a)+zM(a))$ is a cubic polynomial, Lagrange interpolation at $z\in\{0,1,2,3\}$ yields $j\in\{0,1,2,3\}$ with $|\det(P(a)+jM(a))|\gtrsim 1$. On $[a,a']$, put
\begin{equation*}
 \alpha(t_2)=j-D(t_2-a),\qquad
 Q(t_2)=P(t_2)+\alpha(t_2)M(t_2),\qquad
 S(t_2)=M(t_2)Q(t_2)^{-1}.
\end{equation*}
Because $Q'$ is uniformly bounded, taking $a'-a$ sufficiently small ensures $\|Q(t_2)^{-1}\|\lesssim 1$ on all of~$[a,a']$. From $Q^{\mathsf T}M=(P^{\mathsf T}+\alpha M^{\mathsf T})M=M^{\mathsf T}(P+\alpha M)=M^{\mathsf T}Q$, multiplying on the left by $(Q^{-1})^{\mathsf T}$ and on the right by $Q^{-1}$ confirms that $S^{\mathsf T}=S$ is symmetric. Using $M'=P=Q-\alpha M$ and
\begin{equation*}
 Q'=RM+\alpha(Q-\alpha M)-DM=\alpha Q+(R-DI-\alpha^2 I)M,
\end{equation*}
direct differentiation yields the Riccati inequality
\begin{align*}
 S' &= M'Q^{-1}-M Q^{-1}Q'Q^{-1}
     = (I-\alpha S)-S\big(\alpha I+(R-DI-\alpha^2 I)S\big)\\
    &= (I-\alpha S)^2+S(DI-R)S
     \ge (I-\alpha S)^2+S^2
     \ge (1+\alpha^2)^{-1}I,
\end{align*}
where we used $DI-R\ge I$ and the scalar identity $(1-\alpha\lambda)^2+\lambda^2=(1+\alpha^2)\big(\lambda-\frac{\alpha}{1+\alpha^2}\big)^2+\frac{1}{1+\alpha^2}\ge(1+\alpha^2)^{-1}$ on every eigenvalue~$\lambda$ of~$S$. Since $|\alpha|=O(1)$, we have $S'(t_2)\ge c_0 I$ for a fixed constant $c_0>0$. By the min--max principle, each ordered eigenvalue $\lambda_m(S(t_2))$ ($m=1,2,3$) satisfies $\lambda_m(S(t_2))-\lambda_m(S(\tilde t_2))\ge c_0(t_2-\tilde t_2)$ for $t_2>\tilde t_2$. Whenever $|M(t_2)v|\le\delta$ for a unit vector~$v$, putting $w=Q(t_2)v$ gives $|w|\gtrsim 1$ and $|S(t_2)w|=|M(t_2)v|\le\delta$, forcing at least one $\lambda_m(S(t_2))$ into $[-C\delta,C\delta]$. Each eigenvalue spends measure at most $2C\delta/c_0=O(\delta)$ in this window; summing over $m=1,2,3$ and the boundedly many subintervals proves the $O(\delta)$ length bound.

Call the cut \emph{bad} if $\sigma_{\min}(M(t_2))\le\delta$ or $\min(|u_1|,|u_2|)<\delta$, and \emph{good} otherwise. By~\eqref{eq:roughdensity}, integrating the velocity factors over $|u_1|,|u_2|\le M_p$ (integrating $t_2$ at fixed $t_1,u_1$ for the singular-value condition, and using $\int_{|u|<\delta}\dd u/|u|=2\pi\delta^2$ for the small-velocity condition), the bad-cut measure is $O(\bk^C L^C\delta)$. On the good set, we claim that the density relative to $\dd Z_c(0)\dd P_c(0)\,\dd t_1\dd t_2$ and the two position laws is at most
\begin{equation}\label{eq:transfercost}
 \bk^C L^C\delta^{-8}.
\end{equation}
Indeed, partition $\{|u_1|\le M_p\}$ into $O(M_p^3\delta^{-3})$ subcubes of side length $c'\delta$, and write $\Phi(u_1):=Z_{\mathrm{par}}(t_2;u_1)$ at fixed $t_1,t_2,x_1,x_2$. Because $E$ has two bounded spatial derivatives, twice differentiating the flow yields a uniform bound $\|\nabla^2\Phi\|\le C_2$. For any good $u_1$ (so $\sigma_{\min}(\nabla\Phi(u_1))=\sigma_{\min}(M(t_2))>\delta$) and any $\tilde u_1\ne u_1$ in the same subcube, Taylor's formula gives
\begin{equation*}
 |\Phi(\tilde u_1)-\Phi(u_1)|
 \ge |M(t_2)(\tilde u_1-u_1)|-\frac{C_2}{2}|\tilde u_1-u_1|^2
 \ge\left(\delta-\frac{\sqrt{3}}{2}C_2 c'\delta\right)|\tilde u_1-u_1|>0
\end{equation*}
provided $c'<2/(\sqrt{3}C_2)$. Inverting the final time-$t_2\to 0$ flow recovers $(Z_c(t_2),P_c(t_2))$ uniquely from $(Z_c(0),P_c(0))$; then $\Phi(u_1)=Z_c(t_2)-x_2$ uniquely determines~$u_1$ on good inputs in each subcube, and $u_2=P_c(t_2)-P_{\mathrm{par}}(t_2;u_1)$ is then uniquely determined. Multiplying the inverse Jacobian $|\det M(t_2)|^{-1}\le\delta^{-3}$, the velocity density bound $|u_1|^{-1}|u_2|^{-1}\le\delta^{-2}$ in~\eqref{eq:roughdensity}, and the $O(M_p^3\delta^{-3})$ subcube multiplicity yields~\eqref{eq:transfercost}.

\medskip\noindent\emph{Step 4 (Combining cuts across one or more long paths).}
Hold all hard pins fixed throughout this step.
\begin{itemize}[leftmargin=1.8em,itemsep=0.2em]
 \item \emph{Single long path ($\ge 8$ exterior edges):} because the fixed subtree contains the root, the exterior portion of the chord path forms one or two outward segments, so at least four consecutive exterior edges point consistently outwards away from the root. Place one cut there and designate the chord endpoint lying on its child side.
 \item \emph{Many long paths (Lemma~\ref{l:pack}\ref{it:long} with $n=2r$):} select $2r$ of the stated radius-$32$ balls and designate their centres~$z_i$. In each selected ball, place a cut on every length-four path in its degree-two band $[b_i,b_i+4]$. Because every vertex in the band has degree two in~$U$ and the root lies outside the ball, no band vertex can have two children in~$U$ (which would force degree~$\ge 3$), so each length-four path consists of four consecutive parent-to-child edges pointing consistently outwards in the rooted orientation. This produces one group of between $1$ and~$5$ cuts per designated endpoint~$z_i$.
\end{itemize}

By the pigeonhole principle, at least half of the groups either each contain a bad cut or consist entirely of good cuts. Fix a subset of $j$~groups of one kind, with $j=1$ for one chord and $j=r$ for many (the number of choices is absorbed into~$C^k$).
\begin{itemize}[leftmargin=1.8em,itemsep=0.2em]
 \item \emph{Bad-cut branch.} Retain one bad-cut restriction per selected group and discard all close-encounter tests. Integrating deepest cuts first, the bad-cut probability multiplies across the $j$~groups, costing at most
 \begin{equation*}
  C^k\big(\bk^C L^C\delta\big)^j.
 \end{equation*}
 \item \emph{Good-cut branch.} Retain the $j$~designated close-encounter tests~\eqref{eq:roughclose}. Apply~\eqref{eq:transfercost} deepest cut first, uniformly in all upstream phases, and drop restrictions on intervening band vertices (which have no side branches in the subtree spanned by the root and retained endpoints). Each cut detaches a component endowed with a new independent time-$0$ root phase in $\{|Z|,|P|\le M_p\}$, at cost at most $\bk^C L^C\delta^{-8}$ per cut (hence at most $(\bk^C L^C\delta^{-8})^5=\bk^{5C}L^{5C}\delta^{-40}$ per group). Each designated endpoint lies in its own detached component containing no other selected endpoint, since every route out of its ball crosses a cut (or the single cut separates the two endpoints).

 Fixing all other components and pins, the map from this component's new root phase to the designated endpoint phase $(Z_z(t),P_z(t))$ at any given time~$t$ is a composition of volume-preserving flows and fixed translations, hence injective with Jacobian~$1$. Cover $[0,T]$ by $O(\eta^{-1})$ grid times~$t_m$ of spacing~$\eta$; by the speed bound $|P_i|\le M_p$,~\eqref{eq:roughclose} forces $|Z_z(t_m)-Z_w(t_m)|\le 3M_p\eta$ at some~$t_m$. At fixed~$t_m$, this position ball and the velocity bound $|P_z(t_m)|\le M_p$ have joint phase volume at most $C(M_p\eta)^3 M_p^3=C M_p^6\eta^3$; summing over the $O(\eta^{-1})$ grid times costs $C M_p^6\eta^2$ per designated endpoint. Each remaining detached root (at most four per group) contributes volume at most $C M_p^6$. Multiplying across the $j$~groups gives
 \begin{equation*}
  C^k\big(\bk^C L^C\delta^{-40}\eta^2\big)^j.
 \end{equation*}
\end{itemize}
Since $\eta=N^{-1/20}=\delta^{150}$, we have $\delta^{-40}\eta^2=\delta^{260}\ll\delta$, so both branches are bounded by $C^k\delta^{j/2}$. Because $d_0=10^{-5}$ satisfies $\delta^{1/2}=N^{-1/6000}\ll N^{-2d_0}=N^{-1/50000}$, absorbing the group choices and unused pin masses into~$C^k$ and combining with Step~2 and Lemma~\ref{l:pack} completes the proof of both~\ref{it:roughone} and~\ref{it:roughmany}.
\end{proof}

\subsection{Applying the tree comparison}\label{s:treecompare}

Use Section~\ref{s:vol} with a forest root in~$A$ when using the enlarged graph of Lemma~\ref{l:grow}, and impose the regularity and symmetry assumptions of Section~\ref{s:rough} on~$E$. Set $d_0=10^{-5}$ and take~$\alpha_0$ from Section~\ref{s:paths}. A \emph{tested chord} is an edge of $H\setminus D$ with weight at least~$N^{-\alpha_0}$. Where required on short paths, impose the same lower bound and~\eqref{eq:pointscale} on path edges in the witnessing histories. For now use the measures without either single-edge replacement. The next estimates concern the integral in~\eqref{eq:vol} before its outside factors.

\begin{proposition}\label{p:usecoarse}
Suppose that~$H$ contains a tested chord, with the preceding path requirements if its path has fewer than eight edges. Then the integral of the indicator of the admitting configurations against $\dd z\prod_{e\in D}\dd\nu_e$ is at most
\begin{equation}\label{eq:useone}
 C^k N^{13\nu_1 G-d_0}.
\end{equation}
In the enlarged case with~$A$, for a tested chord outside~$A$ satisfying those same path requirements if its path has fewer than eight edges, the same bound holds with the absolute root measurement and the pins in $D\cap A$ fixed, integrating only over the pins outside~$A$. For this conditional assertion, we take the absolute root time to be fixed by the pins in~$A$ or equal to zero. Moreover, one may replace~$G$ in the exponent by the number of distinguished edges among the integrated pins.

Suppose further that there are at least $K(2r,M_0)$ chords with present cycles as in Lemma~\ref{l:pack} (all weights on the cycles being at least~$N^{-\alpha_0}$), and require~\eqref{eq:pointscale} on their path edges together with the property of Proposition~\ref{p:fan}. Then the full integral, including the root, is at most
\begin{equation}\label{eq:usemany}
 C^k N^{13\nu_1 G-rd_0}.
\end{equation}
Here the constant~$C$ in both estimates may depend on all fixed parameters, and we require $\delta_*<1/100$ and $k_{\mathrm{lim}}\ge 302$.
\end{proposition}

\begin{proof}
We verify the hypotheses of Section~\ref{s:rough} on admitting histories, establish uniform proximity between true and comparison trajectories, and transfer the chord tests to Proposition~\ref{p:rough}.

\medskip\noindent\emph{Step 1 (Hard edges and verification of~\eqref{eq:harddata}--\eqref{eq:kick}).}
Fix the subset of \emph{hard} edges incident to~$V$---those with $w_e>N^{7/10}$---at combinatorial cost at most~$2^k$. By~\eqref{eq:outside} and~\eqref{eq:inside} every such edge lies in~$H$, and by~\eqref{eq:smalltree} they form a matching (two adjacent hard edges would form a two-edge tree of weight $>N^{7/10+7/10}=N^{7/5}>N^{1+\delta_*}$, since $\delta_*<1/100$). Moreover, every hard edge is a nonpaired forest edge in~$D$: \eqref{eq:fusescale} excludes distinguished edges, while Proposition~\ref{p:reduce}\ref{it:unsync} would require an adjacent cycle edge at least as heavy, contradicting the matching property.

On each hard pin, construct $(q_K,B_e)$ via Lemma~\ref{l:hardpredict} from that pin alone, undoing any negative-time shear. The hypotheses of Lemma~\ref{l:hardpredict} follow from Proposition~\ref{p:local}, \eqref{eq:radlaw}, and Section~\ref{s:pins}\ref{it:centretime}, whose bounds on $p,Q$ give $h_e\pk N^{-11/20}$ and $t_e\ge -\bk^{C_{11}}h_e\ge -N^{-1/3000}=-\delta$. Consequently,~\eqref{eq:hardimp} verifies~\eqref{eq:harddata}, and~\eqref{eq:keplerside} verifies~\eqref{eq:kick} (since $V_e^\pm=z_e'(t_e\pm H_c)$ on the interior range $[\delta,T-\delta]$). Restrict the dominating upper measure only to these single-pin conditions and the rotation-invariant starting conditions $z(t_1)\ne 0$, $\mathcal H_z>0$, and $|z(t_1)|>r_*$. By $O(3)$-equivariance in Lemma~\ref{l:hardpredict}, this preserves simultaneous rotation invariance of the hard pin measure in $(x_e,u_e)$, while all remaining history-dependent restrictions stay inside the integrand.

\medskip\noindent\emph{Step 2 (Comparison-trajectory accuracy).}
Start the comparison paths $(Z_i,P_i)$ of Section~\ref{s:rough} from the measured root phase at its anchor. We verify that on every admitting history,
\begin{equation}\label{eq:roughaccurate}
 \max_{i\in V}\sup_{[-\bar T,s]}
 \big(|X_i-Z_i|+|V_i-P_i|\big)\le N^{-1/10}.
\end{equation}
First, at each vertex $i\in V$, combine~\eqref{eq:remainder} (controlling non-strong neighbours), the prediction error~\eqref{eq:hardimp} ($\le N^{-1/8}$) for the unique hard edge (if any) incident to~$i$, and the impulse of every other strong neighbour:
\begin{itemize}[leftmargin=1.8em,itemsep=0.15em]
 \item For a nonbinary, nonhard strong neighbour ($w_e\le N^{7/10}$), \eqref{eq:trace} yields $I_e\lesssim L^{1/2}(w_e/N)^{1/2}\le L^{1/2}N^{-3/20}$.
 \item For a binary strong neighbour, the radius bound in~\eqref{eq:tracked} directly gives $I_e\lesssim S\bk^{40}\ll N^{-3/20}$.
\end{itemize}
Summing over the boundedly many strong neighbours of~$i$ yields
\begin{equation*}
 \sup_{0\le t\le s}\left|\int_0^t
 \big(V_i'(u)-E(u,X_i(u))-B_i(u)\big)\dd u\right|
 \lesssim N^{-1/8}+L^{1/2}N^{-3/20}
 \lesssim N^{-1/8}.
\end{equation*}
Now apply the path propagation estimate from the proof of Proposition~\ref{p:restore}, starting from zero error at the root. Along any root-to-vertex path in~$D$, there are $O(L)$ transfers of total length at most $(C_{10}+4)T$ by Section~\ref{s:pins}\ref{it:pathvar}. Crossing errors vanish at ordinary pins, are at most $O(P_0)$ on restored bridges, and are at most $O(\bk^C S_0)$ on paired edges by~\eqref{eq:fusescale}, \eqref{eq:radlaw}, and~\eqref{eq:tracked}. On negative times we use free motion and translate at $t=0$ with the unsheared pin. Summing the propagated error gives
\begin{equation*}
 O\big(L(N^{-1/8}+P_0+\bk^C S_0)\big)\le N^{-1/10}
\end{equation*}
for large~$N$, proving~\eqref{eq:roughaccurate}. Boundedness of~$E$ and~\eqref{eq:harddata} bound all comparison trajectories by~$\bk^C$ through time~$T$; we choose $C_p$ large enough that $M_p=\bk^{C_p}$ absorbs all these bounds.

\medskip\noindent\emph{Step 3 (Transferring chord tests and root/conditional setup).}
Each tested chord ($w_e\ge N^{-\alpha_0}$) satisfies $r(t)\le N^{-1/5}$ at some time $t\in[0,s]$ by~\eqref{eq:outreach} and the definition of~$q$. Combining with~\eqref{eq:roughaccurate} gives $|Z_z(t)-Z_w(t)|\le N^{-1/5}+2N^{-1/10}\le M_p\eta$ (since $\eta=N^{-1/20}$), establishing~\eqref{eq:roughclose}. On any short cycle satisfying the path hypotheses:
\begin{itemize}[leftmargin=1.8em,itemsep=0.15em]
 \item \eqref{eq:pointscale} gives $|x_e|\le N^{-1/5}\le M_p\eta$ on every path edge, even including bridge or paired translation errors.
 \item At most one path edge is hard: two hard edges on a path of length at most~$300$ (with $k_{\mathrm{lim}}\ge 302$) whose other edges all obey $w_e\ge N^{-\alpha_0}$ would form a tree of weight at least $N^{14/10-300\alpha_0}>N^{1+\delta_*}$, violating~\eqref{eq:smalltree}.
 \item On any hard path edge $e=ij$, \eqref{eq:radlaw} and Section~\ref{s:pins}\ref{it:centretime} give $q_K|t-t_e|\le\bk^C|X_i(t)-X_j(t)|$ for all $t\in[0,s]$, so~\eqref{eq:roughaccurate} implies
 \begin{equation*}
  q_K|t-t_e|
  \le\bk^C\big(|Z_i(t)-Z_j(t)|+2N^{-1/10}\big)
  \le M_p|Z_i(t)-Z_j(t)|+M_p\eta,
 \end{equation*}
 verifying~\eqref{eq:roughsep} at the chord witness time~$t$.
\end{itemize}

For fixed pins, the map from the root measurement to the comparison phase at time~$0$ preserves volume and sends the admitting set into volume at most~$\bk^C$. For the conditional assertion with~$A$, both the root measurement and its anchor time are fixed, and every hard edge incident to the root lies in~$A$ by Section~\ref{s:reduce}\ref{it:growone}, so the root's comparison phase at time~$0$ is completely fixed as well. By Proposition~\ref{p:reduce}, the exterior chord path either avoids $D\cap A$ or contains at least eight exterior edges; in the latter case only~\eqref{eq:roughclose} is needed by Proposition~\ref{p:rough}\ref{it:roughone}, just as for an unrestricted long path with fixed subtree reduced to the root.

\medskip\noindent\emph{Step 4 (Conclusion via Proposition~\ref{p:rough}).}
On each integrated distinguished edge, dominate either admissible density by~\eqref{eq:slowpin}, paying $N^{13\nu_1}$ to obtain~\eqref{eq:roughdensity}. For history-dependent tests, sum over at most~$2^G$ chord sets and declare only their cycles present in Lemma~\ref{l:pack}; the property of Proposition~\ref{p:fan} is inherited, so the packed cycles or balls can be fixed before integration. Applying Proposition~\ref{p:rough}\ref{it:roughone} and~\ref{it:roughmany} (which gain $N^{-2d_0}$ and $N^{-2d_0 r}$) yields~\eqref{eq:useone} and~\eqref{eq:usemany}, absorbing the combinatorial choices into~$C^k$ and the $\bk^C$ root volume into the extra $N^{d_0}$ slack.
\end{proof}

\subsection{A cycle through one prescribed pair}\label{s:singlechord}

The following additional estimate avoids the loss of a fixed power at the smallest probability thresholds. The prescribed pair has not been enlarged to a maximal graph. Thus a triangle through this pair can leave just one free edge of the tree. We will use the direction of a displacement of the pair itself in this case.

\begin{proposition}\label{p:singlechord}
Suppose $H$ is selected with a single specified edge~$h$ of type~\ref{it:starmeasure} or~\ref{it:depthmeasure}. Use the unrooted reduction of Section~\ref{s:reduce}, and assume that no other distinguished edge occurs in~$H$. If there is at least one chord, then with the point restrictions of Lemma~\ref{l:goodtimes} the integral of the admitting configurations in~\eqref{eq:vol} is bounded by
\begin{equation}\label{eq:singlegain}
 C^k N^{-d_0}\|\nu_h\|\,.
\end{equation}
The mass is taken for the corresponding single-edge measure, with the class~$q$ fixed in case~\ref{it:depthmeasure}.
\end{proposition}

\begin{proof}
Fix a chord and the set of hard edges incident to~$V$, as in Proposition~\ref{p:usecoarse}. All cycle edges are present by the single-edge conclusion of Section~\ref{s:reduce}. Write $h=ii'$.

\medskip\noindent\emph{Step 1 (Rerooting at $h$ and reduction to a single free edge).}
At fixed pins, change the root measurement variable to the comparison phase at time~$0$ of vertex~$i$. Because this map is a composition of smooth flows with fixed additive forces and fixed phase translations, it is a volume-preserving bijection of phase space; in particular either endpoint of~$h$ may serve as~$i$. Reorient the comparison tree at this new root~$i$: crossing a pin in reverse negates both offsets $(x_e,u_e)$, and because a hard force~$B_e$ changes sign under simultaneous negation $(x_e,u_e)\mapsto(-x_e,-u_e)$, the additive vertex forcings~$B_v$ are unchanged. This rerooting takes place solely inside the comparison-variable integral; under the compact convention of Section~\ref{s:vol}, the new admitting sets are preimages of the original compact projections under the Borel inverse root map, while the original measurement times, forest, charts, determinant orientations, and anchor of any paired edge remain fixed.

Fix the new root phase at~$i$ and the pin of~$h$. No other hard edge can be incident to~$h$: indeed $w_h\ge N^{1/3-o(1)}$ for a passage by~\eqref{eq:boosted}, and $w_h\ge N^{1/3}\bk^{-4}/(A_0 L)$ for a binary, so an adjacent hard edge ($w>N^{7/10}$) would create a two-edge tree of weight $>N^{31/30-o(1)}>N^{1+\delta_*}$, violating~\eqref{eq:smalltree}. Hence the comparison trajectories on both endpoints $i,i'$ are completely determined by the fixed root and pin of~$h$, the admitting root volume is at most~$\bk^C$, and the comparison accuracy~\eqref{eq:roughaccurate} still holds (even for a binary~$h$ translated at its assigned time by its measured offset at a different anchor).

We now split according to the chord's tree path in~$D$:
\begin{itemize}[leftmargin=1.8em,itemsep=0.2em]
 \item \emph{Path avoids~$h$ or has $\ge 8$ edges outside~$h$:} Proposition~\ref{p:rough}\ref{it:roughone} applies directly with fixed subtree~$\{h\}$ (using no upper density on~$h$), yielding~\eqref{eq:singlegain} after integrating the $\bk^C$ root volume and~$\dd\nu_h$.
 \item \emph{Path contains~$h$ together with $1$ to $7$ other edges:} all other path edges are ordinary by~\eqref{eq:smalltree}, since a hard edge on this path of length at most~$8$ would produce a tree of weight at least $N^{1/3+7/10-7\alpha_0-o(1)}>N^{1+\delta_*}$ (with room for the binary loss).
 \item \emph{Subcase with $2$ to $7$ ordinary edges:} exclude pairs of ordinary path pin times closer than $\delta=N^{-1/3000}$, at cost $C^k\bk^C L^C\delta$. The remaining pins extend outwards along one or two branches from~$h$, so at any witnessing time~$t$ at least one ordinary pin lies farther than~$\delta^3$ from~$t$. Varying the velocity of the last such pin on its branch (keeping all other pins fixed) as in the ordinary case of Proposition~\ref{p:rough} costs $C^k\bk^C L^C\eta/\delta^3$. Both bounds yield~\eqref{eq:singlegain}.
\end{itemize}

\medskip\noindent\emph{Step 2 (One free edge: triangle geometry and the tube inequality~\eqref{eq:triangletube}).}
It remains that the cycle is a triangle consisting of $h=ii'$, one ordinary tree edge $f=il$, and the chord~$i'l$. Choose~$i$ as the new root, orient~$u_f$ as $l$~minus~$i$, and put
\begin{equation*}
 \Delta=N^{-1/100},\qquad u_*=N^{-1/1000},\qquad p_*=N^{-0.48}.
\end{equation*}
By~\eqref{eq:outreach} (and projection of a negative time if needed), pick a true chord witness $t\in[0,s]$ satisfying
\begin{equation}\label{eq:thirdhit}
 r_{i'l}(t)q_{i'l}(t)\le N^{-1/2+\alpha_0}.
\end{equation}
If $|t-t_f|>\Delta^2$, apply~\eqref{eq:hitcost} to the comparison trajectory at~$l$ with tolerance~$M_p\eta$ and gap~$\Delta^2$; this costs $C^k\bk^C L^C\eta/\Delta^2=C^k\bk^C L^C N^{-3/100}\ll N^{-d_0}$. Assume henceforth that $d':=|t-t_f|\le\Delta^2$.

Exclude $|u_f|<u_*$, $|t_f|\le\Delta$, and (when $h$ is a passage) $|t_f-t_h|\le\Delta$; by~\eqref{eq:roughdensity}, these exclusions cost $C^k\bk^C L^C(u_*^2+\Delta)\ll N^{-d_0}$. On the remaining set, since $t\ge 0$ and $|t-t_f|\le\Delta^2<\Delta<|t_f|$, we necessarily have $t_f>0$. Moreover,~\eqref{eq:pointscale} and $w_f\ge N^{-4\alpha}$ give
\begin{equation*}
 \widehat r_f(t_f)\widehat q_f(t_f)\le N^{-1/2+d_2+2\alpha},\qquad
 \widehat q_f(t_f)\gtrsim u_*,
\end{equation*}
also when $f$ is a bridge (since $P_0=o(u_*)$). Dividing yields $|X_l(t_f)-X_i(t_f)|\le p_*$ (since $N^{-1/2+d_2+2\alpha}/u_*\ll N^{-0.48}$) and $V_l(t_f)-V_i(t_f)=u_f+O(P_0)$.

Next, no hard edge is incident to~$l$: a hard edge from~$l$ to a fourth label together with $f,h$, or a hard chord~$i'l$ together with~$h$, would violate~\eqref{eq:smalltree}. Consequently:
\begin{itemize}[leftmargin=1.8em,itemsep=0.15em]
 \item at~$l$, the force remainder primitive after subtracting~$E$ is $O(N^{-1/8})$ by the proof of~\eqref{eq:roughaccurate};
 \item at $i,i'$, the errors after retaining the mutual force on~$h$ are $O(N^{-1/2+\lambda_*})$ by~\eqref{eq:otherprimitive} and~\eqref{eq:Ptestloc};
 \item on the whole prefix,
 \begin{equation*}
  |v_h|+I_h\le\bk^C Q_h,\qquad
  r_h(t_f)\ge\bk^{-C}Q_h\Delta.
 \end{equation*}
 Indeed, for a binary this follows from~\eqref{eq:tracked}, while for a passage it follows from~\eqref{eq:radlaw} and $|t_f-t_h|>\Delta$, using $|t_h-\tau_h|\lesssim h_h=p_h/Q_h$ by~\eqref{eq:newtime} and the traverse bound, so that $|t_f-t_h|\lesssim |t_f-\tau_h|+p_h/Q_h$ and hence $r_h(t_f)\ge\bk^{-C}(p_h+Q_h|t_f-\tau_h|)\ge\bk^{-C}Q_h\Delta$.
\end{itemize}

Because~\eqref{eq:thirdhit} gives $r_{i'l}(t)\le N^{-1/5}$, applying the triangle inequality across the interval of length $d'\le\Delta^2$ between $t_f$ and~$t$ (where all velocities are $O(\bk^C)$) yields
\begin{align*}
 \bk^{-C}Q_h\Delta
 \le r_h(t_f)
 &\le |X_i(t_f)-X_l(t_f)|+|(X_l-X_{i'})(t_f)-(X_l-X_{i'})(t)|+r_{i'l}(t)\\
 &\le p_*+\bk^C d'+N^{-1/5}
 \lesssim\bk^C\Delta^2,
\end{align*}
which forces $Q_h\le\bk^C\Delta$. Throughout the intervening interval between $t_f$ and~$t$, decomposing $V_l-V_{i'}=(V_l-V_i)+v_h$ and using the preceding primitive bounds shows that $V_l-V_{i'}$ differs from~$u_f$ by at most
\begin{equation*}
 C\big(d'+N^{-1/8}+P_0\big)+\bk^C Q_h=o(u_*)\,.
\end{equation*}
In particular $q_{i'l}(t)\gtrsim u_*$, so~\eqref{eq:thirdhit} sharpens to $r_{i'l}(t)\le p_*$. Writing $y_h=X_i-X_{i'}$ and integrating $(X_l-X_{i'})'=V_l-V_{i'}$ between $t_f$ and~$t$ gives
\begin{equation*}
 \big(X_l(t)-X_{i'}(t)\big)-\big(X_l(t_f)-X_i(t_f)\big)-y_h(t_f)
 =(t-t_f)u_f+\int_{t_f}^t\big(V_l(u)-V_{i'}(u)-u_f\big)\dd u,
\end{equation*}
and hence the triangle-tube inequality
\begin{equation}\label{eq:triangletube}
 |y_h(t_f)+(t-t_f)u_f|
 \le 2p_*+C d'\big(d'+N^{-1/8}+\bk^C Q_h\big),\qquad
 d'\ge\bk^{-C}Q_h\Delta .
\end{equation}
Here the lower bound on~$d'$ follows from $r_h(t_f)\ge\bk^{-C}Q_h\Delta$, $Q_h\ge S=N^{-1/3}$ (so $Q_h\Delta\ge N^{-1/3-1/100}\gg 2p_*$), and the fixed bound $|u_f|\le C$ for ordinary pin velocities in Section~\ref{s:vol} (including the bridge error when present).

\medskip\noindent\emph{Step 3 (Dependence on $u_f$ and uniform line-tube volume).}
Hold fixed all times, position offsets, and other velocity offsets, as well as the new root. Compare any two admitting histories corresponding to different values of~$u_f$ (with no common exterior data assumed). Because the comparison trajectories at $i,i'$ depend only on the fixed root and pin of~$h$, they coincide between the two histories; by~\eqref{eq:roughaccurate}, the corresponding true positions differ by at most $2N^{-1/10}$ on the common prefix. Moreover, the true relative phases on~$h$ agree identically at the anchor for a binary, or at~$t_h$ for a passage.

We claim that the true relative separation at~$t_f$ obeys
\begin{equation}\label{eq:relativeprecision}
 |y_h(t_f)-\tilde y_h(t_f)|
 \le\bk^C\big(N^{-1/2+\lambda_*}+Q_h N^{-1/10}\big)\,.
\end{equation}
\begin{itemize}[leftmargin=1.8em,itemsep=0.15em]
 \item For a binary~$h$, \eqref{eq:relativeprecision} follows directly from~\eqref{eq:relativedifference} on the common chart (zero initial relative error and centre error $O(N^{-1/10})$).
 \item For a passage~$h$, both initial scales are comparable to the same dyadic~$q\asymp Q_h$. Writing $E(u,X_i)-E(u,X_{i'})=\big(\int_0^1\nabla E(u,X_{i'}+\theta y_h)\dd\theta\big)y_h$ and taking the difference with $(\widetilde X_i,\widetilde X_{i'})$, boundedness of $\nabla^2 E$ on the two segments shows that the difference of the relative field terms equals a bounded matrix times $(y_h-\tilde y_h)$ plus $O(\bk^C q N^{-1/10})$. Apply~\eqref{eq:twocentres} with zero relative phase error at~$t_h$ to the coefficient $2k_h+C$, dominated in measure by $C(\dd D_h+\dd\widetilde D_h+\dd t)$. Both moments about~$t_h$ are bounded by~$\bk^C$, and each moment about the corresponding minimum is $O(1+\log^+\theta_h)$ as in~\eqref{eq:freeresp}; together with the $O(N^{-1/2+\lambda_*})$ external remainders at $i,i'$, this proves~\eqref{eq:relativeprecision} for passages as well.
\end{itemize}

Finally, if the fixed section admits a witness, choose any one reference vector $y_h^*(t_f)$. Using $d'\ge\bk^{-C}Q_h\Delta$ and $Q_h\ge S=N^{-1/3}$ together with~\eqref{eq:relativeprecision}, we obtain
\begin{align*}
 \frac{|y_h(t_f)-y_h^*(t_f)|}{d'}
 &\le\bk^C\left(\frac{N^{-1/2+\lambda_*}}{Q_h\Delta}+\frac{N^{-1/10}}{\Delta}\right)
  \le\bk^C\big(N^{-1/6+1/100+\lambda_*}+N^{-9/100}\big)
  =o(N^{-0.02}),\\
 \frac{2p_*}{d'}
 &\le\bk^C N^{-0.48+1/3+1/100}=\bk^C N^{-41/300}=o(N^{-0.007}),\\
 d'+N^{-1/8}+\bk^C Q_h
 &\le\bk^C\Delta=\bk^C N^{-1/100}=o(N^{-0.007}).
\end{align*}
Dividing~\eqref{eq:triangletube} by~$d'=|t-t_f|$ and replacing $y_h(t_f)$ by~$y_h^*(t_f)$ therefore yields
\begin{equation*}
 \left|u_f+\frac{y_h^*(t_f)}{t-t_f}\right|
 \le\frac{|y_h(t_f)-y_h^*(t_f)|+2p_*}{d'}+C\big(d'+N^{-1/8}+\bk^C Q_h\big)
 \le N^{-0.007},
\end{equation*}
placing every admitting~$u_f$ within Euclidean distance~$N^{-0.007}$ of the fixed line $\R\,y_h^*(t_f)$ through the origin. Inside the bounded velocity range $\{|u_f|\le C\}$, this tube is covered by $O(N^{0.007})$ balls of radius~$2N^{-0.007}$, each having $\dd u/|u|$-mass $O(N^{-0.014})$, for a total $\dd u/|u|$-mass of $O(N^{-0.007})$. Because this bound is uniform across the section, no measurable selection of the reference vector~$y_h^*(t_f)$ is needed. Combining all cases with~\eqref{eq:roughdensity}, the $\bk^C$ root volume, and~$\|\nu_h\|$ proves~\eqref{eq:singlegain}, since every gained exponent ($1/3000$, $1/1000$, $3/100$, $0.007$) strictly exceeds $d_0=10^{-5}$ with room to absorb the boundedly many factors $\bk^C L^C$.
\end{proof}

\section{Probability of the first failures}\label{sec:prob}

This section closes the bootstrap on $[0,T]$ by bounding the probability of every first failure.
\begin{itemize}[leftmargin=1.8em,itemsep=0.15em]
 \item \emph{Counting and initialization (Section~\ref{s:count}):} fix rank and exponent budgets, sum tree weights across all sizes via Lemma~\ref{l:treesum} and the summation rule, and verify strict control at $s=0$ (Proposition~\ref{p:start}).
 \item \emph{Stopping time and global graph sums (Sections~\ref{s:plain}--\ref{s:singles}):} define the Borel stopping time $s$ via an auxiliary separation cutoff, cancel omitted chord weights (Lemma~\ref{l:chordfactor}), and bound failures of the rank sums $Z_g$ (Proposition~\ref{p:plain}) and single-pair binary/passage tests (Proposition~\ref{p:singles}).
 \item \emph{Local tests and cycle primitives (Sections~\ref{s:specified}--\ref{s:lag}):} reduce specified-subgraph failures to bounded-dimensional pin integrals (Proposition~\ref{p:seedprob}), prove the velocity and repeated-approach bounds (Propositions~\ref{p:velocitytests}--\ref{p:repeatloc}), and establish the separated-time cycle integral (Lemma~\ref{l:lag}) used in the remaining cycle and interval tests of this section.
\end{itemize}

\subsection{Counting and the initial time}\label{s:count}

The pin masses cost $O(1/A_0)$ per edge; at sizes comparable to $\log N$, this exponential loss could exhaust our power gains. Using~\eqref{eq:retainu}, we sum over all graph sizes at any fixed $A_0>0$, working on the time interval where~\eqref{eq:fieldnorm} holds.

\subsubsection{Ranks, powers, and counting conventions}

Take $d_0,\alpha_0$ as in Section~\ref{s:treecompare} and $M_0$ from Proposition~\ref{p:fan}. Choose an integer $r_*$ satisfying $r_* d_0\ge 40$, and set
\begin{equation*}
 K_h = 100 + K(2r_*,M_0),\qquad
 K_* > \frac{10^4 K_h}{d_0},\qquad
 \frac{4}{K_*} < \alpha_0 .
\end{equation*}
The integers $G,R$ in~\eqref{eq:threshold} are independent of $\delta$, and the restriction on $\alpha$ in Section~\ref{s:dominant} is uniform in $0<\delta<1/10$. Impose also
\begin{equation}\label{eq:costsmall}
 G(\zeta+24\lambda+13\nu_1)<\frac{d_0}{100},\qquad
 4\alpha<\alpha_0,\qquad
 \delta_*<\frac{a}{100},\qquad
 0<\delta<\delta_* .
\end{equation}
The fixed tree sizes in~\eqref{eq:smalltree} are taken sufficiently large for all preceding arguments, including~\eqref{eq:largertree} and Proposition~\ref{p:bulk}. Any further smallness conditions needed below are recorded in order of choice at the end.

For a graph with $k$ edges, $n$ vertices, and rank below $G$, the number of discrete choices---including the data of Proposition~\ref{p:coordinates} and an optional bounded subgraph with boundedly many marks---is at most
\begin{equation}\label{eq:countchoices}
 C'(1+k)^{C'} C^k N^n\,.
\end{equation}
This count breaks down into five parts:
\begin{itemize}[leftmargin=1.8em,itemsep=0.15em]
 \item \emph{Spanning tree and vertex labels:} a rooted ordered spanning tree on $n$ vertices is encoded by a depth-first traversal of $2(n-1)$ steps, yielding at most $\binom{2n-2}{n-1}\le 4^{n-1}$ shapes, together with at most $N^n$ vertex labellings.
 \item \emph{Bounded-rank discrete data:} given a labelled spanning tree, the chords (at most $G$ pairs of vertices), the at most $2G$ removals with their rules, order, and stages, the roots, marks, distinguished edges, pairings, and optional bounded subgraph cost a polynomial $C'(1+k)^{C'}$ depending only on the fixed bounds and parameter lists.
 \item \emph{Pruning, matching, and orientations:} pruning is canonical; choosing the subset $\mathcal M\subseteq E(D)$ and edge orientations costs at most $2^k\cdot 2^k=4^k$ (an absolute constant per edge), so $C$ in~\eqref{eq:countchoices} is absolute.
 \item \emph{Binary charts:} in~\eqref{eq:countchoices} each binary is counted as a marked edge and its chart choice is factored out separately. Since $H$ contains fewer than $G$ binaries, Lemma~\ref{l:binarytube} bounds the total chart count by
 \begin{equation}\label{eq:chartnumber}
  C_G\,\bk^{(60P_1+6)G},
 \end{equation}
 and this factor equals $1$ when $H$ has no binary.
 \item \emph{Stamps and root times:} after Lemma~\ref{l:goodtimes}, the times integrated in~\eqref{eq:vol} determine the new stamps entering $u(D)$. The original stamps witnessing the extension bounds need only exist and incur no multiplicity. Root times are specified below.
\end{itemize}

\subsubsection{Tree-stamp count and the summation rule}

Given an unstamped tree $D$, assign independent uniform stamps $l_e\in\{1,\ldots,m\}$ to its edges and let $\pi(D):=\pr(u(D)\le U_*)$. Note that $U_*$ may be enlarged by any fixed amount.

\begin{lemma}\label{l:treesum}
For every fixed $z>0$ there exists a finite constant $C(z,U_*)$, independent of $N$, such that
\begin{equation}\label{eq:treesum}
 \sum_{1\le n\le 1+100c L}\frac{z^n}{n!}
       \sum_{D\text{ tree on }\{1,\ldots,n\}}\pi(D)
       \le C(z,U_*) .
\end{equation}
\end{lemma}

\begin{proof}
\emph{Step 1 (Core structure and degree-two lower bound).}
Let $D^{(2)}$ be the core obtained after the two simultaneous leaf prunings in~\eqref{eq:complex}, and set $h:=|V(D^{(2)})|$. If $D^{(2)}$ is empty, keep a single central vertex instead (in which case $\diam(D)\le 3$ and $h=1$). Every vertex outside this core is removed in the first or second pruning round and therefore lies at graph distance $1$ or $2$ from the core.

Assume $\pi(D)>0$, so some stamping satisfies $u(D)\le U_*$. Writing $d_v:=\deg_{D^{(2)}}(v)$ for $v\in V(D^{(2)})$, let
\begin{equation*}
 n_1 := \#\{v\in D^{(2)} : d_v = 1\},\qquad
 r   := \#\{v\in D^{(2)} : d_v = 2\},\qquad
 n_{\ge 3} := \#\{v\in D^{(2)} : d_v \ge 3\}.
\end{equation*}
For $h=1$, the lower bound $r\ge h-2U_*-2$ holds trivially since $r=0$. For $h\ge 2$, the tree identity $\sum_{v\in D^{(2)}}(d_v-2)=-2$ together with~\eqref{eq:complex} gives
\begin{equation*}
 n_{\ge 3} \le \sum_{v\in D^{(2)}}(d_v-2)_+ \le u(D) \le U_*,\qquad
 n_1 = 2 + \sum_{v\in D^{(2)}}(d_v-2)_+ \le U_* + 2 .
\end{equation*}
Consequently, the number $r$ of degree-two core vertices---and hence the number of stamp comparisons $|l_e-l_f|/m$ in~\eqref{eq:complex}---satisfies
\begin{equation*}
 r = h - n_1 - n_{\ge 3} \ge h - 2U_* - 2 .
\end{equation*}

\emph{Step 2 (Exponential tilt and path-peeling bound on $\pi(D)$).}
Deleting all vertices of degree $d_v\ne 2$ from $D^{(2)}$ splits the $r$ degree-two vertices into maximal paths (chains) of core edges; distinct chains are edge-disjoint because their endpoints have degree $\ne 2$ in $D^{(2)}$, so their random edge stamps are mutually independent. Since $n\le 1+100cL$ with $c\in(0,1)$ and $m=\lceil L\rceil\ge 1$, we have $h\le n\le 1+100m\le 101m$, so $1/m\le 101/h$. Using $e^x-1\ge x$ for $x>0$, summing a terminal stamp $j$ against $e^{-h|i-j|/m}$ uniformly in the adjacent stamp $i\in\{1,\ldots,m\}$ yields
\begin{align*}
 \frac{1}{m}\sum_{j=1}^m e^{-h|i-j|/m}
 &\le \frac{1}{m}\left(1 + 2\sum_{d=1}^\infty e^{-dh/m}\right)
  = \frac{1}{m} + \frac{2}{m(e^{h/m}-1)} \\
 &\le \frac{101}{h} + \frac{2}{h}
  = \frac{103}{h} .
\end{align*}
Applying the exponential bound $\ind_{\{u(D)\le U_*\}}\le e^{h(U_*-u(D))}$ and dropping the branching terms $(d_v-2)_+\ge 0$ gives
\begin{equation*}
 \pi(D)
 \le e^{h U_*}\,
     \E\!\left[\prod_{\substack{v\in D^{(2)}\\ d_v=2}}
               e^{-h|l_{e(v)}-l_{f(v)}|/m}\right].
\end{equation*}
In each edge-disjoint chain of $k\ge 1$ degree-two vertices (having $k+1$ core edges), integrate the uniform stamps sequentially from one end of the chain to the other: each of the $k$ steps contributes at most $103/h$, and the final edge averages to $1$. Multiplying over all chains gives
\begin{equation*}
 \pi(D)
 \le e^{h U_*}\left(\frac{103}{h}\right)^r
 = e^{h U_*}\left(\frac{103}{h}\right)^h
   \left(\frac{h}{103}\right)^{h-r}
 \le \left(\frac{C}{h}\right)^h ,
\end{equation*}
where $C=C(U_*)$ is independent of $h$ and $N$, because $0\le h-r\le 2U_*+2$ is bounded and $\sup_{h\ge 1}(h/103)^{2U_*+2} e^{-h}<\infty$. The same bound $\pi(D)\le (C/h)^h$ is automatic when $\pi(D)=0$.

\emph{Step 3 (Core-plus-layers enumeration and series convergence).}
Every labelled tree $D$ on $\{1,\ldots,n\}$ with core of size $h\ge 1$ is determined by:
\begin{itemize}[leftmargin=1.8em,itemsep=0.12em]
 \item choosing a rooted ordered core shape on $h$ nodes (at most $4^h$ shapes);
 \item choosing an ordered $h$-tuple of labels from $\{1,\ldots,n\}$ for the core nodes in traversal order ($\frac{n!}{(n-h)!}$ choices);
 \item splitting the remaining $n-h$ labels into sets $V_1,V_2$ of sizes $j,l$ at distances $1$ and $2$ from the core ($\frac{(n-h)!}{j!\,l!}$ choices, with $h+j+l=n$);
 \item choosing a parent in the core for each vertex of $V_1$ and a parent in $V_1$ for each vertex of $V_2$ ($h^j j^l$ choices, with $0^0=1$, since $j=0$ forces $l=0$).
\end{itemize}
Multiplying these four counts gives at most
\begin{equation*}
 4^h\cdot\frac{n!}{(n-h)!}\cdot\frac{(n-h)!}{j!\,l!}\cdot h^j j^l
 = n!\,\frac{4^h h^j j^l}{j!\,l!}
\end{equation*}
labelled trees with parameters $(h,j,l)$. Dividing by $n!$, multiplying by $z^n=z^h z^j z^l$ and $\pi(D)\le (C/h)^h$, and relaxing $h+j+l\le 1+100cL$ to all $h\ge 1$ and $j,l\ge 0$ yields
\begin{align*}
 \sum_{1\le n\le 1+100c L}\frac{z^n}{n!}
       \sum_{D\text{ tree on }\{1,\ldots,n\}}\pi(D)
 &\le \sum_{h\ge 1}\left(\frac{4Cz}{h}\right)^h
      \sum_{j\ge 0}\frac{(zh)^j}{j!}
      \sum_{l\ge 0}\frac{(zj)^l}{l!} \\
 &= \sum_{h\ge 1}\left(\frac{4Cz}{h}\right)^h
    \sum_{j\ge 0}\frac{(zh e^z)^j}{j!} \\
 &= \sum_{h\ge 1}\left(\frac{4Cz\exp(z e^z)}{h}\right)^h
  < \infty \qquad (0^0=1),
\end{align*}
which defines a finite constant $C(z,U_*)$ independent of $N$.
\end{proof}

\paragraph{Summing over all sizes.}
Let $I_n$ be the total nonnegative contribution at vertex count $n$ in~\eqref{eq:vol}, summed over the discrete choices. Assume $k\le 100cL$, $g<G$, and $u(D)\le U_*$, with all extra factors beyond $N^{1-n}\,\dd z\prod_{e\in D}\dd\nu_e$ bounded by $N^{C'}C^k$. We extract a uniform stamp weight $1/m$ per edge of $D$ as follows:
\begin{itemize}[leftmargin=1.8em,itemsep=0.12em]
 \item \emph{Ordinary pins without an incident binary:} cost at most $C/m$ per stamp by~\eqref{eq:pinmasses}.
 \item \emph{Ordinary pins incident to binaries:} on pruned edges (where $u(D)$ does not depend on the stamp), use the full mass bound $C$ directly (averaging over $m$ uniform stamps equals $1$). Among the edges of $D^{(2)}$, there are fewer than $2G$ endpoints of binary edges, and their total degree in $D^{(2)}$ is at most $2(2G)+\sum_{v\in D^{(2)}}(d_v-2)_+\le 4G+U_*$ by~\eqref{eq:complex}; on each such incidence, using the full bound costs a factor $m$.
 \item \emph{Exceptional measures:} for the at most $2G$ distinguished edges and restored bridges, plus any bounded number of further polynomial-mass measures, extract $1/m$ at the cost of $m$ times the full mass.
\end{itemize}
Summing over admissible stamp lists produces $\pi(D)$. Given a labelled tree, all remaining choices, the boundedly many $m$-factors, and the root range~\eqref{eq:rootrange} cost at most $N^{C''}C_1^n$ by~\eqref{eq:countchoices} and $n-1\le k\le n-1+G$.

There are $\binom{N}{n}\le N^n/n!$ unordered vertex sets of size $n$; combining $N^n$ with $N^{1-n}$ from~\eqref{eq:vol} gives $N$, so
\begin{equation*}
 I_n \le N^M\,\frac{C_2^n}{n!}\sum_{D\text{ tree on }\{1,\ldots,n\}}\pi(D)
\end{equation*}
for constants $M,C_2$ independent of $z$ and $N$. Applying Lemma~\ref{l:treesum} at $C_2 z$ therefore yields
\begin{equation*}
 \sum_n z^n I_n \le C(C_2 z,U_*)\,N^M =: C_z N^M
 \qquad (\forall\, z>1),
\end{equation*}
with $M$ independent of $z$. This has two immediate consequences:
\begin{enumerate}[label=\textup{(\arabic*)},leftmargin=2em,itemsep=0.15em]
 \item \emph{Large-tree tail:} for fixed $\kappa',P>0$, choose $z>1$ such that $(\kappa'/2)\log z > M+P$. Then $z^{-\kappa' L/2}=N^{-(\kappa'/2)\log z}$, giving
 \begin{equation}\label{eq:bigtreetail}
  \sum_{n\ge \kappa' L/2} I_n
  \le z^{-\kappa' L/2}\sum_n z^n I_n
  \le C_z N^{M-(\kappa'/2)\log z}
  = O(N^{-P}),
 \end{equation}
 which covers $k>\kappa' L$ for large $N$ (as $n\ge k+1-G$).
 \item \emph{The summation rule:} if in addition $I_n\le C^n N^b$ (even after dropping the stamp condition $u(D)\le U_*$), then $I_n\le C_z N^M z^{-n}$ and $I_n\le C^n N^b$ interpolate via $I_n = I_n^\eta I_n^{1-\eta}$ for any $\eta\in(0,1)$ and large $z$ to
 \begin{align*}
  \sum_n I_n
  &\le \sum_{n\ge 1} \bigl(C_z N^M z^{-n}\bigr)^\eta \bigl(C^n N^b\bigr)^{1-\eta} \\
  &= C_z^\eta N^{b+\eta(M-b)}\sum_{n\ge 1}\bigl(C^{1-\eta} z^{-\eta}\bigr)^n
   = O_\tau(N^{b+\tau}) .
 \end{align*}
 Indeed, for any $\tau>0$, first choose $\eta\in(0,1)$ with $\eta(M-b)<\tau$, then choose $z>1$ so that $C^{1-\eta}z^{-\eta}<1$; the strict margin absorbs fixed powers of $L$.
\end{enumerate}

\subsubsection{Control at the initial time \texorpdfstring{$s=0$}{s=0}}

\begin{proposition}\label{p:start}
Except with probability $O(N^{-b_{\min}}+N^{-\delta}+N^{-b_*/2})$, there is no occurrence of the local or cycle tests at $s=0$, and $Z_g(0)<N^{t_g}$ for every $0\le g\le R$. Also the inequalities in~\eqref{eq:starstop} hold strictly at zero.
\end{proposition}

\begin{proof}
\emph{Step 1 (Single-edge tail and truncated first moment).}
Write $w=w(0)$ for the initial edge weights, and call an edge \emph{heavy} if $w\ge N^{-1/100}$ and \emph{light} otherwise. Fix either initial phase inside the compact support of $f_0$. By~\eqref{eq:w} at $s=0$ and $|v|\lesssim \min(1,|v|)\le q^0$ on compact support, the rescaled initial weight $Y:=NLw$ satisfies
\begin{equation*}
 Y = \frac{1}{A_0 r^2 (q^0)^2} \lesssim \frac{1}{r^2 |v|^2}.
\end{equation*}
Thus $Y\ge y$ (for $y\ge 1$) forces $|v|\lesssim y^{-1/2} r^{-1}$. Integrating first over relative velocity and then over relative position inside a ball of radius $C\ge 1$ using the bounded density of $f_0$ yields
\begin{align*}
 \pr(Y\ge y)
 &\lesssim \int_0^C r^2 \min\bigl(1,\, y^{-3/2} r^{-3}\bigr)\,\dd r \\
 &= \int_0^{y^{-1/2}} r^2\,\dd r
    + y^{-3/2}\int_{y^{-1/2}}^C \frac{\dd r}{r}
  \lesssim y^{-3/2}\log(ey) .
\end{align*}
Integrating this tail over $y\ge 0$ gives $\E Y\le 1+C\int_1^\infty y^{-3/2}\log(ey)\,\dd y\lesssim 1$, and integration by parts gives the truncated first moment for $y\ge 1$:
\begin{equation*}
 \E\bigl[Y\ind_{\{Y\ge y\}}\bigr]
 = y\,\pr(Y\ge y) + \int_y^\infty \pr(Y\ge u)\,\dd u
 \lesssim y^{-1/2}\log(ey) .
\end{equation*}
Evaluating the tail bound at $y=LN^{1+x}$ for $-1/100\le x\le 1$ (where $\log(ey)\lesssim L$) gives
\begin{equation*}
 \pr(w\ge N^x) = \pr(Y\ge L N^{1+x})
 \lesssim L^{-1/2} N^{-3(1+x)/2}
 \qquad (-1/100\le x\le 1).
\end{equation*}

\emph{Step 2 (Good initial event $\mathcal E$ and exclusion of local/cycle tests).}
Let $\mathcal E$ be the initial event that: (a) edges with $w\ge N^{b_{\min}}$ form a matching; (b) every edge satisfies $w<N^{1-3\sigma}$; and (c) every connected component of heavy edges ($w\ge N^{-1/100}$) contains at most three vertices. Failure of (a), (b), or (c) produces a witness tree of $2$ edges at threshold $N^{b_{\min}}$ ($\le N^3$ label choices), $1$ edge at threshold $N^{1-3\sigma}$ ($\le N^2$ label choices), or $3$ heavy edges at threshold $N^{-1/100}$ ($\le N^4$ label choices). Integrating the independent initial phases sequentially from the leaves of each witness tree yields
\begin{align*}
 \pr(\mathcal E^c)
 &\lesssim N^3\bigl(L^{-1/2} N^{-3(1+b_{\min})/2}\bigr)^2
         + N^2\bigl(L^{-1/2} N^{-3(2-3\sigma)/2}\bigr) \\
 &\qquad + N^4\bigl(L^{-1/2} N^{-3(99/100)/2}\bigr)^3 \\
 &= L^{-1} N^{-3b_{\min}}
  + L^{-1/2} N^{-1+9\sigma/2}
  + L^{-3/2} N^{-1/2+9/200}
  = O(N^{-b_{\min}}) .
\end{align*}
On $\mathcal E$, every local and cycle test fails at $s=0$:
\begin{itemize}[leftmargin=1.8em,itemsep=0.12em]
 \item \emph{Cycle tests:} test~\ref{it:syncsingle} requires a cycle of edges with weight $\ge N^{b'}\ge N^{b_{\min}}$, violating matching~(a); test~\ref{it:syncmulti} requires a connected graph of cycle rank $\ge 2$ (hence at least four vertices) with all weights $\ge N^{-a'}>N^{-1/100}$, violating~(c).
 \item \emph{Tests~\eqref{eq:Wtestloc} and~\eqref{eq:Ptestloc}:} every occupied initial bin satisfies $Q\ge q^0\gtrsim N^{-1/3}$, so $N^{1-\rho}Q^2\gtrsim N^{1/3-\rho}\gg N^{b_{\min}}$ and $N^{1-\rho_*}(q_e^0)^2\gtrsim N^{1/3-\rho_*}\gg N^{b_{\min}}$; the adjacent edge exceeds $N^\lambda$ or $N^{\lambda_*}$ (both $\gg N^{b_{\min}}$), violating matching~(a).
 \item \emph{Test~\eqref{eq:Dtestloc}:} since $\dd D^*\le A_0 L \widehat q\,\dd\omraw$ and $Q\le N^{-\sigma}$, we have $w_e\ge D_e^*(Q)/(A_0 L Q)\ge N^{-a}/(A_0 L Q)\ge N^{\sigma/2}\gg N^{b_{\min}}$, which together with $w_f\ge N^{1-\rho}Q^2\gg N^{b_{\min}}$ violates matching~(a).
 \item \emph{Tests~\eqref{eq:Rtestloc} and~\eqref{eq:Itestloc}:} ceiling~(b) excludes $w_f\ge N^{1-3\sigma}$ in~\eqref{eq:Rtestloc}, while $D_f(J)=0$ at $s=0$ excludes~\eqref{eq:Itestloc}.
\end{itemize}

\emph{Step 3 (Initial rank sums $Z_g(0)<N^{t_g}$).}
For each connected labelled graph $H$ with $0\le g(H)\le R$, fix a maximum spanning tree $D$ with respect to $w(0)$, and let $h$ be the number of heavy edges in $D$. By exchange, the heavy edges of $D$ span every heavy component of $H$. On $\mathcal E$, every heavy component has at most three vertices (at most a triangle), so each $2$-vertex component contributes $1$ heavy tree edge and $0$ chords, while each $3$-vertex component contributes $2$ heavy tree edges and at most $1$ heavy chord; summing over components gives at most $h/2$ heavy chords and at most $3h/2$ heavy edges in $H$. Every distinguished edge satisfies $r(0)\le q^0\le N^{-1/3+\nu_1}$, whence
\begin{equation*}
 w_e = \frac{1}{A_0 L N r(0)^2 (q^0)^2}
 \ge \frac{N^{1/3-4\nu_1}}{A_0 L}
 \gg N^{-1/100},
\end{equation*}
so every distinguished edge is heavy. Thus distinguished edges and heavy chords account for at most $3h/2 + h/2 = 2h$ rank units of $g(H)$. Every light chord has $w_e < N^{-1/100}$ and therefore pays for its own rank unit via $N^{1/100} w_e < 1$. Since only stamp $1$ contributes at $s=0$, applying~\eqref{eq:cap} and $\zeta < 1/100$ (so $2/100 + \zeta/2 < 1/20$) yields
\begin{align*}
 N^{g(H)/100} P(H)
 &\le N^{2h/100}
      \Bigl(\prod_{\substack{e\in H\setminus D\\ e\text{ heavy}}} N^\zeta\Bigr)
      \Bigl(\prod_{\substack{e\in H\setminus D\\ e\text{ light}}} N^{1/100} w_e\Bigr)
      \prod_{e\in D} w_e \\
 &\le N^{2h/100 + \zeta h/2} \prod_{e\in D} w_e
  \le \prod_{e\in D}\bigl(w_e\, N^{\ind_{\{e\text{ heavy}\}}/20}\bigr) .
\end{align*}
Conditionally on either endpoint, each tree-edge factor on the right still has mean $O((NL)^{-1})$: by Step~1, $\E Y\lesssim 1$ and
\begin{equation*}
 N^{1/20}\,\E\bigl[Y\ind_{\{Y\ge N^{99/100}\}}\bigr]
 \lesssim L\, N^{1/20 - 99/200} = o(1) .
\end{equation*}
Summing over $n\ge 1$, spanning trees on $n$ vertices (at most $4^{n-1} N^n$ choices), and at most $R$ chords (at most $C_R n^{2R}$ choices), dropping $\ind_{\mathcal E}$ on the upper bound, and integrating out the $n-1$ tree edges sequentially from the leaves gives
\begin{align*}
 \E\!\left[\ind_{\mathcal E}\sum_{g=0}^R N^{g/100} Z_g(0)\right]
 &\le \sum_{n\ge 1} 4^{n-1} N^n \cdot C_R n^{2R}\left(\frac{C}{NL}\right)^{n-1} \\
 &= C_R N \sum_{n\ge 1} n^{2R}\left(\frac{4C}{L}\right)^{n-1}
  \le C'_R N .
\end{align*}
We verify that $t_g + g/100 \ge 1+\delta$ for all $0\le g\le R$ using~\eqref{eq:threshold} and $\log x\le x-1$:
\begin{itemize}[leftmargin=1.8em,itemsep=0.1em]
 \item for $0\le g\le K_*$: $t_g + g/100 = 1+\delta + g\bigl(\tfrac{1}{100}-\tfrac{1+\delta+1/20}{K_*}\bigr)\ge 1+\delta$ (as $K_*>10^4$);
 \item for $K_*<g\le R$: using $\xi=10^{-6}$ and $\log(g/K_*)\le g/K_*-1$,
 \begin{equation*}
  t_g + \frac{g}{100}
  \ge -\frac{1}{20} - \xi\left(\frac{g}{K_*}-1\right) + \frac{g}{100}
  \ge \frac{K_*}{100} - \frac{1}{20}
  \ge 1+\delta .
 \end{equation*}
\end{itemize}
Markov's inequality therefore bounds $\pr(\mathcal E\cap\{\exists\,0\le g\le R: Z_g(0)\ge N^{t_g}\})$ by $C'_R N^{-\delta}=O(N^{-\delta})$.

\emph{Step 4 (Strict initial binary sums~\eqref{eq:starstop}).}
Fix the two labels of $b\in\tinyset$. By~\eqref{eq:w} and~\eqref{eq:binary}, $w_b\ge (A_0 L N S^4\bk^4)^{-1}>N^{b_{\min}}$. On $\mathcal E$, edges of weight $\ge N^{b_{\min}}$ form a matching, so every edge incident to $b$ has weight $<w_b$; by exchange at either endpoint, every maximum spanning tree $D$ of a graph $H\supseteq b$ contains $b$.

Let $h\ge 1$ be the number of heavy edges in $D$ (leaving $h-1$ heavy edges in $D\setminus\{b\}$). Because every heavy component on $\mathcal E$ has at most three vertices, every heavy chord of $D$ must use at least one of the $h-1$ heavy edges of $D\setminus\{b\}$ on its tree path, and distinct heavy chords lie in distinct heavy components. Hence $H$ contains at most $h-1$ heavy chords, and every heavy component contributes at most twice its number of heavy edges in $D\setminus\{b\}$ toward distinguished edges other than $b$, giving at most $2(h-1)$ other distinguished edges. Each light chord pays for its own rank tilt via $N^\alpha w_e<1$, while the factor $N^{(3\alpha+\zeta)(h-1)}$ from other distinguished edges and capped heavy chords is absorbed by $N^{1/20}$ per heavy edge of $D\setminus\{b\}$ (since $3\alpha+\zeta<1/20$):
\begin{equation*}
 \frac{N^{\alpha(g(H)-1)} P(H)}{w_b}
 \le N^{(3\alpha+\zeta)(h-1)}\prod_{e\in D\setminus\{b\}} w_e
 \le \prod_{e\in D\setminus\{b\}}\bigl(w_e\, N^{\ind_{\{e\text{ heavy}\}}/20}\bigr).
\end{equation*}
Divide by $w_b$, condition on the initial phases of $b$, and integrate the $n-2$ edges of $D\setminus\{b\}$ from the leaves toward $b$ (each costing $C/(NL)$ conditionally). Fixing the two labels of $b$ leaves $N^{n-2}$ label choices for the remaining vertices and adds at most $O(n^2)$ choices to specify the two endpoints in the ordered tree, while $\pr(b\in\tinyset)\le C(S\bk)^6$ for fixed labels and $N^2 S^6=1$. Summing over $\binom{N}{2}\le N^2$ pairs $b$ (with $Z(b)$ evaluated at $s=0$) gives
\begin{align*}
 \E\!\left[\ind_{\mathcal E}\sum_{b\in\tinyset}\frac{Z(b)}{w_b}\right]
 &\le C N^2 (S\bk)^6
      \sum_{n\ge 2} 4^{n-1} n^{2R+2} N^{n-2}\left(\frac{C}{NL}\right)^{n-2} \\
 &\le C \bk^6 \sum_{n\ge 2} n^{2R+2}\left(\frac{4C}{L}\right)^{n-2}
  \lesssim \bk^6 .
\end{align*}
By Markov's inequality, $\pr(\mathcal E\cap\{\exists\,b\in\tinyset: Z(b)\ge N^{b_*}w_b\})\lesssim \bk^6 N^{-b_*}=O(N^{-b_*/2})$ since $6\kappa<b_*/2$.
\end{proof}

\subsection{The common stopping time and the graph sums}\label{s:plain}

\subsubsection{Definition, control, and Borel measurability}

Intersect compact initial support, \eqref{eq:startsep}, the event of Lemma~\ref{l:binaryvolume}, matching of $\tinyset$, the conclusions at zero of Proposition~\ref{p:start}, and the sample events of Propositions~\ref{p:test} and~\ref{p:fan} for the required parameters. First run the regular flow up to $T$ or the first time any separation reaches
\begin{equation*}
 r_{\rm aux} = \tfrac{1}{2} N^{-1-d_f},
\end{equation*}
whichever comes first. This produces a closed regular interval: by~\eqref{eq:startsep}, all initial separations exceed $N^{-1}>r_{\rm aux}$, and while separations remain above $r_{\rm aux}$, all accelerations are bounded by $r_{\rm aux}^{-2}$, so for fixed $N$ both positions and velocities stay bounded and the flow extends smoothly through the endpoint.

On this interval, stop at the first prefix endpoint $s$ with any of the following occurrences, counting all ties (with equalities at $T$ counted as occurrences):
\begin{enumerate}[label=\textup{(\roman*)}]
 \item Equality in~\eqref{eq:rankcontrol} for any rank, or in~\eqref{eq:starstop} for any binary.
 \item Any local test~\eqref{eq:Wtestloc}--\eqref{eq:Itestloc} or any cycle test of Section~\ref{s:sync}.
 \item Equality in any of~\eqref{eq:smoothmask}--\eqref{eq:aggregate}, including a minimum-radius equality.
\end{enumerate}
In~\eqref{eq:smoothmask}, take the maximum over earlier times with the weights $\xi(w_{ij}(s))$ fixed at the prefix endpoint $s$.

\paragraph{Control up to $s$ and exclusion of breakdown.}
All tests hold strictly on the allowed side at $s=0$. Up to and including a first occurrence:
\begin{itemize}[leftmargin=1.8em,itemsep=0.12em]
 \item \eqref{eq:rankcontrol} holds for all $0\le g\le R$, and strictly for $g\ge 5K_*$ by the proof of Proposition~\ref{p:terminal};
 \item no strict local or cycle test occurs, by continuity at each fixed witnessing set of edges, scales, and intervals;
 \item the small-tree and arm hypotheses of Section~\ref{s:stops} follow from Section~\ref{s:dominant}.
\end{itemize}
Thus every such regular prefix is controlled and the estimates of Propositions~\ref{p:bulk} and~\ref{p:fan} apply. If no test fires strictly before the auxiliary endpoint, these bounds apply at the auxiliary endpoint as well (even under equality in a test there); equation~\eqref{eq:truebounds} then gives separation at least $N^{-1-d_f}=2r_{\rm aux}$, ruling out contact with $r_{\rm aux}$. Hence, in the absence of a test occurrence, we set $s=T$ and have $\ell_N>T$; this argument also excludes noncollision breakdown.

\paragraph{Borel measurability.}
All choices above can be made Borel:
\begin{itemize}[leftmargin=1.8em,itemsep=0.12em]
 \item \emph{Compact exhaustion and continuity:} work first on compact subintervals of the open regular time domain, then exhaust via rational endpoints (adjoining $T$ explicitly if regular). Stamped masses, the mask, and graph sums vary continuously in prefix length, because the raw densities and dyadic indicators along the flow are fixed before restriction to a prefix, the factors in~\eqref{eq:enhance} are continuous in the endpoint, the boost $\Lambda_e$ multiplies the entire preceding raw measure, and $b(H)$ is the maximum in~\eqref{eq:cap} over spanning trees.
 \item \emph{Suprema and attainment times:} for~\eqref{eq:Itestloc}, maximize the smaller of the two threshold excesses over the compact set of allowed interval endpoints; continuity of those integrals gives Borel values via countable dense suprema. Likewise, first attainment times, the earliest minimizer $\tau$, the earliest centre of a minimizing window for $R_e$, and the auxiliary endpoint (first hitting of the minimum separation) are Borel via maxima on closed time intervals.
 \item \emph{First contact and witnesses:} for first contact, maximize each continuous excess in prefix length over compact intervals, combining simultaneous requirements by the minimum while keeping non-mass restrictions fixed. Retain every test attained at first contact in the probability bound, use a fixed order only to choose a witness when needed, and give the stop the value $0$ on excluded initial samples. Isolation uses only the occupied shells of Section~\ref{s:externalprimitive}.
\end{itemize}

\paragraph{Already excluded occurrences.}
Among item~(iii):
\begin{itemize}[leftmargin=1.8em,itemsep=0.12em]
 \item equalities for the field~\eqref{eq:smoothmask}, the first two impulse bounds in~\eqref{eq:impstop}, and the binary minimum radius are excluded strictly by Proposition~\ref{p:bulk}, Lemma~\ref{l:weight}, and~\eqref{eq:tracked};
 \item equality in the aggregate depth stop~\eqref{eq:aggregate} is bounded by Proposition~\ref{p:aggregate};
 \item equality in $\phi_e\theta_e\le N^{d_f}$ ($e\notin\tinyset$) requires $w_e>N^{0.1}$ (by Lemma~\ref{l:pulse} on isolated edges and $\phi_e=0$ on nonisolated edges), hence a passage with $\theta_e=N^{d_f}$: on $Q_e\ge N^{-c_f}$ this contradicts~\eqref{eq:aggregate} (as $\log^+(N^{d_f}/C_\dagger)>d_g L$ for $d_g<d_f$ and large $N$), while on $Q_e\le N^{-0.28}$ Lemma~\ref{l:earlydepth} bounds the probability by $O(L N^{-d_f})$.
\end{itemize}
It remains to estimate the graph-sum, local, cycle, binary star-sum, and intermediate-speed passage occurrences.

\subsubsection{Chord-factor cancellation and reduction to tree times}

\begin{lemma}\label{l:chordfactor}
For any reduction as in Section~\ref{s:pins}, we have
\begin{equation*}
 b(H)\prod_{e\in H\setminus D}w_e\le N^{\zeta\,\#(E(H)\setminus E(D))}.
\end{equation*}
With the enlarged subgraph $A$ (or the single retained edge $A=h$), the intersection $D_A=D\cap A$ satisfies the same assertion on $A$, and in both formulas the left-hand side is equal to the product of $\min(w_e,N^\zeta)$ over the indicated edges. In particular,
\begin{equation}\label{eq:cancelA}
 \frac{b(H)\prod_{e\in H\setminus D}w_e}
      {b(A)\prod_{e\in A}w_e}
 =
 \prod_{e\in H\setminus(D\cup A)}\min(w_e,N^\zeta)
 \prod_{e\in D_A} w_e^{-1}.
\end{equation}
\end{lemma}

\begin{proof}
Fix any threshold $x>N^\zeta$. Since $x>N^\zeta>N^{2\lambda}$, Proposition~\ref{p:reduce} implies that every omitted edge $e\in H\setminus D$ with $w_e>x$ is removed by rule~\ref{it:unsync}, so its entire tree path in $D$ consists of edges of weight $\ge w_e>x$ (and lies inside $D_A=D\cap A$ whenever $e\in A$). Consequently, in the threshold subgraph $\{w_e>x\}$, the retained tree edges span every component, so the omitted edges above $x$ count the cycle rank exactly on either graph:
\begin{equation*}
 r_x(H) = \#\{e\in H\setminus D : w_e > x\},\qquad
 r_x(A) = \#\{e\in A\setminus D_A : w_e > x\}
 \qquad (\forall\, x>N^\zeta).
\end{equation*}
Substituting into~\eqref{eq:capintegral} and integrating term by term gives
\begin{align*}
 -\log b(H)
 &= \int_{N^\zeta}^\infty r_x(H)\,\frac{\dd x}{x}
  = \sum_{e\in H\setminus D}\int_{N^\zeta}^{\max(w_e,N^\zeta)}\frac{\dd x}{x} \\
 &= \sum_{e\in H\setminus D}\log\frac{\max(w_e,N^\zeta)}{N^\zeta}
  = \sum_{e\in H\setminus D}\log\frac{w_e}{\min(w_e,N^\zeta)},
\end{align*}
and exponentiating yields
\begin{equation*}
 b(H)\prod_{e\in H\setminus D} w_e
 = \prod_{e\in H\setminus D}\min(w_e,N^\zeta)
 \le N^{\zeta\,\#(E(H)\setminus E(D))}.
\end{equation*}
The identical calculation on $A$ (trivial when $A=h$, where $A\setminus D_A=\varnothing$ and $b(h)=1$) gives $b(A)\prod_{e\in A\setminus D_A} w_e = \prod_{e\in A\setminus D_A}\min(w_e,N^\zeta)$. Factoring $\prod_{e\in A} w_e = \bigl(\prod_{e\in A\setminus D_A} w_e\bigr)\bigl(\prod_{e\in D_A} w_e\bigr)$ and cancelling $\prod_{e\in A\setminus D_A}\min(w_e,N^\zeta)$ produces~\eqref{eq:cancelA}:
\begin{align*}
 \frac{b(H)\prod_{e\in H\setminus D}w_e}{b(A)\prod_{e\in A}w_e}
 &= \frac{\prod_{e\in H\setminus D}\min(w_e,N^\zeta)}
         {\prod_{e\in A\setminus D_A}\min(w_e,N^\zeta)}\prod_{e\in D_A} w_e^{-1} \\
 &= \prod_{e\in H\setminus(D\cup A)}\min(w_e,N^\zeta)\prod_{e\in D_A} w_e^{-1}.
 \qedhere
\end{align*}
\end{proof}

\paragraph{Reduction to tree times.}
For both types of sums in Section~\ref{s:dominant}, we apply Lemma~\ref{l:goodtimes} together with~\eqref{eq:pointscale}. We rewrite every omitted time measure as $w_e(\dd\omega_e/w_e)$ and apply Lemma~\ref{l:chordfactor}, then integrate out the omitted probabilities at cost $1$, except for those restrictions retained inside a specified subgraph $A$. On $D$, we retain the three time conditions of Section~\ref{s:pins} on tree paths, the synchronized path convention, and~\eqref{eq:pointscale} (which suffice for Sections~\ref{s:jacobian}--\ref{s:treecompare}), together with $u(D)\le U_*$ via~\eqref{eq:retainu} and Lemma~\ref{l:join}.

We then apply the summation rule of Section~\ref{s:count} to the resulting expectations. With the original tree times, chord factors, rank tilts, and at most $G$ restored bridges cost only fixed powers of $N$. Once the remaining factors are polynomially bounded, we may estimate each size $n$ without the stamp restriction, allowing a factor $C^n$ and an arbitrarily small final power of $N$. Note that the labelling factor $N^n$ in~\eqref{eq:countchoices} combines with $N^{1-n}$ from~\eqref{eq:vol} to cost only $N$.

\subsubsection{Rank-sum failures}

\begin{proposition}\label{p:plain}
On the stated initial events, the probability that $Z_g=N^{t_g}$ holds at time $s$ for some $g$ is $O(N^{-\delta/2}+N^{-d_0/4})$.
\end{proposition}

\begin{proof}
\emph{Step 1 (Active ranks and reduction to tree times).}
By Proposition~\ref{p:terminal} and the strictness of~\eqref{eq:rankcontrol} for $g\ge 5K_*$, any equality $Z_g=N^{t_g}$ at time $s$ occurs for some rank $0\le g<5K_*$. Fix such a $g$, so that the retained sum of Proposition~\ref{p:selection} is at least $N^{t_g}/2$. Apply the unseeded reduction (no specified subgraph, no extra prescribed removal, and root times $0$ subject to the common-edge convention). Since $H$ has at most $g$ omitted chords, Lemma~\ref{l:goodtimes} and Lemma~\ref{l:chordfactor} leave at most
\begin{equation*}
 C^k\, b(H)\Bigl(\prod_{e\in H\setminus D} w_e\Bigr)\prod_{e\in D}\dd\omega_e
 \le C^k N^{\zeta g}\prod_{e\in D}\dd\omega_e
\end{equation*}
after integrating out all omitted chord probabilities at cost $1$. Moreover, every cycle edge has weight $\ge N^{-4/K_*}>N^{-\alpha_0}$ by Proposition~\ref{p:selection}\ref{it:present} and $4/K_*<\alpha_0$, so all cycles of $H$ are present.

\emph{Step 2 (Pin-and-root integral bounds by rank regime).}
We bound the admitting pin-and-root integral in~\eqref{eq:vol} for each fixed graph $H$ of rank $g$:
\begin{itemize}[leftmargin=1.8em,itemsep=0.15em]
 \item \emph{Rank $g=0$:} here $H=D$ is a tree with no chords, no distinguished edges, no binaries, and $n_b=0$ restored bridges. Every pin satisfies $\|\nu_e\|\le C$ by~\eqref{eq:pinmasses}, while the root phase contributes $\int\dd z\le C N^{3d_g/2}$ by~\eqref{eq:rootrange}.
 \item \emph{Positive ranks $0<g<5K_*$:} write $g = g_{\rm dist} + g_{\rm ch}$, where $g_{\rm dist}=|E(H)\cap\mathcal F|$ and $g_{\rm ch}=|E(H)\setminus E(D)|$.
 \begin{itemize}[leftmargin=1.5em,itemsep=0.12em]
  \item If $0<g<K_h$: either $g_{\rm dist}\ge 1$, giving a factor at most $N^{-2/3+15\nu_1}$ from~\eqref{eq:slowpin} (which absorbs the root volume $C N^{3d_g/2}$ and is $\ll N^{-d_0}$), or $g_{\rm ch}\ge 1$, giving $C^k N^{13\nu_1 G - d_0}$ directly by~\eqref{eq:useone}.
  \item If $K_h\le g<5K_*$: since $K_h=100+K(2r_*,M_0)$, either $g_{\rm dist}\ge 100$ (each distinguished pin costing at most $N^{-2/3+15\nu_1}$ by~\eqref{eq:slowpin}, total $\le N^{-60} N^{3d_g/2}\ll N^{-40}$), or $g_{\rm ch}\ge K(2r_*,M_0)$ with all cycles present, so~\eqref{eq:usemany} with $r_* d_0\ge 40$ yields $C^k N^{13\nu_1 G - 40}$.
 \end{itemize}
 Combining both positive-rank ranges gives
 \begin{equation*}
  \int \ind_{\{\text{admitting}\}}\,\dd z\prod_{e\in D}\dd\nu_e
  \le C^k N^{13\nu_1 G}
  \begin{cases}
   N^{-d_0}, & 0 < g < K_h,\\
   N^{-40},  & K_h \le g < 5K_*.
  \end{cases}
 \end{equation*}
\end{itemize}

\emph{Step 3 (Loss tally, summation over sizes, and Markov's inequality).}
Vertex labellings ($N^n$) and the tree normalization ($N^{1-n}$) from~\eqref{eq:vol} contribute a single factor $N$.
\begin{itemize}[leftmargin=1.8em,itemsep=0.12em]
 \item For $g=0$: combining $N^{4d_g}$ from~\eqref{eq:vol} and $C N^{3d_g/2}$ from~\eqref{eq:rootrange} gives $I_n\le C^n N^{1+11d_g/2}$; applying the summation rule with tolerance $\delta/4$ (and using $11d_g/2<\delta/4$) keeps the total loss within $N^{\delta/2}$.
 \item For $g>0$: all remaining losses beyond $N$ and the negative power ($N^{-d_0}$ or $N^{-40}$) consist of $N^{G(\zeta+13\nu_1+12b_+)}$ (chords, distinguished-pin density ratio, and up to $G$ restored bridges), the chart count~\eqref{eq:chartnumber}, $N^{4d_g}$, bridge factors $\bk^{CG}$, fixed logarithms, and the summation-rule tolerance. By~\eqref{eq:costsmall},
 \begin{equation*}
  G(\zeta + 13\nu_1 + 12b_+) < G(\zeta + 24\lambda + 13\nu_1) < \frac{d_0}{100},
 \end{equation*}
 so for sufficiently small $\kappa$ and $d_g$, the total loss stays below $N^{d_0/10}$.
\end{itemize}
By the summation rule, the expectations of the retained sums satisfy
\begin{equation*}
 \E[\text{retained sum at } g] =
 \begin{cases}
  O(N^{1+\delta/2}), & g=0,\\
  O(N^{1-d_0/2}),    & 0 < g < K_h,\\
  O(N^{-35}),        & K_h \le g < 5K_*.
 \end{cases}
\end{equation*}
By~\eqref{eq:threshold}, the corresponding target exponents $t_g$ satisfy:
\begin{itemize}[leftmargin=1.8em,itemsep=0.1em]
 \item $t_0 = 1+\delta$;
 \item $t_g = 1+\delta - (1+\delta+1/20)g/K_* \ge 1 - 2K_h/K_* > 1 - d_0/4$ for $0<g<K_h$ (as $K_*>10^4 K_h/d_0$);
 \item $t_g \ge -1/20 - \xi\log 5 > -1/10$ for $K_h\le g<5K_*$ (as $\xi=10^{-6}$).
\end{itemize}
Comparing the expectations with $N^{t_g}/2$, Markov's inequality and a finite union bound over $0\le g<5K_*$ yield $O(N^{-\delta/2}+N^{-d_0/4})$.
\end{proof}

\subsection{The two probabilities for one prescribed pair}\label{s:singles}

\begin{proposition}\label{p:singles}
The probability on the initial events of Section~\ref{s:plain} that at $s$ either~\eqref{eq:starstop} is an equality or a passage satisfies $N^{-0.28}<Q_e<N^{-c_f}$ and $\theta_e=N^{d_f}$ is
\begin{equation*}
 O(N^{-b_*/2}+N^{-d_f/2}+N^{-d_0/4}).
\end{equation*}
\end{proposition}

\begin{proof}
\emph{Step 1 (Single-edge reduction and base payment).}
Specify the single edge $h$ where the equality holds, and set $a_h=b_*$ in the binary case~\eqref{eq:starstop} and $a_h=0$ in the intermediate-speed passage case ($N^{-0.28}<Q_h<N^{-c_f}$, $\theta_h=N^{d_f}$). We first check that the specified sum $\mathcal Z$ in Section~\ref{s:dominant}\ref{it:seed} with $A=h$ satisfies $\mathcal Z\ge \tfrac{1}{2}N^{a_h} w_h$:
\begin{itemize}[leftmargin=1.8em,itemsep=0.12em]
 \item for a binary, equality in~\eqref{eq:starstop} directly gives $\mathcal Z = Z(h) = N^{b_*} w_h$;
 \item for a passage, summing only over the $m$ stampings of the single-edge graph $h$ itself (where $k(h)=1$, $u(h)=0$, $b(h)=1$) already gives $\mathcal Z \ge e^{-1/(c^2 L)} w_h \ge \tfrac{1}{2} w_h$.
\end{itemize}
In particular, no selection-loss factor $N^\epsilon$ is incurred upon dividing $\mathcal Z$ by $\tfrac{1}{2}N^{a_h} w_h$.

Apply Proposition~\ref{p:selection} and Lemma~\ref{l:goodtimes}, replacing the normalized time law $\dd\omega_h/w_h$ by~\eqref{eq:newtime} in the passage case. By the single-edge unrooted reduction of Section~\ref{s:reduce}, $h$ remains in the spanning tree $D$. Divide the retained sum by $w_h$, equip $h$ with the single-edge measure $\nu_h$ of Section~\ref{s:vol}\ref{it:starmeasure} or~\ref{it:depthmeasure}, and set $j:=g(H)-g(h)\ge 0$. Since $b(h)=1$ and $|E(H)\setminus E(D)|\le j$, applying~\eqref{eq:cancelA} of Lemma~\ref{l:chordfactor} and integrating out all omitted chord probabilities leaves a scalar prefactor per graph beyond the tree-pin integrals of at most
\begin{equation*}
 C^k N^{-a_h + \alpha j}\prod_{e\in H\setminus D}\min(w_e, N^\zeta)
 \le C^k N^{-a_h + (\alpha+\zeta)j}.
\end{equation*}
The summation rule of Section~\ref{s:count} applies because the replacement pin $\nu_h$ has bounded mass and counts as a single exception to the $O(1/m)$ per-stamp bound.

In~\eqref{eq:vol}, combining vertex labellings ($N^n$), the tree normalization ($N^{1-n}$), the scalar factor $N^{-a_h}$, and the single-edge mass $\|\nu_h\|$ from Section~\ref{s:vol}\ref{it:starmeasure}--\ref{it:depthmeasure} produces the base payment
\begin{equation}\label{eq:singlepay}
 N^{1-a_h}\|\nu_h\| \le
 \begin{cases}
  N^{-b_*}\bk^C & \text{(binary case~\ref{it:starmeasure})},\\
  C N^{-d_f}    & \text{(passage case~\ref{it:depthmeasure})},
 \end{cases}
\end{equation}
with $O(L)$ dyadic choices of the speed class $q\asymp Q_h$ in the passage case.

\emph{Step 2 (Zero rank increment $j=0$).}
When $j=0$, $H=D$ is a tree containing no distinguished edge other than $h$ and no restored bridges ($n_b=0$).
\begin{itemize}[leftmargin=1.8em,itemsep=0.12em]
 \item \emph{Chart factor:} in the binary case, the only chart factor is $\bk^C$ at $h$. In the passage case, no $\bk^C$ factor appears at all: any binary incident to a measured vertex would itself be internal to $H$ by~\eqref{eq:outside}--\eqref{eq:inside} and distinguished (contradicting $j=0$), while the original extension stamps are needed only existentially.
 \item \emph{Remaining pin, root, and velocity factors:} every pin $e\in D\setminus\{h\}$ costs at most $C$ by~\eqref{eq:pinmasses}, the root costs $C N^{3d_g/2}$ by~\eqref{eq:rootrange}, and~\eqref{eq:vol} contributes $N^{4d_g}$ besides constants.
\end{itemize}
Multiplying by~\eqref{eq:singlepay} gives $I_n \le C^n \bk^{C'} N^{-b_*+11d_g/2}$ in the binary case and $I_n \le C^n L N^{-d_f+11d_g/2}$ in the passage case. Applying the summation rule with tolerance below $\min(b_*,d_f)/10$, with $\kappa$ sufficiently small compared with $b_*$ and $d_g<d_f/100$, bounds the $j=0$ contribution by $O(N^{-b_*/2}+N^{-d_f/2})$.

\emph{Step 3 (Positive rank increment $j>0$).}
If $j>0$, then either:
\begin{itemize}[leftmargin=1.8em,itemsep=0.12em]
 \item $H$ contains an additional distinguished edge $e\ne h$, which contributes mass at most $N^{-2/3+15\nu_1}\ll N^{-d_0}$ by~\eqref{eq:slowpin} on top of $\|\nu_h\|$; or
 \item $H$ has no other distinguished edge and hence contains at least one chord, in which case Proposition~\ref{p:singlechord} bounds the admitting integral in~\eqref{eq:vol} by $C^k N^{-d_0}\|\nu_h\|$, retaining the mass $\|\nu_h\|$ already counted in~\eqref{eq:singlepay}.
\end{itemize}
Under the smallness condition $(\alpha+\zeta+24\lambda)G<d_0/50$ (from~\eqref{eq:costsmall} and~\eqref{eq:morepowers} below), the rank-and-chord tilt $N^{(\alpha+\zeta)j}$, all bridge losses $(\bk^C L^C N^{12b_+})^G$, chart counts~\eqref{eq:chartnumber}, factors $\bk^C L^C$, and root/velocity costs fit inside $N^{d_0/4}$ for sufficiently small $\kappa$ and $d_g$. Applying the summation rule with tolerance $d_0/4$ leaves $O(N^{-d_0/2})\subseteq O(N^{-d_0/4})$, completing the proof.
\end{proof}

\subsection{Probability estimates with a specified subgraph}\label{s:specified}

We now reduce the remaining first occurrences to bounded-dimensional integrals, retaining the initial events and the stopping time $s$ of Section~\ref{s:plain}.

\subsubsection{Parameter inequalities and specified-subgraph setup}

Fix the numerical constants
\begin{equation}\label{eq:mus}
 \mu_0=10^{-6},\qquad \mu_1=10^{-12},\qquad \iota=10^{-8},
\end{equation}
and, in addition to~\eqref{eq:costsmall}, impose the parameter inequalities
\begin{align}
 &10^6(G+1)^2\max(\zeta,\lambda_*)<\min(\mu_1,\alpha_0),
     \qquad 10^8(G+1)^4\alpha<a,\qquad
     \nu_1<\alpha/10^4,\notag\\
 &a_j k_j\le\alpha \ \text{on all lists},\qquad
 0<\tau_*<10^{-5}\min(b_{\min},\nu_{G+2}),\qquad
 0<\eta_0<\tau_*/100,\notag\\
 &\epsilon,\gamma,d_2<\eta_0/100 .
 \label{eq:morepowers}
\end{align}
In particular, the growth bound in Section~\ref{s:reduce}\ref{it:growone} uses a threshold strictly smaller than any $b_j$, and the size bound $k_{\rm lim}$ of Section~\ref{s:reduce} is fixed with this choice of $\eta_0$.

At an occurrence, form the enlargement $A$ according to Section~\ref{s:reduce} (for~\eqref{eq:Itestloc}, we will sum over $f\sim e$ below). By Lemma~\ref{l:grow}, every graph obtained in this way admits the specified sum in Section~\ref{s:dominant}\ref{it:seed}. Apply Lemma~\ref{l:goodtimes} together with~\eqref{eq:pointscale}, specifying the reduction and any extra time restrictions as needed (possibly depending on $H$ and the history):
\begin{itemize}[leftmargin=1.8em,itemsep=0.12em]
 \item Choose a root in $A$ for the absolute measurement of Section~\ref{s:vol}, taking its root time to be a preassigned Borel function of the times of $D_A$ alone---for instance, $0$ or $(t_e)_+$---together with the common-edge convention of Section~\ref{s:pins} (which is legitimate because whenever that convention applies to this root, its common edge lies in $A$). For the remaining roots, use either $0$ or the common-edge convention.
 \item Set
 \begin{equation*}
  \Lambda_A = \prod_{e\in D_A} w_e^{-1},\qquad
  n_A = \#\{\text{restored bridges in } A\} .
 \end{equation*}
 In particular, $n_A=0$ whenever $A$ has cycle rank at most $1$: any pruning inside $A$ with positive cycle rank then leaves a single cycle, and any extra prescribed removal lies on that cycle.
\end{itemize}

\subsubsection{Reduction to bounded-dimensional local integrals}

\begin{proposition}\label{p:seedprob}
The following procedure suffices to bound by $O(N^{-7\tau_*})$ the probability of a specified type of occurrence. We allow finitely many types and a fixed power of $L$ choices of numerical scales. At each occurrence, we bound its indicator by a sum of nonnegative weights $B_0$ over its possible specifications, with $B_0=1$ allowed. The specifications include the labels of the indicated edges and the enlargement $A$, and their number for a given labelled graph containing $A$ must be covered by the choices in~\eqref{eq:countchoices} together with the allowed numerical scales.

For each such specification and each retained graph $H$ with its fixed discrete choices, consider the integral over the root measurement and the pins in $D_A$ given by
\begin{equation}\label{eq:localcost}
 \int \bar F_A\,\dd z\prod_{e\in D_A}\dd\nu_e,
\end{equation}
where $\bar F_A$ is a nonnegative Borel majorant depending only on these variables, uniform over all exterior realizations, for
\begin{equation}\label{eq:localmajor}
 B_0\,\Lambda_A
\end{equation}
on the admitting configurations of Section~\ref{s:vol} with the assigned times and all specified restrictions. We may take $\bar F_A$ to vanish away from those configurations, adopting the compact restriction convention used there. Then a sufficient bound on~\eqref{eq:localcost} is
\begin{equation}\label{eq:targetcost}
 C_T \bk^{C'} L^{C'} N^{-1-10\tau_* -12d n_A},
\end{equation}
where the constants may depend on the fixed bounds for $A$, with powers $C'$ independent of $\kappa,d_f,d_g$.

Moreover, we may integrate conditions on any omitted edges of $A$ against their own probabilities $\dd\omega_e/w_e$ before taking the majorant $\bar F_A$, in which case we use the resulting upper bound on the restricted integral of~\eqref{eq:localmajor} in its place. Likewise, a factor in $B_0$ that is an integral over times may be combined with the integration on an edge of $D_A$, provided that the new time preserves the root-time convention, the coordinate and volume estimates, and the exterior hypotheses of Proposition~\ref{p:usecoarse}.
\end{proposition}

\begin{proof}
\emph{Step 1 (Clipping, insertion of the specified sum, and weight cancellation).}
Replacing $B_0$ by $\min(B_0,1)$ preserves the indicator upper bound $\ind_{\{\text{occ}\}}\le \sum \min(B_0,1)$ while giving a uniform polynomial bound for the summation rule. For each specification, multiply by $2N^\epsilon/(b(A)\prod_{e\in A} w_e)$ times the retained sum $\mathcal Z_{\rm ret}$ (which is at least $1$ by~\eqref{eq:seedlower}, Proposition~\ref{p:selection}, and Lemma~\ref{l:goodtimes}).

Put $j:=g(H)-g(A)\ge 0$. Because $D$ spans $H$ and $D_A=D\cap A$ spans $A$ (after bridge restoration), the number of edges outside $D\cup A$ equals the increase in cycle rank from $A$ to $H$:
\begin{equation*}
 \#\bigl(E(H)\setminus(E(D)\cup E(A))\bigr)
 = \#(E(H)\setminus E(D)) - \#(E(A)\setminus E(D_A))
 \le g(H) - g(A) = j .
\end{equation*}
Applying~\eqref{eq:cancelA} of Lemma~\ref{l:chordfactor} together with the rank tilt $N^{\alpha j}$ therefore leaves at most
\begin{align*}
 &2 C^k N^{\epsilon + \alpha j}\min(B_0,1)\,
  \frac{b(H)\prod_{e\in H\setminus D} w_e}{b(A)\prod_{e\in A} w_e}
  \prod_{e\in D}\dd\omega_e \prod_{e\in H\setminus D}\frac{\dd\omega_e}{w_e} \\
 &\qquad\le 2 C^k N^{\epsilon + (\alpha+\zeta)j}\min(B_0,1)\,\Lambda_A
  \prod_{e\in D}\dd\omega_e \prod_{e\in H\setminus D}\frac{\dd\omega_e}{w_e}.
\end{align*}
Because $A$ has bounded size $k(A)\le k_{\rm lim}$ and every edge satisfies $w_e\gtrsim (NL)^{-1}$ by~\eqref{eq:w}, we have $\min(B_0,1)\Lambda_A \le (CNL)^{k_{\rm lim}}$. Integrating out omitted probabilities outside $A$ at cost $1$, the summation rule of Section~\ref{s:count} applies with the original tree times.

\emph{Step 2 (Exterior integration at fixed graph size).}
At each fixed size $n$, restore $B_0$ ($\min(B_0,1)\le B_0$), integrate any retained conditions on omitted edges of $A$ against their probabilities $\dd\omega_e/w_e$, and bound any combined-time product measure on $D_A$ before applying~\eqref{eq:vol}. Holding the root measurement $z$ and all pins in $D_A$ fixed, we claim that the exterior pins $D\setminus D_A$ integrate to at most
\begin{equation}\label{eq:outsidepay}
 \int \ind_{\{\text{admitting}\}}\prod_{e\in D\setminus D_A}\dd\nu_e
 \le C^k N^{-(d_0/2)\ind_{\{j>0\}}}.
\end{equation}
Indeed:
\begin{itemize}[leftmargin=1.8em,itemsep=0.12em]
 \item If $j=0$, then $H$ has no chords and no distinguished edges outside $A$; thus the exterior prunes away without restored bridges ($n_b-n_A=0$) at cost $C^k$ by~\eqref{eq:pinmasses}.
 \item If $j>0$, then either there is an exterior distinguished edge---giving at most $N^{-2/3+15\nu_1}\ll N^{-d_0/2}$ by~\eqref{eq:slowpin}---or there is an exterior chord in $E(H)\setminus(E(D)\cup E(A))$. In the latter case, every exterior edge on its fundamental cycle is present by Proposition~\ref{p:selection}\ref{it:present} and $4\alpha<\alpha_0$; moreover, if its $D$-path has fewer than eight exterior edges, it avoids $A$ completely by Proposition~\ref{p:reduce}. Thus the conditional estimate~\eqref{eq:useone} of Proposition~\ref{p:usecoarse} applies and gives $C^k N^{13\nu_1 G - d_0}\le C^k N^{-d_0/2}$ (since $13\nu_1 G < d_0/100$ by~\eqref{eq:costsmall}).
\end{itemize}

\emph{Step 3 (Exponent budget and summation).}
Using the uniform majorant $\bar F_A$ on $D_A$ and Tonelli's theorem, the integral in~\eqref{eq:vol} is bounded by the product of~\eqref{eq:localcost} and~\eqref{eq:outsidepay}. Write $n_b-n_A\ge 0$ for the number of exterior restored bridges (note $n_b-n_A=0$ if $j=0$, and $n_b-n_A\le G$ if $j>0$). After~\eqref{eq:targetcost} cancels the internal bridge powers $N^{12d n_A}$, the remaining $N$-exponent beyond labelling ($N^n\cdot N^{1-n}=N$), selection loss ($N^\epsilon$), and the summation loss is
\begin{equation*}
 (\alpha+\zeta)j + 12d(n_b - n_A) - \frac{d_0}{2}\ind_{\{j>0\}} - 1 - 10\tau_*
 \le -1 - 10\tau_* ,
\end{equation*}
because for $j=0$ the first three terms vanish, while for $j>0$ we have $d\le 2\lambda$ and
\begin{equation*}
 (\alpha+\zeta)j + 12d(n_b-n_A)
 \le (\alpha+\zeta+24\lambda)G
 < \frac{d_0}{4} < \frac{d_0}{2}
\end{equation*}
by~\eqref{eq:costsmall} and~\eqref{eq:morepowers}. Multiplying by $N$ for labellings leaves $N^{-10\tau_*+\epsilon}$. All remaining factors---the chart count~\eqref{eq:chartnumber}, the velocity cost~\eqref{eq:velcost} (including the allowed variation at the end of Section~\ref{s:vol}, at most $N^{8d_g}$), the bridge factors $(\bk^C L^C)^{n_b}$, the allowed scale choices $L^C$, and the prefactors in~\eqref{eq:targetcost}---are bounded by $C_T\bk^{C''} L^{C''} N^{8d_g}$ (with $C''$ independent of $\kappa,d_f,d_g$), which is at most $N^{\tau_*}$ for sufficiently small $\kappa,d_g$ and large $N$. Applying the summation rule with tolerance $\tau_*$ yields $O(N^{-8\tau_*+\epsilon})=O(N^{-7\tau_*})$ since $\epsilon<\tau_*$ by~\eqref{eq:morepowers}.
\end{proof}

\subsubsection{Standing conventions and three structural tools}

Hereafter, we work directly with~\eqref{eq:localcost}. In Sections~\ref{s:spread} and~\ref{s:twomarks}, we split the true dyadic scales on $D_A$ before applying~\eqref{eq:vol}, using~\eqref{eq:bridgealternative} on restored bridges; since $A$ has bounded size, this introduces only a fixed power of $L$ choices. Because~\eqref{eq:localcost} has bounded dimension, factors $\bk^C L^C$ (including the root phase volume whenever no further restriction on it is used) are absorbed into $\pk$. We make repeated use of three facts:
\begin{enumerate}[label=\textup{(\alph*)}]
 \item\label{it:neg}
 \emph{Negative-weight loss:} by Lemma~\ref{l:grow}, the sum of $(-\log_N w_f)_+$ over all edges added to the initial specified graph is at most $400(G+1)^3\alpha$, and for cycle tests the initial graph adds at most $\alpha$ by~\eqref{eq:morepowers}. We set
 \begin{equation*}
  \delta_A = 500(G+1)^3\alpha < \frac{a}{10^4}
 \end{equation*}
 as a common upper bound on these losses (the strict inequality follows from $10^8(G+1)^4\alpha<a$ in~\eqref{eq:morepowers}).
 \item\label{it:thresholdtree}
 \emph{Threshold connectivity on $D_A$:} for any $x>N^{2\lambda}$ (and any $x>N^{b_+}$ when there is no extra prescribed removal), the edges of $D_A$ with weight above $x$ connect each component of $A$ above $x$ by Proposition~\ref{p:reduce}. The same holds with weak inequalities upon passing to a slightly smaller threshold. In particular, by simplicity of the graph, the presence of two distinct edges above such a threshold implies at least two such tree edges in $D_A$.
 \item\label{it:localrough}
 \emph{Local tested chord:} on $A$ itself, a single tested chord obeying the path requirements of Proposition~\ref{p:usecoarse} bounds the measure of admitting configurations in~\eqref{eq:localcost} (before inserting~\eqref{eq:localmajor}) by $\preceq N^{13\nu_1 G - d_0}$. Indeed, all hard edges incident to $A$ belong to $A$ by Section~\ref{s:reduce}\ref{it:growone}, so the comparison along $D_A$ uses only the root and these pins, and the proof of~\eqref{eq:useone} applies directly on $D_A$.
\end{enumerate}

\subsection{Three velocity tests and a repeated approach}\label{s:velocity}

\subsubsection{Velocity sensitivity and smooth comparison on \texorpdfstring{$D_A$}{DA}}

We use a direct consequence of Section~\ref{s:kernels}. Along any bounded number of smooth flow steps (under $E$ plus fixed integrable additional forces) and fixed translations in either direction, perturbing one velocity translation by $v$ changes the final phase by
\begin{equation}\label{eq:velocitychange}
 |\Delta z| \ge c |v| .
\end{equation}
Indeed, each subsequent smooth flow step and fixed translation has a uniformly Lipschitz inverse (with constant at most $e^{Cl}$ for total step length $l$). The same lower bound holds for the change in the time-zero difference between the two endpoint phases of a tree path, because only one endpoint lies below the perturbed edge.

\paragraph{Smooth comparison on $D_A$.}
When $A$ has no distinguished edge and every edge incident to $A$ has weight at most $2N^M$ ($M\ge 0$), start at the measured root phase and propagate along $D_A$ using $E$ and the pin translations. Then the phase error on $[-\bar T,s]$ satisfies
\begin{equation*}
 \max_{i\in V(A)}\sup_{[-\bar T,s]}\bigl(|X_i-Z_i|+|V_i-P_i|\bigr)
 \le C\min\bigl(\bk^C,\, R_0 N^{M/2+2\gamma} + P_0\ind_{\{n_A>0\}}\bigr) .
\end{equation*}
Indeed:
\begin{itemize}[leftmargin=1.8em,itemsep=0.12em]
 \item by~\eqref{eq:remainder}, the exterior acceleration minus $E(t,X_i)$ has primitive of size at most $\tfrac{1}{2}C_1 L\sqrt{h}\,\varrho(t)\lesssim R_0 N^{\gamma+o(1)}$ (since $R_0=N^{-1/2}$ and $e^{T/h}=\exp(TL^{4/5})=N^{o(1)}$);
 \item each $i\in V(A)$ has at most $K_0$ strong neighbours, none of which is a binary (as $A$ has no distinguished edge) and each of which has weight at most $2N^M$, so~\eqref{eq:trace} bounds their impulses by $O(R_0 L^{1/2} N^{M/2})$;
 \item propagating these $O(R_0 N^{M/2+2\gamma})$ primitive errors together with the $O(P_0)$ bridge errors (counted once per restored bridge) along the bounded tree $D_A$ as in~\eqref{eq:roughaccurate} and Proposition~\ref{p:restore}, and combining with~\eqref{eq:truebounds} and the triangle inequality over boundedly many translations, yields the bound.
\end{itemize}

\subsubsection{The three velocity tests}

\begin{proposition}\label{p:velocitytests}
On the initial events of Section~\ref{s:plain}, the probability of any occurrence of~\eqref{eq:Wtestloc}, \eqref{eq:Dtestloc}, or~\eqref{eq:Ptestloc} at time $s$ is $O(N^{-7\tau_*})$.
\end{proposition}

\begin{proof}
\emph{Step 1 (Specification, phase proximity, and parameter table).}
Apply Proposition~\ref{p:seedprob} with $B_0=1$ and no prescribed removal. In each test, the witnessing edge $e$ has relative phase $|X_i-X_j|+|V_i-V_j|=O(\bk^C Q)$ at some time $t_*\in[0,s]$ by~\eqref{eq:travel} and the definition of $q$: take any time in the occupied bin (replacing negative times by $0$) in the first two rows, and $t_*=0$ in the third (when $q=1$, \eqref{eq:travel} and compact support supply the $O(\bk^C)$ bound). Moreover, the two weights on $e,f$, in some order, are at least $N^{1-\varrho} Q^2$ and $N^h$ with
\begin{equation*}
\begin{array}{c|ccc}
 & Q & \varrho & h\\ \hline
 \eqref{eq:Wtestloc} & Q     & \rho   & \lambda   \\
 \eqref{eq:Dtestloc} & Q     & \rho   & \sigma/2  \\
 \eqref{eq:Ptestloc} & q_e^0 & \rho_* & \lambda_* .
\end{array}
\end{equation*}
In row two, $\dd D_e^*\le A_0 L \widehat q_e\,\dd\omega_e$ together with $D_e^*(Q)\ge N^{-a}$ and $Q\le N^{-\sigma}$ gives
\begin{equation*}
 w_e \ge w_e(Q) \ge \frac{N^{-a}}{A_0 L Q} \ge \frac{N^{\sigma-a}}{A_0 L} \ge N^{\sigma/2},
\end{equation*}
since $a=\sigma/10^4<\sigma/4$.

\emph{Step 2 (Weight localization and $\Lambda_A$).}
Localize $\max_A w\in[N^M,2N^M]$ in $O(L)$ dyadic choices via~\eqref{eq:smalltree}. Since $2N^M\ge N^{1-\varrho} Q^2$ and $Q\gtrsim S=N^{-1/3}$ by~\eqref{eq:q}, setting
\begin{equation*}
 R_v := R_0 N^{(M+\varrho)/2} = N^{-(1-M-\varrho)/2}
\end{equation*}
gives $R_v\gtrsim Q\gtrsim N^{-1/3}$, and hence $M\ge \tfrac{1}{3}-\varrho-o(1)>\tfrac{3}{10}$. Both edges $e,f$ have weight at least $N^h$ (as $N^{1-\varrho}Q^2\gtrsim N^{1/3-\varrho}\gg N^h$), and $h>b_+$ in every row by~\eqref{eq:coordpowers} and Section~\ref{s:local}. Because there is no prescribed removal, Section~\ref{s:specified}\ref{it:thresholdtree} ensures that $D_A$ contains both a maximum-weight edge ($\ge N^M$) and a second distinct edge of weight $\ge N^h$; combining with~\ref{it:neg} gives
\begin{equation*}
 \Lambda_A \le N^{-M - h + \delta_A} .
\end{equation*}

\emph{Step 3 (Admitting mass and exponent verification).}
We claim that before inserting $\Lambda_A$, the admitting measure in~\eqref{eq:localcost} satisfies
\begin{equation}\label{eq:velocitygain}
 \int \ind_{\{\text{admitting}\}}\,\dd z\prod_{e'\in D_A}\dd\nu_{e'}
 \pk R_v^2 N^{15\nu_1}
 = N^{-1 + M + \varrho + 15\nu_1} .
\end{equation}
Split into two cases:
\begin{itemize}[leftmargin=1.8em,itemsep=0.12em]
 \item If $A$ contains a distinguished edge, \eqref{eq:slowpin} immediately gives a factor $N^{-2/3+15\nu_1}\lesssim R_v^2 N^{15\nu_1}$ (since $R_v\gtrsim N^{-1/3}$), yielding~\eqref{eq:velocitygain}.
 \item Otherwise $A$ has no distinguished edge. By enlargement rule~\ref{it:growone}, every edge incident to $A$ has weight at most $\max(N^{\eta_0},2N^M)=2N^M$. Since $P_0=R_0 N^{3d}\le R_0 N^{M/2}$ (as $3d\le 6\lambda<M/2$) and $4\gamma<\varrho$, the smooth comparison on $D_A$ above has uniform phase error $O(R_v)$ on $[-\bar T,s]$. Because the true relative phase across $e$ at $t_*$ is $O(\bk^C Q)=O(\bk^C R_v)$, the two comparison phases of $e$ at $t_*$ also differ by $O(\bk^C R_v)$, and evolving both back to time $0$ under the Lipschitz field $E$ leaves their time-zero comparison phases within $O(\bk^C R_v)$. Pick any edge $e_1$ on the connecting path of $e$ in $D_A$ and fix all other variables; by~\eqref{eq:velocitychange}, the velocity offset $u_{e_1}$ is confined to a set of diameter $O(\bk^C R_v)$ in $\R^3$. Since $|u|^{-1}$ is radially decreasing, integrating $|u|^{-1}\,\dd u$ over any ball of radius $R$ costs at most $2\pi R^2$, so~\eqref{eq:roughdensity} or~\eqref{eq:bridgepin} bounds the $u_{e_1}$-integral by $O(\bk^C L^C R_v^2)$, proving~\eqref{eq:velocitygain}.
\end{itemize}
Multiplying~\eqref{eq:velocitygain} by $\Lambda_A\le N^{-M-h+\delta_A}$ cancels $N^M$ identically and leaves
\begin{equation*}
 \int \bar F_A\,\dd z\prod_{e'\in D_A}\dd\nu_{e'}
 \pk N^{-1 - (h-\varrho) + 15\nu_1 + \delta_A} .
\end{equation*}
Since $d=b_+$ (no prescribed removal) and $n_A\le G$,~\eqref{eq:targetcost} follows once
\begin{equation*}
 12b_+ G + 10\tau_* + 15\nu_1 + \delta_A < h - \varrho
\end{equation*}
holds in each row. Indeed, by~\eqref{eq:coordpowers}, \eqref{eq:morepowers}, and Section~\ref{s:local}, every term on the left is bounded by $a/10^4$, so the left-hand side is $<a/10^3$, whereas $h-\varrho$ equals $\lambda-\rho>\lambda/2$, $\sigma/2-\rho>\sigma/4$, and $\lambda_*-\rho_*>\lambda_*/2$ in the three rows, all strictly exceeding $10^3 a$.
\end{proof}

\subsubsection{The repeated-approach test}

\begin{proposition}\label{p:repeatloc}
On the same initial events, the probability of an occurrence of~\eqref{eq:Rtestloc} at time $s$ is $O(N^{-7\tau_*})$.
\end{proposition}

\begin{proof}
Apply Proposition~\ref{p:seedprob} with $B_0=1$ and no prescribed removal.

\emph{Step 1 (Weight bound and cyclic case).}
In~\eqref{eq:Rtestloc}, we have $w_f\ge N^{1-3\sigma}>N^{7/10}$ and $w_e\ge D_e^*/(A_0 L)\ge N^{-a}$. Thus $f$ is hard and belongs to the spanning forest $D_A$. Combining $w_f^{-1}\le N^{-1+3\sigma}$ with $w_e^{-1}\le N^a$ (if $e\in D_A$) and Section~\ref{s:specified}\ref{it:neg} gives
\begin{equation*}
 \Lambda_A \le N^{-1 + 3\sigma + a + \delta_A} .
\end{equation*}
If $A$ contains a cycle, then every edge on that cycle has weight at least $\min(N^{-a}, N^{-4\alpha})\ge N^{-\alpha_0}$ by~\eqref{eq:morepowers} and enlargement, so all cycle edges are present. Section~\ref{s:specified}\ref{it:localrough} then bounds the admitting measure by $\preceq N^{13\nu_1 G - d_0}$. Multiplying by $\Lambda_A$ gives
\begin{equation*}
 \preceq N^{-1 - d_0 + 3\sigma + a + \delta_A + 13\nu_1 G},
\end{equation*}
which verifies~\eqref{eq:targetcost} since $3\sigma + a + \delta_A + 13\nu_1 G + 12dG + 10\tau_* < d_0$.

\emph{Step 2 (Tree case via repeated close approach).}
Suppose $A$ is a tree, so there are no internal removals ($n_A=0$ and $D_A=A$). Root $A$ at an endpoint of $e$ with root time $0$. By~\eqref{eq:localtree},
\begin{equation*}
 w_e \le \frac{N^{1+\delta_*}}{w_f} \le N^{3\sigma+\delta_*} \le N^{4\sigma},
\end{equation*}
so $e$ is neither distinguished nor hard. Its endpoints make two separated close approaches:
\begin{itemize}[leftmargin=1.8em,itemsep=0.12em]
 \item \emph{At the pin time $t_e$:} by~\eqref{eq:pointscale} and $w_e\ge N^{-a}$, we have $\widehat r_e(t_e)\widehat q_e(t_e)\le N^{-1/2+d_2+a/2}$, and $\widehat r_e\lesssim \widehat q_e$ gives distance at most $N^{-1/5}$ at $t_e$.
 \item \emph{At a separated time $t$:} the condition $R_e\ge N^{-1/1000}$ in~\eqref{eq:Rtestloc} means $\omega_e\{|t-t_e|>\Delta_0\}\ge N^{-1/1000}$. By~\eqref{eq:outreach},
 \begin{equation*}
  \omega_e\{\widehat r_e\widehat q_e > R_0 N^{1/1000}\}
  \pk N^{-2/1000} = o(N^{-1/1000}),
 \end{equation*}
 so there exists $t\in[-\bar T,s]$ with $|t-t_e|>\Delta_0$ such that $\widehat r_e(t)\widehat q_e(t)\le R_0 N^{1/1000}=N^{-1/2+1/1000}$. Using $\widehat r_e\lesssim \widehat q_e$ and the negative-time shear convention gives distance at most $N^{-1/5}$ at $t$ as well.
\end{itemize}
By~\eqref{eq:roughaccurate}, the comparison trajectories of the endpoints of $e$ stay within $N^{-1/10}$ of the true trajectories throughout $[-\bar T,s]$, so they approach within $O(N^{-1/10})$ at time $t$. Fix the hard edge set incident to $A$ (boundedly many choices) and hold fixed all variables except the velocity offset $u_e$ on $e$; this fixes the root trajectory and all additive forces $B_i$ on $A$. Applying~\eqref{eq:hitcost} and~\eqref{eq:roughdensity} at $a=t_e$ with gap $D=\Delta_0=N^{-3/100}$, tolerance $p=O(N^{-1/10})$, and speed ceiling $V_*=\bk^C$ yields cost
\begin{equation*}
 \pk \frac{N^{-1/10}}{\Delta_0} = \pk N^{-7/100} .
\end{equation*}
Multiplying by $\Lambda_A\le N^{-1+3\sigma+a+\delta_A}$ gives $\pk N^{-1-7/100+3\sigma+a+\delta_A}$, which satisfies~\eqref{eq:targetcost} (as $n_A=0$ and $3\sigma+a+\delta_A+10\tau_*\ll 7/100$).
\end{proof}

\subsection{An integral over a cycle with separated times}\label{s:lag}

Integrate independent smooth characteristics of $E$ over bounded initial phase volumes, with free continuation to negative times. In the next lemma we first take fixed bounds, then record the polynomial dependence when the bounds grow with $\bk$.

\begin{lemma}\label{l:lag}
Consider a simple cycle of length $n\ge 3$, with $n$ bounded in advance, and assign to its edges scales $0<p_i\le C q_i$ and $0<q_i\le C$. On each edge with endpoints $X,Y$, consider the integrand
\begin{equation*}
 W_i(t_i)=\frac{\ind_{\{|X-Y|(t_i)\le C p_i,\
                     |X'-Y'|(t_i)\le C q_i\}}}{p_i^3 q_i}.
\end{equation*}
For $0<D_1\le 1$, integrate over all vertex phases and all times $t_i\in[-\bar T,T]$ subject to the span constraint
\begin{equation*}
 D_1\le\max_i t_i-\min_i t_i\le C D_1 .
\end{equation*}
Then, under~\eqref{eq:fieldnorm}, the integral of $\prod_i W_i(t_i)$ is at most $C_n D_1^{n-4}$, and in particular at most $C_n/D_1$.
\end{lemma}

\begin{proof}
\emph{Step 1 (Fixed-time phase integral).}
Label the cycle vertices $v_1,\ldots,v_n$ cyclically so that edge $j$ joins $v_{j-1}$ and $v_j$ (indices modulo $n$). Fix the times $(t_1,\ldots,t_n)$ and set
\begin{equation*}
 Q := \max_{1\le j\le n} q_j,\qquad
 d_i := |t_i - t_{i+1}|,\qquad
 m_i := \max(q_i, q_{i+1}) .
\end{equation*}
Pick any index $i$ with $d_i>0$ (recall that the span constraint forces $\max_i d_i\ge D_1/n>0$). On the support of $W_i(t_i) W_{i+1}(t_{i+1})$, the phase differences across edges $i$ and $i+1$ satisfy $|z_{v_{i-1}}(t_i)-z_{v_i}(t_i)|\le C q_i$ and $|z_{v_{i+1}}(t_{i+1})-z_{v_i}(t_{i+1})|\le C q_{i+1}$ (using $p_j\le C q_j$). By inverse Lipschitz continuity of the smooth flow of $E$ from $t_i$ and $t_{i+1}$ back to time $0$,
\begin{equation*}
 |z_{v_{i-1}}(0) - z_{v_i}(0)| \le C q_i,\qquad
 |z_{v_{i+1}}(0) - z_{v_i}(0)| \le C q_{i+1},
\end{equation*}
and hence the outer endpoints satisfy the $v_i$-independent constraint
\begin{equation*}
 |z_{v_{i-1}}(0) - z_{v_{i+1}}(0)| \le C(q_i + q_{i+1}) \le 2C m_i .
\end{equation*}
We now integrate the $n$ vertex phases in two stages:
\begin{itemize}[leftmargin=1.8em,itemsep=0.12em]
 \item \emph{Common vertex $v_i$ of edges $i,i+1$:} hold all other $n-1$ vertex phases fixed. By~\eqref{eq:twotime} (Lemma~\ref{l:separation} under~\eqref{eq:fieldnorm}), the joint density of $(X_{v_i}(t_i), X_{v_i}(t_{i+1}))$ with respect to the initial phase volume $\dd z_{v_i}(0)$ is at most $C d_i^{-3}$, while the two spatial indicators restrict them to balls of radii $C p_i$ and $C p_{i+1}$ (volume $O(p_i^3 p_{i+1}^3)$). Dividing by $p_i^3 q_i \cdot p_{i+1}^3 q_{i+1}$ gives
 \begin{equation*}
  \int W_i(t_i) W_{i+1}(t_{i+1})\,\dd z_{v_i}(0)
  \le \frac{C p_i^3 p_{i+1}^3}{p_i^3 q_i\, p_{i+1}^3 q_{i+1}\, d_i^3}
  = \frac{C}{q_i q_{i+1} d_i^3} .
 \end{equation*}
 \item \emph{Remaining path ($n-1$ vertices, $n-2$ edges $j\ne i,i+1$):} parametrize the remaining $n-1$ initial phases by the starting phase $z_{v_{i+1}}(0)$ (volume $O(1)$) and the successive relative phase offsets $(x_j,u_j)$ at the test times $t_j$ ($j\ne i,i+1$). By triangularity in path order and Hamiltonian volume preservation of the smooth flow, this change of variables has unit absolute Jacobian. Each remaining test $W_j(t_j)$ restricts $(x_j,u_j)$ to balls of radii $C p_j, C q_j$ and divides by $p_j^3 q_j$, costing $C p_j^3 q_j^3/(p_j^3 q_j) = C q_j^2$.
 \item \emph{Velocity-volume gain when $m_i<Q$:} if $m_i<Q$, then some remaining edge $j_*\notin\{i,i+1\}$ attains $q_{j_*}=Q$. Fixing $z_{v_{i+1}}(0)$, all offsets on $j\ne j_*$, and $x_{j_*}$,~\eqref{eq:velocitychange} implies that the outer constraint $|z_{v_{i-1}}(0)-z_{v_{i+1}}(0)|\le 2C m_i$ confines $u_{j_*}$ to a set of diameter $O(m_i)$ in $\R^3$ (volume $O(m_i^3)$ instead of $O(Q^3)$), gaining a factor $(m_i/Q)^3$. When $m_i=Q$, $(m_i/Q)^3=1$, so this factor holds in all cases.
\end{itemize}
Multiplying the factors, using the identity $q_i q_{i+1}/m_i = \min(q_i,q_{i+1})$, and minimizing over $i$ bounds the fixed-time phase integral by
\begin{align*}
 \min_{1\le i\le n}
 \frac{C_n (m_i/Q)^3 \prod_{j\ne i,i+1} q_j^2}{q_i q_{i+1} d_i^3}
 &= \min_{1\le i\le n}
    \frac{C_n \prod_{j=1}^n q_j^2}{Q^3 \bigl(d_i (q_i q_{i+1}/m_i)\bigr)^3} \\
 &= \frac{C_n \prod_{j=1}^n q_j^2}
         {Q^3 \bigl(\max_{1\le i\le n} d_i \min(q_i,q_{i+1})\bigr)^3} .
\end{align*}

\emph{Step 2 (Time integration).}
Let $u\le v$ be the two smallest speeds among $q_1,\ldots,q_n$ (counted with multiplicity), designate one edge $i_0$ with $q_{i_0}=u$, and fix an adjacent pair $\{k,k+1\}$ avoiding $i_0$ (possible since $n\ge 3$); set $d:=d_k=|t_k-t_{k+1}|$.
\begin{itemize}[leftmargin=1.8em,itemsep=0.12em]
 \item \emph{Denominator lower bound:} the span condition $\max_j t_j - \min_j t_j \ge D_1$ implies $\max_i d_i \ge D_1/n$ (hence $d_i\min(q_i,q_{i+1})\ge D_1 u/n$ for that $i$), while on $\{k,k+1\}$ both speeds are at least $v$ (hence $d_k\min(q_k,q_{k+1})\ge d v$). Therefore
 \begin{equation*}
  \max_{1\le i\le n} d_i \min(q_i,q_{i+1})
  \ge \max\!\left(\frac{D_1 u}{n},\, d v\right)
  \ge \frac{D_1 u + d v}{2n} .
 \end{equation*}
 \item \emph{Numerator upper bound:} writing the ordered speeds as $u=q_{(1)}\le v=q_{(2)}\le\cdots\le q_{(n)}=Q$ and bounding $q_{(2)}\le Q$ once and $q_{(r)}\le C$ for $3\le r\le n-1$ gives
 \begin{equation*}
  \prod_{j=1}^n q_j^2
  = u^2 \cdot v^2 \cdot Q^2 \prod_{r=3}^{n-1} q_{(r)}^2
  \le C^{2(n-3)} u^2 (v Q) Q^2
  = C_n Q^3 u^2 v .
 \end{equation*}
\end{itemize}
Holding the $n-1$ times $\{t_j : j\ne k+1\}$ fixed and integrating $t_{k+1}$ over $\R$ (with $d=|t_k-t_{k+1}|$) yields
\begin{align*}
 \frac{\prod_{j=1}^n q_j^2}{Q^3}
 \int_{-\infty}^\infty
 \frac{\dd t_{k+1}}{\bigl(\max_i d_i \min(q_i,q_{i+1})\bigr)^3}
 &\le C_n u^2 v \int_0^\infty (D_1 u + d v)^{-3}\,\dd d \\
 &= C_n u^2 v \left[-\frac{1}{2v(D_1 u + d v)^2}\right]_{d=0}^{d=\infty} \\
 &= \frac{C_n}{2 D_1^2} .
\end{align*}
For the remaining $n-1$ times, $t_k\in[-\bar T,T]$ ranges over length $T+\bar T\le C$, and the span constraint $\max_j t_j-\min_j t_j\le C D_1$ restricts each of the other $n-2$ times to $[t_k-C D_1, t_k+C D_1]$, contributing volume $O_n(D_1^{n-2})$. Multiplying gives
\begin{equation*}
 C_n D_1^{-2}\cdot D_1^{n-2} = C_n D_1^{n-4} \le \frac{C_n}{D_1} ,
\end{equation*}
since $n\ge 3$ and $0<D_1\le 1$.

\emph{Step 3 (Polynomial growth in $\bk$).}
If the radii of the initial phase boxes and the constants in both test numerators of $W_i$ are increased from $C$ to $\bk^C$, the result gains at most a factor $\bk^{C'}$: every ball volume in the integrations above grows polynomially in $\bk$, the two-time bound~\eqref{eq:twotime} in phase volume follows directly from the global separation inequality~\eqref{eq:lowerflow} without dependence on the support radius, and the inverse Lipschitz bounds of the smooth flow are global. We use this variant only for bounded $n$.
\end{proof}

\subsection{A cycle with two large weights}\label{s:spread}

Fix the parameter triple $(b',a',k')$ of the cycle occurrence in Section~\ref{s:sync} and the indicated cycle $C_0$. Its enlargement $A$ is independent of the reduction list, and $b'$ can be much smaller than $b_+$.

\subsubsection{Time assignment and a large-span fundamental cycle}
Assign times to the edges of $A$ as follows:
\begin{itemize}[leftmargin=1.8em,itemsep=0.15em]
 \item On $C_0$, use the two quantile intervals of Lemma~\ref{l:span}. If the outer interval belongs to a nonisolated edge $e$ of type~\ref{it:weakD}, prescribe its removal in $A$ as in Section~\ref{s:pins}; Proposition~\ref{p:local}\ref{it:large} then gives $w_e<N^{2\lambda}$ and~\eqref{eq:prescribedD}. The second interval lies in its $I_e^0$, as required.
 \item On every remaining edge of $A$ (including omitted edges), use $I_e^0$ by Lemma~\ref{l:goodtimes}.
\end{itemize}
By~\eqref{eq:centralspan} and the weight lower bounds, every isolated edge in $A$ satisfies $|t_e-\tau_e|\le\bk^C h_e$.

For each chord $f$ of $D_A$ in $A$, let $C_f$ denote its fundamental cycle and let $D(f):=\diam\{t_e : e\in C_f\}$ denote the span of the assigned times on $C_f$. We claim that there exists $f\in C_0\setminus D_A$ such that
\begin{equation}\label{eq:fundgap}
 D(f)\ge\frac{\Delta(C_0)}{3G},\qquad
 D(f)w_f\ge\frac{N^{-2a'}}{3G}.
\end{equation}
Indeed, the symmetric difference $C_0\triangle\bigoplus_{f\in C_0\setminus D_A} C_f$ has even degree at every vertex and contains only edges of the spanning tree $D_A$, so it is empty; hence $C_0=\bigoplus_{f\in C_0\setminus D_A} C_f$ modulo~$2$. Moreover, the family $\{C_f : f\in C_0\setminus D_A\}$ is connected by edge overlaps: if it partitioned into two nonempty edge-disjoint subfamilies, each subfamily would sum modulo~$2$ to a nonempty proper even subgraph of the simple cycle $C_0$ (since each chord $f$ occurs in only one $C_f$), which is impossible. Because the diameter of a union of overlapping intervals is bounded by the sum of their diameters, Lemma~\ref{l:span} yields
\[
 \sum_{f\in C_0\setminus D_A} D(f)
 \ge \diam\{t_e : e\in C_0\}
 \ge \frac{\Delta(C_0)}{3}.
\]
Since $|C_0\setminus D_A|\le G$, some $f\in C_0\setminus D_A$ obeys $D(f)\ge\Delta(C_0)/(3G)$. Multiplying by $w_f\ge m(C_0)$ and using the cycle-test inequality $\Delta(C_0)m(C_0)\ge N^{-2a'}$ gives~\eqref{eq:fundgap}. We sum over the bounded choices of $f$ and over dyadic ranges
\[
 D_1\le D(f)\le 2D_1,\qquad N^M\le\max_{e\in A} w_e\le 2N^M,
\]
incurring $O(L)$ choices per scale by~\eqref{eq:smalltree}.

\begin{proposition}\label{p:twolarge}
On the initial events of Section~\ref{s:plain}, the probability of a cycle occurrence at $s$ for which $A$ contains no distinguished edge is $O(N^{-7\tau_*})$ under either of the following hypotheses.
\begin{enumerate}[label=\textup{(\alph*)}]
 \item\label{it:onecycle} $A$ has cycle rank one;
 \item\label{it:twoweights} at least two distinct edges of $A$ have weights at least $N^{\mu_1}$.
\end{enumerate}
\end{proposition}

\begin{proof}
Apply Proposition~\ref{p:seedprob} with $B_0=1$.

\medskip\noindent\emph{Step 1: Bounding the tree-weight factor $\Lambda_A$.}
We claim that
\begin{equation*}
 \Lambda_A\le N^{-M}
 \begin{cases}
  N^{-b'} & \text{in~\ref{it:onecycle}},\\
  N^{-\mu_1+\delta_A} & \text{in~\ref{it:twoweights} of rank at least two}.
 \end{cases}
\end{equation*}
\begin{itemize}[leftmargin=1.8em,itemsep=0.2em]
 \item In case~\ref{it:twoweights} (with cycle rank at least two), applying Section~\ref{s:specified}\ref{it:thresholdtree} at the thresholds $N^M$ and $N^{\mu_1}$ (both exceeding $N^{2\lambda}$) guarantees that $D_A$ contains an edge of weight at least $N^M$ and at least two distinct edges of weight at least $N^{\mu_1}$. Choosing a maximum-weight edge in $D_A$ together with a second tree edge of weight at least $N^{\mu_1}$, and accounting for any weights below~$1$ via Section~\ref{s:specified}\ref{it:neg}, yields $\Lambda_A\le N^{-M-\mu_1+\delta_A}$.
 \item In case~\ref{it:onecycle} (cycle rank one), we have $n_A=0$, the cycle test is of type~\ref{it:syncsingle} (every edge of $C_0$ has weight $\ge N^{b'}\ge 1$), and all enlargement additions are bridges of weight above $N^{\eta_0}\ge 1$. If no removal was prescribed, we remove a least-weight edge of the unique cycle $C_0$, so $D_A$ retains both a maximum-weight edge ($\ge N^M$) and another edge of weight $\ge N^{b'}$. If a removal was prescribed (for a nonisolated edge $e$ of type~\ref{it:weakD}), then some edge $e'\sim e$ satisfies $w_{e'}>N^{3/10}$: otherwise every occupied shell $U\gtrsim N^{-1/3}$ would obey
 \[
  N^{1-\rho}U^2 \gtrsim N^{1/3-\rho} > N^{3/10} \ge \max_{e'\sim e} w_{e'},
 \]
 witnessing isolation. By rule~\ref{it:growone}, this larger edge $e'$ lies in $A$, whereas $w_e\le N^{2\lambda}\ll N^{3/10}$ by Proposition~\ref{p:local}\ref{it:large}. Removing $e$ therefore again leaves in $D_A$ a maximum-weight edge ($\ge N^M$) and another weight at least $N^{b'}$, with every weight in $D_A$ at least~$1$, yielding $\Lambda_A\le N^{-M-b'}$.
\end{itemize}

\medskip\noindent\emph{Step 2: Position tolerance on the closing chord $f$.}
Set $P:=\min(1,R_0 N^{M/2+\tau_*})$. Because $A$ contains no distinguished edge and all incident weights are at most $2N^M$ by rule~\ref{it:growone}, the smooth comparison of Section~\ref{s:velocity} has uniform phase error on $[-\bar T,s]$ bounded by
\[
 C\min\!\big(\bk^C,\; R_0 N^{M/2+2\gamma}+P_0\ind_{\{n_A>0\}}\big)
 = O(\bk^C P),
\]
using $2\gamma<\tau_*$ and observing that restored bridges ($n_A>0$) occur only in case~\ref{it:twoweights}, where $N^M\ge N^{\mu_1}/2$ implies $M\ge\mu_1/2$ and hence $P_0=R_0 N^{3d}=o(R_0 N^{\mu_1/4+\tau_*})=o(P)$ by~\eqref{eq:morepowers}. For the chord $f$ of~\eqref{eq:fundgap}, we claim that its relative position error at $t_f$ obeys
\begin{equation}\label{eq:closespread}
 |\Delta y_f(t_f)|\le \bk^C p',\qquad p':=D_1 P.
\end{equation}
Indeed, writing $e_1,\ldots,e_m$ ($m\le G$) for the edges of the tree path $C_f\setminus\{f\}$, each pin time $t_{e_r}$ satisfies $|t_{e_r}-t_f|\le D(f)\le 2D_1$, and each relative position error vanishes at $t_{e_r}$ except on restored bridges, where it is $O(P_0)$. Telescoping along $C_f\setminus\{f\}$ and integrating the $O(\bk^C P)$ velocity error over at most $2D_1$ on each edge (including negative times, where velocity is constant) gives
\[
 |\Delta y_f(t_f)|
 \le \sum_{r=1}^m\left(|\Delta y_{e_r}(t_{e_r})|
     +\int_{\min(t_{e_r},t_f)}^{\max(t_{e_r},t_f)}|\Delta v_{e_r}(u)|\,\dd u\right)
 \lesssim \bk^C D_1 P + P_0\ind_{\{\text{bridge on }C_f\}}.
\]
If $C_f\setminus\{f\}$ contains a restored bridge, Proposition~\ref{p:reduce}\ref{it:unsync} forces $w_f\le N^{2\lambda}$, so~\eqref{eq:fundgap} yields $D_1\ge\frac12 D(f)\ge(6G)^{-1}N^{-2\lambda-2a'}$. Since $P\ge R_0 N^{\mu_1/4}$ in case~\ref{it:twoweights} and $3d+2\lambda+2a'<\mu_1/4$ by~\eqref{eq:morepowers} and the parameter ordering, we have $P_0/(D_1 P)\lesssim N^{3d+2\lambda+2a'-\mu_1/4}\to 0$, proving~\eqref{eq:closespread}.

\medskip\noindent\emph{Step 3: Integrating the closing chord $f$.}
Among all omitted chord probabilities, retain only $\dd\omega_f/w_f$ (bounding the rest by~$1$), localize the true scales of $f$ at $t_f$ to dyadic scales $p,q$ as in~\eqref{eq:markdensity}, and put $q':=q+P$. Let $\mathcal J_f$ denote the integral over $t_f\in[-\bar T,T]$ of the comparison test $W_f(t_f)$ of Lemma~\ref{l:lag} at scales $\max(p,p')$ and $q'$, with cycle time span restricted to $[D_1/2,3D_1]$ and both test constants enlarged to $\bk^C$ for a fixed sufficiently large exponent. We claim that the restricted chord probability is bounded by
\begin{equation}\label{eq:spreadone}
 \bk^C L^C\mathcal J_f
 \left[N^{-1+2a'}D_1\,\frac{q'}{q}+(p'q')^2\right].
\end{equation}
\begin{itemize}[leftmargin=1.8em,itemsep=0.2em]
 \item \emph{Case $p\ge p'$:} by~\eqref{eq:closespread} and the $O(\bk^C P)$ velocity error, every admitting time $t_f$ witnesses the enlarged comparison test at scales $(p,q')$. Combining~\eqref{eq:markdensity} ($\dd\omega_f/\dd t_f\le\bk^C L^C/(Np^3 q)$) with $w_f^{-1}\le 3G N^{2a'}D(f)\le 6G N^{2a'}D_1$ from~\eqref{eq:fundgap} gives
 \[
  \frac{\dd\omega_f}{w_f}
  \le \frac{\bk^C L^C}{N w_f p^3 q}\,\ind_{\{\text{test}\}}\dd t_f
  \le \bk^C L^C N^{-1+2a'}D_1\,\frac{q'}{q}\cdot
      \frac{\ind_{\{\text{test}\}}}{p^3 q'}\,\dd t_f,
 \]
 whose integral over $t_f$ produces the first term of~\eqref{eq:spreadone}.
 \item \emph{Case $p<p'$:} bound the chord probability trivially by~$1$. If an admitting hit occurs at $t_f$, the comparison phase differences at $t_f$ satisfy $|\Delta Z_f(t_f)|\le\bk^C p'$ and $|\Delta Z_f'(t_f)|\le\bk^C q'$. Because the smooth field $E$ is Lipschitz, on a one-sided interval of length $c p'/q'$ starting at $t_f$ (chosen on whichever side stays inside $[-\bar T,T]$), the velocity difference remains $O(\bk^C q')$, and integrating once keeps the position difference $O(\bk^C p')$. Since $p'/q'=D_1 P/(q+P)\le D_1$, choosing $c>0$ small ensures this interval fits inside $[-\bar T,T]$ and preserves the enlarged cycle span in $[D_1/2,3D_1]$. Hence
 \[
  \mathcal J_f
  \ge \frac{c\,p'/q'}{(p')^3 q'}
  = \frac{c}{(p'q')^2}
  \quad\Longrightarrow\quad
  1 \lesssim (p'q')^2\mathcal J_f,
 \]
 yielding the second term of~\eqref{eq:spreadone}.
\end{itemize}

\medskip\noindent\emph{Step 4: Tree integration via Lemma~\ref{l:lag} and exponent budget.}
The majorant~\eqref{eq:spreadone} is uniform over all bridge representatives. Holding the pin times fixed, change variables from the root phase and the tree pins in $D_A$ to the initial comparison phases at time~$0$ of all vertices of $A$; by tree order and Liouville volume preservation, this transformation has unit absolute Jacobian. By~\eqref{eq:markdensity} and~\eqref{eq:bridgealternative}, each tree pin density costs at most $\bk^C L^C W_i(t_i)$ with the same $\bk^C$ enlargement and position scale $p_i+P_0$ on restored bridges (the bridge powers are already included in~\eqref{eq:vol}). By the comparison error bound above, all initial comparison phases lie in balls of radius $\bk^C$. Peel off all vertices outside $C_f$ sequentially from the leaves of $D_A$: at each leaf pin time $t_i$, the relative position and velocity balls of radii $\bk^C p_i$ and $\bk^C q_i$ have phase volume $\bk^C p_i^3 q_i^3$, so dividing by $p_i^3 q_i$ costs $\bk^C q_i^2\le\bk^C$.

On the remaining cycle $C_f$, Lemma~\ref{l:lag} bounds the integral by $\bk^C/D_1$. Using $q'/q=1+P/q\lesssim 1+N^{1/3}P$ (since $q\gtrsim N^{-1/3}$) and $q'\le C+1\lesssim 1$ (so $(p'q')^2/D_1\lesssim D_1 P^2$), multiplying~\eqref{eq:spreadone} by $\bk^C/D_1$ bounds the integral before $\Lambda_A$ by
\begin{equation}\label{eq:spreadtwo}
 \pk N^{-1+2a'}(1+N^{1/3}P)+D_1 P^2
 \lesssim N^{-1+M+2a'+2\tau_*}.
\end{equation}
Here we checked both summands explicitly: since $N^M\ge\frac12$ in rank one and $N^M\ge\frac12 N^{\mu_1}$ in case~\ref{it:twoweights},
\begin{align*}
 N^{1/3}P
 &\le N^{1/3}R_0 N^{M/2+\tau_*}
  = N^{-1/6+M/2+\tau_*}
  \lesssim N^{M+\tau_*},\\
 D_1 P^2
 &\le P^2
  \le R_0^2 N^{M+2\tau_*}
  = N^{-1+M+2\tau_*}
  \le N^{-1+M+2a'+2\tau_*}.
\end{align*}
Finally, multiplying~\eqref{eq:spreadtwo} by $\Lambda_A$ from Step~1 gives
\[
 \Lambda_A\cdot N^{-1+M+2a'+2\tau_*}
 \le
 \begin{cases}
  N^{-1+2a'+2\tau_*-b'} & \text{in~\ref{it:onecycle} ($n_A=0$)},\\
  N^{-1+\delta_A+2a'+2\tau_*-\mu_1} & \text{in~\ref{it:twoweights} ($n_A\le G$)}.
 \end{cases}
\]
Because $2a'+12\tau_*<b'$ in rank one and $\delta_A+2a'+12\tau_*+12dG<\mu_1$ in rank at least two, both branches satisfy~\eqref{eq:targetcost}, concluding the proof.
\end{proof}

\subsection{Integration starting at one large pair}\label{s:pairanchor}

Suppose that $w_h\ge N^{\mu_0}$ and every other edge weight in $A$ is at most $N^{\mu_1}$. By rule~\ref{it:growone}, the upper bound $N^{\mu_1}$ extends to all other incident edges. Hence $h$ is isolated, lies in $D_A$ by Section~\ref{s:specified}\ref{it:thresholdtree}, and belongs to the forest (since restored bridges have weight at most $N^{b_+}$). Require $|t_h-\tau_h|\le\bk^C h_h$ as in Section~\ref{s:spread} or by Lemma~\ref{l:goodtimes}, localize $Q/2<q_h^0\le Q$, and set
\[
 B_1=R_0 N^{2\mu_1},\qquad B_2=R_0 N^{4\mu_1}.
\]

\subsubsection{Comparison trajectories and continuation convention}
Evolve the two endpoints of $h$ under their mutual attraction together with the smooth field $E$ on each, with free continuation at negative times. We allow two initializations:
\begin{enumerate}[label=\textup{(\roman*)}]
 \item\label{it:anchoractual}
 If $h$ is not distinguished, then at time $(t_h)_+$ we take the measured relative phase (undoing the shear when necessary) and choose the absolute phase of its first endpoint within $B_1$ of the corresponding true phase.
 \item\label{it:anchorslow}
 If $h$ is distinguished, we take the two absolute initial phases within $B_1$ in joint norm of their true values.
\end{enumerate}
Starting from these two comparison trajectories on $h$, we propagate along the two connected components of $D_A\setminus\{h\}$ by applying the relative pin translations (reversing signs when needed) and evolving each further vertex under the smooth field $E$ alone. Because $A$ contains no other distinguished edge, all remaining pins follow either the ordinary measurement convention or the restored bridge convention.

In each time direction, let both particles of $h$ move freely after their first hit of the continuation radius
\[
 r=N^{-1-2d_f}\quad\text{(general problem)},
 \qquad\text{or}\qquad
 r=1/N\quad\text{(if }\theta_h\le N^{-2\iota}\text{ throughout)}.
\]
This convention depends only on the comparison initialization and which of the two problems is being estimated. To see measurability, first extend the mutual force inside the chosen radius by the harmonic formula of Lemma~\ref{l:hardpredict}, producing a continuous auxiliary flow; the first hit in either direction is Borel by testing the minimum distance on compact time intervals, so evaluation at that hit followed by free motion is Borel. Lemma~\ref{l:anchoraccurate} below excludes such a hit on the true positive prefix.

\begin{lemma}\label{l:anchoraccurate}
On $[-\bar T,s]$ the phase errors of the comparison trajectories relative to the true histories on $A$ are bounded by $\bk^C B_1$ in case~\ref{it:anchoractual} and by $\bk^C N^{3\nu_1} B_1$ in case~\ref{it:anchorslow}. Both bounds are $o(B_2)$. The comparison trajectories stay within $\bk^C$ in phase on $[-\bar T,T]$. If $\theta_h\le N^{-2\iota}$ throughout the problem, this last bound is a fixed constant.
\end{lemma}

\begin{proof}
We first bound the comparison error on the anchored pair $h$, then propagate along the tree $D_A\setminus\{h\}$, and finally establish the global phase ceiling on $[-\bar T,T]$.

\medskip\noindent\emph{Step 1: Remainder primitives and the binary case on $h$.}
After retaining the smooth field $E$ and the mutual attraction on $h$, every other strong neighbour incident to $A$ has weight at most $N^{\mu_1}$. By~\eqref{eq:remainder}, \eqref{eq:trace}, and~\eqref{eq:morepowers}, the true remainder accelerations on all vertices of $A$ have primitives bounded by $R_0 N^{\mu_1}=o(B_1)$ throughout $[0,s]$.

If $h$ is a binary (which lies in case~\ref{it:anchorslow}), compare both the true motion and the perturbed comparison initialization separately with the exact smooth two-body pair started from the true initial phases at $t=0$. Since
\[
 \frac{B_1}{S}
 = R_0 N^{2\mu_1}\cdot N^{1/3}
 = N^{-1/6+2\mu_1}
 = o(\bk^{-5P_1}),
\]
applying~\eqref{eq:tracked} and Lemma~\ref{l:binarytube} bounds the physical relative-phase error by $\bk^C B_1$ on $[0,s]$. The centre-of-mass trajectories then satisfy Gronwall's inequality for the Lipschitz field $E$ with forcing error $O(\bk^C B_1)$, yielding the same $\bk^C B_1$ bound on both absolute phases of $h$.

\medskip\noindent\emph{Step 2: Passage case on $h$ and linear comparison weight.}
Suppose now that $h$ is a passage, initialized at $a=(t_h)_+$ in~\ref{it:anchoractual} and at $a=0$ in~\ref{it:anchorslow}. Compare the true and comparison trajectories on the maximal subinterval of $[0,s]$ containing $a$ on which the relative position error stays at most $r/2$. On this subinterval the comparison pair cannot hit the continuation radius: the true separation obeys $r\ge N^{-1-d_f}$ in general (so $r/2\gg N^{-1-2d_f}$), and under $\theta_h\le N^{-2\iota}$ it obeys $r\ge p_h=(N Q_h^2\theta_h)^{-1}\ge N^{-1+2\iota}$ (so $r/2\gg 1/N$).

By~\eqref{eq:secantmatrix} and the Lipschitz bound on $E$, the joint absolute position errors of the two particles of $h$ satisfy a linear comparison with coefficient $b(u)=C\big(1+(Nr(u)^3)^{-1}\big)$. By~\eqref{eq:pmoment}, its first moment about $\tau_h$ satisfies
\[
 \int_0^s |u-\tau_h|\,b(u)\,\dd u
 \le C\big(1+\log^+\theta_h\big),
\]
whose exponential is bounded by $\theta_h^{C'}\le\bk^{C''}$.

\medskip\noindent\emph{Step 3: Closing the passage error and propagating along $D_A\setminus\{h\}$.}
We evaluate the linear comparison in the two initializations separately:
\begin{itemize}[leftmargin=1.8em,itemsep=0.2em]
 \item \emph{Case~\ref{it:anchoractual} ($a=(t_h)_+$):} first subtract the common initial position shift (of size $\le B_1$) from both comparison particles. Because this shift is identical on both endpoints, it cancels out of the mutual force and shifts the smooth-field primitive by only $O(B_1)$, leaving zero initial position error and velocity error $O(B_1)$ at $a$. Using $|a-\tau_h|\le\min(T,\bk^C h_h)$ together with $h_h D_h^*\ak (p_h/Q_h)\cdot Q_h A_h=\theta_h\le N^{d_f}\le\bk^C$ from~\eqref{eq:theta}--\eqref{eq:pheight}, the first moment of $b$ about $a$ obeys
 \[
  \int_0^s |u-a|\,b(u)\,\dd u
  \le \int_0^s |u-\tau_h|\,b(u)\,\dd u + C|a-\tau_h|\big(s+D_h^*\big)
  \le \bk^{C'}.
 \]
 Applying~\eqref{eq:twocentres} with the single centre $\tau_h$ bounds the velocity errors by $\bk^C B_1$, whence the relative position error satisfies
 \[
  |\Delta y_h(t)|
  \le \bk^C B_1|t-a|
  = o\big(\bk^{-C_0}(p+Q|t-a|)\big)
  = o(r(t)),
 \]
 using $r(t)\ge\bk^{-C_0}(p+Q|t-a|)$ and $B_1=N^{-1/2+2\mu_1}\ll N^{-1/3}\lesssim Q$.
 \item \emph{Case~\ref{it:anchorslow} ($a=0$):} by~\eqref{eq:fusescale}, the total integral obeys $\int_0^s b(u)\,\dd u\le C(1+D_h^*)\pk N^{3\nu_1}$. Applying the second estimate of~\eqref{eq:firstmoment} (whose prefactor depends exponentially only on the first moment about $\tau_h$, and linearly on $1+\int b$) bounds the phase errors by
 \[
  \bk^C N^{3\nu_1}B_1
  = \bk^C N^{-1/2+2\mu_1+3\nu_1}
  = o\big(\bk^{-C'}N^{-1/3-2\nu_1}\big)
  = o(p)
 \]
 for the fixed $C'$ in the lower bound on $p$ (since $2\mu_1+5\nu_1<1/6$).
\end{itemize}
By continuity, both comparisons close on the full positive prefix $[0,s]$, and extend unchanged to $[-\bar T,0]$ by free continuation. Propagating outward along the bounded tree $D_A\setminus\{h\}$ adds at most $O(R_0 N^{\mu_1}+P_0)=O(B_1)$ per step (since $P_0=R_0 N^{3d}$ and $3d<2\mu_1$ by~\eqref{eq:morepowers}). Finally, $\bk^C N^{3\nu_1}B_1=o(B_2)$ because $3\nu_1<2\mu_1$ by~\eqref{eq:morepowers}.

\medskip\noindent\emph{Step 4: Global phase ceiling on $[-\bar T,T]$.}
For continuation across all of $[-\bar T,T]$, the relative energy $\mathcal H_0=\frac12|V|^2-2/(NR)$ and squared separation $R^2$ on $h$ satisfy the same work bound as in Lemma~\ref{l:earlydepth}, now with~$1$ in place of $Q_e^2$. Their initial magnitudes at $a$ are bounded by $\bk^C$ in general, and by a fixed constant $C$ under the restriction $\theta_h\le N^{-2\iota}$ (where~\eqref{eq:spike} and~\eqref{eq:radlaw} bound the true speeds on $A$ uniformly, as no other incident edge can generate a speed spike). Prior to hitting the continuation radius ($N^{-1-2d_f}$ in general, $1/N$ in the restricted problem), the gravitational term $4/(NR)$ adds at most $O(N^{2d_f})\le\bk^C$ or $O(1)$ to $|V|^2$, respectively, while the centre acceleration under $E$ is uniformly bounded; after any hit, both members move freely with constant velocity. Propagating these bounds to the remaining vertices of $A$ via the prefix estimate and boundedness of $E$ completes the proof.
\end{proof}

\subsubsection{Replacing the integration variables}

\begin{lemma}\label{l:anchorvolume}
Suppose that a nonnegative factor to be estimated in~\eqref{eq:localmajor} is bounded above by a nonnegative Borel function of the comparison pair and the remaining pins, for every choice of initialization above associated with a true history; the function may also depend on $t_h$ and, in case~\ref{it:anchoractual}, on the relative pin of $h$. Assume further that its integral over the remaining pins with respect to the measures $\nu_e$, restricted to configurations admitting a witnessing history, is bounded by $J$ uniformly in the comparison initialization, $t_h$, and any retained pin of $h$. Then for this factor we may choose a majorant whose integral in~\eqref{eq:localcost} satisfies
\begin{equation}\label{eq:anchorpayment}
 \pk N^{60\nu_1} Q^2 J.
\end{equation}
In case~\ref{it:anchoractual}, the factor $N^{60\nu_1}$ may be omitted. Throughout, we adhere to the compact restriction convention of Section~\ref{s:vol}.
\end{lemma}

\begin{proof}
Average the given Borel upper bound over all comparison initializations admitting a witnessing history with the prescribed root measurement and pins, dividing by the Euclidean volume of the $B_1$-ball in the initialization variables ($c_6 B_1^6$ in case~\ref{it:anchoractual} and $c_{12} B_1^{12}$ in case~\ref{it:anchorslow}). Because every true history contributes a full $B_1$-ball of admissible initializations, this averaged function majorizes the original factor in~\eqref{eq:localmajor}; we apply the compact projection convention of Proposition~\ref{p:vol}.

Now apply Fubini's theorem: hold the new initialization variables, $t_h$, any retained pin on $h$, and the remaining pins in $D_A\setminus\{h\}$ fixed, and integrate over the old root variable (and, in case~\ref{it:anchorslow}, the old relative phase on $h$) using Lemma~\ref{l:anchoraccurate}:
\begin{itemize}[leftmargin=1.8em,itemsep=0.2em]
 \item \emph{Case~\ref{it:anchoractual}:} the old root measurement lies in a $\bk^C B_1$-ball around its comparison value, so its $6$-dimensional volume cancels the denominator $c_6 B_1^6$ up to $\bk^{6C}$. The new absolute phase lies in a ball of radius $\bk^C$ (contributing $\bk^{6C}$), and integrating the retained relative pin of $h$ and $t_h$ against $\dd\nu_h$ on $\{|u_h|\le\bk^C Q\}$ costs $\pk Q^2$ by~\eqref{eq:roughdensity}.
 \item \emph{Case~\ref{it:anchorslow}:} both the old root measurement and the old relative phase on $h$ lie within $\bk^C N^{3\nu_1}B_1$ of their comparison values at their respective measurement times (which are determined by the remaining pins because any nonroot paired block in $A$ has its entering edge in $A$ by Proposition~\ref{p:reduce}). The $12$-dimensional volume ratio therefore costs $O\big(\bk^C(N^{3\nu_1})^{12}\big)=O(\bk^C N^{36\nu_1})$. For the new pair, the absolute centre phase lies in a $\bk^C$-ball while the relative phase lies in an $O(S_0)$-ball (volume $O(S_0^6)$). Combining this with the density $N^{4/3+8\nu_1}$ from~\eqref{eq:slowpin} and the integral over $t_h$ costs at most
 \begin{align*}
  \bk^C N^{36\nu_1}\cdot N^{4/3+8\nu_1}S_0^6
  &= \bk^C N^{4/3+44\nu_1}\cdot N^{-2+6\nu_1}\\
  &= \bk^C N^{-2/3+50\nu_1}
   \le \bk^C N^{60\nu_1}Q^2,
 \end{align*}
 since $S_0=N^{-1/3+\nu_1}$ and $Q\gtrsim N^{-1/3}$.
\end{itemize}
Integrating out the remaining pins in $D_A\setminus\{h\}$ using the uniform bound $J$ yields~\eqref{eq:anchorpayment}.
\end{proof}

\subsection{A further encounter with the large pair fixed}\label{s:onechord}

\begin{lemma}\label{l:onechord}
Under the hypotheses of Section~\ref{s:pairanchor}, suppose that $A$ contains a chord of $D_A$ of weight at least $N^{-\alpha_0}$, and that every edge on its tree path other than $h$ likewise has weight at least $N^{-\alpha_0}$ and satisfies~\eqref{eq:pointscale}. Then, in Lemma~\ref{l:anchorvolume}, the integral $J$ of the indicator of admitting configurations satisfies $J\pk N^{-1/1000}$.
\end{lemma}

\begin{proof}
Hold the comparison pair on $h$ (and $t_h$) fixed. By~\eqref{eq:outreach}, any witnessing history supplies a chord-encounter time $t\in[0,s]$ satisfying
\begin{equation}\label{eq:closeb}
 r(t)q(t)\le R_0 N^{\alpha_0},\qquad
 r(t)\le N^{-1/5}.
\end{equation}
Call all tree edges on the chord's fundamental cycle other than $h$ \emph{ordinary}; by simplicity of $A$, at least one ordinary edge exists. Set
\[
 \delta=N^{-1/100},\qquad u_*=N^{-1/1000},\qquad p_*=N^{-48/100}.
\]

\medskip\noindent\emph{Step 1: Time and velocity exclusions.}
Exclude configurations in which any two ordinary pin times lie within $\delta$ of each other, or any ordinary pin time lies within $\delta$ of $0$ or $(t_h)_+$, or any ordinary pin velocity satisfies $|u_j|\le u_*$. By~\eqref{eq:roughdensity} (since $\int_{|u|\le u_*}|u|^{-1}\dd u=O(u_*^2)$), these exclusions cost at most
\[
 \pk \delta + u_*^2 = N^{-1/100} + N^{-1/500} \pk N^{-1/500}.
\]
On the remaining set, every ordinary pin $j$ satisfies $w_j\ge N^{-\alpha_0}$ and $\widehat q_j(t_j)\gtrsim |u_j|>u_*$, so~\eqref{eq:pointscale} gives
\[
 \widehat r_j(t_j)
 \le \frac{N^{-1/2+d_2}w_j^{-1/2}}{\widehat q_j(t_j)}
 \lesssim N^{-1/2+d_2+\alpha_0/2}u_*^{-1}
 = N^{-499/1000+d_2+\alpha_0/2}
 \ll p_* = N^{-48/100}.
\]
Since $P_0=R_0 N^{3d}=o(p_*)$, every remaining ordinary pin has true spatial offset at most $p_*$. In particular, every remaining ordinary pin time satisfies $t_j>0$: a negative time would obey $|t_j|\le\widehat r_j/\widehat q_j\lesssim p_*/u_*=N^{-479/1000}=o(\delta)$, already excluded.

\medskip\noindent\emph{Step 2: Separated ordinary pin ($|t_j-t|\ge\delta^2$).}
Suppose some ordinary pin on the cycle satisfies $|t_j-t|\ge\delta^2$, and pick the last (deepest) such pin $j$ along an outward branch of $D_A\setminus\{h\}$ starting from $h$. Because distinct ordinary pin times are at least $\delta\gg 2\delta^2$ apart, at most one successor ordinary pin remains on that branch; its time differs from $t_j$ by at least $\delta$ and from $t$ by at most $\delta^2$, satisfying the non-monotone final-step condition of~\eqref{eq:hitcost}. Holding all variables except $u_j$ fixed and summing over the bounded choices of $j$, Lemma~\ref{l:anchoraccurate} transfers~\eqref{eq:closeb} to the comparison trajectories with tolerance $CN^{-1/5}$ (as $B_2=o(N^{-1/5})$). Applying~\eqref{eq:hitcost} with $p=CN^{-1/5}$, $D=\delta^2$, and $V_*=\bk^C$ costs
\[
 \pk \frac{N^{-1/5}}{\delta^2}
 = N^{-1/5+1/50}
 = N^{-9/50}
 \ll N^{-1/1000}.
\]

\medskip\noindent\emph{Step 3: Single ordinary pin (the triangle case).}
Otherwise every ordinary pin on the cycle lies within $\delta^2$ of $t$. Since distinct ordinary pin times differ by at least $\delta\gg 2\delta^2$, there is exactly one ordinary pin $j$, and the fundamental cycle is a triangle on $h=ii'$ and a third vertex $l$ (see Figure~\ref{fig:chord_cores}(a)). Orient $j$ from $i$ to $l$ and put $d:=|t-t_j|\le\delta^2$.

First compare $r_h(t_j)$ from below and above:
\[
 \bk^{-C}Q\delta \lesssim r_h(t_j) \lesssim p_*+\bk^C d+N^{-1/5}.
\]
Here the lower bound follows from~\eqref{eq:radlaw} and $|t_j-(t_h)_+|>\delta$ together with the central choice $|t_h-\tau_h|\le\bk^C h_h$ in~\ref{it:anchoractual} (either $|t_j-\tau_h|\gtrsim\delta$ or $h_h\gtrsim\bk^{-C}\delta$, so $p_h+Q|t_j-\tau_h|\gtrsim\bk^{-C}Q\delta$), and from $r_h\ge\bk^{-C}N^{-1/3-2\nu_1}$ with $Q\le 2S_0=2N^{-1/3+\nu_1}$ (and $3\nu_1\ll 1/100$) in~\ref{it:anchorslow}. The upper bound follows from the triangle inequality across $[t_j,t]$, using $|X_l(t_j)-X_i(t_j)|\le p_*$, speeds at most $\bk^C$ over duration $d$, and $r_{i'l}(t)\le N^{-1/5}$ from~\eqref{eq:closeb}. Since $p_*,N^{-1/5}\ll\delta^2$ and $d\le\delta^2$, dividing by $\delta$ yields $Q\pk\delta$.

Now track the relative velocity $V_l-V_{i'}$ over the step of length $d$ between $t_j$ and $t$. The ordinary pin velocity $u_j$ is bounded by Section~\ref{s:vol}. In the comparison trajectories, $l$ evolves under the bounded field $E$ and the centre velocity of $h$ changes by $O(d)$; by Lemma~\ref{l:anchoraccurate}, the true centre velocity of $h$ changes by $O(d+B_2)$, while the velocities of $i,i'$ relative to that centre are $O(\bk^C Q)$ by~\eqref{eq:radlaw} and~\eqref{eq:tracked}. Hence at time $t$,
\[
 V_l(t)-V_{i'}(t) = u_j + O\big(\bk^C Q+d+B_2+P_0\big).
\]
Since $\bk^C Q+d+B_2+P_0\pk\delta=N^{-1/100}\ll u_*=N^{-1/1000}$, this velocity has magnitude $\gtrsim u_*$. Substituting $q_{i'l}(t)\gtrsim u_*$ back into~\eqref{eq:closeb} tightens the chord separation to
\[
 r_{i'l}(t)
 \le \frac{R_0 N^{\alpha_0}}{q_{i'l}(t)}
 \lesssim N^{-1/2+\alpha_0+1/1000}
 \le p_*.
\]
Re-applying the triangle inequality across $[t_j,t]$ therefore yields
\begin{equation}\label{eq:coneline}
 \bk^{-C} Q\delta \lesssim r_h(t_j) \lesssim \bk^C d+p_*,
 \qquad d\ge\bk^{-C}N^{-1/3}\delta,
\end{equation}
using $Q\gtrsim N^{-1/3}$ and $p_*=N^{-48/100}\ll N^{-1/3}\delta=N^{-103/300}$. Since $B_2=o(p_*)$, applying~\eqref{eq:hitcost} to $u_j$ with tolerance $Cp_*$, minimum gap $D=\bk^{-C}N^{-1/3}\delta$, and $V_*=\bk^C$ costs
\[
 \pk \frac{p_* N^{1/3}}{\delta}
 = N^{-48/100+1/3+1/100}
 = N^{-41/300}
 \ll N^{-1/1000}.
\]
Combining Steps~1--3 gives $J\pk N^{-1/1000}$.
\end{proof}

\begin{proposition}\label{p:nearanglecycle}
On the initial events of Section~\ref{s:plain}, the probability of a cycle occurrence at $s$ is $O(N^{-7\tau_*})$ under either of the following conditions:
\begin{enumerate}[label=\textup{(\alph*)}]
 \item $A$ contains a distinguished edge;
 \item some edge $h$ in $A$ with $w_h\ge N^{\mu_0}$ satisfies $\theta_h\ge N^{-2\iota}$.
\end{enumerate}
\end{proposition}

\begin{proof}
Apply Proposition~\ref{p:seedprob} with $B_0=1$ and the time assignments of Section~\ref{s:spread}. Pick $h\in A$ satisfying either hypothesis, preferring a distinguished edge if one is present.

\medskip\noindent\emph{Step 1: A second edge in $A$ reaches weight $N^{\mu_1}$.}
If $A$ contains no distinguished edge, Proposition~\ref{p:twolarge}\ref{it:twoweights} already gives the bound. If $h$ is distinguished, then $h$ lies in the forest $D_A$; integrating its pin density~\eqref{eq:slowpin} ($N^{4/3+8\nu_1}$ over $\{|x|+|u|\le\bk^C S_0\}$ and bounded $t_h$) together with $w_h^{-1}\le N^{-1/3+5\nu_1}$ from~\eqref{eq:fusescale} costs at most
\[
 \bk^C N^{4/3+8\nu_1}S_0^6\cdot w_h^{-1}
 \le \bk^C N^{-2/3+14\nu_1}\cdot N^{-1/3+5\nu_1}
 \le N^{-1+20\nu_1}.
\]
Section~\ref{s:specified}\ref{it:thresholdtree} supplies a second tree edge in $D_A$ of weight at least $N^{\mu_1}$, yielding total cost $\pk N^{-1+20\nu_1-\mu_1+\delta_A}$, which satisfies~\eqref{eq:targetcost} because $20\nu_1+\delta_A+12dG+10\tau_*<\mu_1$ by~\eqref{eq:morepowers}.

\medskip\noindent\emph{Step 2: Every edge in $A\setminus\{h\}$ has weight at most $N^{\mu_1}$.}
In this case all cycle and enlargement edges of $A$ are present (weight $\ge N^{-\alpha_0}$), and~\eqref{eq:fusescale} guarantees that a distinguished $h$ also satisfies $w_h\ge N^{\mu_0}$. Hence Section~\ref{s:pairanchor} applies to $h$, and combining Lemmas~\ref{l:anchorvolume} and~\ref{l:onechord} with $\Lambda_A\le N^{\delta_A}w_h^{-1}$ bounds~\eqref{eq:localcost} by
\begin{equation*}
 \pk N^{\delta_A-1/1000}
 \begin{cases}
  N^{60\nu_1}Q^2/w_h \lesssim N^{-1+67\nu_1} & \text{for distinguished } h,\\
  Q^2/w_h \pk N^{-1+4\iota} & \text{otherwise}.
 \end{cases}
\end{equation*}
Here the first branch uses $Q\le 2S_0=2N^{-1/3+\nu_1}$ and $w_h\ge N^{1/3-5\nu_1}$ from~\eqref{eq:fusescale} (so $Q^2/w_h\lesssim N^{-1+7\nu_1}$), while the second uses $w_h\ak NQ^2\theta_h^2\ge N^{1-4\iota}Q^2$ from~\eqref{eq:pheight}. Both exponents lie well below $-1-10\tau_*-12dG$ by~\eqref{eq:mus}--\eqref{eq:morepowers}, verifying~\eqref{eq:targetcost}.
\end{proof}

\subsection{The interval test}\label{s:localinterval}

\begin{proposition}\label{p:interval}
On the initial events of Section~\ref{s:plain}, the probability of an occurrence of~\eqref{eq:Itestloc} at $s$ is $O(N^{-7\tau_*})$.
\end{proposition}

\begin{proof}
Fix the scale $\nu$ from the finite list at which~\eqref{eq:Itestloc} occurs (independently of the forest-reduction list), and set $\chi=\nu/1000$. By Proposition~\ref{p:local}, $e$ is isolated with $h_e\le N^{-3\nu+3\chi}$. By~\eqref{eq:pheight} and the absence of strict~\eqref{eq:Ptestloc},
\begin{equation}\label{eq:intervalweight}
 w_e\ge N^{1-4\chi}(q_e^0)^2,\qquad
 \theta_e\ge N^{-3\chi},\qquad
 w_f\le N^{\lambda_*}\quad(f\sim e).
\end{equation}
Because the witnessing interval has length at most $H_\nu=N^{-\nu}$ and intersects the $H_\nu/10$-window around $\tau_e$, it lies inside $U:=\{|t-\tau_e|\le 2H_\nu\}$. Consequently, the nonnegative charges
\begin{equation}\label{eq:intervalcharge}
 B_0=N^{10\chi}D_f(U),\qquad
 U=\{|t-\tau_e|\le 2H_\nu\},
\end{equation}
sum to at least~$1$ over all $f\sim e$. Take $\{e,f\}$ as the seed in Proposition~\ref{p:seedprob} with no prescribed removal. Since $w_e>N^{3/10}$ while adjacent weights satisfy $w_f\le N^{\lambda_*}$, $e$ belongs to the forest $D_A$. Require $t_e\in I_e^0$ (so $|t_e-\tau_e|\le\bk^C h_e=o(H_\nu)$), impose ordinary admissibility including~\eqref{eq:pointscale} elsewhere, and localize $Q/2<q_e^0\le Q$.

\medskip\noindent\emph{Step 1: Tree $A$.}
When $A$ is a tree, there are no internal restored bridges ($n_A=0$), every edge added during enlargement has weight above~$1$ by rule~\ref{it:growone}, and $f$ is not distinguished by~\eqref{eq:intervalweight}. Root $A$ at an endpoint of $e$ at anchor time $(t_e)_+$ (even if $e$ is a paired edge). This yields the true relative pin on $e$ up to shear, so integrating the first measure of Section~\ref{s:vol} on $\{|u_e|\le\bk^C Q\}$ costs $\pk Q^2$; multiplying by $w_e^{-1}$ from~\eqref{eq:intervalweight} leaves $\pk N^{-1+4\chi}$. It suffices to prove that integrating $D_f(U)/w_f$ together with the pin $f$ costs $\pk H_\nu$. Split according to the size of $D_f^*$:
\begin{itemize}[leftmargin=1.8em,itemsep=0.25em]
 \item \emph{Case 1a: Small $D_f^*\le N^{-a/2}$.}
 Before applying Proposition~\ref{p:vol}, integrate out the original assigned time on $f$ against its total mass $w_f$, cancelling $w_f^{-1}$ in $\Lambda_A$. Take the integration variable inside $D_f(U)$ as the new assigned time $t_f$, imposing $|t_f-t_e|\le 3H_\nu$ (which contains $U$ since $|t_e-\tau_e|=o(H_\nu)$).

 To justify dropping restrictions in this replacement, note that the path-variation bound increases by at most $2T$, and no path of Proposition~\ref{p:reduce}\ref{it:unsync} traverses $f$ (indeed, the exterior component containing the collapsed graph $A$ is completed by the first two rules, and $A$ itself is a tree). We therefore invoke the variation at the end of Section~\ref{s:vol}, defining anchors of other blocks using this new time whenever it enters their definition. The exterior estimates continue to hold because short exterior paths use no edge of $A$, while long ones require no pointwise scale condition inside $A$. Since all rule choices and witnessing stamps were fixed independently of this time variable, $\dd D_f\le A_0 L\,\dd\omega_f$ together with~\eqref{eq:roughdensity} bounds the $f$-pin integral over $\{|t_f-t_e|\le 3H_\nu\}$ by $\pk H_\nu$. Moreover, because $D_f$ integrates over positive times only, no boundary mass at an endpoint needs to be added.

 \item \emph{Case 1b: Large $D_f^*>N^{-a/2}$.}
 Retain the original assigned time $t_f$. We claim that
 \[
  \frac{D_f(U)}{w_f}\le A_0 L\ind_{\{|t_f-t_e|\le 5H_\nu\}}+H_\nu.
 \]
 On $\{|t_f-t_e|\le 5H_\nu\}$ this is immediate from $D_f(U)\le A_0 L w_f$. On the separated regime $\{|t_f-t_e|>5H_\nu\}$, distinguish whether $f$ is isolated or nonisolated:
 \begin{enumerate}[label=\textup{(\alph*)},leftmargin=1.6em,itemsep=0.15em]
  \item \emph{Isolated $f$:} from $D_f^*>N^{-a/2}$, $D_f^*\pk w_f q_f^0$, $w_f\le N^{\lambda_*}$ in~\eqref{eq:intervalweight}, and $w_f\ge (A_0 L)^{-1}D_f^*\ge N^{-a}$, we obtain $q_f^0\ge N^{-\lambda_*-a}$ and (via~\eqref{eq:pheight}) $p_f q_f^0\pk (N w_f)^{-1/2}\le N^{-1/2+a/2}$ for the minimum distance $p_f$. Dividing by $(q_f^0)^2$ gives
  \[
   h_f
   = \frac{p_f}{q_f^0}
   = \frac{p_f q_f^0}{(q_f^0)^2}
   \pk N^{-1/2+2\lambda_*+5a/2}
   \le N^{-2/5}
   \ll H_\nu.
  \]
  Since $|t_f-\tau_f|\le N^{d_2}h_f=o(H_\nu)$ and $|t_e-\tau_e|=o(H_\nu)$, every $t\in U$ lies at distance at least $2H_\nu$ from $\tau_f$. Integrating the radial law~\eqref{eq:radlaw} ($r_f(t)\gtrsim q_f^0|t-\tau_f|$) and using $w_f\ak (N p_f^2 (q_f^0)^2)^{-1}$ from~\eqref{eq:pheight} gives
  \[
   \frac{D_f(U)}{w_f}
   \le \frac{1}{N w_f}\int_{|t-\tau_f|\ge 2H_\nu}\frac{\dd t}{r_f(t)^3}
   \lesssim \frac{1}{N w_f (q_f^0)^3 H_\nu^2}
   \le \bk^C L^C\left(\frac{h_f}{H_\nu}\right)^2
   \le H_\nu.
  \]
  \item \emph{Nonisolated $f$:} Proposition~\ref{p:local}\ref{it:large} places $f$ in type~\ref{it:recent}. By Lemma~\ref{l:span}, its localization window of radius $\Delta_0=N^{-3/100}=o(H_\nu)$ contains $t_f$ and is therefore disjoint from $U$, so
  \[
   \frac{D_f(U)}{w_f}
   \le \frac{A_0 L\,\omega_f(U)}{w_f}
   \le A_0 L N^{-1/1000+a}
   \le H_\nu.
  \]
 \end{enumerate}
 Integrating the resulting bound against $\dd\nu_f$ via~\eqref{eq:roughdensity} again costs $\pk H_\nu$.
\end{itemize}
Multiplying $\pk N^{-1+4\chi}$ (from $e$), $\pk H_\nu=\pk N^{-\nu}$ (from $f$), the prefactor $N^{10\chi}$ in~\eqref{eq:intervalcharge}, and bounded masses on all remaining tree pins gives $\pk N^{-1+14\chi-\nu}$, which satisfies~\eqref{eq:targetcost} (since $n_A=0$, $\chi=\nu/1000$, and $10\tau_*\ll\nu$).

\medskip\noindent\emph{Step 2: Cyclic $A$.}
When $A$ contains a cycle, use $D_f(U)\le A_0 L w_f$: this cancels $w_f^{-1}$ if $f\in D_A$, and otherwise $w_f\le N^{\lambda_*}$ by~\eqref{eq:intervalweight}. Including Section~\ref{s:specified}\ref{it:neg}, in either case
\[
 B_0\Lambda_A \pk N^{10\chi+\lambda_*+\delta_A}w_e^{-1}.
\]
We split into exhaustive subcases:
\begin{itemize}[leftmargin=1.8em,itemsep=0.2em]
 \item \emph{Subcase 2a ($f$ lies on a cycle with $w_f<N^{-\alpha_0}$, or another edge besides $e$ reaches $N^{\mu_1}$):} if $f$ lies on a cycle with $w_f<N^{-\alpha_0}$, remove $f$ first internally by rule~\ref{it:unweak} (permitted since $a_j<\alpha_0$ and $f$ is unpaired), replacing $N^{\lambda_*}$ by $N^{-\alpha_0}$. If instead another edge besides $e$ reaches $N^{\mu_1}$, Section~\ref{s:specified}\ref{it:thresholdtree} supplies a tree factor $N^{-\mu_1}$ on a tree edge distinct from $e,f$. In either case, the pin on $e$ costs $\pk N^{15\nu_1}Q^2$ (by~\eqref{eq:slowpin} if $e$ is distinguished, where $N^{4/3+8\nu_1}S_0^6=N^{-2/3+14\nu_1}\lesssim N^{15\nu_1}Q^2$, or by~\eqref{eq:roughdensity} otherwise), so~\eqref{eq:intervalweight} gives
 \[
  \pk N^{-1+14\chi+\lambda_*+\delta_A+15\nu_1-\min(\alpha_0,\mu_1)}.
 \]
 \item \emph{Subcase 2b (otherwise):} every edge of $A\setminus\{e\}$ has weight at most $N^{\mu_1}$, and every fundamental cycle of $A$ consists exclusively of present edges (since the only possibly absent edge $f$ cannot lie on a cycle and must be a bridge). Applying Lemmas~\ref{l:anchorvolume} and~\ref{l:onechord} with anchored pair $h=e$ gains $N^{-1/1000}$ at cost $N^{60\nu_1}Q^2$, yielding
 \[
  \pk N^{10\chi+\lambda_*+\delta_A}w_e^{-1}\cdot N^{60\nu_1}Q^2\cdot N^{-1/1000}
  \pk N^{-1+14\chi+\lambda_*+\delta_A+60\nu_1-1/1000}.
 \]
\end{itemize}
By~\eqref{eq:morepowers}, both cyclic bounds satisfy~\eqref{eq:targetcost}, completing the proof.
\end{proof}

\subsection{Keeping two more times in the integral}\label{s:twomarks}

By Propositions~\ref{p:twolarge} and~\ref{p:nearanglecycle}, only graphs of cycle rank at least two without distinguished edges remain, falling into one of the following two regimes:
\begin{enumerate}[label=\textup{(\roman*)}]
 \item\label{it:twolow}
 All edges of $A$ satisfy $w_e\le N^{\mu_0}$. In this case we set $\mu=\mu_0$.
 \item\label{it:twohigh}
 Exactly one edge $h$ of $A$ has $w_h\ge N^{\mu_0}$, and it satisfies $\theta_h\le N^{-2\iota}$, while all other edges in $A$ satisfy $w_e\le N^{\mu_1}$. In this case we set $\mu=\mu_1$, and we localize to dyadic ranges $N^M\le w_h\le 2N^M$ and $Q/2<q_h^0\le Q$. Indeed $N^M\ge N^{\mu_0}/2$ gives $M\ge\mu_0/2$ for large~$N$. We take the first case in the event of overlap and assign a shared dyadic endpoint to just one interval. The estimates below allow both endpoints of the weight interval.
\end{enumerate}
We retain the time choices of Section~\ref{s:spread}, choose two distinct chords $f,g$ of $D_A$ in $A$, and set
\[
 D'=D_A\cup\{f,g\},\qquad
 B_3=R_0 N^{3\mu},\qquad
 b_\circ=R_0 N^{-\mu},\qquad
 b=R_0 N^{-5\mu}.
\]
In case~\ref{it:twolow}, we sum over choices such that $f$ satisfies~\eqref{eq:fundgap}, and we accordingly impose
\begin{equation}\label{eq:laglow}
 D(f)\ge (3G)^{-1}N^{-\mu_0-2a'}.
\end{equation}
In case~\ref{it:twohigh}, take any two chords. In both cases retain their normalized time measures and bound all other omitted probabilities by~$1$, allowing further cycles.

\subsubsection{The rank-two comparison integral on \texorpdfstring{$D'$}{D'}}
In case~\ref{it:twohigh}, fix the comparison pair on $h$ as in Section~\ref{s:pairanchor}\ref{it:anchoractual}, and integrate every other vertex against bounded initial phase volume under the smooth field $E$, with free continuation to negative times. In case~\ref{it:twolow}, all vertices are free and $h$ is absent. On each test edge $e\in D'\setminus\{h\}$, let $p_e,q_e$ be dyadic upper scales of $\widehat r_e(t_e),\widehat q_e(t_e)$ (using $p_e$ here for radius), and allow for chord error and bridge cubes by setting
\[
 P_e=
 \begin{cases}
  \max(p_e,B_3), & e\in\{f,g\},\\
  p_e+P_0, & e\text{ a restored bridge},\\
  p_e, & \text{otherwise}.
 \end{cases}
\]
By~\eqref{eq:trace} and $w_e\le N^\mu$ on these test edges, we have $p_e\ge b_\circ$. Moreover, $P_e\le C q_e$ and $cN^{-1/3}\le q_e\le 1$ by~\eqref{eq:markdensity}, while $P_e<1$ by~\eqref{eq:pointscale} and $w_e\ge N^{-4\alpha}$. Denoting the new position trajectories by $Z_i$, we define
\begin{equation}\label{eq:twoint}
\begin{aligned}
 \mathcal I_2
 =\int &\prod_{e=ij\in D',\,e\ne h}
  \frac{\ind_{\{|Z_i-Z_j|(t_e)\le C P_e,\ |Z_i'-Z_j'|(t_e)\le C q_e\}}}{P_e^3 q_e}\,\dd t_e\\
  &\times\prod_{i\ \mathrm{free}}\dd Z_i(0)\,\dd Z_i'(0).
\end{aligned}
\end{equation}
Times lie in $[-\bar T,T]$, with~\eqref{eq:laglow} imposed in~\ref{it:twolow}. Restrict to configurations admitting a single true history at the indicated scales and times, with $t_e\le s$ and phase errors at most $C B_3$ on $[-\bar T,s]$. Fix the constants in the test radii, velocity tolerances, and phase errors before choosing the history, dyadic bins, and compact restriction of Proposition~\ref{p:vol} (indeed~\eqref{eq:markdensity} gives a fixed velocity multiplier since $w_e\le N^\mu<N^{7/10}$). The errors estimated below are $o(B_3)$, uniformly over these choices.

\begin{lemma}\label{l:twoint}
With $B_0=1$ in Proposition~\ref{p:seedprob}, the integral~\eqref{eq:localcost} is bounded by
\begin{equation}\label{eq:twofactor}
 \pk N^{-2+24\mu+8\alpha+\delta_A}\sup\mathcal I_2\,
 \begin{cases}
  1 & \text{in~\ref{it:twolow}},\\
  N^{-M}Q^2 & \text{in~\ref{it:twohigh}},
 \end{cases}
\end{equation}
where the supremum is taken over the fixed choices of scales, the fixed pair data (if any), and the compact restrictions described above.
\end{lemma}

\begin{proof}
\emph{Step 1: Tree weight factor and chord densities.}
By Section~\ref{s:specified}\ref{it:neg}, $\Lambda_A\le N^{\delta_A}$ in~\ref{it:twolow}, while $\Lambda_A\le N^{-M+\delta_A}$ in~\ref{it:twohigh} (since $h\in D_A$ has $w_h\ge N^M$). On each retained chord $e\in\{f,g\}$, we have $w_e\ge N^{-4\alpha}$ and $P_e/p_e\le B_3/b_\circ=N^{4\mu}$, so~\eqref{eq:markdensity} gives
\[
 \frac{\dd\omega_e}{w_e\,\dd t_e}
 \le \frac{\bk^C L^C}{N w_e p_e^3 q_e}
 = \frac{\bk^C L^C}{N w_e q_e P_e^3}\left(\frac{P_e}{p_e}\right)^3
 \le \frac{\bk^C L^C N^{-1+12\mu+4\alpha}}{P_e^3 q_e}.
\]
Multiplying over the two chords $f,g$ accounts for the prefactor $N^{-2+24\mu+8\alpha}$.

\medskip\noindent\emph{Step 2: Comparison accuracy and witness transfer.}
The comparison phase errors on $[-\bar T,s]$ are $O(R_0 N^{\mu_0}+P_0)$ in~\ref{it:twolow} (by Section~\ref{s:velocity} and rule~\ref{it:growone}) and $O(\bk^C B_1)$ in~\ref{it:twohigh} (by Lemma~\ref{l:anchoraccurate}). Dividing by $B_3=R_0 N^{3\mu}$ gives
\[
 \frac{R_0 N^{\mu_0}+P_0}{B_3} = N^{-2\mu_0}+N^{3d-3\mu_0}\quad\text{in~\ref{it:twolow}},
 \qquad
 \frac{\bk^C B_1}{B_3} = \bk^C N^{-\mu_1}\quad\text{in~\ref{it:twohigh}},
\]
both of which tend to~$0$ by~\eqref{eq:morepowers} and the choice of $\kappa$ in Section~\ref{s:combine}. Moreover, $B_3/N^{-1/3}=N^{-1/6+3\mu}=o(1)$, so $B_3=o(q_e)$. Thus the same true history witnesses both chord tests in~\eqref{eq:twoint} for every bridge representative and admissible pair initialization, while the relative phase differences along $D_A\setminus\{h\}$ equal the chosen translations up to sign.

\medskip\noindent\emph{Step 3: Fixing the pair and changing variables to free initial phases.}
In~\ref{it:twohigh}, first fix the comparison pair on $h$ via Lemma~\ref{l:anchorvolume} (case~\ref{it:anchoractual}) at cost $\bk^C L^C Q^2$. On every remaining tree edge $e\in D_A\setminus\{h\}$, \eqref{eq:markdensity} and~\eqref{eq:bridgealternative} bound the pin density by $\bk^C L^C$ times its test factor in~\eqref{eq:twoint} (with bridge powers already tracked in~\eqref{eq:vol}). Holding all times fixed, change variables from the free pins (plus the root in~\ref{it:twolow}) to the initial phases $(Z_i(0),Z_i'(0))$ of all free vertices as in Section~\ref{s:spread}, orienting $D_A$ outward from the root in~\ref{it:twolow} and outward from the fixed pair $h$ in~\ref{it:twohigh}. By Hamiltonian volume preservation, the absolute Jacobian is~$1$. Fubini's theorem and summation over the $O(L^C)$ dyadic scale choices yield~\eqref{eq:twofactor}.
\end{proof}

\subsection{Bounds with the two fixed trajectories}\label{s:twoest}

Use the kernels of Section~\ref{s:kernels} with the above~$b$ and bounded free phase volumes. For each fixed choice of the multipliers in~\eqref{eq:twoint}, the constants and the lower threshold for~$N$ in Lemmas~\ref{l:pairkernel} and~\ref{l:improvedtwo} are uniform in the graph, history, scales, and time interval:
\begin{itemize}[leftmargin=1.8em,itemsep=0.15em]
 \item In both regimes the true speeds on $A$ are uniformly bounded by~\eqref{eq:spike} and~\eqref{eq:boosted}, since all incident edges other than $h$ weigh at most $N^\mu$ and $h$ satisfies $\theta_h<1$ when present.
 \item The fixed comparison on $h$ uses the second continuation convention of Section~\ref{s:pairanchor} and has uniformly bounded phase by Lemma~\ref{l:anchoraccurate}.
 \item For the free phase volumes, the proof of Lemma~\ref{l:two} uses only bounded density, bounded support, and~\eqref{eq:twotime} (the latter by the proof of Lemma~\ref{l:separation}), and therefore applies unchanged.
\end{itemize}
For any $b_\circ\le l\le 1$, the scale identity $B_3/b_\circ=b_\circ/b=N^{4\mu}$ (equivalently $B_3 b=b_\circ^2$) yields the radius-enlargement inequality
\[
 \frac{b}{b_\circ}\,\cB_l \le \cB_{\max(l,B_3)}.
\]
Indeed, this is immediate from $b<b_\circ$ when $l\ge B_3$, while for $b_\circ\le l<B_3$ the pointwise bound $(l+r)^{-2}\le (B_3/l)^2(B_3+r)^{-2}$ gives
\[
 \frac{b}{b_\circ}\,\cB_l
 = \frac{l}{b_\circ}\int_J (l+r)^{-2}\,\dd t
 \le \frac{B_3 b}{l b_\circ}\cdot\frac{B_3}{b}\int_J (B_3+r)^{-2}\,\dd t
 \le \frac{B_3 b}{b_\circ^2}\,\cB_{B_3}
 = \cB_{B_3}.
\]
For pointwise bounds below, take $B_3\le\lambda\le 1$.

In case~\ref{it:twohigh} of Section~\ref{s:twomarks}, we distinguish the two weight ranges
\begin{equation}\label{eq:tworanges}
 M\le 1/2-\iota,\qquad M>1/2-\iota.
\end{equation}
In the first range, the entire dyadic bin satisfies
\[
 w_h\le 2N^M\le 2N^{1/2-\iota}\le N^{1/2-2\mu_1}
 \qquad\text{once }N^{\iota-2\mu_1}\ge 2.
\]
Thus even a bin straddling $N^{1/2-\iota}$ can be treated in the first range when its lower endpoint lies there. We call a pair of distinct vertices of $A$, other than $h$, \emph{ordinary} in this section unless we are in the second range $M>1/2-\iota$ and the pair contains an endpoint of $h$. In particular, all pairs in case~\ref{it:twolow} of Section~\ref{s:twomarks} are ordinary.

\begin{lemma}\label{l:pairkernel}
For all admitting configurations of~\eqref{eq:twoint}, the following bounds hold on $J=[-\bar T,s]$:
\begin{enumerate}[label=\textup{(\alph*)}]
 \item\label{it:crudeB}
 For every pair of distinct vertices, $\cB_\lambda(Z_i,Z_j)\le C N^{1/3}/b$.
 \item\label{it:betterB}
 Every ordinary test edge satisfies $P_e q_e\ge b_\circ$, $\sup_J |Z_i'-Z_j'|\le C q_e$, and $\cB_\lambda(Z_i,Z_j)\le C/(b q_e)$.
 \item\label{it:highB}
 On $h$, one has $\cB_\lambda\le C/(b Q)$. Moreover, for any two test edges joining the endpoints of $h$ to the same third vertex, one of them satisfies both $P_e q_e\ge b_\circ$ and $q_e\gtrsim Q$.
\end{enumerate}
\end{lemma}

\begin{proof}
\emph{Step 1: Initial divergence $r(0)+|v(0)|\asymp q^0$.}
For any pair of distinct vertices of $A$ other than $h$, rule~\ref{it:growone} and the hypotheses on $A$ give $w\le N^\mu$. Evaluating the initial term $(A_0 L N r(0)^2(q^0)^2)^{-1}\le w$ of~\eqref{eq:w} therefore yields
\[
 (q^0)^2\gtrsim r(0)q^0\gtrsim R_0 N^{-\mu/2}L^{-1/2}\gg b_\circ,
 \qquad
 N r(0)(q^0)^2\gtrsim N b_\circ^{3/2} = N^{1/4-3\mu/2}\to\infty.
\]
On $h$ itself, the divergence $N r(0)(q^0)^2\to\infty$ follows directly from $\theta_h\le N^{-2\iota}$. Consequently $(Nr(0))^{-1/2}=o(q^0)$, so $r(0)+|v(0)|\asymp q^0$ for every pair in $A$.

\medskip\noindent\emph{Step 2: General kernel bound $b\,\cB_\lambda\lesssim q_*^{-1}$.}
Set $q_*:=\min_{[0,s]}q$, let $r$ be the true separation, and write $r_Z:=|Z_i-Z_j|$. Because $|r-r_Z|\le 2CB_3$ and $\lambda\ge B_3$, we have $\lambda+r\le (1+2C)(\lambda+r_Z)$ and hence
\[
 (\lambda+r_Z)^{-2}\le (1+2C)^2(\lambda+r)^{-2}.
\]
There are no binaries in~$A$. We estimate the sublevel measure $|\{t\in J : r(t)\le a\}|$ on $[0,s]$ and $[-\bar T,0]$ separately:
\begin{itemize}[leftmargin=1.8em,itemsep=0.15em]
 \item On $[0,s]$, summing~\eqref{eq:distfn} geometrically over dyadic speeds $U=2^k q_*\ge q_*$ gives $|\{t\in[0,s] : r(t)\le a\}|\lesssim \sum_{k\ge 0} a/(2^k q_*)\lesssim a/q_*$.
 \item On $[-\bar T,0]$ (free motion), project along $v(0)/|v(0)|$ if $|v(0)|>r(0)/2$, spending duration at most $2a/|v(0)|\lesssim a/q^0$ inside $\{r\le a\}$. Otherwise $|v(0)|\le r(0)/2$, so $r(t)\ge r(0)-\bar T|v(0)|\ge r(0)/2\gtrsim q^0$ (since $\bar T<1$), making $\{r\le a\}$ empty unless $a\gtrsim q^0$, where the duration is at most $\bar T<1\lesssim a/q^0$.
\end{itemize}
Splitting the integral over $\{r\le\lambda\}$ and the dyadic shells $\{2^j\lambda<r\le 2^{j+1}\lambda\}$ ($j\ge 0$) yields
\begin{align*}
 b\,\cB_\lambda(Z_i,Z_j)
 &\lesssim \lambda\int_J (\lambda+r(t))^{-2}\,\dd t\\
 &\lesssim \lambda\left(\frac{|\{r\le\lambda\}|}{\lambda^2}
   +\sum_{j\ge 0}\frac{|\{r\le 2^{j+1}\lambda\}|}{(2^j\lambda)^2}\right)
  \lesssim \frac{1}{q_*}\left(1+\sum_{j\ge 0}2^{-j}\right)
  \lesssim \frac{1}{q_*}.
\end{align*}
Since $q_*\gtrsim N^{-1/3}$ for every pair, this proves~\ref{it:crudeB}; on $h$, \eqref{eq:radlaw} gives $q_*\asymp Q$, proving $\cB_\lambda\le C/(bQ)$ in~\ref{it:highB}.

\medskip\noindent\emph{Step 3: Isolation of ordinary edges and fast edges adjacent to $h$.}
For every ordinary test edge, the initial shell carries the initial mass of~\eqref{eq:w}, has upper speed at least $q^0$, and by Step~1 satisfies
\[
 N^{1-\rho}(q^0)^2\gtrsim N^{1/2-\rho-\mu/2}L^{-1/2},
\]
which dominates $N^\mu$ (as $3\mu/2+\rho<1/2$). If $h$ is adjacent in the first range of~\eqref{eq:tworanges}, then $\mu=\mu_1$ and the ratio of this lower bound to $2N^{1/2-\iota}$ satisfies
\[
 \frac{N^{1-\rho}(q^0)^2}{2N^{1/2-\iota}}
 \gtrsim N^{\iota-\rho-\mu_1/2}L^{-1/2}\longrightarrow\infty,
\]
since $\iota>\rho+\mu_1/2$. In \emph{either} range of~\eqref{eq:tworanges}, an adjacent test edge with $q^0\gtrsim Q$ is also isolated: by~\eqref{eq:theta} and~\eqref{eq:isolatedscales},
\[
 w_h\pk N Q^2\theta_h^2\le N^{1-4\iota}Q^2\ll N^{1-\rho}(q^0)^2,
\]
because the powers of $\bk$ and $L$ cost less than the margin $4\iota-\rho$.

\medskip\noindent\emph{Step 4: Proof of~\ref{it:betterB} and the two-edge claim in~\ref{it:highB}.}
On each isolated test edge above, $w_e\le N^\mu$ implies $\theta_e=o(1)$ by Lemma~\ref{l:pulse}. Writing $r_{\min,e}=\min_{[0,s]}r_e$ to distinguish this minimum from the dyadic radius $p_e$, \eqref{eq:radlaw} yields $q_e\asymp q_*\asymp q^0$ (including for a negative pin, where $\widehat q_e(t_e)=q_e^0$). By~\eqref{eq:theta} and~\eqref{eq:isolatedscales},
\[
 P_e q_e \gtrsim r_{\min,e}q^0 \gtrsim \bk^{-C}L^{-C}R_0 N^{-\mu/2} \gg b_\circ.
\]
Since $B_3=o(q_e)$, the true velocity bound $|v_e|\lesssim q_e$ on $J$ transfers to $\sup_J |Z_i'-Z_j'|\le C q_e$, while Step~2 gives $\cB_\lambda\le C/(b q_e)$, proving~\ref{it:betterB}. Finally, because the initial phase gap on $h=ii'$ satisfies $r_h(0)+|v_h(0)|\asymp Q$, for any third vertex $l$ the triangle inequality gives
\[
 \big(r_{il}(0)+|v_{il}(0)|\big)+\big(r_{i'l}(0)+|v_{i'l}(0)|\big)
 \ge r_h(0)+|v_h(0)| \asymp Q,
\]
so at least one of the two test edges $il,i'l$ satisfies $q^0\gtrsim Q$ and hence both stated properties of~\ref{it:highB}.
\end{proof}

\subsubsection{Slack in the test scales and integration restrictions}
\paragraph{Dependence on the test scales.}
We record separately how much slack is available in the preceding argument. Keep the phase error at most $C B_3$ with fixed~$C$. For a test edge set $u=(t_e)_+$ and allow
\[
 r_e(u)\le D P_e,\qquad D^{-1}q_e\le q(u)\le D q_e,\qquad
 1\le D\le\mathsf W^6,\qquad \mathsf W=\bk^{m_c},
\]
where $m_c\ge 1$ is fixed before~$\kappa$ (the dyadic choices above satisfy these bounds with $D=2$). Isolation uses only the true weights and initial speeds, so on the isolated test edges considered in Lemma~\ref{l:pairkernel} we still have $q(u)\asymp q_*\asymp q^0$ and
\[
 P_e q_e \gtrsim D^{-2}r_{\min,e}q^0
 \gtrsim \bk^{-12m_c-C}L^{-C}R_0 N^{-\mu/2},
\]
which remains larger than $b_\circ$ provided $(12m_c+C)\kappa<\mu_1/2$. Moreover, $b\,\cB_\lambda\lesssim D/q_e$, the relative speed of the comparison paths is $O(Dq_e+B_3)=O(Dq_e)$ (since $Dq_e\ge q(u)\ge S$), and the triangle argument gives $Q\lesssim Dq_e$ on one of the two edges meeting $h$. Thus a common coefficient $\mathsf W^{16}$ suffices for the pair bounds for large~$N$ (since all fixed multiples of $\mathsf W^6$ are then at most $\mathsf W^{16}$); this growing coefficient must be counted whenever used. In Sections~\ref{s:twocore} and~\ref{s:twoend} we use the original dyadic bins ($D=2$), so their constants remain fixed.

\paragraph{Restrictions during integration.}
Use the compact restriction in Proposition~\ref{p:vol}, retaining the endpoint $s$ as a coordinate before restriction along with any fixed outer paths. Project onto the unintegrated variables and~$s$. For fixed path endpoints take $J=[-\bar T,\bar s]$, where $\bar s$ is the largest completing prefix on that compact projection, retaining any required direct test and scales; empty fibres give zero. All contributing times belong to $J$, and a maximizing witness gives the endpoint bounds on $J$. Without endpoint bounds, take $J=[-\bar T,T]$.

\begin{lemma}\label{l:improvedtwo}
Consider two ordinary test edges sharing a free vertex, with scales $(P,q)$ and $(P',q')$. Set $l=\max(P,P')$ and $\psi=\min(q,q')$. With the outer paths $X,Z$ fixed, the integral over the common phase and both test times is bounded by
\begin{equation}\label{eq:improvedtwo}
 C\psi\,\cB_l(X,Z).
\end{equation}
For this estimate, it suffices to retain the velocity bound of Lemma~\ref{l:pairkernel}\ref{it:betterB} for the edge with the smaller speed scale between the two test times.
\end{lemma}

\begin{proof}
Without loss of generality take $q'=\psi$ on the edge $YZ$, with $Y$ the free common vertex and $t,t'$ the test times on $XY$ and $YZ$ respectively. Hold the outer trajectories $X,Z$ fixed.

\medskip\noindent\emph{Step 1: Fixed-time phase integration.}
At whichever of $t,t'$ corresponds to the smaller radius $\min(P,P')$, impose both that radius constraint and the velocity constraint $|Y'-Z'|\le C\psi$ (valid at both $t$ and $t'$ by Lemma~\ref{l:pairkernel}\ref{it:betterB}). This restricts $(Y,Y')$ at that time to a phase volume of at most $C\min(P,P')^3\psi^3$, which upon dividing by $P^3 q P'^3 q'$ yields $C\psi^3/(l^3 q q')$. Combining this with the two-time separation bound~\eqref{eq:twotime} ($C|t-t'|^{-3}/(qq')$) bounds the integral over $(Y(0),Y'(0))$ for fixed $t,t'$ by
\[
 \frac{C}{q q'}\min\!\left\{\left(\frac{\psi}{l}\right)^3,\,|t-t'|^{-3}\right\}.
\]

\medskip\noindent\emph{Step 2: Time integration and kernel bound.}
Integrating $|Y'-Z'|\le C\psi$ between $t'$ and $t$ shows that $r:=|X(t)-Z(t)|$ satisfies
\[
 r \le |X(t)-Y(t)|+|Y(t)-Z(t)|
 \lesssim P+P'+\psi|t-t'|
 \lesssim l+\psi|t-t'|,
\]
whence $|t-t'|\ge c(r-Cl)_+/\psi$. Applying the calculation of~\eqref{eq:WW} with $(a,v)=(l/\psi,\psi)$ (integrating over $t'$ at fixed $t$) gives
\begin{align*}
 \frac{C}{q q'}\int_{-\bar T}^T
  \min\!\left\{\left(\frac{\psi}{l}\right)^3,\,|t-t'|^{-3}\right\}
  \ind_{\{|t-t'|\ge c(r-Cl)_+/\psi\}}\,\dd t'
 &\lesssim \frac{1}{q q'}\int_0^\infty\left(\frac{l+r}{\psi}+d\right)^{-3}\dd d\\
 &\lesssim \frac{\psi^2}{q q'(l+r)^2}.
\end{align*}
Finally, integrating over $t\in J$ and using $\int_J(l+|X(t)-Z(t)|)^{-2}\,\dd t=(b/l)\,\cB_l(X,Z)$ together with $\psi^2\le q q'$ and $l\psi\ge P'q'\ge b_\circ$ (by Lemma~\ref{l:pairkernel}\ref{it:betterB}) yields
\[
 C\frac{\psi^2}{q q'}\frac{b}{l}\,\cB_l(X,Z)
 \le C\psi\frac{b}{b_\circ}\,\cB_l(X,Z)
 \le C\psi\,\cB_{\max(l,B_3)}(X,Z).
\]
Because $b<b_\circ$, the first inequality also proves~\eqref{eq:improvedtwo} directly before enlarging $l$ to $\max(l,B_3)$.
\end{proof}

\subsection{Integrating the two cycles}\label{s:twocore}

\subsubsection{Integration rules and rank-two core topologies}
Under the completion convention of Section~\ref{s:twoest}, we use three elementary integration rules:
\begin{enumerate}[label=\textup{(\arabic*)}]
 \item\label{it:leafrule} A test edge incident to a free leaf costs $C$ by~\eqref{eq:Wone}.
 \item\label{it:pathrule} A simple path of at least two test edges with free internal vertices is bounded after integration by $C\cB_\lambda$ on its endpoints, with $\lambda\ge B_3$; if the path has at least three test edges, we may take $\lambda=1$.
 \item\label{it:returnrule} A simple cycle of test edges with one vertex prescribed and all other vertices free costs $C/b$.
\end{enumerate}

To verify rules~\ref{it:leafrule}--\ref{it:returnrule} directly from Lemma~\ref{l:two} and Lemma~\ref{l:pairkernel}:
\begin{itemize}[leftmargin=1.8em,itemsep=0.2em]
 \item \emph{Rule~\ref{it:leafrule}:} integrating a free leaf against a single incident test edge of scales $(P_e,q_e)$ costs at most $C q_e^2\le C$ by~\eqref{eq:Wone}.
 \item \emph{Rule~\ref{it:pathrule} (two edges):} at any two successive test edges $e_1,e_2$ meeting at a free internal vertex $Y$, at least one satisfies $P_e q_e\ge b_\circ$ by Lemma~\ref{l:pairkernel}. (Indeed, if either edge is ordinary, Lemma~\ref{l:pairkernel}\ref{it:betterB} applies; if neither is ordinary, we are in the second range $M>1/2-\iota$ and both edges touch $h$, so by simplicity they join $Y$ to opposite endpoints of $h$, and Lemma~\ref{l:pairkernel}\ref{it:highB} gives $P_e q_e\ge b_\circ$ on one of them.) Therefore $l=\max(P_1/q_2,P_2/q_1)$ obeys $q_1 q_2 l=\max(P_1 q_1,P_2 q_2)\ge b_\circ$ and $l_*=\min(1,l)\ge b_\circ$ (as $q_1,q_2\le 1$). Combining~\eqref{eq:WW} with $(b/b_\circ)\cB_{l_*}\le\cB_{\max(l_*,B_3)}$ yields
 \[
  \E_Y\!\big[\cW_{P_1,q_1}(X,Y)\,\cW_{P_2,q_2}(Y,Z)\big]
  \le \frac{C b}{q_1 q_2 l}\,\cB_{l_*}(X,Z)
  \le \frac{C b}{b_\circ}\,\cB_{l_*}(X,Z)
  \le C\,\cB_{\max(l_*,B_3)}(X,Z),
 \]
 with radius $\lambda=\max(l_*,B_3)\in[B_3,1]$.
 \item \emph{Rule~\ref{it:pathrule} ($\ge 3$ edges) and Rule~\ref{it:returnrule}:} if a simple path has at least three test edges, first collapse two consecutive edges at a free internal vertex into $C\cB_\lambda$ ($\lambda\ge B_3$), and then integrate the next free internal vertex against $\cB_\lambda$ and the third test edge via the final estimate in the proof of Lemma~\ref{l:two},
 \[
  \E_Y\!\big[\cB_\lambda(X,Y)\,\cW_{P',q'}(Y,Z)\big]
  \le \frac{C q'|J|}{b}
  \le C'\,\cB_1(X,Z),
 \]
 peeling off any remaining free vertices along the path by rule~\ref{it:leafrule}. Setting $Z=X$ on a simple cycle (which has length $\ge 3$ by simplicity of $D'$) and using $\cB_1\le |J|/b\lesssim 1/b$ yields rule~\ref{it:returnrule}.
 \item \emph{Ordinary speed-gain variant:} if all edges on the path or cycle are ordinary, one may start at any free internal vertex incident to a specified edge of speed $\psi$, apply Lemma~\ref{l:improvedtwo} to produce $C\psi\,\cB_{\max(l,B_3)}$, and extend by the same Lemma~\ref{l:two} bound and rule~\ref{it:leafrule}, retaining the speed gain $C\psi$ throughout.
\end{itemize}

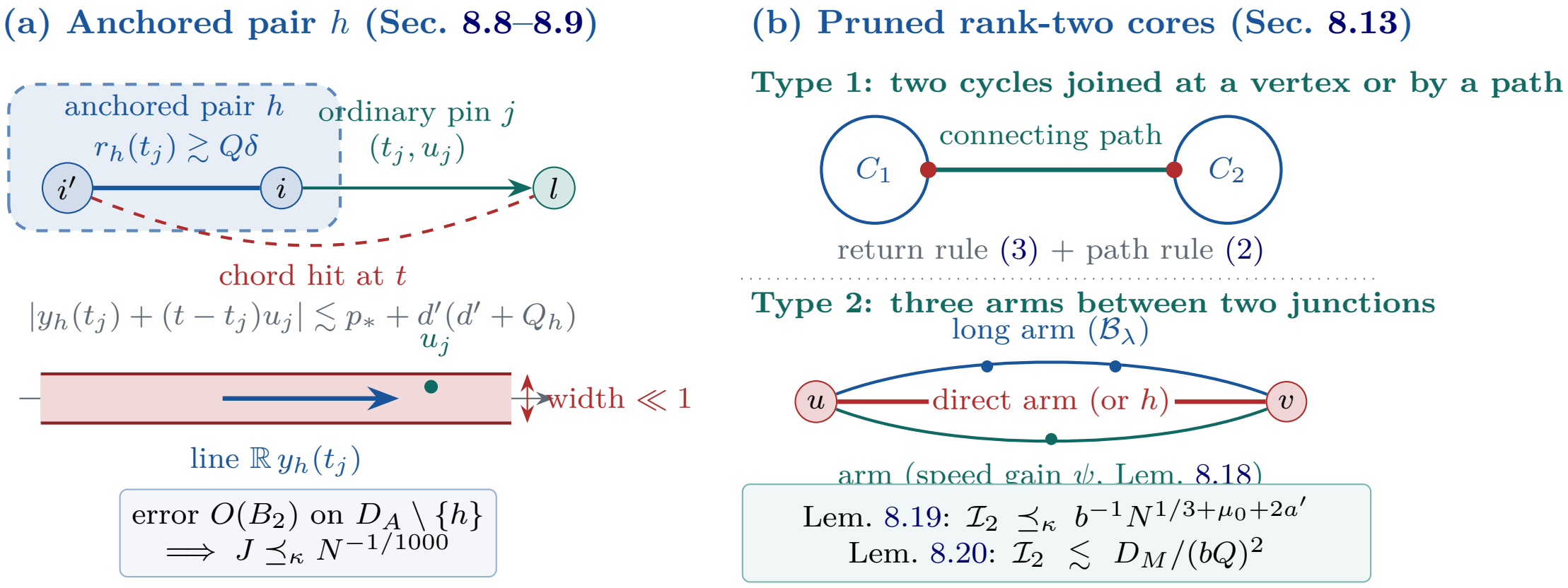
\begin{figure}[htbp]
\centering
\begin{tikzpicture}[>=Stealth, font=\footnotesize]
% ================= Panel (a): Pair-anchored comparison & triangle tube =================
\begin{scope}[xshift=0cm]
  \node[anchor=west, font=\footnotesize\bfseries, text=figblue] at (0.05, 4.58) {(a) Anchored pair $h$ (Sec.~\ref{s:pairanchor}--\ref{s:onechord})};

  % Anchored pair h = i' -- i in shaded oval
  \fill[figblue!10, rounded corners=7pt] (0.25, 2.65) rectangle (3.35, 4.02);
  \draw[thick, dashed, figblue!70, rounded corners=7pt] (0.25, 2.65) rectangle (3.35, 4.02);
  \node[font=\scriptsize, text=figblue] at (1.80, 3.80) {anchored pair $h$};

  \node[circle, draw=figblue, fill=figblue!20, inner sep=1.8pt, font=\scriptsize] (Ip) at (0.80, 3.05) {$i'$};
  \node[circle, draw=figblue, fill=figblue!20, inner sep=1.8pt, font=\scriptsize] (I) at (2.80, 3.05) {$i$};
  \draw[very thick, figblue] (Ip) -- (I) node[midway, above=2pt, font=\scriptsize] {$r_h(t_j)\gtrsim Q\delta$};

  % Third vertex l forming triangle with ordinary pin j (from i) and chord (from i')
  \node[circle, draw=figteal!85!black, fill=figteal!18, inner sep=1.8pt, font=\scriptsize] (L) at (5.35, 3.05) {$l$};
  \draw[thick, figteal!85!black, ->] (I) -- node[above=2pt, font=\scriptsize, align=center] {ordinary pin $j$\\$(t_j, u_j)$} (L);
  \draw[thick, dashed, figred] (Ip) to[bend right=22] node[midway, below=1pt, font=\scriptsize, text=figred] {chord hit at $t$} (L);

  % Cone/tube schematic below showing u_j confined near line R * y_h(t_j)
  \node[align=left, font=\scriptsize, text=figgray] at (3.00, 1.84) {$|y_h(t_j)+(t-t_j)u_j|\lesssim p_* + d'(d'+Q_h)$};
  \draw[->, figgray] (0.35, 1.08) -- (5.35, 1.08);
  \fill[figred!18] (0.55, 0.85) -- (4.95, 0.85) -- (4.95, 1.31) -- (0.55, 1.31) -- cycle;
  \draw[thick, figred!80!black] (0.55, 0.85) -- (4.95, 0.85);
  \draw[thick, figred!80!black] (0.55, 1.31) -- (4.95, 1.31);
  \draw[very thick, figblue, ->] (2.25, 1.08) -- (3.90, 1.08);
  \node[below=2pt, font=\scriptsize, text=figblue] at (2.75, 0.85) {line $\R\, y_h(t_j)$};
  \fill[figteal!85!black] (4.20, 1.19) circle (1.8pt);
  \node[above=2pt, font=\scriptsize, text=figteal!80!black] at (4.25, 1.27) {$u_j$};
  \draw[<->, figred] (5.10, 0.85) -- (5.10, 1.31) node[midway, right=1pt, font=\scriptsize, text=figred] {width $\ll 1$};

  \node[draw=figblue!45, fill=figblue!5, rounded corners=2pt, inner sep=3.2pt, font=\scriptsize, align=center] at (3.05, -0.18) {error $O(B_2)$ on $D_A\setminus\{h\}$\\$\Longrightarrow\;J\pk N^{-1/1000}$};
\end{scope}

% ================= Panel (b): Rank-two core topologies =================
\begin{scope}[xshift=7.00cm]
  \node[anchor=west, font=\footnotesize\bfseries, text=figblue] at (0.05, 4.58) {(b) Pruned rank-two cores (Sec.~\ref{s:twocore})};

  % --- Top subdiagram: Two joined cycles ---
  \node[anchor=west, font=\scriptsize\bfseries, text=figteal!85!black] at (0.05, 4.02) {Type 1: two cycles joined at a vertex or by a path};
  \draw[thick, figblue] (1.35, 3.22) circle (0.50);
  \draw[thick, figblue] (4.65, 3.22) circle (0.50);
  \draw[very thick, figteal!85!black] (1.85, 3.22) -- (4.15, 3.22) node[midway, above=1pt, font=\scriptsize] {connecting path};
  \fill[figred] (1.85, 3.22) circle (2.2pt);
  \fill[figred] (4.15, 3.22) circle (2.2pt);
  \node[font=\scriptsize, text=figblue] at (1.35, 3.22) {$C_1$};
  \node[font=\scriptsize, text=figblue] at (4.65, 3.22) {$C_2$};
  \node[font=\scriptsize, text=figgray] at (3.00, 2.46) {return rule~\ref{it:returnrule} $+$ path rule~\ref{it:pathrule}};

  % Divider
  \draw[dotted, figgray] (0.10, 2.20) -- (6.05, 2.20);

  % --- Bottom subdiagram: Three arms between two junctions ---
  \node[anchor=west, font=\scriptsize\bfseries, text=figteal!85!black] at (0.05, 1.96) {Type 2: three arms between two junctions};

  \node[circle, draw=figred, fill=figred!20, inner sep=1.8pt, font=\scriptsize] (J1) at (0.80, 1.05) {$u$};
  \node[circle, draw=figred, fill=figred!20, inner sep=1.8pt, font=\scriptsize] (J2) at (5.20, 1.05) {$v$};

  % Top long arm
  \draw[thick, figblue] (J1) .. controls (2.05, 1.52) and (3.95, 1.52) .. (J2);
  \fill[figblue] (2.40, 1.38) circle (1.6pt);
  \fill[figblue] (3.60, 1.38) circle (1.6pt);
  \node[above=1pt, font=\scriptsize, text=figblue] at (3.00, 1.40) {long arm ($\cB_\lambda$)};

  % Middle direct arm (or contracted h)
  \draw[very thick, figred] (J1) -- (J2) node[midway, fill=white, inner sep=1pt, font=\scriptsize, text=figred] {direct arm (or $h$)};

  % Bottom long arm
  \draw[thick, figteal!85!black] (J1) .. controls (2.05, 0.58) and (3.95, 0.58) .. (J2);
  \fill[figteal!85!black] (3.00, 0.70) circle (1.6pt);
  \node[below=1pt, font=\scriptsize, text=figteal!85!black] at (3.00, 0.66) {arm (speed gain $\psi$, Lem.~\ref{l:improvedtwo})};

  % Bottom summary box (2 clean lines so zero horizontal overflow)
  \node[draw=figteal!55, fill=figteal!6, rounded corners=2pt, text width=5.65cm, inner sep=3.2pt, font=\scriptsize, align=center] at (3.05, -0.18) {Lem.~\ref{l:intlow}: $\mathcal I_2\pk b^{-1}N^{1/3+\mu_0+2a'}$\\Lem.~\ref{l:inthigh}: $\mathcal I_2\lesssim D_M/(bQ)^2$};
\end{scope}
\end{tikzpicture}
\caption{Geometric reductions for the cycle probabilities in Section~\ref{sec:prob}. \textbf{(a)}~Pair-anchored comparison (Sections~\ref{s:pairanchor}--\ref{s:onechord}): holding the isolated heavy pair $h=ii'$ fixed as a two-body trajectory determines all remaining vertices in $D_A\setminus\{h\}$ within $O(B_2)$; on a triangle through $h$, the free velocity $u_j$ is confined to a narrow cylinder around the line $\R\,y_h(t_j)$, yielding the volume gain $N^{-1/1000}$. \textbf{(b)}~Pruned core topologies of a connected rank-two graph ($\sum_v(\deg v-2)=2$): every such core reduces either to two cycles joined by a vertex/path or to three internally disjoint arms between two junctions $u,v$, allowing the kernel integration order of Lemmas~\ref{l:intlow} and~\ref{l:inthigh}.}
\label{fig:chord_cores}
\end{figure}

For any connected rank-two graph, iteratively pruning free leaves preserves connectivity and cycle rank $E-V+1=2$, leaving a core of minimum degree at least~$2$ satisfying
\[
 \sum_v (\deg v - 2) = 2E - 2V = 2(E-V) = 2.
\]
Tracing chains of degree-$2$ vertices therefore leaves exactly two core topologies (Figure~\ref{fig:chord_cores}(b)):
\begin{itemize}[leftmargin=1.8em,itemsep=0.1em]
 \item two cycles joined at a single vertex of degree~$4$, or joined by a connecting path between two vertices of degree~$3$;
 \item three internally disjoint paths (\emph{arms}) between two degree-$3$ junctions.
\end{itemize}
Call one-edge arms \emph{direct}.

\subsubsection{Integral bounds in the two regimes}

\begin{lemma}\label{l:intlow}
In case~\ref{it:twolow} of Section~\ref{s:twomarks}, we have
\begin{equation*}
 \mathcal I_2\pk b^{-1}N^{1/3+\mu_0+2a'}.
\end{equation*}
\end{lemma}

\begin{proof}
\emph{Step 1: Pruning leaves and selecting a wide-span chordless cycle.}
Prune all free leaves of $D'$ by rule~\ref{it:leafrule} (at cost $O(1)$) and retain the fundamental cycle $C_f$. Because the simple connected core has cycle rank~$2$, the cycle $C_f$ can admit at most one chord (a direct arm, which exhausts the second cycle rank). If such a direct arm cuts $C_f$, it splits $C_f$ into two chordless subcycles $C^{(1)},C^{(2)}$ sharing that direct edge; replace $C_f$ by whichever subcycle has the larger time span, summing over the two choices. Since the time intervals of $C^{(1)}$ and $C^{(2)}$ overlap at the time of the direct edge,
\[
 \max\!\big(\diam(C^{(1)}),\,\diam(C^{(2)})\big)
 \ge \frac{1}{2}\big(\diam(C^{(1)})+\diam(C^{(2)})\big)
 \ge \frac{D(f)}{2}.
\]
In all cases we retain a simple cycle $C_*$ of length at least~$3$ with time span $D(C_*)\ge D(f)/2$, such that the complement of $C_*$ in the core has grounded cycle rank~$1$.

\medskip\noindent\emph{Step 2: Integrating the complement off $C_*$.}
Hold all vertices of $C_*$ fixed and inspect the two core topologies:
\begin{itemize}[leftmargin=1.8em,itemsep=0.15em]
 \item If the complement off $C_*$ is a second cycle (attached directly to $C_*$ or via a connecting path), integrate the second cycle by rule~\ref{it:returnrule} (cost $C/b$) and peel off any connecting path toward $C_*$ by rule~\ref{it:leafrule} (cost $O(1)$), giving total cost $C/b$.
 \item Otherwise the core has three arms and the complement off $C_*$ is a single remaining arm between two vertices $u,v\in C_*$ of length at least~$2$ (a direct arm was excluded in Step~1). By rule~\ref{it:pathrule} and Lemma~\ref{l:pairkernel}\ref{it:crudeB}, integrating this arm costs
 \[
  C\,\cB_\lambda(Z_u,Z_v) \le \frac{C N^{1/3}}{b}.
 \]
\end{itemize}
In either case, the complement integrates to at most $C N^{1/3}/b$, uniformly in the vertex phases of $C_*$.

\medskip\noindent\emph{Step 3: Summing Lemma~\ref{l:lag} over dyadic spans.}
Set $D_0:=(3G)^{-1}N^{-\mu_0-2a'}$ from~\eqref{eq:laglow}. Because $D(C_*)\in[D_0/2,\,T+\bar T]$, cover this interval by dyadic bins with lower scale $D_1=2^k(D_0/2)\le 1$ (using upper ratio $C\ge 4$ on the top bin so that $T+\bar T\le C$ is covered and Lemma~\ref{l:lag} applies throughout). Applying Lemma~\ref{l:lag} on each bin and summing the geometric series gives
\[
 \mathcal I_2
 \lesssim \frac{N^{1/3}}{b}\sum_{k\ge 0}\frac{C}{2^k(D_0/2)}
 \lesssim \frac{N^{1/3}}{b D_0}
 \pk b^{-1}N^{1/3+\mu_0+2a'}. \qedhere
\]
\end{proof}

\begin{lemma}\label{l:inthigh}
In case~\ref{it:twohigh} of Section~\ref{s:twomarks}, uniformly in the fixed pair, we have
\begin{equation}\label{eq:hintegral}
 \mathcal I_2\lesssim\frac{D_M}{(bQ)^2},\qquad
 D_M=
 \begin{cases}
  1 & M\le 1/2-\iota,\\
  N^{1/3} & M>1/2-\iota.
 \end{cases}
\end{equation}
\end{lemma}

\begin{proof}
\emph{Step 1: Graph contraction of $h$ and rooting the core.}
Contract $h$ solely in the graph $D'$ into a single \emph{marked vertex}, while keeping its two actual physical trajectories $Z_i,Z_{i'}$ distinct at their respective incidences. Because the original graph $D'$ is simple, parallel edges can occur in the contracted graph only incident to the marked vertex, and any two parallel edges must attach to opposite endpoints of $h$. Prune all free leaves (distinct from the marked vertex) by rule~\ref{it:leafrule}. Root the remaining rank-two core at $o$, defined as the marked vertex if it lies on the core and as its attachment vertex on the core otherwise; in the latter case, hold $o$ fixed while integrating the core, and integrate the connecting tree path from $o$ to the marked vertex last by rule~\ref{it:leafrule} (cost $O(1)$).

\medskip\noindent\emph{Step 2: Single-cycle cost~\eqref{eq:throughh} (with speed gain) and joined-cycle cores.}
We claim that any simple cycle in the contracted core with one prescribed vertex and all other vertices free costs at most
\begin{equation}\label{eq:throughh}
 \frac{C}{bQ}.
\end{equation}
Indeed:
\begin{itemize}[leftmargin=1.8em,itemsep=0.15em]
 \item If the cycle returns to the same physical trajectory (in particular whenever the prescribed vertex is not the marked vertex, or when both incidences at the marked vertex use the same endpoint of $h$), it is a simple cycle of length at least~$3$ in $D'$, so rule~\ref{it:returnrule} costs $C/b\lesssim C/(bQ)$ (since $Q\le 1$).
 \item If the cycle connects the two opposite endpoints of $h$, it is a simple path of length at least~$2$ between $Z_i$ and $Z_{i'}$ in $D'$, so rule~\ref{it:pathrule} and Lemma~\ref{l:pairkernel}\ref{it:highB} cost $C\,\cB_\lambda(Z_i,Z_{i'})\le C/(bQ)$.
\end{itemize}
Moreover, in the first range $M\le 1/2-\iota$ of~\eqref{eq:tworanges}, every test edge of $D'\setminus\{h\}$ is ordinary, and specifying an edge $e_*$ on the cycle with speed scale $\psi=q_{e_*}$ gives an extra factor $C\psi$ in~\eqref{eq:throughh}: choose a free endpoint $v$ of $e_*$ and integrate $e_*$ together with its other incident cycle edge at $v$ via Lemma~\ref{l:improvedtwo}, producing $C\psi\,\cB_{\max(l,B_3)}$. If the cycle has length~$2$ between the two ends of $h$, Lemma~\ref{l:pairkernel}\ref{it:highB} directly bounds this by $C\psi/(bQ)$; if the cycle has length at least~$3$, collapsing $\cB_{\max(l,B_3)}$ against one further incident cycle edge at a free neighbour via the final estimate of Lemma~\ref{l:two} yields $C\psi\,\cB_1\le C\psi|J|/b\lesssim C\psi/(bQ)$, after which all remaining free vertices along the cycle peel off by rule~\ref{it:leafrule}.

Consequently, if the core consists of two cycles joined at a vertex or by a path (Figure~\ref{fig:chord_cores}(b), Type~1), working inward toward $o$ via~\eqref{eq:throughh} on each cycle and rule~\ref{it:leafrule} on any connecting path segments (whether $o$ lies on a cycle, at the shared vertex, or inside the connecting path) yields
\[
 \mathcal I_2 \lesssim \left(\frac{C}{bQ}\right)^2 = \frac{C^2}{(bQ)^2} \le \frac{C^2 D_M}{(bQ)^2}.
\]

\medskip\noindent\emph{Step 3: Three-arm cores.}
Suppose now that the core consists of three internally disjoint arms between two degree-$3$ junctions (Figure~\ref{fig:chord_cores}(b), Type~2). Select one arm through $o$ to keep (if $o$ lies in the interior of an arm, keep that arm; if $o$ is a junction, keep one of the three arms), preferring a direct arm among those eligible. If two eligible arms are direct, then $o$ is necessarily the marked junction (parallel edges occur only at the marked vertex), and we keep the direct arm attached opposite the third (long) arm on $h$. We consider the two possibilities for the remaining two arms:
\begin{itemize}[leftmargin=1.8em,itemsep=0.25em]
 \item \emph{Case 3a: Both remaining arms are long (each of length $\ge 2$).}
 Contract both remaining arms by rule~\ref{it:pathrule} into two kernels $\cB_{\lambda_1},\cB_{\lambda_2}$ between the physical endpoint trajectories of the two junctions. Choose a free junction $v$ (at most one junction equals $o$), hold the opposite junction and the other endpoint of $v$'s incident edge $e_0$ on the kept arm fixed, and integrate $v$ against $e_0$ and both kernels using Cauchy--Schwarz and~\eqref{eq:WB2}:
 \[
  \E_v\!\big[\cW_{e_0}\,\cB_{\lambda_1}\cB_{\lambda_2}\big]
  \le \big(\E_v[\cW_{e_0}\,\cB_{\lambda_1}^2]\big)^{1/2}
      \big(\E_v[\cW_{e_0}\,\cB_{\lambda_2}^2]\big)^{1/2}
  \le \frac{C}{b^2}.
 \]
 Pruning the remaining edges of the kept arm toward $o$ by rule~\ref{it:leafrule} gives $\mathcal I_2\lesssim C/b^2\lesssim 1/(bQ)^2\le D_M/(bQ)^2$.

 \item \emph{Case 3b: The remaining arms are a direct edge $e_d$ and a long arm $P_{\mathrm{long}}$.}
 We first verify that $e_d$ and $P_{\mathrm{long}}$ have \emph{identical physical endpoints}: when the marked vertex is away from both junctions, each junction has a unique physical trajectory; when a junction is marked (and thus equals $o$), a direct arm through $o$ was kept whenever available, so a leftover direct arm $e_d$ arises solely when two parallel direct arms exist between $o$ and the free junction, in which case our tie-breaking rule kept the direct arm opposite $P_{\mathrm{long}}$ on $h$, leaving $e_d$ attached to the same endpoint of $h$ as $P_{\mathrm{long}}$.

 Let $\psi:=q_{e_d}$ in the first range $M\le 1/2-\iota$ of~\eqref{eq:tworanges} (where $e_d$ is ordinary), and let $\psi:=1$ in the second range $M>1/2-\iota$. Holding the common physical endpoints of $e_d$ and $P_{\mathrm{long}}$ fixed, integrate $P_{\mathrm{long}}$ first by rule~\ref{it:pathrule} and bound the resulting kernel $\cB_\lambda$ pointwise by Lemma~\ref{l:pairkernel}\ref{it:betterB} (first range) or~\ref{it:crudeB} (second range):
 \[
  C\,\cB_\lambda \le \frac{C D_M}{b\psi}.
 \]
 The remaining graph consists of the kept arm together with $e_d$, forming a single simple cycle through $o$ containing $e_d$ with all other vertices free. By~\eqref{eq:throughh} (using the speed gain $C\psi$ in the first range), integrating this remaining cycle costs at most $C\psi/(bQ)$. Multiplying the two bounds cancels $\psi$ and gives
 \[
  \mathcal I_2
  \lesssim \frac{C D_M}{b\psi}\cdot\frac{C\psi}{bQ}
  = \frac{C^2 D_M}{b^2 Q}
  \lesssim \frac{D_M}{(bQ)^2},
 \]
 since $Q$ is uniformly bounded.
\end{itemize}
Both core topologies therefore satisfy~\eqref{eq:hintegral}, completing the proof.
\end{proof}

\subsection{Conclusion for cycle tests}\label{s:twoend}

\begin{proposition}\label{p:cycles}
On the initial events of Section~\ref{s:plain}, the probability of any cycle occurrence at $s$ is $O(N^{-7\tau_*})$.
\end{proposition}

\begin{proof}
By Propositions~\ref{p:twolarge} and~\ref{p:nearanglecycle}, every cycle occurrence not already excluded falls into one of the two rank-$\ge 2$ regimes~\ref{it:twolow} or~\ref{it:twohigh} of Section~\ref{s:twomarks}. Substitute Lemma~\ref{l:intlow} and~\eqref{eq:hintegral} into~\eqref{eq:twofactor} of Lemma~\ref{l:twoint}, using $b^{-1}=R_0^{-1}N^{5\mu}=N^{1/2+5\mu}$:
\begin{itemize}[leftmargin=1.8em,itemsep=0.15em]
 \item \emph{Regime~\ref{it:twolow} ($\mu=\mu_0$):}
 \[
  \pk N^{-2+24\mu_0+8\alpha+\delta_A}\cdot N^{1/2+5\mu_0}\cdot N^{1/3+\mu_0+2a'}
  = N^{-1+8\alpha+\delta_A}\cdot N^{-1/6+30\mu_0+2a'}.
 \]
 \item \emph{Regime~\ref{it:twohigh} ($\mu=\mu_1$):} the factor $Q^2$ cancels $Q^{-2}$, and $b^{-2}=N^{1+10\mu_1}$ yields
 \[
  \pk N^{-2+24\mu_1+8\alpha+\delta_A}\,N^{-M}Q^2\cdot\frac{D_M}{Q^2 N^{-1-10\mu_1}}
  = N^{-1+8\alpha+\delta_A}\cdot N^{34\mu_1-M}D_M.
 \]
\end{itemize}
Summarizing both regimes, the integral~\eqref{eq:localcost} is bounded by
\begin{equation*}
 \pk N^{-1+8\alpha+\delta_A}
 \begin{cases}
  N^{-1/6+30\mu_0+2a'} & \text{in~\ref{it:twolow}},\\
  N^{34\mu_1-M}D_M & \text{in~\ref{it:twohigh}}.
 \end{cases}
\end{equation*}
In regime~\ref{it:twohigh}, evaluating $N^{-M}D_M$ across the two weight ranges~\eqref{eq:tworanges} (recalling $M\ge\mu_0/2$) gives
\[
 N^{-M}D_M =
 \begin{cases}
  N^{-M} \le N^{-\mu_0/2}, & M\le 1/2-\iota,\\
  N^{1/3-M} \le N^{-1/6+\iota}, & M>1/2-\iota.
 \end{cases}
\]
(If one splits at the actual weight $w_h=N^{1/2-\iota}$ instead, the upper range still gives $N^M\ge w_h/2$ and hence $N^{1/3-M}\le 2N^{-1/6+\iota}$; either bound suffices since $1/6-\iota>\mu_0/2$.)

By~\eqref{eq:mus}--\eqref{eq:morepowers} and $d\le 2\lambda$, we have
\[
 8\alpha+\delta_A+2a'+10\tau_*+12dG
 < \mu_1
 \ll \min\!\big(1/6-30\mu_0,\;\mu_0/2-34\mu_1\big).
\]
Since $n_A\le G$, both regimes therefore verify the sufficient bound~\eqref{eq:targetcost}, and Proposition~\ref{p:seedprob} concludes the proof.
\end{proof}

\section{Removing the stops and estimating the laws}\label{sec:part4}

We now assemble all preceding estimates to lift the stopped bounds to the full interval $[0,T]$ and conclude the proof of Theorem~\ref{thm:main}:
\begin{itemize}[leftmargin=1.8em,itemsep=0.15em]
 \item \emph{Parameter hierarchy and $L^2$ trajectory error (Section~\ref{s:combine}):} fixes all exponents and constants in acyclic order, bounds all initial and first-failure probabilities to remove the stops with probability $1-CN^{-d_*}$, and proves~\eqref{eq:strong}.
 \item \emph{Empirical measures and energies (Section~\ref{s:limits}):} establishes self-contained dyadic $W_2$ bounds at time zero, transfers~\eqref{eq:strong} to optimal $N^{-1/6}$ Wasserstein-$2$ rates (at fixed times and in path norm), and proves $N^{-1/2+\varepsilon}$ convergence of both kinetic and potential energies.
 \item \emph{Total variation and path laws (Section~\ref{s:tv}):} builds a Gaussian-regularised domination and disjoint-block test to bound fixed-time $k$-marginal total variation, proves convergence in probability and weak convergence of $k$-particle paths, and proves that path-law total variation distance equals~$1$ for every $N\ge\max(2,k)$.
 \item \emph{Extreme distances and speeds (Section~\ref{s:extreme}):} derives uniform tails and $O(N^{d_g})$ worst-case bounds for $(Np_{\min})^{-1}$ and $v_{\max}^2$ on a Borel event $\mathcal G_0$, completing the proof of Theorem~\ref{thm:main}.
\end{itemize}

\subsection{Convergence with the original labels}\label{s:combine}

Fix $f_0$ as in~\eqref{eq:physical}--\eqref{eq:introVP} and $0<\varepsilon<1/12$, independent of the graph parameter $\epsilon$. Use~\eqref{eq:window}, \eqref{eq:fieldnorm}, and a classical solution with the stated bounds and symmetric field derivative, as verified in Section~\ref{s:classical}.

\begin{proposition}\label{p:rates}
For this fixed interval there exist constants $d_*>0$ and $C<\infty$, independent of $N$, with the following property. With probability at least $1-C N^{-d_*}$, the lifetime exceeds $T$, all stops are absent, the bounds~\eqref{eq:truebounds} hold on $[0,T]$, and
\begin{align}
 \frac1N\sum_i e_i^2&\le N^{-1+\varepsilon},\label{eq:strong}\\
 e_i&=\sup_{0\le t\le T}\left(
  |X_i(t)-Y_i(t)|+|V_i(t)-U_i(t)|+
  \left|\int_0^t \big(V_i'(u)-E(u,X_i(u))\big)\dd u\right|
                   \right).\notag
\end{align}
Here all probabilities are taken under the unconditioned product law $f_0^{\otimes N}$.
\end{proposition}

\begin{proof}
We verify the acyclic parameter hierarchy, sum all initial and first-failure probabilities, lift the stopped bounds past~$T$, and deduce the mean-square trajectory bound~\eqref{eq:strong}.

\medskip\noindent\emph{Step 1: Parameter order and compatibility.}
Fix the field and support bounds on $[0,T]$ from Proposition~\ref{p:classical} and Lemma~\ref{l:window}. Choose rank parameters before the fine group size, and graph weights before the counting cutoff, in the following seven stages:
\begin{enumerate}[label=\textup{(\arabic*)},leftmargin=2em,itemsep=0.25em]
 \item \emph{Coarse exponents and rank cutoffs.}
 Take the coarse exponents $\gamma_0,\beta_0,\alpha_0$ (and $m_0=\lceil 12/\beta_0\rceil$) from Section~\ref{s:paths}. The associated path-count constant $M_0$ of Proposition~\ref{p:fan} depends only on the coarse group bounds, and is therefore independent of $C_*$ and $A_0$. Set $d_0=10^{-5}$ and fix $r_*,K_h,K_*,G,R$ as in Section~\ref{s:count} (with $r_* d_0\ge 40$, $K_h=100+K(2r_*,M_0)$, $K_*>10^4 K_h/d_0$, and $4/K_*<\alpha_0$; note that $G,R$ in~\eqref{eq:threshold} are independent of $\delta$).

 \item \emph{Local-test exponents and rank-drop parameter.}
 With the numerical thresholds~\eqref{eq:mus} in place, set $\lambda_*=100\lambda$ and $\zeta=10\lambda$. Choose $\lambda>0$ sufficiently small for the requirements of Sections~\ref{s:local} and~\ref{s:sync}, the first inequality of~\eqref{eq:morepowers}, and
 \begin{equation*}
  G(\zeta+24\lambda)<\frac{d_0}{200},\qquad \lambda_*<\frac{\beta_0}{10}.
 \end{equation*}
 This fixes $\rho_*,\sigma,\rho,a$. By the uniform positive rank drop $\min_{1\le j\le R}(t_{j-1}-t_j)$ in~\eqref{eq:threshold} over $0<\delta<1/10$, select $\alpha>0$ uniformly for $0<\delta<1/10$ as in Section~\ref{s:dominant}, subject to~\eqref{eq:costsmall}, \eqref{eq:morepowers}, Section~\ref{s:reduce}, and
 \begin{equation*}
  (\alpha+\zeta+24\lambda)G<\frac{d_0}{50}.
 \end{equation*}

 \item \emph{Slow-edge lists and reduction cutoff.}
 Choose $\nu_1>0$ sufficiently small so that the preceding inequalities (including~\eqref{eq:costsmall} and~\eqref{eq:morepowers}) and the hypotheses of Sections~\ref{s:local} and~\ref{s:pins} hold. Across the $G+1$ consecutive scale intervals between $\nu_1>\cdots>\nu_{G+2}>0$, from each $\nu$ choose successively
 \begin{equation*}
  b_j,\qquad k_j=\lceil 10^4(G+1)^2/b_j\rceil,\qquad
  a_j<\min(b_j,\alpha/k_j),\qquad b_{j+1}\ \text{or finally }\nu',
 \end{equation*}
 using~\eqref{eq:coordpowers} with a factor of two to spare for $\epsilon$ across all $G+1$ lists; this fixes $b_{\min},b_+,k_{\max}$. Choose $\tau_*$, followed by $\eta_0$, according to~\eqref{eq:morepowers}, and fix $k_{\rm lim}$ as in Section~\ref{s:reduce}.

 \item \emph{Graph, strong-edge, and speed-cutoff exponents.}
 Take $\epsilon,\gamma,d_2>0$ satisfying~\eqref{eq:morepowers}, \eqref{eq:coordpowers}, and~\eqref{eq:extpowers}, subject to Sections~\ref{s:local}, \ref{s:dominant}, \ref{s:reduce}, \ref{s:pins}, and~\ref{s:restore}, with $4\gamma<\varepsilon/2$. Set $\beta=\gamma/2$ (fixing $K_0=\lceil 4/\beta\rceil$) and choose $k_1$ in~\eqref{eq:smalltree} with $k_1\ge\max(k_{\rm lim},302m_0,K_0)$. Then take
 \begin{equation*}
  0<\delta<\delta_*<\frac{\min(a,\varepsilon,\epsilon)}{100},\qquad
  0<c_f<\frac{\epsilon}{10},
 \end{equation*}
 and choose $b_*$ satisfying~\eqref{eq:extpowers}.

 \item \emph{Graph and pinning constants.}
 Take $B$ sufficiently large for the graph estimates, including~\eqref{eq:smalltree}, \eqref{eq:seedlower}, Proposition~\ref{p:selection} with $d_1=d_2$, and the support bounds of Sections~\ref{s:external} and~\ref{s:diagonal}. Then take $c$ sufficiently small for Proposition~\ref{p:selection}, fixing $C_*=5+4/c^2$. Choose $C_{10}$ in Section~\ref{s:pins} allowing up to $k_{\rm lim}$ prescribed sets, and take $C_9\ge C_{10}+6$ sufficiently large for all path lengths in Sections~\ref{s:jacobian} and~\ref{s:vol}.

 \item \emph{Repeat exponent, $\bk$-powers, enlargement budget, and micro-exponents $\kappa,d_f,d_g$.}
 Fix the per-step multiplier of Section~\ref{s:words} and $C_{\rm rep}$, then $C_f>2C_{\rm rep}+4$. The constants in~\eqref{eq:twomixed} are independent of $C_\dagger,A_0,C_1$; in particular, the repeat exponent is fixed before those choices. All uses of $\bk^C$ now carry finite exponents bounded independently of $\kappa,d_f,d_g,C_\dagger,A_0,C_1$:
 \begin{itemize}[leftmargin=1.6em,itemsep=0.12em]
  \item the binary estimates depend only on the field and the initial support;
  \item the factors in~\eqref{eq:enhbound} use $C_f d_f\le\kappa$;
  \item the passage bounds in~\eqref{eq:radlaw} and~\eqref{eq:pmoment} follow by absorption for large~$N$ independently of the prefactors in the small primitive, with only their absolute constants entering powers through exponential estimates;
  \item the cover uses~\eqref{eq:tubesmall} and at most $\bk^{30}$ per level in its size exponent;
  \item all other uses involve fixed products except for the sums explicitly estimated in Sections~\ref{s:words}--\ref{s:diagonal} and~\ref{s:count}, and the number of uses in the tests on $A$ is bounded in terms of $k_{\rm lim}$.
 \end{itemize}

 We next specify the cost of the optional enlargement in Section~\ref{s:twoest}. Fix $m_c\ge 1$ before choosing $\kappa$, and set $\mathsf W=\bk^{m_c}$. For fixed distortion, the coefficient of Lemma~\ref{l:pairkernel} is independent of the scales and~$N$. Whenever the enlarged scales are used, count each occurrence of $\mathsf W^{16}$ with multiplicity, including both factors in a product of kernels. The number of factors in any one term is bounded by a fixed integer $J_c$: indeed $D'$ has at most $k_{\rm lim}+2$ edges, each path integration removes a vertex or an edge, and the two cycles require only the cases listed in Section~\ref{s:twocore}; include any fixed powers from the integrations in~$J_c$. Impose
 \begin{equation*}
  (12m_c+C)\kappa<\frac{\mu_1}{2},\qquad
  16m_c(J_c+1)\kappa\le\frac{\tau_*}{100},
 \end{equation*}
 where $C$ bounds the exponent in the lower bound for $r_{\min,e}q^0$ in Section~\ref{s:twoest}. The first condition preserves $P_e q_e\ge b_\circ$, while the second ensures that the accumulated enlargement product satisfies
 \begin{equation*}
  \mathsf W^{16(J_c+1)}=\bk^{16m_c(J_c+1)}=N^{16m_c(J_c+1)\kappa}\le N^{\tau_*/100}.
 \end{equation*}
 We count this factor inside the $N^{\tau_*}$ allowance in Proposition~\ref{p:seedprob}, reserving the remaining $99\tau_*/100$ in the exponent for the other factors in that allowance.

 Now choose $\kappa<c_f/4$ small enough for all remaining estimates. Explicitly, in each strict comparison of powers having margin $m'>0$ at $\kappa=0$, allow less than $m'/4$ in total for the powers of $\bk$ in that comparison. This covers $5P_1\kappa$ in~\eqref{eq:tubesmall}, $30\kappa<\gamma$ for concentration, $200\kappa<\min(\beta/10,\varepsilon/4)$, the chart count~\eqref{eq:chartnumber} in positive-rank or binary volume estimates, and the margins $b_*,\tau_*$ where used; for the factors $N^{C'd_g}$ in~\eqref{eq:aggwalk}, impose the same rule with $\kappa$ in place of $d_g$. There are only finitely many positive margins, including all fixed lists. Finally, pick $d_f,d_g$ obeying
 \begin{equation*}
  0<C_f d_f<\kappa,\qquad 0<d_g<\frac{d_f}{100}.
 \end{equation*}
 In the exceptional no-rank-increment ($j=0$) passage case of~\eqref{eq:singlepay}, the margin is $d_f$ and the additional losses are $N^{(4+3/2)d_g}$ (from~\eqref{eq:vol} and~\eqref{eq:rootrange}) plus an arbitrarily small size tolerance, with no factor $\bk^C$; since $(4+3/2)d_g<11d_f/200$, this leaves ample margin.

 \item \emph{Remaining constants and large $N$.}
 Choose $C_\dagger$ large enough for~\eqref{eq:aggtail}, and then $C_8$ large enough for all per-distinct-edge bounds in~\eqref{eq:factorials}. Because the constants multiplying $A_0 L$ per ordinary edge are independent of $A_0,C_1$ (by~\eqref{eq:trace}, \eqref{eq:secant}, \eqref{eq:aggwalk}, and the use of~\eqref{eq:enhance} on each incident list at a binary), take $A_0$ sufficiently small for~\eqref{eq:factorials}, and then $C_1$ sufficiently large for Proposition~\ref{p:bulk}. Take all size-summation tolerances smaller than $\min(\delta,d_0,\tau_*,b_*,d_f)/100$, and finally take $N$ sufficiently large.
\end{enumerate}

\medskip\noindent\emph{Step 2: Union bound on exceptional events and Borel symmetric hull.}
Collect first all initial exclusions: \eqref{eq:startsep} costs $O(N^{-1}+\bk^{-3/2})$, Lemma~\ref{l:binaryvolume} costs $O(\bk^{-18})$, failure of matching for $\tinyset$ costs $O(N^3(S\bk)^{12})=O(N^{-1}\bk^{12})$, Proposition~\ref{p:test} costs $O(e^{-N^\gamma})$, Proposition~\ref{p:fan} costs $O(N^{-2})$, and Proposition~\ref{p:start} costs $O(N^{-b_{\min}}+N^{-\delta}+N^{-b_*/2})$. Summing these probabilities bounds the initial failure set by
\begin{equation}\label{eq:initialloss}
 C\big(N^{-1}+\bk^{-3/2}+\bk^{-18}+N^{-1}\bk^{12}
 +e^{-N^\gamma}+N^{-2}+N^{-b_{\min}}+N^{-\delta}+N^{-b_*/2}\big).
\end{equation}
On the complement of these initial exclusions, every possible first failure at the stopping time $s\le T$ of Section~\ref{s:plain}—including first occurrences at the right endpoint $s=T$ and simultaneous equalities—is accounted for as follows:
\begin{itemize}[leftmargin=1.8em,itemsep=0.12em]
 \item equality in~\eqref{eq:smoothmask}, the impulse tests in~\eqref{eq:impstop}, or the binary radius test is ruled out by Proposition~\ref{p:bulk}, Lemma~\ref{l:weight}, and~\eqref{eq:tracked};
 \item equality in~\eqref{eq:aggregate} costs $O(N^{-d_g/4})$ by Proposition~\ref{p:aggregate} (and rules out $\theta_e=N^{d_f}$ for $Q_e\ge N^{-c_f}$ since $d_g<d_f$);
 \item a passage with $Q_e\le N^{-.28}$ and $\theta_e=N^{d_f}$ costs $O(L N^{-d_f})$ by Lemma~\ref{l:earlydepth};
 \item equality in~\eqref{eq:rankcontrol} costs $O(N^{-\delta/2}+N^{-d_0/4})$ by Proposition~\ref{p:plain};
 \item equality in~\eqref{eq:starstop} or an intermediate passage ($N^{-.28}<Q_e<N^{-c_f}$, $\theta_e=N^{d_f}$) costs $O(N^{-b_*/2}+N^{-d_f/2}+N^{-d_0/4})$ by Proposition~\ref{p:singles};
 \item any local test~\eqref{eq:Wtestloc}--\eqref{eq:Itestloc} or cycle test of Section~\ref{s:sync} costs $O(N^{-7\tau_*})$ by Propositions~\ref{p:velocitytests}, \ref{p:repeatloc}, \ref{p:interval}, and~\ref{p:cycles}.
\end{itemize}
Summing these bounds gives a further failure probability of at most
\begin{equation}\label{eq:finalfailure}
 C\big(N^{-d_g/4}+L N^{-d_f}+ N^{-\delta/2}+N^{-d_0/4}
 +N^{-b_*/2}+N^{-d_f/2}+N^{-7\tau_*}\big).
\end{equation}
Now define
\begin{equation}\label{eq:dstar}
 d_*=\tfrac18\min(d_g,\delta,b_{\min},b_*,d_0,\tau_*,\kappa,\varepsilon)>0\,.
\end{equation}
We check every term in~\eqref{eq:initialloss} and~\eqref{eq:finalfailure} against $N^{-2d_*}$. Since $L=\log N$ and $d_f>100d_g$, for large $N$ we have
\begin{equation*}
 L N^{-d_f}\le N^{-d_f/2},\qquad \frac{d_f}{2}>\frac{d_g}{4}\ge 2d_*.
\end{equation*}
Since $\bk=N^\kappa$ and $200\kappa<\varepsilon/4<1/48$, we have $1-12\kappa>1/2$ and hence
\begin{equation*}
 \bk^{-3/2}+\bk^{-18}+N^{-1}\bk^{12}
 =N^{-3\kappa/2}+N^{-18\kappa}+N^{-(1-12\kappa)}
 \le 2N^{-3\kappa/2}+N^{-1/2},
\end{equation*}
with $\min(3\kappa/2,1/2)\ge 2d_*$. Every remaining algebraic term in~\eqref{eq:initialloss}--\eqref{eq:finalfailure} has decay exponent at least
\begin{equation*}
 \min\big\{1,\,2,\,b_{\min},\,\delta,\,b_*/2,\,d_g/4,\,\delta/2,\,d_0/4,\,d_f/2,\,7\tau_*\big\}
 \ge 2d_*,
\end{equation*}
while $e^{-N^\gamma}=o(N^{-2d_*})$. The total outer failure probability is thus $O(N^{-2d_*})$ (and in particular at most $CN^{-d_*}$). By outer regularity, the failure set $\mathcal B$ admits a Borel hull $\widetilde{\mathcal B}\supseteq\mathcal B$ of the same outer measure $\pr(\widetilde{\mathcal B})=O(N^{-2d_*})$. Whenever $\mathcal B$ is permutation-symmetric ($\pi\mathcal B=\mathcal B$ for all $\pi\in\mathfrak S_N$), the finite intersection
\begin{equation*}
 \widehat{\mathcal B}:=\bigcap_{\pi\in\mathfrak S_N}\pi\widetilde{\mathcal B}
\end{equation*}
is Borel, symmetric, satisfies $\mathcal B\subseteq\widehat{\mathcal B}\subseteq\widetilde{\mathcal B}$, and preserves the measure bound $\pr(\widehat{\mathcal B})\le\pr(\widetilde{\mathcal B})=O(N^{-2d_*})$.

\medskip\noindent\emph{Step 3: Stop removal and continuation past $T$.}
On the complement of these exclusions, run the continuation argument of Section~\ref{s:plain}: up to the auxiliary endpoint $\tau_*:=\min(T,\tau_{\rm aux})$, where $\tau_{\rm aux}$ is the first time any separation reaches $r_{\rm aux}=\frac12 N^{-1-d_f}$, no stopping test occurs, so every prefix $[0,s]\subseteq[0,\tau_*]$ is controlled and obeys Proposition~\ref{p:bulk}. In particular, \eqref{eq:truebounds} yields $\min_{i<j}\inf_{[0,\tau_*]} r_{ij}\ge N^{-1-d_f}=2r_{\rm aux}$, which strictly excludes contact with $r_{\rm aux}$ and rules out any noncollision breakdown. Consequently $\tau_*=T$, all stops remain absent on $[0,T]$, the bounds~\eqref{eq:truebounds} hold on $[0,T]$, and since all pairwise separations remain bounded away from zero at $t=T$, the regular unmodified Newtonian flow continues past~$T$ ($\ell_N>T$).

\medskip\noindent\emph{Step 4: Mean-square trajectory error~\eqref{eq:strong}.}
Every single edge $e=\{i,j\}$ forms a connected graph of size $k(e)=1$, pruning complexity $u(e)=0$, cycle-cap factor $b(e)=1$, and rank $g(e)\in\{0,1\}$ (zero if $e\notin\mathcal F$, one if $e\in\mathcal F$). Summing over stamps gives $\sum_l P(e_l)=e^{-1/(c^2 L)}w_{ij}(T)$, so~\eqref{eq:rankcontrol} at ranks $g=0,1$ (where $t_1<t_0=1+\delta$ by~\eqref{eq:threshold}) yields
\begin{equation*}
 \sum_{i<j} w_{ij}(T)
 \le e^{1/(c^2L)}\big(Z_0(T)+Z_1(T)\big)
 \le e^{1/(c^2L)}\big(N^{t_0}+N^{t_1}\big)
 \lesssim N^{1+\delta}\,.
\end{equation*}
For each label $i\in\{1,\dots,N\}$, let $A_i=\{j\ne i: w_{ij}(T)>N^\beta\}$ be its set of strong neighbours at time~$T$. By Section~\ref{s:stops}\ref{it:tree}, $\#A_i\le K_0-1$ (a star of $K_0$ strong edges would have product $>N^{\beta K_0}\ge N^4>N^2$). Writing
\begin{equation*}
 \delta_i:=\sup_{0\le t\le T}\left|\int_0^t\big(V_i'(u)-E(u,X_i(u))\big)\dd u\right|,
\end{equation*}
restoring the strong neighbours $j\in A_i$ to~\eqref{eq:remainder}, and applying Cauchy--Schwarz over $j\in A_i$ together with the first impulse bound of~\eqref{eq:impstop} (and $A_0\le 1$) gives
\begin{align*}
 \delta_i
 &\le \sup_{0\le t\le T}\left|\int_0^t\Big(\sum_{j\notin A_i\cup\{i\}}F_{ij}(u)-E(u,X_i(u))\Big)\dd u\right|
      + \sum_{j\in A_i} I_{ij}\\
 &\le \tfrac12 C_1 L\sqrt h\,\varrho(T)
      + \sqrt{K_0}\left(\sum_{j\in A_i} I_{ij}^2\right)^{1/2}\\
 &\lesssim N^{-1/2+2\gamma}
      + \bk^{100}\left(\frac{L}{N}\sum_{j\ne i} w_{ij}(T)\right)^{1/2},
\end{align*}
where we used $L\sqrt h\,\varrho(T)=L^{3/5}N^{-1/2+\gamma}e^{T L^{4/5}}\lesssim N^{-1/2+2\gamma}$ for large $N$. Squaring yields
\begin{equation*}
 \delta_i^2\lesssim N^{-1+4\gamma}+\bk^{200}\frac{L}{N}\sum_{j\ne i} w_{ij}(T).
\end{equation*}
To propagate this bound to positions and velocities, put $W_i(t):=|X_i(t)-Y_i(t)|+|V_i(t)-U_i(t)|$. Since $(X_i,V_i)(0)=(Y_i,U_i)(0)$ and $\|\nabla_x E(u)\|_\infty\le H$ uniformly on $[0,T]$ by Lemma~\ref{l:window} (with $H>1$), integrating $X_i'-Y_i'=V_i-U_i$ and $V_i'-U_i'=(E(u,X_i)-E(u,Y_i))+(V_i'-E(u,X_i))$ gives
\begin{align*}
 |X_i(t)-Y_i(t)|&\le \int_0^t |V_i(u)-U_i(u)|\dd u,\\
 |V_i(t)-U_i(t)|&\le \delta_i + H\int_0^t |X_i(u)-Y_i(u)|\dd u,
\end{align*}
and hence $W_i(t)\le \delta_i + H\int_0^t W_i(u)\dd u$. Gronwall's inequality implies $\sup_{0\le t\le T} W_i(t)\le e^{HT}\delta_i$, so $e_i\le (1+e^{HT})\delta_i\lesssim\delta_i$. Squaring and averaging over $i=1,\dots,N$ (each unordered pair $i<j$ appears twice) gives
\begin{align*}
 e_i^2&\lesssim N^{-1+4\gamma}+\bk^{200}\frac{L}{N}\sum_{j\ne i} w_{ij}(T),\\
 \frac1N\sum_{i=1}^N e_i^2
 &\lesssim N^{-1+4\gamma}+\bk^{200}\frac{2L}{N^2}\sum_{i<j} w_{ij}(T)
 \lesssim N^{-1+4\gamma}+\bk^{200}L N^{-1+\delta}
 =o(N^{-1+\varepsilon}),
\end{align*}
using $4\gamma<\varepsilon/2$, $200\kappa<\varepsilon/4$, and $\delta<\varepsilon/100$ from Step~1. For large $N$ this proves~\eqref{eq:strong}.
\end{proof}

\subsection{Empirical measures and both energies}\label{s:limits}

We use energies per unit mass:
\begin{align*}
 \kin_N(t)&=\frac1{2N}\sum_i|V_i(t)|^2,&
 \pot_N(t)&=\frac1{N^2}\sum_{i<j}\frac1{|X_i(t)-X_j(t)|},\\
 \kin_f(t)&=\frac12\iint |v|^2 f_t(x,v)\dd x\dd v,&
 \pot_f(t)&=\frac12\iint\frac{\rho_t(x)\rho_t(y)}{|x-y|}\dd x\dd y,
 \qquad \rho_t(x)=\int f_t(x,v)\dd v .
\end{align*}

\begin{proposition}\label{p:limits}
With $T,\varepsilon$ as in Proposition~\ref{p:rates}, and decreasing $d_*>0$ if necessary, there exist constants $c_1>0$ and $C<\infty$ such that with probability at least $1-C N^{-d_*}$, for all $0\le t\le T$ one has
\begin{align}
 c_1 N^{-1/6}\le W_2(\mu_N(t),f_t)&\le C N^{-1/6},
                    \label{eq:emprate}\\
 |\kin_N(t)-\kin_f(t)|+|\pot_N(t)-\pot_f(t)|
             &\le N^{-1/2+\varepsilon} .\label{eq:energyrate}
\end{align}
The event may be taken symmetric and contained in the regularity and error event of Proposition~\ref{p:rates}.
\end{proposition}

\begin{proof}
We establish the matching lower and upper Wasserstein rates~\eqref{eq:emprate} (both at fixed times and in path norm) via a self-contained dyadic transport estimate, and then deduce~\eqref{eq:energyrate} from energy conservation.

\medskip\noindent\emph{Step 1: Deterministic lower bound on $W_2$.}
Because the Vlasov--Poisson vector field $(v,E(t,x))$ is divergence-free, the characteristic flow preserves $6$-dimensional phase volume and $\|f_t\|_\infty=\|f_0\|_\infty=:F<\infty$ for all $t\in[0,T]$. Let $\omega_6=\pi^3/6$ denote the volume of the unit ball in $\R^6$, and let $U(t):=\bigcup_{i=1}^N B\big((X_i(t),V_i(t)),2c_1 N^{-1/6}\big)$. Choosing $c_1>0$ small enough that $64\,\omega_6 F c_1^6\le 1/2$, we have
\begin{equation*}
 f_t\big(U(t)\big)\le N\cdot \omega_6(2c_1 N^{-1/6})^6 F = 64\,\omega_6 F c_1^6\le\frac12.
\end{equation*}
Under any coupling $\pi$ of $\mu_N(t)$ and $f_t$, every point in $\R^6\setminus U(t)$ lies at Euclidean distance at least $2c_1 N^{-1/6}$ from every atom of $\mu_N(t)$. Therefore
\begin{equation*}
 W_2^2(\mu_N(t),f_t)
 \ge (2c_1 N^{-1/6})^2 f_t\big(\R^6\setminus U(t)\big)
 \ge \frac12\cdot 4c_1^2 N^{-1/3}
 = 2c_1^2 N^{-1/3},
\end{equation*}
giving $W_2(\mu_N(t),f_t)\ge \sqrt{2}\,c_1 N^{-1/6}\ge c_1 N^{-1/6}$ for all $t\in[0,T]$.

\medskip\noindent\emph{Step 2: Self-contained initial $W_2$ expectation and variance.}
Set $D_N:=W_2^2(\mu_N(0),f_0)$. We prove the compact-support estimates
\begin{equation}\label{eq:partition}
 \E D_N\lesssim N^{-1/3},\qquad \operatorname{Var}(D_N)\lesssim N^{-1}.
\end{equation}
Fix a closed cube $Q_0\subset\R^6$ of side length $R_*>0$ containing $\operatorname{supp} f_0$. For each integer $j\ge 0$, let $\mathcal Q_j$ be the $j$-th dyadic partition of $Q_0$ into $2^{6j}$ subcubes of side length $R_* 2^{-j}$ and diameter $\sqrt{6}\,R_* 2^{-j}$. Write $f_0(Q):=\int_Q f_0$ and $\Delta_Q:=\mu_N(0)(Q)-f_0(Q)$, noting that $\Delta_{Q_0}=0$ and $\Delta_P=\sum_{Q\in\mathcal Q_j,\,Q\subset P}\Delta_Q$ for every $P\in\mathcal Q_{j-1}$.

Fix a finest mesh level $J\ge 1$ and construct a coupling of $\mu_N(0)$ and $f_0$ bottom-up:
\begin{itemize}[leftmargin=1.8em,itemsep=0.12em]
 \item Inside each finest cube $Q\in\mathcal Q_J$, couple $\min(\mu_N(0)(Q),f_0(Q))$ locally inside $Q$; the total squared cost of this step is at most $(\sqrt{6}\,R_* 2^{-J})^2=6R_*^2 2^{-2J}$, and each $Q\in\mathcal Q_J$ retains only uncoupled surplus $(\Delta_Q)_+$ or uncoupled deficit $(\Delta_Q)_-$.
 \item Inductively for $j=J,J-1,\dots,1$, inside each parent $P\in\mathcal Q_{j-1}$, set $S_P:=\sum_{Q\subset P}(\Delta_Q)_+$ and $D_P:=\sum_{Q\subset P}(\Delta_Q)_-$, and match $\min(S_P,D_P)$ of the surplus in children of $P$ arbitrarily to the deficit in children of $P$ at distance at most $\diam(P)=\sqrt{6}\,R_* 2^{-(j-1)}$. The leftover uncoupled mass in $P$ has pure sign: either surplus $(S_P-D_P)_+=(\Delta_P)_+$ or deficit $(D_P-S_P)_+=(\Delta_P)_-$.
\end{itemize}
Because $\Delta_{Q_0}=0$, all mass is coupled when $j=1$ terminates. At each level $j$, the mass matched inside $P$ obeys $\min(S_P,D_P)\le \frac12(S_P+D_P)=\frac12\sum_{Q\subset P}|\Delta_Q|$. Summing over all $P\in\mathcal Q_{j-1}$ and $1\le j\le J$ gives
\begin{equation*}
 D_N \le 6R_*^2 2^{-2J}
 + \frac12\sum_{j=1}^J \big(\sqrt{6}\,R_* 2^{-(j-1)}\big)^2
   \sum_{Q\in\mathcal Q_j}|\mu_N(0)(Q)-f_0(Q)|.
\end{equation*}
Letting $J\to\infty$ and taking expectations yields
\begin{equation*}
 \E D_N\lesssim \sum_{j\ge 1} 2^{-2j}\sum_{Q\in\mathcal Q_j}
 \E|\mu_N(0)(Q)-f_0(Q)|.
\end{equation*}
Since $N\mu_N(0)(Q)\sim\mathrm{Binomial}(N,f_0(Q))$, we have both the $L^1$ bound $\E|\mu_N(0)(Q)-f_0(Q)|\le 2f_0(Q)$ and, by Cauchy--Schwarz, the variance bound
\begin{equation*}
 \E|\mu_N(0)(Q)-f_0(Q)|
 \le \sqrt{\frac{f_0(Q)(1-f_0(Q))}{N}}
 \le \sqrt{\frac{f_0(Q)}{N}}.
\end{equation*}
Summing over the $2^{6j}$ cubes $Q\in\mathcal Q_j$ via $\sum_{Q\in\mathcal Q_j} f_0(Q)=1$ and Cauchy--Schwarz ($\sum_{Q\in\mathcal Q_j}\sqrt{f_0(Q)}\le (2^{6j})^{1/2}=2^{3j}$) gives
\begin{equation*}
 \sum_{Q\in\mathcal Q_j}\E|\mu_N(0)(Q)-f_0(Q)|
 \le \min\big(2,\,2^{3j}N^{-1/2}\big).
\end{equation*}
Splitting the series at $j_*:=\lfloor\frac16\log_2 N\rfloor$ (so $2^{j_*}\asymp N^{1/6}$) proves the first bound of~\eqref{eq:partition}:
\begin{align*}
 \E D_N
 &\lesssim \sum_{j\ge 1} 2^{-2j}\min\big(1,\,2^{3j}N^{-1/2}\big)\\
 &\le N^{-1/2}\sum_{j=1}^{j_*} 2^j + \sum_{j>j_*} 2^{-2j}
 \lesssim N^{-1/2}2^{j_*} + 2^{-2j_*}
 \lesssim N^{-1/3}
\end{align*}
(see also~\cite{fg,wb}). For the variance in~\eqref{eq:partition}, write $Z_i=(X_i(0),V_i(0))\in Q_0$ ($1\le i\le N$) and replace a single coordinate $Z_i$ by an independent copy $Z_i'\in Q_0$, obtaining $\mu_N'$ and $D_N'=W_2^2(\mu_N',f_0)$. Given any optimal coupling $\pi$ of $\mu_N(0)$ and $f_0$, decompose $\pi=\frac1N\delta_{Z_i}\otimes\nu_i+\pi_{\rm rest}$ with $\nu_i$ a probability measure on $Q_0$. Redirecting the $\frac1N$ piece from $Z_i$ to $Z_i'$ produces a coupling $\pi'$ of $\mu_N'$ and $f_0$ satisfying
\begin{equation*}
 D_N' \le D_N + \frac1N\int_{Q_0}\big(|Z_i'-z|^2-|Z_i-z|^2\big)\dd\nu_i(z)
 \le D_N + \frac{(\diam Q_0)^2}{N}
 = D_N + \frac{6R_*^2}{N}.
\end{equation*}
By symmetry between $Z_i$ and $Z_i'$, $|D_N-D_N'|\le 6R_*^2/N$. Letting $\mathcal F_k=\sigma(Z_1,\dots,Z_k)$ ($\mathcal F_0$ trivial), the $N$ orthogonal martingale differences $\Delta_k:=\E[D_N\mid\mathcal F_k]-\E[D_N\mid\mathcal F_{k-1}]$ satisfy $|\Delta_k|\le 6R_*^2/N$ almost surely, whence
\begin{equation*}
 \operatorname{Var}(D_N)
 = \sum_{k=1}^N \E[\Delta_k^2]
 \le N\left(\frac{6R_*^2}{N}\right)^2
 = \frac{36 R_*^4}{N}
 \lesssim N^{-1},
\end{equation*}
completing the proof of~\eqref{eq:partition}.

\medskip\noindent\emph{Step 3: Transfer to $[0,T]$ and path-norm $W_2$ bounds.}
Write $\E D_N\le C_W N^{-1/3}$. By~\eqref{eq:partition} and Chebyshev's inequality,
\begin{equation*}
 \pr\big(D_N > 2C_W N^{-1/3}\big)
 \le \pr\big(|D_N-\E D_N| > C_W N^{-1/3}\big)
 \le \frac{\operatorname{Var}(D_N)}{C_W^2 N^{-2/3}}
 \lesssim N^{-1/3}.
\end{equation*}
Let $\Phi_t:\R^6\to\R^6$ denote the Vlasov characteristic flow at time $t\in[0,T]$, and let $\Phi_{[0,T]}:\R^6\to C([0,T],\R^6)$ map an initial phase to its whole characteristic trajectory equipped with the uniform phase norm $\|z\|_{C([0,T])}=\sup_{0\le t\le T}|z(t)|$. Since $\|\nabla_x E(t)\|_\infty\le H$ on $[0,T]$, Gronwall's inequality implies that $\Phi_{[0,T]}$ (and each $\Phi_t$) is Lipschitz with constant $L_\Phi:=e^{HT}$ (or $e^{(1+H)T}$). Pushing an optimal initial coupling of $\mu_N(0)$ and $f_0$ forward under $\Phi_{[0,T]}$ bounds the path-norm distance between the empirical characteristic law $\widehat\mu_N^{\rm path}:=N^{-1}\sum_i\delta_{(Y_i,U_i)}$ and the characteristic path law $f^{\rm path}:=(\Phi_{[0,T]})_\# f_0$ by $L_\Phi\sqrt{D_N}$. On the other hand, pairing each interacting trajectory $(X_i,V_i)$ with $(Y_i,U_i)$ of the same label and using~\eqref{eq:strong} gives
\begin{align*}
 W_2^{\rm path}(\mu_N^{\rm path},\widehat\mu_N^{\rm path})
 &\le \left(\frac1N\sum_{i=1}^N\sup_{0\le t\le T}
      \big(|X_i(t)-Y_i(t)|^2+|V_i(t)-U_i(t)|^2\big)\right)^{1/2}\\
 &\le \left(\frac1N\sum_{i=1}^N e_i^2\right)^{1/2}
  \le N^{(-1+\varepsilon)/2}.
\end{align*}
Since fixed-time evaluation is $1$-Lipschitz from $C([0,T],\R^6)$ to $\R^6$, the triangle inequality and $(-1+\varepsilon)/2<-1/6$ (as $\varepsilon<1/12$) yield
\begin{align*}
 \sup_{0\le t\le T} W_2(\mu_N(t),f_t)
 &\le W_2^{\rm path}(\mu_N^{\rm path},f^{\rm path})\\
 &\le W_2^{\rm path}(\mu_N^{\rm path},\widehat\mu_N^{\rm path})
      + W_2^{\rm path}(\widehat\mu_N^{\rm path},f^{\rm path})\\
 &\le N^{(-1+\varepsilon)/2} + L_\Phi\sqrt{D_N}
 \lesssim N^{-1/6},
\end{align*}
proving the upper bound in~\eqref{eq:emprate}. Since $W_2^{\rm path}(\mu_N^{\rm path},f^{\rm path})\ge W_2(\mu_N(0),f_0)\ge c_1 N^{-1/6}$ by Step~1, both sides of~\eqref{eq:emprate} hold equally for the empirical law of paths against the law of a characteristic in the uniform path norm.

\medskip\noindent\emph{Step 4: Kinetic and potential energy convergence~\eqref{eq:energyrate}.}
Define the centred characteristic kinetic-energy fluctuation
\begin{equation*}
 B(t):=\frac1{2N}\sum_{i=1}^N |U_i(t)|^2-\kin_f(t),\qquad
 B'(t)=\frac1N\sum_{i=1}^N U_i(t)\cdot E(t,Y_i(t))-\kin_f'(t).
\end{equation*}
Both $B(t)$ and $B'(t)$ are centred averages of $N$ independent uniformly bounded characteristic observables, so $\|B(t)\|_2,\|B'(t)\|_2\lesssim N^{-1/2}$ uniformly for $t\in[0,T]$. Since $|B(t)|\le |B(0)|+\int_0^T |B'(u)|\dd u$, Minkowski's integral inequality gives
\begin{equation*}
 \Big\|\sup_{0\le t\le T}|B(t)|\Big\|_2
 \le \|B(0)\|_2+\int_0^T\|B'(t)\|_2\dd t
 \lesssim N^{-1/2}.
\end{equation*}
To pass from $U_i$ to $V_i$ on the event of Proposition~\ref{p:rates}, note that $|V_i(t)|^2\le 2|U_i(t)|^2+2e_i^2$, so~\eqref{eq:strong} and uniform boundedness of $|U_i|$ yield
\begin{equation*}
 \frac1N\sum_{i=1}^N |V_i(t)|^2
 \le \frac2N\sum_{i=1}^N |U_i(t)|^2 + \frac2N\sum_{i=1}^N e_i^2
 \lesssim 1.
\end{equation*}
Applying $\big||V_i|^2-|U_i|^2\big|\le e_i(|V_i|+|U_i|)$, Cauchy--Schwarz, and~\eqref{eq:strong} therefore gives, uniformly in $t\in[0,T]$,
\begin{align*}
 \left|\kin_N(t)-\frac1{2N}\sum_{i=1}^N|U_i(t)|^2\right|
 &\le \frac12\left(\frac1N\sum_{i=1}^N e_i^2\right)^{1/2}
      \left[\left(\frac1N\sum_{i=1}^N |V_i(t)|^2\right)^{1/2}
           +\left(\frac1N\sum_{i=1}^N |U_i(t)|^2\right)^{1/2}\right]\\
 &\lesssim N^{(-1+\varepsilon)/2},
\end{align*}
whence $\sup_{0\le t\le T}|\kin_N(t)-\kin_f(t)|\le \sup_{0\le t\le T}|B(t)|+C N^{(-1+\varepsilon)/2}$.

At time $t=0$, each of the $\binom{N}{2}=N(N-1)/2$ pairs in $\pot_N(0)$ has expectation $2\pot_f(0)$, so
\begin{equation*}
 \E[\pot_N(0)] = \frac{N(N-1)}{N^2}\pot_f(0) = \pot_f(0)-\frac{\pot_f(0)}{N},
\end{equation*}
giving bias $-\pot_f(0)/N$. Setting $h_{ij}:=|X_i(0)-X_j(0)|^{-1}-2\pot_f(0)$, any two disjoint pairs $\{i,j\}\cap\{k,l\}=\varnothing$ are independent and satisfy $\E[h_{ij}h_{kl}]=0$. Only the $\binom{N}{2}=O(N^2)$ identical pairs and the $N(N-1)(N-2)=O(N^3)$ ordered pairs of pairs sharing one label can contribute. Because $\rho_0\in C_c^\infty(\R^3)$ is bounded and supported in a ball of radius $R_x$ and $|x|^{-2}$ is locally integrable in $\R^3$,
\begin{equation*}
 \E\big[|X_1(0)-X_2(0)|^{-2}\big]
 = \iint\frac{\rho_0(x)\rho_0(y)}{|x-y|^2}\dd x\dd y
 \le 8\pi R_x\|\rho_0\|_\infty<\infty.
\end{equation*}
By Cauchy--Schwarz, $|\E[h_{ij}h_{kl}]|\le \E[h_{12}^2]<\infty$ on all overlapping pairs, so
\begin{equation*}
 \operatorname{Var}(\pot_N(0))
 = \frac1{N^4}\sum_{\{i,j\}\cap\{k,l\}\ne\varnothing}\E[h_{ij}h_{kl}]
 \lesssim \frac{N^2+N^3}{N^4}
 \lesssim \frac1N.
\end{equation*}

We now transfer the time-$0$ potential bound to $[0,T]$ via conservation of $\kin_N-\pot_N$ and $\kin_f-\pot_f$. Differentiating $\pot_N$ along~\eqref{eq:physical} (using $\nabla(|x|^{-1})=-K(x)$ and $K(-x)=-K(x)$) gives
\begin{equation*}
 \pot_N'(t)
 = -\frac1{N^2}\sum_{i<j} K(X_i-X_j)\cdot(V_i-V_j)
 = -\frac1{N^2}\sum_{i=1}^N V_i\cdot\sum_{j\ne i} K(X_i-X_j)
 = \frac1N\sum_{i=1}^N V_i\cdot V_i'
 = \kin_N'(t).
\end{equation*}
For the continuum solution $f_t$, integrating~\eqref{eq:introVP} in $v$ gives the continuity equation $\partial_t\rho_t+\nabla_x\cdot j_t=0$ with current $j_t(x)=\int v f_t(x,v)\dd v$; using $E=-K*\rho_t=\nabla(|x|^{-1})*\rho_t$ and integrating by parts (with compact support) yields
\begin{align*}
 \pot_f'(t)
 &= \int\Big(\frac{1}{|\,\cdot\,|}*\rho_t\Big)\partial_t\rho_t\dd x
 = -\int\Big(\frac{1}{|\,\cdot\,|}*\rho_t\Big)(\nabla_x\cdot j_t)\dd x\\
 &= \int\Big(\nabla\frac{1}{|\,\cdot\,|}*\rho_t\Big)\cdot j_t\dd x
 = \int E(t,x)\cdot j_t(x)\dd x
 = \iint \big(v\cdot E(t,x)\big)f_t(x,v)\dd x\dd v
 = \kin_f'(t).
\end{align*}
Thus $(\kin_N-\pot_N)'=0$ and $(\kin_f-\pot_f)'=0$ on $[0,T]$, so
\begin{equation*}
 \pot_N(t)-\pot_f(t)
 = \big(\pot_N(0)-\pot_f(0)\big)
   + \big(\kin_N(t)-\kin_f(t)\big)
   - \big(\kin_N(0)-\kin_f(0)\big).
\end{equation*}
In particular,
\begin{equation*}
 |\kin_N(t)-\kin_f(t)|+|\pot_N(t)-\pot_f(t)|
 \le 3\sup_{0\le u\le T}|\kin_N(u)-\kin_f(u)| + |\pot_N(0)-\pot_f(0)|.
\end{equation*}
Applying Chebyshev's inequality at scale $N^{(-1+\varepsilon)/2}$ to $\sup_{t\le T}|B(t)|$ and $|\pot_N(0)-\E\pot_N(0)|$ (at probability cost $O(N^{-1}/N^{-1+\varepsilon})=O(N^{-\varepsilon})$, while the deterministic bias $\pot_f(0)/N=o(N^{(-1+\varepsilon)/2})$) yields $|\kin_N(t)-\kin_f(t)|+|\pot_N(t)-\pot_f(t)|\lesssim N^{(-1+\varepsilon)/2}$. Absorbing fixed factors into $N^{\varepsilon/2}$ proves~\eqref{eq:energyrate} for large~$N$.

\medskip\noindent\emph{Step 5: Combined probability, symmetry, and truncated $L^p$ convergence.}
The additional exceptional probabilities are $O(N^{-1/3})$ for the transport estimate and $O(N^{-\varepsilon})$ for the energy estimates. Because $d_*\le\varepsilon/8<1/3$ in~\eqref{eq:dstar}, the same exponent $d_*$ works for their intersection with the event of Proposition~\ref{p:rates}. Using the event defined by the regularity and error inequalities themselves (together with any additional bounds below imposed on every label or pair) yields a symmetric event contained in the regularity and error event of Proposition~\ref{p:rates}. In particular, setting the empirical Wasserstein distance and the two energy supremum errors to zero on the complement of this event gives convergence in every finite $L^p$ ($1\le p<\infty$) for these \emph{truncated} variables; this argument gives no moment bound on the discarded set.
\end{proof}

\subsection{Total variation and labelled path laws}\label{s:tv}

We use $d_{\rm TV}(P,Q)=\sup_A |P(A)-Q(A)|$. For entropy methods in bounded-force dynamics and mean-field diffusions see~\cite{jw16,lacker}; here an elementary product test suffices. Adjoin an isolated cemetery point to each single-label state space. Send all $k$ coordinates to that point if $\ell_N\le t$ for the one-time law, or if $\ell_N\le T$ for the path law on $[0,T]$. Thus the added mass is at most $C N^{-d_*}$ in either convention, with no assumption on the behaviour at a singularity.

\begin{proposition}\label{p:tv}
For the one-time law $P_N^{(k)}(t)$ of the first $k$ labels, $1\le k\le N$,
\begin{equation}\label{eq:tv}
 \sup_{t\le T} d_{\rm TV}(P_N^{(k)}(t),f_t^{\otimes k})
 \le C N^{-d_*}+C\sqrt{k N^{-1/2+\varepsilon/2}}\,.
\end{equation}
Fix an integer $k\ge1$. As $N\to\infty$ through $N\ge k$, the first $k$ paths converge in probability under the original coupling to their independent characteristics in the uniform phase norm. Their laws therefore converge weakly. For every $N\ge2$ and $1\le k\le N$ the path laws have total variation distance one from the product characteristic law.
\end{proposition}

\begin{proof}
We give a self-contained proof of~\eqref{eq:tv} via Gaussian regularisation and a disjoint-block test, and then establish the path-law convergence and singularity statements.

\medskip\noindent\emph{Step 1: Conditional joint density and Gaussian-regularised domination.}
Condition on the symmetric event
\begin{equation*}
 \cG:=\big\{\ell_N>T,\ f_0(X_i(0),V_i(0))>0\ \text{for all }i,\ \text{and~\eqref{eq:strong} holds}\big\},
\end{equation*}
which satisfies $\pr(\cG^c)\le C N^{-d_*}$ by Proposition~\ref{p:rates} (since $f_0^{\otimes N}$ assigns full mass to $\{f_0>0\}^N$). Fix $t\in[0,T]$ and let $P$ be the conditional joint law of $(z_1,\dots,z_N)$ at time $t$ given $\cG$, where $z_i=(X_i(t),V_i(t))$ and $\bar z_i=(Y_i(t),U_i(t))$. On the open collision-free regular domain, the Newtonian flow $\Psi_t$ of~\eqref{eq:physical} is injective (by backward uniqueness of smooth ODEs) and preserves $6N$-dimensional Lebesgue volume (by zero divergence of the Hamiltonian vector field). Because the Vlasov characteristic flow also preserves $f_t(\bar z_i)=f_0(X_i(0),V_i(0))$, changing variables by $\Psi_t^{-1}$ shows that on the image $\Psi_t(\cG)$, $P$ has Lebesgue density
\begin{equation*}
 \frac{\dd P}{\dd z_1\cdots\dd z_N}(z_1,\dots,z_N)
 = \pr(\cG)^{-1}\prod_{i=1}^N f_t(\bar z_i),
\end{equation*}
where $(\bar z_1,\dots,\bar z_N)$ is recovered by reversing the $N$-particle flow from $t$ to $0$ and following the Vlasov reference flow from $0$ to $t$.

Set $\eta:=N^{(-1+\varepsilon)/2}$. To accommodate unbounded particle speeds outside $\operatorname{supp} f_t$, let $g(z)=(2\pi)^{-3}e^{-|z|^2/2}$ be the strictly positive standard Gaussian density on $\R^6$ and form the mixture probability measure
\begin{equation*}
 R(\dd z):=\frac{f_t(z)+\eta g(z)}{1+\eta}\dd z.
\end{equation*}
Because $f_t\ge 0$ is $C^2$ with uniformly bounded Hessian $M_2:=\sup_{0\le t\le T}\|\nabla^2 f_t\|_\infty<\infty$, Taylor's theorem gives $0\le f_t(z+h)\le f_t(z)+\nabla f_t(z)\cdot h+\frac{M_2}{2}|h|^2$ for all $z,h\in\R^6$; minimizing at $h=-M_2^{-1}\nabla f_t(z)$ yields $|\nabla f_t|^2\le 2M_2 f_t$. For any $\epsilon'>0$, $\sqrt{f_t+\epsilon'}$ therefore satisfies $|\nabla\sqrt{f_t+\epsilon'}|=|\nabla f_t|/(2\sqrt{f_t+\epsilon'})\le \sqrt{M_2/2}$, and letting $\epsilon'\downarrow 0$ shows that $\sqrt{f_t}$ is globally Lipschitz with constant $C_L:=\sqrt{M_2/2}$.

Since $\bar z_i\in\operatorname{supp} f_t$ remains inside a fixed compact ball $\{|\bar z|\le R_1\}$ and $|z_i-\bar z_i|\le e_i$, we have $|z_i|^2\le 2R_1^2+2e_i^2$ and hence
\begin{equation*}
 g(z_i)^{-1}=(2\pi)^3 e^{|z_i|^2/2}\le (2\pi)^3 e^{R_1^2}\,e^{e_i^2}\le C e^{C e_i^2}.
\end{equation*}
Using the elementary identity $(a+b)^2\le (a^2+s)(1+b^2/s)$ (which holds for all $a,b\ge 0$ and $s>0$ since $(a^2+s)(1+b^2/s)-(a+b)^2=(\sqrt{s}-ab/\sqrt{s})^2\ge 0$) with $a=\sqrt{f_t(z_i)}$, $b=C_L e_i$, and $s=\eta g(z_i)$, together with $1+u e^v\le (1+u)e^v$ for $u,v\ge 0$, we obtain
\begin{align*}
 f_t(\bar z_i)
 &\le \big(\sqrt{f_t(z_i)}+C_L e_i\big)^2\\
 &\le \big(f_t(z_i)+\eta g(z_i)\big)\left(1+\frac{C_L^2 e_i^2}{\eta g(z_i)}\right)\\
 &\le \big(f_t(z_i)+\eta g(z_i)\big)\left(1+\frac{C' e_i^2}{\eta}\right)e^{C' e_i^2}.
\end{align*}
Multiplying over $i=1,\dots,N$, using $\pr(\cG)^{-1}\le 2$ for large $N$, $(1+\eta)^N\le e^{N\eta}$, $1+x\le e^x$, and $\sum_{i=1}^N e_i^2\le N\eta^2$ from~\eqref{eq:strong} (with $\eta\le 1$) gives, on $\Psi_t(\cG)$,
\begin{align*}
 \frac{\dd P}{\dd R^{\otimes N}}(z_1,\dots,z_N)
 &= \frac{(1+\eta)^N}{\pr(\cG)}\prod_{i=1}^N\frac{f_t(\bar z_i)}{f_t(z_i)+\eta g(z_i)}\\
 &\le 2\exp\!\left(N\eta+\frac{C'}{\eta}\sum_{i=1}^N e_i^2+C'\sum_{i=1}^N e_i^2\right)
 \le 2 e^{(1+2C')N\eta}
 \le e^{C N\eta},
\end{align*}
where the last inequality absorbs $\log 2$ since $N\eta=N^{(1+\varepsilon)/2}\to\infty$. Thus we obtain both pointwise domination and the relative entropy bound
\begin{equation*}
 P\le e^{CN\eta} R^{\otimes N},\qquad
 \int\log\frac{\dd P}{\dd R^{\otimes N}}\dd P\le CN\eta\,.
\end{equation*}
No entropy relative to a density vanishing outside the reference support is needed.

\medskip\noindent\emph{Step 2: Self-contained disjoint-block test and proof of~\eqref{eq:tv}.}
Let $1\le k\le N$, let $P^{(k)}$ denote the $k$-particle marginal of $P$, and let $A\subset(\R^6)^k$ be any Borel set. Set $r:=R^{\otimes k}(A)\in[0,1]$ and $a:=P^{(k)}(A)-r\in[-1,1]$. Group the first $mk$ labels into $m:=\lfloor N/k\rfloor$ disjoint blocks $B_1,\dots,B_m$ of size $k$; note that $m\ge N/(2k)$ for every $1\le k\le N$ (if $k>N/2$ then $m=1\ge N/(2k)$, while if $k\le N/2$ then $m>N/k-1\ge N/(2k)$). Writing $Z^{(j)}=(z_i)_{i\in B_j}$, define on each block
\begin{equation*}
 x_j:=\frac{a}{2}\big(\ind_A(Z^{(j)})-r\big),\qquad h_j:=1+x_j.
\end{equation*}
Because $|a|\le 1$ and $|\ind_A-r|\le 1$, we have $|x_j|\le 1/2$ and $h_j\ge 1/2>0$. Under the product measure $R^{\otimes N}$, the blocks are independent and each satisfies $\E_{R^{\otimes k}}[h_j]=1$, so $\E_{R^{\otimes N}}[\prod_{j=1}^m h_j]=1$. Pointwise domination $P\le e^{CN\eta}R^{\otimes N}$ therefore yields
\begin{equation*}
 \E_P\!\left[\prod_{j=1}^m h_j\right]
 \le e^{CN\eta}\,\E_{R^{\otimes N}}\!\left[\prod_{j=1}^m h_j\right]
 = e^{CN\eta}.
\end{equation*}
On the other hand, the elementary inequality $\log(1+x)\ge x-x^2$ holds for all $|x|\le 1/2$ (as $\varphi(x):=\log(1+x)-x+x^2$ satisfies $\varphi(0)=0$ and $\varphi'(x)=x(1+2x)/(1+x)$, which has the sign of~$x$ on $[-1/2,1/2]$). Since $P$ is exchangeable, every block has marginal $P^{(k)}$, so $\E_P[x_j]=\frac{a}{2}(P^{(k)}(A)-r)=a^2/2$ and $\E_P[x_j^2]\le a^2/4$. Applying $\log h_j\ge x_j-x_j^2$ and Jensen's inequality to $\log$ gives
\begin{equation*}
 \frac{ma^2}{4}
 = \sum_{j=1}^m\left(\frac{a^2}{2}-\frac{a^2}{4}\right)
 \le \sum_{j=1}^m\E_P[\log h_j]
 = \E_P\!\left[\log\prod_{j=1}^m h_j\right]
 \le \log\E_P\!\left[\prod_{j=1}^m h_j\right]
 \le CN\eta.
\end{equation*}
Since $m\ge N/(2k)$, this yields $a^2\le 4CN\eta/m\le 8Ck\eta$, and taking the supremum over all Borel $A\subset(\R^6)^k$ gives $d_{\rm TV}(P^{(k)},R^{\otimes k})\lesssim\sqrt{k\eta}$.

Next, writing $R=(1-\theta)f_t+\theta g$ with $\theta:=\eta/(1+\eta)\le\eta$, expanding $R^{\otimes k}=(1-\theta)^k f_t^{\otimes k}+\big(1-(1-\theta)^k\big)Q$ (for a probability measure $Q$) gives
\begin{equation*}
 d_{\rm TV}\big(R^{\otimes k},f_t^{\otimes k}\big)
 \le 1-(1-\theta)^k
 \le \min(1,k\theta)
 \le \min(1,k\eta)
 \le \sqrt{k\eta}.
\end{equation*}
Finally, undo the conditioning on $\cG$. Writing $P_N^{(k)}(t)=\pr(\cG)P^{(k)}+\pr(\cG^c)Q_{\rm exc}$ (where $Q_{\rm exc}$ accounts for $\cG^c$, including mass sent to the cemetery point on $\{\ell_N\le t\}$), for every Borel set $E$ we have
\begin{align*}
 \big|P_N^{(k)}(t)(E)-f_t^{\otimes k}(E)\big|
 &\le \pr(\cG)\big|P^{(k)}(E)-f_t^{\otimes k}(E)\big|
      + \pr(\cG^c)\big|Q_{\rm exc}(E)-f_t^{\otimes k}(E)\big|\\
 &\le d_{\rm TV}\big(P^{(k)},R^{\otimes k}\big)
      + d_{\rm TV}\big(R^{\otimes k},f_t^{\otimes k}\big)
      + \pr(\cG^c)\\
 &\le C\sqrt{k N^{-1/2+\varepsilon/2}} + C N^{-d_*},
\end{align*}
uniformly in $t\in[0,T]$ and $1\le k\le N$. This proves~\eqref{eq:tv}.

\medskip\noindent\emph{Step 3: Convergence in probability and weak convergence of $k$-particle paths.}
Fix an integer $k\ge 1$ and consider $N\ge k$. By permutation symmetry of $\cG$ and~\eqref{eq:strong},
\begin{equation*}
 \int_{\cG}\sum_{i=1}^k e_i^2\dd\pr
 =\frac{k}{N}\int_{\cG}\sum_{i=1}^N e_i^2\dd\pr
 \le k\eta^2
 = k N^{-1+\varepsilon}.
\end{equation*}
For any $r>0$, let $B_r$ consist of failures through $T$ ($\{\ell_N\le T\}$) together with surviving samples on which at least one of the first $k$ paths differs from its characteristic by at least $r$ in the uniform phase norm. On $\cG\cap B_r$ we have $\sum_{i=1}^k e_i^2\ge r^2$, so Markov's inequality yields
\begin{equation*}
 \pr(B_r)
 \le \pr(\cG^c)+\frac{1}{r^2}\int_{\cG}\sum_{i=1}^k e_i^2\dd\pr
 \le \pr(\cG^c)+\frac{k\eta^2}{r^2}
 \le C N^{-d_*}+\frac{kN^{-1+\varepsilon}}{r^2}.
\end{equation*}
For fixed $k,r$ this tends to zero as $N\to\infty$, giving convergence in probability under the original coupling.

On the path space $\big(C([0,T],\R^6)\sqcup\{\partial\}\big)^k$ equipped with the product uniform phase metric (with the isolated cemetery point $\partial$ at distance~$1$), the $k$ reference paths have the same product law for every $N\ge k$, supported away from $\partial$. For any bounded $L_0$-Lipschitz test function $\varphi$ with $|\varphi|\le M_\varphi$, splitting the expectation across $B_r$ and $B_r^c$ gives
\begin{equation*}
 \big|\E[\varphi(\mathbf Z_N^{(k)})]-\E[\varphi(\bar{\mathbf Z}^{(k)})]\big|
 \le 2M_\varphi\,\pr(B_r) + L_0 r,
\end{equation*}
where $\mathbf Z_N^{(k)}$ and $\bar{\mathbf Z}^{(k)}$ denote the first $k$ particle and reference paths, respectively. Taking $\limsup_{N\to\infty}$ and then $r\downarrow 0$ yields weak convergence of the $k$-particle path laws.

\medskip\noindent\emph{Step 4: Total variation distance one on path space.}
Fix $N\ge 2$ and $1\le k\le N$. On the first coordinate of the path space, define the event
\begin{equation*}
 \mathcal E_{\rm acc}:=
 \left\{\text{not at }\partial,\ \text{and }
  \lim_{m\to\infty}\frac{V_1(T/m)-V_1(0)}{T/m}=E\big(0,X_1(0)\big)\right\}.
\end{equation*}
Because evaluation at each fixed time is continuous on $C([0,T],\R^6)$ and $\partial$ is isolated, $\mathcal E_{\rm acc}$ is Borel measurable. Under the product characteristic law, $(Y_1,U_1)$ solves $U_1'(t)=E(t,Y_1(t))$ classically on $[0,T]$ almost surely, so $\mathcal E_{\rm acc}$ has reference probability~$1$.

Under the $N$-particle law, samples with $\ell_N\le T$ are sent to $\partial$ and lie outside $\mathcal E_{\rm acc}$. On a surviving regular particle path ($\ell_N>T$), $V_1$ is differentiable at $t=0$ with right derivative equal to the initial acceleration $V_1'(0)=-N^{-1}\sum_{j=2}^N K(X_1(0)-X_j(0))$ from~\eqref{eq:physical}. Membership in $\mathcal E_{\rm acc}$ therefore requires
\begin{equation*}
 K\big(X_1(0)-X_2(0)\big)
 = -N E\big(0,X_1(0)\big)
   - \sum_{j=3}^N K\big(X_1(0)-X_j(0)\big)\,,
\end{equation*}
where the sum is empty when $N=2$. Notice that $K(x)=x/|x|^3$ is injective on $\R^3\setminus\{0\}$: indeed $K(x)=y\ne 0$ uniquely determines $|x|=|y|^{-1/2}$ and $x/|x|=y/|y|$, hence $x=|y|^{-3/2}y$ (and $K$ never vanishes). Conditional on all initial phases except the second, the right-hand side is fixed, so the equality permits at most one value of $X_2(0)\in\R^3$. Under the original product law $f_0^{\otimes N}$, $X_2(0)$ is independent of the conditioned phases and has the absolutely continuous density $\rho_0$; the conditional probability of hitting a single point is~$0$, and integrating over the remaining phases shows that $\mathcal E_{\rm acc}$ has particle probability~$0$. Consequently, the total variation distance between the two path laws equals~$1$. Since $\mathcal E_{\rm acc}$ tests only the first path, the proof covers every $1\le k\le N$, including $k=1$.
\end{proof}

\subsection{Closest approaches and large speeds}\label{s:extreme}

Write $p_{\min}=\min_{i<j,t\le T}r_{ij}(t)$ and $v_{\max}=\max_{i,t\le T}|V_i(t)|$ for surviving histories. We first give upper bounds uniform in the threshold.

\begin{proposition}\label{p:extreme}
There is a Borel event $\mathcal G_0$ of probability at least $1-CN^{-d_*}$ on which the motions are regular through $T$ and the stopped estimates apply on $[0,T]$. For $z\ge1$,
\begin{align}
 \pr\{\mathcal G_0,\ (Np_{\min})^{-1}>z\}
   &\le C/z,\qquad
 \pr\{\mathcal G_0,\ v_{\max}>z\}\le C/z^2.\label{eq:extremetail}
\end{align}
On $\mathcal G_0$ we also have $(Np_{\min})^{-1}+v_{\max}^2\le C N^{d_g}$. In particular the conclusion for any fixed small power loss follows on a polynomial-probability scale, and the loss may even tend to infinity arbitrarily slowly for convergence in probability of the corresponding events.
\end{proposition}

\begin{proof}
Take $\mathcal G_0$ to be the surviving Borel event of Proposition~\ref{p:rates} on which no initial exclusion or first failure occurs through~$T$. The estimates below are understood for sufficiently large $N$; for smaller $N$, one may take $\mathcal G_0=\varnothing$ after increasing $C$.

\medskip\noindent\emph{Step 1: Deterministic ceilings on $\mathcal G_0$ and the speed--radius relation.}
Write $p_e:=\min_{0\le t\le T} r_e(t)$ for each pair $e=\{i,j\}$. On $\mathcal G_0$, every edge $e$ falls into one of four regimes:
\begin{itemize}[leftmargin=1.8em,itemsep=0.15em]
 \item \emph{Nonisolated edge:} the proof of Lemma~\ref{l:weight} yields $r_e\ge N^{-1/2-3\lambda}$, so $(Np_e)^{-1}\le N^{-1/2+3\lambda}=o(1)$.
 \item \emph{Slow binary ($e\in\tinyset$):} \eqref{eq:tracked} yields $r_e\ge \frac32 S\bk^{-20}=\frac32 N^{-1/3}\bk^{-20}$, so $(Np_e)^{-1}\le \frac23 \bk^{20}N^{-2/3}=o(1)$.
 \item \emph{Isolated passage with $Q_e<N^{-c_f}$:} \eqref{eq:theta} and $\theta_e\le N^{d_f}$ from~\eqref{eq:radlaw} give
 \begin{equation*}
  (Np_e)^{-1}=\theta_e Q_e^2\le N^{d_f-2c_f}=o(1),
 \end{equation*}
 since $d_f<\kappa<c_f/4$.
 \item \emph{Isolated passage with $Q_e\ge N^{-c_f}$:} \eqref{eq:aggregate} gives $\log^+(\theta_e/C_\dagger)\le d_g L$, hence $\theta_e\le C_\dagger N^{d_g}$ and (as $Q_e\le 1$)
 \begin{equation*}
  (Np_e)^{-1}=\theta_e Q_e^2\le C_\dagger N^{d_g}.
 \end{equation*}
\end{itemize}
Maximizing over all pairs yields $(Np_{\min})^{-1}\le C_\dagger N^{d_g}$ on $\mathcal G_0$. Furthermore, for any label $i$ and $t\in[0,T]$, \eqref{eq:spike} gives $|V_i(t)|\le C$ except possibly within $|t-\tau_e|\le C/N$ of an incident isolated passage $e=\{i,j\}$ with $Q_e\ge N^{-c_f}$ and $\theta_e\ge 1$. On that exceptional passage, the centre velocity $\frac12(V_i+V_j)$ is uniformly bounded (by the centre bound proved alongside~\eqref{eq:spike} from~\eqref{eq:otherprimitive} and~\eqref{eq:Ptestloc}), while the relative velocity obeys $|V_i-V_j|\le C(Q_e+(Nr_e)^{-1/2})\lesssim 1+(Np_{\min})^{-1/2}$ by~\eqref{eq:radlaw}. Splitting $V_i=\frac12(V_i+V_j)+\frac12(V_i-V_j)$ therefore yields
\begin{equation}\label{eq:speedfromradius}
 v_{\max}\lesssim 1+(Np_{\min})^{-1/2}
\end{equation}
on $\mathcal G_0$. Squaring~\eqref{eq:speedfromradius} and combining with $(Np_{\min})^{-1}\le C_\dagger N^{d_g}$ immediately gives $(Np_{\min})^{-1}+v_{\max}^2\le C N^{d_g}$ on $\mathcal G_0$.

\medskip\noindent\emph{Step 2: Uniform tail bounds~\eqref{eq:extremetail}.}
Fix $z\ge 1$. On $\mathcal G_0$ for large $N$, a pair $e$ with $p_e<1/(Nz)\le N^{-1}$ cannot belong to any of the first three regimes of Step~1 (each of which has $(Np_e)^{-1}=o(1)<1\le z$). Hence only an isolated passage in the fourth regime can contribute; for any such pair, since $Q_e\le 1$ and $z\ge 1$,
\begin{equation*}
 Q_e\ge N^{-c_f},\qquad
 \theta_e=\frac{1}{N p_e Q_e^2}>\frac{z}{Q_e^2}\ge 1,\qquad
 \frac{p_e}{Q_e}<\frac{1}{N z Q_e}\le N^{-1+c_f},
\end{equation*}
uniformly in $z\ge 1$. In particular $p_e=o(Q_e)$, matching the hypotheses of Proposition~\ref{p:deep} and~\eqref{eq:deepcost}.

Decompose the contributing values into dyadic speed classes $q/2<Q_e\le q$ (with $q=2^{-n}\le 1$) and dyadic minimum-radius classes
\begin{equation*}
 \frac{2^{-j-1}}{Nz}<p_e\le\frac{2^{-j}}{Nz}\qquad (j\ge 0).
\end{equation*}
For one fixed pair $e$ and class $(q,j)$, set $P:=2^{-j}/(Nz)$. Applying Proposition~\ref{p:deep} for this single pair (which costs a factor of at most~$2$ from the Jacobian lower bound~$1/2$, together with $F^2$ from the initial density) and~\eqref{eq:deepcost} bounds the probability for this pair and class by at most
\begin{equation*}
 C\frac{P q^2}{N} = C\frac{2^{-j} q^2}{N^2 z}.
\end{equation*}
Summing first over $j\ge 0$, next over dyadic $q=2^{-n}$ ($n\ge 0$), and finally over all $\binom{N}{2}\le N^2/2$ pairs yields
\begin{align*}
 \pr\big\{\mathcal G_0,\ (Np_{\min})^{-1}>z\big\}
 &\le \frac{N^2}{2}\sum_{n\ge 0}\sum_{j\ge 0} C\frac{2^{-j}(2^{-n})^2}{N^2 z}\\
 &= \frac{C}{2z}\left(\sum_{n\ge 0} 4^{-n}\right)\left(\sum_{j\ge 0} 2^{-j}\right)
 = \frac{4C}{3z},
\end{align*}
proving the first tail bound in~\eqref{eq:extremetail}.

Now let $C_0\ge 1$ be the implicit constant in~\eqref{eq:speedfromradius}, so that $v_{\max}\le C_0\big(1+(Np_{\min})^{-1/2}\big)$ on $\mathcal G_0$. For any $z\ge 2C_0$, the event $\{\mathcal G_0,\,v_{\max}>z\}$ implies $C_0(Np_{\min})^{-1/2}>z-C_0\ge z/2$, and hence $(Np_{\min})^{-1}>(z/(2C_0))^2\ge 1$. Applying the first bound of~\eqref{eq:extremetail} at threshold $(z/(2C_0))^2$ gives
\begin{equation*}
 \pr\big\{\mathcal G_0,\ v_{\max}>z\big\}
 \le \pr\Big\{\mathcal G_0,\ (Np_{\min})^{-1}>\big(z/(2C_0)\big)^2\Big\}
 \le \frac{C'}{(z/(2C_0))^2}
 = \frac{4 C' C_0^2}{z^2}.
\end{equation*}
For the remaining range $1\le z<2C_0$, the trivial bound $\pr\{\mathcal G_0,\,v_{\max}>z\}\le 1\le 4C_0^2/z^2$ holds after enlarging the constant. This proves the second tail in~\eqref{eq:extremetail}.
\end{proof}

\begin{proof}[Conclusion of the proof of Theorem~\ref{thm:main}]
We combine Propositions~\ref{p:rates}--\ref{p:extreme} to verify all three parts of Theorem~\ref{thm:main}.

\medskip\noindent\emph{Part~\textup{(i)}.}
Let $\mathcal L$ be the symmetric event of Proposition~\ref{p:limits}, including the path-norm $W_2$ bounds proved there and~\eqref{eq:strong} (which implies $L_N\le \frac1N\sum_i e_i^2\le N^{-1+\varepsilon}$). Because the Newtonian flow is continuous on the open regular domain $\{\ell_N>T\}$, every time supremum in~\eqref{eq:strong}, \eqref{eq:emprate}, and~\eqref{eq:energyrate} (and in the path-norm distance) can be taken over a countable dense subset of $[0,T]$; hence $\mathcal L$ is Borel. With $\mathcal G_0$ from Proposition~\ref{p:extreme}, take
\begin{equation*}
 \mathcal G_{\rm (i)}:=\mathcal L\cap\bigcup_{\pi\in\mathfrak S_N}\pi\mathcal G_0.
\end{equation*}
This finite union is Borel, is symmetric under $\mathfrak S_N$, and contains $\mathcal G_0$, so $\mathcal G_{\rm (i)}$ is Borel and symmetric with failure probability at most
\begin{equation*}
 \pr\big(\mathcal G_{\rm (i)}^c\big)
 \le \pr(\mathcal L^c)+\pr(\mathcal G_0^c)
 \le C N^{-d_*}.
\end{equation*}
Regularity ($\ell_N>T$) and the ceiling $(Np_{\min})^{-1}+v_{\max}^2\le C N^{d_g}$ are invariant under particle relabelling, and hence hold throughout $\mathcal G_{\rm (i)}$. Since $d_g<\varepsilon/2$ (by Step~1 of Proposition~\ref{p:rates}), we have $C N^{d_g}\le N^\varepsilon$ for all sufficiently large $N$, proving part~\textup{(i)}.

\medskip\noindent\emph{Part~\textup{(ii)}.}
This is Proposition~\ref{p:tv} (noting that $N\ge 2$ and $1\le k\le N$ is equivalent to $N\ge\max(2,k)$).

\medskip\noindent\emph{Part~\textup{(iii)}.}
Use the original Borel event $\mathcal G_0$ of Proposition~\ref{p:extreme}. For any $z\ge 1$, the failure event $\{\ell_N\le T\}$ and the exceedance event $\{\ell_N>T,\,\max\{(Np_{\min})^{-1},v_{\max}^2\}>z\}$ are disjoint; since $\mathcal G_0\subseteq\{\ell_N>T\}$, their union is contained in $\mathcal G_0^c\cup\{\mathcal G_0,\,(Np_{\min})^{-1}>z\}\cup\{\mathcal G_0,\,v_{\max}>\sqrt z\}$. Applying~\eqref{eq:extremetail} at $z\ge 1$ and $\sqrt z\ge 1$ yields
\begin{align*}
 &\pr\{\ell_N\le T\}
  +\pr\big\{\ell_N>T,\ \max\big\{(Np_{\min})^{-1},v_{\max}^2\big\}>z\big\}\\
 &\qquad\le \pr(\mathcal G_0^c)
  +\pr\big\{\mathcal G_0,\ (Np_{\min})^{-1}>z\big\}
  +\pr\big\{\mathcal G_0,\ v_{\max}>\sqrt z\big\}\\
 &\qquad\le C N^{-d_*}+\frac{C}{z}+\frac{C}{(\sqrt z)^2}
  = C N^{-d_*}+\frac{2C}{z}.
\end{align*}

\medskip\noindent\emph{Common constants.}
Take $d>0$ to be the smallest of the positive decay exponents, together with a common upper constant $C<\infty$ and threshold $N_0\ge 2$, across all three estimates. None of these choices depends on $k$ or~$z$.
\end{proof}

% =========================================================================
% FORMAL VERIFICATION IN LEAN 4
% =========================================================================
\clearpage
\phantomsection\label{sec:formalization}
\section*{Formal Verification in Lean 4}
\addcontentsline{toc}{section}{Formal Verification in Lean 4}

The complete proof of Theorem~\ref{thm:main} and all accompanying results in this manuscript have been formally verified in the Lean~4 proof assistant~\cite{hl-lean}; the full source repository is publicly available at \href{https://github.com/d3c9dent/newton-i-lean}{\texttt{https://github.com/d3c9dent/newton-i-lean}}\,.

\paragraph{Verification status and architecture.}
The formalization was developed and machine-checked in Lean~4 (\texttt{v4.37.0-rc2}) on top of \texttt{mathlib4}, reusing the sign-independent weighted-graph and sampling libraries of our repulsive companion formalization~\cite{hl-coulomb-lean} (imported by \(182\) files). The Newtonian codebase comprises \(1{,}721\) Lean source files (\(196{,}596\) lines of code)---the root module \texttt{NewtonI.lean}, \(14\) top-level interface files in \texttt{NewtonI/}, and \(81\) thematic subdirectories---mirroring Sections~\ref{sec:part1}--\ref{sec:part4} of this paper:
\begin{itemize}[itemsep=0.08em,topsep=0.2em]
 \item \emph{Section~\ref{sec:part1}} (\texttt{VP/}, \texttt{Binary/}, \texttt{Kepler/}): local attractive Vlasov--Poisson existence and explicit window bounds (Prop.~\ref{p:classical}, Lemma~\ref{l:window}), slow-binary avoidance (Lemma~\ref{l:binaryvolume}), Kustaanheimo--Stiefel spinor regularization (Prop.~\ref{p:binarytransfer}), and finite binary-orbit covers (Lemma~\ref{l:binarytube}).
 \item \emph{Sections~\ref{s:weights}--\ref{sec:probe}} (\texttt{Passage/}, \texttt{Speed/}, \texttt{Net/}, \texttt{Probe/}, \texttt{Bulk/}, \texttt{PathIntegrals.lean}): enhanced encounter weights, five local tests, attractive escape and occupation bounds (Lemma~\ref{l:pulse}--Lemma~\ref{l:weight}), secant and first-moment estimates, adaptive dyadic nets (Lemma~\ref{l:poly}), probe concentration (Prop.~\ref{p:test}), bulk primitive improvement (Prop.~\ref{p:bulk}), and path-kernel/fan bounds (Lemma~\ref{l:separation}--Prop.~\ref{p:fan}).
 \item \emph{Sections~\ref{sec:part2}--\ref{sec:chords}} (\texttt{Graphs.lean}, \texttt{Outside/}, \texttt{Coordinates/}, \texttt{Pins/}, \texttt{Restore/}, \texttt{Predict/}, \texttt{Rough/}, \texttt{Chord/}): weighted-graph propagation and selection (Theorems~\ref{thm:rank}--\ref{thm:extract}), exterior walk feedback (Props.~\ref{p:outside}--\ref{p:diag}), multi-time pin coordinates and \(|\det D|\ge 1/2\) (Prop.~\ref{p:coordinates}), simultaneous deep-passage descents (Props.~\ref{p:deep}--\ref{p:aggregate}), bridge restoration and tree-variable integration (Props.~\ref{p:restore}--\ref{p:vol}), harmonic-core Kepler prediction (Lemma~\ref{l:hardpredict}), tree-chord packing (Lemma~\ref{l:pack}), and cycle volume gains (Props.~\ref{p:rough}--\ref{p:singlechord}).
 \item \emph{Sections~\ref{sec:prob}--\ref{sec:part4}} (\texttt{Start/}, \texttt{Plain/}, \texttt{Seed/}, \texttt{Singles/}, \texttt{Spread/}, \texttt{Anchor/}, \texttt{Interval/}, \texttt{TwoChords/}, \texttt{Rates/}, \texttt{TV/}, \texttt{Extreme/}, \texttt{Conclusion/}, \texttt{Warm/}): tree-stamp counting (Lemma~\ref{l:treesum}), all first-failure probability bounds (Props.~\ref{p:start}--\ref{p:cycles}), parameter hierarchy and stop removal (Prop.~\ref{p:rates}), empirical \(W_2\), energy, total-variation, path-law, and extreme-tail theorems (Props.~\ref{p:limits}--\ref{p:extreme}), the warm triaxial datum, and the standalone Mathlib-only specification of Theorem~\ref{thm:main}.
\end{itemize}
Every theorem in the formalization is completely proved: the codebase contains no \texttt{sorry}, \texttt{admit}, or custom \texttt{axiom} declarations, makes no use of \texttt{native\_decide} or unsafe primitives, and relies exclusively on Lean's standard logical foundations (\texttt{propext}, \texttt{Classical.choice}, and \texttt{Quot.sound}).

\newpage
\paragraph{Principal formalized statements.}
The top-level entry points corresponding to the main results of the manuscript (located under \texttt{NewtonI/}) are summarized below:

\smallskip
\begingroup
\footnotesize
\renewcommand{\arraystretch}{1.14}
\noindent\begin{tabular}{@{} >{\raggedright\arraybackslash}p{0.29\textwidth} >{\raggedright\arraybackslash}p{0.44\textwidth} >{\raggedright\arraybackslash}p{\dimexpr 0.27\textwidth-4\tabcolsep\relax} @{}}
\toprule
\textbf{Manuscript Result} & \textbf{Lean~4 Declaration} & \textbf{File in \texttt{NewtonI/}} \\
\midrule
Theorem~\ref{thm:main} (Mathlib-only spec, with \eqref{eq:physical}--\eqref{eq:window}) &
  \texttt{NewtonI.\allowbreak Specification.\allowbreak Review.\allowbreak theorem\_A\_revised} &
  \texttt{RevisedPaths.lean}, \texttt{Specification.lean} \\
Theorem~\ref{thm:main} (bundled \& unbundled entry points) &
  \texttt{NewtonI.\allowbreak theorem\_A}, \texttt{NewtonI.\allowbreak independent\_physical\_phases} &
  \texttt{TheoremA.lean}, \texttt{Independent.lean} \\
Warm triaxial datum on \([0,T_0]\) \& non-axisymmetry &
  \texttt{NewtonI.\allowbreak Warm.\allowbreak full\_window}, \texttt{NewtonI.\allowbreak Warm.\allowbreak no\_axis} &
  \texttt{Warm.lean}, \texttt{Warm/\allowbreak Symmetries.lean} \\
Theorems~\ref{thm:rank} and~\ref{thm:extract} (weighted graphs) &
  \texttt{NewtonI.\allowbreak Graphs.\allowbreak theorem\_B}, \texttt{NewtonI.\allowbreak Graphs.\allowbreak theorem\_C} &
  \texttt{Graphs.lean} \\
Propositions~\ref{p:rates}, \ref{p:limits}, \ref{p:tv}, \ref{p:extreme} &
  \texttt{Rates.\allowbreak p\_rates}, \texttt{Rates.\allowbreak limits\_and\_tv}, \texttt{Review.\allowbreak p\_tv\_revised}, \texttt{Extreme.\allowbreak p\_extreme} &
  \texttt{Rates/\allowbreak Paper.lean}, \texttt{Rates/\allowbreak Labels.lean}, \texttt{RevisedPaths.lean}, \texttt{Extreme/\allowbreak Paper.lean} \\
\bottomrule
\end{tabular}
\endgroup

\smallskip
\noindent Specifically, \texttt{NewtonI/\allowbreak Specification.lean} imports solely \texttt{Mathlib} and defines the attractive \(N\)-body ODE~\eqref{eq:physical}, the maximal collision-free lifetime~\(\ell_N\), the Vlasov--Poisson system~\eqref{eq:introVP}, the explicit window~\eqref{eq:window}, the \(W_2\) distances, both energies, and the cemetery-state marginal and path laws directly over \texttt{Mathlib}; \texttt{NewtonI.\allowbreak Specification.\allowbreak Review.\allowbreak theorem\_A\_revised} establishes all three assertions of Theorem~\ref{thm:main} against this standalone specification.

% =========================================================================
% DISCLOSURE OF AI-ASSISTED MATHEMATICAL RESEARCH
% =========================================================================
\clearpage
\phantomsection
\section*{Disclosure of AI-Assisted Mathematical Research}
\addcontentsline{toc}{section}{Disclosure of AI-Assisted Mathematical Research}

Artificial intelligence was used at various stages of the research presented in this paper. Its role extended beyond language editing and included the exploration of mathematical ideas, the development of proof strategies, and the construction, completion, and simplification of mathematical proofs.

In late August 2026, with the assistance of GPT-5.6, we completed our initial work on Newtonian central configurations, establishing quantitative mean-field limits for expanding and collapsing configurations without a force cutoff. We also completed a proof concerning the scattering behavior of particle systems.

Beginning in September, we made extensive use of GPT-6.0, Grok 4.6, Grok 4.7, and Rethlas to investigate mean-field limits beyond central configurations and explore approaches to handling singular interactions.

By the end of October 2026, with the assistance of TANGO and GPT-6.1, we completed the proof of the Vlasov--Poisson limit in the axisymmetric setting, using rotationally correlated particle configurations.

Subsequent research focused primarily on simplifying and restructuring mathematical proofs. This effort led to the development of TAMPS, a dedicated framework for AI-assisted mathematical proof simplification.

In the final stage, we employed GPT-6.3 to resolve the remaining mathematical difficulties and complete the proofs presented in the current manuscript.

Throughout this process, we directed the research, determined the mathematical objectives, and guided the development of proof strategies and research workflows. We acknowledge the substantial contribution of artificial intelligence to this work and take full responsibility for the mathematical correctness, originality, and scientific integrity of the final manuscript.

% =========================================================================
% APPENDIX A: NOTATION, PARAMETERS, AND PRINCIPAL ESTIMATES
% =========================================================================
\clearpage
\appendix
\section{Notation, Parameters, and Principal Estimates}\label{app:notation}

This appendix collects the principal global parameters, particle-system and binary regularization quantities, combinatorial and graph-theoretic notation, and phase-space estimate objects used across the manuscript, together with their first appearances. For the strict non-circular order in which the global exponents and constants are selected, see Proposition~\ref{p:rates} (Section~\ref{s:combine}); Section~\ref{app:disambig} disambiguates locally reused symbols, and Section~\ref{app:estimates} indexes the principal estimates and their cross-section dependencies.

\begingroup
\small
\renewcommand{\arraystretch}{1.14}
\setlength{\LTleft}{0pt}
\setlength{\LTright}{0pt}
\setlength{\LTpre}{6pt}
\setlength{\LTpost}{6pt}

\subsection{Global Parameters and Scales}
\begin{longtable}{@{} >{\raggedright\arraybackslash}p{0.22\textwidth} >{\raggedright\arraybackslash}p{0.60\textwidth} >{\raggedright\arraybackslash}p{\dimexpr 0.18\textwidth-4\tabcolsep\relax} @{}}
\toprule
\textbf{Symbol} & \textbf{Definition / Meaning} & \textbf{First}\newline\textbf{Appearance} \\
\midrule
\endfirsthead
\toprule
\textbf{Symbol} & \textbf{Definition / Meaning} & \textbf{First}\newline\textbf{Appearance} \\
\midrule
\endhead
\midrule
\multicolumn{3}{r@{}}{\footnotesize\itshape Continued on next page} \\
\endfoot
\bottomrule
\endlastfoot
\(N,\; L,\; S\) &
  Number of particles (\(N\ge 3\)), logarithmic scale \(L=\log N\), and binary spatial scale \(S=N^{-1/3}\). &
  Intro; Sec.~\ref{s:occupation}, \ref{s:weights} \\
\(T,\; T_0(f_0),\; \bar T\) &
  Fixed time horizon \(0<T\le 1\) (explicit window \(T_0(f_0)\) in~\eqref{eq:window}) and negative-time shear horizon \(0<\bar T\le T\) satisfying~\eqref{eq:fieldnorm}. &
  Intro; Sec.~\ref{s:classical}, \ref{s:kernels} \\
\(\bk,\; \pk,\; \ak,\)\newline \(\lesssim,\; \asymp,\; \preceq\) &
  Slow power \(\bk=N^\kappa\); \(a\lesssim b\): \(a\le C b\); \(a\asymp b\): \(a\lesssim b\lesssim a\); \(a\preceq b\): \(a\le C L^C b\); \(a\pk b\): \(a\le C\bk^C L^C b\); \(a\ak b\): \(a\pk b\pk a\). &
  Intro; Sec.~\ref{s:weights} \\
\(\kappa,\; d_f,\; d_g,\; c_f,\)\newline \(C_f,\; C_\dagger,\; b_*\) &
  Newtonian focusing and binary exponents: \(\kappa\) (\(\bk=N^\kappa\)), single-passage focusing cap \(d_f\) (\(0<C_f d_f<\kappa\)), aggregate focusing cap \(d_g\) (\(0<d_g<d_f/100\)), fast-passage speed threshold \(N^{-c_f}\), boost exponent \(C_f\), aggregate constant \(C_\dagger\), and binary star-sum exponent \(b_*\) in~\eqref{eq:starstop}. &
  Sec.~\ref{s:occupation}, \ref{s:stops}, \ref{s:dominant}, \ref{s:combine} \\
\(h,\; m,\; \ell,\; J_l,\; J_l^s\) &
  Short concentration window \(h=L^{-4/5}\); partition of \([0,T]\) into \(m=\lceil L\rceil\) equal time blocks \(J_l\) of length \(\ell=T/m\), with prefix pieces \(J_l^s=J_l\cap[0,s]\). &
  Sec.~\ref{s:weights}, \ref{s:probe} \\
\(\beta,\; \gamma,\; \varepsilon,\; d_*\) &
  Fine strong-edge exponent \(\beta=\gamma/2\), probe-scale exponent \(0<\gamma<1/20\), Theorem~\ref{thm:main} error exponent \(0<\varepsilon<1/12\), and polynomial failure-probability exponent \(d_*>0\) in~\eqref{eq:dstar}. &
  Intro; Sec.~\ref{s:probe}, \ref{s:bulk}, \ref{s:combine} \\
\(K_0,\; k_*,\; \lfloor L\rfloor\) &
  Strong-component size cap \(K_0=\lceil 4/\beta\rceil\), test-group size cap \(k_*=2K_0\), and maximum number \(\lfloor L\rfloor\) of pairwise-disjoint arms in Section~\ref{s:bulk}. &
  Sec.~\ref{s:bulk} \\
\(\gamma_0,\; \beta_0,\; \alpha_0,\; M_0\) &
  Coarse path-counting exponents (\(\gamma_0=10^{-7}\), \(\beta_0=\gamma_0/2\), \(\alpha_0=10^{-5}\beta_0\)) and uniform bound \(M_0\) on internally vertex-disjoint present paths of length \(2\)--\(300\). &
  Sec.~\ref{s:paths} \\
\(A_0,\; B,\; c,\; C_*\) &
  Weight normalization \(A_0\in(0,1]\) in~\eqref{eq:w}, graph-penalty constants \(B>1\) and \(c\in(0,1)\) in~\eqref{eq:sums}, and arm-sum exponent \(C_*=5+4/c^2\). &
  Sec.~\ref{s:weights}, \ref{s:pressure}, \ref{s:dominant} \\
\(K_*,\; K_h,\; G,\; R,\; t_j\) &
  Global rank parameters (\(K_h=100+K(2r_*,M_0)\), \(K_*>10^4 K_h/d_0\), \(G>5K_*\) with \(t_G\le -30\), \(R>10G\) with \(t_R\le -64\)) and rank-threshold exponents \(t_j\) in~\eqref{eq:threshold}. &
  Sec.~\ref{s:pressure}, \ref{s:count} \\
\(\lambda,\; \lambda_*,\; \zeta,\)\newline \(\rho,\; \rho_*,\; \sigma,\; a\) &
  Small local-test and cycle-capping exponents (\(\lambda_*=100\lambda\), \(\zeta=10\lambda<1/100\); \(\rho_*,\sigma,\rho,a\) governing~\eqref{eq:Wtestloc}--\eqref{eq:Ptestloc}). &
  Sec.~\ref{s:local}, \ref{s:pressure}, \ref{s:sync}, \ref{s:combine} \\
\(\delta,\; \delta_*,\; \alpha,\; \epsilon,\)\newline \(\tau_*,\; \eta_0,\; d_0,\; d_2\) &
  Rank-zero excess \(\delta\), small-tree excess \(\delta_*>\delta\), rank-tilt exponent \(\alpha\), selection-loss exponent \(\epsilon\), specified-event decay \(\tau_*\), heavy-attachment threshold \(\eta_0\), rough chord exponent \(d_0=10^{-5}\), and pointwise scale margin \(d_2\). &
  Sec.~\ref{s:pressure}, \ref{s:dominant}, \ref{s:reduce}, \ref{s:pins}, \ref{s:rough}, \ref{s:specified} \\
\(\nu_1>\dots>\nu_{G+2},\; \chi,\)\newline \((b_j,a_j,k_j),\; \mu_0,\; \mu_1,\; \iota\) &
  Decreasing slow-edge scale list (\(\chi=\nu/1000\), \(H_\nu=N^{-\nu}\)), intervening cycle-test lists \((b_j,a_j,k_j)_{1\le j\le J_*}\) determining \(b_{\min},b_+,k_{\max},k_{\rm lim}\), and cycle-weight thresholds \(\mu_0=10^{-6}\), \(\mu_1=10^{-12}\), \(\iota=10^{-8}\) in~\eqref{eq:mus}. &
  Sec.~\ref{s:local}, \ref{s:sync}, \ref{s:reduce}, \ref{s:specified} \\
\end{longtable}

\newpage
\subsection{Particle Systems, Binaries, and Macroscopic Fields}
\begin{longtable}{@{} >{\raggedright\arraybackslash}p{0.22\textwidth} >{\raggedright\arraybackslash}p{0.60\textwidth} >{\raggedright\arraybackslash}p{\dimexpr 0.18\textwidth-4\tabcolsep\relax} @{}}
\toprule
\textbf{Symbol} & \textbf{Definition / Meaning} & \textbf{First}\newline\textbf{Appearance} \\
\midrule
\endfirsthead
\toprule
\textbf{Symbol} & \textbf{Definition / Meaning} & \textbf{First}\newline\textbf{Appearance} \\
\midrule
\endhead
\midrule
\multicolumn{3}{r@{}}{\footnotesize\itshape Continued on next page} \\
\endfoot
\bottomrule
\endlastfoot
\(K(x),\; F_{ij}\) &
  Inverse-square kernel \(K(x)=x/|x|^3\) (\(x\ne 0\)) entering the \emph{attractive} Newtonian dynamics \(V_i'=-N^{-1}\sum_{j\ne i}K(X_i-X_j)\) in~\eqref{eq:physical}. &
  Intro \\
\((X_i, V_i),\; r_{ij},\; \ell_N\) &
  Exact \(N\)-particle Newtonian trajectories solving~\eqref{eq:physical}, pairwise separation \(r_{ij}=|X_i-X_j|\), and maximal regular collision-free lifetime \(\ell_N\). &
  Intro \\
\((Y_i, U_i),\; e_i\) &
  Independent attractive Vlasov--Poisson characteristics solving \(Y_i'=U_i\), \(U_i'=E(t,Y_i)\) from \((X_i,V_i)(0)\), and per-particle uniform trajectory/impulse error \(e_i\) in~\eqref{eq:strong}. &
  Intro; Sec.~\ref{s:combine} \\
\(f_t,\; \rho_t,\; E(t,x)\) &
  Classical Vlasov--Poisson density \(f_t\) solving~\eqref{eq:introVP}, spatial density \(\rho_t(x)=\int_{\R^3}f_t(x,v)\dd v\), and attractive macroscopic field \(E=-K*\rho_t=\nabla(1/|\,\cdot\,|)*\rho_t\). &
  Intro; Sec.~\ref{s:classical} \\
\(\mu_N(t),\; P_N^{(k)}(t),\)\newline \(W_2,\; d_{\rm TV}\) &
  Empirical measure \(\mu_N(t)=N^{-1}\sum_{i=1}^N \delta_{(X_i(t),V_i(t))}\), \(k\)-particle marginal law \(P_N^{(k)}(t)\), quadratic Wasserstein distance \(W_2\) on \(\R^6\), and total variation distance \(d_{\rm TV}\) on \([0,1]\). &
  Intro; Sec.~\ref{s:limits}, \ref{s:tv} \\
\(\kin_N,\; \pot_N,\)\newline \(\kin_f,\; \pot_f\) &
  Kinetic and potential energies per unit mass (conserved total energies \(\kin_N-\pot_N\) and \(\kin_f-\pot_f\)). &
  Intro; Sec.~\ref{s:limits} \\
\(\tinyset,\; u\in\R^4,\; \sigma,\)\newline \(P_1,\; \Omega_b\) &
  Set \(\tinyset\) of initial slow/bound binary pairs (\(|y(0)|+|v(0)|\le S\bk\)), Kustaanheimo--Stiefel spinor lift \(u\in\R^4\) with fictitious time \(\dd t=|u|^2\dd\sigma\) in~\eqref{eq:ks}, chart parameter \(P_1\), and finite binary-chart cover \(\Omega_b\) of Lemma~\ref{l:binarytube}. &
  Sec.~\ref{s:occupation}, \ref{s:ks}, \ref{s:binarycover} \\
\(q,\; I(J'),\; \raw,\; \omraw\) &
  Effective pair speed \(q=\min\{1,r+|v|+(Nr)^{-1/2}\}\) in~\eqref{eq:q}, impulse \(I(J')=N^{-1}\int_{J'}r^{-2}\dd t\), raw pair weight \(\raw\) in~\eqref{eq:bweight}, and raw encounter measure \(\omraw\) before gravitational focusing enhancement. &
  Sec.~\ref{s:weights}, \ref{s:pulse} \\
\(\Lambda_e,\; \phi_e,\; \omega_e,\; w_e,\)\newline \(D_e^*,\; \tau_e,\; h_e,\; \theta_e,\; q_e^0\) &
  Focusing boost factor \(\Lambda_e\) in~\eqref{eq:enhance} and smooth mask \(\phi_e\) in~\eqref{eq:smoothmask}; enhanced encounter measure \(\omega_e=\Lambda_e\omraw\) on \([-\bar T,s]\) with total weight \(w_e(s)\), extended cubic integral \(D_e^*\) in~\eqref{eq:Dstar}, encounter centre \(\tau_e\), duration \(h_e=p/Q\), deflection \(\theta_e=(NpQ^2)^{-1}\), and initial speed \(q_e^0=q_e(0)\). &
  Sec.~\ref{s:pulse}--\ref{s:stops} \\
\(R_e,\; \Delta_0,\; p_{\min},\; v_{\max}\) &
  Repeated-approach outside-window mass \(R_e\) with window \(\Delta_0=N^{-3/100}\) in~\eqref{eq:Rtestloc}, global minimum separation \(p_{\min}=\min_{i<j,t\le T}r_{ij}(t)\), and global maximum speed \(v_{\max}=\max_{i,t\le T}|V_i(t)|\). &
  Sec.~\ref{s:local}, \ref{s:extreme} \\
\end{longtable}

\newpage
\subsection{Combinatorial and Graph-Theoretic Notation}
\begin{longtable}{@{} >{\raggedright\arraybackslash}p{0.22\textwidth} >{\raggedright\arraybackslash}p{0.60\textwidth} >{\raggedright\arraybackslash}p{\dimexpr 0.18\textwidth-4\tabcolsep\relax} @{}}
\toprule
\textbf{Symbol} & \textbf{Definition / Meaning} & \textbf{First}\newline\textbf{Appearance} \\
\midrule
\endfirsthead
\toprule
\textbf{Symbol} & \textbf{Definition / Meaning} & \textbf{First}\newline\textbf{Appearance} \\
\midrule
\endhead
\midrule
\multicolumn{3}{r@{}}{\footnotesize\itshape Continued on next page} \\
\endfoot
\bottomrule
\endlastfoot
\(\#S,\; |V(H)|,\; k(H)\) &
  Cardinality \(\#S\) of a finite set; vertex count \(|V(H)|\) and edge count \(k(H)=|E(H)|\) of a simple graph \(H\). &
  Intro; Sec.~\ref{s:weightedgraphs} \\
\(w_{ij}(s),\; w_e,\; w_{e,l}\) &
  Block-decomposed enhanced weights \(w_{e,l}=w_l(s)\) on time block \(J_l\) (\(1\le l\le m\)) and total edge weight \(w_e=w_{ij}(s)=\sum_{l=1}^m w_l(s)\) in~\eqref{eq:w}. &
  Sec.~\ref{s:weights}, \ref{s:pressure} \\
Strong / present / hard edge;\; arm &
  Edge \(e\) is \emph{strong} if \(w_e>N^\beta\) (Sec.~\ref{s:bulk}), \emph{present} if \(w_e\ge N^{-\alpha_0}\) (Sec.~\ref{s:paths}), and \emph{hard} if \(w_e>N^{7/10}\) (Sec.~\ref{s:predict}); an \emph{arm} from \(i\) is a length-\(1\) or -\(2\) path \(ij\) or \(ijk\). &
  Sec.~\ref{s:bulk}, \ref{s:paths}, \ref{s:predict} \\
\(H,\; V(H),\; E(H),\; l_e\) &
  Connected labelled simple subgraph \(H\) on \(\{1,\dots,N\}\) with time-block stamps \(l_e\in\{1,\dots,m\}\) attached to edges \(e\in E(H)\). &
  Sec.~\ref{s:weightedgraphs}, \ref{s:pressure} \\
\(\mathcal F,\; g(H),\; d(H)\) &
  Set \(\mathcal F\) of \emph{distinguished edges} (specialized to slow pairs \(\{e:q_e^0\le N^{-1/3+\nu_1}\}\cup\tinyset\), forming a matching); generalized rank \(g(H)=k(H)-|V(H)|+1+|E(H)\cap\mathcal F|\) in~\eqref{eq:abstractrank}; cycle rank \(d(H)=k(H)-|V(H)|+1\). &
  Sec.~\ref{s:weightedgraphs}, \ref{s:sync}, \ref{s:reduce} \\
Bridge / block;\newline paired block &
  Deleting all \emph{bridges} splits \(H\) into \(2\)-edge-connected \emph{blocks} forming a block--bridge tree (Sec.~\ref{s:weightedgraphs}). During forest reduction, contracting a chosen distinguished (\emph{paired}) edge produces a two-vertex \emph{paired block} (Sec.~\ref{s:reduce}, \ref{s:pins}). &
  Sec.~\ref{s:weightedgraphs}, \ref{s:reduce}, \ref{s:pins} \\
\(H^{(2)},\; u(H)\) &
  \emph{Double-pruned core} \(H^{(2)}\) obtained by twice simultaneously deleting all vertices of degree \(\le 1\), and its \emph{stamp variation} \(u(H)\) in~\eqref{eq:complex}. &
  Sec.~\ref{s:pressure} \\
\(b(H),\; r_x(H)\) &
  \emph{Cycle-capping factor} \(b(H)=\prod_{e\in E(H)\setminus D}\min(1,N^\zeta/w_e)\) in~\eqref{eq:cap}, satisfying \(-\log b(H)=\int_{N^\zeta}^\infty r_x(H)\frac{\dd x}{x}\) in~\eqref{eq:capintegral} where \(r_x(H)\) is the cycle rank of \(\{w_e>x\}\). &
  Sec.~\ref{s:pressure} \\
\(S(H),\; P(H),\)\newline \(Z_g,\; Z(b)\) &
  Penalty \(S(H)=\frac{k(H)^2}{c^2 L}+\frac{L u(H)^2}{B^2}\), penalized graph weight \(P(H)=e^{-S(H)}b(H)\prod_{e\in E(H)}w_{e,l_e}\), rank-\(g\) sum \(Z_g=\sum_{g(H)=g}P(H)\) in~\eqref{eq:sums}, and binary star sum \(Z(b)\) in~\eqref{eq:starstop}. &
  Sec.~\ref{s:pressure}, \ref{s:dominant} \\
\(I_e^0,\; \Delta(C),\; m(C)\) &
  Interquartile time interval \(I_e^0=I_e[1/4,3/4]\) of \(\omega_e/w_e\); for a simple cycle \(C\), temporal span \(\Delta(C)=\diam\bigcup_{e\in C}I_e^0\) and minimum edge weight \(m(C)=\min_{e\in C}w_e\) in~\eqref{eq:span}. &
  Sec.~\ref{s:sync} \\
\(A_0',\; A,\; D,\; D_A\) &
  Seed subgraph \(A_0'\), bounded enlarged \emph{specified subgraph} \(A\) (\(k(A)\le k_{\rm lim}\), \(g(A)<G\)), restored spanning tree \(D\) of \(H\) after forest reduction, and restriction \(D_A=D\cap A\). &
  Sec.~\ref{s:dominant}, \ref{s:reduce}, \ref{s:specified} \\
\end{longtable}

\newpage
\subsection{Nets, Exterior Walks, and Phase-Space Estimates}
\begin{longtable}{@{} >{\raggedright\arraybackslash}p{0.22\textwidth} >{\raggedright\arraybackslash}p{0.60\textwidth} >{\raggedright\arraybackslash}p{\dimexpr 0.18\textwidth-4\tabcolsep\relax} @{}}
\toprule
\textbf{Symbol} & \textbf{Definition / Meaning} & \textbf{First}\newline\textbf{Appearance} \\
\midrule
\endfirsthead
\toprule
\textbf{Symbol} & \textbf{Definition / Meaning} & \textbf{First}\newline\textbf{Appearance} \\
\midrule
\endhead
\midrule
\multicolumn{3}{r@{}}{\footnotesize\itshape Continued on next page} \\
\endfoot
\bottomrule
\endlastfoot
Representative net (Lemma~\ref{l:poly}) &
  Adaptive dyadic time-partition net of \(\le\exp(C(L+\delta^{-1}))\) deterministic test groups approximating any test group (including binaries) within \(C\delta b\) in position and \(Cb\) in velocity. &
  Sec.~\ref{s:net}, \ref{s:probe} \\
Probe \(X,\; b_j,\; d_j\) &
  Sample-dependent test-group path \(X\) at dyadic probe scale in~\eqref{eq:scale}--\eqref{eq:gscale}, with relative speed/radius cutoffs \(b_j, d_j\). &
  Sec.~\ref{s:probe} \\
\(\cB_\lambda,\; \cW\) &
  Path-integration test kernels used to integrate out intermediate vertices along chains of independent characteristics. &
  Sec.~\ref{s:kernels}, \ref{s:twoest} \\
\(K_b,\; T_b,\; \Lambda_n,\; L_n\) &
  Dressed binary response kernel \(K_b\) and binary transfer operator \(T_b\) in Lemma~\ref{l:dressed}, and walk/factorial bounds \(\Lambda_n, L_n\) for exterior feedback walks in Sections~\ref{s:words}--\ref{s:diagonal}. &
  Sec.~\ref{s:words}--\ref{s:diagonal} \\
Pin,\; \(t_e,\; p_e,\; \mathcal M\) &
  Relative-phase measurement \((t_e,y(t_e),v(t_e))\) at \(t_e\in[-\bar T,s]\), nonnegative anchor time \(p_e=(t_e)_+\), and isolated-encounter matching \(\mathcal M\). &
  Sec.~\ref{s:pins}, \ref{s:pinmoments} \\
\(D_r,\; D_{\rm ref},\; \cG_r,\; \cG_{\rm ref}\) &
  Homotoped multi-time linear measurement matrix \(D_r\) (\(|\det D_{\rm ref}|=1\), \(|\det D|\ge 1/2\)) and zero-measurement impulse-response matrix \(\cG_r\) entering Jacobi's formula~\eqref{eq:detformula}. &
  Sec.~\ref{s:jacobian} \\
\(R_0,\; P_0,\; S_0,\; \dd\nu_e\) &
  Base scale \(R_0=N^{-1/2}\), bridge-restoration scale \(P_0=R_0 N^{3d}\) in~\eqref{eq:boxscale}, slow-edge scale \(S_0=N^{-1/3+\nu_1}\), and majorizing pin reference measures \(\dd\nu_e(t,x,u)\) obeying~\eqref{eq:roughdensity}. &
  Sec.~\ref{s:pulse}, \ref{s:restore}, \ref{s:vol} \\
\(H_c,\; r_*,\; q_K,\; B_e,\; V_e^\pm\) &
  Hard-edge core width \(H_c=N^{-1/4}\), collision-guard radius \(r_*=N^{-2d_f}/(Nq_K^2)=o(p)\), guarded Kepler speed proxy \(q_K\asymp Q_e\), equivariant predictor forcing \(B_e=z''/2\), and outgoing kick vectors \(V_e^\pm\) in~\eqref{eq:kick}. &
  Sec.~\ref{s:predict}, \ref{s:rough} \\
\(\mathcal E,\; s,\; \Lambda_A,\; n_A,\)\newline \(\mathcal I_2,\; \cG,\; \mathcal G_0\) &
  High-probability initial event \(\mathcal E\) (Prop.~\ref{p:start}), first stopping time \(s\in[0,T]\), reciprocal tree weight \(\Lambda_A=\prod_{e\in D_A}w_e^{-1}\), internal restored-bridge count \(n_A\), rank-two chord integral \(\mathcal I_2\), symmetric good event \(\cG\) (Prop.~\ref{p:tv}), and extreme-tail event \(\mathcal G_0\) (Prop.~\ref{p:extreme}). &
  Sec.~\ref{s:count}, \ref{s:plain}, \ref{s:specified}, \ref{s:twomarks}, \ref{s:tv}, \ref{s:extreme} \\
\end{longtable}

\vspace{-0.4em}
\subsection{Disambiguation of Locally Reused Symbols}\label{app:disambig}
Several single letters play distinct roles in different sections; the principal local reuses are:
\begin{itemize}[leftmargin=1.6em,itemsep=0.06em,topsep=0.16em]
 \item \(S\): global binary spatial scale \(S=N^{-1/3}\) (Sec.~\ref{sec:part1}--\ref{sec:pins}), versus the graph penalty \(S(H)\) (Sec.~\ref{sec:part2}) and the symmetric Riccati matrix \(S=MQ^{-1}\) in Proposition~\ref{p:rough} (Sec.~\ref{s:rough}).
 \item \(G\): global rank-window parameter (\(t_G\le -30\)) in Sections~\ref{sec:part2}--\ref{sec:part4}, versus the linearized Green's operator \(\cG_r\) in Section~\ref{s:jacobian} and the good events \(\cG,\mathcal G_0\) in Sections~\ref{s:tv}--\ref{s:extreme}.
 \item \(R\): global rank cutoff (\(t_R\le -64\)) in Sections~\ref{sec:part2}--\ref{sec:part4}, versus the base scale \(R_0=N^{-1/2}\), repeated-approach mass \(R_e\) (Sec.~\ref{s:local}), the field-gradient matrix \(R=\nabla E\) in Proposition~\ref{p:rough}, and the Gaussian-regularized mixture law \(R\) in Section~\ref{s:tv}.
 \item \(Q\): dyadic edge or pair speed scale throughout Sections~\ref{s:weights}--\ref{sec:prob}, versus the matrix \(Q=P+\alpha M\) in Proposition~\ref{p:rough}.
 \item \(D\): spanning tree or forest \(D\) (Sec.~\ref{sec:part2}--\ref{sec:prob}), versus the cubic integral \(D_e^*\) (Sec.~\ref{s:pulse}), the measurement matrix \(D_r\) (Sec.~\ref{s:jacobian}), time span \(D(f), D_1\) (Sec.~\ref{s:spread}, \ref{s:lag}), and initial Wasserstein distance \(D_N\) (Sec.~\ref{s:limits}).
 \item \(H\): connected labelled subgraph \(H\) (Sec.~\ref{sec:part2}--\ref{sec:prob}), versus the two-body relative energy \(\mathcal H,\mathcal H_0,\mathcal H_z\) (Sec.~\ref{s:occupation}, \ref{s:manydeep}, \ref{s:predict}) and the interval-test width \(H_\nu=N^{-\nu}\) (Sec.~\ref{s:local}, \ref{s:localinterval}).
 \item \(h\): short concentration time scale \(h=L^{-4/5}\) (Sec.~\ref{s:weights}, \ref{s:probe}--\ref{s:bulk}), versus an encounter duration \(h_e=p/Q\), a marked/anchored heavy edge \(h\) (Sec.~\ref{s:singlechord}, \ref{s:singles}, \ref{s:pairanchor}--\ref{s:twoend}), and the heavy-edge count \(h\) in Proposition~\ref{p:start}.
 \item \(\delta,\; b\): global rank-zero excess \(\delta\) and cycle-capping factor \(b(H)\) (Sec.~\ref{sec:part2}, \ref{s:combine}), versus local cutoff widths \(\delta=N^{-1/3000}\) (Sec.~\ref{s:rough}) or \(\delta=N^{-1/100}\) (Sec.~\ref{s:onechord}), binary pair \(b\in\tinyset\) (Sec.~\ref{s:occupation}, \ref{s:dominant}), and kernel cutoff \(b=R_0 N^{-5\mu}\) (Sec.~\ref{s:twomarks}--\ref{s:twoend}).
\end{itemize}

\newpage
\subsection{Index of Principal Estimates}\label{app:estimates}
\begin{longtable}{@{} >{\raggedright\arraybackslash}p{0.23\textwidth} >{\raggedright\arraybackslash}p{0.58\textwidth} >{\raggedright\arraybackslash}p{\dimexpr 0.19\textwidth-4\tabcolsep\relax} @{}}
\toprule
\textbf{Estimate / Result} & \textbf{Role in the Proof} & \textbf{Principal}\newline\textbf{Uses} \\
\midrule
\endfirsthead
\toprule
\textbf{Estimate / Result} & \textbf{Role in the Proof} & \textbf{Principal}\newline\textbf{Uses} \\
\midrule
\endhead
\midrule
\multicolumn{3}{r@{}}{\footnotesize\itshape Continued on next page} \\
\endfoot
\bottomrule
\endlastfoot
Prop.~\ref{p:classical}, Lem.~\ref{l:window} (Sec.~\ref{s:classical}) &
  Local classical attractive Vlasov--Poisson solution on~\eqref{eq:window} with bounded derivatives, symmetric \(\nabla_x E\), and global flow separation~\eqref{eq:fieldnorm}. &
  Sec.~\ref{s:kernels}, \ref{s:rough}, \ref{s:combine}--\ref{s:tv} \\
Lem.~\ref{l:binaryvolume}, Prop.~\ref{p:binarytransfer}, Lem.~\ref{l:binarytube} (Sec.~\ref{s:occupation}--\ref{s:binarycover}) &
  Initial binary phase-volume control, Kustaanheimo--Stiefel spinor regularization of bound/slow Newtonian binaries, uniform transfer bounds, and finite chart cover \(\Omega_b\). &
  Sec.~\ref{s:weights}, \ref{s:net}, \ref{s:words}--\ref{s:binarydiag}, \ref{s:pins}, \ref{s:pairanchor}, \ref{s:count} \\
Lem.~\ref{l:pulse}, Prop.~\ref{p:local}, Prop.~\ref{p:occupation}, Lem.~\ref{l:weight} (Sec.~\ref{s:weights}--\ref{s:occupationproof}) &
  Attractive two-body focusing and enhanced weights \(\omega_e=\Lambda_e\omraw\), five local tests~\eqref{eq:Wtestloc}--\eqref{eq:Itestloc}, attractive occupation-time cover, and impulse/spike bounds~\eqref{eq:spike}--\eqref{eq:trace}. &
  Sec.~\ref{s:net}--\ref{s:paths}, \ref{s:words}--\ref{s:diagonal}, \ref{s:pins}--\ref{s:vol}, \ref{s:predict}, \ref{sec:prob} \\
Lem.~\ref{l:secant}, Lem.~\ref{l:mixedpulse}, Lem.~\ref{l:repeat}, \eqref{eq:firstmoment}, \eqref{eq:twocentres} (Sec.~\ref{s:secants}--\ref{s:repeat}) &
  Secant force comparison, mixed-pulse and repeat bounds, and one-/two-centre first-moment Gronwall inequalities controlling velocity errors across focusing passages. &
  Sec.~\ref{s:net}, \ref{s:words}--\ref{s:diagonal}, \ref{s:jacobian}, \ref{s:predict}, \ref{s:singlechord}, \ref{s:pairanchor} \\
Lem.~\ref{l:poly}, Prop.~\ref{p:test}, Prop.~\ref{p:bulk} (Sec.~\ref{s:net}--\ref{s:bulk}) &
  Adaptive dyadic representative net (handling binaries), Bernstein concentration for sample-dependent probes, and strong-component exterior microfield bound~\eqref{eq:remainder} and~\eqref{eq:truebounds}. &
  Sec.~\ref{s:paths}, \ref{s:plain}, \ref{s:combine} \\
Lem.~\ref{l:separation}--\ref{l:path}, \eqref{eq:hitcost}, Prop.~\ref{p:fan} (Sec.~\ref{s:kernels}--\ref{s:paths}) &
  Two-time separation, characteristic path kernels \(\cB_\lambda,\cW\), unknown-time hitting-cost bound~\eqref{eq:hitcost}, and uniform bound \(M_0\) on internally disjoint short present paths. &
  Sec.~\ref{s:pack}--\ref{s:singlechord}, \ref{s:velocity}, \ref{s:lag}, \ref{s:onechord}, \ref{s:twoest}--\ref{s:twocore} \\
Thm.~\ref{thm:rank}--\ref{thm:extract}, Lem.~\ref{l:join}--\ref{l:tails}, Prop.~\ref{p:terminal}--\ref{p:selection}, Lem.~\ref{l:span}--\ref{l:grow}, Prop.~\ref{p:reduce} (Sec.~\ref{sec:part2}) &
  Self-contained weighted-graph rank propagation and subgraph extraction, double pruning and tail bounds, binary star sums with~\eqref{eq:outside}--\eqref{eq:inside}, cycle temporal spans, seed enlargement \(A\), and three-rule forest reduction to \(D\). &
  Sec.~\ref{sec:part3}--\ref{sec:prob} \\
Lem.~\ref{l:dressed}--\ref{l:walkintegral}, Prop.~\ref{p:outside}--\ref{p:diag} (Sec.~\ref{sec:part3}) &
  Dressed binary response operator, walk-support and factorial estimates~\eqref{eq:factorials}, exterior-feedback suppression~\eqref{eq:exterior}, and diagonal/off-diagonal response bounds~\eqref{eq:diagonal}. &
  Sec.~\ref{s:jacobian}, \ref{s:combine} \\
Lem.~\ref{l:goodtimes}--\ref{l:pinmoments}, Prop.~\ref{p:coordinates} (Sec.~\ref{s:pins}--\ref{s:jacobian}) &
  Admissible pin-time selection (including single-edge replacement~\eqref{eq:newtime}), moment bounds on tree paths, injectivity, and multi-time Jacobian bound \(|\det D|\ge 1/2\). &
  Sec.~\ref{s:restore}--\ref{s:vol}, \ref{s:plain}--\ref{s:specified} \\
Prop.~\ref{p:deep}--\ref{p:aggregate}, Lem.~\ref{l:earlydepth}--\ref{l:slowtransfer}, Prop.~\ref{p:restore}--\ref{p:vol} (Sec.~\ref{s:manydeep}--\ref{s:vol}) &
  Focusing descent shell~\eqref{eq:deepcost}, aggregate focusing ceiling~\eqref{eq:aggregate}, slow-passage depth exclusion, bridge restoration at scale \(P_0\), and pin-measure phase-space inequality~\eqref{eq:vol}. &
  Sec.~\ref{s:treecompare}--\ref{s:singlechord}, \ref{s:plain}--\ref{s:specified}, \ref{s:extreme} \\
Lem.~\ref{l:hardpredict}--\ref{l:pack}, Prop.~\ref{p:rough}--\ref{p:singlechord} (Sec.~\ref{sec:chords}) &
  Collision-guarded Kepler predictor on hard edges, self-contained tree-chord packing, short-cycle rotational kicks and four-edge outward cuts, rough volume transfer, and single-pair triangle tube~\eqref{eq:triangletube}. &
  Sec.~\ref{s:plain}--\ref{s:specified}, \ref{s:velocity}, \ref{s:localinterval} \\
Lem.~\ref{l:treesum}, Prop.~\ref{p:start}, Lem.~\ref{l:chordfactor}, Prop.~\ref{p:plain}--\ref{p:seedprob} (Sec.~\ref{s:count}--\ref{s:specified}) &
  Large-tree summation rule, initial-time event \(\mathcal E\), common stopping time \(s\), exclusion of rank equalities and single-pair equalities, and reduction to bounded-dimensional integrals~\eqref{eq:localcost}--\eqref{eq:targetcost}. &
  Sec.~\ref{s:velocity}--\ref{s:twoend}, \ref{s:combine} \\
Prop.~\ref{p:velocitytests}--\ref{p:cycles} (Sec.~\ref{s:velocity}--\ref{s:twoend}) &
  Exclusion of velocity, repeated-approach, rank-one/two-heavy cycle, anchored-pair/distinguished cycle, interval~\eqref{eq:Itestloc}, and remaining rank-two cycle tests via two-chord kernels. &
  Sec.~\ref{s:combine} \\
Prop.~\ref{p:rates}--\ref{p:extreme} (Sec.~\ref{sec:part4}) &
  Complete parameter selection hierarchy, removal of all stops, mean-square trajectory rate~\eqref{eq:strong}, \(W_2\) and energy rates~\eqref{eq:emprate}--\eqref{eq:energyrate}, \(d_{\rm TV}\) propagation of chaos~\eqref{eq:tv}, and extreme tails~\eqref{eq:extremetail}. &
  Thm.~\ref{thm:main} \\
\end{longtable}
\endgroup

\clearpage
\phantomsection

\vspace{1.5em}
\begingroup
\small
\noindent (Z.~He) \textsc{School of Mathematical Sciences, Fudan University, Shanghai 200433, China}\\
\textit{Email address:} \href{mailto:he_zhen@fudan.edu.cn}{\texttt{he\_zhen@fudan.edu.cn}}

\medskip
\noindent (Z.~Lin) \textsc{School of Mathematical Sciences, Fudan University, Shanghai 200433, China}\\
\textit{Email address:} \href{mailto:zwlin@fudan.edu.cn}{\texttt{zwlin@fudan.edu.cn}}
\endgroup

\end{document}